\documentclass[reqno]{amsart}
\usepackage[margin=1in]{geometry}
\usepackage{amsmath, amssymb, amsthm}
\usepackage{mathtools}
\usepackage{mathrsfs}
\usepackage{bbm}
\usepackage{longtable}

\usepackage[normalem]{ulem}
\usepackage{cancel}

\usepackage{empheq}
\usepackage{booktabs}
\usepackage{hyperref}
\numberwithin{equation}{section}
\usepackage{enumerate}

\makeatletter
\def\th@plain{%
  \thm@notefont{}%
  \itshape %
}
\def\th@definition{%
  \thm@notefont{}%
  \normalfont %
}
\def\paragraph{\vspace{0.1in}\@startsection{paragraph}{4}%
  \z@\z@{-\fontdimen2\font}%
  {\normalfont\bfseries}}
\def\l@subsection{\@tocline{2}{0pt}{2.5pc}{5pc}{}}
\def\subparagraph{\vspace{0.1in}\@startsection{subparagraph}{5}%
  \z@\z@{-\fontdimen2\font}%
  {\normalfont\itshape}}
\makeatother

\newcommand{\td}{\tilde}
\newcommand{\mr}{\mathring}
\newcommand{\msf}{\mathsf}

\newcommand{\al}{\alpha}
\renewcommand{\b}{\beta}
\newcommand{\g}{\gamma}
\renewcommand{\d}{\delta}
\newcommand{\e}{\varepsilon}
\newcommand{\kp}{\kappa}
\newcommand{\lam}{\lambda}
\newcommand{\Lam}{\Lambda}
\newcommand{\om}{\omega}
\newcommand{\s}{\sigma}
\newcommand{\Th}{\Theta}
\let\oldchi\chi
\renewcommand{\chi}{\raisebox{\depth}{$\oldchi$}}
 \let\th =\theta

\newcommand{\cA}{{\mathcal A}}
\newcommand{\cB}{{\mathcal B}}
\newcommand{\cD}{{\mathcal D}}
\newcommand{\cE}{{\mathcal E}}
\newcommand{\cF}{{\mathcal F}}
\newcommand{\cI}{{\mathcal I}}
\newcommand{\cbI}{\vec{\mathcal I}}
\newcommand{\cK}{{\mathcal K}}
\newcommand{\cL}{{\mathcal L}}
\newcommand{\cM}{{\mathcal M}}
\newcommand{\cN}{{\mathcal N}}
\newcommand{\cP}{{\mathcal P}}
\newcommand{\cQ}{{\mathcal Q}}
\newcommand{\cT}{{\mathcal T}}
\newcommand{\cV}{{\mathcal V}}
\newcommand{\cX}{{\mathcal X}}
\newcommand{\cY}{{\mathcal Y}}
\newcommand{\cZ}{{\mathcal Z}}

\newcommand{\bC}{\bar C}

\newcommand{\UU}{\mathbf{U}}
\newcommand{\WW}{\mathbf{W}}
\newcommand{\ee}{\mathbf{e}}

\newcommand{\kka}{ {k_1} }
\newcommand{\kko}{ {\mathsf{k}_a} }
\newcommand{\kki}{\mathsf{k_1}}
\newcommand{\kkl}{\mathsf{k_L}}
\newcommand{\kk}{\mathsf{k}}
\renewcommand{\sc}{\mathsf{C}}

\newcommand{\bCg}{\bC _\g}
\newcommand{\bCN}{\bC_\cN}
\renewcommand{\div}{\operatorname{div}}
\newcommand{\Lmic}{\operatorname{\cL_\msf{mic}}}
\newcommand{\Lalg}{\operatorname{\cL_\msf{alg}}}
\renewcommand{\Re}{\operatorname{Re}}

\newcommand{\hF}{\widehat F}
\newcommand{\tF}{\td F}
\newcommand{\tFM}{F_\msf M}
\newcommand{\tFm}{F_\msf m}

\newcommand{\tFmn}{F_{\msf m, n}}
\newcommand{\Falgn}{F_{\msf{alg}, n}}
\newcommand{\Fexpn}{F _{\text{\upshape \normalfont exp}, n} }

\newcommand{\tFmin}{F_{\msf m, \init}}
\newcommand{\tFMin}{F_{\msf M, \init}}
\newcommand{\Falgin}{F_{\msf{alg}, \init}}

\newcommand{\brho}{{\bar \rho}}
\newcommand{\bu}{{\bar \UU}}
\newcommand{\bth}{{\bar \Th}}
\newcommand{\bc}{{\bar{\mathsf C}}}
\newcommand{\bB}{{\bar B}}
\newcommand{\bP}{{\bar P}}

\newcommand{\cs}{{\bc _s}}
\newcommand{\rhos}{{\brho _s}}
\newcommand{\ths}{{\bth _s}}
\newcommand{\ps}{{\bP _s}}

\newcommand{\cMM}{\cM _1}
\newcommand{\bcf}{\bar c_f}
\newcommand{\bcx}{\bar c_x}
\newcommand{\bcv}{\bar c_v}

\newcommand{\trho}{\td \rho}
\newcommand{\tu}{\td{\UU}}
\newcommand{\tb}{\td B}
\newcommand{\tp}{\td P}
\newcommand{\tw}{\widetilde \WW}

\newcommand{\RM}{\cR_\cM}
\newcommand{\Rrho}{\cR_{\rho}}
\newcommand{\Rc}{\cR_{\sc}}
\newcommand{\Ru}{\cR_{\UU}}
\newcommand{\Rp}{\cR_P}

\newcommand{\dcm}{d _\cM}
\newcommand{\dc}{d _{\sc}}
\newcommand{\tdcm}{\td d _{\cM}}

\newcommand{\es}{\e_s}
\newcommand{\rs}{{R_s}}

\newcommand{\etab}{{\bar \eta}}
\newcommand{\etau}{{\underline{\eta}}}
\newcommand{\lame}{\lam_{\etau}}
\DeclareMathOperator{\supp}{supp}

\newcommand{\cLM}{\cL _\cM}
\newcommand{\cLE}{\cL_\msf E}
\newcommand{\cLU}{\cL_\UU}
\newcommand{\cLP}{\cL_P}
\newcommand{\cLB}{\cL_B}
\newcommand{\cLEs}{\cL_{\msf E, s}}
\newcommand{\cLUs}{\cL_{\UU, s}}
\newcommand{\cLPs}{\cL_{P, s}}
\newcommand{\cLBs}{\cL_{B, s}}

\newcommand{\cPm}{\cP_\msf m}
\newcommand{\cPM}{\cP_\msf M}
\newcommand{\cFE}{\cF_\msf E}
\newcommand{\cFM}{\cF_\msf M}

\newcommand{\NMM}{{\cN, \msf{MM}}}
\newcommand{\NMm}{{\cN, \msf{Mm}}}
\newcommand{\NmM}{{\cN, \msf{mM}}}
\newcommand{\Nmm}{{\cN, \msf{mm}}}

\newcommand{\pis}{\Pi_\msf s}
\newcommand{\piu}{\Pi_\msf u}

\newcommand{\cXe}{\cX_\eta}
\newcommand{\cXb}{\cX_\etab}
\newcommand{\cXu}{\cX_\etau}

\newcommand{\cYe}{\cY_\eta}

\newcommand{\cYb}{\cY_{\etab}}
\newcommand{\cYu}{\cY_{\etau}}
\newcommand{\cYel}{\cY_{\eta,\ell}}

\newcommand{\cEe}{\cE_\eta}
\newcommand{\cEb}{\cE_{\etab}}
\newcommand{\cEu}{\cE_{\etau}}
\newcommand{\cEel}{\cE_{\eta,\ell}}
\newcommand{\cEbl}{\cE_{\etab,\ell}}
\newcommand{\cEul}{\cE_{\etau,\ell}}
\newcommand{\cELe}{\cE_{\Lam,\eta}}

\newcommand{\cELu}{\cE_{\Lam,\etau}}
\newcommand{\cELel}{\cE_{\Lam,\eta,\ell}}
\newcommand{\cELbl}{\cE_{\Lam,\etab,\ell}}
\newcommand{\cELul}{\cE_{\Lam,\etau,\ell}}

\newcommand{\cAe}{\cA_\eta}
\newcommand{\cAb}{\cA_{\etab}}
\newcommand{\cAu}{\cA_{\etau}}
\newcommand{\cAel}{\cA_{\eta,\ell}}
\newcommand{\cAbl}{\cA_{\etab,\ell}}
\newcommand{\cAul}{\cA_{\etau,\ell}}
\newcommand{\cALel}{\cA_{\Lam,\eta,\ell}}
\newcommand{\cALbl}{\cA_{\Lam,\etab,\ell}}
\newcommand{\cALul}{\cA_{\Lam,\etau,\ell}}

\newcommand{\cEAbl}{(\cE \times \cA)_{\etab,\ell}}
\newcommand{\cEALbl}{(\cE \times \cA)_{\Lam,\etab,\ell}}

\newcommand{\cYLe}{\cY_{\Lam, \eta}}

\newcommand{\cYLb}{\cY_{\Lam, \etab}}
\newcommand{\cYLu}{\cY_{\Lam, \etau}}
\newcommand{\cYLel}{\cY_{\Lam, \eta, \ell}}

\newcommand{\cYLul}{\cY_{\Lam, \etau, \ell}}

\newcommand{\Fexp}[1][]{F _{\text{\upshape \normalfont exp}#1}}
\newcommand{\Falg}[1][]{F _{\text{\upshape \normalfont alg}#1}}
\newcommand{\Qalg}{\cQ _{\text{\upshape \normalfont alg}}}

\def \Fea { F_\mw{ea} }
\def \Gea { G_\mw{ea}}

\newcommand{\Gexp}[1][]{G _{\text{\upshape \normalfont exp}#1}}
\newcommand{\Galg}[1][]{G _{\text{\upshape \normalfont alg}#1}}

\newcommand{\Hexp}{H _{\text{\upshape \normalfont exp}}}
\newcommand{\Halg}{H _{\text{\upshape \normalfont alg}}}

\newcommand{\FexpD}{F _{\mw{ exp}, \D} }
\newcommand{\FalgD}{F _{\mw{ alg}, \D } }

\newcommand{\GexpD}{G _{\mw{ exp}, \D} }
\newcommand{\GalgD}{G _{\mw{ alg}, \D } }

\newcommand{\tFexp}{F _{\text{\upshape \normalfont exp}}}
\newcommand{\tFalg}{\tF _{\text{\upshape \normalfont alg}}}
\newcommand{\hFexp}{\widehat F _{\text{\upshape \normalfont exp}}}
\newcommand{\hFalg}{\widehat F _{\text{\upshape \normalfont alg}}}

\newcommand{\st}{\msf s}
\newcommand{\un}{\msf u}
\newcommand{\BL}{\mathbb L}
\newcommand{\BK}{\mathbb K}
\newcommand{\BB}{\mathbb B}

\newcommand{\LL}{L ^2}
\newcommand{\Hs}{H^{\f\nu2}}
\newcommand{\Hnu}{H^{\f\nu2}}
\newcommand{\Hsd}{\dot H^{\f\nu2}}

\newcommand{\LLl}{\LL _\ell}
\newcommand{\Hsl}{\Hs _\ell}
\newcommand{\Hsdl}{\Hsd _\ell}

\newcommand{\LLg}{\LL _\g}
\newcommand{\Hsg}{\Hs _\g}
\newcommand{\Hsdg}{\Hsd _\g}

\newcommand{\LLgn}{\LL _{\g + \nu}}
\newcommand{\Hsgn}{\Hs _{\g + \nu}}
\newcommand{\Hsdgn}{\Hsd _{\g + \nu}}

\newcommand{\LLgl}{\LL _{\g + \ell}}

\newcommand{\Hsdgl}{\Hsd _{\g + \ell}}

\newcommand{\la}{\langle}
\newcommand{\ra}{\rangle}
\newcommand{\pth}[1]{\left( #1 \right)}
\newcommand{\pthf}[2]{\left( \frac{#1}{#2} \right)}
\newcommand{\bkt}[1]{\left[ #1 \right]}

\DeclarePairedDelimiter{\ang}{\langle}{\rangle}
\DeclarePairedDelimiter{\abs}{\lvert}{\rvert}
\DeclarePairedDelimiter{\norm}{\lVert}{\rVert}
\DeclarePairedDelimiter{\triple}{\vert\kern-0.25ex\vert\kern-0.25ex\vert}{\vert\kern-0.25ex\vert\kern-0.25ex\vert}

\newcommand{\pa}{\partial}
\newcommand{\na}{\nabla}
\newcommand{\f}[2]{\frac{#1}{#2}}
\newcommand{\ff}[2]{{{#1}/{#2}}}

\newcommand{\R}{\mathbb{R}}
\newcommand{\expo}[1]{\operatorname{e}^{#1}}
\newcommand{\expn}[1]{\exp\left(#1\right)}
\newcommand{\one}{\mathbf{1}}
\newcommand{\les}{\lesssim}
\newcommand{\gtr}{\gtrsim}
\newcommand{\Id}{\operatorname{Id}}
\newcommand*{\upd}{\mathop{\kern0pt\text{\upshape d}}\!{}}
\renewcommand{\stackrel}[2]{\substack{#1\\#2}}
\DeclareMathOperator*{\RHSoperator}{RHS}
\newcommand{\RHS}[1]{\RHSoperator _{\eqref{#1}}}

\newcommand{\cVe}{\cV_\eta}
\newcommand{\cVb}{\cV_\etab}
\newcommand{\cVu}{\cV_\etau}

\def \yy {{\mathbf y}}

\def\aa{{\mathbf a}}
\def\bb{{\mathbf b}}

\def \cBla {\bar C_{ \cB, \lla}}
\def \lla{ \msf{\ell}_a}

\newcommand{\cEAbn}{(\cE \times \cA)_{\etab,n}}
\newcommand{\cEAbla}{(\cE \times \cA)_{\etab,\ell, \aaa}}
\let \msr = \mathscr

\def \qqq {\mathsf{q}}
\def \aaa { \mathbf{a}}
\def\cJ{{\mathcal J}}

\let \mb = \mathbb

\def \sLam {\sigma_\Lam}
\def \bbJ {\boldsymbol J}
\let\ze=\zeta

\def \TTs {\mathscr{T}}
\def \ggg {\mathsf{g}}
\def\cO{{\mathcal O}}
\def \bF {\mathbf F}

\newcommand{\sgn}{\mathrm{sgn}}
\let  \rsa =\rightsquigarrow
\newcommand{\C}{\mathbb{C}}
\let \mw = \mathrm
\def \cXC{ \cX_{\C, \etau} }
\def \lamu {\lam_{\mathsf{u}}}
\def \lams {\lam_{\mathsf{s}}}
\def \cXX {\cXu}
\def\cR{{\mathcal R}}
\def \xeta {\etau}

\let \mf = \mathsf
\let \udb = \underbrace
\let \ups = \zeta
\def \clam {\bar C_{\cB}}

\def \mass {  \varrho}
\def \ssa {\sigma_1}

\newcommand{\cQnon}[1][]{\cQ_{\text{\upshape \normalfont alg}#1}}
\newcommand{\cLnon}[1][]{\cL_{G#1}}

\let\wh=\widehat

\newcommand{\tFMa}{F_{\msf M,1}}
\newcommand{\tFMb}{F_{\msf M,2}}
\newcommand{\hw}{\widehat{\WW}}
\newcommand{\iin}{\msf{in}}
\newcommand{\init}{\msf{in}}
\newcommand{\mome}{\msf m}
\newcommand{\eee}{\msf e}

\newcommand{\beq}{\begin{equation}}
\newcommand{\eeq}{\end{equation}}
\newcommand{\bseq}{\begin{subequations}}
\newcommand{\eseq}{\end{subequations}}
\newcommand{\bal}{\begin{aligned}}
\newcommand{\eal}{\end{aligned}}
\newcommand{\bit}{\begin{itemize}}
\newcommand{\eit}{\end{itemize}}
\newcommand{\bga}{\begin{gathered}}
\newcommand{\ega}{\end{gathered}}
\newcommand{\ben}{\begin{eqnarray}}
\newcommand{\een}{\end{eqnarray}}
\newcommand{\beno}{\begin{eqnarray*}}
\newcommand{\eeno}{\end{eqnarray*}}

\let\Om = \Omega
\def\teq {:=}

\def\Znonneg{\mathbb Z_{\geq 0}}
\def\vc{{\mathring{V}}}
\def\wc{{\mathring{W}}}
\def\gc{{\mathring{g}}}
\def\fc{{\mathring{f}}}
\def\hc{{\mathring{h}}}

\def\vp{\varphi}
\let\B = \Big
\let\tf = \tfrac
\def\vpi {\varpi}
\let\D = \Delta

\newtheorem{theorem}{Theorem}[section]
\newtheorem{proposition}[theorem]{Proposition}
\newtheorem{prop}[theorem]{Proposition}
\newtheorem{lemma}[theorem]{Lemma}
\newtheorem{cor}[theorem]{Corollary}
\theoremstyle{definition}
\newtheorem{definition}[theorem]{Definition}

\newtheorem{remark}[theorem]{Remark}

\newcommand{\Ss}{{\mathbb{S}}}

\newcommand{\nn}{\nonumber}
\newcommand{\del}{\partial}

\newcommand{\vint}[1]{\left\la#1\right\ra}
\newcommand{\vpran}[1]{\left(#1\right)}

\newcommand{\ds}{\upd s}
\newcommand{\dv}{\upd v}

\newcommand{\dw}{\upd w}

\newcommand{\dsigma}{\upd \s}

\newcommand{\dV}{\upd V}
\newcommand{\dW}{\upd W}
\newcommand{\dX}{\upd X}
\newcommand{\dZ}{\upd Z}
\newcommand{\dwc}{\upd \wc}
\newcommand{\dvc}{\upd \vc}

\newcommand{\dds}{\f{\upd}{\ds}}

\title{Finite-time singularities in the non-cutoff Boltzmann equation with very hard potentials}

\author[J. Chen]{Jiajie Chen}
\address{Department of Mathematics, University of Chicago}
\email{jiajiechen@uchicago.edu}

\author[M. P. Gualdani]{Maria Pia Gualdani}
\address{Department of Mathematics, The University of Texas at Austin}
\email{gualdani@math.utexas.edu}

\author[S. Ji]{Sehyun Ji}
\address{Department of Mathematics, University of California, Los Angeles}
\email{jise0624@g.ucla.edu}

\author[W. Sun]{Weiran Sun}
\address{Department of Mathematics, Simon Fraser University}
\email{weiran\_sun@sfu.ca}

\author[J. Yang]{Jincheng Yang}
\address{Department of Applied Mathematics and Statistics, Johns Hopkins University}
\email{jincheng@jhu.edu}

\date{\today}

\begin{document}

\begin{abstract}
We consider the inhomogeneous non-cutoff Boltzmann equation with $\gamma \in (\sqrt{3},2]$, $\nu \in (0, 2)$ and construct smooth, strictly positive initial data that develop a finite-time asymptotically self-similar singularity. The $C^\alpha$-norm of the distribution function blows up for every $\alpha>0$, and the associated hydrodynamic fields develop an imploding singularity. We introduce a systematic splitting method to decompose the equation and perturbation around the local Maxwellian with large temperature variation to overcome a key cubic-velocity difficulty arising from the transport term. We also develop velocity-weighted collision coercivity estimates and trilinear estimates to control velocity-moment losses. With these methods, we prove finite-codimensional stability in self-similar variables of the local Maxwellian associated with a smooth imploding profile of the compressible Euler equations. The stability class includes $C^k$ perturbations with polynomial decay in velocity and $C^\infty$ perturbations with Gaussian decay in velocity.
\end{abstract}

\maketitle
\tableofcontents

\section{Introduction}

We consider the three-dimensional inhomogeneous non-cutoff Boltzmann equation
\begin{align}
    \label{eqn: Boltzmann}
    \pa _t f + v \cdot \na _x f = \f1{\e _0}\cQ (f, f),
\end{align}
where $f(t, x, v)$ is the particle distribution function with $x \in \R ^3$, $v \in \R ^3, t \geq 0$, and $\e_0 > 0$ denotes the physical Knudsen number. 
The Boltzmann collision operator $\cQ$ is defined as \footnote{For simplicity of notation, we omit the $(t, x)$-dependence of $f$ in~\eqref{eqn: collision}.}
\bseq \label{eqn: collision}
\begin{align}
    \cQ (f, g) = \int_{\R ^3} \int_{\mathbb{S}^2} B(|v - w|, \cos \theta) (f(w') g(v') - f(w) g(v)) \dsigma \dw,
\end{align}
where the post-collision velocities $v', w'$ are given by
\begin{align*}
    v' = \f{v + w}{2} + \f{|v - w|}{2} \s, \quad w' = \f{v + w}{2} - \f{|v - w|}{2} \s.
\end{align*}
$\s \in \mathbb{S}^2$ is the unit vector on the sphere, and we define the deflection angle $\theta \in [0, \pi]$ by $\cos \theta = \frac{v - w}{|v - w|} \cdot \s$. The collision kernel $B$ is given by
\begin{align}
    \label{def: B}
    B(|v - w|, \cos \theta) &= \Phi (|v - w|) b(\cos \theta), & \Phi (|v - w|)  &= |v - w|^\g, & b(\cos \theta) &\asymp \abs*{\sin \pthf\theta2}^{-2 - \nu}.
\end{align}
\eseq 
Due to the symmetry under $\sigma \mapsto -\sigma$, which exchanges $v' \leftrightarrow w'$, the collision terms $\cQ(f, f)$ and $\cQ(g, f)+\cQ(f, g)$ depend only on the value of $b(\cos \theta)+b(\cos (\pi-\theta))$. Therefore, it is both useful and common in the literature to assume  that $b(\cos\theta)$ vanishes for $\pi/2<\theta\le \pi $. While (\ref{def: B}) is defined for any $\nu \in [0, 2)$ and  $\g > -3$, in the current work we restrict to the range $\g \in (\sqrt3, 2]$ and $\nu \in (0, 2)$.

Our work is inspired by the work of Bedrossian, Chen, Gualdani, Ji, Vicol and Yang 
\cite{BCGJVY26}, who established finite time singularities 
in the inhomogeneous Landau equation with very hard potential 
$\gamma \in ( \sqrt 3, 2]$  from smooth and strictly positive  initial data,
In \cite{BCGJVY26}, the $C^{\al}$-norm of the solution blows up for every $\al > 0$, 
the solution converges to a local Maxwellian in self-similar variable, and 
the associated hydrodynamic fields develop a smooth Euler implosion.
In this work, we consider the inhomogeneous non-cutoff Boltzmann equation for $\gamma \in (\sqrt{3}, 2]$,  and construct smooth, strictly positive initial data that develop a finite time singularity.  See Section \ref{sec:review_LWP} below for more discussion on the well-posedness problem for these equations.

As in \cite{BCGJVY26}, we construct singular solution for the Boltzmann equation that is \emph{asymptotically hydrodynamic} in self-similar variables. \emph{Informally}, the leading-order behavior of the distribution near the blowup looks like 
\begin{align}
\label{eqn: leading-order-at-blowup}
f(t,x,v) \sim \mathcal{M}_{\bar{\rho},\bu,\bar{\Theta}}\left( \frac{x}{(1-t)^{1/r}}, (1-t)^{1 - 1/r} v \right), 
\end{align}
where $\mathcal{M}_{\bar{\rho}, \bu,\bar{\Theta}}$ defined in \eqref{def: Maxwellian} denotes the local Maxwellian with the hydrodynamic fields given by the self-similar imploding profile, 
and $(\bar \rho, \bu, \bar \Theta)$ denotes the profiles 
of the density, velocity, and temperature. 

\subsection{Main result} We define the mass $\varrho$, momentum $\mome$, and energy density $\eee$ associated to $f$ by
\beq\label{eq:density}
 (\mass, \mome, \eee )(t,x)  := \int f(t, x ,v)( 1 , v , |v|^2 ) \dv .
\eeq
The main result of this manuscript is collected in the following theorem:

\begin{theorem}
\label{thm:blowup}

Fix $\g \in (\sqrt{3}, 2]$ and $\nu \in (0, 2)$ in
\eqref{eqn: collision}. Let $(\bar \rho, \bar \UU, \bar \Th, r)$
denote the imploding profile for the three-dimensional compressible
Euler equations constructed in \cite{shao2025blow}, with blow-up
speed $r > (\gamma+3)/(\gamma+2)$.

There exists $\e_*>0$ sufficiently small such that, for every
Knudsen number $0<\e_0 \leq \e_*$, there exist strictly positive
initial data $f_{\iin} \in C^\infty$ satisfying the Gaussian decay
\[
    f_{\iin}(x,v) \leq c \exp(-C|v|^2),
\]
with mass density uniformly bounded above and away from zero,
\[
    0<c_1 \leq \mass_{\iin}(x) \leq c_2,
\]
for some constants $c_1,c_2>0$, and
{uniformly bounded momentum $\mome_{\iin}(x)$ and energy
$\eee_{\iin}(x)$ 
\footnote{
 The energy density $\eee_{\iin}(x)$ is uniformly bounded below by a positive constant, 
 }
, with $\mome_{\iin}(x) \to 0$ as $|x|\to\infty$},
such that the corresponding solution $f$ to \eqref{eqn: Boltzmann}
remains strictly positive and $C^\infty$-smooth on $[0,1)$,
satisfies the Gaussian lower bound
\[
    f(t,x,v) \geq c \expo{-C_1(t)} \exp(-C_2(t)|v|^2)
    \qquad \text{for all } t\in[0,1),
\]
and develops a finite-time singularity at $T=1$ in the following sense:

\begin{enumerate}[\upshape (a)]
\item 
Regularity: as $t \to 1^-$, the $C ^{\al}$-norm of $f(t, \cdot, v = 0)$ blows up for any $\al > 0$, 
while  %
$\| f(t) \|_{L^{\infty}_{x,v}}$ remains uniformly bounded. Moreover, for any $v$, the spatial gradient $\na_x f $ blows up at $(0, v)$ in the following sense: 
$ \sup_{ |x| \leq (1-t)^{1/r}} |\na_x f(t, x, v)| \to \infty$ as  $ t \to 1^-$. 
Furthermore, the solution remains smooth away from $x=0$: for any $x \neq 0$, $v \in \R^3$, and multi-indices $\al, \b$ with $|\al| + |\b| \leq 16$,\footnote{
Given any $\msf{n} \geq 0$, we can construct a blowup solution $f$ that satisfies all the properties in Theorem \ref{thm:blowup}
and estimate \eqref{eq:smooth_away_0:1} with $|\al| + |\b| \leq \msf{n}$. 
One only needs to modify $\kk$ in \eqref{def:kk} with $\kk \geq 2 d + \msf{n}$ in the proof. In \eqref{eq:smooth_away_0:1}, we fix $\msf{n}=16$. 
} we have
\beq\label{eq:smooth_away_0:1}
\sup_{t \in [0, 1)}|\pa_x^\al \pa_v^\b f(t, x, v )| \leq C(\e_0, x, v) < \infty .
\eeq

\item Hydrodynamic limit in self-similar variables: in self-similar variables, %
$f$ converges to the local Maxwellian associated with the Euler profile :
\beq\label{eq:blow_asym:micro}
    \lim_{t \to 1^-}  f(t, (1-t)^{ \f{1}{r} } X, (1-t)^{ -\f{r-1}{r} } V)
  = \cM_{\bar \rho, \bar \UU, \bar \Th}(X,V), 
\eeq
for any fixed $X, V \in \R^3$, where $\cM_{\bar \rho, \bar \UU, \bar \Th}(X, V)
=\bar \rho( X) \f{1}{(2 \pi \bar \Th( X))^{3/2}} \exp\left(-\f{|V - \bar \UU( X)|^2}{2 \bar \Th( X)} \right)$.

\item Implosion in hydrodynamic fields: as $t \to 1^-$, the hydrodynamic fields $\varrho, \eee$ \eqref{eq:density}  blow up at $x =0$, and the momentum blows up in the sense that  $\sup_{|x| \leq (1-t)^{1/r}} | \mome( t, x ) | 
\to \infty$. The blowup is asymptotically self-similar in the sense that
 \begin{subequations}\label{eq:blow_asym:macro}
\begin{align} 
 \lim_{t \to 1^-}   (1-t)^{ \f{3(r-1)}{r} } \mass ( t, (1-t)^{ \f{1}{r} } X) & =  \bar \rho (X),   \\
 \lim_{t \to 1^-}   (1-t)^{  \f{4(r-1)}{r} } \mome( t, (1-t)^{ \f{1}{r} } X)   & = (\bar \rho \bu) (X),  \\
 \lim_{t \to 1^-}   (1-t)^{  \f{5(r-1)}{r} } \eee ( t, (1-t)^{ \f{1}{r}  } X)  & = (  3 \bar \rho  \bar \Th    +  \bar \rho  |\bu|^2 )(X) ,
\end{align}
 \end{subequations}
for any fixed $X \in \R^3$, where $r > 1$.
\end{enumerate}

\end{theorem}

 We list a few remarks on  Theorem \ref{thm:blowup}.

\begin{remark}[Set of initial data]\label{rem:initial:data:set}

To simplify the analysis, we consider solutions with radial symmetry: $f(t,Q x , Q v) = f(t,x, v)$ for any orthogonal matrix $Q \in SO(3)$, which is preserved by equation \eqref{eqn: Boltzmann}. 
The associated hydrodynamic fields $(\mass, \mome, \eee)$ \eqref{eq:density} are radially symmetric in $x$. Within the radially symmetric class, as to be explained in Remark~\ref{rem:data}, the initial data can be decomposed into $F_{\iin} = \cM + \cs^{-3/2} \Falg  + \cMM^{1/2} ( \cFM (\tw) + \tFm)$, where $\cM, \cMM$ are the modified local Maxwellians defined in \eqref{def: Maxwellian}, \eqref{def: Maxwellian-1}, $\cFM(\tw)$ is a perturbation associated with the hydrodynamic fields $\tw$ (similar to $\mass, \mome, \eee$ \eqref{eq:density}), $\tFm$ is the micro-perturbation with exponential decay rate, and $\Falg$ is a perturbation with algebraic decay rate in the velocity variable. There exists  open sets $X_2, X_3$ (a ball in a weighted Sobolev space) and a finite codimension set $X_1$ such that the positive initial data in Theorem~\ref{thm:blowup} may be taken such that $ \tw  \in X_1$ and $ \tFm \in X_2, \Falg \in X_3$. We can localize the unstable directions of the blowup profile to ensure that the initial mass density $\mass_{\iin}$ admits a uniform positive lower bound.

\end{remark}

\begin{remark}[Decay rate of initial data]

For any $k>0$, by adjusting the algebraic-decaying component $\Falg$ of the perturbation, we can construct $C^{\infty}$ initial data $f_{\init} > 0$ with an algebraic decay rate in $v$, such as
\[
 \ang v^{-m} \ang x^{-\ell_2} \les  f_{\init}(x, v) \les \ang v^{-m} \, ,
\]
for some $m> 0, \ell_2>0$, which leads to finite time blowup. See \eqref{eq:Falg_poly}. 
However, our local-well posedness result (see Theorem \ref{thm:LWP} and Proposition \ref{prop:LWP_Boltzmann}) only propagates finite regularity 
of the solution in some weighted $H^{\al(m)}$ space with $\al(m)$ growing linearly in $m$,
Thus, to construct a blowup solution which remains $C^{\infty}$-smooth prior to the blowup time,  we require that $f_{\init}(x, v)$ has a decay rate in $v$ faster than any polynomial: 
 $f_{\init}(x, v) \les_m \ang v^{-m}, \forall \, m \geq 0$. 
 This includes initial data with exponential, but not necessarily Gaussian,  decay in $v$: $ \exp(-C_1(v)) \les_x f_{\init}(x,v) \les_x \exp(-C_2 |v|)$. See also Remark \ref{rem:LWP_Cinfty}.
\end{remark}

\begin{remark}[Tail fattening and limiting solution]\label{rem:tail}

Let $\mu( \cdot)$ be the Gaussian defined in \eqref{def: Gaussian}. For fixed $x \neq 0$ 
with $|x| \leq R$ for some $R>0$ and $v \in \R^3$, in the proof of Theorem \ref{thm:blowup} in Section \ref{sec:non_stab}, we establish that the blowup solution $f$ is close to $\mu(\mr{v})$ in the following sense:
\beq\label{eq:limit_solu}
\bal 
\limsup_{t \to 1^-} |   f(t, x, v) - \mu( \mr{v} )| & \les  \e_0^{\ssa} \ang {\mr{v}}^{-\ell},
\quad  \mr{v} = c_1 v |x|^{r-1} -c_2 \f{x}{|x|} , \quad \ssa = 10^{-4}, \quad \ell \geq 10. 
\eal 
\eeq
for some constant $c_1, c_2$.   See \eqref{eq:solu_lim:t1:pf}, Here, $ \mr{v}$ is defined in \eqref{def:small_vring}. At $x=0$,  in the proof of Theorem \ref{thm:blowup} in Section \ref{sec:non_stab}, we establish 
\beq\label{eq:solu_lim:0}
  \limsup_{ t \to 1^-} \bigl|f(t, 0, v) -\mu(0) \bigr| \les \e_0 ^{\ssa} , \qquad \forall v \in \R ^3. 
\eeq
Here $\e _0 ^{\ssa} \ll 1$ when $\e _0$ is small. Since the initial data satisfies $f(0,x,v) \les \exp(-C|v|^2)$ uniformly in $x$, the solution $f$ develop a fat tail at $x=0$ as $t\to 1^-$. 
\end{remark}

We prove Theorem \ref{thm:blowup} by exploiting the connection between the Boltzmann equation and the 
imploding singularities in compressible Euler equations. 
Building on the framework \cite{BCGJVY26}, we prove finite co-dimension stability 
of the local Maxwellian $\cM$ by establishing \emph{full stability} of the micro-perturbation and \emph{finite co-dimension stability} of the macro-perturbation. %
For very hard potentials $\gamma>1$, a fundamental new difficulty in the Boltzmann analysis is the cubic velocity term outlined below.

\begin{remark}[A key difficulty of cubic-velocity term]\label{rem:cubic}
Since the local Maxwellian $\cM$ is not spatially homogeneous, it is well-known \cite{caflisch1980fluid,guo2010acoustic} that the commutator between the transport term $ v \cdot \na_x$ and $\cM^{1/2}$  
leads to a unbounded cubic-velocity term. In the 
equations of the normalized perturbation 
$\cMM^{-1/2} \hF$ (see \eqref{def: F}), this term takes the form 
\[
 I = \cMM^{-1/2} ( \pa_s + V \cdot \na_X) \cMM^{1/2} \cdot (   \cMM^{-1/2} \hF) , 
\]
which satisfies estimates  $ |I| \les \ang \vc ^3 \cdot |\cMM^{-1/2} \hF|$ that cannot be bounded by the energy of 
$\cMM^{-1/2} \hF$. Here, $\vc$ is the 
normalized velocity \eqref{def: vc} and $\cMM$ is the $L^1$-normalized local 
Maxwellian \eqref{def: Maxwellian-1}. For the cutoff Boltzmann equation near a local Maxwellian whose temperature profile is close to a constant, Guo, Jang, and Jiang \cite{guo2010acoustic} developed a coupled $L^\infty$--$L^2$ argument to overcome a similar difficulty caused by a cubic velocity term. 
\footnote{
The $L^{\infty}-L^2$ argument \cite{guo2009local, guo2010acoustic}  also applies to the setting with moderate temperature variation,
where the temperature in the Euler equation $\theta(t, x)$ satisfies :  $ M \leq \theta(t, x) \leq 2 M$ uniformly 
in $t\in [0, T], x \in \R^3$ for some $M>0$. 
}
Such an argument is not applicable 
to our setting, where the temperature profile 
has \emph{unbounded} variation close to the blowup time.
See \eqref{def: rhos-ths-ps}. 
This difficulty  was not present in the proof of implosion for Landau equation with very hard potential proven in \cite{BCGJVY26}; in that case, the collision coercivity estimates gain 
$\ang \vc^{\g+2}$-velocity moments and $\g + 2>3$ when $\g>\sqrt{3}>1$. 
For Boltzmann with $\g > \sqrt{3}, \nu \in (0, 2)$, the gained 
velocity moments becomes $\ang \vc^{\g+ \nu}$, which 
is insufficient to control the cubic term $\ang \vc^3$ when $\gamma + \nu < 3$.

One of the main contributions of this work, which solves the aforementioned problem on the cubic term,  is the formulation of a systematic splitting method. This splitting overcomes the cubic-velocity difficulty with a large variance of temperature. We decompose the total perturbation into a macro-perturbation $\tFM$, a micro-perturbation $\tFm$ with a Gaussian decay in $\vc$, and a perturbation $\Falg$ with an algebraic decay in $\vc$, and decompose the Boltzmann equation accordingly. 
We carefully split the linear collision operator for coercivity,  
 distribute the cubic-velocity term into different equations, and prove faster temporal exponential decay estimates for $\Falg$. We refer to Section \ref{sec:decomp} for more 
 detailed discussion of the decomposition. 
\end{remark}

Very recently, Jiang, Shao, Wei, Zhang, and Zhou \cite{jiang2026blow} established a closely related blowup result, proving finite-time singularity in the cutoff Boltzmann equation with very hard potentials $\gamma\in(\sqrt{3},2]$ from smooth positive initial data. Their work and ours were carried out independently. 
Both works establish singularity formation for the Boltzmann equation in the
regime $\gamma\in(\sqrt{3},2]$. Both works use the smooth imploding profile for
the isentropic Euler equations constructed by Shao, Wang, Wei, and
Zhang~\cite{shao2025blow} and rely on the linear stability estimates for
isentropic Euler profiles under non-isentropic perturbations established
in~\cite{BCGJVY26}, an earlier work involving several of the present authors.

There are several key differences. We consider the non-cutoff Boltzmann equation, whereas \cite{jiang2026blow} considers the cutoff equation. 
Moreover, the two works develop different estimates for the micro-perturbation, particularly the 
methods to overcome the cubic velocity difficulty. In \cite{jiang2026blow}, the authors construct a new velocity weight that is Gaussian on a ball and has a polynomial tail of fixed order, and establish new coercivity and bilinear estimates adapted to this weight. Our approach instead develops a systematic splitting method to overcome the cubic velocity difficulty; see Remark \ref{rem:cubic} and Section \ref{sec:setup} for details.

 The cutoff case is formally analogous to taking $\nu=0$ in our setting. The non-cutoff setting with $\nu\in(0,2)$ introduces significant difficulties:
(a) the linearized collision estimates involve an anisotropic norm whose upper and lower bounds in Sobolev spaces differ by a velocity weight of order $\ang \vc^{\nu}$ (see \eqref{convert:Triple-L2});
(b) in polynomially weighted spaces, the linearized collision estimates do not gain a velocity-weight of order $\ang \vc^{\nu}$ (see Lemma \ref{lem:B-bound-J1-ast}); and
(c) general trilinear estimates in polynomially weighted spaces incur a loss of velocity weight of order $\ang \vc^{\nu}$ (see \eqref{eqn: tonon-est2} and Lemma \ref{lem:Tonon-strong}).
We overcome these difficulties through carefully designed velocity-weighted estimates. 
 We refer to Section \ref{sec:idea} for the ideas and steps of the proof of Theorem \ref{thm:blowup}. The condition $\nu>0$ is used primarily through velocity-weighted interpolation to control commutator terms arising in the weighted collision estimates. These commutator terms are lower order in terms of regularity. We leave the extension of our framework to the cutoff setting for future work.

\subsection{Related work}
We review related work on well-posedness results for the Boltzmann equation, 
stability of global Maxwellian, smooth implosion in compressible Euler equations, and hydrodynamic limits.

\subsubsection{Well-posedness results for the non-cutoff Boltzmann equation}\label{sec:review_LWP}

The mathematical study of the non-cutoff Boltzmann equations dates back to the pioneering works by Pao \cite{pao1974boltzmann, pao1974boltzmann2}, who carried out the spectral analysis of the linearized Boltzmann operator with the inverse-law potential, and by Ukai \cite{ukai1984localsolutionsgevrey}, who established the local well-posedness of the non-cutoff Boltzmann equation in the Gevrey class. Since around 2000, substantial progress has been made in understanding the analytical structures of the non-cutoff operators and the behaviour of solutions to the non-cutoff equations. In particular, in \cite{ADVW2000}, Alexandre, Desvillettes, Villani, and Wennberg established
the fundamental fractional Sobolev coercivity and the cancellation lemma, which have played a central role in the subsequent development of the non-cutoff theory. Further advances in understanding of the coercivity and spectral properties of the linearized collision operators were made by Mouhot \cite{mouhot2006explicitcoercivityestimates} and Mouhot--Strain \cite{MOUHOT2007515}. 

The global well-posedness for the spatially inhomogeneous equations have been studied for both large and near-equilibrium data. For large data, in \cite{AlexandreVillani2002},  Alexandre and Villani proved the global existence of the renormlized solutions with a defect measure and in \cite{desvillettes2005trendglobalequilibrium},  Desvillettes and Villani established quantitative convergence to a global Maxwellian. In the perturbative regime within the $L^2$-based framework, Gressman and Strain \cite{GressmanStrain2011} and the group of Alexandre, Morimoto, Ukai, Xu, and Yang \cite{ AMUXYhard, AMUXYJFA,  AMUXY2010, AMUXY2011} independently constructed global strong solutions for a broad class of potentials, including both hard and soft potentials. Many important concepts and estimates were introduced in this line of works, which include the anisotropic norm, the triple norm, various trilinear estimates and careful spectral analysis. Solutions built in these works are around the global Maxwellian with exponential decay tails. Later works in \cite{AMSY, HTT20} extended the solution spaces to allow polynomial decays around the glboal Maxwellian. In the present paper, we adapt some of these earlier frameworks to the setting of local Maxwellians. Note that the triple norm plays an analogous role to that of Guo's $\sigma$-norm for the Landau equation \cite{guo2002landau} in obtaining the coercivity estimates. 
More recently, global well-posedness near global Maxwellian under weaker regularity assumptions has been established in the Wiener algebra setting and in weighted $L^\infty$-based space \cite{AMSY2023,DLSS2021,SS2023}.

Next, we briefly review two more important directions related to the present work. The first is the conditional regularity theory initiated in \cite{Silvestre2016} by Silvestre,  where a priori $L^\infty$ estimate was derived by only bounds on hydrodynamic densities for hard and moderately soft potentials. Rather than relying on the conventional coercivity estimate, his method exploited the structure of the collision operator as an integro-differential operator. This program was further developed by Imbert and Silvestre \cite{imbert2022Boltzmannconditional}, who established the conditional regularity estimates for hard and moderately soft potentials. Further developments and relaxations of their results were made by many other authors \cite{FernandezRealRosOtonWeidner2025, HendersonSnelsonTarfulea2020, HendersonSnelsonTarfulea2025}.

The second direction is the well-posedness theory for the spatially homogeneous equations. In \cite{villani1998hsolution}, Villani introduced a class of weak solutions, known as $H$-solutions, and used entropy dissipation to establish their global existence. In \cite{DesvillettesMouhot2009}, Desvillettes and Mouhot established global well-posedness for hard and moderately soft potentials with mild angular singularity. The work of He \cite{He2012} extended the theory to the full range of angular singularity in the case of moderately soft potentials.
Recently, Imbert, Silvestre, and Villani \cite{ImbertSilvestreVillani2026} proved the monotonicity of the Fisher information, building upon the groundbreaking framework introduced by Guillen and Silvestre in \cite{GuillenSilvestreLandau} for the homogeneous Landau equations. As a consequence, they proved the global existence of classical solutions to the spatially homogeneous Boltzmann equations for very soft potentials under suitable assumptions on the initial data.

There have been some efforts to study potential singularity formation in collisional kinetic equations. %
In \cite{andreasson2004blowup}, Andreasson, Calogero, and Illner established finite time blowup for a model of the Boltzmann equation without the loss term in the collision operator. In \cite{chen2023nearly}, 
Chen studied the homogeneous Landau equation with $ \f{1}{\e_0} \cQ (f, f)$ replaced by a modified collision operator $\frac{1}{\e_0} \cQ (f, f) + \div_v( \div_v A[f]) f$. 
For \emph{any} sufficiently small $\e_0>0$,  Chen established nearly self-similar blowup for the model equation with very soft potentials. In \cite{bedrossian2022non}, Bedrossian, Gualdani, and Snelson ruled out Type I self-similar blowups for the Landau 
and Boltzmann equation for any $\gamma \in [-3,-2]$ over a range of possible blowup speeds, assuming at least integrability in velocity on the inner profile (along with certain other structural assumptions).  In \cite{CGN2026}, Caja-L\'{o}pez, Gualdani, and Nota constructed explicit homoenergetic solutions to the Landau equation for $\gamma\in[-3,1]$ whose hydrodynamic quantities blow up, while the distribution function itself remains bounded.

Recently, Golding, Henderson, and Silvestre~\cite{GHS2026} established new pointwise estimates and continuation criteria for the spatially inhomogeneous Landau and Boltzmann equations. 
An important consequence  is that, for kinetic exponent $\gamma \in [-3,-\tfrac{1}{3})$, a compressible Euler singularity cannot be lifted to the kinetic level if the Euler temperature is positive 
in all non-vacuum regions and the Euler solution has finite mass and energy in any ball near the blowup point. 
\footnote{Chen, Shkoller, and Vicol~\cite{chen2026implosion} constructed smooth nonisentropic Euler implosions whose temperature vanishes precisely at the blowup point. This violates the temperature assumption in~\cite{GHS2026}. On the other hand, the associated local Maxwellian is singular at the spatial origin.} Moreover, for $\gamma \in [-3,\sqrt{3})$, the results of~\cite{GHS2026}
rule out obtaining kinetic blowup from the smooth isentropic Euler
implosion profiles constructed
in~\cite{buckmaster2022smooth,merle2022implosion1,shao2025blow}
via the lifting method used in the present work and in~\cite{BCGJVY26}. See also the earlier work of Golding and Henderson~\cite{GH2025} on the
Landau equation with Coulomb interactions.

\subsubsection{Smooth implosion in compressible Euler equations}

Solutions to the compressible Euler equations can develop finite-time singularities through shock formation or implosion. Our blowup construction builds on smooth imploding singularities. 
For shock formation, we refer to \cite[Section 1.2.2]{BCGJVY26} and the references therein.

The study of imploding solutions to the compressible Euler equations dates back to the seminal 1942 work of Guderley~\cite{Gu1942}, who constructed self-similar solutions describing a converging spherical shock wave. At collapse, the pressure and velocity diverge at the origin, while the density remains bounded. A rigorous mathematical construction of Guderley's 
self-similar converging shock was recently obtained by Jang, Liu, and Schrecker~\cite{JangLiuSchrecker2025}. In \cite{jang2025converging}, the authors continued this self-similar solution past implosion as a self-similar diverging shock. In a different direction, Cialdea, Shkoller, and Vicol~\cite{cialdea2025Guderley} proved that Guderley's imploding shock arises dynamically from classical, shock-free initial data. Cialdea~\cite{cialdea2026nonlinear} 
established the nonlinear stability of Guderley's solution under radial symmetry using computer assistance. We emphasize that Guderley's solution is \emph{discontinuous} across the shock front, which prevents its use in our construction of finite-time singularities for the Boltzmann equation from smooth data.

A fundamentally new type of imploding singularity was constructed by Merle, Rapha\"el, Rodnianski, and Szeftel~\cite{merle2022implosion1}, whose solutions remain $C^\infty$ \emph{smooth} prior to blowup. The density, velocity, and pressure all become unbounded at the singular time. The authors constructed radially symmetric, self-similar implosion profiles for isentropic Euler for adiabatic exponents outside a countable exceptional set, which excludes the 
phyiscally important monatomic gas exponent $5/3$, and established finite-codimension stability of these profiles within the radially symmetric class. Subsequently, Buckmaster, Cao-Labora, and G\'omez-Serrano~\cite{buckmaster2022smooth} %
constructed  smooth radial isentropic implosion profiles to \emph{all} adiabatic exponents greater than $1$ and established finite-codimension stability in the diatomic case, with adiabatic exponent $7/5$. Shao, Wang, Wei, and Zhang~\cite{shao2025blow} specifically addressed the monatomic case, with adiabatic exponent $5/3$, constructing smooth radial isentropic self-similar implosion profiles for a sequence of blowup speeds $r_n<3-\sqrt{3}$ satisfying $r_n\to3-\sqrt{3}$ as $n\to\infty$. They also established the profile properties needed for stability analysis (see Lemma \ref{lem:profile}). In this work, we use these profiles and their properties to construct singularities for the Boltzmann equation.

Beyond radial symmetry, Cao-Labora, G\'omez-Serrano, Shi, and Staffilani~\cite{cao2023non} proved that existing radial implosion profiles are stable under non-radial perturbations in a finite codimension set. In a different direction, Chen, Cialdea, Shkoller, and Vicol~\cite{chen2024Euler} proved full stability of the angular velocity, as opposed to finite codimension stability, and used this property and axisymmetry in two dimensions, to establish implosion with vorticity blowup for 2D compressible Euler. Chen~\cite{chen2024vorticity} subsequently 
constructed  vorticity blowup for Euler equations in $\R^d, d \geq 3$ by 
lifting the 2D blowup construction in \cite{chen2024Euler}.

The smooth implosions constructed in \cite{buckmaster2022smooth,merle2022implosion1,shao2025blow} concern the isentropic Euler equations and are conjectured to be unstable even under radial symmetry, based on the numerical mode analysis in \cite{biasi2021self}. This raises the open challenge of constructing smooth and \emph{stable} implosions for the \emph{full} (non-isentropic) Euler equations that attract an \emph{open set} of initial data in a suitable topology. Chen, Shkoller, and Vicol~\cite{chen2026implosion} constructed smooth implosions for the full Euler equations in $\mathbb{R}^d$, $d=1,2,3$, for every adiabatic exponent in $(1,3]$. They established nonlinear stability of the ground-state profile under radial perturbations, subject to a one-dimensional compatibility condition, and completely characterized the initial data yielding nonlinear stability under non-radial perturbations in the monatomic and diatomic cases. Chen, Cialdea, Shkoller, and Vicol~\cite{chen2026new} subsequently continued these 
self-similar solutions past implosion as self-similar explosions.

Smooth imploding singularities for the compressible Euler equations have also led to singularity constructions for related equations. They have been used to establish implosion for the 3D compressible Navier--Stokes equations~\cite{merle2022implosion2,buckmaster2022smooth,shao2025blow}, as well as singularity formation for defocusing nonlinear Schr\"odinger equations~\cite{merle2022implosion3,CGSS_NLS2024} and defocusing nonlinear wave equations~\cite{shao2024self,shao2025blowup,shao2026blow,buckmaster2024blowup}.

\subsubsection{Hydrodynamic limits}

Classical hydrodynamic limit problems study the limit $\e\to 0$ of kinetic equations such as
\begin{align*}
\partial_t f+v\cdot\nabla_x f=\f1\e \cQ(f, f)
\end{align*}
on a fixed time interval $[0,T]$. This program encompasses a broad range of kinetic models in gas dynamics and plasma physics and their macroscopic models; see e.g., \cite{bardos1991fluid,caflisch1980fluid,duan2023compressible,duan2024compressible,golse2005hydrodynamic,guo2010global,guo2010acoustic,saint2009hydrodynamic} and the references therein. Common approaches employ Hilbert or Chapman--Enskog expansions around smooth macroscopic solutions, while other frameworks establish convergence in weak-solution classes. Although motivated by hydrodynamic limits, our approach differs from previous work: we fix a small $\e = \e _0$ and control the Boltzmann solution and the associated compressible Euler solution \emph{up to} the blowup time $T$.
\footnote{See also the recent work of Bae, Chen, and Kim \cite{bae2026rough}, who established a hydrodynamic limit from a kinetic equation to incompressible Euler beyond singularity formation.}

A closely related direction concerns the 
kinetic-level  construction of rarefaction waves \cite{duan2021small}, contact waves \cite{duan2022asymptotics}, and especially inner shock layers \cite{caflisch1982shock,metivier2009existence,albritton2024kinetic,wynter2024shock}. For weak shock profiles, the shock strength plays the role of the small hydrodynamic parameter, while $\e$ remains \emph{fixed}. Such shock-profile constructions concern the existence of traveling waves and do not by themselves establish dynamical stability modulo translations. 
Our construction of finite-time singularities from smooth positive data, in contrast, requires a fully dynamical argument.

\paragraph{Organization}

The rest of the paper is organized as follows. In Section \ref{sec:setup}, we introduce the self-similar ansatz, the crucial decomposition of  the Boltzmann equation, the perturbation, and the linearized collision operator. 
Then we outline the proof of Theorem \ref{thm:blowup}.
Section \ref{sec:est_Q} develops the $\vc$-weighted estimates of the collision operators. 
Section \ref{sec:cT} performs the $\vc$-weighted energy estimates of the transport terms. 
In Section \ref{sec:lin_macro}, we establish the linear stability estimates for the macro-perturbation 
based on the work \cite{BCGJVY26}. 
Sections \ref{sec:lin_micro:exp} and \ref{sec:lin_micro:alg} are devoted 
to the stability estimates for the exponential part and algebraic part of the perturbation, respectively. 
Building on these estimates, we construct the blowup solution and prove Theorem \ref{thm:blowup} in Section \ref{sec:solu}. Finally, in Section \ref{sec:LWP}, we establish local well-posedness results for the fixed-point equations introduced in Section 
\ref{sec:solu} and for the Boltzmann split system and Boltzmann equation. Additional technical estimates and derivations are deferred to the Appendix \ref{app:ineq}-\ref{app:commutator}.

\paragraph{Acknowledgment}

JC is partially supported by NSF grant DMS-2622139. MPG is partially supported by NSF DMS-2511625 and thanks the College of Natural Science at UT Austin
for its support through the SPARK Grant. WS is partially supported by NSERC DG 832717.
The authors would like to thank American Institute of Mathematics (AIM) for hosting the
workshop “Integro-differential equations in many-particle interacting systems”, where this project was initiated. 
\paragraph{AI disclosure}

No AI was used to generate mathematical ideas or proofs for this manuscript.  Here a brief timeline of the work: the authors began the current work in March 2026, right after the completion of the closely related work on singularity formation for the Landau equation \cite{BCGJVY26}. In April 2026, the authors developed the central ideas of the paper, including the decomposition of the Boltzmann equation into the split system \eqref{eqn: split-system} and the corresponding operator decompositions used to overcome the 
cubic-velocity difficulty discussed in Remark \ref{rem:cubic}. By July 2026, the authors had identified the main weighted coercivity estimates for the collision operator and the main trilinear estimates, collected in sections \ref{sec:est_Q}, \ref{sec:cT}, \ref{sec:lin_micro:exp} and \ref{sec:lin_micro:alg}. 
By September 2026, the authors 
had developed the construction of the blow-up solution and the nonlinear stability estimates in Section \ref{sec:solu}. 
The local existence part and some weighted estimates 
with refined constants were developed in  November 2026. The Appendix was finalized in November and December 2026.

The authors developed  the entire mathematical framework, ideas, and wrote the manuscript.  After the completion of the entire manuscript, they used ChatGPT Astra 6.2 and Sol 6.2 to polish the language and proofread the manuscript. Some mistakes and ambiguities identified by AI were addressed independently by the authors. The authors reviewed feedback from these tools and made revisions where appropriate.

\section{Structure of the solution and outline of the proof}\label{sec:setup}

In this section, we introduce the crucial decomposition of the solution and outline the proof.

\subsection{Self-similar ansatz and profile}

Throughout this paper, we consider the following self-similar ansatz
\begin{equation}
    \begin{aligned}
        \label{eqn: self-similar}
        f(t, x, v) &= (1 - t)^{\bcf} F\pth{s, X, V}, \\
        \text{where } 
        s &= \log \pthf1{1 - t}, \quad X = \f{x}{(1 - t)^{\bcx}}, \quad V = \f{v}{(1 - t)^{\bcv}}.
    \end{aligned}
\end{equation}
where $\bcf, \bcx, \bcv$ are time-independent blowup exponents defined by
\begin{align}
    \label{eqn: self-similar-constants}
    \bcf &= 0, &
    \bcx &= \f1r, &
    \bcv &= -1 + \f1r = -\f{r - 1}{r},
\end{align}
with some self-similar rate
\begin{align}
    \label{def: r}
    1 < r < 3 - \sqrt3.
\end{align}
After a change of variable, we obtain the self-similar equation of $F$ as
\begin{align}
    \label{eqn: self-similar-boltzmann}
    \pa_s F + (\underbrace{\bcx X \cdot \na_X + V \cdot \na_X + \bcv V \cdot \na_V}_{:=\cT}) F = \f1\es \cQ(F, F).
\end{align}
The Knudsen number $\es$ in the self-similar equation is given by
\begin{align}
    \label{eqn: knudsen-number}
    \es &:= \e _0 \expo{s (\bcf + (\g + 3) \bcv + 1)} = \e _0 \expo{-\om s}, 
\end{align}
with exponential decay rate 
\begin{align}
    \label{def: om}
    \om &:= -(\bcf + (\g + 3) \bcv + 1) = \g + 2 - \f{\g + 3}r > 0.
\end{align}
Since $(r - 1)(\g + 3) = (1 + \om) r$ from \eqref{def: om} and $1 < r < 3 - \sqrt3$, $\g \le 2$, we have 
\begin{align}
    \label{eqn: om-1/10}
    \om r = (r - 1) (\g + 3) - r \le 4 r - 5 < 7 - 4 \sqrt3 < \f1{10} \implies \om < \f1{10}.
\end{align}

\subsubsection{Euler profile}\label{sec:Euler_Max}

Our construction builds on the smooth implosions to 3D isentropic Euler equations 
\cite{merle2022implosion1,buckmaster2022smooth}, particularly the profiles 
for  monatomic gases ($\kappa = 5/3$) constructed  by Shao-Wang-Wei-Zhang \cite{shao2025blow}.
The authors  \cite{shao2025blow}  constructed a sequence of
smooth radially symmetric profiles $(\UU _n, \sc_n, B_n \equiv 1, c_{x, n}, c_{v, n})$ with
\beq\label{eq:r_limit}
c_{x, n} = \f{1}{r_n} ,\quad c_{v, n} = \f{1}{r_n} - 1 ,\quad
r_n \to (r_{*})^-, \quad %
r_{*} =3-\sqrt{3},
\eeq
where $\UU_n =  U_n \ee _R$ is a radial vector field in $\R ^3$ representing the velocity profile with outward unit vector $\ee _R$, and $\msf{C}_n$ represents the sound speed profile. For a fix $\gamma > \sqrt{3}$, we choose $r_n < 3 - \sqrt{3}$ such that 
\eqref{def: om} holds.  For such a chosen $n$, for the rest of the paper we fix the smooth radial profile $(\UU_n, \sc_n)$ from \cite{shao2025blow}, 
For simplicity, we denote 
\[
 \bu = \UU_n, \quad   \bar\sc = \sc_n,  \quad  r = r_n  , 
\]
and simplify $(c_{x, n}, c_{v,n})$ in \eqref{eq:r_limit} as $(\bcx, \bcv)$. 
 Together with
the density $\bar \rho$, pressure $\bar P$, and temperature $\bth$
\begin{align}
    \label{eqn: Euler-profile}
    \brho &= \bc^3, &
    \bP &= \f{1}{\kp} \brho^{\kp}
    = \f{1}{\kp} \bc^5, &
    \bth &= \f{1}{\kp} \brho^{2/3}
    = \f{1}{\kp} \bc^2 \, , 
\end{align}
$(\brho, \bu, \bP)$ is a stationary solution to the self-similar Euler equations 
\begin{equation}
    \label{eqn: rhoUP}
    \begin{aligned}
        & [\pa _s + (\bcx X + \UU) \cdot \na] \rho + \rho \div \UU = (\bcf + 3 \bcv) \rho \\
        & [\pa _s + (\bcx X + \UU) \cdot \nabla] \UU + \f1\rho \na P = \bcv \UU \\
        & [\pa _s + (\bcx X + \UU) \cdot \na] P + \f53 P \div \UU = (\bcf + 5 \bcv) P
    \end{aligned}
\end{equation}
Alternatively, we can formulate the self-similar Euler equation in terms of velocity, sound speed, and entropy: $(\bu, \bc, \bB \equiv 1)$ is a stationary solution to 
\begin{equation}
    \label{eqn: ucb}
    \begin{aligned}
        & [\pa _s + (\bcx X + \UU) \cdot \na] \UU + 3 \sc \na \sc = \bcv \UU + \f9{10} \sc ^2 \na \log B \\
        & [\pa _s + (\bcx X + \UU) \cdot \na] \sc + \f13 \sc \div \UU = \bcv \sc \\
        & [\pa _s + (\bcx X + \UU) \cdot \na] B = -\f23 \bcf B
    \end{aligned}
\end{equation}
Indeed, the solution we obtained is isentropic.
    
Both $\bu$ and $\bc$ have algebraic decay rate of $O (|X| ^{-r + 1})$ for $|X| \gg 1$. See Lemma \ref{lem:profile}. To avoid vacuum, we will modify the profile at a large radius $R_0$ in physical variables, corresponding to a cutoff radius $\rs = R_0 \expo{\bcx s}$ in self-similar variables. Let $\chi \in C _c ^{\infty} (\R ^3)$ be a radial cut-off function with $\one _{B _1} \le \chi \le \one _{B _2}$, so that
\begin{align}
    \label{def: chiR}
    \chi _R (X) := \chi (X / R)
\end{align}
becomes a cut-off function between $B _R$ and $B _{2 R}$. 
We modify the sound speed $ \bc$ in the far-field by
    \bseq \label{def: cs}
\begin{align}
    \cs:= \bc \chi _{\rs} + \rs ^{-r + 1} (1 - \chi _{\rs}).
\end{align}
Recall $\om$ from \eqref{def: om} and $\bcx$ from \eqref{eqn: self-similar-constants}. We choose $\rs$ as 
\beq 
\rs = \es ^{-\frac1{\om r}} = \e _0 ^{-\frac1{\om r}} \expo{s / r},
\quad R_0 = \e _0 ^{-\frac1{\om r}} \, . 
\eeq 
\eseq 
Together with \eqref{eqn: om-1/10} and $\es \le \e _0 < 1$, $\rs \ge R _0 > 1$, we bound 
\beq\label{eqn: Rs-est}
    \rs^{-(r-1)(\g+3)} < \rs^{-r} < \rs^{-1} = \es^{ \f{1}{\om r} } < \es^{10}.
\eeq
Now we modify the profile in \eqref{eqn: Euler-profile} based on the cutoff sound speed:
\begin{align}
    \label{def: rhos-ths-ps}
    \rhos &= \cs^3, &
    \ps &= \f{1}{\kp} \rhos^{\kp}
    = \f{1}{\kp} \cs^5, &
    \ths &= \f{1}{\kp} \rhos^{2/3}
    = \f{1}{\kp} \cs^2.
\end{align}

\subsubsection{Maxwellian and Gaussian}
\label{sec: hF}

We define a local Maxwellian based on the cutoff profile
\begin{align}
    \label{def: Maxwellian}
    \cM (s, X, V) := \f{\rhos (X)}{(2 \pi \ths (X))^{3/2}} \exp \pth{-\f{|V - \bu (X)|^2}{2 \ths (X)}}.
\end{align}
Define a Gaussian function
\begin{align}
    \label{def: Gaussian}
    \mu (v) = \pthf\kp{2 \pi} ^\frac32 \exp \pth{- \kp_2 |v| ^2},
    \quad \kp = \f53,
    \quad \kp_2 = \f\kp2 = \f56,
\end{align}
and the normalized velocity
\begin{align}
    \label{def: vc}
    \vc := \f{V - \bu}{\cs}.
\end{align}
Then the Maxwellian $\cM$ and its normalized version $\cMM$ can be rewritten as
\begin{align}
    \label{def: Maxwellian-1}
    \cM &= \mu (\vc), &
    \cMM &:= \cs ^{-3} \cM = \cs ^{-3} \mu (\vc).
\end{align}

The normalization ensures $\| \cM \| _{L ^\infty (V)} \asymp 1$ and $\| \cMM  \| _{L ^1 (V)} = 1$. We treat $\cM$ as the asymptotic blowup profile for the Boltzmann equation \eqref{eqn: Boltzmann} and the approximate steady state to the self-similar equation 
\eqref{eqn: self-similar-boltzmann}. Given a function $g$ of $s, X, V$, we define the function $\gc$ of $s, X, \vc$ as 
\beq\label{def:func_ring}
    \gc (s, X, \vc ) \teq g(s, X, V).
\eeq

\subsection{Structure of the solution}\label{sec:decomp}

In this section, we convert \eqref{eqn: self-similar-boltzmann} into a system of several unknown functions in Theorem \ref{thm:WFmFalg}, by decomposing $F$ into a sum of three parts.
\begin{align}
    \label{def: F}
    F &= \cM + {\underbrace{\cs ^{-3/2} \Falg + \cMM ^{1/2} \Fexp}_{=:\hF}}
    = \cM + \underbrace{ \cs ^{-3/2} \Falg }_{ \teq \hFalg} + \underbrace{ \cs^{-3/2} \mu^{1/2}(\vc) \Fexp}_{ \teq \hFexp} .
\end{align}

Since $\cQ (\cM, \cM) = 0$, the total perturbation $\hF$ satisfies 
\begin{align}
    \label{eqn: hF}
    & (\pa_s + \cT) \hF = \f1\es \left[
        \cQ(\cM, \hF) + \cQ(\hF, \cM) + \cQ(\hF , \hF) 
    \right] - \RM \, ,
\end{align}
where $\RM$ is the residual error:
\begin{align}
    \label{def: eM}
    \RM := (\pa_s + \cT) \cM .
\end{align}

We further decompose $\hF$ into perturbation $\Falg$ and $\Fexp$.  Note that $\| \cM \| _{L ^2 (V)} = \cs ^{-3/2} \| \mu(\vc) \| _{L ^2(V)}$
and $\cMM^{1/2} = \cs^{-3/2} \mu^{1/2}(\vc) $, so the choice of weight $\cs ^{-3/2}$ and $\cs^{-3/2} \mu(\vc) ^{1/2}$ in \eqref{def: F} allows us to estimate two parts of the perturbation $\Falg$ and $\Fexp$ in $L ^2 (V)$-based norms more easily. 
In particular, we will show that $\Falg$ and $\Fexp$ enjoys similar decay estimates in $X$.

 The goal of the following subsections is to decompose the  equation  \eqref{eqn: self-similar-boltzmann} equivalently as the equations for the $\Falg$, 
the macroscopic part of $\Fexp$: $\tFM$, 
and the microscopic part of $\Fexp$: $\tFm$.

\begin{theorem}\label{thm:WFmFalg}
Let $ 2 d + 1\leq k \leq \infty$ and $\cXb^{k}, \cEbl^{k}, \cAbl^{k}$ be the norm to be defined in \eqref{def:C_infty}. Let $(\tw, \tFm, \Falg) \in L^{\infty}(0, T;  \cXb^k \times \cEbl^k \times \cAbl^k )$ and 
    \begin{align*}
        \tw: [0, T] \times \R ^3 &\to \R ^5, & \tFm, \Falg:  [0, T] \times \R ^3 &\to \R.
    \end{align*} 
    If $(\tw, \tFm, \Falg)$ solve the following system 
    \begin{subequations}
    \label{eqn: split-system}
    \begin{align}
    \label{eqn: split-tw}
    \pa_s \tw
    &= \cLEs \tw
    - \pth{\cbI_1(\tFm), \cI_2(\tFm), -\cI_2(\tFm)} + \cFE \bkt{
    \f1\es \cM^{-1/2} \cK _1 (\Falg)
    + \dcm \tFm
    - \cMM^{-1/2}\RM
    }, 
    \\
    \label{eqn: split-tFm}
    \pa_s \tFm
    &= \Lmic \tFm
    - \cPm \bkt{V\cdot \na_X \tFM}
    + \cPm \left[ 
        \f1\es \cM^{-1/2} \cK _1 (\Falg) - (2 \dcm + \tdcm) \tFM - \cMM^{-1/2}\RM 
    \right] 
    \\
    \nn
    & \qquad
    + \f1\es \cN(\tFexp,\tFexp), \\
    \label{eqn: split-Falg}
    \pa _s \Falg 
    &= \Lalg \Falg -\cM^{1/2} \dcm \tFm
    + \f{\cs^{-3/2}}\es \cQnon,
    \end{align}
    \end{subequations}
    where $\cM, \cMM$ are defined in \eqref{def: Maxwellian-1}, $\RM$ is defined in \eqref{def: eM}, $\dcm$, $\tdcm$, $\dc$ are defined in \eqref{def: dcm} and \eqref{def: dc}, and $\cQnon$ is defined in \eqref{def: Qnon}. $\tFM = \cFM (\tw)$, $\tFexp = \tFm + \tFM$, and linear operators $\cLEs$, $\cbI _1$, $\cI _2$, $\cFE$, $\cFM$, $\cK _1$, $\cB _1$, $\Lmic$, $\Lalg$ $\cPm$, $\cT$ are defined in \eqref{def: cLEs}, \eqref{def: cI1-cI2}, \eqref{def: cFE-cFM}, \eqref{def: cK1}, \eqref{def: cB1}, \eqref{eqn: micro-part}, \eqref{def: Lalg}, \eqref{def: proj}, \eqref{eqn: self-similar-boltzmann} respectively, and $\cN$ is defined in \eqref{def: cN}. Then we can construct a solution $F$ to the self-similar Boltzmann equation \eqref{eqn: self-similar-boltzmann} by $F=\cM+ \hF$ with  regularity 
    \begin{align}\label{eq:full_decomp}
        F = \cM + \hF, \quad \hF = \cs ^{-3/2} \Falg + \cMM ^{1/2} (\tFm + \cFM (\tw)) 
        \in L^{\infty}( 0, T; \cAel^{k} ) , \quad F  \in L^{\infty}( 0, T; C^{k-2 d - 1} ) \, . 
    \end{align}    
In particular, by taking $k =\infty$, we obtain $ F  \in L^{\infty}( 0, T; C^{\infty} ) $.
\end{theorem}

\paragraph{A key difficulty of cubic-velocity term $ \dcm \tFm$}

A key difficulty in the stability analysis of \eqref{eqn: hF} 
is the cubic-velocity term, outlined in Remark \ref{rem:cubic}.  This difficult term mainly arises due to the 
use of standard coercivity estimates of the 
$\cMM^{1/2}$-conjugated linearized collision operator $\cLM$. Our key observation is that for large $|\vc|$, the \emph{unconjugated} linearized operator 
can be decomposed into a \emph{fully coercive} part $\cB_1$ and a compact operator $\cK_1$ whose images decays exponentially fast in $\ang \vc$. 
We obtain coercivity estimates for $\cB_1$  in some $\vc$-weighted space with algebraically growing weights of the form $|\vc|^k$, rather than Gaussian weights of the form $\exp(C |\vc|^2)$. See more discussions in Section \ref{sec:L_split}.  

Our decomposition \eqref{eqn: split-system} and \eqref{def: F} is 
inspired  by the splitting method \cite{ChenHou2023a}, which splits the equations and perturbations and modifies the coupling structure among  different part of the perturbations 
by reorganizing some compact operators.
Using the above two type of coercivity estimates, 
we decompose the total perturbation $\hF$ into 
an exponentially decaying part $\hFexp$  and 
an algebraic decaying part  $\hFalg$, whose linear equations \eqref{eqn: split-system} 
are \emph{fully stable} in different weighted $L^2$ spaces. 
In addition, since $\es \to 0$ as $s \to \infty$, we need to carefully design the decomposition and obtain  \emph{much stronger} decay estimates for $\Falg$. See \eqref{eq:idea_size}.

Note that a similar idea of decomposing the microscopic perturbation 
into an algebraically decaying part and an exponentially decaying part in $V$ 
was used in \cite{duan2026polynomial} to construct solutions to the non-cutoff Boltzmann equation
with polynomial tails around a local Maxwellian corresponding to small-amplitude classical solutions of the full compressible Euler system around \emph{constant states}. 
See also the work \cite{duan2026global} on the analysis of cutoff Boltzmann equations. 
For Euler background near the constant states, one can normalize the micro-perturbation 
using the \emph{global Maxwellian} instead of local Maxwellian. 
Thus, the difficult  cubic-velocity term arising from the local Maxwellian does not appear in  \cite{duan2026polynomial}. 
Here, we construct a blowup solution to the non-cutoff Boltzmann equation around a local Maxwellian.
In sharp contrast to  \cite{duan2026polynomial}, the associated compressible Euler solution blows 
up in finite time and it is far away from the \emph{constant state}.\\

In the following subsections, we perform the decomposition, and prove Theorem 
\ref{thm:WFmFalg} at the end of Section \ref{sec:final_system}. 
We prove the local well-posedness of the system \eqref{eqn: split-system} 
in Theorem \ref{thm:LWP} and Proposition \ref{prop:LWP_Boltzmann}.

\subsubsection{Exponential/algebraic decomposition}
\label{sec: exp-alg}

To overcome the loss of cubic $V$-moments caused by the term $V \cdot \na_X$, 
we introduce the following crucial decomposition of the perturbation, and hence of 
\eqref{eqn: hF}, into $\hFexp$ and $\hFalg$  according to their  decay rates in $V$:
\begin{align*}
    \hF &= \hFexp + \hFalg, & 
    \hFalg &:= \cs^{-3/2} \Falg, &
    \hFexp &:= \cMM^{1/2} \tFexp.
\end{align*}
Note that $\cMM ^{1/2} \Fexp = \cs ^{-3/2} \mu^{1/2}(\vc) \Fexp$. We refer to $\Falg$ as the algebraic-decaying part and $\Fexp$ as the exponential-decaying part since we will prove the following decay estimates 
\begin{align*}
    |\Falg(s, X, V) | &\les _{s, X}  \ang \vc^{-N}, &  
    | \mu^{1/2}(\vc) \Fexp(s, X, V) | &\les _{s, X} \exp(- C |\vc|^2),
\end{align*}
for these two perturbations in suitable norm, for some $N, C > 0$.

Let's now derive the equations for $\Falg$ and $\Fexp$. For simplicity of notation, use 
\begin{align}
    \label{def: F-2}
    F &= \cM + \hFalg 
    + \hFexp, &
    \hFalg &:= \cs^{-3/2} \Falg, &
    \hFexp &:= \cMM^{1/2} \tFexp.
\end{align}
We design $\hFexp$ and $\hFalg$ to solve the coupled system:
\bseq
\label{eqn: split-alg-exp}
\beq\bal
\label{eqn: hFexp}
    (\pa_s + \cT )  \hFexp  
    &  = \f1\es \B[\cQ( \cM, \hFexp) + \cQ(\hFexp, \cM) + \cQ(\hFexp, \hFexp) \B] - \RM \\
    & \qquad + \f1\es \cK _1 (\hFalg) + \cMM^{1/2} \dcm \tFm,
\eal
\eeq
\beq
\label{eqn: hFalg}
\bal
    (\pa_s + \cT) \hFalg &= \f1\es
    \B[  \cQ (  \hFalg, \hFalg) 
    + \cQ (\hFexp ,  \hFalg) 
    +  \cQ (\hFalg, \hFexp )  \B] \hspace{2em} \\
    & \qquad  + \f1\es \cB _1 (\hFalg) - \cMM^{1/2} \dcm \tFm,
\eal\eeq
\eseq
where we design operators $\cK _1$, $\cB _1$ in the next subsection such that 
\begin{align*}
    \cK _1 (\hFalg) + \cB _1 (\hFalg) = \cQ (\cM, \hFalg) + \cQ (\hFalg, \cM).
\end{align*}
and $\cB_1$ is a \emph{fully coercive} operator, \emph{without} modulating the macroscopic part.

The terms $\dcm$ and the microscopic term $\tFm$ are to be defined in \eqref{def: dcm} and \eqref{def: tFm-tFM}. It should be clear that if $(\hFexp, \hFalg)$ solve \eqref{eqn: split-alg-exp}, then $\hF = \hFexp + \hFalg$ solves \eqref{eqn: hF}. 
Note that we add the term $\cMM^{1/2} \tFm$ on the right of \eqref{eqn: hFexp}, and subtract the same term on the right of \eqref{eqn: hFalg}. We use this splitting crucially to remove a $\dcm$-term in $\tFm$-equation. See \eqref{eqn: tFm}.

By dividing \eqref{eqn: hFexp} by $\cMM ^{1/2}$, the function $\Fexp = \cMM ^{-1/2} \hFexp$ satisfies 
\beq\bal
    \label{eqn: tFexp-0}
    \left(
        \pa_s + \cT + \dcm - \f32 \bcv
    \right) \tFexp
    & = \f1 \es \cLM \tFexp + \f1 \es \cN (\tFexp, \tFexp) - \cMM^{-1/2} \RM \\
    & \qquad + \f1\es \cM^{-1/2} \cK _1 (\Falg) + \dcm \tFm, 
\eal\eeq 
where the weighted nonlinear collision operator $\cN$ is defined as 
\begin{align}
    \label{def: cN}
    \cN (f, g) := \cMM ^{-1/2} \cQ (\cMM ^{1/2} f, \cMM ^{1/2} g) ,
\end{align}
and the linearized collision operator $\cLM$ is defined as 
\begin{align}
    \label{def: cLM}
    \cLM g &:= \cMM ^{-1/2} \pth{\cQ (\cM, \cMM ^{1/2} g) + \cQ (\cMM ^{1/2} g, \cM)} = \cs ^3 \pth{\cN (\cMM ^{1/2}, g) + \cN (g, \cMM ^{1/2})},
\end{align}
and the following functions $\dcm$, $\tdcm$ from removing the weight
\begin{align}
    \label{def: dcm}
    \dcm &:= \f12 (\pa _s + \cT) \log \cMM + \f32 \bcv, &
    \tdcm &= -\f12 V \cdot \na _X \log \cMM.
\end{align}

By multiplying \eqref{eqn: hFalg} by $\cs ^{3/2}$, the function $\Falg$ satisfies 
\begin{align}\label{eqn: Falg}
     \left(
        \pa_s + \cT + \dc - \f32 \bcv
    \right) \Falg 
    &= \f1\es
    \underbrace{\cs^{-3/2} \B[\cQ (  \Falg, \Falg) 
    + \cQ (\cM^{1/2}\Fexp ,  \Falg) 
    +  \cQ (\Falg, \cM^{1/2}\Fexp ) \B]}_{\teq \cQnon}  \nn \\
    & \qquad  + \f1\es \cB _1 (\Falg)-\cM^{1/2} \dcm \tFm,
\end{align}
where 
\begin{align}
    \label{def: dc}
    \dc = - \f32 (\pa _s + \cT) \log \cs + \f32 \bcv.
\end{align}
For simplicity, let us denote the three nonlinear terms in \eqref{eqn: Falg} by 
\begin{align}
    \label{def: Qnon}
    \cQnon = \cQ (\Falg, \Falg) 
    + \cQ (\cM^{1/2}\Fexp, \Falg) 
    +  \cQ (\Falg, \cM^{1/2}\Fexp).
\end{align}

\subsubsection{Splitting of linearized collision operator}\label{sec:L_split}
In this section we explain how to define  $\cK _1$ and $ \cB _1$, based on the rescaling 
\begin{align} \label{eqn:chang-v-Q}
    \cQ (f, g) (V) &= \cs ^{\g + 3} \cQ(\fc, \gc) (\vc), & 
    \fc(\vc) &\teq f( \cs \vc + \bu), & 
     \gc(\vc) & \teq g(\cs \vc + \bu) , \quad \vc = \tf{V-\bu}{\cs} ,
\end{align}
and the relation that
\begin{align}
    \label{eqn: cK+cB}
    \cK _1 (g) + \cB _1 (g) &= \cQ (\cM, g) + \cQ (g, \cM) = \cs ^{\g + 3} \cQ (\mu, \gc) + \cs^{\g + 3}\cQ (\gc, \mu), 
\end{align}
Note that $\cK _1(g), \cB _1 (g)$ are not defined to be $ \cQ (\cM, g), \cQ (g, \cM) $, respectively.

The splitting  $\cK _1 (\Falg) $ and $\cB _1 (\Falg)$ is inspired by \cite{AMSY}. 
Recall that in~\cite{AMSY}, the linearized operator $\BL$, given by 
\begin{align}\label{def:BL}
    \BL h := \cQ (\mu, h) + \cQ (h, \mu),
\end{align}
is decomposed as $\BL = \BK + \BB$
where:
\begin{equation}\label{def: A-B}
\begin{aligned}
    \BL
    &= \BL _{\Phi, b _1} + \BL _{\Phi, b _2} \\
    &= \BL _{\Phi _1, b _1} + \BL _{\Phi _2, b _1} + \BL _{\Phi, b _2}
    \\
    &= \underbrace{\BL _{\Phi _1, b _1} + \cQ ^- _{\Phi _1, b _1} (\mu, \cdot)} _{\BK}
    + \underbrace{\BL _{\Phi _2, b _1} - \cQ ^- _{\Phi _1, b _1} (\mu, \cdot) + \BL _{\Phi, b _2}} _{\BB} ,
\end{aligned}
\end{equation}
where we introduce $\cQ _{\Phi _1, b _1} = \cQ _{\Phi _1, b _1} ^+ - \cQ _{\Phi _1, b _1} ^-$, and $\cQ ^+ _{\Phi _1, b _1}, \cQ ^- _{\Phi _1, b _1}$ are the gain and loss terms of \eqref{eqn: collision} with the cutoff kernel $\Phi _1$, $b _1$ given in \eqref{eqn: split-b} and \eqref{eqn: split-Phi}:
\begin{align}
    \label{eqn: cQ-pm}
    \cQ ^+ _{\Phi _1, b _1} (\mu, h) (v)
    &= \iint_{\R^3 \times \Ss^2}
    \Phi _1 (|v - w|) b _1 (\cos \theta) \mu (w') h (v') \dsigma \dw, \\
    \cQ ^- _{\Phi _1, b _1} (\mu, h) (v)
    &= \vpran{\iint_{\R^3 \times \Ss^2}
    \Phi _1 (|v - w|) b _1 (\cos \theta) \mu (w) \dsigma \dw} h (v),
\end{align}
and $\BL _{\Phi _1, b _1}$ is defined analogous to $\BL$ with $\cQ$ replaced by the cutoff version $\cQ _{\Phi _1, b _1}$.
We use the decomposition
\begin{equation}\label{eqn: split-b}
b\vpran{\cos\theta} = b\vpran{\cos\theta} \big(\one _{\lvert\sin(\theta)\rvert \geq \varepsilon} + \one _{\lvert\sin(\theta)\rvert < \varepsilon}\big)=: b _1\vpran{\cos\theta} + b _2\vpran{\cos\theta}\,.
\end{equation}
For the kinetic potential write $|\cdot|^{\gamma}=:\Phi_{1}+\Phi_{2}$,  where
\begin{align}
\label{eqn: split-Phi}
\Phi _1 (|u|) &:= |u| ^\g   (\chi _{\d ^{-1}} (u) - \chi _\d (u)) , &
\Phi _2 (|u|) &:= |u| ^\g (1 -  \chi _{\d ^{-1}} (u) + \chi _\d (u)).
\end{align}
Here, $\chi_R(u) \teq \chi( \f{u}{R})$, 
where $\chi(\cdot): \R^d \to [0, 1]$ is a smooth cutoff function with 
$\chi(u) = 1$ for $|u|\leq 1$ and $\chi(u) = 0 $ for $|u| \geq 2$. 
In particular, 
$ \chi _{\d ^{-1}} (u) - \chi _\d (u) $ is a smooth version of the indicator function $\one_{\delta\leq |u|\leq \delta^{-1}}$.

Then $\cQ ^+ _{\Phi _1, b _1}$ have a similar scaling as $\cQ$ in \eqref{eqn:chang-v-Q}:
\begin{align*}
    \cQ ^+ _{\Phi _1, b _1} (\fc, \gc) (\vc) = \cs ^{-\g - 3} \cQ ^+ _{\td \Phi _1, b _1} (f, g) (V), 
\end{align*}
where 
\begin{align*}
    \tilde \Phi _1 (|U|) := |U| ^\g (\chi _{\cs \d ^{-1}} (U) - \chi _{\cs \d} (U)).
\end{align*}
Same scaling law also applies to $\cQ ^- _{\Phi _1, b _1}$ and $\cQ _{\Phi _2, b _1}$, with $\td \Phi _2 (|U|) = |U| ^\g - \td \Phi _1 (|U|)$.
Based on this, we define 
\begin{align}
\cK _1 (g) (V) &:= \cs ^{\g + 3} \BK (\gc) (\vc) 
\nn\\
&= \cQ _{\tilde \Phi _1, b _1} (\cM, g) + \cQ _{\tilde \Phi _1, b _1} (g, \cM) + \cQ ^- _{\tilde \Phi _1, b _1} (\cM, g) 
\nn \\
&= \cQ ^+ _{\tilde \Phi _1, b _1} (\cM, g) + \cQ _{\tilde \Phi _1, b _1} (g, \cM), 
\label{def: cK1} \\
\cB _1 (g) (V) &:= \cs ^{\g + 3} \BB (\gc) (\vc) 
\nn\\
&= \cQ _{\tilde \Phi _2, b _1} (\cM, g) + \cQ _{\tilde \Phi _2, b _1} (g, \cM) - \cQ ^- _{\tilde \Phi _1, b _1} (\cM, g) + \cQ _{\Phi, b _2} (\cM, g) + \cQ _{\Phi, b _2} (g, \cM), \label{def: cB1}
\end{align}
based on $\BK$ and $\BB$ defined in \eqref{def: A-B}. In particular, \eqref{eqn: cK+cB} is justified, and 
\begin{align}
    \label{def: Kx}
    \cK _1 (\Falg) &= \cK _1 (\cs^{3/2} \hFalg) =  \cs ^{\g + 3} \BK (\Falg^\circ), \\
    \label{def: Bx}
    \cB _1 (\Falg) &= \cB _1 (\cs^{3/2} \hFalg) =  \cs ^{\g + 3} \BB(\Falg^\circ).
\end{align}

\subsubsection{Macro/micro decomposition of \texorpdfstring{$\tFexp$}{F exp}}
\label{sec: mac-mic}

The range of the linear collision operator is referred as the microscopic space, which is the orthogonal complement of the 5-dimensional macroscopic space. The co-range of $\cQ$ is spanned by the following 5 orthonormal basis functions of $L ^2 (V)$:
\begin{equation}
    \begin{aligned}
        \label{def: Phi}
        \Phi_0 &= \cMM ^{1/2}, \\
        \Phi_i &= \f{V_i - \bu_i}{\ths^{1/2}} \cMM^{1/2} = \kp ^{1/2} \vc _i \cMM ^{1/2}, &i = 1, 2, 3,\\
        \Phi_4 &= \f{1}{\sqrt 6} \left(
        \f{|V - \bu| ^2}{\ths} - 3
        \right) \cMM ^{1/2} = \f{\kp}{\sqrt 6} \left(
        |\vc| ^2 - \f95
        \right) \cMM ^{1/2}.
    \end{aligned}
\end{equation}
For a function $g \in L ^2 (V)$, we use $\cPM$ and $\cPm$
\footnote{
We use the calligraphic font to denote the operator $\cP$ and $P$ for the pressure to avoid confusion.
}
to denote the projection onto the macro and micro parts
\beq\label{def: proj}
    \cPM g := \sum _{i = 0} ^4 \la g, \Phi_i \ra _{V} \Phi_i, 
    \qquad 
    \cPm g := g - \cPM g.
\eeq

We define the micro and macro part of the perturbation $\tFexp$ by
\begin{align}
    \label{def: tFm-tFM}
    \tFexp &= \tFm + \tFM &
    & \text{where} &
    \tFm &:= \cPm \tFexp, &
    \tFM &:= \cPM \tFexp.
\end{align}
With this notation, we can simplify \eqref{eqn: tFexp-0} as  
\footnote{
Note that we have $\cLM \Phi _i= 0$ for the basis $\Phi_i$ in \eqref{def: Phi}, so $\cLM \tFM = 0$.
}
\begin{align}
    \label{eqn: tFexp}
    \tag{\ref*{eqn: tFexp-0}'}
    \left(\pa_s + \cT - \f32 \bcv \right) \tFexp + \dcm \tFM = \f1\es \cLM \tFm +  \f1\es \cM^{-1/2} \cK _1 (\Falg) - \cMM ^{-1/2} \RM + \f1\es \cN(\tFexp, \tFexp). 
\end{align}

Now we apply $\cPm$ and $\cPM$ to \eqref{eqn: tFexp}, and we derive the equation of the micro-perturbation $\tFm$ and macro-perturbation $\tFM$.
\begin{align}
    \left(\pa_s + \cT -\f32 \bcv \right) \tFm &
    + \cPm \bkt{(V \cdot \na _X + \dcm + \tdcm) \tFM}
    - \cPM \bkt{(V \cdot \na _X - \dcm - \tdcm) \tFm}  
    + \cPm (\dcm \tFM)
    \notag \\
    \label{eqn: tFm}
    & = \f1\es \cLM \tFm + \f1\es \cPm ( \cM^{-1/2} \cK _1 (\Falg))
    - \cPm (\cMM^{-1/2} \RM) 
    + \f1\es \cN( \tFexp, \tFexp), \\
    \left(\pa_s + \cT -\f32 \bcv \right) \tFM &
    + \cPM \bkt{(V \cdot \na _X - \dcm - \tdcm) \tFm}
    - \cPm \bkt{(V \cdot \na _X + \dcm + \tdcm) \tFM}
    + \cPM (\dcm \tFM)
    \notag \\
\label{eqn: tFM}
    & = \f1\es \cPM ( \cM ^{-1/2} \cK _1 (\Falg))
    - \cPM (\cMM^{-1/2} \RM).
\end{align}
Here we have used the commutator between $\cPm$ and $(\pa _s + \cT)$ 
in Item (1) in Lemma \ref{lem: commu-derivative-projection}:
\begin{align*}
    \cPm [(\pa _s + \cT) f] - (\pa _s + \cT) \cPm f = \cPm \bkt{(V \cdot \na _X + \dcm + \tdcm) \tFM}
    - \cPM \bkt{(V \cdot \na _X - \dcm - \tdcm) \tFm} .
\end{align*}
Correspondingly, 
\begin{align*}
    \cPM [(\pa _s + \cT) f] - (\pa _s + \cT) \cPM f = \cPM \bkt{(V \cdot \na _X - \dcm - \tdcm) \tFm}
    - \cPm \bkt{(V \cdot \na _X + \dcm + \tdcm) \tFM} .
\end{align*}
Clearly, if a pair of smooth solutions are obtained for \eqref{eqn: tFm}-\eqref{eqn: tFM}, then $\tFexp = \tFm + \tFM$ solve \eqref{eqn: tFexp}.

\begin{remark}[\bf No $\dcm \tFm$ term]
A crucial property of the splitting in \eqref{eqn: split-alg-exp} is that,
instead of the term $\dcm \tFm$ with $\dcm \sim_X \ang \vc^3$,  equation \eqref{eqn: tFm} contains only
the projected macro term $\cPm (\dcm \tFM)$, which has exponential decay in the $\vc$ variable. This is the key mechanism that allows us to
overcome the loss of cubic $\vc$-moments generated by the transport term
$V\cdot \na_X$.
\end{remark}

\subsubsection{Equation for \texorpdfstring{$\tFM$}{F M}}
\label{sec: FM}

For the macro part $\tFM$, we study its components instead of $\tFM$ itself, since it is in the span of $\Phi_i$'s. Instead of $\Phi_i$, we use the following basis functions of $L ^2 (V)$:
\begin{equation}
    \begin{aligned}
        \label{def: macro-basis}
        \Phi_{\UU _i} &= \kp ^{-1/2} \Phi_i \quad (i = 1, 2, 3), &
        \Phi_P &= \f{\sqrt 6}5 \Phi_4 + \f35 \Phi_0, &
        \Phi_B &= -\f{\sqrt 6}5 \Phi_4 + \f25 \Phi_0.
    \end{aligned}
\end{equation}
This enables us to characterize the macro components of $\tFM$ by
\begin{equation}
    \begin{aligned}
        \label{def: trho-tu-tp-tb}
        \trho &:= \ang*{\tFexp, \Phi_0} _V = \ang*{\hFexp, 1} _V, \\
        \tu_i &:= \ang*{\tFexp, \Phi_{\UU _i}} _V = \ang*{\hFexp, \vc_i} _V, \qquad (i = 1, 2, 3) \\
        \tp &:= \ang*{\tFexp, \Phi_P} _V = \ang*{\hFexp, \f13 |\vc| ^2} _V, \\
        \tb &:= \ang*{\tFexp, \Phi_B} _V = \ang*{\hFexp, 1 - \f13 |\vc| ^2} _V.
    \end{aligned}
\end{equation}
This relation will be denoted by
\begin{align}
    \label{def: cFE-cFM}
    \tw := (\tu, \tp, \tb) = &\cFE (\tFexp) = \cFE (\tFM), &
    \tFM &= \cFM (\tw).
\end{align}
As $\{\Phi _{\UU _i}, \Phi _P, \Phi _B\}$ form an independent set, $\cFM$ is an injective map.

Since $\tFm = \tFexp - \tFM$ is orthogonal to $\Phi_i$, integrating \eqref{eqn: tFM} against $\Phi_{\UU_i}, \Phi_{P}, \Phi_B$, we obtain the macroscopic equation that governs $(\tu, \tp, \tb)$:
\begin{equation}
    \begin{aligned}
        \pa_s \tu &= \cLUs (\tu, \tp, \tb) - \cbI _1(\tFm) + \ang*{\f1\es \cK _1 (\tFalg) + \dcm \tFm - \cMM^{-1/2} \RM, \Phi _{\UU}} _V, \\
        \pa_s \tp &= \cLPs (\tu, \tp, \tb) - \cI _2(\tFm) + \ang*{\f1\es \cK _1 (\tFalg) + \dcm \tFm - \cMM^{-1/2} \RM, \Phi _P} _V, \\
        \pa_s \tb &= \cLBs (\tu, \tp, \tb) + \cI _2(\tFm) + \ang*{\f1\es \cK _1 (\tFalg) + \dcm \tFm - \cMM^{-1/2} \RM, \Phi _B} _V.
    \end{aligned}
\end{equation}
with $\cbI _1, \cI _2$ being the first and second moments in $\vc$ of the transport:
\begin{equation}
    \begin{aligned}
        \label{def: cI1-cI2}
        \cbI _1(\tFm) &:= \ang*{V \cdot \na_X (\cMM^{1/2} \tFm), \vc}_V = \ang*{\pth{\cT + \dcm - \f32 \bcv} \tFm, \Phi _{\UU}}_V, \\
        \cI _2(\tFm) &:= \ang*{V \cdot \na_X (\cMM^{1/2} \tFm), \f13 |\vc|^2}_V = \ang*{\pth{\cT + \dcm - \f32 \bcv} \tFm, \Phi _P}_V.
    \end{aligned}
\end{equation}

The linearized Euler operator $\cLEs := (\cLUs, \cLPs, \cLBs)$ is defined by
\bseq
\label{def: cLEs}
\begin{align}
    \label{def: cLUs}
    \cLUs (\tu, \tp, \tb) &:= 
    -(\bcx X + \bu) \cdot \na \tu - \cs \na \tp + \left(3\bcv - \f23\na \cdot \bu - (\na \bu) - \f13 \Rp \right) \tu
    \notag
    \\
    &\hspace{13.5em} + (\na \cs - \Ru) \tp + (3 \na \cs - \Ru) \tb, \\
    \label{def: cLPs}
    \cLPs (\tu, \tp, \tb) &:= -(\bcx X + \bu) \cdot \na \tp - \cs \div \tu + \left(3\bcv - \na \cdot \bu - \f23 \Rp \right) \tp - \pth{\na \cs + \f23 \Ru} \cdot \tu, \\
    \label{def: cLBs}
    \cLBs (\tu, \tp, \tb) &:= -(\bcx X + \bu) \cdot \na \tb + (3\bcv - \na \cdot \bu) \tb + \f23 \Rp \tp + \f23\Ru \cdot \tu,
\end{align}
\eseq
where $\Ru, \Rp$ are the error terms due to cutoff:
\begin{equation}
    \begin{aligned}
        \label{def: Ru-Rp}
        \Ru &= \cs^{-3} \ang*{\RM, \, \vc}_V = \cs^{-3} \ang*{\cMM ^{-1/2} \RM, \, \Phi_{\UU}}_V, 
        \\
        \Rp &= \cs^{-3} \ang*{\RM, \, \tf13 |\vc|^2}_V = \cs^{-3} \ang*{\cMM ^{-1/2} \RM, \, \Phi_P}_V.
    \end{aligned}
\end{equation}

We also define 
\beq\label{def: Rc}
 \Rc = \cs^{-1} \B( [ \pa_s + ( \bcx X + \bu) \cdot \na ]  \cs + \f13 \cs ( \na \cdot \bu) - \bcv \cs ) \B). 
\eeq

By writing $\tw = (\tu, \tp, \tb)$, we write the macroscopic equation in a compact form
\begin{align}
    \label{eqn: macro}
    \pa_s \tw = \cLEs \tw - \left(\cbI _1(\tFm), \cI_2(\tFm), -\cI_2(\tFm)\right) + \cFE \bkt{\f1\es  \cM ^{-1/2} \cK _1 (\Falg) + \dcm \tFm
    - \cMM^{-1/2}\RM }.
\end{align}
Indeed, 
\begin{align*}
    \cFE \bkt{\cMM ^{-1/2} \RM} = \cs ^3 (\Ru, \Rp, 0).
\end{align*}

As $s \to \infty$, the error $ \Rc,\Ru$ defined in \eqref{def: Ru-Rp}, \eqref{def: Rc} becomes $0$
and $ \cs  \to  \bar \sc $.  Denote by 
\bseq\label{eq:lin_euler_limit}
\beq
\cLE = \cL_{{\msf E}, \infty}, \quad  
(\cLU, \cLP, \cLB) = (\cL_{\UU,\infty}, \cL_{ P,\infty}, \cL_{B,\infty} ) \, , 
\eeq
the limiting operator as $s \to \infty$. We have 
\beq
\bal
\cLU \tw &:= -  ( \bcx X + \bu) \cdot \na \tu - \bar \sc \na \tp   
+ \B( 3 \bcv - \f{2}{3} \na \cdot \bu - (\na \bu)  \B) \tu   - 2 \na \bar \sc \cdot \tp   +  3  \na \bar \sc (\tp + \tb) ,  \\
\cLP \tw & := - (\bcx X + \bu ) \cdot \na \tp - \bar \sc \na \cdot \tu   
+ \B( 3 \bcv -  \na \cdot \bu \B) \tp -   \na \bar \sc  \cdot \tu, \\
\cLB \tw & := - (\bcx X + \bu) \cdot \na \tb
+ (3 \bcv - \na \cdot \bu) \tb .
\eal
\eeq
\eseq

\subsubsection{Final system}\label{sec:final_system}

Below, we summarize the above derivations. To simplify the notations, we introduce 
a linear operator in \eqref{eqn: Falg}
\begin{align}
    \label{def: Lalg}
    \Lalg \Falg &:= \f1\es \cB _1 (\Falg) - \left(\cT - \f32 \bcv \right) \Falg - \dc \Falg,
\end{align}
and a linear operator in \eqref{eqn: tFm}:
\begin{align}
    \label{def: Lmic}
    \Lmic \tFm &:= \f1\es \cLM \tFm - \pth{\cT - \f32 \bcv} \tFm + \cPM \bkt{(V \cdot \na _X - \dcm - \tdcm) \tFm}. 
\end{align}
where we recall $\cT$ in \eqref{eqn: self-similar-boltzmann}:
\begin{align}
    \label{def: cT}
    \cT := \bcx X \cdot \na_X + V \cdot \na_X + \bcv V \cdot \na_V.
\end{align}

With these operators, we simplify  the coupled system of \eqref{eqn: macro}, \eqref{eqn: tFm}, and \eqref{eqn: Falg} for $(\tw, \tFm, \Falg)$ as 
\begin{subequations}\label{eq:full_system}
\begin{align}
    \pa_s \tw
    &= \cLEs \tw
    - \pth{\cbI_1(\tFm), \cI_2(\tFm), -\cI_2(\tFm)} + \cFE \bkt{
    \f1\es  \cM^{-1/2} \cK _1 (\Falg)
    + \dcm \tFm
    - \cMM^{-1/2}\RM
    },      
    \label{eqn: macro-part}
    \\
    \pa_s \tFm
    &= \Lmic \tFm
    - \cPm \bkt{V\cdot \na_X \tFM}
    + \cPm \left[ 
        \f1\es \cM^{-1/2} \cK _1 (\Falg) - (2 \dcm + \tdcm) \tFM - \cMM^{-1/2}\RM 
    \right] 
    \notag  
    \\
    & \qquad
    + \f1\es \cN(\tFexp,\tFexp),
    \label{eqn: micro-part}
    \\
    \pa _s \Falg 
    &= \Lalg \Falg -\cM^{1/2} \dcm \tFm + \f1\es \cs^{-3/2} \cQnon,
   \label{eqn: alg-part}
\end{align}
\end{subequations}
where $\cLEs, \Lmic, \Lalg$ are defined in~\eqref{def: cLEs}, \eqref{def: Lmic}, \eqref{def: Lalg} respectively. 

\begin{proof}[Proof of Theorem \ref{thm:WFmFalg}]

Let $ k \geq 2 d +1 $.  Let $(\tw, \tFm, \Falg) \in L^{\infty}(0, T;  \cXb^k \times \cEbl^k \times \cAbl^k )$. If $\tw$ solves \eqref{eqn: split-tw} (i.e. \eqref{eqn: macro-part}), then from Section \ref{sec: FM}, $\tFM = \cFM (\tw)$ solves \eqref{eqn: tFM}. Together with $\tFm$ solving \eqref{eqn: split-tFm} (i.e. \eqref{eqn: tFm}), the beginning of Section \ref{sec: mac-mic} shows $\tFexp = \tFM + \tFm$ solves \eqref{eqn: tFexp}. Section \ref{sec: exp-alg} then proves this is equivalent to $\hFexp = \cMM ^{1/2} \tFexp$ solving \eqref{eqn: hFexp}. And together with $\Falg$ solving \eqref{eqn: split-Falg} (i.e. \eqref{eqn: Falg}), we know $\hFalg = \cs ^{-3/2} \Falg$ solves \eqref{eqn: hFalg}, and thus $\hF = \hFexp + \hFalg$ solves the perturbation equation \eqref{eqn: hF}. From Section \ref{sec: hF}, we know $F = \cM + \hF$ solves \eqref{eqn: self-similar-boltzmann}. In summary, the solution we created as
    \begin{align*}
        F = \cM + \hF, \quad \hF =  \cs ^{-3/2} \Falg + \cMM ^{1/2} (\tFm + \cFM (\tw)) 
    \end{align*}
    indeed solves \eqref{eqn: self-similar-boltzmann}. Using the embedding 
    \eqref{eq:linf_Y_point}, we obtain $ |D^{i} \hF| \les \ang X^{- \f{\eta+3}{2}}$ for any $0\leq 1 \leq k-2d$. Thus, $F =\cM + \hF \in  C^{k-2d-1} $.
\end{proof}

Once a nontrivial global-in-time smooth solution is found to the self-similar equation \eqref{eqn: self-similar-boltzmann}, with a change of variable, it becomes a smooth solution to \eqref{eqn: Boltzmann} that blows up at time $T = 1$.

\subsection{Functional spaces and weighted derivatives}

First, let us introduce several norms for functions of the $V$ variable. 
\begin{definition}[Weighted norm in $V$]
	We define the $\vc$-weighted $L ^2 (\vc)$ norms for a function $\gc (t, X, \vc)$: 
    \begin{align*}
        \norm{\gc} _{\LLl (\vc)} ^2 := \norm{\ang \vc ^\f\ell2 \gc} _{\LL (\vc)} ^2 = \int _{\R ^3} \ang \vc ^\ell |\gc (\vc)| ^2 \dvc.
    \end{align*}
    We extend this to functions in $L ^2 (V)$, but still weighted in terms of $\vc = (V - \bu) / \cs$:
	\begin{align}\label{eqn:norm:L2l_V}
		\norm{g} _{\LLl (V)} ^2 := \norm{\ang \vc ^\f\ell2 g} _{\LL (V)} ^2 = \int _{\R ^3} \ang \vc ^\ell |g (V)| ^2 \dV.
	\end{align}
    
	Similarly, we define weighted (homogeneous) Sobolev norms
	\begin{align*}
    	\norm{g} _{\Hsdl (V)} ^2 := \norm{\ang \vc ^\f\ell2 g} _{\Hsd (V)} ^2  \, ,\quad 
		\norm{g} _{\Hsl (V)} ^2 &:= \norm{\ang \vc ^\f\ell2 g} _{\Hs (V)} ^2
        = \norm{\ang \vc ^\f\ell2 g} _{L^2 (V)} ^2
        + \norm{\ang \vc ^\f\ell2 g} _{\dot{H}^{\nu/2} (V)} ^2 \, .        
	\end{align*}
\end{definition}

We have the following equivalence of norm from \cite[Proposition 2.1]{AMSY}, 
which allows us commute the fractional derivative and $\vc$-weight.
\begin{lemma}\label{lem:V_weight_norm}
For any $s \geq 0 , \ell \geq 0$, we have 
\[
 \| f \|_{H^{2s}_\ell(\vc)}^2 
 \asymp_s  \| \ang {\na_\vc}^{s}  ( \ang \vc^{ \ell/2} f ) \|_{L^2}^2
 \asymp_{\ell} \| \ang{ \vc}^{\ell/2} \ang{\na_\vc}^{s} f \|_{L^2}^2 
 =  \|  \ang{\na_\vc}^{s} f \|_{L^2_{\ell}}^2
 \,  , 
\]
where we define $ \ang {\na}^{s} f$ via the Fourier transform 
$ \wh{\ang {\na}^{s} f}(\xi) = (1 + |\xi|^2)^{s/2} \hat f(\xi)$.
\end{lemma}

\begin{definition}[Triple norm]
    Recall $\cM (s,X,V) = \mu (\vc) = (\kp / 2 \pi ) ^{3/2} \expo{- \kp _2 |\vc| ^2}$, with
    \begin{align*}
        \vc := \f{V - \bu}{\cs}.
    \end{align*}
    For a function $g$, we define the collision norm in $V$ as
    \begin{align}
        \label{eqn: norm_sig}
        \bal
            \triple{g}_{\cM}^2 &:= \int _{\R ^3} \int _{\R ^3} \int_{\Ss^2} |V-W|^\g b(\cos \theta) \cM(W) | g(V') - g(V)|^2 \dsigma \dW \dV \\
            & \qquad + \int _{\R ^3} \int _{\R ^3} \int_{\Ss^2} |V-W|^\g b(\cos \theta) g^2(W) | \sqrt{\cM}(V') - \sqrt{\cM}(V)|^2 \dsigma \dW \dV.
        \eal
    \end{align}
\end{definition}

Very often we will use the triple norm $\triple{\cdot}_{\cM}$ in the $\vc$ variable: the equivalence is the following: %
\begin{align} 
    \label{equiv:M-mu-norms}
    \triple{g} _{\cM} ^2 & = \cs ^{\g+6} \int _{\R ^3} \int _{\R ^3} \int_{\Ss^2} |\vc-\wc|^\g b(\cos \theta) \mu(\wc) | \gc(\vc') - \gc (\vc)|^2 \dsigma \dwc \dvc \nn
\\
    & \qquad + \cs ^{\g+6} \int _{\R ^3} \int _{\R ^3} \int_{\Ss^2} |\vc - \wc|^\g b(\cos \theta) \gc^2(\vc) | \sqrt{\mu}(\wc') - \sqrt{\mu}(\wc)|^2 \dsigma \dwc \dvc \nn
\\
    & =: \cs ^{\g+6} \triple{\gc}_{\mu} ^2
\end{align}

Recall the bounds of the triple norm in $\vc$:
\bseq \label{convert:Triple-L2}
\begin{align}
    \norm{\gc} _{\Hsdg (\vc)} + \norm{\gc} _{\LLgn (\vc)}
    \lesssim
    \norm{\gc} _{\Hsg (\vc)} + \norm{\gc} _{\LLgn (\vc)}
    \lesssim
    \triple{\gc}_{\mu (\vc)}
    \lesssim
    \norm{\gc} _{\Hsgn (\vc)} 
    \asymp
    \norm{\gc} _{\Hsdgn (\vc)} + \norm{\gc} _{\LLgn (\vc)}.
\end{align}
When casted in $V$, the bounds satisfy
\begin{align}
    \cs^{\f{\nu - 3}2} \norm{g} _{\Hsdg (V)}
    + \cs^{-\f32} \norm{g}_{\LLgn (V)}
    \lesssim
    \cs^{-\f{\g + 6}2} \triple{g} _{\cM(V)}
    \lesssim
    \cs^{\f{\nu - 3}2}
    \norm{g} _{\Hsdgn (V)}
    + \cs^{-\f32}
    \norm{g} _{\LLgn (V)},
\end{align}
which simplifies to
\begin{align} 
    \cs^{\f{\g + \nu + 3}2} \norm{g} _{\Hsdg (V)}
    + \cs^{\f{\g + 3}2} \norm{g}_{\LLgn (V)}
    \lesssim
    \triple{g}_{\cM(V)}
    \lesssim
    \cs^{\f{\g + \nu + 3}2}
    \norm{g} _{\Hsdgn (V)}
    + \cs^{\f{\g + 3}2}
    \norm{g} _{\LLgn (V)}.
\end{align}
\eseq 

Following the notations in \cite{AMUXYJFA} and \cite{HTT20}, we introduce the following norm.
\begin{definition}
    \label{def: J1-J1ast}
    We define the functionals
    \begin{align}
        \label{def: J1ast}
        J _{1, \ast} ^{\Phi _\alpha} (g)
        & := \int _{\R ^3} \int _{\R ^3} \int_{\Ss^2} |v-w|^\alpha
        b(\cos\theta)
        \mu(w) \ang{w}^{-\gamma} \abs{g(v') - g(v)}^2 
        \dsigma \dw \dv,
        \\
        \label{def: J1}
        J _{1} ^{\Phi _\alpha} (g)
        & := \int _{\R ^3} \int _{\R ^3} \int_{\Ss^2}|v-w|^\alpha
        b(\cos\theta)
        \mu(w) \abs{g(v') - g(v)}^2 
        \dsigma \dw \dv,
    \end{align}
    where $J _{1} ^{\Phi _\alpha}$ is the first half of the triple norm $\triple{\cdot} _{\cM (V)}$  with $|v-w|^\alpha $
    and $J _{1, \ast} ^{\Phi _\alpha}$ resembles the first half of the triple norm $\triple{\cdot} _{\cM (V)}$  with $|v-w|^\alpha $, and  $\mu(w)$ replaced by $\ang w ^{-\g}\mu(w)$.
\end{definition}

 We will use \emph{weighted norms} associated with a weight function $\vp_1$ introduced in \cite{BCGJVY26,chen2024Euler}
to obtain macro coercivity estimates.  
We recall the following result of the weight $\vp_1$. 

\begin{lemma}[Lemma 4.1 \cite{BCGJVY26}]
    \label{lem:wg}

    There exists a radially symmetric weight $\vp _1$ satisfying $\vp _1 \in C ^{\infty} (\R ^3)$ and 
    \bseq 
    \begin{align}
        \label{eq:wg_asym}   
        \vp _1 (X) &\asymp \ang X, & |\na \vp _1| &\les 1, &
        |D ^\al \vp _1| \les _\al \vp_1
    \end{align}  
    for any multi-index $\al$, and 
    \beq 
    X \cdot \na_X \log \vp_1 
    = O(\ang X^{-2}) + X \cdot \na_X \log (1 + c_3 \ang X)
    = 1 + O(\ang X^{-1}) .
    \eeq 
    \eseq 
\end{lemma}

The estimates in \eqref{eq:wg_asym} are a direct consequences of the definition 
of $\vp_1$ in \cite[eq. (4.4a)-(4.4b)]{BCGJVY26}.

With the above weight, we define the weighted derivatives 
    \begin{align}
    \label{def: Dab}
        D ^{\al, \b} f = \vp _1 ^{|\al|} \cs ^{|\b|} \pa _X ^\al \pa _V ^\b f.
    \end{align}

Next, we define norms that involve derivatives in $X$.

\begin{definition}[Weighted derivatives and $\cX$ norms]
    Let $\al \in \Znonneg ^3$ be a multi-index, and for a function $f = f (X)$ we denote tensors 
    \begin{align}
        \label{def: Dk}
        D ^k f &= \{ D ^{\al, \b} f\} _{|\al| + |\b| = k}, &
        D ^{\le k} f &= \{ D ^{\al, \b} f\} _{|\al| + |\b| \le k}, &
        D ^{< k} f &= \{ D ^{\al, \b} f\} _{|\al| + |\b| < k}, 
    \end{align}
    and with multi-index order $\prec$ and $\preceq$, we define 
    \begin{align}
        D ^{\preceq (\al, \b)} f &= \{ D ^{\al', \b'} f\} _{(\al', \b') \preceq (\al, \b)}, &
        D ^{\prec \al} f &= \{ D ^{\al', \b'} f\} _{(\al', \b') \prec (\al, \b)}.
    \end{align}
    Tensor norms are computed in $\ell ^2$, e.g. $|D ^k f| ^2 = \sum _{|\al| + |\b| = k} \f{k!}{\al!} |D ^{\al, \b} f| ^2$. Finally, for $\eta \in \R$, we define $\cXe$ norm with weight $\eta$ for a scalar function $g$ as  
    \begin{align}
        \label{def: cXe}
        \| g \| _{\cXe} ^2 &:= \int \ang X ^\eta |g| ^2 \dX.
    \end{align}
    Depending on the parity of the index, we define the $\cXe ^{2k}$ norm and $\cXe ^{2k- 1}$ norm for $k \ge 1$ by
    \begin{align}
        \label{def: cXek}
        \| g \| _{\cXe ^{2k}} ^2 &:= \| \vp _1^{2k} \Delta ^k g \| _{\cXe} ^2 + \varpi _{\cX, 2k, \ell} \| g \| _{\cXe} ^2, &
        \| g \| _{\cXe ^{2k- 1}} ^2 &:= \| \vp _1 ^{2k- 1} \na \Delta ^{k - 1} g \| _{\cXe} ^2 + \varpi _{\cX, 2k- 1, \ell} \| g \| _{\cXe} ^2,
    \end{align}
    with large parameter $\varpi _{\cX, k, \ell} > 0$ to be determined in 
    Theorem \ref{thm:coer_est}. This parameter is \emph{different} from that in the $\cEel$-norm \eqref{def: cEel}.
    
    For a vector-valued function $\WW(X)= (\UU, P, B)(X) \in \R^3 \times \R \times \R$ with 
    $X \in \R^3$ and radially symmetric components \footnote{
    $\WW = (\UU, P, B)$ is radially symmetric if $\UU (X) = U (X) \ee _R, \ee_R = \f{X}{|X|}$, and $U, P, B$ are radial scalar functions 
    depending only on $|X|$, 
    } , define
    \begin{align}
        \label{def: cXe2}
        \| \WW \| _{\cXe} ^2 &:= \int \ang X ^\eta \WW ^\top \begin{pmatrix}
            \Id _3 & & \\
            & 1 & \\
            & & 3/2
        \end{pmatrix} \WW \dX.
    \end{align}
    $\cXe^{2k}$ norm and $\cXe ^{2k- 1}$ norm for vector-valued functions are defined similarly by \eqref{def: cXek}.
    $\ang{\cdot, \cdot} _{\cXe^k}$ will be the inner product associated with norm $\cXe^k$.
\end{definition}

We define the critical exponent $\etab$
\begin{align}
    \label{def: etab}
    \etab = -3 + 6(r-1).
\end{align}
Under the self-similar scaling for the density $\rho$:
\footnote{
Using \eqref{eqn: self-similar} with $c_f = 0$ and $\mass$ defined in \eqref{eq:density}, one can show that the self-similar ansatz for density is :
$\mass = (1 - t)^{3 \bcv} \rho( \f{X}{(1-t)^{\bcx}}) $.
}
the exponent $\etab$ can be viewed as weighted $L^2$-critical since the following $\etab$-weighted norm is invariant %
\begin{align} 
    \label{eq:inv_etab}
    \int _{\R ^3} \rho^2 |X|^{\etab} \dX &= \int _{\R ^3} \rho_\lambda ^2 |X|^{\etab} \dX, &
    \text{where } \rho _\lambda (X) = \lambda ^{ 3 \bcv } \rho \left( \f{X}{ \lambda^{\bcx}} \right)
    = \lambda^{  -3(1-\f1r) } \rho \left( \f{X}{ \lambda^\f1r} \right).
\end{align}

\begin{definition}[$\cY$-norms]
    For every $\eta, \ell \in \R$, we define 
\begin{align} 
    & \| g \| _{\cYe} ^2 := \int \ang X ^\eta \| g \| _{L ^2 (V)} ^2 \dX, 
    && \| g \| _{\cYLe} ^2 := \int \ang X ^\eta \triple g _{\cM(V)} ^2 \dX,
    \label{def: cYe}
    \\
    & \| g \|^2 _{\cYel} := \int \ang X ^\eta \| g \| _{\LLl (V)} ^2 \dX, 
    &&\| g \|^2 _{\cYLel} := \int \ang X ^\eta \triple {\ang{\vc}^{\f\ell2} g} _{\cM(V)} ^2 \dX,
    \label{def: cYel}
\end{align}
\end{definition}

For the higher Sobolev norms, we use two variants based on different weighting for the exponential part and the algebraic part.

\begin{definition}[$\cEel ^k$ and $\cAel ^k$ norms]
For $k \ge 0$, $\eta, \ell \in \R$, we introduce $\cEel$ norms as follows:
\beq\label{def: cEel}
\bal 
    \norm{g}_{\cEel ^k} ^2 &:= \| D ^k g \|^2_{\cYe} + \varpi _{k, \ell} 
    ( \ze_{k \ell} \| g \| _{\cY _{\eta, k\ell}} ^2
    +  \| g \| _{\cY _{\eta}} ^2  ),  \\ 
    \norm{g}_{\cELel ^k} ^2 &:= \| D ^k g \|^2_{\cYLe} + \varpi _{k, \ell} (\ze_{ k \ell} \| g \| _{\cY _{\Lam, \eta, k \ell}} ^2 + \| g \| _{\cY _{\Lam, \eta}} ^2).%
\eal
\eeq 
for some constants $\varpi_{k,\ell}, \ze_{k\ell}$ to be chosen in Lemma \ref{lem:L_m_Dalphabeta}, where we define
\beq\label{def: Dk_norm}
|D ^k f| ^2 := \sum _{|\al| + |\b| = k} \f{k!}{\al!} |D ^{\al, \b} f| ^2, 
\eeq 
and we set $\varpi _{0, \ell} = 0$ for consistency $\cEel^0 = \cYe$, $\cELel^0 = \cYLe$.

Let $\ell_0$ to be defined in \eqref{def:ell}. 
For any $\ell \geq \ell_0$ and $k\geq 0$, we introduce
\begin{align}
    \norm{g}_{\cAel ^k} ^2 &:= \one_{k\geq 1} \norm{D^k g}^2 _{\cYel} + \varpi _{\cA, k, \ell} ( \ups_{\cA, (k+1)\ell} \norm{g}_{\cY_{\eta,(k+1)\ell}} ^2 
    + \norm{g}_{\cY_{\eta, \ell_0} }^2)
    \label{def: cAel}.
\end{align}
For the collision norm, instead of using $\cYLel$, which is based on the triple norm, we use the following one based on an isotropic weighted $H ^\f\nu2$ Sobolev norm:
\begin{align} 
    \label{def: cALel}
    \norm{g} _{\cALel} ^2 
    := \int \ang X^{\eta} \cs^{\gamma + 6} \norm{ \ang \vc^{ \f{\gamma + \ell}{2} } \gc}_{H^{\nu/2}(\vc)}^2
= 
     \int \ang X ^\eta
        \B( \cs ^{\g + 3} \norm{g} _{\LLgl (V)} ^2 
        +
        \cs ^{\g + \nu + 3} \norm{g} _{\Hsdgl (V)} ^2 \B) \dX .
\end{align}
Similar to $\cAel ^k$, we define $\cALel ^k$ for $k > 0$ by
\begin{align} 
    \norm{g} _{\cALel ^k} ^2 
    &:= \norm{D ^k g} _{\cALel} ^2 + \varpi _{\cA, k, \ell} 
    ( \ups_{\cA, (k+1)\ell} \| g \| _{\cA _{\Lam, \eta, (k + 1) \ell}} ^2 
    + \| g \| _{\cA _{\Lam, \eta, \ell_0 }} ^2 
    )
     \nn
\\
    &= \varpi _{\cA, k, \ell} \B\{ \ups_{\cA, (k+1)\ell} \int \ang X ^\eta
        \B( \cs ^{\g +3}  \norm{g}_{L ^2 _{\gamma + (k+1) \ell} (V)} ^2 
+ 
        \cs ^{\g + \nu + 3} \norm{g} ^2 _{{\dot{H}_{\gamma+(k+1) \ell}}^\frac{\nu}{2}(V)} \B) \dX  \nn \\
& \qquad  + \int \ang X ^\eta
        \B( \cs ^{\g +3}  \norm{g}_{L ^2 _{\gamma + \ell_0 } (V)} ^2 
+ 
        \cs ^{\g + \nu + 3} \norm{g} ^2 _{{\dot{H}_{\gamma + \ell_0 }}^\frac{\nu}{2}(V)} \B) \dX         
        \B\} \nn
    \\
    \label{def: cALelk}
    & \qquad
    + \int\ang{X}^\eta
         \B( \cs ^{\g +3}  \|D ^k g\| ^2 _{\LLgl (V)} +
       \cs ^{\g + \nu + 3}  \norm{D^k g}^2_{{\dot{H}_{\gamma+ \ell}}^\frac{\nu}{2}(V)}  \B) \dX \,  ,
\end{align}
where the constants $\varpi_{\cA, k, \ell}, \ups_{\cA, (k+1)\ell}$  are chosen in Lemmas \ref{lem:coercB} and \ref{lem:B_Oper_Dab}.
We define $\ang{\cdot, \cdot}_{\cYe}$, $\ang{\cdot, \cdot}_{\cEel ^k}$, and $\ang{\cdot, \cdot}_{\cAel^k}$, \textit{et al} to be the inner product associated with the norm $\cYe$, $\cEel ^k$, and $\cAel^k$. We omit $\ell$ when $\ell = 0$.
\end{definition}

Here, we use $\cE$ to indicate \emph{exp} and 
$\cA$ to indicate \emph{alg}. We will apply $\cE$-norm to estimate the exponential part 
$\Fexp$ and $\cA$-norm to estimate the algebraic part $\Falg$.

We also define the weighted $C^{\infty}$-space 
\beq\label{def:C_infty}
\cXe^{\infty} \teq   \cap_{ k \geq 0}  \cXe^k , \quad 
  \cEel^{\infty} \teq \cap_{ k \geq 0} \cEel^k = \{ f: \| f \|_{\cEel^k} < \infty \} ,
  \quad  \cAel^{\infty} \teq  \cap_{ k \geq 0} \cAel^k = \{ f: \| f \|_{\cAel^k}  < \infty \} \, .  
\eeq

\begin{remark}
    Although we only include the $k$-th derivative and 0-th derivative in $\cEe ^k$ 
    and $\cAe^k$ norms, using Lemma \ref{lem:interpolate-Dk-g}, we control all the intermediate derivatives as well by interpolation.
\end{remark}

By definition and the interpolation \ref{lem:interp_XV},  we have the following simple estimates.
\begin{lemma}\label{lem:compare_YZ}
For any $k_1\leq k_2, \ell_1 \leq \ell_2$, we have 
\[
\bal
  \| f \|_{\cE_{ \eta, \ell_1}^{k_1}}
  & \les_{k, \ell}   \| f \|_{\cE_{ \eta, \ell_2}^{k_2}},
  & \quad   \| f \|_{\cA_{ \eta, \ell_1}^{k_1}}
  & \les_{k, \ell}   \| f \|_{\cA_{  \eta, \ell_2}^{k_2}},  \\
  \| f \|_{\cE_{\Lam, \eta, \ell_1}^{k_1}}
  & \les_{k, \ell}   \| f \|_{\cE_{\Lam, \eta, \ell_2}^{k_2}},
 & \quad   \| f \|_{\cA_{\Lam, \eta, \ell_1}^{k_1}}
  & \les_{k,\ell}   \| f \|_{\cA_{\Lam, \eta, \ell_2}^{k_2}}.
\eal
\]
\end{lemma}

\subsection{Ideas of the proof}\label{sec:idea}

Our analysis builds on the framework developed in \cite{BCGJVY26}  for the Landau equation.  To establish the nonlinear stability of the perturbation and construct global solutions to 
\eqref{def: F},  our argument proceeds in the following steps.

\subsubsection*{\underline{Step 1.} Decomposing the perturbation and the coupling structure.}
\label{sec: step1}

We decompose the perturbation $\hF$ 
into an algebraic-decaying part $\hFalg$ and an exponential-decaying part $\hFexp$, 
and further decompose $\hFexp$ into a macroscopic part $\tFM$, a microscopic part $\tFm$
\eqref{eq:full_decomp} and derive their equations using \eqref{eqn: split-system}.

For $\es$ sufficiently small, the main term in $\Falg$-equation is given by 
\beq\label{eq:idea_Falg}
 \pa_s \Falg = \Lalg \Falg + \mbox{lower order term},
\eeq
which only depends on $\Falg$ and does not depend on $\Fexp$ or $\tw$. 
The linear operator $\Lalg$ contains 
a dissipative operator  $\f{1}{\es} \cB_1$ with a large coefficient $\es^{-1}$. 
The $\Falg$-equation couples with $\tFm$ via an $O(1)$-term $\cM ^{1/2} \dcm \tFm$ in \eqref{eqn: alg-part}.  This decoupled structure allows us to obtain stronger stability estimates for $\Falg$ 
than those for $\Fexp, \tw$. With the stability estimates for $\Falg$ in $\cAel ^k$ norm \eqref{def: cAel}, we may treat 
the $\Falg$-forcing term in the equations for $\Fexp, \tw$ \eqref{eqn: macro-part}, 
\eqref{eqn: micro-part} \emph{perturbatively}. 
Then, the evolutions of $\tFM$ and $\tFm$ are weakly coupled via the kinetic transport term $V \cdot \na_X  F$ and the nonlinear terms. This coupling structure allows us to essentially 
decompose the whole stability analysis into proving the stability of three parts separately:
$\tw, \tFm, \tFM$.

\paragraph{Coupled structure}

To understand the size of perturbation of different parts in terms of $\es$, we derive a simplified model for the full system \eqref{eq:full_system}. 
We simplify the top order linearized operator in \eqref{eq:full_system} as
\bseq\label{eq:heu_size}
\beq\label{eq:heu_size:a}
 \cLEs = - \Id, \quad \cL_{\cM} = -\Id, \quad \cB_1 = - \Id ,
\eeq
and will justify these heuristic by proving their coercivity estimates. 
For bounded linear operators in \eqref{eq:full_system}, we simplfy 
\beq\label{eq:heu_size:b}
 \cF_{\mf{E}} = \Id, \quad  \cPm = \Id, \quad  \cPM = 1, \quad \dc =1, \quad \bcv = 1, 
 \quad \dcm  = 1, \quad  \tdcm = 1 \, ,
\eeq
and 
\beq\label{eq:heu_size:c}
  V \cdot \na_X = \Id , \quad  \cT = \bcx X \cdot \na_X + V \cdot \na_X + \bcv V \cdot \na_V  ,
\eeq
\eseq
and the residual error $\cR_{\cM} = 1$. Moreover, we drop the nonlinear terms 
$\cN, \cQnon$ in \eqref{eq:full_system}. Then we obtain the following schematic ODE system 
for $( \tw, \tFm, \Falg)$:
\[
 \dds \begin{pmatrix} \tw \\  \tFm \\ \Falg \\ 
 \end{pmatrix}
 =
\begin{pmatrix}
-1      &   O(1)     &  O (\es^{-1} )   \\
  O(1)  & - \es^{-1} +O(1) &  O(\es^{-1}) \\
    0 & O(1)  & - \es^{-1} + O(1)
\end{pmatrix} 
\begin{pmatrix} \tw \\  \tFm \\ \Falg \\ 
 \end{pmatrix}
+ \begin{pmatrix} 
0 \\ O(1) \\ 0 
\end{pmatrix} .
\]

To avoid derivative loss, at the top order, we need to use $L^2$-type energy 
with a specific structure $\kp \tw^2 + \tFm^2 +  \es^{-c} \Falg^2$ 
with $c \geq 0$. See (see \hyperref[sec: step4]{\itshape \underline{Step 4}}). 
For any $c \in (1,2)$ and for $\es\ll 1$, using the above ODE and Cauchy-Schwarz inequality, one obtains 
\[
 \f12 \dds ( \kp \tw^2 + \tFm^2 +  \es^{-c} \Falg^2)  
\leq -\f12 ( \kp \tw^2 + \tFm^2 +  \es^{-c} \Falg^2)  + C \es  .
\]
For initial perturbation small enough, the above estimates imply 
\[
  \kp \tw^2 + \tFm^2 +  \es^{-c} \Falg^2 \les \es,
  \quad  |\tw| \les \es^{1/2},  \quad |\tFm| \les \es^{1/2},
  \quad |\Falg | \les \es^{1/2 + c/2}.
\]

Based on the above analysis, we consider the following size of the perturbation.
We will justify \eqref{eq:heu_size:a} by proving coercivity estimates (see 
\hyperref[sec: step2]{\itshape \underline{Step 2}} -- \hyperref[sec: step4]{\itshape \underline{Step 3}}), 
justify \eqref{eq:heu_size:b} by proving boundedness of operators in  \eqref{eq:heu_size:b},
and justify \eqref{eq:heu_size:c} using suitable integration by parts 
to avoid derivative loss (see \hyperref[sec: step4]{\itshape \underline{Step 4}}).

\paragraph{Size of perturbation}

We design the $\cXe^k$ norm
\eqref{def: cXe2} 
to analyze the hydrodynamic fields of the macro-perturbation
$\tw = (\tu, \tp, \tb)$ (see \hyperref[sec: step2]{\itshape \underline{Step 2}}), and the $\cEel^k$ norm (see~\eqref{def: cYe}) to analyze the micro-perturbation; here $k$ indicates the regularity index and $\eta$ indicates the power of $|X|$ in the weight.

Let $\etab$ be the 
critical exponent in  \eqref{def: etab}.  We choose weights with two exponents $\etab$ and $\etau$ with $\etau < \etab$ in order to capture different temporal and spatial decays; 
we choose a parameter $\ell$ for the $\vc$-weight 
in $\cEel^k, \cAel^k$ norm \eqref{def: cEel},
\eqref{def: cAel}; we also  choose two regularity indices $k, k+1$ with $k$ sufficiently large.

\paragraph{Exponential decay estimates}
In the norm with faster-decaying weights indicated by $\etau$,  we aim to establish 
\bseq\label{eq:idea_size}
  \begin{align}
 \| \tw(s) \|_{\cXu^{2k+ 4} }  , \ \| \tFm(s) \|_{ \cEul^{2k+ 4}} & < \es^{1/2- \ssa},
 \quad \| \Falg(s) \|_{ \cAul^{2k+4}} < \es^{ 5/4 - \ssa}, 
 \quad  \s_1 = 10^{-4},  \label{eq:idea_xeta_H}  \\
\| \tw(s) \|_{\cXu^{2k}}  & < \es^{2/3} ,  \label{eq:idea_xeta_L} 
  \end{align}
for any $s \geq 0$. We fix $\ssa >0$ to be a sufficiently small absolute parameter and use $\es^{-\ssa}$ for small $\e_0$ to absorb any large absolute constants. Recall $\es = \e _0 \operatorname e ^{- \om s}$ from 
\eqref{eqn: knudsen-number}.

\paragraph{Relative smallness estimates}

The estimates in \eqref{eq:idea_size} yield non-sharp \textit{spatial} decay estimates for the perturbation at large $|X|$ and are insufficient to close the nonlinear estimates. To overcome this, 
following \cite{BCGJVY26}, we also work in the norms with critical decaying weights indicated by $\etab$ and aim to establish
\footnote{
For $|X|$ sufficiently large, due to the decay of the mass $\rhos (X)$ and variance $\ths (X)$, the 
coercivity estimates obtained from the linear collision operator $\cLM, 
\cB_1$  become much weaker. 
Moreover, since the far-field of the $\etab$-based norm $\cXb^{2k_1}, \cEb^{2k_1}$ ($k _1 = k$ or $k + 2$) is almost invariant under the self-similar scaling (based on identities similar to \eqref{eq:inv_etab}), 
the self-similar scaling fields $\bcx X\cdot\nabla_X + \bcv V\cdot\nabla_V$ in 
$\cT$ \eqref{def: cT} do not generate a damping effect for large $|X|$ in the $\cXb^{2k_1}, \cEb^{2k_1}$-estimates. As a result, we can establish only smallness, rather than decay estimates for the perturbation in the norms in \eqref{eq:idea_etab}. Estimate \eqref{eq:idea_etab} implies that $\trho$ is small \textit{relative} to its profile $\rhos$ and implies \textit{relative smallness} of similar variables 
and their weighted derivatives via the embedding inequalities in Lemma~\ref{lem:prod}. 
}
\beq\label{eq:idea_etab}
    \| \tw(s) \|_{\cXb^{2k+ 4} } , \quad  \| \tFm(s) \|_{\cEbl^{2k+4}} ,
    \quad 
    \| \Falg(s) \|_{\cAbl^{2k+4}}
    < \e _0 ^{ \ssa }, \quad \forall s \geq 0. 
\eeq 
We choose $\e _0$ to be sufficiently small after we fix the parameters $k, \etau, \etab, \ell$.
\eseq

In the $\etau$-based norm, with $\etau < \etab$, we use the stability mechanism from the scaling fields
$ \bcx X \cdot \na_X + \bcv V \cdot \na_V$ in \eqref{eqn: self-similar-boltzmann} 
and the coercivity estimates obtained from the linear collision operator $\cLM, 
\cB_1$, which leads to the exponential decay estimates in \eqref{eq:idea_xeta_L}, \eqref{eq:idea_xeta_H}. 
By contrast, in the $\cXe^{2k_1}$ and $\cEe^{2k_1}$ energy estimates with $\eta>\etab$, 
the scaling fields $\bcx X\cdot\nabla_X + \bcv V\cdot\nabla_V$ induce an \emph{anti-damping effect}, so that
the perturbation in these norms is expected to grow \emph{exponentially fast}.

Therefore, the choice of the functional spaces in \eqref{eq:idea_size} is crucial for establishing
nonlinear stability.

\subsubsection*{\underline{Step 2}. Finite codimension stability of macro-perturbation}
\label{sec: step2}

The macro-perturbation $\tFM$ is governed by the linearized Euler equations around the isentropic imploding profile $(\rhos, \bu, \ps )$. 
Since the linearized operator $\cLEs$ is the same as that in \cite{BCGJVY26}, 
by generalizing the linear stability estimates in  \cite{BCGJVY26}, and applying the splitting method \cite{ChenHou2023a} to the perturbation $\tw = \tw_1 + \tw_2$,  up to lower order terms, 
in Sections \ref{sec:lin_macro}, \ref{sec:fix_pt}, we establish
\footnote{
In both estimates \eqref{eq:idea_macro_EE}, 
we have the same term $ C  \es^{-2 - \ssa} \| \Falg \|_{\cALul^{2k+4}}^2$ in the upper bound 
with \emph{lower bar} $\etau$.
}
\bseq\label{eq:idea_macro_EE}
\begin{align}
   \f{1}{2} \dds \| \tw_1 \|_{\cVu^{2k_1} }^2 
  & \leq - ( \lam_1 - C \es^{\ssa}) \| \tw_1 \|_{\cVu^{2k_1} }^2  
   +  \B\la  \tw_1,  (  - \cI_1 , - \cI_2, \cI_2)(\tFm) \B\ra_{\cXu^{2k_1}}  \notag \\
 & \quad  + C \es^{-2 - \ssa} \| \Falg \|_{\cALul^{2k+4}}^2
  + l.o.t.,
 \label{eq:idea_macro_EE:a}  \\
   \f{1}{2} \dds \| \tw \|_{\cXb^{2k+ 4} }^2 
   & \leq C_k  \| \tw \|_{\cXu^{2k+ 4} }^2  
   + C_k \es^{ \ssa}  \| \tw \|_{\cXb^{2k+4} }^2  
     +   \B\la  \tw,  (  - \cI_1 , - \cI_2, \cI_2 )(\tFm)  \B\ra_{\cXb^{2k+4}}  \notag \\
     & \quad + C  \es^{-2 - \ssa} \| \Falg \|_{\cALul^{2k+4}}^2
      + l.o.t.,
    \label{eq:idea_macro_EE:b}
\end{align}
\eseq
for $k_1 = k, k+2$, where $\lam_1> 0$ is independent of $k$ and is defined in  \eqref{eq:eta_constraint}, 
and $\cVu^i$ is equivalent to $\cXu^i$ norm \eqref{norm:V}
\[
 \cVu^{2k} = \cXu^{2 k} , \  \| f \|_{\cVu^{2 k + 2}}^2 = \| f \|_{\cXu^{2 (k+2)}}^2  + \vpi'_{k+1, \etau} \| f \|_{\cXu^{2 k }}^2 ,
\]
for some constant $ \vpi'_{k+1, \etau}>0$. See the discussion of decay exponents at the end of this Section, e.g. \eqref{eq:eta_constraint}. 
Note that the $\cXb^{2k+4}$-energy estimates \eqref{eq:idea_macro_EE:b} with the critical exponent $\eta=\etab$ do not contain any damping terms.  It is therefore important that the upper bound in \eqref{eq:idea_macro_EE:b} 
involves the $\etau$-norm $C_k \|\tw \|_{\cXu^{2k+4}}^2$ rather than $C_k \|\tw \|_{\cXb^{2k+4}}^2$, since the former will be shown to decay exponentially fast in time \eqref{eq:idea_size}.
Since $\es^{ \ssa}$ is integrable in time, 
by Gr\"onwall, the second term $C_k \es^{ \ssa}  \| \tw \|_{\cXb^{2k+4} }^2$ 
only amplifies the norm $ \| \tw \|_{\cXb^{2k+4} }^2$ by some absolute constant.

We emphasize that in \eqref{eq:idea_macro_EE:b}, it is crucial that the large factor 
$\es^{-2-\ssa}$ is associated with the $\etau$-norm $ \| \Falg \|_{\cALbl^{2k+4}}^2$ 
rather than the $\etab$-norm $ \| \Falg \|_{\cALul^{2k+4}}^2$. 
For the former term, we have much stronger dissipative estimates using \eqref{eq:idea_alg_EE}.

The perturbation $\tw_2$ captures the potential unstable modes and is small relative to $\tw_1$.
We treat it as a sufficiently smooth forcing, 
and discuss its estimate in \hyperref[sec: step6]{\itshape \underline{Step 6}}.

\subsubsection*{\underline{Step 3}. Full stability of micro-perturbation $\tFm$
and $\Falg$ } \label{sec: step3}

To control the micro-perturbation $\tFm$, we use the coercivity estimates of 
the linear collision operator $\cLM$ defined in \eqref{def: cLM}, inspired by 
\cite{AMUXYJFA}.

Since we remove the cubic-velocity term $ \dcm \tFm$ from the $\tFm$-equation \eqref{eqn: micro-part}, which behaves like  $|\vc|^3 \tFm$,  using the small parameter $\es$ in \eqref{eqn: knudsen-number}, we treat the transport term $ V \cdot \na_X $ in 
\eqref{def: cT} as a perturbation of the coercive linear part.
However, since the density and temperature decay spatially, these coercivity estimates weaken for large $|X|$. In this region, we instead combine the coercivity of $\cLM$ and the stability effects generated by the scaling fields $ \bcx X \cdot \na_X + \bcv V \cdot \na_V$ in 
\eqref{def: cT}.
To close the nonlinear estimates, we perform stability estimates in weighted spaces with 
carefully chosen $\vc$-weights. See more discussion in \hyperref[sec: step5]{\itshape \underline{Step 5}}. The equations for $\tFm, \Falg$ \eqref{eqn: micro-part} and \eqref{eqn: alg-part} involves several linear parts. 

 \bit 
\item  In Section \ref{sec:est_Q}, we establish the $\vc$-weighted coercivity estimates 
for $\cLM$ associated with $\tFm$ and $\cB_1$ associated with $\Falg$.

\item In Section \ref{sec:cT}, we estimate the transport term $\cT$, and treat it 
as a perturbation to the coercive parts.

 \eit

We control other linear terms perturbatively. With these estimates,  in Section \ref{sec:lin_micro:exp} and \ref{sec:fix_pt}, 
for $\eta = \etau, \etab$, we establish the linear stability estimates 
for the exponential-decaying part $\tFm$:
\begin{align}\label{eq:idea_micro_EE}
  \f{1}{2} \dds \| \tFm \|_{\cEel^{2k+4} }^2 
   & \leq - ( 2 \lam_{\eta} -  C_k \es^{\sLam} )  \| \tFm \|_{\cEel^{2k+4} }^2 
   - \f{ \bCg }{16 \es} \| \tFm \|_{\cELel^{2k+4}}^2
   +  \f{C_k}{ \es}  \| \Falg \|_{ \cALel^{2k+4} }^2
 -   \la  \tFm ,  V \cdot \na_X \tFM  \ra_{\cEe^{2k+4}}    \notag \\ 
 & \qquad + 
 \es^{-1} \la \cN( \Fexp, \Fexp) , \tFm \ra_{\cEel^{2k+4}} +    C\es  +  l.o.t. \, ,  
\end{align}
with  $\lam_{\eta}  $  independent of $k$  \eqref{eq:eta_constraint:c}:
\[
\lam_{\eta} = \f{\bcx}{4} (\etab- \eta) \geq 0, \quad \eta \in \{ \etau, \etab \}.
\]
where $\bCg > 0, \sLam >0$ depends on $\gamma, \nu$,  The term $\f{1}{\es} \| \tFm \|_{\cELel^{2k+4}}^2$ is from the coercivity estimates of $\cLM$, and \textit{l.o.t.} denotes lower order terms that can be treated perturbatively.
The term $C \es$ is from the estimate of the error term 
$\cPm(\cMM^{-1/2} \RM)$ in  \eqref{eqn: micro-part}. We refer to \eqref{def: cYe} for the definition of the norms $\cEel^k, \cELel^k$. Similar to \eqref{eq:idea_macro_EE:b}, the $\cEbl^{2k+4}$-energy estimate, i.e. \eqref{eq:idea_micro_EE} with $\eta= \etab$,  does not contain any damping terms of the form $- C \| \tFm \|_{\cEb^{2k+4}}^2 $.

For the algebraic-decaying part $\Falg$, 
 in Section \ref{sec:lin_micro:alg} and \ref{sec:fix_pt}, 
 for $\eta = \etau, \etab$, we establish the linear stability estimates  for the exponential-decaying part $\Falg$:
 \begin{align}\label{eq:idea_alg_EE}
  \f{1}{2} \dds \| \Falg \|_{\cAel^{2k+4} }^2 
   & \leq - (2 \lam_{\eta} - C_k \es^{\ssa})  \| \Falg \|_{\cAel^{2k+4} }^2  
   -  \f{ \clam }{ 4 \es}  \| \Falg \|_{\cALel^{2k+4}}^2 
    \notag  \\
 & \quad +  \es^{-1} \cs^{-3/2} \la \cQnon,  \Falg  \ra_{\cAel^{2k+4}} +   
 C_k \es^{ \f{1-\om}{1 + \om} - \ssa } \| \tFm \|_{\cELel^{2k+4}}^2 + l.o.t.  ,
\end{align}
where $\cQnon$ denotes the nonlinear terms in \eqref{eqn: alg-part}, and the quadratic term involving $\cB_1$-operator is non-negative. 

We remark that the algebraic-decaying part $\Falg$ 
evolves following \eqref{eq:idea_Falg}. Thanks to the coercive properties of $\cB_1$,  $\Falg$ satisfies \emph{full} stability (i.e. $\cB_1$ has only trivial kernel). %
An important difference between the estimates for $\tFm$ and 
for $\Falg$ is that the estimates $\Falg$ \emph{do not} contain the error term $\RM$ in \eqref{eqn: micro-part}. Such a structure allows us to obtain much 
smaller estimates for $\Falg$ than those for $\tFm, \tw$ in \eqref{eq:idea_size}.

\subsubsection*{\underline{Step 4}. Coupled estimates of macro and micro-perturbation}
\label{sec: step4}

The equations for the macro $\tFM$ and micro $\tFm$ perturbations are coupled via the transport term $V \cdot \na_X$, which could potentially lead to a loss of derivatives. 
See estimates \eqref{eq:idea_macro_EE} and~\eqref{eq:idea_micro_EE}. 

In Section \ref{sec:EE_top}, we show that the cross term in \eqref{eq:idea_macro_EE} can be rewritten as  
 \beq\label{eq:idea_top_cross}
        \B\la  \tw_1,  (  - \cI_1 , - \cI_2, \cI_2 )(\tFm)  \B\ra_{\cXe^{2k_1}} 
=  \f{1}{\kp}  \la  \td \cFM (\tw _1) ,  V \cdot \na_X \tFm  \ra_{ \dot \cEe^{2k_1}}  + l.o.t.  , 
\quad k_1 =k , \ k + 2, 
 \eeq
 up to lower order terms that can be bounded perturbatively; here $\cFM (\tw _1)$ is the macro-perturbation with hydrodynamic fields $\tw_1$. 
To avoid loss of derivatives, at the top order weighted $H^{2k+4}$ estimates, we choose a specific energy norm
$\kp \| \tw_1 \|_{\dot \cXu^{2k+4} }^2
+  \| \tFm \|_{ \dot \cY_{\etau} ^{2k+4}}^2$
which satisfies 
\[
\kp \| \tw_1 \|_{\dot \cXu^{2k+4} }^2
+  \| \tFm \|_{\dot \cY_{\etau} ^{2k+4}}^2
 = \sum_{|\al| + |\b| =2k+4} \int   \vp_{k, \etau}(X) ( | D^{\al, \b} \cFM (\tw _1) |^2 + | D^{\al, \b} \tFm|^2 ) \dX \dV+ l.o.t.
\]
for some weight $\vp_{k ,\etau}$, where \textit{l.o.t.} contains terms involving $X$-derivatives of order at most $2k+3$.
Similarly, we estimate $\kp \| \tw \|_{\dot{\cX}_{\etab}^{2k+4} }^2 +  \| \tFm \|_{\dot \cY_{\etab}^{2k+4}}^2$ to close the energy estimates \eqref{eq:idea_macro_EE:b} and \eqref{eq:idea_micro_EE} with $\eta =\etab$.  The above structure allows us to combine 
the estimates of the cross terms in \eqref{eq:idea_macro_EE} and \eqref{eq:idea_micro_EE} and to perform integration by parts,
thereby transferring the $X$-derivatives onto the weight.

\subsubsection*{\underline{Step 5}. Estimate of nonlinear terms}
\label{sec: step5}

We treat the nonlinear terms $\cN, \cQnon$ defined in 
\eqref{def: cN}, \eqref{eq:full_system} as a small perturbation of the linear coercive part. 
One of the difficulty is that 
the factor $\f{1}{\es} \to \infty$ as $s \to \infty$ amplifies the nonlinear terms.  Following the important ideas in \cite{BCGJVY26},
we control the nonlinear terms using the smallness of the norm with the critical exponent $\etab$ in \eqref{eq:idea_etab} 
and the faster decay of the macro-perturbation \eqref{eq:idea_xeta_L} 
in lower order norm.

\paragraph{The $\vc$-weight}
To close the nonlinear estimates for $\cN( \tFexp, \tFexp)$ in \eqref{eqn: split-tFm} using the trilinear estimate in \eqref{eqn: amuxy-est1}, we can introduce the $\vc$-weight in the energy norm. Suppose that $k$ is the regularity index for the top-order energy estimate. We introduce the 
$\vc$-weighted $L^2$ norm $\| g \|_{\cY_{\eta, k \ell}}$ to the  $\cEel^k$  energy norm in \eqref{def: cEel}. 
By the interpolation Lemma \ref{lem:interpolate-Dk-g}, the $\| g \|^2_{\cEel^k}$ energy norm controls the following hierarchy of weighted norms:
\[
\int \ang X^{\eta} \ang \vc^{ (k-i) \ell} | D^{\leq i} g |^2 \dX \dV, \quad 0\leq i\leq k-1.
\]
For the top order estimates, it is important to use the \emph{unweighted} $\cYe$ norm so that we can use orthogonality of the projection $\cPm, \cPM$ defined in \eqref{def: proj}. We can choose the same $\ell$ for the lower-order norms 
\[
\ell > \gamma + \nu , 
\]
as in \cite{AMUXYhard}, so that $ \cEel^i$-norm is stronger than the 
$i-1$-level triple norm  $\triple{\cdot}_{\cM(V)}$ \eqref{eqn: norm_sig}. %

Using $\Fexp = \tFm + \tFM$, we decompose the nonlinear term in \eqref{eq:idea_macro_EE} as
\footnote{
Note that $\cN$ is a bilinear operator and $\Fexp = \tFm + \tFM$.
}
\begin{align}\label{eq:idea_decom_N}
   \la \cN(\Fexp, \Fexp), \tFm \ra_{\cEel^{2k+4}} & : = 
   \sum_{ p, q \in \{\msf{m} ,\msf{ M} \} }    \la \cN( F_p, F_q) , \tFm \ra_{\cEel^{2k+4}}      
 :=     \cN_{p, q } .
\end{align}

The trilinear terms  $\cN_{\msf {Mm} } , \cN_{\msf {mm}},  \cN_{\msf {mM}}$ involve at least two copies of $\tFm$. We estimate them using the dissipative terms $\| \tFm\|_{\cELel^{2k+4}}$,  the energies for $\tFm, \tFM$, and the crucial smallness for $\tFm, \tFM$ in the $\etab$-norms \eqref{eq:idea_etab}. The third term $\cN_{\msf{MM}}$ only involves one copy of $\tFm$. We cannot apply the above estimates since the dissipative term for $\tFM = \cFM(\tw)$ in the estimate \eqref{eq:idea_macro_EE} 
only has a $O(1)$ damping coefficient instead of $\es^{-1}$.

To overcome this difficulty, 
we follow \cite{BCGJVY26} and  estimate the perturbation in a lower order 
weighted Sobolev norm \eqref{eq:idea_xeta_L},
which provides an extra smallness $\es^{2/3}$ compared to $\es^{1/2-}$. 
We establish 
\footnote{
Let $\tFM= \cFM(\tw)$ be the macro-perturbation with hydrodynamic fields $\tw$. %
From estimate \ref{eq:macro_UPB_est:b}, we have the equivalence $\| \tFM \|_{\cEe^k} \asymp_{k, \eta} \| \tw \|_{\cXe^k}$.
}
\beq
\bal
\left|
    \f{1}{\es} \la \cN(\tFM, \tFM), \tFm \ra _{\cEel^{{2k+4} }}  
\right| \les & \f{1}{\es} 
\| \tFM \|_{ \cEul^{2k}}
\| \tFM \|_{ \cEul^{2k+4}} 
\| \tFm \|_{\cELel^{2k+4}} 
\les \f{1}{\es} 
\| \tw \|_{\cXu^{2k}}
\| \tFM \|_{\cEul^{2k+4}} 
\| \tFm \|_{\cELel^{2k+4} } 
\\
\overset{ \eqref{eq:idea_xeta_L}}{\les} &
\es^{-1/3}  
\| \tFM \|_{\cEul ^{2k+4}} 
\| \tFm \|_{\cELel^{2k+4} }
\les \es^{1/6} \left(
    \es^{-1} \| \tFm   \|_{\cELel^{2k+4} }^2 
    + \| \tFM \|_{\cEu^{2k+4}}^2 
\right),
\eal 
\label{eq:idea_non}
\eeq
for $\eta = \etau$ and $\etab$. This allows us to treat the nonlinear term perturbatively. 
Using similar ideas and developing $\vc$-weighted trilinear estimates 
for $\cQ$, we estimate the noninear terms 
$\cQnon$ in \eqref{eqn: alg-part} and \eqref{eq:idea_alg_EE}.

\subsubsection*{\underline{Step 6}. Construction of global solutions 
to \eqref{eq:full_system}}
\label{sec: step6}

We construct a global solution to \eqref{eq:full_system}, which satisfies  estimates \eqref{eq:idea_size}, by combining the a priori estimates established in previous steps and using a fixed point argument. To avoid the potential unstable directions and estimate $\tw_2$ in \hyperref[sec: step2]{\itshape \underline{Step 2}}, we 
use an finite codimension stability argument similar to 
\cite{BCGJVY26,chen2024Euler,chen2024vorticity,ChenHou2023a,chen2026eulerII} by splitting the equations, applying Duhamel's formula, and backward-in-time semigroup estimates for $\tw_2$; see \eqref{eq:W2_form}. We consider initial data small enough (relative to $ \e_0 = \d$) in the norms in \eqref{eq:idea_size} and  prove \eqref{eq:idea_size} using a bootstrap argument. Define 
\beq\label{eq:idea_energy}
\bal
  E_{k+2, \etau} & = \kp \| \tw_1 \|_{\cVu^{2k+4}}^2 + \| \tFm \|_{\cEul^{2k+4}}^2 
  + \es^{ - 3/2 }  \| \Falg \|_{\cAul^{2k+4} }^2 ,  \\
    E_{k+2, \etab} & =\kp \| \tw \|_{\cXb^{2k+4}}^2 + \| \tFm \|_{\cEbl^{2k+4}}^2 
  + M  \| \Falg \|_{\cAbl^{2k+4} }^2 , 
  \eal 
\eeq
for some large coupling parameter $M$ to be chosen. We combine estimates \eqref{eq:idea_macro_EE:a} and \eqref{eq:idea_micro_EE} with $\eta =\etau$ and estimates in \hyperref[sec: step4]{\itshape \underline{Step 4}}, \hyperref[sec: step5]{\itshape \underline{Step 5}} to obtain 
\beq\label{eq:idea_xeta_EE}
\bal
  \f{1}{2} \dds E_{k+2, \etau} 
  \leq ( -  \lam_1 + l.o.t) E_{k+2, \etau} - \f{ \bCg }{32 \es} \| \tFm \|_{\cELul^{2k+4}}^2 
 -  \f{\clam}{ 8 \es} \cdot \es^{-3/2} \cdot
 \| \Falg \|_{\cALul^{2k+4}}^2
  + C_k \es .
  \eal
\eeq
We combine \eqref{eq:idea_macro_EE:b} and \eqref{eq:idea_micro_EE} with $\eta = \etab$ and estimates in \hyperref[sec: step4]{\itshape \underline{Step 4}}, \hyperref[sec: step5]{\itshape \underline{Step 5}} to obtain 
\[
   \f{1}{2} \dds E_{k+2, \etab} 
 \leq C_k E_{k+2, \etau} 
 + C_k \es E_{k+2, \etab}
 -  \f{ \bCg  }{32 \es} \| \tFm \|_{\cELbl^{2k+4}}^2
 - \f{\clam}{ 8 \es}  \cdot 
  \| \Falg \|_{\cALbl^{2k+4}}^2
 + \es^{-2 - \ssa}   \| \Falg \|_{\cALul^{2k+4}}^2
  +C_k \es  ,
\]
where the first $\cB_1$-quadratic term is dissipative and negative. See Lemma \ref{lem:B_Oper_Dab}.
We treat 
$\es^{-2 - \ssa}   \| \Falg \|_{\cALul^{2k+4}}^2$ as a force term, and its integration is bounded due to 
the estimate \eqref{eq:idea_xeta_EE}. 
 These estimates imply $E_{k+2, \etau} \les_k \es, E_{k+2, \etab} \les_k   \d^{4 \s_1 }$ and improve estimate \eqref{eq:idea_xeta_H}. 
\footnote{
We have $\es = \e _0 \operatorname e^{-\om s }$ \eqref{eqn: knudsen-number} and choose $\lame > \om$ \eqref{eq:eta_constraint}.
}

\paragraph{Extra smallness of $\| \tw_1\|_{\cXu^k}$}

With the above top order estimates, we have an improved estimate at lower order. 
Since $\lame > \om$, we obtain the smallness of dissipation from estimate \eqref{eq:idea_xeta_EE}:
\beq\label{eq:idea:diss}
\int_0^s  \e_{\tau}^{-\f{9}{10} } \B( \f{1}{\e_{\tau}} \| \tFm(\tau) \|_{\cELul^{2k+4}}^2
+   \e_{\tau}^{-5/2}  \| \Falg(\tau) \|_{\cALul^{2k+4}}^2  \B) 
  \les \d^{ \f{1}{10}}.
\eeq

By bounding the cross term in \eqref{eq:idea_macro_EE:a} with $k_1 = k$, we obtain
\beq\label{eq:idea_xeta_EE_L}
    \f{1}{2} \dds \| \tw_1 \|_{\cXu^{2k}}^2 
    \leq - (\lame - C \es^{\ssa} ) \| \tw_1 \|_{\cXu^{2k} }^2  
    + C \es^{-\ssa} \| \tFm \|_{\cELul^{2k+4}}^2
    + C \es^{-2- \ssa}  \| \Falg \|_{\cALul^{2k+4}}^2
    + C_k \es^2 ,
\eeq
where the last term $C_k\es^2$ arises from estimating terms introduced by the profile modification in \eqref{def: cs}, \eqref{def: rhos-ths-ps}, and is negligible compared to other terms. %
By estimating $\es^{-4/3} \| \tw_1 \|_{\cXu^{2k} }^2$ using \eqref{eq:idea_xeta_EE_L} and exploiting  the smallness of dissipation terms \eqref{eq:idea:diss}, 
we improve \eqref{eq:idea_xeta_L}.

Using the above global estimates and a fixed point argument, we choose the initial perturbation carefully from a finite co-dimension set to ensure positivity of initial data and prove Theorem \ref{thm:blowup}.

\begin{remark}[Size of the perturbation]\label{rem:size_choice}

We can relax the smallness requirement in \eqref{eq:idea_xeta_L} to $\| \tw_1 \|_{\cXb^{2k}} < \es^{1/2+ c}$ for any small $c>0$. 
Accordingly, the coupling constant $\es^{-3/2}$ for $\| \Falg \|_{\cAel^{2k+4}}^2$
in the energy \eqref{eq:idea_energy} can be chosen as $\es^{-1 - 2 c}$ with $c>0$
so that we can establish better estimates for $\| \Falg \|_{\cAel^{2\kk+4}}$ 
than $\| \tw_1 \|_{\cXe^{2k} }$ \eqref{eq:idea_size}. 
This allows us to treat $  \f1\es  \cM^{-1/2} \cK _1 (\Falg)$ 
with a large coefficient $\es^{-1}$ in $\tw$-equation \eqref{eqn: macro-part} perturbatively.
\end{remark}

\begin{remark}[Well-posedness for $C^{\infty}$-solution and $k$-independent estimates]
\label{rem:LWP_Cinfty}
We prove local well-posedness of the perturbation around the local Maxwellian 
in some weighted space, and show that the nonlinear term of perturbation 
is small compared to the linear dissipation term, such as
$ - \f{\bCg}{16 \es}   \| \tFm \|_{ \cELbl^k}^2 $ in \eqref{eq:idea_micro_EE} with $\eta = \etab$.  In general, 
 the $\vc$-weighted $H^k$ nonlinear estimates take form 
\[
C_k \es^{-1} E_{\kka, \etab}^{1/2} (  \| \tFm \|_{ \cELbl^k}^2 + \| \Falg \|_{\cALbl^k}^2  ) + l.o.t.
\]
for some small $\kka > 0$. For a fix $k$, by choosing small initial perturbation 
and proving the stability, we have $C_k E_{\kka, \etab} < \f{\bCg}{16 }$ 
and absorb the nonlinear term.  However, to propagate $C^{\infty}$-smoothness of the solution 
we require smallness of  $C_k E_{\kko, \etab}$  for every $k$. For this reason, we isolate the top order terms in coercivity estimates (see Lemma \ref{lem:B-bound-J1-ast}) and in various nonlinear estimates  using Leibniz rule (see Lemmas \ref{lem:weigh-N_exp}, \ref{lem:commut-weight-derivII}, \ref{lem:D-Qalg},
\ref{lem:Tonon-strong}), and obtain \emph{$k$-independent constants} 
$C_k = C$ in these estimates for the top order terms. 
These lead to additional technical estimates. 
Note that  these estimates are \emph{only} used in the local-well posedness in Section \ref{sec:LWP},
and we do not need them for the nonlinear stability estimates used to construct the blowup solution. 
In particular, to construct $C^k$ blowup solution with any $k$, these $k$-independent estimates are not needed.

Moreover, these $k$-independent technical estimates can be avoided if one establishes 
a more general, non-perturbative local well-posedness theory to the split-system \eqref{eqn: split-system}. 
\end{remark}

\subsubsection{Range and Choice of the parameters}

Let $\om$ be defined in \eqref{def: om}. For $\g \in (\sqrt{3}, 2]$ and $ r \in  ( r_*- 0.01 , r_*)$ with $r_*  = 3 - \sqrt{3}$, we have 
the following inequality regarding these parameters
\beq\label{eq:para_bd}
 1.25< r < 1.3,  \quad 0 < \om \leq 5 \cdot \f{2 - \sqrt{3}}{3 - \sqrt{3}} -1 < 0.06 .
\eeq

The choice of parameters $ \lame, \etau$ in the above steps are similar to those in \cite{BCGJVY26}. 
Recall the definition of $\om$ \eqref{def: om}, $\bcx$ \eqref{eqn: self-similar-constants}, and 
$\etab = -3 + 6(r-1)$  \eqref{def: etab}.  We choose $\etau$ 
with the following properties 
\bseq\label{eq:eta_constraint}
\begin{align}
 \f{\bcx}{4} (\etab - \etau)  & > \om > 0,  \label{eq:eta_constraint:a} \\ 
  \etab - \etau & \leq  \f{(1 + \om) r}{2} \le (1 - \om) r.
  \label{eq:eta_constraint:b} 
\end{align}
From \eqref{eq:para_bd}, it is not difficult to see that the constraints for $\etau$ form a non-empty interval.

We define the related decay exponents $\lame$, $\lam_{\eta}$ 
and choose  $\lam_1$ close to $\lame$ such that 
\beq 
    \lame := \f{\bcx}{4} (\etab - \etau), %
    \quad \lam_{\eta} := \f{\bcx}{4} (\etab - \eta), \quad 
    \om  <  \lam_1   < \lame. 
     \label{eq:eta_constraint:c}
\eeq 
\eseq 

Condition \eqref{eq:eta_constraint:a} implies that $(\om, \lame)$ is not empty. The factor  $\lame$ relates to the spectral gap in the linear stability estimate, for the $\cEu, \cAu$, and $\cXu$ norms, respectively;~see \eqref{eq:idea_macro_EE}, \eqref{eq:idea_micro_EE}, \eqref{eq:idea_xeta_EE}, and Theorem~\ref{thm:coer_est}.  We impose the lower bound on $\etab - \etau$ in \eqref{eq:eta_constraint:a} so that 
the linear damping terms, e.g. $-\lame E_{k+2,\etau}$ lead to decay faster than the error $\es$ \eqref{eq:idea_xeta_EE}. 
\footnote{
If \eqref{eq:eta_constraint:a} does not hold and $\lame < (1/2 - \ell) \om$, estimate \eqref{eq:idea_xeta_EE} implies decay estimate $E_{k+2,\etau}^{1/2}(s) \les E_{k+2,\etau}^{1/2}(0) \cdot \operatorname e^{-  \lame s }$, which is slower than $\es^{1/2 -\ell} = C(\e_0) \operatorname e^{-(1/2-\ell) \om s}$ \eqref{eq:idea_xeta_H}. $\ell$ can be  essentially treated as a small parameter close to $0$.  
}

The upper bounds on  $\etab - \etau$ in \eqref{eq:eta_constraint:b} 
comes from estimate \eqref{eq:idea_non}, where we bound the $\cYb$-estimate of the nonlinear term using the weaker $\cYu$-norm. 
This constraint in used in  Lemma \ref{lem:commut-weight-derivII}. See \eqref{eq:eta_constraint_recall}.

We choose the parameter $\ell$ for the $\vc$-weights \eqref{def: cEel}, \eqref{def: cAel} 
uniformly in  $\gamma, \nu$ and large enough to close the trilinear estimates:
\beq\label{def:ell}
 \ell_0 = 12 + 2 \gamma  + 2 \nu , \quad  \ell = 2 \lla 
 \geq 2 \ell_0,
\eeq 
where $\lla$ is to be chosen in \eqref{def:lla}.

\section{Bounds for collision operators}\label{sec:est_Q}

\subsection{Collections of known trilinear estimates}

First, let us recall several trilinear estimates int the existing literature. Recall $\cQ$ is defined in \eqref{eqn: collision} and $\cN$ defined in (\ref{def: cN}). We introduce 
\begin{align}
    \label{def: Gamma}
    \Gamma (\fc, \gc) &:= \mu ^{-1/2} \cQ (\mu ^{1/2} \fc, \mu ^{1/2} \gc).
\end{align}
Recall the change of variable scaling gives $\cQ (f, g) (V) = \cs ^{\g + 3} \cQ(\fc, \gc) (\vc)$, so 
\begin{align*}
    \cN (f, g)(V) 
    = \cMM ^{-1/2} \cQ (\cMM ^{1/2} f, \cMM ^{1/2} g) (V)
    = \cs ^{\g + \f32} \mu ^{-1/2} \cQ (\mu ^{1/2} \fc, \mu ^{1/2} \gc) (\vc) = \cs ^{\g + \f32} \Gamma (\fc, \gc) (\vc).
\end{align*}

The next proposition recalls known results relevant for this work: 
\begin{proposition}[\cite{AMUXYJFA, HTT20}]\label{prop:trilinear_exist}
    Suppose $\g > -\f32$, $\nu \in (0, 2)$, and $\g \ge -\f32 \nu$, $\ell \ge 0$. Then for $(\fc, \gc, \hc) = (\fc, \gc, \hc)(\vc)$,
    \begin{align}
        \label{eqn: amuxy-est1}
        & \abs*{\ang*{
            \Gamma (\fc, \gc), \hc
        } _{\LL (\vc)} }
    \les \left(  
            \norm{\fc} _{\LLgn (\vc)} \triple{\gc} _{\mu} + \triple{\fc} _{\mu} \norm{\gc} _{\LLgn (\vc)}
        \right) \triple{\hc} _{\mu}, 
\\
        \label{eqn: amuxy-est2}
        & \abs*{\ang*{
            \ang \vc ^\f\ell2 \Gamma (\fc, \gc) - \Gamma (\fc, \ang \vc ^\f\ell2 \gc), \hc
        }_{\LL (\vc)}} 
    \les_\ell  \norm{\fc} _{\LLgn (\vc)} \norm{\gc} _{\LLgl (\vc)} \triple{\hc} _{\mu}.
    \end{align}
    Recall that the triple norm $\triple{\cdot} _{\mu}$ is defined in \eqref{equiv:M-mu-norms}. 
    Moreover, for $k _1, k _2 \ge 0$ satisfying $\f{k _1}2 + \f{k _2}2 = \g + \nu$, $\zeta _1$, $\zeta _2 \ge 0$ satisfying $\zeta _1 + \zeta _2 = \nu$, the following bounds hold:
    \begin{align}
        \label{eqn: tonon-est1}
        \abs*{\ang*{
            \cQ (\fc, \gc), \hc
        }_{\LL (\vc)}} 
&\les_\ell  
  \norm{\fc} _{L ^1 _{\g + \nu} (\vc)} \norm{\gc} _{H ^{\zeta _1} _{k _1} (\vc)} \norm{\hc} _{H ^{\zeta _2} _{k _2} (\vc)}. 
    \end{align}
    We also have the following weighted version: if $\f\ell2 > \f\g2 + 2 + \nu$, $k _1 \ge \g$, and $\f{k _0}2 > \g + 1 + \f32$, then
    \begin{align}
        \label{eqn: tonon-est2}
        \abs*{\ang*{
            \cQ (\fc, \gc), \hc
        }_{\LLl (\vc)}} 
    &\les_\ell  
      \norm{\fc} _{L ^2 _{k _0} (\vc)} \norm{\gc} _{H ^{\zeta _1} _{k _1 + \ell} (\vc)} \norm{\hc} _{H ^{\zeta _2} _{k _2 + \ell} (\vc)} + \norm{\fc} _{\LLgl (\vc)} \norm{\gc} _{\LL _{k _0} (\vc)} \norm{\hc} _{\LLgl (\vc)},
    \end{align}
    where, again, $\f{k _1}2 + \f{k _2}2 = \g + \nu$ and $\zeta _1 + \zeta _2 = \nu$.

      In particular, for $\ell \geq 2\gamma + 6$, by taking $k_0 = 2 \gamma + 6, k_1 = \gamma + 2 \nu, k_2 = \gamma, \ze_1 =\ze_2 = \nu/2$, we have 
    \begin{align}
        \label{eqn: tonon-est3}
        \abs*{\ang*{
            \cQ (\fc, \gc), \hc
        }_{\LLl (\vc)}} 
    &\les_\ell  
      \norm{\fc} _{L ^2 _{\gamma + \ell} (\vc)} \norm{\gc} _{H ^{ \nu/2} _{\gamma + 2\nu+ \ell} (\vc)} \norm{\hc} _{H ^{ \nu/2} _{\gamma + \ell} (\vc)} \, .
    \end{align}
\end{proposition}

\begin{proof}
    The estimates on $\Gamma$ are taken from \cite{AMUXYJFA}. %
    More specifically, \eqref{eqn: amuxy-est1} is from \cite[Lemma 3.4]{AMUXYJFA} and \eqref{eqn: amuxy-est2} is from \cite[Proposition 3.13]{AMUXYJFA}. The estimates on $\cQ$ is from \cite{HTT20}, where
    \eqref{eqn: tonon-est1} is from \cite[lemma 2.2]{HTT20} and \eqref{eqn: tonon-est2} 
    is from \cite[lemma 2.3 (i) and (ii)]{HTT20}. Note that our $k _1, k _2, k_0, \ell, \nu$ represent respectively $2 N _1, 2 N _2, 2 \ell, 2k, 2s$ in the original notations in \cite{AMUXYJFA, HTT20}. Estimate \eqref{eqn: tonon-est3} follows from \eqref{eqn: tonon-est2} by choosing $k_1 = \gamma + 2\nu, k_2 = \gamma, \ze_1 = \ze_2 = \nu/2$,
    and using $\gamma + \ell \geq k_0$. 
\end{proof}

Rescaling the variable $\vc$ to $V$ yields the following corollary.

\begin{cor} \label{cor:N-Q-vc}
Under the same parameter regimes, there exists $\bCN > 0$ such that 
\begin{align}
& \abs*{\ang*{\cN (f, g), h}_{\LL (V)}} 
\le 
  \bCN \cs ^{-3} 
  \left( 
   \norm{f} _{\LLgn (V)} \triple{g} _{\cM} + \triple{f} _{\cM} \norm{g} _{\LLgn (V)}\right) \triple{h} _{\cM}, \label{ineq: nonlinear}
\\
& \abs*{\ang*{
            \ang \vc ^\f\ell2 \cN (f, g) - \cN (f, \ang \vc ^\f\ell2 g), h
        }_{\LL (V)}} 
  \les_{\ell} \cs ^{\f\g2 - \f32} \norm{f} _{\LLgn (V)} \norm{g} _{\LLgl (V)} \triple{h} _{\cM},
  \label{ineq: nonlinear-weight} \, .
    \end{align}
\end{cor}

\begin{proof}
    By \eqref{eqn:chang-v-Q}, the operator $\cN$ defined in~\eqref{def: cN} 
    and $\cQ$  satisfies 
    \begin{align}
        \cN (f, g) (V) = \cs ^{\g + \f32} \Gamma (\fc, \gc) (\vc),        
        \quad 
            \cQ (f, g) (V) = \cs ^{\g + 3} \cQ(\fc, \gc) (\vc) \, .
    \end{align}
    Recall also that by \eqref{equiv:M-mu-norms} and the change of variables, 
    \begin{align*}
        \triple{g} _{\cM} = \cs ^{\f\g2 + 3} \triple{\gc} _{\mu},
    \qquad
      \norm{g}_{\LLl (V)} = \cs ^{3/2} \norm{\gc}_{\LLl (\vc)},
    \qquad
      \norm{g}_{\dot H ^s (V)} = \cs ^{\f32 - s} \norm{\gc}_{\dot H ^s (\vc)}.
    \end{align*}
The proof then follows by applying the previous theorem to $\fc, \gc, \hc$.
\end{proof}

\begin{cor} \label{cor:deriv-Q-L2}

  For any $\ell \geq  12 $ and $k> 2 d + 6$, we have 
\beq\label{eq:Q_op_norm2}
  \| \ang X^{\eta + d/2}  D^{\leq k} \cQ(f, g)  \|_{L^2_{X,V}} 
  \les_{k, \ell} \| f \|_{\cEel^{k+ 3} }  \| g \|_{\cEel^{k+ 3}} .
\eeq
and 
\beq\label{eq:Q_op_norm3}
  \| \ang X^{\eta /2}  D^{\leq k} \cQ(f, \cM)  \|_{L^2_{X,V}} 
  \les_{k } \| f \|_{\cE_{\eta, 12}^{k} }  .
\eeq
\end{cor}

\begin{proof}

Note that $\vc$ in   \eqref{eqn: tonon-est1} can be treated as a Dummy variable.    Using Leibniz rule,  \eqref{eqn: tonon-est1} with $\zeta_2=0, k_2 = 0$,  
\[
L^2_{12}(V) \hookrightarrow L^1_{\g + \nu}(V),  \quad  H^2_{\ell} \hookrightarrow H^{\nu}_{2(\g + \nu)}, \quad 
\nu < 2, \quad  2(\g + \nu) < 8 < \ell  \, ,
\]
\eqref{eqn:chang-v-Q}, $V= \cs \vc + \bu$, 
for a fixed $X$, we obtain
\[
\bal
  \|  D^{\leq k} \cQ(f, g)(X, & \cdot) \|_{L^2(V)}  \les 
  \sum_{i+j \leq k}   \| \cQ( D^{\al} f, D^{\b} g)(X, \cdot) \|_{L^2(V)} 
  \les 
  \cs^{\gamma + 3 + \f32} 
    \sum_{i+j \leq k}   \| \cQ( ( D^{\al} f)^{\circ}, ( D^{\b} g)^{\circ } )(X, \cdot) \|_{L^2(\vc)}  \\
&   \les  \cs^{\gamma + 3 + \f32} \sum_{i +j \leq k} \| (D^i f)^{\circ} \|_{L^2_{12}(\vc) } \| (D^j g)^{\circ} \|_{H^\nu_{\g + \nu}(\vc)} 
    \les   \cs^{\gamma + 3 + \f32}   \sum_{i +j \leq k} \| (D^i f)^{\circ} \|_{L^2_{12}(\vc) }
    \| (D^j g)^{\circ} \|_{H^2_{\ell}(\vc)}  \\
 &  \les \cs^{\gamma +  \f32} 
   \sum_{i +j \leq k} \| D^i f \|_{L^2_{12}(V) }
    \| D^{\leq j+2} g \|_{L^2_{\ell}(V)} 
\eal 
\]

For $k > 2 d + 6$ and $i+j = k$, we have $i  \leq k - d$ or $j \leq k - d$. Using \eqref{eq:linf_Y_point:b}, we prove 
\begin{align*}
  \| \ang X^{\eta + d/2}   D^{\leq k} \cQ(f, g)  \|_{L^2}^2
&\les 
  \sum_{ i+j \leq k}
  \int \ang X^{2\eta + d - d -\eta}
  ( \one_{i\leq k-d }   \| f \|_{\cEel^{k+2}}^2 
   \|  D^{\leq k+2} g  \|_{L^2_{\ell}(V) }^2 
\\
& \hspace{4cm} 
+ \one_{j\leq k-d}  \| D^{\leq k} f  \|_{L^2_{12}(V)}^2
   \| g \|_{\cEel^{k+ 3}}^2) 
   \dX \dV \\
   & \les  \| f \|_{\cEel^{k+3} }^2  \| g \|_{\cEel^{k+ 3}}^2 \, ,
\end{align*}
where we have used Lemma \ref{lem:interpolate-Dk-g} with $(k^{\prime}, k ) \rsa ( i, k+3 )$ and $i\leq k+2$.

If $g=  \cM(X, V) = \mu(\vc)$, using \eqref{eq:DabM} and \eqref{eq:cross_pf2:a}, we bound 
\[
    \| D^{\leq j+2} g(X, \cdot) \|_{L^2_{\ell}(V)}  \les_k \cs^{3/2}.
\]
Following the above estimates, we prove \eqref{eq:Q_op_norm3}
\[
 \| \ang X^{\eta/2} D^{\leq k} \cQ(f, \cM) \|_{L^2}
 \les \int \ang X^{\eta} \| D^{\leq k} f \|_{L^2_{12}(V)} \cs^{2(\gamma + 3)}
 \les  \| f \|_{\cE_{\eta, 12}^k}. \qedhere
\]
\end{proof}

\subsection{\texorpdfstring{$H^k$}{H k} estimates for \texorpdfstring{$\cN$}{N}}

We have some preparatory lemmas. For functions $f, g, m$, we define
\begin{align}
    \label{def: T}
    T (f, g, m)(V)
    :=
    \int_{\R^3}\int_{\Ss^2} |V-W|^\g b(\cos \theta) m(W) \left[ f(W') g(V') -  f(W) g(V)\right]\dW \dsigma .
\end{align}
Recall that $(V', W')$ are the post-collisional velocities defined by
\begin{align*}
    V' = \f{V + W}{2} + \f{|V-W|}{2} \s, \quad W' = \f{V + W}{2} - \f{|V-W|}{2} \s.
\end{align*}
Using $\cMM (W') \cMM (V') = \cMM (W) \cMM (V)$, $\cN$ \eqref{def: cN} can be reformulated using $T$ as
\begin{align}
    \label{eqn: from-N-to-T}
    \cN (f, g) (V) = T(f, g, \cMM^{1/2}) (V),
\end{align}

\begin{lemma}
    \label{lem: T-generic}
    Let $f, g, m, h$ be functions of $V$. We have
    \begin{align*}
        |\la T (f, g, m), h \ra _{\LL(V)}|
        & \lesssim
        \cs^{-3}
        \left( \| f \|_{\LLgn(V)} \triple{g}_{\cM} + \| g \|_{\LLgn(V)} \triple{f}_{\cM}\right) \\
        & \qquad \times
        \left( \| m \|_{\LLgn(V)} \triple{h}_{\cM} + \| h \|_{\LLgn(V)} \triple{m}_{\cM}\right).
    \end{align*}
\end{lemma}

\begin{proof}
    By the pre-post collisional change of variables, we have
    \begin{align*}
        \la T (f, g, m), h \ra _{\LL(V)} 
        = \frac{1}{2} \int_{\R^6}\int_{\Ss^2} |V-W|^\g b(\cos \theta)
        &[f(W') g(V') -  f(W) g(V)] \\
        & \cdot [m(W) h(V) - m(W') h(V')] \dV \dW \dsigma .
    \end{align*}
    Therefore, by Cauchy--Schwarz,
    \begin{align*}
        |\la T (f, g, m), h \ra _V|
        \le \frac{1}{2} A^{\frac{1}{2}} B^{\frac{1}{2}},
    \end{align*}
    where
    \begin{align*}
        A&:= \int_{\R^6}\int_{\Ss^2} |V-W|^\g b(\cos \theta) [f(W') g(V') -  f(W) g(V)]^2 \dV \dW \dsigma,
        \\
        B&:= \int_{\R^6}\int_{\Ss^2} |V-W|^\g b(\cos \theta) [m(W') h(V') -  m(W) h(V)]^2 \dV \dW \dsigma.
    \end{align*}

    Write $\fc(\vc):=f(\cs \vc + \bu)$, $\gc(\vc):=g(\cs \vc + \bu)$. We have
    \begin{align*}
        A & \le 2 \int_{\R^6}\int_{\Ss^2} |V-W|^\g b(\cos \theta) f^2(W) [g(V') -  g(V)]^2 \dV \dW \dsigma
        \\
        & \qquad + 2 \int_{\R^6}\int_{\Ss^2} |V-W|^\g b(\cos \theta) g^2(W) [f(V') -  f(V)]^2 \dV \dW \dsigma
        \\
        & = 2 \cs^{\g+6} \int_{\R^6}\int_{\Ss^2} |\vc-\wc|^\g b(\cos \theta) \fc^2(\wc) | \gc(\vc') -  \gc(\vc)|^2 \dvc \dwc \dsigma
        \\
        & \qquad + 2 \cs^{\g+6} \int_{\R^6}\int_{\Ss^2} |\vc-\wc|^\g b(\cos \theta) \gc^2(\wc) | \fc(\vc') -  \fc(\vc)|^2 \dvc \dwc \dsigma 
        \\
        & \les \cs^{\g+6} \| \fc\|^2_{\LLgn (\vc)} \triple{\gc}^2_{\mu(\vc)}
        +
        \cs^{\g+6} \| \gc\|^2_{\LLgn(\vc)} \triple{\fc}^2_{\mu(\vc)}
        \\
        & = \cs^{-3}
        \left(
        \| f \|_{\LLgn(V)}^2 \triple{g}_{\cM(V)}^2
        +
        \| g \|_{\LLgn(V)}^2 \triple{f}_{\cM(V)}^2
        \right),
    \end{align*}
    where we used Lemma 3.2 in \cite{AMUXYJFA}. By the same argument, with $(f,g)$ replaced by $(m,h)$, we also have
    \begin{align*}
        B \lesssim
        \cs^{-3}
        \left(
        \| m \|_{\LLgn(V)}^2 \triple{h}_{\cM(V)}^2
        +
        \| h \|_{\LLgn(V)}^2 \triple{m}_{\cM(V)}^2
        \right).
    \end{align*}
    Combined with the Cauchy--Schwarz bound, we conclude the proof.
\end{proof}

Next we present the trilinear estimate for the derivatives of $\cN$.

\begin{lemma} \label{lem: dabN}
    Let $f, g, h$ be functions of $V$, and $\al, \b$ general multi-indices and $D^{\al, \b}$ defined in \eqref{def: Dab}. The following holds:
    \begin{align*}
        \abs{\la D ^{\al, \b} \cN (f, g), h \ra _{\LL(V)}} & \les _{\al, \b} \cs^{-3} \triple{h} _{\cM (V)} \\
        & \qquad \times \sum _{k _1 + k _2 \le |\al| + |\b|} \left( 
            \| D ^{k _1} f \|_{\LLgn (V)} \triple{D^{k _2} g}_{\cM(V)} + \triple{D^{k _1} f}_{\cM(V)} \| D^{k _2} g\|_{\LLgn (V)}
        \right).
    \end{align*}
We will also use the following (equivalent) estimate: 
\begin{align}\label{ineq:fexp_toporder}
    & \abs{\la  D^{\al, \b} \cN (f, g), h \ra_{\LL(V)}}    %
    \le 
    \bCN \cs^{-3} \triple{h} _{\cM (V)} \B( \| D^{\al,\b} f\|_{\LLgn (V)} \triple{g}_{\cM(V)} +
    \|  f\|_{\LLgn (V)} \triple{ D^{\al, \b} g}_{\cM(V)}  \notag \\ 
    &\qquad  \hspace{2in}
    +    \triple{D^{\al,\b} f}_{\cM(V)}     \|  g\|_{\LLgn (V)}
   +   \triple{  f }_{\cM(V)}     \| D^{\al, \b} g\|_{\LLgn (V)}    \B)  \notag \\
    & \qquad + C _{\al,\b} \cs^{-3} \triple{h} _{\cM (V)}  
    \sum_{\stackrel{k_1 + k_2 \le |\al| + |\b|}{k_1, k_2 < |\al| + |\b|}}
    \left( \| D^{k_1} f\|_{\LLgn (V)} \triple{D^{k_2} g}_{\cM(V)} +   \| D^{k_2} g\|_{\LLgn (V)} \triple{D^{k_1} f}_{\cM(V)}\right).
\end{align}

\end{lemma}

\begin{proof}
We use \eqref{eqn: from-N-to-T} 
$$
\cN (f, g) (V)=T(f, g, \cMM^{1/2})(V),
$$
to write the derivative of $\cN$ in terms of the derivative of $T$. Let $f, g, m$ be functions of $V$.
By making the change of variable $Z = W - V$, we have
\begin{align}
    T (f, g, m) (V)
    &= \int_{\R^3}\int_{\Ss^2} b(\cos\theta)
    |V - W|^\g m(W) (f(W')g(V') - f(W) g(V))
    \dsigma \dW \nn
    \\
    &= \int_{\R^3}\int_{\Ss^2} b(\cos\theta)
    |Z|^\g m(Z + V) (f(U' + V)g(Z' +V) - f(Z +V) g(V))
    \dsigma \dZ,\label{eq:changeofvarT}
\end{align}
where
\begin{align*}
    & Z' = V' - V = \frac{W - V}{2} + \frac{|W - V|}{2} \s
    = \frac{Z}{2} + \frac{Z}{2} \s,
    \\
    & U' = W' - V = \frac{W - V}{2} - \frac{|W - V|}{2} \s
    = \frac{Z}{2} - \frac{Z}{2} \s.
\end{align*}
Hence, the Leibniz rule applies:
\begin{align}
    \del^\b_V T(f, g, m)
    = \sum_{\b_1 + \b_2 + \b_3= \b}
    C_{\b_1, \b_2, \b_3} \,
    T(\del^{\b_1}_V f, \del^{\b_2}_V g, \del^{\b_3}_V m). \label{eqn: Leib_T}
\end{align}
As a consequence, when $f, g, m$ also depend on $X$, we have
\begin{align}
    D ^{\al, \b} T(f, g, m) = \sum_{\stackrel{\b_1 + \b_2 + \b_3 = \b}{\al_1 + \al_2 + \al_3 = \al} }
    C_{\b_1, \b_2, \b_3} C _{\al_1, \al_2, \al_3}
    T(D ^{\al _1, \b _1} f, D ^{\al _2, \b _2} g, D ^{\al _3, \b _3} m). \label{eqn: Leib_T_full}
\end{align}
We used the fact that the weights in $D ^{\al, \b}$ are independent of $V$.

Therefore, we can apply Lemma \ref{lem: T-generic} with $m = D ^{\al, \b} \cMM^{1/2}$ to show:
\begin{align} \label{eqn: bound-T-dab}
    & \abs*{\ang*{T ( D^{\al_1, \b_1} f,  D^{\al_2, \b_2} g,  D^{\al_3, \b_3} \cMM ^{1/2}), h} _V} \\
    & \qquad \les \cs ^{-3} 
    \left( 
        \| D^{\al_1, \b_1} f \|_{\LLgn(V)} \triple{D^{\al_2, \b_2} g}_{\cM(V)} 
        + \triple{D^{\al_1, \b_1} f}_{\cM(V)} \| D^{\al_2, \b_2} g \|_{\LLgn(V)} 
    \right) \nn \\
    & \qquad \qquad \times
    \left( \| D^{\al_3, \b_3} \cMM ^{1/2} \|_{\LLgn(V)} \triple{h}_{\cM(V)} + \| h \|_{\LLgn(V)} \triple{D^{\al_3, \b_3} \cMM ^{1/2}}_{\cM(V)}\right) \nn \\
    & \qquad \les_{\al_3, \b_3} \cs ^{-3} \triple{h}_{\cM(V)} \left( 
        \| D^{\al_1, \b_1} f \|_{\LLgn(V)} \triple{D^{\al_2, \b_2} g}_{\cM(V)} 
        + \triple{D^{\al_1, \b_1} f}_{\cM(V)} \| D^{\al_2, \b_2} g \|_{\LLgn(V)} 
    \right),   \nn 
\end{align}
thanks to Lemma \ref{lem: m-generic} with $\ell=\g+\nu$ to bound the terms involving $\cMM$ and   the triple norm (\ref{convert:Triple-L2}) to bound $\cs^{\frac{\gamma+3}{2}} \| h \|_{\LLgn(V)}$. We conclude the proof after taking the summation over $\al_i, \b_i$ and applying \eqref{eqn: Leib_T_full}. In \eqref{ineq:fexp_toporder} we separate the top orders from the rest. 
\end{proof}

Lemma \ref{lem: dabN} has the following corollary on commutator estimates between $\cN$ and the operator $D^{\al, \b}$: 
\begin{cor} \label{Bound:comm-N}
    Let $f, g, h$ be functions of $V$, and $\al, \b$ general multi-indices and $D^{\al, \b}$ defined in \eqref{def: Dab} with $|\al| + |\b|>0$. The following holds:
    \begin{align}
        \label{eqn: comm-Dab-N-1}
        & \abs{\la  D^{\al, \b} \cN (f, g) - \cN (f, D ^{\al, \b} g), h \ra _V} 
        \les _{\al, \b} \cs^{-3} \triple{h} _{\cM (V)} \\
        \notag
        & \qquad \times \sum _{\substack{
            k _1 + k _2 \le |\al| + |\b| \\ 
            k _2 < |\al| + |\b|
        }} \left( 
            \| D ^{k _1} f \|_{\LLgn (V)} \triple{D ^{k _2} g} _{\cM(V)} + \triple{D^{k _1} f}_{\cM(V)} \| D^{k _2} g\|_{\LLgn (V)} 
        \right), \\
        \label{eqn: comm-Dab-N-2}
        & \abs{\la  D^{\al, \b} \cN (f, g) - \cN (D ^{\al, \b} f, g), h \ra _V} 
        \les _{\al, \b} \cs^{-3} \triple{h} _{\cM (V)} \\
        \notag
        & \qquad \times \sum _{\substack{
            k _1 + k _2 \le |\al| + |\b| \\ 
            k _1 < |\al| + |\b|
        }} \left( 
            \| D ^{k _1} f \|_{\LLgn (V)} \triple{D ^{k _2} g} _{\cM(V)} + \triple{D^{k _1} f}_{\cM(V)} \| D^{k _2} g\|_{\LLgn (V)} 
        \right).
    \end{align}
\end{cor}

\begin{proof}
    From \eqref{eqn: Leib_T_full} we get 
    \begin{align*}
        D^{\al, \b} & \cN (f, g) - \cN (f, D^{\al, \b} g) \\
        & = \sum_{\stackrel{\b_1 + \b_2 + \b_3 = \b}{\al_1 + \al_2 + \al_3 = \al} }
        C_{\b_1, \b_2, \b_3} C _{\al_1, \al_2, \al_3}
        T(D ^{\al _1, \b _1} f, D ^{\al _2, \b _2} g, D ^{\al _3, \b _3} \cMM ^{1/2}) - T(f, D^{\al, \b} g, \cMM ^{1/2}) \\
        & = \sum_{\substack{
            \b _1 + \b _2 \preceq \b \\ 
            \al_1 + \al _2 \preceq \al \\ 
            \al_2 + \b _2 \prec \al + \b
        }}
        C_{\b_1, \b_2, \b_3} C _{\al_1, \al_2, \al_3}
        T(D ^{\al _1, \b _1} f, D ^{\al _2, \b _2} g, D ^{\al _3, \b _3} \cMM ^{1/2}).
    \end{align*}
    Then from \eqref{eqn: bound-T-dab} in the previous lemma we get \eqref{eqn: comm-Dab-N-1}. \eqref{eqn: comm-Dab-N-2} can be proved similarly. 
\end{proof}

\subsection{Uniform coercivity estimates for the linearized collision operator}

In this section, we establish coercivity estimates for the linearized collision operator 
in some $\vc$-weighted $H^k$ spaces with a  spectral constant uniform in 
the weight exponent $\ell$.

We start with an interpolation lemma: 
\begin{lemma}\label{lem:interpo-norms1}
Suppose $\nu >0$ and $\ell>0$. For any $\ups > 0$ there exists $C _\ups > 0$ such that 
\begin{align*}
    \ang \vc ^{\ell + \g}
    + \ang \vc ^{\nu + \g}  
    \le 
    \ups \ang \vc ^{\nu + \g + \ell} + C _\ups.
\end{align*}
Therefore 
\begin{align*}
    \| g \| ^2 _{\LLgn (V)} + \| g \| ^2 _{\LLgl (V)} \le \ups \| g \| ^2 _{L ^2 _{\g + \nu + \ell}(V)} + C _\ups \| g \| ^2 _{\LL (V)}.
\end{align*}
\end{lemma}

\begin{proof}
By standard interpolation. 
\end{proof}

\begin{lemma} %
For every $\ell\ge 0$ we have the following bound:
\begin{align}\label{lem:PMtriplenorm}
    \triple{\cPM (\ang{\vc}^{\ell/2} g)}^2_{\cM(V)} 
    \les _\ell 
    \cs ^{\g+3} \| g \|^2_{L^2(V)}. 
\end{align}
\end{lemma}

\begin{proof}
We have: 
\begin{align*}
    \triple{\cPM (\ang{\vc}^{\ell/2} g)}^2_{\cM(V)} 
\le 
  \sum_{i=1}^5 {\underbrace{| \ang{\ang{\vc}^{\ell/2} g, \Phi_i}_{L^2(V)}|^2}_{\le \|g\|^2_{L^2(V)}}}{\underbrace{\| \Phi_i\|^2_{\cM(V)}}_{\sim \cs^{\gamma+3}}} \lesssim \cs^{\gamma+3}\|g\|^2_{L^2(V)}. 
\end{align*}
\end{proof}

\begin{lemma}
    \label{lem: spectral-gap}
    Let $g$ be a function of $V$ and $\ell\ge 0$. There exist constants $\bCg, C _\ell$, such that
    \begin{align}
        \int \cLM g \cdot g \dV & \le - \bCg \triple{\cPm g}_{\cM(V)} ^2, \label{est:Ll2}
        \\
        \int \ang \vc ^\ell \cLM g \cdot g \dV & \le  
        -\frac{\bCg}6 \triple{\ang \vc ^\f\ell2 g} _{\cM (V)} ^2 + C _\ell \triple{g} _{\cM (V)} ^2.
    \label{est:Ll2ell}
    \end{align}
In particular,  for some absolute constant $\ups_\ell  > 0$ sufficiently small 
when $\ell >0$, we have 
    \begin{align} 
    \label{ineq:LM-Pm-g}
        & \int (1 + \ups_\ell  \ang \vc ^\ell) \cLM g \cdot g \dV \le 
        - \f{\bCg}4 \triple{ g}_{\cM(V)}^2 - \ups_\ell \cdot \frac{\bCg} 6 \triple{\ang \vc ^\f\ell2 g} _{\cM (V)} ^2
        + \bCg \triple{\cPM g} _{\cM (V)}^2.
    \end{align}
When $\ell=0$, we take $\ups_0 = 0$. If $g = \cPm g$, the term $\cPM g $ vanishes.
\end{lemma}

\begin{proof}
Recall $\vc = \f{V- \bu}{\cs}$. We make a change of variable
\begin{align*}
  \gc (\vc) = g (\cs \vc + \bu) = g (V), 
\qquad
  \mathring \cMM (\vc) 
  = \cs^{-3} \mu (\vc)
  = \cMM (\cs \vc + \bu) = \cMM (V).
\end{align*}
Denote $\wc = \frac{W - \bu}{\cs}$.
Then,
\begin{align} \label{eq:scaling-Q}
  \cQ (\cM, \cMM ^{1/2} g) (V) 
& =  \int_{\R^3}\int_{\Ss^2} |V-W|^\g b(\cos \theta) [\cM(W')\cMM ^{1/2} g(V') - \cM(W)\cMM ^{1/2} g(V)]\dW \dsigma \nn
\\
& = \cs ^{\g + 3} \int_{\R^3}\int_{\Ss^2} |\vc-\wc|^\g b(\cos \theta) [\mu(\wc') (\cMM ^{1/2} g) ^\circ (\vc') - \mu(\wc) (\cMM ^{1/2} g) ^\circ (\vc)] \dwc \dsigma \nn
\\
& = \cs ^{\g + \f32} \cQ (\mu, \mu ^{1/2} \gc) (\vc).
\end{align}
By symmetry, we obtain
\begin{align} \label{transf:LM-Lmu}
    \cLM (g) (V) 
    & = \cMM ^{-1/2} (V) \left(
        \cQ (\cM, \cMM ^{1/2} g) (V) + \cQ(\cMM ^{1/2} g, \cM) (V)
        \right) \nn
\\
& = \cs ^{\g + \f32} \mathring \cMM ^{-1/2} (\vc) \left(
        \cQ (\mu, \mu ^{1/2} \gc) (\vc) + \cQ (\mu ^{1/2} \gc, \mu) (\vc)
        \right)  \nn
\\
  & = \cs ^{\g + 3} \mu ^{-1/2} (\vc) \left(
        \cQ (\mu, \mu ^{1/2} \gc) (\vc) + \cQ (\mu ^{1/2} \gc, \mu) (\vc)
        \right)  \nn
\\
  & = \cs ^{\g + 3} \cL _{\mu} \gc (\vc),
\end{align}
where we introduce the linear operator $\cL_{\mu}$ similar to $\cLM$ from \eqref{def: cLM}.

Multiplying $g$, integrating in $V$, and then performing a change of variable $V \to \vc$, we yield
\begin{align*}
  \int \cLM g \cdot g \dV 
& = \cs ^{\g + 3} \int \cL _\mu \gc (\vc) \cdot \gc (\vc) \dV  
= \cs ^{\g + 6} \int \cL _\mu \gc (\vc) \cdot \gc (\vc) \dvc  .
\end{align*}
Applying the coercivity estimates of $\cL_{\mu}$ \cite[Proposition 2.2]{AMUXYJFA}, we obtain
\begin{align*}
  \int \cL _\mu \gc (\vc) \cdot \gc (\vc) \dvc  
\le 
  -\bCg \triple{\mathring \cP_{\msf m} \gc}_{\mu(\vc)} ^2,
\end{align*}
and then changing $\vc \to V$ and using~\eqref{equiv:M-mu-norms}, we obtain
\begin{align*}
  \int \cLM g \cdot g \dV 
&\le 
  -\cs ^{\g + 6} \cdot \bCg  \triple{\mathring \cP_{\msf m} \gc}_{\mu(\vc)} ^2 
= -\bCg \triple{\cPm g}_{\cM(V)} ^2.
\end{align*}
The constant $\bCg> 0 $ depends only on $\g $. 

Consider now 
\begin{align}
    \int \ang \vc ^\ell \cLM g \cdot g \dV 
    & = \int \ang \vc ^\f\ell2 \cLM g \cdot \ang \vc ^\f\ell2 g \dV \nn
    \\
    &= \int \cLM (\ang \vc ^\f\ell2 g) \cdot \ang \vc ^\f\ell2 g \dV - \int [\cLM (\ang \vc ^\f\ell2 g) - \ang \vc ^\f\ell2 \cLM g] \cdot \ang \vc ^\f\ell2 g \dV \nn
    \\
    & \le 
    -\bCg \triple{\cPm (\ang \vc ^\f\ell2 g)} _{\cM (V)} ^2 - \int [\cLM (\ang \vc ^\f\ell2 g) - \ang \vc ^\f\ell2 \cLM g] \cdot \ang \vc ^\f\ell2 g \dV. \label{weighLcoerc}
\end{align}
We estimate the last integral. 
Recall $\cN$ is the weighted collision operator defined in \eqref{def: cN} as 
\begin{align*}
    \cN (f,  g) := \cMM ^{-1/2} \cQ (\cMM ^{1/2} f, \cMM ^{1/2}  g)
\end{align*}
and $\cLM$ is the linearized collision operator is defined in \eqref{def: cLM}
\begin{align*}
    \cLM g :& = \cMM ^{-1/2} \pth{\cQ (\cM, \cMM ^{1/2} g) + \cQ (\cMM ^{1/2}g, \cM)} \\
    &= \cs ^3 \pth{\cN (\cMM ^{1/2}, g) + \cN (g, \cMM ^{1/2})}.
\end{align*}
Thus
\begin{align*}
    \cLM (\ang \vc ^\f\ell2 g) - \ang \vc ^\f\ell2 \cLM g
    &= \cs ^3 \left( 
        \cN (\cMM ^{1/2}, \ang \vc ^\f\ell2 g)
        - \ang \vc ^\f\ell2 \cN (\cMM ^{1/2}, g)
    \right)
    \\
    & \qquad + \cs ^3 \left( \cN (\ang \vc ^\f\ell2 g, \cMM ^{1/2}) - \ang \vc ^\f\ell2 \cN (g, \cMM ^{1/2}) \right)
    =: H _1 + H _2.
\end{align*}
We use \eqref{ineq: nonlinear-weight} to estimate $H _1$ and $H _2$: 
\begin{align}
    \label{A1weighLcoerc}
    & \int H _1 \cdot  \ang \vc ^\f\ell2 g \dV \nn
    \\
    & \qquad \le \cs ^3 \cdot \cs ^{-\f{3 - \g}2} 
        \norm{\cMM ^{1/2}} _{\LLgn(V)}
        \norm{g} _{\LLgl(V)} 
        \triple{\ang \vc ^\f\ell2 g} _{\cM (V)} \nn 
    \\
    & \qquad \lesssim  
    \cs ^{\f{\g + 3}2} \norm{g} _{\LLgl(V)} 
    \triple{\ang \vc ^\f\ell2 g} _{\cM (V)} \nn 
    \\
    & \qquad \le \frac{\bCg}{8} \triple{\ang \vc ^\f\ell2 g} _{\cM (V)} ^2 + C \cdot \cs ^{\g + 3} \norm{g} _{\LLgl(V)} ^2.
\end{align}
Similar estimates hold for $H _2$. Substituting \eqref{A1weighLcoerc} for $H _1$ and $H _2$ in \eqref{weighLcoerc}, we obtain  
\begin{align*}
    \int \ang \vc ^\ell \cLM g \cdot g \dV &\le -\bCg \triple{\cPm (\ang \vc ^\f\ell2 g)} _{\cM (V)} ^2 + \frac{\bCg}4 \triple{\ang \vc ^\f\ell2 g} _{\cM (V)} ^2 + C \cdot \cs ^{\g + 3} \left( 
        \norm{g} _{\LLgl(V)} ^2 + \norm{g} _{\LLgn(V)} ^2
    \right) \\
    &\le -\f{\bCg}4 
    \triple{\ang \vc ^\f\ell2 g} _{\cM (V)} ^2 + \bCg \underbrace{\triple{\cPM (\ang \vc ^\f\ell2 g)} _{\cM (V)} ^2} _{\eqref{lem:PMtriplenorm}}
    {}+ C \cdot \cs ^{\g + 3} \underbrace{\left( 
        \norm{g} _{\LLgl(V)} ^2 + \norm{g} _{\LLgn(V)} ^2
    \right)} _{\text{Lemma \ref{lem:interpo-norms1}}}.
\end{align*}

As noted above, applying~\eqref{lem:PMtriplenorm} and Lemma~\ref{lem:interpo-norms1} gives the bound 
\begin{align*}
    \int \ang \vc ^\ell \cLM g \cdot g \dV & \leq
    -\frac{\bCg}{4} \triple{\ang \vc ^\f\ell2 g} _{\cM (V)} ^2 + (C _\ups + C _\ell \cdot \bCg ) \cs^{\g+3} \norm{g} _{\LL (V)} ^2 + \ups \cdot \cs^{\g+3} \norm{\ang \vc ^\f\ell2 g} _{\LLgn (V)} ^2 \\
    & \leq 
    -\frac{\bCg}{4} \triple{\ang \vc ^\f\ell2 g} _{\cM (V)} ^2 + C_\ell (C _\ups + \bCg ) \norm{g} _{\cM (V)} ^2 + C \ups \norm{\ang \vc ^\f\ell2 g} _{\cM (V)} ^2
\end{align*}
by using $\cs ^{\g + 3} \norm{g} _{\LLgn (V)} ^2 \le C \triple g _{\cM (V)} ^2$. Select $ \ups < \f{\bCg}{12 C}$ we deduce~\eqref{est:Ll2ell}:
\begin{align*}
    \int \ang \vc ^\ell \cLM g \cdot g \dV & \leq 
    -\frac{\bCg}6 \triple{\ang \vc ^\f\ell2 g} _{\cM (V)} ^2 + C_\ell \norm{g} _{\cM (V)} ^2.
\end{align*}

\smallskip

Since $g = \cPM g + \cPm g$, we obtain 
\[
      \triple g _{\cM(V)}^2  - 2 \triple{\cPm g} _{\cM(V)}^2 \leq 2 \triple{\cPM g} _{\cM(V)}^2.
\]
Using the linear combination of~\eqref{est:Ll2} and~\eqref{est:Ll2ell} gives
\begin{align*}
    & \int (1 + \ups \ang \vc ^\ell) \cLM g \cdot g \dV 
    \le  - \f{\bCg}{2} \triple g _{\cM(V)}^2  + \bCg \triple{\cPM g} _{\cM (V)}^2 
-  \frac{\bCg \ups} 6 \triple{\ang \vc ^\f\ell2 g}_{\cM(V)}^2
    + C _\ell \ups \triple g _{\cM(V)}^2.    
\end{align*}
When $\ell=0$, we take $\ups = 0$. If $\ell >0$, choosing $\ups = \ups _\ell < \f\bCg{4C _\ell}$ completes the proof.
\end{proof}

The next lemma contains the $H^k$-estimates for $\cLM$: 

\begin{lemma} \label{lem:L_m_Dalphabeta}
For any $k \ge 0$, $\eta \in \R, \ell \geq 2(\gamma + 2\nu)$, there exists $\ze_{k \ell}$ small enough,  $\varpi _{k, \ell}$ chosen sufficiently large, and $C_{k, \ell}>0$,  such that 
\begin{align}\label{bound:LM-Yk-eta:mix}
   \varpi_{k, \ell}  
   \left\langle  (1 + \ups_{k \ell} \ang \vc^{ k \ell} ) \cLM g, g \right \rangle _{\cYe}  +\left\langle D^k \cLM g, D^k g \right \rangle _{\cYe}
&\leq %
- \frac\bCg8 \B( \norm{ D^k g} _{\cYLe} ^2
+ \varpi_{k, \ell} ( \ze_{k\ell} \| g \|_{\cY_{\Lam, \eta, k\ell}}^2 +  \| g \|_{\cYLe}^2 )
\B) \nn \\
& \qquad + \bCg \B( 
    \| D ^k \cPM g \|^2 _{\cYLe} 
    + \varpi_{k, \ell} \| \cPM g \|_{\cYLe} ^2 
\B).
\end{align} 
In particular, by defining the $\cEel^k, \cELel^k$-norms in \eqref{def: cEel} 
and their induced inner products with the above parameters $\varpi_{k, \ell}, \ze_{k \ell}$, we have 
\[
 \ang{ \cLM g, g     }_{\cEel^k} \leq  - \frac\bCg8 \norm{  g} _{\cELel^k} ^2 + \bCg \| \cPM g \|_{\cELel^k}^2.
\]
\end{lemma}

\begin{proof}

For the top order term, it can be split as 
\begin{align*}
\ang{D ^k \cLM g, D ^k g} _{\cYe}
&= \sum _{|\al| + |\b| =k}  
    \f{ k! }{ \al !} \iint \ang X ^\eta  D ^{\al, \b} \cLM g \cdot D ^{\al, \b} g \dV \dX
\\
&= 
\sum _{|\al| + |\b| =k}  
    \f{ k! }{ \al !} {\underbrace{\iint \ang X ^\eta  \cLM(D ^{\al, \b} g) \cdot D ^{\al, \b} g \dV \dX}_{(\ref{est:Ll2})}} 
\\
& \qquad 
  + \sum _{|\al| + |\b| =k}  
    \f{ k! }{ \al !} \iint \ang X ^\eta  \left[ D ^{\al, \b} \cLM g - \cLM(D ^{\al, \b} g)\right]  \cdot D ^{\al, \b} g \dV \dX \\
& \le 
    -\bCg \sum _{|\al| + |\b| =k}  
    \f{ k! }{ \al !} \norm{\cPm D ^{\al, \b} g} _{\cYLe} ^2 \\
    & \qquad + \sum _{|\al| + |\b| =k}  
    \f{ k! }{ \al !} \iint \ang X ^\eta  \left[ D ^{\al, \b} \cLM g - \cLM(D ^{\al, \b} g)\right]  \cdot D ^{\al, \b} g \dV \dX.
\end{align*}
Now we handle the commutator term. Recall that $$
        \cLM g = \pth{\cN (\cs ^3 \cMM ^{1/2}, g) + \cN (g, \cs ^3 \cMM ^{1/2})}.
    $$
Therefore, 
\begin{align*}
  D ^{\al, \b} \cLM g -   \cLM (D ^{\al, \b}g)
&= \pth{D ^{\al, \b} \cN (\cs ^3
   \cMM ^{1/2}, g)
   - \cN (\cs ^3
   \cMM ^{1/2}, D ^{\al, \b} g)}
\\
& \quad \,
  + \pth{D ^{\al, \b} \cN (g, \cs ^3
   \cMM ^{1/2})
   - \cN (D ^{\al, \b} g, \cs ^3
   \cMM ^{1/2}} 
=: H_3 + H_4.
\end{align*}
By the first inequality in Corollary~\ref{Bound:comm-N}, 
\begin{align*}
& \ang*{H _3, D ^{\al, \b} g} _V
= \vint{D ^{\al, \b} \cN (\cs^3 \cMM ^{1/2}, g) - \cN (\cs^3 \cMM ^{1/2}, D ^{\al, \b} g), \,\, D ^{\al, \b} g} _V
\\
& \qquad \lesssim _{\al, \b}
\cs^{-3} \triple{D ^{\al, \b} g} _{\cM (V)} \\
        \notag
        & \qquad \qquad \times \sum _{\substack{
            k _1 + k _2 \le |\al| + |\b| \\ 
            k _2 < |\al| + |\b|
        }} \left( 
            \| D ^{k _1} (\cs ^3 \cMM ^{1/2}) \|_{\LLgn (V)} \triple{D ^{k _2} g} _{\cM(V)} + \triple{D^{k _1} (\cs ^3 \cMM ^{1/2})}_{\cM(V)} \| D^{k _2} g\|_{\LLgn (V)} 
        \right)
\\
& \qquad \lesssim _{\al, \b} \cs^{-3} \triple{D ^{\al, \b} g} _{\cM (V)} \cdot \cs ^{-\f{\g + 3}2} \triple{D^{k _1} (\cs ^3 \cMM ^{1/2})}_{\cM(V)} \triple{D ^{<|\al| + |\b|} g}_{\cM(V)}.
\\
& \qquad \lesssim _{\al, \b} \triple{D ^{\al, \b} g} _{\cM (V)} \triple{D ^{<|\al| + |\b|} g}_{\cM(V)}.
\end{align*}
To arrive at the last inequality we have used the following facts: $|D ^{\le k} (\cs ^3 \cMM ^{1/2})| \le |D ^{\le k} (\cs ^3)| |D ^{\le k} \cMM ^{1/2}|$, with $|D ^{\le k} (\cs ^3)| \les _k \cs ^3$ and $\|D ^{\le k} \cMM ^{1/2}\| _{L ^2 (V)} \les _k 1$. Thus $\| D ^{\le k} (\cs ^3 \cMM ^{1/2}) \| _{L ^2 (V)} \les _k \cs ^3$. 
Similarly, 
\begin{align}
\label{DabCml2}
\triple{D^ k (\cs^3 \cMM ^{1/2})}_{\cM(V)} \les \cs ^3 \sum \triple{D ^{\le k} \cMM ^{1/2}} _{\cM(V)} \le \cs^3  \cdot \cs^{\frac{\gamma+3}{2}}.
\end{align}
$H_4$ satisfies the same bound
\begin{align*}
    \vint{H_4, \, D ^{\al, \b} g}_V
    \lesssim _k
    \triple{D ^{\al, \b} g}_{\cM(V)}
    \triple{D ^{< k} g}_{\cM(V)}.  
\end{align*}
Hence, the commutator satisfies
\begin{align*}
& \sum _{|\al| + |\b|= k}  
\f{ k!}{\al!} \iint \ang X ^\eta (D^{\al, \b} \cLM g -   \cLM (D ^{\al, \b}g)) \cdot D ^{\al, \b} g  \dV \dX 
\\
& \qquad = \sum _{|\al| + |\b| =k}  
  \f{ k! }{ \al !} \iint \ang X ^\eta \langle H_3+H_4,  D ^{\al, \b} g \rangle  \dV \dX
\\
& \qquad \lesssim _k
    \int \ang X ^\eta \triple{D ^{k} g}_{\cM(V)} \triple{D^{< k} g}_{\cM(V)} \dX \le \| D ^k g \| _{\cYLe} \| D ^{< k} g \| _{\cYLe}.
\end{align*}
Combined with the main term, we obtain 
\begin{align} 
\label{bound:LM-Yk-eta-1} 
\ang{D ^k \cLM g, D ^k g} _{\cYe} 
&\leq   
- \bCg \sum _{|\al| + |\b| = k} \frac{k !}{\al !} \norm{\cPm (D ^{\al, \b} g)} _{\cYLe} ^2 + C _k \| D ^k g \| _{\cYLe} \| D ^{< k} g \| _{\cYLe}
\\
& \le
- \f\bCg2 \sum _{|\al| + |\b| = k} \frac{k!}{\al!} \norm{D ^{\al, \b} g} _{\cYLe} ^2 + 
\bCg \sum _{|\al| + |\b| = k} \frac{k!}{\al!} \norm{\cPM (D ^{\al, \b} g)} _{\cYLe} ^2 
\nn \\
& \qquad + 
\f{\bCg}4 \| D ^k g \| _{\cYLe} ^2 + C _k \| D ^{< k} g \| _{\cYLe} ^2 \nn
\\
& \le
- \f\bCg4 \sum _{|\al| + |\b| = k} \frac{k!}{\al!} \norm{D ^{\al, \b} g} _{\cYLe} ^2 
+ 
\bCg \sum _{|\al| + |\b| = k} \frac{k!}{\al!} \norm{D ^{\al, \b} \cPM g} _{\cYLe} ^2 + C _k \norm{D ^{< k} g} _{\cYLe} ^2
\nn 
\end{align}
where we used %
\eqref{eqn: comm-P-Dab-sigma} to commute $\cPM$ and derivative in the last line. By~\eqref{ineq:interp-deriv-triple} we can interpolate the lower order derivatives by
\begin{align*}
    C _k \norm{ D ^{< k} g  } _{\cYLe} ^2
    \leq
    \f\bCg8 \norm{ D ^k g  } _{\cYLe} ^2 + C _k \norm{g} _{\cY_{\Lam, \eta, k \ell}} ^2.
\end{align*}
Therefore, 
\begin{align}
    \label{eqn: LM-dYek}
    \ang{D ^k \cLM g, D ^k g}_{\cYe} 
    &\le 
    - \frac\bCg8 \sum _{|\al| + |\b| = k} \f{k!}{\al!} \norm{D ^{\al, \b} g} _{\cYLe} ^2 
    + \bCg \sum _{|\al| + |\b| = k} \frac{k!}{\al!} \norm{D ^{\al, \b} \cPM g} _{\cYLe} ^2 +  C _k  \| g \| _{\cY_{\Lam, \eta, k \ell}} ^2 .
\end{align}

Now we handle the $L ^2$ part. Applying \eqref{ineq:LM-Pm-g} with $\ell \rsa k \ell$ and $ \ze_{k\ell}$ being chosen in 
Lemma \ref{lem: spectral-gap}, we have 
\begin{align*}
    \vint{ (1 + \ze_{k\ell} \ang \vc^{k\ell} ) \cdot \cLM g, g} _{\cY _{\eta}}  &=  \iint \ang X ^\eta ( 1 + \ze_{k\ell} \ang \vc^{k\ell} ) \cdot \cLM g \cdot g \dV \dX  \\ 
& \leq - \f{\bCg}{4} \norm{  g} _{\cYLe} ^2 - \frac{\bCg} 6 \ze_{k\ell} \norm{  g} _{\cY_{\Lam, \eta, k \ell }} ^2
        + \bCg \| \cPM g \|_{\cYLe}^2.     
\end{align*}

Together with the top order derivatives in \eqref{eqn: LM-dYek}, we conclude
\begin{align*}
&    \vint{\cLM D^k g, D^k g} _{\cYe} 
+ \varpi_{k, \ell}     \vint{ (1 + \ze_{k\ell} \ang \vc^{k\ell} ) \cdot \cLM g, g} _{\cY _{\eta}}
\\
    & \le 
    - \frac\bCg8 \sum _{|\al| + |\b| = k} \f{k!}{\al!} \norm{D ^{\al, \b} g} _{\cYLe} ^2 
    + \bCg \sum _{|\al| + |\b| = k} \frac{k!}{\al!} \norm{D ^{\al, \b} \cPM g} _{\cYLe} ^2    
    + C _k  \| g \| _{\cY_{\Lam, \eta, k \ell}} ^2  \\
     & \qquad + \varpi_{k, \ell} \left( 
      - \f{\bCg}{4} \norm{  g} _{\cY_{\Lam, \eta }} ^2 - \frac{\bCg} 6 \ze_{k\ell} \norm{  g} _{\cY_{\Lam, \eta, k \ell }} ^2
        + \bCg \| \cPM g \|_{\cYe}^2 
     \right) \\
    & \le 
    - \frac\bCg8 \left( 
    \sum _{|\al| + |\b| = k} \f{k!}{\al!} \norm{D ^{\al, \b} g} _{\cYLe} ^2
    + \varpi_{k, \ell} ( \ze_{k \ell} \norm{ g} _{\cY_{\Lam, \eta, k \ell}} ^2 + \norm{ g} _{\cYLe} ^2 ) \right) 
    \\
    & \qquad + \bCg \left( 
    \sum _{|\al| + |\b| = k} \f{k!}{\al!} \norm{D ^{\al, \b} \cPM g} _{\cYLe} ^2
    + \varpi_{k, \ell} \norm{\cPM g} _{\cYLe} ^2 \right) ,
\end{align*}
where we have chosen $\varpi_{k,\ell} = \f{24 C_k}{\bCg \ze _{k \ell}}$ in the last step. Using the notation $| D^k f|^2$ in \eqref{def: Dk_norm} we prove \eqref{bound:LM-Yk-eta:mix}. With the above choice of $\varpi_{k, \ell},\ze_{k\ell}$, we define the $\cE$-norm in \eqref{def: cEel} and complete the proof of the lemma. Note that $\varpi _{k, \ell} \ze _{k \ell} = \f{24 C _k}{\bCg}$ can be made monotonically increasing in $k$. In addition, in the case where $g = \cPm g$, we have $\cPM g = 0$ and obtain coercivity estimates. 
\end{proof}

\subsection{Estimate for the split collision operator}

We list here a series of properties of the operators $\mathbb B$ and $\mathbb K$ defined 
similar to that in Section \ref{sec:L_split}. We have the following estimates from \cite[(4.35) and Proposition 4.8]{AMSY}: for $k > \f92 + \f\g2 + \nu$ and $k' > \f32$:
\begin{align}\label{t1-e2}
    \ang*{\mathbb B_k h, h \ang v^{2k}} _{L ^2 (v)}
    \le 
    - C_{ \eqref{t1-e2}, k} \| \ang v ^{k + \g/2} h \| _{\Hnu (v)} ^{2}, 
    \quad 
    \| \mu ^{-1/2} \BK_k h \| _{L ^2 (v)}
    &\le C _{k'} \| \ang v ^{k'} h \| _{L ^2 (v)}.
\end{align}

Since $\mathbb B_k + \BK_k = \mathbb L$, 
combining the above estimates, choosing $k' = 2$, and treating $\BK_k$ perturvatively,  we obtain the following top order coercivity estimates for $\mathbb L$: 
\begin{align}
    \ang*{\mathbb L h, h \ang v^{2k}} _{L ^2 (v)}  & \leq 
     - C_{ \eqref{t1-e2}, k} \| \ang v ^{k + \g/2} h \| _{\Hnu (v)} ^{2}
     + \| \ang v^{2k} \BK_k h \|_{L^2 (v)}  
     \|  h \|_{L^2 (v)}  \nn \\
& \leq 
  - C_{ \eqref{t1-e2}, k} \| \ang v ^{k + \g/2} h \| _{\Hnu (v)} ^{2}
     +  C_{k'}  \|  h \|_{L^2_4 (v)}^2   \, .
     \label{eq:coer_full_L}
\end{align}

For general $k$, the splitting constants $\d_k, \e_k$ in \eqref{eqn: split-b} and \eqref{eqn: split-Phi} depends on $k$, and thus the operators $\mathbb B_k, \BK_k$, and constants 
$C_{ \eqref{t1-e2}, k}, C _{k'}$ depend on $k$. 
Note that we \emph{do not} use $\mathbb B_k, \BK_k$ in the rest of the paper. 
We introduce them only to derive the estimates for $\mathbb L$ and to illustrate existing results have weight-dependent coercivity.

For our purpose, we need to sharpen all the estimates for $\BL, \BK, \BB$.

\subsubsection{Uniform Coercivity estimates for $\BL$}

\label{sec:operatorB}
Let $\alpha \in \mathbb{R}$, and recall the Definition \ref{def: J1-J1ast}
\begin{align*}
    J_{1,\ast}^{\Phi_\alpha}(h)
    := \iiint_{\R^3 \times \R^3 \times \Ss^2}
    b(\cos \theta)|v - w|^\alpha
    \mu (w) \ang w ^{-\g} (h(v') - h(v))^2 
    \dsigma \dw \dv. 
\end{align*}
The next lemma is a reformulation (with  improvement) of Corollary 2.18 in \cite{AMUXYJFA}.

\begin{lemma} \label{lem:bound-J1-ast}
    Given functions $f \in L ^1 _\nu (v)$, $g \in H ^\f\nu2 (v)$, we have
    \begin{align}
        \iiint b(\cos \theta) |f (w)| (g (v') - g (v)) ^2 \dsigma \dw \dv \lesssim \| \ang v ^\nu f \| _{L ^1 (v)} 
        \| g \| _{H ^\f\nu2} \left(
            J_{1,\ast}^{\Phi_0} (g) + \| g \|^2 _{H ^\f\nu2}
        \right) ^{1/2}. 
        \label{amuxy-Cor2.18A}
    \end{align}
\end{lemma}

\begin{proof}
The left hand side of (\ref{amuxy-Cor2.18A}) is denoted by $A$ in the proof of Corollary 2.18 in \cite{AMUXYJFA}. There,  towards the end of the proof, the authors show that 
\begin{align*}
    A \lesssim \| \ang v ^\nu f \| _{L ^1 (v)}  
        \| g \| _{H ^\f\nu2} \left(
            J _1 ^{\Phi _0} (g) + \| g \| _{H ^\f\nu2} ^2
        \right) ^{1/2},
\end{align*}
where we recall \eqref{def: J1}
\begin{align*}
    J _1 ^{\Phi _0} (g) :=\iiint _{\R^3 \times \R^3 \times \Ss^2} b(\cos \theta) \mu (w) ( g (v) -g (v')) ^2 \dsigma \dw \dv.
\end{align*}
A close inspection of the proof of Corollary 2.18 in \cite{AMUXYJFA} reveals that one can substitute $\mu(w)$ in $J_1^{\Phi_0}(g)$ with any weaker weight $\ang w ^{-m} \mu(w)$ for any $m \ge 0$. Estimate \eqref{amuxy-Cor2.18A} follows by taking $m = \g$. 
\end{proof}

By exploring a new crucial sign properties and building on the techniques in \cite{AMUXYJFA} and \cite{HTT20}, we will show

\begin{lemma}[Coercivity of $\BL$]\label{lem:coerL}
Let $\ell_0 \geq 12 + 2( \gamma + \nu ) $ be chosen in Lemma \ref{lem:AMSY_uniform}.  For any $k \ge \f12 \ell_0 \geq \f92 + \f\g2 + \nu$, there exist absolute constant $C_{ \eqref{est:newboundB} }$ and $C _k > 0$ depending on $k$ such that the operator $\BL$ satisfies
\begin{align}
    \ang{\BL h, h \ang v^{2k}} _{L ^2 (v)}
    \leq
    -  C_{ \eqref{est:newboundB} } \left( 
        J _{1, \ast} ^{\Phi _0} (\ang v ^{\f\g2 + k} h) 
        + \msf{b}_{k}  \| h \|_{L^2_{\gamma + 2k}(v)}^2
        + \norm{h}^2_{H^{\nu/2}_{\gamma+2k}(v)} 
    \right)
    +  C_k \| h \|_{ L^2_{\ell_0 }(v) }^2 \, ,
    \label{est:newboundB}
\end{align}
for any $h$, where 
\beq\label{def:b2k}
 \msf{b}_{ k} \teq \int_0^{\pi/2} b(\theta) \left( 1 - \cos^{k}\f{\theta}{2} \right) \sin \theta \upd \theta, 
 \quad \msf{b}_{ k} \asymp k^{\nu/2}.
\eeq
\end{lemma}

Note that for  any $k$ one may prove that 
\[
        \ang{\BL h, h \ang v^{2 k} } _{L ^2 (v)} \le - c_{ k }J _{1, \ast} ^{\Phi _0} ( \ang v^{\gamma/2 + k } h) 
                +  C_k \| h \|_{ L^2_{\ell_0 } (v)}^2 \, ,        
\]
where $c_{ k}$ depends on $k$. We will need a similar inequality with $c_k$ independent on $k$ and this is the purpose of (\ref{est:newboundB}). 

\begin{proof}

By definition of $\BL$ from \eqref{def:BL}, we have
\begin{align*}
    \ang*{\BL h, \, h \ang v ^{2k}}
    = \ang{\cQ (\mu, h), \, h \ang v ^{2k}}
    + \ang{\cQ (h, \mu), \, h \ang v ^{2k}}
    =: L _1 + L _2,
\end{align*}
We further split $L _1$ as
\begin{align*}
L _1
&= \ang*{\cQ  (\mu, h \ang v ^k), \, h \ang v ^k}
+ \left(
    \ang{\cQ (\mu, h), \, h \ang v^{2k}} 
    - \ang*{\cQ (\mu, h \ang v ^k), \, h \ang v ^k}
\right)
=: L_{1,1} + L_{1,2}.
\end{align*}
Recall that 
\begin{align*}
    \cQ (\mu, h)
    = \iint B(|v - w|, \cos \theta) 
    (\mu (w') h(v') - \mu (w) h(v)) 
    \dsigma \dw.
\end{align*}
Using pre/post collision symmetry, the commutator $L _{1, 2}$ satisfies
\begin{align*}
    L_{1,2}
    &= \iiint |v - w| ^\g b  (\cos \theta) \mu(w) h(v)
    \vpran{h(v') \ang{v'} ^{2k} - h (v) \ang{v} ^{2k}} \dsigma \dw \dv
    \\
    & \qquad - \iiint |v - w| ^\g b  (\cos \theta) \mu(w) h(v) \ang{v}^k
    \vpran{h(v') \ang{v'} ^k - h (v) \ang{v} ^k} \dsigma \dw \dv
    \\
    & = \iiint |v - w| ^\g b  (\cos \theta)
    \vpran{\ang{v'}^k- \ang{v}^k} \mu(w) h(v) h(v') \ang{v'} ^k \dsigma \dw \dv .
\end{align*}

Using Proposition \ref{prop:AMSY} 
with the symmetrized kernel and with $(f, g, h) \rsa ( \mu, h, h(v') \ang {v'}^k)$ 
and then Lemma \ref{lem:AMSY_uniform}  with $(f, g, h) \rsa (\mu, h, h \ang v^k)$, we obtain
\[
 L_{1,2} = \Gamma_6 + \cE_k , \quad  \Gamma_6 =  \iiint |v - w| ^\g b (\cos \theta)
    \left( 
        \cos^{k}\f{\theta}{2} - 1 
    \right) \mu(w) \ang v^{k} h(v) h(v') \ang{v'} ^k \dsigma \dw \dv 
\]
and 
\[
\bal
|\cE_k| & \leq 
C (\msf b) \left( 
\| \mu \|_{L^2_{\ell_0}} 
\|  \ang v^k h \|_{H^{\nu/2}_{\gamma }} 
+ \| \mu \|_{L^2_{\gamma + 2 k}} 
\| h \|_{L^2_{\ell_0}} 
\right)  \|  \ang v^k h \|_{L^2_{\gamma }}
+ C_k  \| \mu \|_{L^2_{\ell_0}}  \| h \|_{L^2_{\ell_0}} 
\|  \ang v^k h \|_{L^2_{ \gamma}} .
\eal 
\]
Using Cauchy--Schwarz inequality, we get 
\[
|\cE_k|  \leq C  \|  \ang v^{k} h \|_{H^{\nu/2}_{\gamma }}  \| \ang v^k h \|_{L^2_{\gamma }}
  + C_k (  \| h \|_{L^2_{\ell_0}}^2 +  \| h \|_{L^2_{\ell_0}} \|  h \|_{L^2_{\gamma + k}})
\leq  C  \|  \ang v^{k} h \|_{H^{\nu/2}_{\gamma }}  \| \ang v^k h \|_{L^2_{\gamma }}
+
C_k   \| h \|_{L^2_{\ell_0}}^2.
\]
with the first constant $C$ uniformly in $k$.

Set $g(v) = h(v) \ang v^k$. We combine $\Gamma_6$ and $L_{1,1}$:
\begin{align*}
L_{1, 1} + \Gamma_6 
= 
\iiint_{\R^3 \times \R^3 \times \Ss^2}
    |v - w| ^\g b(\cos\theta)
  \mu(w) \udb{\B( 
   g(v)
  (g(v') - g(v)) + 
  \big( \cos^{k}\f{\theta}{2} - 1 \big) g(v) g(v')
    \B) }_{\teq A } \dsigma \dv \dw
\end{align*}

Denote 
\[
g' = g(v'), \quad g = g(v), \quad \Gamma_k \teq  1 - \cos^k \f{\theta}{2} \in [0, 1].
\]

Using $\cos \f{\th}{2} \in [0, 1]$ and $1 - \f34 \Gamma_k \in [\f14, 1]$, we decompose  and estimate $A$ as
\[
\bal
A &= g g' - g^2 - \Gamma_k g g'
= \left(1 -  \f34 \Gamma_k \right)  (g g' -g^2) - \f14 \Gamma_k g g' - \f34 \Gamma_k g^2 \\
& \leq \f12 \left(1 -  \f34 \Gamma_k \right) ( - (g-g')^2 + g'^2 - g^2)  + \f18 \Gamma_k (g^2 + g'^2) - \f34 \Gamma_k g^2  \\
 & \leq - \f{1}{8} (g-g')^2 
+ \f12 \left(1 -  \f34 \Gamma_k \right) ( g'^2 - g^2 )
- \f18 \Gamma_k (g^2 - g'^2) - \f12 \Gamma_k g^2  \\ 
& = - \f18  (g-g')^2 
+  \f12 \left(1 -  \f12 \Gamma_k \right) (g'^2 - g^2)
 -\f12 \Gamma_k g^2 . %
\eal
\]

Rewriting gives
\begin{align*}
L_{1, 1} + \Gamma_6   
    & \leq  \iiint
    |v - w|^\gamma b(\cos\theta)
    \mu(w) \B(- \f18  (g-g')^2 
+  \f12 \B( 1 -  \f12 \Gamma_k   \B) (g'^2 - g^2)
 -\f12 \Gamma_k g^2 \B) \dsigma \dv \dw\\
    &=: L^{(1)}_{1, 1} + L^{(2)}_{1,1} + L^{(3)}_{1, 1}.
\end{align*}
where $L^{(i)}_{1, 1}$ denotes the integral associated with the $i$-th integrand.

\smallskip
\noindent\underline{\it Estimate of $L^{(2)}_{1,1}, L^{(3)}_{1,1}$}
Since $\Gamma_k \in [0, 1]$, we get $1 -\f12 \Gamma_k  \in [0,1]$ uniformly in $k$. The bound of 
$L_{1,1}^{(2)}$ follows from the cancellation lemma (\cite[Lemma B.1]{HTT20}):
\begin{align*}
  L_{1,1}^{(2)}
&= \frac{1}{2}\iiint
  |v - w|^\gamma b(\cos\theta)
  \mu(w)
  \B( 1 - \f12   \Gamma_k   \B)
  \vpran{g^2(v') - g^2(v)} \dsigma \dv \dw
\\
&=\frac{1}{2}\iiint
  |v - w|^\gamma b(\cos\theta)
  \mu(w) 
  \B( 1 - \f12  \Gamma_k   \B)
  \vpran{\frac{1}{\cos^{3+\gamma} \pthf\th2} - 1}
  g^2(v) \dsigma \dv \dw \\
&
\leq \frac{1}{2}\iiint
  |v - w|^\gamma b(\cos\theta)
  \mu(w) \vpran{\frac{1}{\cos^{3+\gamma} \pthf\th2} - 1}
  g^2(v) \dsigma \dv \dw 
  \leq 
  C \norm{g}^2_{L^2_{\gamma}}.
\end{align*}
We used $\mu \ast |v-w|^{\gamma} \asymp \ang v^{\gamma}$. For the $\f12 \Gamma_k g^2$ term, similarly we get 
\[
\bal
L^{(3)}_{1,1} & = -\f12
 \iiint
    |v - w|^\gamma b(\cos\theta)
    \mu(w) \left( 1 - \cos^{k} \f{\th}{2} \right)  g^2(v) \dsigma \dv \dw  \\
& \leq - C \int_0^{\pi/2} b(\cos \theta) \left( 1 - \cos^{k} \f{\th}{2} \right) \sin \theta \upd \theta
\cdot 
\int \ang v^{\gamma} g^2(v) d v 
\leq - C  \msf{b}_{k} \| g \|_{L^2_\gamma}^2.
\eal
\]
for some absolute constant $C$ independent of $k$.

\smallskip
\noindent\underline{\it Estimate of $L^{(1)}_{1,1}$}
A key observation in the proof of Lemma 4.2 in \cite{HTT20} is
that for $\delta \in (0, 1)$,
\begin{align*}
    |v - w|^\g \ge \d \ang{v - w}^\g - \d \one_{\{|v - w| ^\g \le \f{\d}{1 - \d}\}}.
\end{align*}
Bound of $L^{(1)}_{1,1}$ is given as :
\begin{align*}
    L ^{(1)} _{1, 1}
    = & - \frac18  \iiint
    |v - w| ^\g b (\cos \theta)
    \mu (w) (g(v') - g(v))^2 \dsigma \dv \dw
    \\
     \le &
    -\f{\d}8
    \iiint
    \ang{v - w} ^\g \ang w ^\g
    b (\cos \theta)
    \mu (w) \ang w ^{-\g} (g(v') - g(v))^2 \dsigma \dv \dw
    \\
    & \qquad
    + C _\d
    \iiint_{{\{|v - w| ^\g \le \f{\d}{1 - \d}\}}} 
    b (\cos \theta)
    \mu (w) (g(v') - g(v)) ^2 \dsigma \dv \dw
    \\
    \le & 
    -\f{\d}{16} \iiint
    \ang {v'} ^\g
    b (\cos \theta)
    \mu(w) \ang w ^{-\g} (g(v') - g(v)) ^2 \dsigma \dv \dw \\
    & \qquad + C _\d
    \iiint_{{\{|v - w| ^\g \le \f{\d}{1 - \d}\}}} 
    b (\cos \theta)|v-w|^{-\nu}
    \mu (w) (g(v') - g(v)) ^2 \dsigma \dv \dw\\
    \le & -\f{\d}{16} \iiint
    \ang {v'} ^\g
    b (\cos \theta)
    \mu(w) \ang w ^{-\g} (g(v') - g(v)) ^2 \dsigma \dv \dw \\
    & \qquad + C _\d
    \iiint
    b (\cos \theta)|v-w|^{-\nu}
    \mu (w) (g(v') - g(v)) ^2 \dsigma \dv \dw\\
    = & -\f{\d}{16} \iiint
    \ang {v'} ^\g
    b (\cos \theta)
    \mu(w) \ang w ^{-\g} (g(v') - g(v)) ^2 \dsigma \dv \dw 
    + C _\d J _1 ^{\Phi _{-\nu}} (g)  \\
        =&: I_1 + I_2.
\end{align*}
Combining estimate \cite[ (2.19)]{AMUXYJFA} and the bound \eqref{eq:coer_full_L} we have 
\begin{align*}
I_2 \leq C \norm{g}^2_{H ^{\nu / 2} (v)} 
\end{align*}
for some absolute constant $C$. On the other hand, 
\begin{align*}
    I _1 \leq & 
    -\f{\d}{32} \iiint
    b (\cos \theta)
    \mu(w) \ang w ^{-\g} (g(v') \ang{v'} ^{\g/2} - g(v) \ang v ^{\g/2}) ^2 \dsigma \dv \dw
    \\
    &
     +\f{\d}{16} \iiint
    b (\cos \theta)
    \mu(w) \ang w ^{-\g} 
    g (v) ^2 (\ang {v'} ^{\g/2} - \ang v ^{\g/2}) ^2 \dsigma \dv \dw
    \\
    \leq &  
    - c_0 J^{\Phi_0}_{1,\ast}(\ang{v}^{\gamma/2} g)
    + C \iiint
    b(\cos\theta)
    \mu(w)\ang{w}^{-\gamma} 
    g(v)^2 (\ang{v'}^{\gamma/2} - \ang{v}^{\gamma/2})^2 \dsigma \dv \dw\\
    \leq &  
    - c_0 J^{\Phi_0}_{1,\ast}(\ang{v}^{\gamma/2} g) +  C \norm{g}^2_{L^2_\gamma},
\end{align*}
where $c_0, C$ are independent of $k$, and the last term is bounded similarly as $I_{12}$ in Lemma 4.2 in \cite{HTT20}: 
\begin{align*}
    \iiint
 b(\cos\theta)
  \mu(w)\ang{w}^{-\gamma} 
  g(v)^2 (\ang{v'}^{\gamma/2} - \ang{v}^{\gamma/2})^2 \dsigma \dv \dw
\leq
  C \norm{g}^2_{L^2_\gamma}.
\end{align*}
Altogether, we have
\begin{align}\label{eq:L11_est1}
  L^{(1)}_{1,1}
\leq 
  -c_0 J^{\Phi_0}_{1,\ast}(\ang{v}^{\gamma/2} g)+ C \norm{g}_{L^2_\gamma}^2
  + C \| g \|_{H^{\nu/2}}^2
\end{align}
for $C$ independent of $k$. 

Note that $L^{(1)}_{1,1}$ is the same as $- \f18 C_{\gamma}(\mu, g)$ 
in \cite[Proposition 2.1]{alexandre2012smoothing}. Since the Gaussian satisfies the 
$\mathcal{U}(D_0, E_0)$ condition in \cite{alexandre2012smoothing}
\[
  \| \mu(v) \|_{L^1(v)} \gtr 1,  \quad \mu \geq 0,
  \quad \| \mu \|_{L^1_2} + \| \mu \|_{L \log L} \les 1, 
\]
Using the estimates of $C_{\gamma}(\mu, g)$ in \cite[(2.9)]{alexandre2012smoothing}, we obtain
\beq\label{eq:L11_est2}
L^{(1)}_{1,1} = -\f18 C_{\gamma}(\mu , g) 
\leq -c_1 \| \ang v^{\gamma/2} g \|_{H^{\nu/2}}^2  + c_2 \| \ang v^{\gamma/2} g \|_{L^2 }^2
\eeq
for some absolute constant $c_1, c_2$, where we replcaced $s$ in \cite{alexandre2012smoothing} by $\nu = 2s $. Since $\| g \|_{H^{\nu/2}} \les \| \ang v^{\gamma/2} g \|_{H^{\nu/2}}$ 
for $\gamma \geq 0$, adding $ \ups \times $ \eqref{eq:L11_est1} 
and $(1-\ups) \times $ \eqref{eq:L11_est2} with a small  $\ups \in (0, 1)$, we 
absorb the term  $ \| g \|_{H^{\nu/2}}^2$ and prove 
\beq\label{eq:L11_est3}
L^{(1)}_{1,1} \leq 
  - c( J^{\Phi_0}_{1,\ast}(\ang{v}^{\gamma/2} g)  
  +  \| \ang v^{\gamma/2} g \|_{H^{\nu/2}} ^2) + C 
   \| \ang v^{\gamma/2} g \|_{L^2 } ^2. 
\eeq
for some $k$-independent absolute constants $c, C> 0 $.

Recall $g(v)= h(v) \ang v^k$. 
Combining the estimates of $L_{1,1}^{(1)}, \, L_{1,1}^{(2)}, \,L_{1,1}^{(3)},  L_{1,2}$, using 
$\e$-Young's inequality,
we obtain 
\beq\label{eq:B_proof_L1}
\bal 
  L_1
& \leq
 - c \big( J^{\Phi_0}_{1,\ast}(\ang{v}^{\gamma/2} g)  
  +  \| \ang v^{\gamma/2} g \|_{H^{\nu/2}} ^2 \big)
  +
  C_1  \B( \|g \|_{H^{\nu/2}_{\gamma }}  \| g \|_{L^2_{\gamma }}
+  \|  g \|_{ L^2_{\gamma}}^2  
  \B)
- C_2 \msf{b}_{k}   \|g\|_{ L^2_\gamma }^2 +
C_k   \| h \|_{L^2_{\ell_0}}^2 \, , \\
& \leq 
 - \f{c}{2}  \big( J^{\Phi_0}_{1,\ast}(\ang{v}^{\gamma/2} g)  
  +  \| \ang v^{\gamma/2} g \|_{H^{\nu/2}} ^2 \big)
  + 
( C_3- C_2 \msf{b}_{k})   \|g\|_{ L^2_\gamma }^2 +
C_k   \| h \|_{L^2_{\ell_0}}^2 \, , \\
\eal 
\eeq
for some $k$-independent absolute constants $C_1, C_2, C_3, c > 0$.

\smallskip
\noindent\underline{\it Estimate of $L_2$.}
For $L_2$, we perform a commutator estimate similarly
\[
L _2
= \ang*{\cQ(h, \mu \ang v ^k), \, h \ang v ^k}
+ \left(
    \ang{\cQ(h, \mu), \, h \ang v^{2k}} 
    - \ang*{\cQ(h, \mu \ang v ^k), \, h \ang v ^k}
\right)
=: L_{2,1} + L_{2,2}.
\]
Applying Proposition \ref{prop:AMSY} with $(f, g, h) \rsa (h , \mu, h \ang v^k) $ and Lemma \ref{lem:AMSY_uniform} for $\Gamma_6$, we bound the commutator
\[
\bal
|L_{2,2} |& \les  C ( \| h \|_{L^2_{\ell_0}} 
  \| \mu \|_{H^{\nu/2}_{\gamma + \ell}} 
   + \| h \|_{L^2_{\gamma + k}} 
  \| \mu \|_{L^2_{\ell_0}} )  \| \ang v^k  h \|_{L^2_{\gamma }} \\
 & \quad  + C_k  \| h \|_{L^2_{\ell_0}}  \| \mu \|_{L^2_{\ell_0}} 
 \| \ang v^k h \|_{L^2_\gamma} 
 + C_k   \cdot \msf{b}_{k}  \| h \|_{L^2_{\ell _0}}
\| \mu \|_{L^2_{\gamma + 2k}} \| \ang v^k h \|_{L^2_{\gamma}} 
\\
& \leq C 
\| \ang v^k  h \|^2_{L^2_{\gamma }}
+ C_k \| h \|_{L^2_{\ell_0}}^2.
\eal
\]
where $C$ is independent of $k$. 

For $L_{2, 1}$, using \eqref{eqn: tonon-est1} with $\ze_1 = \nu,   \ze_2 = 0$,
$ k_1 = 2 (\gamma + \nu), k_2 =0$, 
and $(f, g, h) = (h , \mu, h \ang v^k)$, we bound 
\begin{align*}
L_{2, 1} &\leq C_k \| h \|_{L^1_{\gamma+\nu} } \| \ang v^k \mu \|_{H^{\nu}_{2(\gamma + \nu)}}
\| \ang v^k h \|_{L^2}
\leq C_k \| h \|_{L^1_{\gamma+\nu} } \| \ang v^k h \|_{L^2}  
\\
&\leq C_k \| h \|_{L^2_{\ell_0} } \| \ang v^k h \|_{L^2}
\leq 
C \| \ang v^k h \|^2_{L^2_\gamma}
+ C_k \| h \|^2_{L^2_{\ell_0}}, 
\end{align*}
where $\ell_0 \geq 12 + \gamma + \nu$ is chosen in \eqref{def:ell}. Summarizing we get 
\begin{align}\label{est:L^2}
    |L_2|\le C \| \ang v^k h \|^2_{L^2_\gamma}
+ C_k \| h \|^2_{L^2_{\ell_0}} \, .
\end{align}

\smallskip
\noindent\underline{\it Summary: estimate of $\BL$.} Recall $g= \ang v^k h$. 
Combining the  estimates \eqref{est:L^2} and \eqref{eq:B_proof_L1} we get 
\begin{align*}
 \ang{\BL h, h \ang{v}^{2k}}
\leq &  \;   C 
\| \ang v^k  h \|^2_{L^2_{\gamma }}
+ C_k \| h \|_{L^2_{\ell_0}}^2 
 - \f{c}{2}  \big( J^{\Phi_0}_{1,\ast}(\ang{v}^{\gamma/2} g)  
  +  \| \ang v^{\gamma/2} g \|_{H^{\nu/2}}  \big)
  + 
( C_3- C_2 \msf{b}_{k})   \|g\|_{ L^2_\gamma }^2 +
C_k   \| h \|_{L^2_{\ell_0}}^2 
\\ 
\leq &  \;   
 - \f{c}{2}  \big( J^{\Phi_0}_{1,\ast}(\ang{v}^{\gamma/2} g)  
  +  \| \ang v^{\gamma/2} g \|_{H^{\nu/2}}  \big)
  + 
( C_4- C_2 \msf{b}_{k})   \|g\|_{ L^2_\gamma }^2 +
C_k   \| h \|_{L^2_{\ell_0}}^2 
\end{align*}
for some $k$-independent constants $C_i, c>0$. 

Since $\msf{b}_{k}$ grows in $k$ \eqref{def:b2k} 
and $C_4, C_2$ are absolute, there exists  a large absolute constant $k_{*, 1}$, such that 
$( C_4- C_2 \msf{b}_{k}) \leq - \f12 C_2  \msf{b}_{k}$ 
for $k \geq b_{*, 1}$. For $k  \leq k_{*, 1}$, 
the constant $C_{ \eqref{t1-e2}, k}$ has an  $k$-independent constant lower bound. Thus, we prove 
\[
( C_4- C_2 \msf{b}_{k})   \|g\|_{ L^2_\gamma }^2 
\leq - \f12 C_2  \msf{b}_{k} \|g\|_{ L^2_\gamma }^2  
+ C_5  \ang{(-\BL) h, h \ang{v}^{2k}} + C_k \| h \|_{L^2_4}^2 
\]
for $C_i >0$ independent of $k$. 
Since $\ell_0 \geq 4$, combining the above two estimates, we prove 
\[
 \ang{\BL h, h \ang{v}^{2k}}
 \leq 
 - \f{1}{2} c ( J^{\Phi_0}_{1,\ast}(\ang{v}^{\gamma/2} g)  
  +  \| \ang v^{\gamma/2} g \|_{H^{\nu/2}}^2  )
  - \f12 C_2 \msf{b}_{k}    \|g\|_{ L^2_\gamma }^2 +
C_k   \| h \|_{L^2_{\ell_0}}^2 
+ C_5  \ang{(-\BL) h, h \ang{v}^{2k}}
\, . \\
\]

Rearranging the $\BL$-term, we prove \eqref{est:newboundB} with absolute constants 
on the negative terms.
\end{proof}

Recall the constant $C(\msf{b})$ from \eqref{def:Cb} and $\msf{b}_{\ell}$ from
\eqref{def:b2k}, %
and $\ell_0$ from \eqref{def:ell}. We first choose $\lla$ large enough such that 
\beq
\cBla \teq %
C_{ \eqref{est:newboundB} } \msf{b}_{ \lla } > 64  C(\msf{b})   \| \cM \|_{L^2_{\ell_0}(\vc)},
\quad \lla \geq \ell_0. 
\label{def:lla}
\eeq

With the above choice of $ \lla$, we define the decomposition of $b$ and $\Phi$ from \eqref{eqn: split-b} and  \eqref{eqn: split-Phi} adapted to the weight $\ang \vc^{\lla}$: 
\begin{align*}
b\vpran{\cos\theta} & = b\vpran{\cos\theta} \big(\one _{\lvert\sin(\theta)\rvert \geq \varepsilon} + \one _{\lvert\sin(\theta)\rvert < \varepsilon}\big) = b _1\vpran{\cos\theta} + b _2\vpran{\cos\theta}\,, \\ 
\Phi _1 (|u|) & = |u| ^\g  (\chi _{\d ^{-1}} (u) - \chi _\d (u)),  
\qquad 
\Phi _2 (|u|) = |u| ^\g (1 -  \chi _{\d ^{-1}} (u) + \chi _\d (u)).
\end{align*}

We define the  decomposition \eqref{def: A-B} of $\BL$ associated to these parameters
\[
 \BL = \BB + \BK. 
\]

\subsubsection{$\BB$ part}

Since $\lla$ is absolute, using estimates \eqref{t1-e2}, we fix an absolute constant $\clam > 0, \clam \leq C_{ \eqref{est:newboundB} }$  such that
\beq\label{def:clam:a}
 \la \BB h , h \ang \vc^{ \ell } \ra_{L^2(\vc)} 
 \leq - 4 \clam \| \ang \vc^{\gamma/2 +\ell/2} h \|_{H^{\nu/2}(\vc)}^2,
  \quad \forall \, \ell \in [\ell_0, 2 \lla] \, , 
 \quad 2 \clam \leq C_{ \eqref{est:newboundB} } \, .
\eeq

An immediate consequences of Lemma \ref{lem:coerL} is the following.

\begin{cor}[Coercivity of $\BB$]\label{lem:B-bound-J1-ast}
Let $\clam, \cBla$ be the constant chosen in \eqref{def:clam:a}, \eqref{def:lla}.
For any $\ell \geq \lla$, we have 
\beq
\bal
 \la \BB h , h \ang v^{\ell} \ra_{L^2(v)} 
& \leq 
   -  C_{ \eqref{est:newboundB} } ( J _{1, \ast} ^{\Phi _0} (\ang v ^{\f\g2 + \ell} h) 
        + \msf{b}_{\ell}  \| h \|_{L^2_{\gamma + \ell}(v)}^2
           + \norm{h}^2_{H^{\nu/2}_{\gamma+\ell}(v)} )
        +  C_\ell \| h \|_{ L^2_{\ell_0 }(v) }^2 \,  \\
 & \leq - 2 \clam 
 \| \ang v^{\gamma/2 + \ell/2} h \|_{H^{\nu/2}(v)}^2 
 - \cBla 
 \| \ang v^{\gamma/2 + \ell/2} h \|_{L^2(v)}^2  +  C_\ell  \| h \|_{L^2_{\ell_0}(v)}^2 \, .
 \eal 
 \label{def:clam:b}
\eeq
We also have for any $\ell \in [\ell_0, 2 \lla]$, 
\begin{align}\label{B_coerc_pure_diss}
\la \BB h , h \ang v^{\ell} \ra_{L^2(v)}  \le -C_{\cB, 1} J _{1, \ast} ^{\Phi _0} (\ang v ^{\f\g2 + \ell} h), 
\end{align}
where $C_{\cB, 1}$ only depends on $\ell_a$, $\clam$, and $C_{\eqref{est:newboundB}}$.
\end{cor}

\begin{proof}

Using  estimates \eqref{t1-e2} for $\BK_k = \BK $ associated with $ k = \lla$, 
and $\BL = \BB + \BK$, we obtain 
\[
 \la \BB h , h \ang v^{\ell} \ra_{L^2(v)} 
 =  \la \BL h , h \ang v^{\ell} \ra_{L^2(v)} 
 -  \la \BK h , h \ang v^{\ell} \ra_{L^2(v)}  \, ,
\]
with 
\[
 |\la \BK h , h \ang v^{\ell} \ra_{L^2(v)}|
 \les_\ell \|  v^{\ell} \BK h  \|_{L^2(v)}  \| h \|_{L^2(v)}
 \les_\ell  \| h \|_{L^2_4(v)}  \| h \|_{L^2(v)} \les  \| h \|_{L^2_4(v)}^2  \, .
\]
Combining the above estimates, using \eqref{est:newboundB} for $\BL$,  $2 \clam \leq C_{ \eqref{est:newboundB} }$, and $C_{ \eqref{est:newboundB} } \msf{b}_{ \lla }$, we complete the proof.  

To prove (\ref{B_coerc_pure_diss}) we use (\ref{def:clam:a}) and note that 
\begin{align*}
 C_\ell \| h \|_{ L^2_{\ell_0 } }  \le   C_\ell  \| \ang v^{\gamma/2 + \lla} h \|_{H^{\nu/2}(v)}^2   \le   -\frac{C_\ell}{4 \clam}\la \BB h , h \ang v^{2 \lla} \ra_{L^2(v)} .
\end{align*}
Using this bound to estimate  the last term in (\ref{def:clam:b}) yields 
$$
\la \BB h , h \ang v^{2 \lla} \ra_{L^2(v)} \le - C_{ \eqref{est:newboundB} }  J _{1, \ast} ^{\Phi _0} (\ang v ^{\f\g2 + \ell} h)  -\frac{C_\ell}{4 \clam}\la \BB h , h \ang v^{2 \lla} \ra_{L^2(v)}
$$
which implies (\ref{B_coerc_pure_diss}) after choosing 
$$
C_{\cB, 1} := C_{ \eqref{est:newboundB} } \left( 1 + \frac{C_\ell}{4 \clam}\right)^{-1}.
$$
Since $\ell \in [\ell_0, 2 \lla]$ and $C_\ell$ is increasing in $\ell$, the constant $C_{\cB, 1}$ only depends on  $\lla$. 
\end{proof}

The next lemma provides a sharper version of \eqref{eqn: tonon-est2} in the case of $g=h$:
\begin{lemma} \label{lem:Tonon-strong}
Recall $\ell_0 \geq  12 + 2\gamma + 2 \nu > 11 -2 \gamma $ from \eqref{def:ell}. Let $\ell \geq \ell_0$. 
We have
\begin{align}\label{Tonon-est3II}
  \la \cQ (f, g), g \ra _{\LLl (v)}
&\leq
  {\bf{C_1}} \|f\|_{L^2_{\ell_0}}   \ang{(-\BB) g, g \ang v^{\ell}} _{L ^2 (v)} 
+ C \| f \|_{L^2_{\gamma + \ell}} 
  \| g \|_{L^2_{\ell_0}}  \| g \|_{L^2_{\gamma + \ell}}  + C_\ell \|f\|_{L^2_{\ell_0}}
\| g \|_{ H^{\nu/2}_{\ell_0} }^2
\end{align}
for some absolute constant $C, {\bf C_1}>0$ independent of $\ell$. 

In particular, with an $\ell$-dependent constant, we have 
  \begin{align}\label{Tonon-est3II:b}
    \la \cQ (f, g), g \ra _{\LLl (v)}
        \les_{\ell}
     \norm{f}_{L^2_{\gamma + \ell}} 
        \ang{ (-\BB) g, g}_{\LLl (v)} .
  \end{align}

\end{lemma}

\begin{proof}
We mainly extend the result in \cite[Lemma 2.3]{HTT20}(ii) from the weakly singular case with $\nu \in (0, 1)$  to the strongly singular case where $\nu \in (1,2)$ and \emph{remove} the $\ell$-dependence in the leading-order coefficient. 
Using their notation, we have
\begin{align*}
	\la \cQ (f, g), g \ra _{L ^2 _\ell}
 & =\la \cQ (f, \ang{V}^{\ell/2}g), \ang{V}^{\ell/2}g \ra _{L ^2}+ (\la \cQ (f, g), g \ra _{L ^2 _\ell}
    - \la \cQ (f, \ang{V}^{\ell/2}g), \ang{V}^{\ell/2}g \ra _{L ^2}) 
\\
   & =: I+J. 
\end{align*}
Recall that in the proof of Lemma 2.3 (ii) in \cite{HTT20}, the term $I$ is decomposed as 
\begin{align*}
  I = I ^\delta _{11}
	+ I ^\delta _{12}
	+ I ^\delta _2
    + I ^{\delta, c}.
\end{align*}
The bound for $I ^{\delta, c}, I ^\delta _2, I ^\delta _{12}$ computed in  \cite{HTT20} (page 714 for $I^{\delta,c}$, page 715 for $I^{\delta}_2$ and $I^{\delta}_{12}$) already applies to $\nu\in(0,2)$ for the following reasons: $I ^{\delta, c}$ is independent of $\nu$ because the kernel is non-singular. The term  $I ^\delta _2$ uses the cancellation lemma, which applies to the full range of $\nu$. In the estimate of $I ^\delta _{12}$ there is a $\sin(\frac{\theta}{2})^2$ (see (2.7)) which will cancel the singularity from $b_\delta$ for the full range of $\nu$.  Summarizing, we have  for all  $0 < \nu < 2$,
\begin{align*}
	I ^{\delta, c}
	+
	I ^\delta _2
	+
	I ^\delta _{12}
	\leq
	C \norm{f} _{L ^2 _{\ell_0}}
	\norm{g} ^2 _{\LLgl},
\end{align*}
where $C$ is independent of $\ell$. 

The bound of $I^\delta _{11}$ follows from Lemma \ref{lem:bound-J1-ast}. Let $G (v) = g (v) \ang{v} ^{\f{\g}2 + \frac{\ell}{2}}$ and $\tilde f (v) = f (v) \ang{v} ^{\f{\g}2}$. Then by Lemma \ref{lem:bound-J1-ast} and 
\eqref{def:clam:b},
for all $0 < \nu < 2$,
\begin{align*}
	I ^\delta _{11}
 &\leq
   C	\iint _{\R ^6 \times \Ss ^2}
	b _\delta(\cos \theta)
	|\tilde f (w)|
	(G (v') - G (v)) ^2
	\dv
	\dw
	\dsigma
\\
& \leq
  C \|\tilde f\|_{L^1_{\nu}} 
\|G\|_{H^{\frac{\nu}{2}}}\left( J_{1,\ast}^{\Phi_0}(G) + \|G\|^2_{H^{\frac{\nu}{2}}}\right)^{1/2}
\\
& \leq
 C \|f\|_{L^2_{\ell_0}} 
\|\ang{v} ^{\f{\g}2 + \frac{\ell}{2}} g\|_{H^{\frac{\nu}{2}}} \left( J_{1,\ast}^{\Phi_0}(\ang{v} ^{\f{\g}2 + \frac{\ell}{2}} g) + \|\ang{v} ^{\f{\g}2 + \frac{\ell}{2}} g\|^2_{H^{\frac{\nu}{2}}}\right)^{1/2}
\\
& \le  %
C
\|f\|_{L^2_{\ell_0}} J_{1,\ast}^{\Phi_0}(\ang{v} ^{\f{\g}2 + \frac{\ell}{2}} g) + %
C \|f\|_{L^2_{\ell_0}}  \|\ang{v} ^{\f{\g}2 + \frac{\ell}{2}} g\|^2_{H^{\frac{\nu}{2}}}
\\
& \le {2 \, \bf{C_1}} \|f\|_{L^2_{\ell_0}} 
\left(  C \ang{ (-\BB) g, g \ang v^{\ell}} _{L ^2 (v)} - \msf{b}_{\ell}  \| g \|_{L^2_{\gamma + \ell}}^2
- \norm{g}^2_{H^{\nu/2}_{\gamma+\ell}} + C_\ell  \| g \|_{ H^{\nu/2}_{\ell_0} }^2  \right)  \, , 
\end{align*}
where $C > 0$ is absolute constant,  $\bf C_1$ is a generic large number to be chosen 
and $C_\ell > 0$. The upper bound is non-negative by \eqref{def:clam:b}. 
Summarizing we obtain 
\begin{align*}
    I
& \le   
2 \, {\bf{C_1}} \|f\|_{L^2_{\ell_0}} 
\left( C \ang{ (-\BB) g, g \ang v^{\ell}} _{L ^2 (v)} - \msf{b}_{\ell/2}  \| g \|_{L^2_{\gamma + \ell}}^2 - \norm{g}^2_{H^{\nu/2}_{\gamma+\ell}}
 + C_\ell  \| g \|_{ H^{\nu/2}_{\ell_0} }^2 \right)
+ C \norm{f} _{L ^2 _{\ell_0}}
\norm{g} ^2 _{\LLgl}.
\end{align*}
The constant depends on $\ell$ \emph{only} via the lower order term. 

We now estimate the commutator $J$: using Lemma \ref{lem:AMSY_uniform} and \ref{prop:AMSY}
\begin{align*}
    |J| =&  |\la \cQ (f, g), \ang{V}^{\ell} g \ra _{L ^2}
    - \la \cQ (f, \ang{V}^{\ell/2}g), \ang{V}^{\ell/2}g \ra _{L ^2}| 
\\
    \le  & \, \abs{\Gamma_{6, \ell/2}(f, g, \ang{V}^{\ell/2}g)} + \abs{\cE_{\ell/2}(f, g, \ang{V}^{\ell/2}g)}
\\
  \le & \, 
  C ( \| f \|_{L^2_{\ell_0}} 
  \| g \|_{H^{\nu/2}_{\gamma + \ell}} 
   + \| f \|_{L^2_{\gamma + \ell}} 
  \| g \|_{L^2_{\ell_0}} )  \| g \|_{L^2_{\gamma + \ell}}
  + C_\ell  \| f \|_{L^2_{\ell_0}}  \| g \|_{L^2_{\ell_0}} 
 \| g \|_{L^2_{\ell +\gamma} }
\\
& \quad \, 
 + C  \cdot \msf{b}_{\ell/2}  \| f \|_{L^2_{\ell_0}}
\| g \|^2_{L^2_{\gamma + \ell}},
\end{align*}
where we recall that $\msf{b}_{m} = \int_0^{\pi/2} b(\cos \th) ( 1 - \cos^m \f{\theta}{2} ) \sin \th \upd \theta$ 
for $m\geq 0$. Combining $I$ and $J$ we obtain: 
\begin{align*}
    I+J
\le & \;  
  C ( \| f \|_{L^2_{\ell_0}} 
  \| g \|_{H^{\nu/2}_{\gamma + \ell}} 
   + \| f \|_{L^2_{\gamma + \ell}} 
  \| g \|_{L^2_{\ell_0}} )  \| g \|_{L^2_{\gamma + \ell}}
  + C_\ell  \| f \|_{L^2_{\ell_0}}  \| g \|_{L^2_{\ell_0}} 
 \| g \|_{L^2_{\gamma + \ell } }
 + C  \cdot \msf{b}_{\ell/2}  \| f \|_{L^2_{\ell_0}}
\| g \|^2_{L^2_{\gamma + \ell}} 
\\
& + 2 \, {\bf{C_1}} \|f\|_{L^2_{\ell_0}}\left(  C \ang{ (-\BB) g, g \ang v^{\ell}} _{L ^2 (v)} - \msf{b}_{\ell /2}  \| g \|_{L^2_{\gamma + \ell}}^2 - \norm{g}^2_{H^{\nu/2}_{\gamma+\ell}} 
+ C_\ell  \| g \|_{ H^{\nu/2}_{\ell_0} }^2  \right) 
 + C \norm{f} _{L ^2 _{\ell_0}}
	\norm{g} ^2 _{\LLgl}
\end{align*}
Since $\msf{b}_{\ell/2}$ and $\msf{b}_{2,\ell/2}$ grow at the same rate in terms of $\ell$,
we get $\msf{b}_{\ell/2} \les \msf{b}_{2,\ell/2}$ for some $\ell$-independent absolute constant. By choosing $\bf{C_1}$ large enough, we can control the term with $\msf{b}_\ell$ by the one with $\msf{b}_{2,\ell}$ 
and control the terms $\| g \|_{L^2_{\gamma + \ell}}^2, 
\| g \|_{H^{\nu/2}_{\gamma + \ell}}^2$ 
with absolute constants, and obtain
\begin{align*}
 I + J
& \leq
{\bf{C_1}} \|f\|_{L^2_{\ell_0}}\left( 2 C \ang{ (-\BB) g, g \ang v^{\ell}} _{L ^2 (v)} - \msf{b}_{\ell/2}  \| g \|_{L^2_{\gamma + \ell}}^2 - \norm{g}^2_{H^{\nu/2}_{\gamma+\ell}} 
 + 2  C_\ell  \| g \|_{ H^{\nu/2}_{\ell_0} }^2
\right) 
\\
& \quad \, 
+ C \| f \|_{L^2_{\gamma + \ell}} 
  \| g \|_{L^2_{\ell_0}}  \| g \|_{L^2_{\gamma + \ell}}
+ C_\ell  \| f \|_{L^2_{\ell_0}}  \| g \|_{L^2_{\ell_0}} 
 \| g \|_{L^2_{\gamma + \ell} }.
\end{align*}

Since $\ell_0 \leq \ell < \ell + \gamma$, using interpolation 
$ C_\ell \| g \|_{L^2_{\ell_0}} 
 \| g \|_{L^2_{\gamma + \ell}}
 \leq {\bf{C_1}}  \| g \|_{H^{\nu/2}_{\gamma + \ell}}^2 + 
 C_\ell' \| g \|_{ H^{\nu/2}_{ \ell_0}}^2$ and the above estimates, 
  dropping the negative terms, 
 and increasing the absolute constants, we prove \eqref{Tonon-est3II}.
\end{proof}

\subsubsection{$\BK$ part}

The next lemma contains a sharper version of the estimate proven in Proposition 4.8 from \cite{AMSY}.
\begin{lemma} \label{lem:bound-mathA}
    For any $N \ge 0$ we have the following estimate: 
    \begin{align}\label{est:dec-A}
        \norm{ \mu^{-3/4}\BK h}_{L^2 (v)} 
        \leq 
        C _N \norm{ \ang{v}^{-N}h}_{L^2 (v)}.
    \end{align}
\end{lemma}
\begin{proof}
Written in terms of the gain and loss terms, the operator $\BK$ has the form
\begin{align}\label{def: mathbrA}
    \BK h
    &= \BL_{\Phi_1, b_1} h + \cQ ^-_{\Phi_1, b_1} (\mu, h)  \nn
    \\
    &= \cQ ^+_{\Phi_1, b_1} (\mu, h)
       - \cQ ^-_{\Phi_1, b_1} (\mu, h)
       + \cQ ^+_{\Phi_1, b_1} (h, \mu)
       - \cQ ^-_{\Phi_1, b_1} (h, \mu)
       + \cQ ^-_{\Phi_1, b_1} (\mu, h) \nn
    \\
    &= \cQ ^+_{\Phi_1, b_1} (\mu, h)
       + \cQ ^+_{\Phi_1, b_1} (h, \mu)
       - \cQ ^-_{\Phi_1, b_1} (h, \mu), 
\end{align}
where $\cQ ^+ _{\Phi _1, b _1}, \cQ ^- _{\Phi _1, b _1}$ are the gain and loss terms for the cutoff Boltzmann equation, defined in \eqref{eqn: cQ-pm}. We start with the bounds of the two gain terms. Recall
\begin{align*}
    \cQ ^+ _{\Phi _1, b _1} (h, \mu) (v)
    &= \iint_{\R^3 \times \Ss^2}
    \Phi _1 (|v - w|) b _1 (\cos \theta) h (w') \mu (v') \dsigma \dw.
\end{align*}
The truncation $\Phi _1$ gives that in the support of $\Phi _1 (|v - w|)$ it holds that
\begin{align} \label{bound:v-v-ast-comp}
    |v| \leq |w| + 4 \delta^{-1}, 
    \qquad
    |w| \leq |v| + 4 \delta^{-1}.
\end{align}
Denote $u = v - w$, and 
\begin{align*}
u ^\pm := \f12 u \pm \f{|u|}2 \sigma.
\end{align*}
Then the Cauchy-Schwarz inequality implies that 
\begin{align*}
    |v'| ^2 = |v - u ^-| ^2 &\le (1 + 1/15) |v| ^2 + 16 |u ^-| ^2 \le \f{16}{15} |v| ^2 + 16 |u| ^2,
    \\
    |v'| ^2 = |w + u ^+| ^2 &\le (1 + 1/15) |w| ^2 + 16 |u ^+| ^2 \le \f{16}{15} |w| ^2 + 16 |u| ^2.
\end{align*}
Recall $\mu (v) \approx \expo{-\kp _2 |v| ^2}$ with $\kp _2 = \f56$. Therefore, $\kp _2 |v'| ^2 \le \f{16}{15} \kp _2 |v| ^2 + \f{40}3 |u| ^2$, thus 
\begin{align*}
    \mu (v) ^\f{16}{15} \le C \mu (v') \expo{\f{40}3 |u| ^2} \implies \mu (v) ^\f{4}{5} \le C \mu (v') ^{\f34} \expo{10 |u| ^2}.
\end{align*}

\begin{equation*}
    \mu (v) \mu ^{-3/4} (v')
    \leq
    C \mu ^{1/5} (v) \expo{10 |u| ^2}
    \quad \text{and} \quad 
    \mu (w) \mu ^{-3/4} (v')
    \leq
    C \mu ^{1/5} (w) \expo{10 |u| ^2}
\end{equation*}
Let $\varphi \ge 0$ be an arbitrary test function. Then
\begin{align*}
    \int _{\R ^3} \left| \cQ ^+ _{\Phi _1, b _1} (h, \mu) \mu ^{-3/4} (v) \right| \varphi(v) \dv
    & \le 
    \int _{\R ^6} \int_{\Ss ^2} \Phi _1 (|u|) b _1 (\cos \theta) |h(w)| \mu (v) \mu ^{-3/4}(v') \varphi (v') \dsigma \dw \dv
    \\
    & \le C
    \int _{\R ^6} \int_{\Ss ^2} \Phi _1 (|u|) b _1 (\cos \theta) |h(w)| \mu ^{1/5} (v) \expo{10 |u| ^2}
    \varphi (v') \dsigma \dw \dv
    \\
    & \le
    C _\d \int _{\R ^6} \int_{\Ss ^2} \expo{10 |u| ^2} \Phi _1 (|u|) b _1 (\cos \theta) |h(w)| \mu ^{1/{10}} (w) \mu ^{1/{10}} (v) \varphi (v') \dsigma \dw \dv
    \\
    & = C _\d \int_{\R ^3} \cQ ^+ _{\expo{10 |u| ^2} \Phi _1, b _1} (|h| \mu^{1/{10}}, \mu^{1/10}) (v) \varphi (v) \dv.
\end{align*}
Since $\varphi$ is arbitrary, we have 
\begin{align*}
    \left| \cQ ^+ _{\Phi _1, b _1} (h, \mu) \mu ^{-3/4} (v) \right| \le C _\d \cQ ^+ _{\expo{10 |u|^2} \Phi _1, b _1} (|h| \mu^{1/{10}}, \mu^{1/10}) (v).
\end{align*}
Similarly, 
\begin{align*}
    \left| \cQ ^+ _{\Phi _1, b _1} (\mu, h) \mu ^{-3/4} (v) \right| \le C _\d \cQ ^+ _{\expo{10 |u|^2} \Phi _1, b _1} (\mu^{1/{10}}, |h| \mu^{1/10}) (v).
\end{align*}
Using Young's inequality, and the fact that $\expo{10 |u| ^2} \Phi _1 (|u|)$ is bounded, we have
\begin{align*}
    \left\| \cQ ^+ _{\Phi _1, b _1} (h, \mu) \mu ^{-3/4} \right\| _{L ^2 (v)} \le C _\d \| b _1 \| _{L ^1 (\theta)} \|h \mu ^{1/{10}} \|_{L ^1 (v)}
    \le C _{\d, \e, N} \| \ang v ^{-N} h \| _{L ^2 (v)},
\end{align*}
and 
\begin{align*}
    \left\| \cQ ^+ _{\Phi _1, b _1} (\mu, h) \mu ^{-3/4} \right\| _{L ^2 (v)} \le C _\d \| b _1 \| _{L ^1 (\theta)} \|h \mu ^{1/{10}} \|_{L ^1 (v)}
    \le C _{\d, \e, N} \| \ang v ^{-N} h \| _{L ^2 (v)}.
\end{align*}

Furthermore, for the loss term, by~\eqref{bound:v-v-ast-comp} we have
\begin{align*}
    \cQ ^- _{\Phi _1, b _1} (h, \mu) (v) \mu^{-3/4} (v)
    \le C _\d \vpran{\iint _{\R^3 \times \Ss^2} \Phi _1 (|v - w|) b _1 (\cos \theta) h (w) \mu ^{1/10} (w) \dsigma \dw} \mu (v) \mu ^{-1/10} (v) \mu ^{-3/4} (v).
\end{align*}
Therefore, 
\begin{equation*}
    \left\| \cQ ^- _{\Phi _1, b _1} (\mu, h) \mu ^{-3/4} \right\| _{L ^2 (v)}
    \le
    C _\d \| b _1 \| _{L ^1 (\theta)} \|h \mu ^{1/{10}} \|_{L ^1 (v)} \le C _{\d, \e, N} \| \ang v ^{-N} h \| _{L ^2 (v)}. 
\end{equation*}
which, together with bounds for the gain terms, completes the bound for $\BK$. We omit the dependence on $\d, \e$ as they are fixed constants.
\end{proof}

For later use, we can further add polynomial weights in the bound of $\BK$:
\begin{lemma} \label{lem:bound-mathA-poly}
We have the following estimate: 
    \begin{align}\label{est:dec-A-poly}
    \norm*{\cQ ^+ _{\Phi _1, b _1} (h, \, p_2 \mu) \cdot p _1 \mu^{-3/4}} _{L ^2 (v)} 
    + 
    \norm*{\cQ ^+ _{\Phi _1, b _1} (p_2 \mu, \, h) \cdot p _1 \mu^{-3/4}} _{L ^2 (v)} 
    \leq 
    C _N \norm*{\ang v ^{-N} h} _{L ^2 (v)},
    \qquad
    \forall N \geq 0,
\end{align}
where $p _1, p _2$ are functions that have polynomial growth in $v$.
\end{lemma}
\begin{proof}
The proof follows closely from the proof of Lemma~\ref{lem:bound-mathA}, where $\mu^\alpha$ bounds $p_1, p_2$ for any $\alpha > 0$. 
\end{proof}

By scaling, we can get the corresponding norms of $\cK _1$.
\begin{cor}
    \label{cor: cA-bound}
    For any $N \in \R$ we have
    \begin{align*}
        \| \cM ^{-1/4} \cM^{-1/2} \cK _1 (g) \| _{\LL (V)} \les _N \cs ^{\g + 3} \| \ang \vc ^{-N}  g \| _{\LL (V)}.
    \end{align*}
\end{cor}

\begin{proof}
    Recall that we can rewrite it using $\BK$ and $\gc$ based on definition \eqref{def: Kx}:
 \begin{align*}
        \cM ^{-1/4} \cM^{-1/2} \cK _1  (g) (V) = \mu ^{-1/4} (\vc) \cdot \cs ^{\g + 3} \mu ^{-1/2} (\vc) \BK ( \gc) (\vc).
        \end{align*}
Thus by  Lemma \ref{lem:bound-mathA}, we obtain 
    \begin{align*}
        \| \cM ^{-1/4} \cM^{-1/2} \cK _1  g \| _{\LL (V)} = \cs ^{\g + 3} \| \mu ^{-3/4} (\vc) \BK ( \gc) (\vc) \| _{\LL (V)} \le C _N \cs ^{\g + 3} \| \ang \vc ^{-N} g \| _{L ^2 (V)},
    \end{align*}
    which proves the corollary.
\end{proof}

We next derive the weighted version with higher derivatives.

\begin{lemma} 
    \label{lem:Deriv-A-1}
    For any $N \in \R$, $k \ge 0$, we have
    \begin{align}
        \label{eqn: Dk-cK}
        \| \cM ^{-1/4} \cM^{-1/2} D ^k \cK _1 (g) \| _{\LL (V)} \les _N \cs ^{\g + 3} \| \ang \vc ^{-N} D ^{\le k} g \| _{\LL (V)}.
    \end{align}
    Moreover, for $\eta \in \{\etau, \etab\}$, we have
    \begin{align*}
        \| \cMM ^{-1/2} \cK _1 (g) \| _{\cEel ^k} ^2 \les \| g \| _{\cALul ^k} ^2 + \es ^{10} \| g \| _{\cALel ^k} ^2.
    \end{align*}
    Recall the $\cEel ^k$ and $\cALel ^k$ norms are defined in \eqref{def: cEel} and \eqref{def: cALel}.
\end{lemma}

\begin{proof}
    Recall the definition of $\cK _1$ is given by \eqref{def: cK1}:
    \begin{align*}
        \cK _1 (g) := \cQ ^+ _{\td \Phi _1, b _1} (\cM, g) + \cQ _{\td \Phi _1, b _1} (g, \cM).
    \end{align*}
    To differentiate it, note that 
    \begin{align*}
        \cQ _{\td \Phi _1, b _1} (g, \cM) = T _{\td \Phi _1, b _1} (g, \cM, 1), 
    \end{align*}
    with $T _{\td \Phi _1, b _1}$ defined similar to $T$ in \eqref{def: T}, with kernel $\Phi$ and $b$ replaced by $\td \Phi _1$ and $b _1$. Therefore, the same Leibniz rule holds: fixing $|\al| + |\b| = k$, we have
    \begin{align}
        D ^{\al, \b} \cQ _{\td \Phi _1, b _1} (g, \cM) &= \sum _{\substack{
            \al _1 + \al _2 + \al_3 = \al \\
            \b _1 + \b _2 = \b
        }} C ^\al _{\al _1} C ^\b _{\b _1} \cdot T _{(D^{\al_3}\td \Phi _1), b _1} (D ^{\al _1, \b _1} g, D ^{\al _2, \b _2} \cM, 1) \nn \\
        &= \sum _{\substack{
            \al _1 + \al _2 + \al_3 = \al \\
            \b _1 + \b _2 = \b
        }} C ^\al _{\al _1} C ^\b _{\b _1} \cdot \cQ _{(D^{\al_3}\td \Phi_1), b _1} (D ^{\al _1, \b _1} g, D ^{\al _2, \b _2} \cM), 
        \label{eqn: Leibniz-Q}
    \end{align}
    where due to the homogeneity of $D^{\al_3}$, $|D^{\al_3}\td \Phi _1(V/\cs)| \leq C |V/\cs|^\gamma (\chi' _{\d ^{-1}} (V/\cs) - \chi' _\d (V/\cs))$.
    Leibniz rule for $\cQ ^\pm$ holds analogously. Using 
    \eqref{eq:DabM} in Lemma \ref{lem:basis}, we have the bounds on the derivatives of $\cM$:
    \begin{align}
        |D ^{\al _2, \b _2} \cM | \les _k \cM \ang \vc ^{2 |\al _2| + |\b _2|}. \label{DabM}
    \end{align}
    Following the same proof of Lemma \ref{lem:bound-mathA}, and using Lemma \ref{lem:bound-mathA-poly}, we derive a similar bound:
    \begin{align*}
        \| \cM ^{-1/4} \cM^{-1/2} D ^k \cQ ^\pm _{\td \Phi _1, b _1} (D ^{\al _1, \b _1} g, D ^{\al _2, \b _2} \cM) \| _{\LL (V)} \les _N \cs ^{\g + 3} \| \ang \vc ^{-N} D ^{\al _1, \b _1} g\| _{\LL (V)}.
    \end{align*}
    After taking summation and combining the $\cQ ^+ _{\td \Phi _1, b _1} (g, \cM)$ part, we conclude the proof of the desired bound in $V$.

    Using the definition of $\cEel ^k$ with parameters chosen in Lemma \ref{lem:L_m_Dalphabeta}, we have 
    \begin{align}
        \label{eqn: cK-cE-k}
        \| \cM ^{-1/2} \cK _1 (g) \| _{\cEel ^k} ^2 \asymp_{k, \ell} \varpi _{k, \ell} \| \ang \vc ^\f{k \ell}2 \cM ^{-1/2} \cK _1 (g) \| _{\cYe} ^2 + \| D ^k (\cM ^{-1/2} \cK _1 (g)) \| _{\cYe} ^2. 
    \end{align}
    First, we study the $L ^2$ part. 
    Note that $\ang \vc ^\f{k \ell}2 \les _{k, \ell} \mu ^{-1/4} (\vc) = \cM ^{-1/4}$, so 
    \begin{align*}
        \| \ang \vc ^\f{k \ell}2 \cM ^{-1/2} \cK _1 (g) \| _{\cYe} ^2 \les _{k, \ell} \| \cM ^{-1/4} \cM ^{-1/2} \cK _1 (g) \| _{\cYe} ^2 \le \int _{\R ^3} \ang X ^\eta \cs ^{2 \g + 6} \| \ang \vc ^{\f\ell2 + \f\g2} g \| _{L ^2 (V)} ^2 \dX.
    \end{align*}
    The last step is an application of Corollary \eqref{cor: cA-bound}.
    Using \eqref{eq:dec_S} and \eqref{eqn: Rs-est}, we bound 
    \begin{align*}
        \cs^{\g + 3} \les \ang X^{-(r - 1)(\g + 3)} + \rs^{-(r - 1)(\g + 3)} \le \ang X^{-(\etab - \etau)} + \es ^{10}.
    \end{align*}
    Here we used $(r - 1) (\g + 3) = r (1 + \om) \ge 2 (\etab - \etau)$ from \eqref{def: om}. Therefore, 
    \begin{align}
        \| \ang \vc ^\f{k \ell}2 \cM^{-1/2} \cK _1 (g) \| _{\cYe} ^2 
        & \les _{k, \ell} \int _{\R ^3} \ang X ^{\eta - (\etab - \etau)} \cs ^{\g + 3} \| g \| _{\LLgl} ^2 \dX + \es ^{10} \int _{\R ^3} \ang X ^\eta \cs ^{\g + 3} \| g \| _{\LLgl} ^2 \dX \nn \\
        & \les \| g \| _{\cALul} ^2 + \es ^{10} \| g \| _{\cALel} ^2.
        \label{eqn: cK-cY}
    \end{align}

    For the higher derivative part, using $\cM = \mu(\vc) = \cs^3 \cMM$ 
    and \eqref{eq: Dab_cs}, \eqref{eq:M11/2} in Lemma \ref{lem:basis},  
    we have the bounds on the derivatives of $\cM$:
    \begin{align*}
        |D ^k \cM ^{-1/2}| \les _k \cM ^{-1/2} \ang \vc ^{2 k}.
    \end{align*}
    So by the Leibniz rule we have 
    \begin{align*}
        D ^k (\cM^{-1/2} \cK _1 (g)) \le |D ^{\le k} (\cM^{-1/2})| \cdot |D ^{\le k} \cK _1 (g)| \les _k |\ang \vc ^{2 k} \cM^{-1/2} D ^{\le k} \cK _1 (g)| \les _k |\cM ^{-1/8} \cM^{-1/2} D ^{\le k} \cK _1 (g)|.
    \end{align*}
    Applying \eqref{eqn: Dk-cK} yields for any $\td N \in \R$, 
    \begin{align} \label{bound:Dk-K-1}
        \|\ang{\vc}^{\td N} D ^k (\cM^{-1/2} \cK _1 (g)) \| _{L ^2 (V)} \les _N \cs ^{\g + 3} \| \ang \vc ^{-N} D ^{\le k} g\| _{L ^2 (V)}.
    \end{align}
    Similar to the $L ^2$ part we can bound it by 
    \begin{align*}
        \| D ^k (\cM^{-1/2} \cK _1 (g)) \| _{\cYe} ^2 \les _k \| D ^{\le k} g \| _{\cALul} ^2 + \es ^{10} \| D ^{\le k} g \| _{\cALel} ^2.
    \end{align*}
    Applying this bound and \eqref{eqn: cK-cY} into \eqref{eqn: cK-cE-k}, we conclude 
    \begin{align*}
        \| \cM^{-1/2} \cK _1 (g) \| _{\cEel ^k} ^2 \les _{\eta, \ell, k} \| g \| _{\cALul ^k} ^2 + \es ^{10} \| g \| _{\cALel ^k} ^2.
    \end{align*}
    This completes the proof of the second inequality of the lemma. 
\end{proof}

\subsubsection{Coercivity of $\cB_1$ in weighted space }

We combine the coercivity estimates in \eqref{def:clam:a}, \eqref{def:clam:b} to prove the full coercivity of the operator $\cB _1$, introduced in \eqref{def: cB1}.

\begin{lemma} 
    \label{lem:coercB}
Recall the parameters $\ell_0,\lla,\clam$ from \eqref{def:ell}, \eqref{def:lla},
\eqref{def:clam:a}, respectively.
For any function $g$ and $\ell \geq 2 \lla$, there exists $\ups_{\cA,\ell} > 0$, such that
    \bseq
    \begin{align}\label{eq:coerB_1}
          \ang{\cB _1 g, g} _{\cA_{\eta, \ell}}  & =   \ang{ (\ang \vc^{\ell_0} + \ups_{\cA,\ell} \ang \vc^{\ell}) \cB _1 g, g} _{\cYe} \nn \\
          & \le 
            -2 \clam  \B( \ups_{\cA, \ell} \| g \|_{\cALel}^2   + \| g \|_{\cA_{\Lam,\eta, \ell_0 }}^2  \B)
             - \cBla  \ze_{\cA, \ell}  
  \| \cs^{ \f{\gamma+3}{2}} g \|_{\cY_{\eta, \ell + \gamma}}^2 \,  ,
\end{align}
    where  $\|\cdot\|^2_{\cAel}$  is  the norm \eqref{def: cAel}  associated with parameter 
    $\ze_{\cA, \ell}$, and the upper bound is associated with 
    the $L^2$-part in the $\cA_{\Lam, \eta, \al}^k$ norm with $k\al = \ell$.

     Moreover, if $\ell \in [\ell_0, 2 \lla]$, where $\ell_0, \lla$ are defined in 
     \eqref{def:ell}, \eqref{def:lla}, 
     for both  $\msf{h} = 0$ and $\msf{h} = 1$, we have 
 \begin{align}
            \ang{\cB _1 g, g } _{\cY_{\eta, \ell}} &  \leq - 2 \clam \|  g \|_{ \cALel}^2
            + \msf{h} \B(
             - \cBla \|  \cs^{ \f{\gamma+3}{2}} g \|_{\cY_{\eta, \gamma + \ell}}^2
             + C_\ell \|  \cs^{ \f{\gamma+3}{2}} g \|_{\cY_{\eta, \ell_0}}^2 \B)
                        \label{eq:coerB_2}
\end{align}           
 \eseq
\end{lemma}

\begin{proof}
Recall $\cB _1$ is related to $\BB$ by \eqref{def: cB1}, and $\BB$ has coercivity given in \eqref{t1-e2} and Lemma \ref{lem:B-bound-J1-ast}. Firstly, 
using \eqref{def:clam:a} with $\ell = \ell_0$ and 
\eqref{def:clam:b} with $k=\ell$, 
and the constant $\cBla$ from \eqref{def:lla}, we obtain
\[
\bal
 \la  \BB \gc, \gc \ang \vc^{\ell_0} \ra_{L^2(\vc)} & \leq - 4 \clam \| \ang \vc^{\gamma/2 + \ell_0/2} \gc \|_{H^{\nu/2}}^2,  \\
 \la \BB \gc, \gc \ang \vc^{\ell} \ra_{L^2(\vc)} 
 & \leq - 2 \clam  \| \ang \vc^{\gamma/2 + \ell/2} \gc \|_{H^{\nu/2}}^2  
 - \cBla  \| \ang \vc^{\gamma/2 + \ell/2} \gc \|_{L^2(\vc)}^2 
 + C_\ell \| \gc \|_{ H^{\nu/2}_{\ell_0}(\vc)}^2
 \eal
\] 
Taking $\ups_{\cA, \ell}>0$ small enough, and combining the above two estimates, we prove 
\beq\label{eq:coerB_V}
\bal
 \la ( \ang \vc^{\ell_0} + \ze_{\cA, \ell} \ang \vc^{\ell} ) \BB \gc, \gc \ra_{L^2(\vc)}
& \leq 
\ze_{\cA,\ell} \B(- 2 \clam  \| \ang \vc^{ \f{\gamma+ \ell}{2}} \gc \|_{H^{\nu/2}}^2 
 - \cBla  \| \ang \vc^{  \f{\gamma+ \ell}{2}} \gc \|_{L^2(\vc)}^2 
  + C_\ell \| \gc \|_{ H^{\nu/2}_{\ell_0}(\vc)}^2 
 \B) \\
 & \qquad - 4 \clam \| \ang \vc^{ \f{ \gamma + \ell_0}{2}  } \gc \|_{H^{\nu/2}}^2  \\
 & \leq -2 \clam \B(
 \| \ang \vc^{ \f{ \gamma + \ell_0}{2} } \gc \|_{H^{\nu/2}}^2 
 +  \ups_{\cA ,\ell} 
 \| \ang \vc^{ \f{\gamma+ \ell}{2}} \gc \|_{H^{\nu/2}}^2 
 \B) 
 - \ze_{\cA, \ell} \cBla \| \ang \vc^{  \f{\gamma+ \ell}{2}} \gc \|_{L^2(\vc)}^2 \, .
 \eal 
\eeq

Integrating the above estimates over $\cs^{\gamma + 6} \ang X^{\eta}$ and using 
the definition of $\cALel, \cEel$ norm in \eqref{def: cEel}-\eqref{def: cALel} with the above chosen parameter,  we prove
\begin{align*}
    \ang{\cB _1 g, g} _{\cA_{\eta, \ell}} &= \iint \ang X ^\eta ( \ang \vc^{\ell_0} + \ups_{\cA,\ell} \ang \vc ^\ell ) \cB _1 g \cdot g \dV \dX
    \\
    &= \iint 
    \cs ^{\g + 6} \ang X ^\eta( \ang \vc^{\ell_0} + \ups_{\cA,\ell} \ang \vc ^\ell )  \BB \gc \cdot \ang \vc ^\ell \gc \dvc \dX 
    \\
    & \le    \int  \cs ^{\g + 6} \ang X ^\eta  \B(
- 2 \clam ( \| \ang \vc^{ \f{ \gamma + \ell_0}{2} } \gc \|_{H^{\nu/2}}^2 
 +  \ups_{\cA ,\ell} 
 \| \ang \vc^{ \f{\gamma+ \ell}{2}} \gc \|_{H^{\nu/2}(\vc)}^2 )
- \cBla \ze_{\cA, \ell} \| \ang \vc^{  \f{\gamma+ \ell}{2}} \gc \|_{L^2(\vc) }^2 
    \B) \dvc \dX  \\
  &  = - 2\clam  \B( \ups_{ \cA, \ell} \| g \|_{\cALel}^2  
  + \| g \|_{\cA_{\Lam,\eta,\ell_0}}^2 \B)
  - \cBla \ups_{\cA, \ell} \int \cs^{\gamma + 3} \ang X^{\eta} \| g \|_{L^2_{\ell+\gamma}(V)}^2 \dX   \\
  & =   -2 \clam  \B( \ups_{ \cA, \ell} \| g \|_{\cALel}^2  
  + \| g \|_{\cA_{\Lam,\eta, \ell_0}}^2)  - \cBla  \ze_{\cA, \ell}  
  \| \cs^{ \f{\gamma+3}{2}} g \|_{\cY_{\eta, \ell + \gamma}}^2 \, . 
\end{align*}
This proves coercivity for $\cB _1$ in \eqref{eq:coerB_1}. 

Similarly, integrating the estimates  \eqref{def:clam:a} over $\ang X^{\eta} \dX$, 
we prove \eqref{eq:coerB_2} with $\msf{h} = 0$. 
 Integrating the estimates  \eqref{def:clam:b} over $\ang X^{\eta} \dX$, 
we prove \eqref{eq:coerB_2} with $\msf{h} = 1$. 
\end{proof}

Next, we show the coercivity in higher  Sobolev norms.

\begin{lemma}
    \label{lem:B_Oper_Dab}
    Let $\ell_0, \lla$ be as in \eqref{def:ell}, \eqref{def:lla}.  For any $k \ge 1$, $\eta \in \R, 
\ell = 2\lla$, there exists $\varpi_{\cA, k ,\ell}$ large enough, such that
    \begin{align}
          \left\langle \cB _1 (g), g \right \rangle _{\cAel ^k} 
   & \leq -  \clam \| g \|^2_{\cALel^k}   ,             \label{eq:B_Dab:est1} \\
        \left\langle \cB _1 (g), g \right \rangle _{\cAel ^k} 
   & \leq -  \clam \| g \|^2_{\cALel^k}  
    - \cBla ( 
        \| \cs^{ \f{\gamma + 3}{2}} D^k g \|_{\cY_{\eta, \ell }}^2 
    + \varpi_{\cA, k, \ell} \ups_{\cA, (k+1) \ell} 
            \| \cs^{ \f{\gamma + 3}{2}}  g \|_{\cY_{\eta, (k+1)\ell }}^2  ) \nn  \\
        & \qquad     + C_{k, \ell}  \| g \|_{\cA_{\eta, \ell_0}^k}^2
            \label{eq:B_Dab:est2}
    \end{align}
for the absolute constant $\clam$ determined in Lemma \ref{lem:coercB}, where
$\cAel, \cALel^k$ are the norms from \eqref{def: cALelk} and \eqref{def: cALel} associated with the parameter $\varpi_{\cA, k, \ell}$ 
and $\ups_{\cA, (k+1)\ell}$ chosen in Lemma \ref{lem:coercB}
    \begin{align*}
        \norm{g} _{\cALel ^k} ^2 &=  \norm{D ^k g} _{\cALel} ^2 + \varpi _{\cA, k, \ell} 
    ( \ups_{\cA, (k+1)\ell} \| g \| _{\cA _{\Lam, \eta, (k + 1) \ell}} ^2 
    + \| g \| _{\cA _{\Lam, \eta, \ell_0}} ^2 
    )
    \end{align*}

    Moreover, for any $\ups > 0$, we have 
 \begin{align}\label{eq:B1_commutator}
\sum_{|\al | + |\b| = k} \f{ k!}{\al!} |\la D^{\al, \b} \cB_1 (g) - \cB_1(D^{\al, \b} g), D^{\al, \b} g \ra_{\cY_{\eta, \ell}} |
\leq \ups \| D^k g\|_{ \cALel}^2 +  C_{k, \ell, \eta,\nu, \ups}  \|  g\|_{ \cA_{\Lam, \eta, k \ell}}^2.
\end{align}
    \end{lemma}

We use the extra weighted $L^2$-part with a large constant 
$\cBla$ for local well-posedness in Section \ref{sec:LWP}.

\begin{proof}
Let's recall using (\ref{def: cAel}) that 
\begin{align}
    \ang*{\cB _1 g, g} _{\cAel ^k} &= 
    {\underbrace{\varpi _{k, \ell} \ang*{\cB _1 g, g} _{ \cA_{\eta, (k + 1) \ell}}}_{\textrm{Lemma}\;\ref{lem:coercB}}} +
     \sum _{|\al| + |\b| =k}  
         \f{k!}{\al!} \B( \udb{\ang*{ \cB _1 D ^{\al, \b} g, D ^{\al, \b} g}_{\cYel} }_{ \eqref{eq:coerB_2} \, \mw{Lemma} \;\ref{lem:coercB} }
   + \ang*{D ^{\al, \b} \cB_1 g - \cB _1 D ^{\al, \b} g , D ^{\al, \b} g} _{\cYel} \B) .
    \label{norm_bk}
\end{align}
It remains to compute the commutator between $D ^{\al, \b}$ and $ \cB _1$. Recall that from \eqref{eqn: cK+cB}, we have 
\begin{align*}
    \cB _1 (g) = \cQ (\cM, g) + \cQ (g, \cM) - \cK _1 (g).
\end{align*}
We have 
\begin{align*}
D ^{\al, \b}  \cB _1 (g) =  & \; {\underbrace{\cB _1 (D ^{\al, \b} g)}_{\textrm{Lemma}\;\ref{lem:coercB}}} + D ^{\al, \b} \cQ  (g, \cM)  - \cQ  (D ^{\al, \b} g, \cM) + D ^{\al, \b} \cQ  (\cM,g) -  \cQ  (\cM, D ^{\al, \b} g)\\ 
& \;
 -{\underbrace{ D ^{\al, \b} \cK _1 (g)}_{\textrm{Lemma}\;\ref{lem:Deriv-A-1}}} + {\underbrace{\cK _1(D ^{\al, \b} g)}_{\textrm{Lemma}\;\ref{lem:Deriv-A-1}}}
\end{align*}

By Leibniz rule
\begin{align}
      S_1 \teq  D ^{\al, \b} \cQ  (g, \cM)  - \cQ  (D ^{\al, \b} g, \cM)
        = \sum _{  \al _1 + \al _2 = \al , \,  \b _1 + \b _2 = \b , \, \al _2 + \b _2 >0 } 
        C ^\al _{\al _1} C ^\b _{\b _1} \cdot \cQ  (D ^{\al _1, \b _1} g, D ^{\al _2, \b _2} \cM). 
        \label{eqn: Leibniz-Q2}
    \end{align}
and similarly 
\begin{align}
       S_2 \teq D ^{\al, \b} \cQ  (\cM,g)  - \cQ  (\cM, D ^{\al, \b} g)
        = \sum _{  \al _1 + \al _2 = \al , \, \b _1 + \b _2 = \b , \, \al _1 + \b _1 >0 } 
        C ^\al _{\al _1} C ^\b _{\b _1} \cdot \cQ  (D ^{\al _1, \b _1} \cM, D ^{\al _2, \b _2}g ). 
        \label{eqn: Leibniz-Q3}
    \end{align}

Denote $\aa = (\al, \b), \aa_i = (\al_i, \b_i) $. Let $\bb_1, \bb_2$ be multi-index in $\mathbb{Z}_+^6$. 
For any $|\aa_1|, |\aa_2| < k$ and $|\bb_i| \leq k$, using \eqref{eqn:chang-v-Q}, 
change of variable $V \to \vc = \f{V-\bu}{\cs}$,  and then \eqref{eqn: tonon-est3}, we bound 
\begin{align*}
&   \B|   \ang*{ \cQ( D^{\aa_1} g,  D^{\bb_1} \cM ) , D^{\aa } g }_{L^2_{\ell}(V)}   \B|  + \B|  \ang*{ \cQ( D^{\bb_2} \cM,  D^{\aa_2} g ) , D^{\aa } g }_{L^2_{\ell}(V)}   \B| \\
   & =\cs^{\gamma + 6}   \B|  \ang*{ \cQ( (D^{\aa_1} g)^{\circ},  ( D^{\bb_1} \cM )^{\circ} ,( D^{\aa } g )^{\circ} }_{L^2_{\ell}(\vc)}  \B|  + \cs^{\gamma + 6}  \B|   \ang*{ \cQ( ( D^{\bb_2} \cM)^{\circ},  (D^{\aa_2} g)^{\circ} ) , ( D^{\aa } g)^{\circ} }_{L^2_{\ell}(\vc)}    \B| \\
& \les  \cs^{\g + 6}
\B(  \norm{ ( D^{\leq k-1} g)^{\circ} } _{L ^2 _{\gamma + \ell} (\vc)} \norm{ (D^{\leq k} \cM )^{\circ}} _{H ^{ \nu/2} _{\gamma + 2\nu+ \ell} (\vc)}   \\
& \qquad +  \norm{ ( D^{\leq k} \cM)^{\circ} } _{L ^2 _{\gamma + \ell} (\vc)} \norm{ (D^{\leq k-1} g )^{\circ}} _{H ^{ \nu/2} _{\gamma + 2\nu+ \ell} (\vc)}   \B)
\norm{ ( D^{\aa} g)^{\circ}} _{H ^{ \nu/2} _{\gamma + \ell} (\vc)}   \\
& \les \cs^{\g + 6}
\norm{ (D^{\leq k-1} g )^{\circ}} _{H ^{ \nu/2} _{\gamma + 2\nu+ \ell} (\vc)}
 \norm{ (D^{\leq k} \cM )^{\circ}} _{H ^{ \nu/2} _{\gamma + 2\nu+ \ell} (\vc)}  
\norm{ ( D^{k} g)^{\circ}} _{H ^{ \nu/2} _{\gamma + \ell} (\vc)}  \, .
\end{align*}

Using $\cM = \mu(\vc)$, $\na_{\vc} = \cs \na_V$, and \eqref{eq:DabM}, we bound 
\[
 \norm{ (D^{\leq k} \cM )^{\circ}} _{H ^{ \nu/2} _{\gamma + 2\nu+ \ell} (\vc)}  
 \les  \norm{ (D^{\leq k} \cM )^{\circ}} _{H ^{ 1} _{\gamma + 2\nu+ \ell} (\vc)}  
 \les \norm{ \ang \vc^{4k} \mu(\vc) }_{L^2(\vc)} \les 1.
\]

Note that the above estimates are uniform in the multiindex $\aa_i, \bb_i$ with $|\aa_i|\leq k-1$.
Since $k\geq 2, \ell \geq 2(\gamma + 2\nu)$, 
applying the above estimates to each term in $S_1, S_2$ in \eqref{eqn: Leibniz-Q2},  integrating the above estimates over $ \ang X^{\eta} \dX$, and using interpolation \eqref{interp-der-ring} with $a= \gamma + 6$, for any $\ups >0$, we prove 
\begin{align}\label{eq:Leibniz_Q2:pf}
 S & \teq  \B| \int \ang X^{\eta} \la S_1 + S_2, D^{\al, \b} g \ra_{L^2(V)} \dX  \B|
  \leq C_k \int \ang X^{\eta} \cs^{\g + 6}
 \norm{ (D^{\leq k-1} g )^{\circ}} _{H ^{ \nu/2} _{\gamma + 2\nu+ \ell} (\vc)}
\norm{ ( D^{k} g)^{\circ}} _{H ^{ \nu/2} _{\gamma + \ell} (\vc)} \dX \nn \\
& \les_k   \B( \int \ang X^{\eta} \cs^{\g + 6}
 \norm{ (D^{\leq k-1} g )^{\circ} }_{H ^{ \nu/2} _{\gamma + 2\nu+ \ell} (\vc) }^2 \B)^{1/2}
\B( \int \ang X^{\eta} \cs^{\g + 6} \norm{ ( D^{k} g)^{\circ}} _{H ^{ \nu/2} _{\gamma + \ell}  (\vc)}^2 \dX \B)^{1/2}  \nn \\
& \les_k \B( \int \ang{X}^{\eta} \cs^{\gamma+6} \left(  \ups \norm{ (D^k g )^{\circ}}^2_{H^{\nu/2}_{ \ell}(\vc)} 
 +  C_{k, \ell, \eta, \ups}  \norm{\gc}^2_{H^{\nu/2}_{ k \ell }(\vc)}\right)\; \dX \B)^{1/2}
 \B( \int \ang X^{\eta} \cs^{\g + 6} \norm{ ( D^{k} g)^{\circ}} _{H ^{ \nu/2} _{\gamma + \ell}  (\vc)}^2 \dX \B)^{1/2} 
\end{align}

Using the $\cALel$-norm defined in \eqref{def: cALel}, we prove 
\[
\bal
S \leq C_k (\ups \| D^k g\|_{ \cALel}^2 + C_{k, \ell, \eta, \ups}  \|  g\|_{ \cA_{\Lam, \eta, k \ell}}^2 )^{1/2} \| D^k g\|_{ \cALel} 
\leq C_k \ups \| D^k g\|_{ \cALel}^2 +  C_{k, \ell, \eta, \ups}  \|  g\|_{ \cA_{\Lam, \eta, k \ell}}^2.
 \eal
 \]

Since $\nu>0$, using (\ref{eqn: Dk-cK}) and standard Sobolev interpolation inequality, we now estimate 
  \begin{align*}
    \B| \ang*{  D ^{\al, \b} \cK _1 (g) - \cK _1(D ^{\al, \b} g), D ^{\al , \b }g}_{L^2_\ell(V)} \B| 
\les_k 
   &\cs^{\gamma+3}\norm{D ^{\al , \b }g} _{L^2(V)} \norm{D ^{\le k } g }_{L^2(V)}  
\\
    \le & \cs^{\gamma+3} \ups \norm{ D ^{ k } g}^2_{\dot{H}^{\frac{\nu}{2}}(V)} + C_{k, \nu, \ups }  \cs^{\gamma+3}\norm{g}^2_{L^2(V)}
  \end{align*}

Integrating the above estimates over $X$, for any $\ups >0$, we bound the commutator 
and prove \eqref{eq:B1_commutator}:
\[
\sum_{|\al | + |\b| = k} \f{ k!}{\al!} |\la D^{\al, \b} \cB_1 (g) - \cB_1(D^{\al, \b} g), D^{\al, \b} g \ra_{\cY_{\eta, \ell}} |
\leq \ups \| D^k g\|_{ \cALel}^2 +  C_{k, \ell, \eta,\nu, \ups}  \|  g\|_{ \cA_{\Lam, \eta, k \ell}}^2.
\]
Going back to (\ref{norm_bk}) and using 
  \eqref{eq:coerB_1} in Lemma \ref{lem:coercB} with 
  $\ell$ replaced by $(k+1) \ell$ 
  and \eqref{eq:coerB_2}  with $ k = \ell$ 
  and $\msf{h} \in \{  0, 1 \}$, where we choose $\ell = 2 \lla$ in this lemma,  we have 
    \begin{align*} 
    \ang*{\cB _1 g, g} _{\cAel ^k} &\le \varpi_{\cA, k, \ell} \ang*{ \cB_1 g , g }_{\cA_{\eta, (k+1)\ell}} 
+ \sum _{|\al| + |\b| =k}  
         \f{k!}{\al!} \B( \ang*{ \cB _1 D ^{\al, \b} g, D ^{\al, \b} g}_{\cYel} 
   + \ang*{D ^{\al, \b} \cB_1 g - \cB _1 D ^{\al, \b} g , D ^{\al, \b} g} _{\cYel} \B)
    \\
  & \leq -2 \clam  \varpi_{\cA, k, \ell}  \B( \ups_{ \cA, (k+1)\ell} \| g \|_{\cA_{\Lam, \eta, (k+1)\ell}}^2  
  + \| g \|_{\cA_{\Lam,\eta, \ell_0}}^2   \B) 
  - \cBla  \varpi_{\cA, k, \ell}  \ups_{ \cA, (k+1)\ell}
  \| \cs^{ \f{\gamma + 3}{2} } g \|_{  \cY_{\eta, (k+1)\ell} }^2
    \\
   & \quad  - 2 \clam   \|D  ^k g\|^2_{\cA_{\Lambda, \eta, \ell}} 
   + \msf{h}\B( - \cBla \| \cs^{ \f{\gamma+3}{2} } D^k  g \|_{ \cYel}^2
    + C_{k, \ell} \|  \cs^{ \f{\gamma+3}{2}} D^k g \|_{\cY_{\eta, \ell_0}}^2 \B)  \\
& \qquad 
     + \ups \| D^k g\|_{ \cALel}^2 +  C_{k, \ell, \eta,\nu, \ups}  \|  g\|_{ \cA_{\Lam, \eta, k \ell}}^2 
\\
   & \leq 
   - \clam  \B( 
 \norm{D ^k g} _{\cALel} ^2 + \varpi _{\cA, k, \ell} 
    \B( \ups_{\cA, (k+1)\ell}  \| g \| _{\cA _{\Lam, \eta, (k + 1) \ell}} ^2 
    + \| g \| _{\cA _{\Lam, \eta, \ell_0}} ^2     
   \B) \B) \\
    & \qquad - \cBla  \varpi_{\cA, k, \ell}  \ups_{ \cA, (k+1)\ell}
  \| \cs^{ \f{\gamma + 3}{2} } g \|_{  \cY_{\eta, (k+1)\ell} }^2
   + \msf{h}\B( - \cBla \| \cs^{ \f{\gamma+3}{2} } D^k  g \|_{ \cYel}^2
    + C_{k, \ell} \|  \cs^{ \f{\gamma+3}{2}} D^k g \|_{\cY_{\eta, \ell_0}}^2 \B)
\end{align*}
by choosing $ \ups =  \clam$  and then  $\varpi_{\cA, k, \ell}$ large enough. 

 With the above choice of $ \varpi_{\cA, k, \ell}$, we define the 
$\cAel, \cALel^k$ norm in \eqref{def: cAel}, \eqref{def: cALelk}.
Taking $\msf{h} = 0$ in the above estimate and dropping some negative terms, we prove \eqref{eq:B_Dab:est1}.
Taking $\msf{h} = 1$ 
and bounding the error term 
$\|  \cs^{ \f{\gamma+3}{2}} D^k g \|_{\cY_{\eta, \ell_0}}
\les \|  D^k g \|_{\cY_{\eta, \ell_0}} 
\les \| g \|_{\cA_{\eta, \ell_0}^k}$, we prove 
\eqref{eq:B_Dab:est2}.
\end{proof}

We develop the following estimates with sharp constants  to prove local well-posedness 
in Section \ref{sec:LWP}. 

\begin{lemma}\label{lem:sharp_Bbound}
For  $\ell =  2 \ell_a$ and any $k \geq 1$, we have 
\bseq\label{eq:sharp_bound}
\begin{align}
 | \la   \cQ( G, \cM) , F \ra_{\cAbl^k} |
 & \leq \f{1}{14}  ( \la (-\cB_1) G, \, G  \ra_{\cAbl^k} 
 +  \la (-\cB_1) F, \, F  \ra_{\cAbl^k}) 
 + C_k  \|  F \|_{\cA_{\etab,\ell}^k}^2  +  C_k 
 \|  G \|_{\cA_{\etab,\ell}}^2    ,
 \label{eq:sharp_bound:a} \\
  | \la  \cQ( \cM^{1/2} G_1, \cM) , F \ra_{\cAbl^k} |
 & \leq  C_k \| G_1  \|_{\cEbl^k}  \| F \|_{\cALbl^k} 
  \label{eq:sharp_bound:b}  \, . 
\end{align}
\eseq
\end{lemma}

\begin{proof}

Following \ref{norm_bk}, we get 
\begin{align*}
 &\la   \cQ( G, \cM) ,  \, F \ra_{\cAbl^k}  
  = \varpi_{k, \ell} \int \ang X^{\etab} \cs^{\gamma + 6  } 
  \la ( \ang \vc^{\ell_0} + \ups_{(k+1)\ell} \ang \vc^{(k+1)\ell})  \cQ( \mr{G}, \mu), \,\mr{ F} \ra_{ L^2(\vc) } \dX 
   \\
 & \qquad  +  \sum _{|\al| + |\b| =k}  
         \f{k!}{\al!} \B( \ang*{ \cQ( D ^{\al, \b} G, \cM), D ^{\al, \b} F}_{\cY_{\etab,\ell}} 
   + \ang*{ D^{\al, \b} \cQ(G, \cM) - \cQ( D ^{\al, \b} G, \cM) , D ^{\al, \b} F} _{\cY_{\etab, \ell} } \B) \teq I_1 + I_2 + I_3 \, .
\end{align*}
where we use the formula of $\cA_{\etab, (k+1)\ell}$ in Lemma \ref{lem:coercB}, and 
 $I_1, I_2$ denotes the main terms and $I_3$ denotes the commutator. 
Following the estimates of commutator $S_1$ in \eqref{eqn: Leibniz-Q2} 
and \eqref{eq:Leibniz_Q2:pf}, using $\cs \les 1$, 
and the $\cALbl, \cAbl$-norms \eqref{def: cALel}, \eqref{def: cAel}, we bound
\beq\label{eq:sharp_bound:I3}
|I_3| \les  \B( \int \ang X^{\etab} \cs^{\g + 6}
 \norm{ (D^{\leq k-1} G )^{\circ} }_{H ^{ \nu/2} _{\gamma + 2\nu+ \ell} (\vc) }^2 \B)^{1/2}
\B( \int \ang X^{\etab} \cs^{\g + 6} \norm{ ( D^{k} F)^{\circ}} _{H ^{ \nu/2} _{\gamma + \ell}  (\vc)}^2 \dX \B)^{1/2}  
\les_k \| G \|_{\cAbl^{k}} \| F \|_{\cALbl^k} \, .
\eeq

For $I_2$, using Lemma \ref{lem:trilinearQ_uniform} 
with $k_1 =  \gamma + 2 \nu, k_2 = \gamma, 
\ze_1 = \nu, \ze_2 = 0$, we bound 
\begin{align}\label{eq:sharp_bound:I2}
  |\la  \ang \vc^{\ell} \cQ(D^{\al, \b}G, \cM), D^{\al, \b} F & \ra_{L^2(V)}|
 = \cs^{\gamma + 6} | \la \ang \vc^{\ell} \cQ( (D^{\al, \b}G)^{\circ}, \mu ), (D^{\al, \b} F)^{\circ} \ra_{L^2(\vc)} |  \nn \\
 & \leq \cs^{\gamma + 6} C_{\ell}  \|  (D^{\al, \b}G)^{\circ} \|_{L^2_{\ell_0}} 
 \B(   \norm{ \ang \vc^{\ell/2} \mu} _{H ^{\nu} _{ \gamma + 2 \nu} (\vc)}  
 + \| \mu \|_{L^2_{\gamma + \ell}}  \B)
 \|  (D^{\al, \b} F)^{\circ} \|_{L^2_{\gamma + \ell}(\vc)} \nn  \\
 & \qquad + C(\msf{b})  \cs^{\gamma + 6} \| (D^{\al, \b} G)^{\circ} \|_{L^2_{\gamma + \ell}(\vc)}
 \| \mu \|_{L^2_{\ell_0}(\vc)}
  \| (D^{\al, \b} F)^{\circ} \|_{L^2_{\gamma + \ell}(\vc)} \nn \\
  & \teq I_{2, 1} + I_{2, 2} .
 \end{align}

For the first term, since $\ell \geq \ell_0$ and $\cs \les 1$, 
using the $\cAbl^k, \cALbl^k$-norm, we bound 
\beq\label{eq:sharp_bound:I21}
\B| \int \ang X^{\etab} I_{2, 1} \dX \B|
 \les_k \int \ang X^{\etab} (\cs^{ 3 } \|  (D^k G)^{\circ} \|_{L^2_{\ell_0}(\vc) })
 \cdot \cs^{ \f{\gamma + 6}{2} } \| (D^k F)^{\circ} \|_{L^2_{\gamma + \ell}(\vc) } \dX 
\les_k \| G \|_{\cAbl^k}  \| F \|_{\cALbl^k} \, .
\eeq

For $I_{1, 2}$, since $ \| \mu \|_{L^2_{\ell_0}(\vc)}$ is constant in $X$, using the definition of $\cBla$ \eqref{def:lla},  Lemma \ref{lem:B_Oper_Dab}, 
and $\ell \geq \ell_0 $, we bound 
\begin{align*}
  \sum_{|\al |+ |\b| = k} \f{k!}{\al!}\B| \int \ang X^{\etab} I_{2, 2} \dX \B| &\leq  C(\msf{b} )  \| \mu \|_{L^2_{\ell_0}(\vc)}
  \| \cs^{ \f{\gamma + 3}{2}} D^{k} G  \|_{\cY_{\etab, \gamma + \ell  }} 
   \| \cs^{ \f{\gamma + 3}{2}} D^{k} F  \|_{\cY_{\etab,  \gamma + \ell }}  \\
& \leq \f{\cBla}{32}   \| \cs^{ \f{\gamma + 3}{2}} D^{k} G  \|_{\cY_{\etab, \gamma + \ell}} 
   \| \cs^{ \f{\gamma + 3}{2}} D^{k} F  \|_{\cY_{\etab, \gamma +\ell}}  \\
 &  \leq \f{1}{32 }  ( \la (-\cB_1) G, \, G  \ra_{\cAbl^k} +  C_k 
 \|  G \|_{\cA_{\etab,\ell}}^2 )^{1/2} 
 ( \la (-\cB_1) F, \, F  \ra_{\cAbl^k}
 + C_k  \|  F \|_{\cA_{\etab,\ell}^k}^2 )^{1/2}  \,.
\end{align*}

The weighted $L^2$-part $I_1$ term is estimated similarly 
\begin{align*}
  \sum_{|\al |+ |\b| = k} \f{k!}{\al!}\B| \int \ang X^{\etab} I_{1} \dX \B| 
& \leq %
\f{1}{32 }  ( \la (-\cB_1) G, \, G  \ra_{\cAbl^k} +  C_k 
 \|  G \|_{\cA_{\etab,\ell}}^2 )^{1/2} 
 ( \la (-\cB_1) F, \, F  \ra_{\cAbl^k}
 + C_k  \|  F \|_{\cA_{\etab,\ell}^k}^2 )^{1/2} \\
 & \qquad + C_{k, \ell} \| G \|_{\cAbl^k}  \| F \|_{\cALbl^k} \,.
\end{align*}
Combining both estimates, using
$\e$-Young's inequality, we prove 
\begin{align*}
&  | \la   \cQ( G, \cM) , F \ra_{\cAbl^k} | \\
 & \qquad \leq \f{1}{16}  ( \la (-\cB_1) G, \, G  \ra_{\cAbl^k} +  C_k 
 \|  G \|_{\cA^k_{\etab,\ell}}^2 )^{1/2} 
 ( \la (-\cB_1) F, \, F  \ra_{\cAbl^k}
 + C_k  \|  F \|_{\cA_{\etab,\ell}^k}^2 )^{1/2}  + C_{k, \ell} \| G \|_{\cAbl^k}  \| F \|_{\cALbl^k} \\
 & \qquad \leq \f{1}{16}   ( 
  \la (-\cB_1) G, \, G  \ra_{\cAbl^k} +  C_k 
 \|  G \|_{\cA^k_{\etab,\ell}}^2 
 + \la (-\cB_1) F, \, F  \ra_{\cAbl^k}
 + C_k  \|  F \|_{\cA_{\etab,\ell}^k}^2)
 + \ups  \| F \|_{\cALbl^k}^2 + C_{k, \ell, \ups} \| G \|_{\cAbl^k}^2. 
 \end{align*}

 Using  Lemma \ref{lem:B_Oper_Dab} and taking $\ups > 0$ small enough, we prove \eqref{eq:sharp_bound:a}. 

\paragraph{Case of $ G= \cM^{1/2} G_1$ }
When $ G= \cM^{1/2} G_1$, using \eqref{eq:DabM}, we bound 
\[
\ang \vc^{N} |D^{\leq k} G | \les_{k, N} \mu(\vc) \ang \vc^{2k + N} | D^{\leq k} G_1 |
\les_{k, N}  | D^{\leq k} G_1 | \, ,
\quad \| \cM^{1/2} G_1 \|_{\cAbl^k} \les_k \| G_1 \|_{\cEbl^k} \,.
\]
Thus, we estimate $I_{2, 1}, I_{2, 2}$ as 
\[
 |I_{2, 1} + I_{2,2}|
 \les_{k, \ell } \cs^{\gamma + 6} \| (D^{\leq k} G_1)^{\circ} \|_{L^2(\vc)}    \| (D^{\al, \b} F)^{\circ} \|_{L^2_{\gamma + \ell}(\vc)} \,.
\]
Integrating the above bounds over $ \ang X^{\etab} \dX$ and using $\cs \les 1$, and estimates similar to 
\eqref{eq:sharp_bound:I21}, we bound 
\[
 \int \ang X^{\etab}  |I_{2, 1} + I_{2,2}| \dX \les 
 \| G_1 \|_{\cEbl^k}  \| F \|_{\cALbl^k} \, .
\]
The term $I_1$ is estimated similarly. Using the above estimates and 
\eqref{eq:sharp_bound:I3} for $I_3$, 
$\| \cM^{1/2} G_1 \|_{\cAbl^k} \les_k \| G_1 \|_{\cEbl^k} $, 
we prove \eqref{eq:sharp_bound:b}.
\end{proof}

\section{Estimate for the transport operator}\label{sec:cT}

In this section, we develop several interpolation inequalities, and apply these inequalities to control the transport term by the collision term and the self-similar scaling field.

\begin{lemma} \label{lem:V/X}
Define 
\beq\label{eq:coer_coe}
    \Lam_0 := \cs^{\g+3} \ang \vc^{\g} , \quad 
    \Lam := \cs^{\g+3} \ang \vc^{\g+ \nu}. 
\eeq 
Let $\om$ be defined in \eqref{def: om}. Suppose that the hydrodynamic condition \eqref{def: om} holds and $\g >1$. Then for any $\ups > 0$, there exists $C _\ups > 0$ with $C _\ups \to 0$ as $\ze \to \infty$, such that we have 
\bseq\label{eq:interp_V}
\begin{align}
\ang X ^{-1} + \ang X^{-r} \ang \vc + \ang X ^{-1} |V| + \ang X ^{-1} \cs \ang \vc 
& \leq 
\es^{\sLam} ( \ups \es^{-1} \Lam_0  + C_\ups),  \label{eq:interp_V:a}
\end{align}
where \footnote{
In our parameter range \eqref{eqn: om-1/10}, $r (1 + \om) < \g\leq 2$, so $\sLam = \f12$.
}
\beq
\label{def:sLam}
    \sLam  = \min \left\{ 
        \f1\g, 
        \f{1}{r (1 + \om)} , \f12
    \right\} > 0.
\eeq
\eseq
Moreover, we have 
\beq 
    \label{eq:interp_X1}
    \ang X ^{-r} + \cs \ang X ^{-1} \les \ang X ^{-\frac{r (1 - \om)}2} \cs ^{\f{\g+3}{2}}.
\eeq

\end{lemma}

\begin{proof}
Recall $\cs, \rs$ from \eqref{def: cs} and $\es$ from \eqref{eqn: knudsen-number}. By definition, we obtain
\begin{align}\label{eq:interp_pf1}
    \es &= \e _0 \expo{- \om s}, & 
    \rs &= R _0 \expo{s / r} = \es^{-\f{1}{r \om}}, &
    \cs &\gtr \ang X ^{-(r-1)} + \rs^{-(r-1)} 
    \gtr \ang X^{- (r-1) } + \es^{ \f{r-1}{r \om}}.
\end{align}
First, we bound $\ang X ^{-1}$ in \eqref{eq:interp_V:a}. Using \eqref{eq:interp_pf1}, $(r - 1)(\g + 3) = r (1 + \om) > 1$, and Young's inequality, we bound 
\begin{align*}
    \es^{ - \f{1}{ (r-1) (\g+3)}} \ang X^{-1} 
    \le \es^{-1} &\ang X^{- (r - 1) (\g + 3)} C_{\ups} + \ups 
    \les \es^{-1} \cs^{\g + 3} C_{\ups}  + \ups
    = \es^{-1} \Lam_0 C_{\ups} + \ups \\
    \implies &\ang X^{-1} \les \es ^\f1{r (1 + \om)} \left(\es^{-1} \Lam_0 C_{\ups} + \ups\right).
\end{align*}
Next, we handle $\ang X ^{-1} \cs \ang \vc$ in \eqref{eq:interp_V:a}. Using the relationship between $\cs$ and $\ang X$ in \eqref{eq:interp_pf1} again, we obtain 
\begin{align*}
    \cs ^\f3\g \gtrsim \ang X ^{-\f{3 (r - 1)}{\g}} \gtrsim \ang X ^{-1}, \qquad \text{ because } 3 (r - 1) < \g \iff \udb{(\g + 3) (r - 1)} _{=\, r (1 + \om)} < \g r \iff 1 + \om < \g,
\end{align*}
which is true in our parameter range \eqref{eqn: om-1/10}. 
Using Young's inequality, $\g > 1$, and  \eqref{eq:interp_pf1}, for any $\ups>0$, we obtain 
\begin{align*}
    \es ^{-\f1\g} \ang X ^{-1} \cs \ang \vc
    \les \es ^{-\f1\g} \cs ^\f3\g \cs \ang \vc 
    &\le \es^{-1} \cs^{\g + 3} \ang \vc^\g C _\ups + \ups
    = \es^{-1} \Lam_0 C _\ups + \ups \\
    \implies 
    \ang X ^{-1} \cs \ang \vc 
    &\les \es ^\f1\g \left(\es^{-1} \Lam_0 C _\ups + \ups\right).
\end{align*}
The remaining terms in \eqref{eq:interp_V:a} can be bounded using this. Since %
$|V| \les \cs |\vc| + |\bu| \les \cs \ang \vc$, and $\cs \gtr \ang X^{-(r-1)}$, we also proved 
\begin{align*}
    \ang X^{-1} |V|  + \ang X^{-r} \ang \vc 
    \les \cs \ang X^{-1} \ang \vc 
    \les \es ^\f1\g \left(\es^{-1} \Lam_0 C _\ups + \ups\right).
\end{align*}
Combining the above estimates, we prove  \eqref{eq:interp_V:a}.

Next, we prove \eqref{eq:interp_X1}.  Since $\cs \gtr \ang X^{-(r-1)}$, $\g \le 2$ and $(r - 1) (\g + 3) = r (1 + \om)$, we obtain 
\[
 \cs^{ \frac{(\g+3)}{2}} \gtr \cs \cdot \ang X^{ - \f{(r - 1) (\g + 3)}{2} + (r - 1)} = \cs \ang X^{-\frac{r (1 + \om)}2 + r - 1} \gtr \cs \ang X ^{\f{r (1 - \om)}2 - 1}. \qedhere 
\]
\end{proof}

\subsection{Weighted \texorpdfstring{$L^2$}{L2} estimates}

In this section, we perform weighted $L^2$ estimates for the transport terms. 

\begin{lemma}\label{lem:ds+tau-L2}
Recall $\sLam$ and $\Lam _0= \cs^{\g+3} \ang \vc^{\g}$ from \eqref{eq:interp_V}.  Recall that 
\begin{align*}
  \cT g 
= (\bcx X \cdot \nabla_X 
+ \bcv V \cdot \nabla_V
+ V \cdot \nabla_X) g.
\end{align*}
For any $\ups>0, \eta \in \R, \ell \geq 0$, there exists a constant $C _{\ell, \eta, \ze} > 0$ such that we have the following estimate:
\begin{align} \label{bound:dels-T-1}
\ang{ (\partial_s +\cT - \tfrac{3}{2} \bcv) g, \, g}_{\cYel}  & \ge \f12 \dds \| g \| _{\cYel} ^2
+ \frac{1}{2} \bcx(\etab-\eta)\|g\|^2_{\cYel} - C_{\ell , \eta, \ups} \es^{\sLam} \|g\|^2_{\cYel}
- \ups \es ^{\sLam - 1} \|\Lam _0 ^\ff12 g\|^2_{\cYel}.
\end{align}    
\end{lemma}

\begin{proof}
Consider 
\begin{align*}
   2 \ang{ (\partial_s + \cT) g, \, g}_{\cYel}
&= \iint 
  \ang{X}^\eta \ang{\vc}^{\ell}
  (\partial_s + \cT )(|g|^2) \dX \dV\\
&= \iint 
  \ang{X}^\eta 
  (\partial_s + \cT )(\ang{\vc}^{\ell} |g|^2) \dX \dV
 -\iint 
  \ang{X}^\eta |g|^2 
  (\partial_s + \cT )(\ang{\vc}^{\ell}) \dX \dV  \\
&= \iint 
  \ang{X}^\eta 
  (\partial_s + \cT )(\ang{\vc}^{\ell} |g|^2) \dX \dV
 -\ell\iint 
  \ang{X}^\eta \ang{\vc}^{\ell-2} \vc \cdot |g|^2 
  (\partial_s + \cT )({\vc}) \dX \dV \\
  & =: I_1 - I_2. 
\end{align*}
 Lemma \ref{lem:ds_t} shows that 
$$
(\partial_s + \cT )({\vc}) = O(\ang{X}^{-r}\ang{\vc}^{2}),
$$
which yields 
\begin{align*}
    I_2 &= \ell\iint 
    \ang X ^\eta \ang \vc ^{\ell-2} \vc \cdot |g|^2 
    (\partial_s + \cT )({\vc}) \dX \dV \\
    & \le C_{\ell} \iint 
    \ang X ^\eta \ang \vc ^\ell |g|^2 \cdot \ang X ^{-r} \ang \vc \dX \dV \quad \quad \quad  \textrm{{\em{using (\ref{eq:interp_V:a})}}}\\
    &\le C_{\ell} \iint 
    \ang X ^\eta \ang \vc ^\ell |g|^2 \cdot \es ^{\sLam} ( \ups \es^{-1} \Lam_0  + C_\ups) \dX \dV.
\end{align*}
We now consider $I_1$:
$$
I_1 = \iint 
  \ang{X}^\eta 
   (\pa _s + \bcx X \cdot \nabla_X 
+ \bcv V \cdot \nabla_V
+ V \cdot \nabla_X) (\ang{\vc}^{\ell} |g|^2) \dX \dV.
$$
Let $H^2:=\ang{\vc}^{\ell} |g|^2$;  integration by parts yields 
\begin{align}
\iint 
  \ang{X}^\eta 
   \pa _s H ^2 \dX \dV 
&= \dds \| H \| _{\cYe} ^2, \\
\bcx \iint 
\ang{X}^\eta  X \cdot \nabla_X (H^2)\dX \dV 
&=  -\bcx \iint  H^2 [ ( 3+ \eta) \ang{X}^\eta - \eta \ang{X}^{\eta-2}]\dX \dV  \nn\\
&\ge  - ( 3+ \eta) \bcx \| H \|^2_{\cYe} 
+ \bcx \eta \iint \ang X ^\eta H ^2 \es^{\sLam} ( \ups \es^{-1} \Lam_0  + C_\ups) \dX \dV,
\label{1a}\\
\bcv  \iint \ang{X}^\eta  V \cdot \nabla_V (H^2)\dX \dV &= - 3\bcv \iint \ang{X}^\eta H^2\dX \dV  = - 3\bcv \| H \|^2_{\cYe}, \nn \\
\iint \ang{X}^\eta  V \cdot \nabla_X (H^2)\dX \dV 
&= - \eta \iint V \cdot X  \ang{X}^{\eta-2} H^2 \dX \dV \nn \\
&\ge \eta \iint \ang X ^\eta H ^2 \es^{\sLam} ( \ups \es^{-1} \Lam_0  + C_\ups) \dX \dV.\label{1b}
\end{align}

In this last integral of (\ref{1a}) and (\ref{1b}) we used (\ref{eq:interp_V:a}) once more. 
Summarizing, for any $\ups > 0$, we obtain:
\begin{align*} %
    2\ang{ (\partial_s +\cT) g, \, g}_{\cYel} 
    & \ge 
    \dds \| g \| _{\cYel} ^2 - (3+ \eta) \bcx \| g \|^2_{{\cYel}} - 3\bcv \| g \|^2_{{\cYel}}  - C_{\ell, \eta, \ups}  \es^{\sLam}\| g \|^2_{{\cYel}}
    \\
    & \qquad - C_{\ell, \eta} \iint 
    \ang X ^\eta \ang \vc ^\ell |g|^2 \cdot \es ^{\sLam} ( \ups \es^{-1} \Lam_0  + C_\ups) \dX \dV.
\end{align*}
Using $\bcx \etab = - 3 \bcx - 6 \bcv$ we rewrite 
$$
-(3+\eta) \bcx-3\bcv = 3 \bcv +\bcx(\etab - \eta),
$$
and get 
\begin{align*} 
\ang{ (\partial_s +\cT - \tfrac{3}{2} \bcv) g, \, g}_{\cYel}  & \ge \f12 \dds \| g \| _{\cYel} ^2
+ \frac{1}{2} \bcx(\etab-\eta)\|g\|^2_{\cYel} - C_{\ell , \eta, \ups} \es^{\sLam} \|g\|^2_{\cYel}
- \f12 C _{\ell, \eta} \ups \es ^{\sLam - 1} \|\Lam _0 ^\ff12 g\|^2_{\cYel}.
\end{align*}
Since $\ups >0$ is arbitrary, 
changing $\f12 C _{\ell, \eta} \ups \to \ups$ gives~\eqref{bound:dels-T-1}.
\end{proof}

\subsection{\texorpdfstring{$H^k$}{H k} estimates}

Next, we perform weighted $H^k$ estimates for the transport terms. We first derive $\cEel ^k$ estimate.

\begin{lemma}
\label{cor: scaling-field-coersive}
For every $k \ge 0$, $\eta \le \etab$, $\ell \geq 0$, and any $\ups>0$, there exists $C _{k,\ell,  \eta, \ups}$ such that 
\begin{align*}
  \left\langle \left(\pa _s + \cT  - \tfrac 32 \bcv\right) g, g \right\rangle _{\cEel^k} 
&\geq
  \frac{1}{2}  \cdot  \dds
  \norm{g}^2_{\cEel^k} 
  + \frac{1}{2} \bcx(\etab-\eta) \|g\|^2_{\cEel^k}
  - %
  C_{k, \ell, \eta, \ups} \es^{\sLam} \; \|g\|^2_{\cEel^k}
  - %
  \frac{\ups \es^{\sLam}}{\es}\|g\|^2_{\cELel^k} .
\end{align*}
\end{lemma}

\begin{proof}
Recall that 
\begin{align*}
\ang*{\left(\pa _s + \cT - \tf 32 \bcv\right) g, g} _{\cEel^k} 
&= \varpi _{k, \ell} \left(
\ze_{k \ell}  %
    \ang*{\left(\pa _s + \cT  - \tfrac 32 \bcv\right) g, g}_{\cY_{\eta,k\ell}}
    + \ang*{\left(\pa _s + \cT  - \tfrac 32 \bcv\right) g, g} _{\cYb}
\right) 
\\
& \qquad + \sum_{|\al|+|\b|=k} \f{k!}{\al!}\iint  \ang{X}^{\eta} D ^{\al, \b} \left(\pa _s + \cT  - \tfrac 32 \bcv\right) g \cdot  D^{\al, \b} g \dX \dV. 
\end{align*}
Define the commutator $h _{\al, \b}$ by
\begin{align} \label{def:hab}
 D ^{\al, \b} \left(\pa _s + \cT - \f32 \bcv\right) g - \left(\pa _s + \cT - \f32 \bcv\right) D ^{\al, \b} g =: h _{\al, \b}. 
\end{align}
Therefore, 
\begin{align} \label{est:D-a-b-transport}
    & 
    \iint  \ang{X}^{\eta} D ^{\al, \b} \left(\pa_s + \cT  - \tf32 \bcv\right) g \cdot D^{\al, \b} g \dX \dV = \ang*{\left(\pa _s+\cT - \tfrac 32 \right)  D ^{\al, \b} g, D ^{\al, \b} g} _{\cYe} 
    + \la h _{\al, \b}, D ^{\al, \b} g \ra _{\cYe}.
\end{align}
Let us first apply Lemma \ref{lem:ds+tau-L2} for the main terms.
\begin{align*}
    & \varpi _{k, \ell} \ups_{k \ell} \ang*{
        \left(
            \pa _s + \cT  - \tfrac 32 \bcv
        \right) g, g
    } _{\cY_{\eta,k\ell}} \\
    & \qquad \ge \varpi _{k, \ell} \ups_{k \ell} \left( 
        \f12 \dds \| g \| _{\cY_{\eta,k\ell}} ^2 + \f12 \bcx(\etab-\eta)\|g\|^2_{\cY_{\eta,k\ell}} - C_{\ell, k, \eta, \ups} \es^{\sLam} \|g\|^2_{\cY_{\eta,k\ell}}
        - \ups \es ^{\sLam - 1} \|\Lam _0 ^\ff12 g\|^2_{\cY_{\eta,k\ell}}
    \right), \\
    & \varpi _{k, \ell} \ang*{
        \left(
            \pa _s + \cT  - \tfrac 32 \bcv
        \right) g, g
    } _{\cYe} \\
    & \qquad \ge \varpi _{k, \ell} \left(
        \f12 \dds \| g \| _{\cYe} ^2 + \f12 \bcx(\etab-\eta)\|g\|^2_{\cYe} - C_{\ell, \ups} \es^{\sLam} \|g\|^2_{\cYe}
        - \ups \es ^{\sLam - 1} \|\Lam _0 ^\ff12 g\|^2_{\cYe}
    \right), \\
    & \ang*{\left(\pa _s+\cT - \tfrac 32 \bcv \right)  D ^{\al, \b} g, D ^{\al, \b} g} _{\cYe} \\
    & \qquad \ge 
    \f12 \dds \| D ^{\al, \b} g \| _{\cYe} ^2 + \f12 \bcx(\etab-\eta)\|D ^{\al, \b} g\|^2_{\cYe} - C_{\ell, \ups} \es^{\sLam} \|D ^{\al, \b} g\|^2_{\cYe}
    - \ups \es ^{\sLam - 1} \|\Lam _0 ^\ff12 D ^{\al, \b} g\|^2_{\cYe}.
\end{align*}
Note that $\| \Lam _0 ^\ff12 g \| _{\cYel} \le \| \Lam ^\ff12 g \| _{\cYel} \le \| g \| _{\cYLel}$ because of comparison \eqref{convert:Triple-L2} and definition \eqref{def: cYel}. Summing up the main terms, we obtain 
\begin{align*}
    & \varpi _{k, \ell} \ze_{k \ell} \ang*{
        \left(
            \pa _s + \cT  - \tfrac 32 \bcv
        \right) g, g
    } _{\cY_{\eta,k\ell}} + \varpi _{k, \ell} \ang*{
        \left(
            \pa _s + \cT  - \tfrac 32 \bcv
        \right) g, g
    } _{\cYe} + \sum_{|\al|+|\b|=k} \f{k!}{\al!} \ang*{\left(\pa _s+\cT - \tfrac 32 \bcv \right)  D ^{\al, \b} g, D ^{\al, \b} g} _{\cYe} \\
    & \qquad \ge 
    \f12 \dds \| g \| _{\cEel ^k} ^2 + \f12 \bcx(\etab-\eta)\|g\|^2_{\cEel ^k} - C_{\ell, k, \eta, \ups} \es^{\sLam} \|g\|^2_{\cEel ^k}
    - \ups \es ^{\sLam - 1} \|g\|^2_{\cELel ^k}.
\end{align*}

Let us now handle the commutator $h _{\al, \b}$. By adding two commutators in item (2) of Lemma \ref{lem: commu-derivative-projection}, we can bound $h _{\al, \b} = [D ^{\al, \b}, \pa _s + \cT] g$ by Lemma \ref{lem:V/X} as
\begin{align} \label{est:h-al-b}
    |h _{\al, \b}| &\les _k \left( \cs \ang X ^{-1} \ang \vc + \ang X ^{-1} \right) |D ^k g| \le \es ^{\sLam} ( \ups \es^{-1} \Lam_0  + C_\ups) |D ^k g|  \nn
\\
    \implies \ang{h _{\al, \b}, D ^{\al, \b} g} _{\cYe} &\ge - \iint \ang X ^\eta \es ^{\sLam} ( \ups \es^{-1} \Lam_0  + C_\ups) |D ^k g| ^2 \dV \dX \nn 
\\
    & \ge - C_{\ups} \es^{\sLam} \|D ^k g\|^2_{\cYe}
    - \ups \es ^{\sLam - 1} \|D ^k g\|^2_{\cYLe}.
\end{align}
This can be merged into the right hand side of the inequality for main terms.
\end{proof}

Next, we derive $\cAel ^k$ estimates. Similar to $\cEel ^k$ estimates, we have
\begin{lemma}
\label{lem:Z-tau}
For every $k \ge 0$, $\eta \le \etab$, $\ell \geq 0$, and any $\ups>0$, there exists $C _{k,\ell,  \eta, \ups}$ such that 
\begin{align*}
  \ang*{\left(\pa _s + \cT  - \tfrac 32 \bcv\right) g, g} _{\cAel^k} 
&\geq
    \f12 \cdot \dds \norm{g}^2_{\cAel^k} 
    + \f12 \bcx(\etab-\eta) \|g\|^2_{\cAel^k}
    - C_{k, \ell, \eta, \ups} \es^{\sLam} \|g\|^2_{\cAel^k} - \frac{\ups \es^{\sLam}}{ \es}\|g\|^2_{\cALel^k}.
\end{align*}
\end{lemma}

\begin{proof}
Recall that
\begin{align*}
    \ang*{\left(\pa _s + \cT - \tf 32 \bcv\right) g, g} _{\cAel ^k} &:=  
    \varpi _{\cA, k, \ell} \left( 
        \ups_{\cA, (k+1)\ell} \ang*{\left(\pa _s + \cT - \tf 32 \bcv\right) g, g}_{\cY_{\eta,(k+1)\ell}} 
        + \ang*{\left(\pa _s + \cT - \tf 32 \bcv\right) g, g}_{\cY_{\eta, \ell_0}}
    \right) \\
    & \qquad + \sum_{|\al|+|\b|=k} \f{k!}{\al!} \iint  \ang X ^\eta \ang \vc ^\ell D ^{\al, \b} \left(\pa _s + \cT  - \tfrac 32 \bcv\right) g \cdot  D^{\al, \b} g \dX \dV. 
\end{align*}  
As in the $\cEel ^k$ case, we handle the main terms using Lemma \ref{lem:ds+tau-L2}:
\begin{align*}
    & \varpi _{\cA, k, \ell} \ups_{\cA, (k+1) \ell} \ang*{
        \left(
            \pa _s + \cT  - \tfrac 32 \bcv
        \right) g, g
    } _{\cY_{\eta,(k+1)\ell}} \\
    & \qquad \ge \varpi _{\cA, k, \ell} \ups_{\cA, (k+1) \ell} \bigg( 
        \f12 \dds \| g \| _{\cY_{\eta,(k+1)\ell}} ^2 + \f12 \bcx(\etab-\eta)\|g\|^2_{\cY_{\eta,(k+1)\ell}} \\
        & \hspace{12em} - C_{\ell, k, \eta, \ups} \es^{\sLam} \|g\|^2_{\cY_{\eta,(k+1)\ell}}
        - \ups \es ^{\sLam - 1} \|\Lam _0 ^\ff12 g\|^2_{\cY_{\eta,(k+1)\ell}}
    \bigg), \\
    & \varpi _{\cA, k, \ell} \ang*{
        \left(
            \pa _s + \cT  - \tfrac 32 \bcv
        \right) g, g
    } _{\cY_{\eta, \ell_0}} \\
    & \qquad \ge \varpi _{k, \ell} \left(
        \f12 \dds \| g \| _{\cY_{\eta, \ell_0}} ^2 + \f12 \bcx(\etab-\eta)\|g\|^2_{\cY_{\eta, \ell_0}} - C_{\ell, \ups} \es^{\sLam} \|g\|^2_{\cY_{\eta, \ell_0}}
        - \ups \es ^{\sLam - 1} \|\Lam _0 ^\ff12 g\|^2_{\cY_{\eta, \ell_0}}
    \right), \\
    & \ang*{\left(\pa _s+\cT - \tfrac 32 \right)  D ^{\al, \b} g, D ^{\al, \b} g} _{\cYel} \\
    & \qquad \ge 
    \f12 \dds \| D ^{\al, \b} g \| _{\cYel} ^2 + \f12 \bcx(\etab-\eta)\|D ^{\al, \b} g\|^2_{\cYel} - C_{\ell, \ups} \es^{\sLam} \|D ^{\al, \b} g\|^2_{\cYel}
    - \ups \es ^{\sLam - 1} \|\Lam _0 ^\ff12 D ^{\al, \b} g\|^2_{\cYel}.
\end{align*}
Summing up the three inequalities and use $\| \Lam _0 ^\ff12 g \| _{\cAel} \le \| g \| _{\cALel}$ from \eqref{def: cALel}, we get 
\begin{align*}
    & \varpi _{\cA, k, \ell} \left( 
        \ups_{\cA, (k+1)\ell} \ang*{\left(\pa _s + \cT - \tf 32 \bcv\right) g, g}_{\cY_{\eta,(k+1)\ell}} 
        + \ang*{\left(\pa _s + \cT - \tf 32 \bcv\right) g, g}_{\cY_{\eta, \ell_0}}
    \right) \\
    & \qquad + \sum_{|\al|+|\b|=k} \f{k!}{\al!} \iint  \ang X ^\eta \ang \vc ^\ell \left(\pa _s + \cT  - \tfrac 32 \bcv\right) D ^{\al, \b} g \cdot  D^{\al, \b} g \dX \dV \\
    & \qquad \qquad \ge \f12 \dds \| g \| _{\cAel ^k} ^2 + \f12 \bcx(\etab-\eta)\|g\|^2_{\cAel ^k} - C_{\ell, k, \eta, \ups} \es^{\sLam} \|g\|^2_{\cAel ^k}
    - \ups \es ^{\sLam - 1} \|g\|^2_{\cALel ^k}.
\end{align*}
We are left again with the commutator $h _{\al, \b}$. Invoking pointwise bound obtained in \eqref{est:h-al-b}, we can bound it as
\begin{align*} 
    \ang{h _{\al, \b}, D ^{\al, \b} g} _{\cYel} &\ge - \iint \ang X ^\eta \es ^{\sLam} ( \ups \es^{-1} \Lam_0  + C_\ups) |D ^k g| ^2 \dV \dX \nn 
\\
    & \ge - C_{\ups} \es^{\sLam} \|D ^k g\|^2_{\cYel}
    - \ups \es ^{\sLam - 1} \|D ^k g\|^2_{\cALel}.
\end{align*}
Absorbing this to the right and reassigning $\ups$ finishes the proof.
\end{proof}

\section{Estimates for macroscopic part}\label{sec:lin_macro}

In this section, we recall the estimates of the profile from \cite{BCGJVY26}. 
Since the linearized operator $\cLEs$ defined in \eqref{def: cLEs} is exactly 
the same as that in \cite{BCGJVY26}, we will adopt the linear stability estimates 
from \cite{BCGJVY26}.

\subsection{Estimate of the profile and error}

We recall the following estimates of the profile from \cite[Lemmas 3.1, 3.2]{BCGJVY26} 
\begin{lemma}\label{lem:profile}
 The profile $ \bar \UU = \bar U \ee _R, \bar{\sc} $ are radially symmetric and satisfy  $\bar U(0) = 0$ and
\bseq\label{eq:euler_prop0}
\beq\label{eq:dec_U}
  \bal
  |\na^k \bar \UU | \les_k \la X \ra^{-r +1 - k}, \quad 
   \bar{\sc}  \asymp \la X \ra^{-r+1} , 
  \quad  
    |\na^k \bar{\sc} | \les_k \la X \ra^{-r + 1- k},
  \eal
\eeq
for any $k \geq 0$. For any $k \geq 1$, the modified profile $\cs$ satisfies 
\beq\label{eq:dec_S}
\bal
   \cs  \asymp \la X \ra^{-r+1} + \rs^{-r+1},  \quad 
    |\na^k \cs | \les_k \la X \ra^{-r + 1- k} \les \cs \la X \ra^{- k}  \, . 
  \eal 
\eeq
Moreover, there exists constants $ C_{\bu}$ and $ C_{\bc} >  0$ such that for any $|X| \geq 1$, we have the refine asymptotics 
\beq\label{eq:UC_refine_asym}
   | \bc(X) - C_{\bc} |X|^{-(r-1)} | \les |X|^{ - 2 r + 1},
   \quad |\bar U(X) - C_{\bu}  |X|^{- (r-1)}   | \les |X|^{-2 r + 1}. 
\eeq

\eseq
\end{lemma}

Recall $\om$ from \eqref{def: om}.  Since $\om+1  = (\g+3) (1- \f{1}{r})
= (\g+3) \f{r-1}{r}$, using estimate of $\cs$ in Lemma \ref{lem:profile}, we obtain
\beq\label{eq:cs_iden1}
 \cs \ang X^{-1} 
 \les  \cs^{ 1 + \f{1}{r-1}} = ( \cs^{\g+3} )^{ \f{1}{\om+1}} .
\eeq 

We recall the following estimates of the cut-off error from \cite[Lemma A.1]{BCGJVY26} :
\begin{lemma}[Cut-off error]
    \label{lem: cutoff_error}
Let $\Ru, \Rp, \Rc$ be defined in \eqref{def: Ru-Rp} and 
\eqref{def: Rc}, and $\rs$ be defined in \eqref{def: cs}.
We have 
\beq\label{eq:error_id}
   \Rp =  3 \Rc. 
\eeq
    For $ k \geq 0$, we have the following estimates of $\cE = \Rc, \Ru$, or $\Rp$ 
  \begin{align}
        \label{eq:error_ec_eu}
    |\nabla ^k \cE| & \lesssim _k \ang X ^{-r - k} \one _{\{|X| \ge \rs\}} .
  \end{align}
    Recall the $\cX$-norm from \eqref{def: cXe}. For any $k\geq0$, $\eta \leq \etab =- 3 + 6(r-1) $, and $\cE = \Ru$, $\Rp$, or $\Rc$, we have 
    \beq\label{eq:error_L2}
    \|  \cs^3 \cE \|_{\cXe^k} \les_{k, \eta}  \rs^{  \f{\eta - \etab}{2} - r  } \les_{k, \eta} \rs^{-r }.
\eeq
    
\end{lemma}

We recall the equations for the macro perturbation from \eqref{eqn: split-tw}:
\begin{align}
    \pa_s \tw - \cLEs \tw = - (\cbI _1(\tFm), \cI_2(\tFm), -\cI_2(\tFm)) + \cFE \bkt{\f1\es \cK _1(\tFalg) + \dcm \tFm - \cMM^{-1/2} \RM } =: \RHS{eqn: W}.
       \label{eqn: W}
\end{align}

\subsection{Macro coercivity estimates}

The linearized operator $\cLEs$ defined in \eqref{def: cLEs} is exactly 
the same as that in \cite{BCGJVY26}. 
We define the weight $\vp_1$ in Lemma \ref{lem:wg} 
in the same way as that in \cite[Lemma 4.1]{BCGJVY26}, 
the $\cX$-norm the same as that in \cite[Theorem 4.2]{BCGJVY26}.

We use the following $H ^k$ coercivity estimates for $\cLEs$ from \cite[Theorem 4.2]{BCGJVY26} 
with $\eta = \etau$ and $\etab$.

\begin{theorem}\label{thm:coer_est}

Let $\cLEs=(\cLUs,\cLPs,\cLBs)$ be defined by~\eqref{def: cLEs}, $\etab$ by~\eqref{def: etab} ,and $\etau$ by~\eqref{eq:eta_constraint}. 
There exists $k_0 \geq 6$ large enough, %
\footnote{The parameters $k_0, R_{\eta}$ and $\lambda_{\eta}$ depend only on the weight  $\vp_1$ from Lemma~\ref{lem:wg}, on $r>0$, and on the profiles $(\bu, \bar  \sc)$.
} 
such that the following statements hold true. %
For any $k \geq k_0$, there exists  $R_{\etau} > 0, \bar C_{k, \etau} $ large enough and $\vpi_{\cX, k, \etau} = \vpi_k(k_0, R_{\eta}, \bar C_{\eta},  \etau)>0$ such that
\bseq\label{eq:coer_est}
\beq\label{eq:coer_est:a}
        \ang{\cLEs \tw, \tw} _{\cXu^{2k}} \le - \lame \| \tw \| _{\cXu^{2k}} ^2 + C _k \| \tw \| _{L ^2 (B _{R _\etau})} ^2, 
\eeq
    where 
\beq\label{eq:lam_eta}
    \lame = \f{\bcx}{4} (\etab - \etau) .
  \eeq
    For $\eta = \etab$ and any $ k \geq k_0$, there exists $\varpi_{\cX, k, \eta} = \varpi_k(k_0, R_1, \bar C,  \eta)>0$
and a constant $\bar C_{k, \etab} > 0$, such that 
\beq\label{eq:coer_est:b}
    \la  \cLEs \tw,  \tw  \ra_{\cXb^k} 
   \leq  \bar C_{k, \etab}   \| \tw \| _{\cX _{\etab - r}} ^2 .
\eeq
\eseq
Here, for $\eta \in \{ \etau, \etab\}$, the $\cXe$-norm is defined in \eqref{def: cXe} with parameter $\varpi_{\cX, k, \eta}$. 
\end{theorem}

To estimate the lower order $L^2$-term in \eqref{eq:coer_est:a}, we perform a compact perturbation to $\cLEs$ in $\cXu^{k}$-norm. We use the following result from  \cite[Proposition 4.6]{BCGJVY26} with $\eta = \etau$ and simplify  $\cK_{k, \etau}$ as $\cK_k$:

\begin{proposition}\label{prop:compact}
For any $k \geq k_0 \geq 6$, there exists a bounded linear operator $\cK_{k} \colon \cXu^0 \to \cXu^{2k+6 }$ independent of $s , R_0$ in the definition of $\cs$ 
\eqref{def: cs} with:
\begin{enumerate}[\upshape(a)]
\item
for any $f \in \cXu$ we have
\[
{\rm supp}(\cK_{k} f) \subset B(0, 4 R_{\etau}),
\]
where $R_{\etau}$ is chosen in Theorem~\ref{thm:coer_est} (in particular, it is independent of $k$);

\item the operator $\cK_{k}$ is compact from $ \cXu^{2k} \to \cXu^{2k}$;  
\item the operator $\cLEs - \cK_{k}$ is dissipative on $\cXe^{2k}$ and we have the estimate
\begin{equation}
    \la (\cLEs - \cK_{k}) f ,f \ra_{\cXu^{2k} } \leq - \lam_{\etau} \| f \|_{\cXu^{2k} }^2
    \label{eq:dissip}
\end{equation}
for all $f \in \{ (\UU, P, B) \in \cXu^{2k} \colon \cL _{E,s} ( \UU, P, B) \in \cXu^k\}$, $\cL _{E,s} = (\cLUs, \cLPs, \cLBs )$, 
and any $s \geq0$, where $\lambda_{\etau} >0$ is the  parameter from~\eqref{eq:coer_est} (in particular, it is independent of $k$).
\end{enumerate}
\end{proposition}

\subsection{Semigroup estimates of the limiting operator \texorpdfstring{$\cLE$}{L E}}
\label{sec:semi}

To estimate the unstable part, we follow 
\cite[Section 4]{BCGJVY26} and  apply semigroup estimates to 
the limiting operator $\cLE =\cL_{\msf E,\infty}$ as $s \to \infty$ (see \eqref{def: cLEs}), which is time-independent, and estimate the error $\cLEs - \cL_{\msf E,\infty}$ perturbatively.

We have the following estimates of the error terms $ (\cLEs - \cLE) \WW$ 
from  \cite[Proposition 4.10]{BCGJVY26}
\begin{proposition}\label{prop:error_diff}
Let $ \etau$ be chosen in \eqref{eq:eta_constraint}. 
For any $\eta \in [\etau , \etab]$, $ k \geq 0$, and $(\UU, P, B) \in \cXu^{2k}$, we have
\[
  \| (\cLEs - \cLE) ( \UU, P, B) \|_{\cXe^{2k} }
\les_{k } \rs^{-r + \f{1}{2}( \eta - \etau)}
\| (\UU, P, B) \|_{\cXu^{2k+1}} .
\]
\end{proposition}

Next, we discuss the semigroup estimates for $\cLE$.

\paragraph{Complex Banach space $\cX_{\C, \eta}^{k}$}

Recall the inner product $\la \cdot ,\cdot \ra_{\cXe^k}$ from \eqref{def: cXek}. For any vector value functions $f, g$, we define the inner product 
\beq\label{norm:Xmc}
 \la f , g \ra_{\cX_{\C, \eta}^k} := \la f , \bar g \ra_{\cXe^k}.
\eeq
The Hilbert spaces $\cX_{\C, \eta}^k$ is defined as the completion of 
complex-valued $C_c^{\infty}$ radially-symmetric scalar/vector functions with respect to the norm induced by the above inner products. 
It is not difficult to show that 
\beq\label{eq:comp_norm}
\| f \|_{\cX_{\C, \eta}^m}^2 =  \la f, f \ra_{\cX_{\C, \eta}^m} 
  = \| \Re f \|_{\cXe^m}^2
  + \| \mathrm{Im} f \|_{\cXe^m}^2,
\eeq
where $\mathrm{Im} f $ denotes the imaginary part of $f$.

\paragraph{Construction of the semigroup}\label{sec:semi_construct}

We define the domains of $\cLE, \cD_{k} $ as 
\beq\label{eq:domain}
D_k(\cD_k) = D_k(\cL) := \{  (\UU, P, B) \in \cX_{\C, \etau}^{2k}, \; \cLE (\UU, P, B) \in \cX_{\C, \etau}^{2k} \}. 
\eeq

 We have the following results for $\cLE, \cD_k$ from \cite[Proposition 4.7]{BCGJVY26} 
 and simplify $\cK_{k, \etau}$ as $\cK_{k}$:

\begin{proposition}\label{prop:semi}
Suppose that $k \geq k_0$ and $\cK_{k}$ is the compact operator constructed in Proposition \ref{prop:compact}. The operators $\cLE, \cD_k = \cLE - \cK_{k,\etau} : D_k \subset \cX_{\C, \etau}^{2k} \to \cX_{\C, \etau}^{2k}$ generate strongly continuous semigroups 
\[
\operatorname e^{s \cLE} : \cX_{\C, \etau}^{2k} \to  \cX_{\C, \etau}^{2k} ,
\quad 
\operatorname e^{s \cD_k} : \cX_{\C, \etau}^{2k} \to  \cX_{\C, \etau}^{2k} . 
\]
We have the following estimates of the semigroup 
\beq\label{eq:dissp_semi}
 \| \operatorname e^{s \cD_k} \|_{ \cX_{\C, \etau}^{2k} \to  \cX_{\C, \etau}^{2k} } \leq \operatorname e^{-\lame s} , \quad \| \operatorname e^{s \cLE} \|_{ \cX_{\C, \etau }^{2k} \to  \cX_{\C, \etau }^{2k} } \leq \operatorname e^{C_k s}
\eeq
for some $C_k>0$, and the following spectral property of $\cD_k$
\beq\label{eq:spec}
 \{ z: \Re(z) > -\lame \} \subset \rho_{\mw{res}}(\cD_k) ,
\eeq
where $\rho_{\mw{res}}(\cA)$ denotes the resolvent set of an operator $\cA$. 

Moreover, the semigroups map the real Banach space into the real Banach space:
\[
    \operatorname e^{s \cLE} : \cXu^{2k} \to  \cX_{ \etau}^{2k} ,
    \quad 
    \operatorname e^{s \cD_k} : \cX_{  \etau}^{2k} \to  \cX_{  \etau}^{2k} .
\]
\end{proposition}

\subsubsection{ Hyperbolic decomposition}\label{sec:semi_grow}

We consider $k \geq k_0$. Denote by ${\sigma}(\cA)$ the spectrum of $\cA$ :
\[
  {\sigma}(\cA) =  \{ z \in {\mathbb C}: z - \cA \mbox{ is not bijective in }  \cXC^{2k} \}. 
\]

 Recall the parameter $\etau, \lame$ from  \eqref{eq:eta_constraint:c}, $\ssa$ from \eqref{eq:idea_size}, and $\om$ from \eqref{def: om}. We have $\lame > \om$. Next, we fix parameters $\lams, \lamu$ with 
\beq\label{eq:decay_para0}
( \f{2}{3} \om - \ssa )< \lams <  \lamu  < \f{2}{3} \om  < \lame.
\eeq

Due to \eqref{eq:spec},  the set 
\beq\label{eq:sig_eta}
\s_{\mathsf{u}} := \s( \cLE) \cap  \{ z : \Re(z) > - \lamu \}, 
\eeq
only consists of finite many eigenvalues of $\cLE$ with finite multiplicity. 

Following \cite[Section 4.3.3]{BCGJVY26} and applying the spectral projection, we  decompose $ \cXC^{2k}$ into the stable part $\cX_{  \mw{st}}^{2k}$ associated with the spectrum $\s(\cLE) \backslash \s_{\mathsf{u}}$ and unstable part $\cX_{ \mw{un}}^{2k}$ associated with $\s_{\mathsf{u}}$:
\beq\label{eq:dec_X}
\bal
  \cXu^{2k} &= \cX^{2k}_{\mw{un}} \oplus \cX^{2k}_{\mw{st}},  \quad 
  \s( \cLE |_{\cX^k_{\mw{st} } } ) = \s(\cLE) \backslash \s_{\mathsf{u}}
\subset \{ z: \Re(z) \leq - \lamu \}, 
  \quad \s( \cLE|_{\cX^k_{\mw{un} }} ) = \s_{\mathsf{u}}.
\eal 
\eeq
We omit the subindex $ \etau$ in $\cX_{\mw{st}}^{2k}, \cX^{2k}_{\mw{un}}$ since we only apply the decomposition to spaces with this parameter.

The space $\cX^{2k}_{\mw{un}}$ has finite dimension and can be decomposed as follows 
\beq\label{eq:dec_Xu}
\cX^{2k}_{\mw{un}} = \bigoplus_{ z \in \s_{\mathsf{u}}} \ker( (z- \cLE)^{\mu_z}), \quad \mu_z < \infty, \quad |\s_{\mathsf{u}}| < +\infty,
\quad  \dim ( \cX^{2k}_{\mw{un}} ) < \infty .
\eeq

We have the following estimates of the semigroup in these two spaces %
\bseq%
\begin{align}
 \| \operatorname e^{s \cLE} f \|_{\cXC^{2k} }  & \leq C_k \operatorname e^{ - \lams s } \| f \|_{\cXC^{2k} }, \quad \forall f \in \cX^{2k}_{\mw{st}}, 
 \label{eq:decay_stab} \\
  \| \operatorname e^{-s \cLE} f \|_{\cXC^{2k} }  & \leq  C_k \operatorname e^{\lamu s} \| f \|_{\cXC^{2k}},
   \quad \forall f \in \cX^{2k}_{\mw{un}} ,
   \label{eq:decay_unstab}
\end{align}
for any $ s > 0$, where $\lams, \lamu$ are defined in \eqref{eq:decay_para0}. 
 \eseq

\paragraph{Smoothness of unstable directions}

In \cite[Section 4.3.4]{BCGJVY26}, the following results are established:

\bit 
\item  the finite-dimensional space  $\cX_{\mw{un}}^{2k}$ is  spanned by smooth functions in $\cXC^{\infty}
= \cap_{i\geq 0} \cXC^i \subset C^{\infty}$
and $\Re ( \cX^{2k}_{\mw{un}} )  \subset \cap_{i \geq 0} \cXX^{ i} $. 

\item

For any $k \ge k_0$ and $s\in \R$,  %
$\cX^{2k}_{\mw{un}}$ is finite-dimensional and invariant under the operator $\operatorname e^{s \cLE}$. For any $n \geq 0$, $ k\geq k_0$, and $s\in\R$,  
 \beq\label{eq:X_un_smooth}
 \bal 
   \operatorname e^{s \cLE} f  \subset \cX^{2k}_{\mw{un}}, \quad 
   \| \Re \, f \|_{ \cXX^{  n}}
 \les_{n, k} \| \Re \, f \|_{\cXX^{2k}} , \quad \forall f \in \cX^{2k}_{\mw{un}} .
\eal 
 \eeq 

\eit

\subsubsection{Additional decay estimates of $\cLE$ }

To localize the initial data (see~\eqref{eq:W2_form:a} below), 
we need the following decay estimates 
from \cite[Proposition 4.6]{BCGJVY26} for %
$\operatorname e^{s \cLE} g $ with initial data $g$ supported in the far-field. 
\begin{proposition}\label{prop:far_decay}
Let $R_{\etau}$ be as defined in Theorem~\ref{thm:coer_est} with $\eta= \etau$ 
and $\cLE$ be as defined in \eqref{def: cLEs}. Consider the linear equations 
\beq\label{eq:lin_semi2}
  \pa_s \WW = \cLE \WW ,
  \quad \WW = (\UU, P, B),
\eeq
with initial data $\WW_0 = (\UU_0, P_0, B_0)$ with $\supp(\WW_0) \subset B( 0, R)^\complement$ for some $R > 4 R_{\etau}> \xi_* $. 
For any $k \geq k_0$, the solution $\WW(s)= \operatorname e^{s \cLE} \WW_0$ satisfies
\begin{equation*}
\supp(\WW(s)) \subset B( 0, 4 R_{\etau})^\complement, \qquad  \| \operatorname e^{s \cLE} \WW_0\|_{\cXu^{2k}} \leq \operatorname e^{-\lame s} \| \WW_0 \|_{\cXu^{2k}}.
\end{equation*}
\end{proposition}

\subsubsection{Regularity parameter}\label{sec:para_k}

Let $k_0$ be the parameter from Theorem~\ref{thm:coer_est}. To construct blowup solution in Section \ref{sec:solu}, we fix regularity parameters
$\kko , \kkl$ and $\kk$ 
with the special font
\bseq\label{def:kk}
\beq
\kko = 20, \quad  \kkl = 2 d + 16 > \kko, \quad 
\kk \geq \max\{k_0, \kkl\}.
\eeq
We use the compact operator $\cK_{\kk}$ constructed in Proposition \ref{prop:compact}  with $k = \kk$:
\beq 
 \cK_{\kk} : = \cK_{\kk, \, \mbox{Proposition \ref{prop:compact}}}.
\eeq 
\eseq

\subsection{Top order estimates for the macro/micro cross term }\label{sec:EE_top}

We use the integration by parts estimates from \cite{BCGJVY26}  to estimate the cross terms in the energy estimates, e.g. 
$\cI_i(\tFm)$ in 
\eqref{def: cI1-cI2} and $\cPM [V \cdot \na_X \tFM]$ in \eqref{eqn: micro-part}, 
and avoid the loss of derivatives. 
We have the following estimates similar to \cite[Proposition 7.1]{BCGJVY26}:

\begin{proposition}\label{prop:unwg_EE_cross}
Let $\kp = \f{5}{3}$, $\cbI _1, \cI _2$ be the moments defined in \eqref{def: cI1-cI2}, 
$\cXe^k$, $\cEe^k$ be the norms defined in 
\eqref{def: cXek} and \eqref{def: cEel}, respectively. 
Let $\tw = (\tu, \tp, \tb)$ and $\tFM = \cFM(\tw)$ be the macro-perturbation associated with $\tw$. For any $ \g \in [0,2]$, 
$\eta \leq \etab$, and even non-negative integer $k$, we have 
\bseq\label{eq:unwg_est_cross}
\begin{align}
    \B| 
    \kp \B\la (\tu, \tp, \tb), (- \cI_1, -\cI_2,  \cI_2) (\tFm)  \B\ra_{\cX _\eta^k}   
    - \B\la \cPm [V \cdot \na _X \tFM], \tFm \B \ra_{ \cEe^k} 
    \B| &\les_{k, \eta} \|\tw \|_{\cX _\eta ^k} \| \tFm \|_{\cELe^k}, \label{eq:unwg_est_cross:a} \\
    \B| \B\la \cPm [(2 \dcm + \tdcm) \tFM], \tFm \B \ra_{ \cEe^k} 
    \B| &\les_{k, \eta} \|\tw \|_{\cX _\eta ^k} \| \tFm \|_{\cELe^k}. 
    \label{eq:unwg_est_cross:aa}
\end{align}
Moreover, we have 
\begin{align}
   \B|  \B\la  \tw, \, (  - \cI_1 , - \cI_2, \cI_2 )(\tFm)  \B\ra_{\cX _\eta^k} 
  \B|  &  \les_k   \| \tFm \|_{\cELe^{ k+1 } }   \| \tw \|_{\cX_\eta ^k },  \label{eq:unwg_est_cross:b}   \\
\B| 
 \B\la \cPm [(V \cdot \na _X + 2 \dcm + \tdcm) \tFM], \tFm \B\ra_{ \cEe^k} \B| 
    & \les_k
      \| \tFm \|_{\cELe^k}  \| \tw \|_{\cX _{\eta} ^{k+1}} . \label{eq:unwg_est_cross:c}
\end{align}
\eseq
\end{proposition}

In \cite{BCGJVY26}, the proof follows from integration by parts and commutator estimates 
among the derivatives and projections in Lemma \ref{lem: commu-derivative-projection}. 
While the upper bounds in \cite[Proposition 7.1]{BCGJVY26}  involve the $\cYLe^k$ norm, the proof only 
use the $L^2$-part of the norm, which is equivalent to 
$ \| \cs^{ \f{\gamma + 3}{2} } \ang \vc^{ \f{\gamma + 2}{2}} D^{\leq k} \tFm \|_{L^2} $. 
For the $\cELe^k$ norm  \eqref{def: cEel} considered in this work, 
the $L^2$-part of the norm is equivalent to 
$ \| \cs^{ \f{\gamma + 3}{2} } \ang \vc^{ \f{\gamma + \nu}{2}} D^{\leq k} \tFm \|_{L^2} $
with $\nu \in (0,2)$. 
Although the $\cELe^k$-norm contains weaker $\vc$-weight, since 
we can distribute any polynomial weight $\ang \vc^N$ to the macro-perturbation, see estimates in Lemma \ref{lem:macro_UPB}, 
we do not need a weighted norm $ \| \cs^{ \f{\gamma + 3}{2} } \ang \vc^{ \ell/2} D^{\leq k} \tFm \|_{L^2} $
with a large $\ell$ to control the interaction. 
See the estimates in Lemmas \ref{lem:trans-pmFM}, \ref{lem:PM_trans_dM}, \ref{lem:Deriv-A-1-PM} for examples, in which we distribute the $\vc$-weight to the macro part. The $\cXe^k$ norms in \cite{BCGJVY26} and in this work \eqref{def: cXe} are equivalent. 

Thus the proof follows directly from that of \cite[Proposition 7.1]{BCGJVY26} and is omitted. 
In Lemma \ref{lem:trans-pmFM} and Lemma \ref{lem:PM_trans_dM}, 
we further estimate the macro and micro interaction in the weighted 
$L^2$-inner product, which is the difference 
between $\cYe^k$-inner product used in  \cite{BCGJVY26} and the $\cEel^k$-inner product considered in this work. 
In Proposition \ref{prop:EE_cross}, we further generalize the above result to the $\vc$-weighted version.

\subsection{Estimate of remaining coupled terms}

In this subsection, we estimate the remaining coupled terms 
$\Falg, \tFm, \RM$ in \eqref{eqn: macro-part}. We have the following estimates:

\begin{lemma}\label{lem:macro_couple_lower}
For $\eta \in \{ \etau, \etab \}$, any $k \geq 0, \ell \geq 0$, we have
\begin{align*}
    &  \left\lVert\cFE \bkt{
    \f1\es  \cM^{-1/2} \cK _1 (\Falg)
    + \dcm \tFm
    - \cMM^{-1/2} \RM
    }\right\rVert _{\cXe ^k}  \\
   &  \les_{k, \ell}  \f1\es  \| \Falg \|_{ \cALul^k } 
+  \es ^4  \| \Falg \|_{ \cALel^k } 
    +  \| \tFm \|_{ \cELu^k } 
    + \es ^{10}.
\end{align*}

\end{lemma}

\begin{proof}

We estimate term by term. Using \eqref{eqn: macro} for $\RM$, Lemma \ref{lem: cutoff_error} for $\Rp, \Ru$ with $\eta \in \{ \etau, \etab \}$, and \eqref{eqn: Rs-est} 
\[
    \| \cFE ( \cMM ^{-1/2} \RM) \| _{\cXe ^k} \les
     \norm{\cs ^3 (\Ru, \Rp)} _{\cXe ^k} \les \rs ^{-r} \le \es ^{10}.
\]

Using \eqref{eqn: Dab-dcm-bound} in Lemma \ref{lem: commu-derivative-projection} 
and $\Lam = \cs^{\g+3} \ang \vc^{\g+\nu}$ from \eqref{eq:coer_coe}, we obtain
\[
    |D ^{\le k} \dcm| \les _k \ang X^{-r} \ang \vc ^3 \les \ang X ^{-\f{r (1 - \om)}2} \Lam ^{1/2} \ang \vc ^3 \les \ang X ^{-(\etab - \etau)/2} \Lam ^{1/2} \ang \vc ^3,
\]
using \eqref{eq:interp_X1}, \eqref{eq:coer_coe}, and assumption \eqref{eq:eta_constraint:b}. So 
\begin{align*}
    \norm*{\cFE \bkt{\dcm \tFm}} _{\cXe ^k}
    & \les _{k, \ell} \| \ang \vc ^{-3} \dcm \tFm \| _{\cEe^k} \les \| \ang X ^{-(\etab - \etau)/2} \Lam ^{1/2} \tFm \| _{\cEe^k} \les \| \tFm \| _{\cELu^k}.
\end{align*}

Using \eqref{eq:dec_S} and \eqref{eqn: Rs-est}, we bound 
\[
    \cs^{\g + 3} \les \ang X^{-(r - 1)(\g + 3)} + \rs^{-(r - 1)(\g + 3)} \le \ang X^{-(\etab - \etau)} + \es ^{10}.
\] 
Here we used $(r - 1) (\g + 3) = r (1 + \om) \ge 2 (\etab - \etau)$ from \eqref{def: om}. Therefore
\[
\bal
    \norm*{\cFE \bkt{ \cM ^{-1/2}\cK _1(\Falg)}} _{\cXe ^k} ^2 & \les \norm{\cM ^{-1/2} \cK _1 (\Falg)} _{\cEe^k} ^2 \les
    \int \ang X^{\eta} \cs^{2 \g + 6} \| \ang \vc^{-10} D^{\leq k} \Falg \|_{L^2(V)}^2 \\
   &  \les      \int \ang X^{\eta} \cs^{ \g + 3}
   (\ang X ^{-(\etab - \etau)} + \es ^{10}) \| \ang \vc^{-10} D^{\leq k} \Falg \|_{L^2(V)}^2 \\
& \les 
    \es^{10}  \| \Falg \|_{\cALel^k}^2
    + \| \Falg \|_{\cALul^k}^2
    \les ( \es^5 \| \Falg \|_{\cALel^k} + \| \Falg \|_{\cALul^k} )^2.
\eal
\]
We complete the proof. 
\end{proof}

\section{Estimate for the exponential part}\label{sec:lin_micro:exp}

Recall that \eqref{def: Kx} and \eqref{def: Bx} give
\begin{align*}
    \cK _1 (\Falg) (V) = \cs^{\g + 3} \BK (\Falg^\circ) (\vc), 
\qquad
    \cB _1 (\Falg) (V) = \cs^{\g + 3} \BB (\Falg^\circ) (\vc). 
\end{align*}

\subsection{\texorpdfstring{Weighted $L ^2$}{L 2} estimates for \texorpdfstring{$\Fexp$}{F exp}}
In this section we provide weighted $L^2 $ estimates for $\tFm$, solution to \eqref{eqn: tFm}. Each term will be considered in a separate lemma: 
\begin{equation*}{\begin{aligned}
    {\underbrace{\left(\pa_s + \cT -\f32 \bcv \right) \tFm}_{\textrm{Lemma}\; \ref{lem:ds+tau-L2}}} & + \cPm \B[(\underbrace{V \cdot \na _X}_{\textrm{Lemma \ref{lem:trans-pmFM}}} + {\underbrace{2\dcm + \tdcm) \tFM }_{{\textrm{Lemma}\; \ref{lem: comm_PM-Pm}}}}\B]
    - {\underbrace{\cPM \bkt{(V \cdot \na _X { -}\dcm { - } \tdcm) \tFm}}_{{\textrm{Lemma}\; \ref{lem:PM_trans_dM}}}}
\\
  &  = \f1\es {\underbrace{ \cLM \tFm}_{\textrm{Lemma}\; \ref{lem: spectral-gap}}} + \f1\es {\underbrace{\cPm ( \cM^{-1/2} \cK _1 (\Falg))}_{\textrm{Lemma}\; %
  \ref{lem:Deriv-A-1-PM}
  }}
  + {\underbrace{\f1\es \cN(\tFexp,\tFexp)}_{{\textrm{Lemma}\; \ref{lem:weigh-N_exp}}}}
- {\underbrace{\cPm(\cMM^{-1/2}\RM)}_{\textrm{Lemma}\; \ref{lem:err-alpha} }}. 
\end{aligned}}
\end{equation*}

\begin{lemma}\label{lem:trans-pmFM}
For any $ \ell \geq 0, \eta \in \R$ and $\sigma_0 > 0$, we have 
\begin{align*}
  \iint \ang X ^\eta \ang{\vc}^\ell \tFm  \cPm \bkt{(V \cdot \na _X)\tFM } \dX \dV 
& \les_\ell   \| \tFm \|_{\cYLe} \| \tFM \|_{\cEe^1} \les 
  \vpran{ C_{\eta, \ell} \frac{\es}{ \bCg \sigma_0 } \|\tFM \|_{\cEe ^1}^2 + \frac{ \bCg \sigma_0 }{\es} \| \tFm \|^2_{\cYLe} }.
\end{align*}
\end{lemma}

\begin{proof}
We have 
\begin{align*}
  \iint &\ang X ^\eta \ang{\vc}^\ell \tFm  \cPm \bkt{(V \cdot \na _X)\tFM } \dX \dV 
\\
& = \iint \ang X ^\eta \ang{\vc}^\ell \tFm  \bkt{(V \cdot \na _X)\tFM } \dX \dV  + \iint \ang X ^\eta \ang{\vc}^\ell \tFm  \cPM \bkt{(V \cdot \na _X)\tFM } \dX \dV \\
&=: I_1+I_2.
\end{align*} 
We estimate $I_2$. Note that $I_2=0$ if $\ell=0$. For $\ell>0$ we get:  
\begin{align*}
  I_2 
& = \iint \ang X ^\eta  \ang{\vc}^\ell \cPM \bkt{V \cdot \na _X  \tFM}\cdot \tFm \dV \dX 
=  \iint \ang X ^\eta  \cPM \bkt{\ang{\vc}^\ell \tFm} V \cdot \na _X  \tFM \dV \dX 
\\
&= \int \ang X ^\eta 
\Big(\int{\underbrace{p_i(\vc)\cMM^{1/2}(V)V}_{\les p _i (\vc) \ang \vc \cMM ^{1/2} \cdot \cs}} \cdot \na _X \tFM \dV \Big)
\Big(\int \ang{\wc}^\ell \tFm(W) p_i(\wc)\cMM^{1/2}(W) \dW \Big) \dX 
\\
&\lesssim _\ell 
  \int \ang X ^\eta \cs \|\na _X \tFM\|_{L^2(V)}\| \tFm\|_{L^2(V)}\dX \le
  \int \ang X ^\eta \cs \vp _1 ^{-1} \|D ^{\le 1} \tFM\|_{L^2(V)}\| \tFm\|_{L^2(V)}\dX .
\end{align*}
For the first term, using Lemma \ref{lem:macro_UPB}, Cauchy--Schwarz, 
and $|V| \les \cs \ang \vc$, we obtain 
\[
| I_1 | \les \int \ang X^{\eta}   \| \tFm \|_{L^2(V)} 
\| \cs \ang \vc^{\ell+1} \na_X \tFM \|_{L^2(V)} \dX 
\les _\ell \int \ang X^{\eta} \| \tFm \|_{L^2(V)} \cs \vp _1 ^{-1}  \| D _X ^{\le 1} \tFM \|_{L^2(V)} \dX  \, .
\]
Combining the above estimates and using $\vp_1 \asymp \ang X$ by Lemma \ref{lem:wg}, $\cs \ang X ^{-1} \les \cs ^\f{\g + 3}2$ by \eqref{eq:interp_X1}, we bound 
\begin{align*}
|I_1| + |I_2| & \les _\ell \int \ang X ^\eta \cs \ang X ^{-1} \|D _X ^{\le 1} \tFM\|_{L^2(V)}\| \tFm\|_{L^2(V)}\dX
\\
& \les 
  \int \ang X ^\eta \cs ^\f{\g + 3}2  \|D ^{\le 1}_X \tFM\|_{L^2(V)}\| \tFm\|_{L^2(V)}\dX
\\
& \les 
  \left(\int \ang X ^{\eta} \cs^{\gamma+3} \| \tFm\|^2_{L^2(V)}\right)^{1/2}
  \left(\int \ang X ^{\eta}\|D ^{\le 1}_X \tFM\|^2_{L^2(V)}\right)^{1/2} \\
  & \les  \| \tFm \|_{\cYLe} \| \tFM \|_{\cEe^1} ,
\end{align*}
taking into account 
the definition of $ \cELe$-norm in \eqref{def: cEel}. Using Young's inequality, we complete the proof.
\end{proof}

\smallskip

\begin{lemma}\label{lem:weigh-N_exp}

Recall $\kko = 20$ from \eqref{def:kk} 
and the constraint \eqref{eq:eta_constraint:b} $\etab - \etau  \leq  \f{(1 + \om) r}{2} $.
Consider any $k \geq \kko$, $\ell\geq 0, \ell_1 \geq 2 (\gamma + \nu)$,
and $\eta \in \{ \etau, \etab \}$. Denote 
\beq\label{def:Nexp_I0}
 \cI_{\cN, 0, k \ell }(f, g, h) \teq   \int  \ang{X}^\eta    \la \ang{\vc}^{k \ell}  \cN (f, g),  h \ra_{L^2(V)}\dX .
\eeq 

For $\eta, \eta _1, \eta _2 \in [\etau, \etab]$ satisfying $\eta _1 + \eta _2 = \etab + \eta$ , %
we have
\begin{align}\label{eq:non_Q:micro_L2}
 \cI_{\cN, 0, k\ell }(f, g, h) 
& \leq
( C  \| g \|_{\cY_{\Lam, \eta_2, k \ell }} 
+ C_k  \| g \|_{\cY_{\Lam, \eta_2, 0}} )\| f \|_{ \cE_{\eta_1 ,\ell_1}^{ \kko}} 
\|h \|_{\cY_{\Lam, \eta, k \ell} }   \, ,
\end{align}
for some absolute constant $C = C(\ell, \ell_1)$ independent of $k$. 

If $g = \cPM g$, we obtain
\beq\label{eq:non_Q:micro_L2:mM}
 \cI_{\cN, 0, k \ell}(f, g, h) \les_{k, \ell} 
\| f \|_{ \cE_{\Lam,  \eta_1 ,\ell}^{ \kko}} 
\| g \|_{\cE_{\eta_2}^{\kko} }
\| h \|_{\cY_{\Lam, \eta, k \ell} }  .
\eeq

If $f = \cPM f$ and $g = \cPM g$, we obtain 
\beq\label{eq:non_Q:micro_L2:MM}
 \cI_{\cN, 0, k \ell }(f, g, h) \les_{k, \ell}
\| f \|_{ \cEu^{ 3}} 
\| g \|_{\cEu^{0} }
\| h \|_{\cY_{\Lam, \eta, k \ell} }  .
\eeq

\end{lemma}

We introduce two parameters $(\ell, \ell_1)$ 
since we will apply the above results with (a) $(\ell , \ell_1)$ replaced by $(0, \ell)$ 
and (b) $(\ell , \ell_1)$ replaced by $(\ell, \ell)$, where $\ell$ is defined in \eqref{def:ell}.

\begin{proof}

Firstly, we decompose 
\[
\bal
  \big\la \ang{\vc}^{k \ell}  \cN (f, g),  h \big\ra_{L^2(V)} 
 &  =  \big\la \cN(f, \ang \vc^{ \f{k\ell }{2}} g ),  \ang{\vc}^{ \f{k \ell}{2}} h  \big\ra_{L^2(V)}
  + \big\la \ang{\vc}^{ \f{k \ell}{2} }  \cN (f, g) - \cN(f, \ang \vc^{ \f{k\ell }{2}} g ),  \ang{\vc}^{ \f{k \ell}{2}} h  \big\ra_{L^2(V)}  \\
& \teq I_1 + I_2 .
\eal
\]
Applying estimates \eqref{ineq: nonlinear}, \eqref{ineq: nonlinear-weight}, we obtain 
\beq\label{eq:non_micro:L2_est1}
\bal
 I_1 & \leq \bCN \cs^{-3}  \big( \| f \|_{L^2_{\gamma + \nu}(V)}
\triple{  \ang \vc^{ \f{k \ell}{2} } g }_{\cM}
+ \triple{f}_{ \cM} \| \ang \vc^{\f{k \ell}{2} } g \|_{L^2_{\gamma + \nu}(V)}
\big)
\triple{  \ang \vc^{ \f{k \ell}{2} } h }_{\cM} \, , \\
I_2 &\leq C_{k \ell} \cs^{ \f{\gamma - 3}{2} } 
 \| f \|_{L^2_{\gamma + \nu}(V)} \| \ang \vc^{\f{k \ell}{2} } g \|_{L^2_{\gamma }}
\triple{  \ang \vc^{ \f{k \ell}{2} } h }_{\cM} \, . 
\eal
\eeq

Since $\ell_1 \geq 2 (\gamma + \nu)$ and $k \geq \kko \geq 6$, applying the embedding \eqref{eq:linf_Y_cM:a} and \eqref{eq:linf_Y_point:b} to the $f$-term, we obtain
\beq\label{eq:non_micro:L2_est2}
 \| f \|_{L^2_{\gamma + \nu}}  \les 
  \| f \|_{L^2_{\ell_1}}\les \ang X^{- \f{\eta_1 + 3}{2} } \| f \|_{\cE_{\eta _1,\ell_1}^{\kko} } ,
  \quad \| f \|_{\cM} \les \cs^{ \f{\gamma + 3}{2} } \ang X^{ - \f{\eta_1 + 3}{2}}
  \| f \|_{ \cE_{\eta_1 ,\ell_1}^{ \kko}}.
\eeq
Using the above estimates, \eqref{convert:Triple-L2},
and $\cs^{-3} \les \ang X^{3(r-1)} \les \ang X^{ \f{\etab+3}{2} }$ by 
\eqref{eq:dec_S} and \eqref{def: etab},  we obtain 
\[
\bal 
I_1 & \les \big( 
 \triple{  \ang \vc^{ \f{k \ell}{2} } g }_{\cM}
+  \cs^{ \f{\gamma+3}{2}}   \| \ang \vc^{\f{k \ell}{2} } g \|_{L^2_{\gamma + \nu}(V)}
\big) \cdot 
 \cs^{-3} \ang X^{- \f{\eta_1 + 3}{2} } \| f \|_{ \cE_{\eta_1 ,\ell_1}^{ \kko}} 
\triple{  \ang \vc^{ \f{k \ell}{2} } h }_{\cM} \\
& \les  \ang X^{ \f{\etab + 3}{2} } \ang X^{- \f{\eta_1 + 3}{2} } \| f \|_{ \cE_{\eta_1 ,\ell_1}^{ \kko}} 
\triple{  \ang \vc^{ \f{k \ell}{2} } g }_{\cM}
\triple{  \ang \vc^{ \f{k \ell}{2} } h }_{\cM}.
\eal 
\]

For $I_2$, since $\nu >0$, using Lemma \ref{lem:interpo-norms1} 
with $\ups$ small enough, the above estimate for $f$, 
and the $\cM$-norm in \eqref{convert:Triple-L2},
we obtain 
\[
\bal 
 |I_2| &\leq \cs^{ \f{\gamma - 3}{2}}
 \| f \|_{L^2_{\gamma + \nu}(V)} ( \| \ang \vc^{\f{k \ell}{2} } g \|_{L^2_{\gamma + \nu }}
 + C_{k, \ell, \nu} \| g \|_{L^2_{\gamma + \nu}}  )
\triple{  \ang \vc^{ \f{k \ell}{2} } h }_{\cM} \\
& \leq %
\cs^{-3} \ang X^{- \f{\eta_1 + 3}{2} } 
\| f \|_{ \cE_{\eta_1 ,\ell_1}^{ \kko}} 
\cdot 
( C \triple{  \ang \vc^{ \f{k \ell}{2} } g }_{\cM}
+ C_{k, \ell, \nu}  \triple{   g }_{\cM} )
\triple{  \ang \vc^{ \f{k \ell}{2} } h }_{\cM} \, , 
\eal 
\]
where $C >0$ is independent of $k$. 

Combining the estimates for $I_1, I_2$, using Cauchy--Schwarz inequality, $\eta_1 + \eta_2 = \eta + \etab$, 
and the $\cYLel$-norm \eqref{def: cYel}, we prove \eqref{eq:non_Q:micro_L2}
\beq\label{eq:non_micro:L2_est3}
\bal
\int \ang X^{\eta} (I_1 + I_2) \dX & \leq 
\| f \|_{ \cE_{\eta_1 ,\ell_1}^{ \kko}} 
\int \ang X^{\eta + \f{\etab - \eta_1}{2} } ( C \triple{  \ang \vc^{ \f{k \ell}{2} } g }_{\cM}
+  C_{k, \ell, \nu}  \triple{   g }_{\cM} )
\triple{  \ang \vc^{ \f{k \ell}{2} } h }_{\cM} \dX  \\
& \leq \| f \|_{ \cE_{\eta_1 ,\ell_1}^{ \kko}} 
( C  \| g \|_{\cY _{\Lam, \eta_2, k \ell }} 
+ C_k  \| g \|_{\cY _{\Lam, \eta_2, 0}} )
\|h \|_{\cY_{\Lam, \eta, k \ell} }  .
\eal 
\eeq

\paragraph{Proof of \eqref{eq:non_Q:micro_L2:mM} $g= \cPM g$}

Note that for any $g$ we have
\bseq\label{eqn: triple-macro}
\begin{align}
    &\triple{\cPM g}_{\cM} \les \| g \| _{L ^2(V)} \max _{i} \triple{\Phi _i}_{\cM} \le \cs ^\f{\g + 3}2 \| g \| _{L ^2 (V)}, \\
    &\norm {\cPM g} _{\LLgl (V)} \les \norm g _{\LL (V)} \max _i \norm{\Phi _i} _{\LLgl (V)} \les \norm g _{\LL (V)}.
\end{align}
\eseq

Here we used Lemma \ref{lem: m-generic} to obtain 
\begin{align*}
    \triple{\Phi _i} _{\cM (V)} = \cs ^{-\f32} \triple{\mu ^{1/2} (\vc) p _i (\vc)} _{\cM} = \cs ^{-\f32} \cs ^{\f\g2 + 3} \triple{\mu ^{1/2} p _i} _\mu \les \cs ^{\f{\g + 3}2}.
\end{align*}

When $g$ is macroscopic, using \eqref{eqn: triple-macro}, we prove 
\begin{align*}
 I_1 & \leq C \cs^{-3}  \big( \| f \|_{L^2_{\gamma + \nu}(V)}
\triple{  \ang \vc^{ \f{k \ell}{2} } g }_{\cM}
+ \triple{f}_{ \cM} \| \ang \vc^{\f{k \ell}{2} } g \|_{L^2_{\gamma + \nu}(V)}
\big)
\triple{  \ang \vc^{ \f{k \ell}{2} } h }_{\cM} \\
& \les_k \cs^{-3} \big( \| f \|_{L^2_{\gamma + \nu}(V)}
\cs^{ \f{\gamma +3}{2} } \| g \|_{L^2(V)}
+ \triple{f}_{ \cM} \|  g \|_{L^2(V) } 
\big)
\triple{  \ang \vc^{ \f{k \ell}{2} } h }_{\cM} 
 \\
I_2 &\leq C_{k} \cs^{ \f{\gamma - 3}{2} } 
 \| f \|_{L^2_{\gamma + \nu}(V)} \| \ang \vc^{\f{k \ell}{2} } g \|_{L^2_{\gamma }}
\triple{  \ang \vc^{ \f{k \ell}{2} } h }_{\cM} 
\les_k C_{k} \cs^{ \f{\gamma - 3}{2} } 
 \| f \|_{L^2_{\gamma + \nu}(V)} \|  g \|_{L^2 }
\triple{  \ang \vc^{ \f{k \ell}{2} } h }_{\cM} .
\end{align*}

Applying the $\cM$-norm \eqref{convert:Triple-L2} to $f$, the
embedding \eqref{eq:linf_Y} to $g$, we prove 
\beq\label{eq:non_micro:L2_est4}
\bal
I_1 + I_2
& \les 
 \cs^{-3} \big( \| f \|_{L^2_{\gamma + \nu}(V)}
\cs^{ \f{\gamma +3}{2} } \| g \|_{L^2(V)}
+ \triple{f}_{ \cM} \|  g \|_{L^2(V) } 
\big)
 \triple{  \ang \vc^{ \f{k \ell}{2} } h }_{\cM}  \\
 & \les 
 \cs^{-3} \ang X^{ -\f{\eta_2+3}{2} } \triple{f}_{ \cM} \| g \|_{\cE_{\eta_2}^{\kko}}
 \triple{  \ang \vc^{ \f{k \ell}{2} } h }_{\cM} 
\eal 
\eeq
Integrating the above estimate over $\ang X^{\eta} \dX$ and following 
\eqref{eq:non_micro:L2_est3} with $f$ and $g$ interchanged,, we prove \eqref{eq:non_Q:micro_L2:mM}. 

\paragraph{Proof of \eqref{eq:non_Q:micro_L2:MM} $g= \cPM g, f = \cPM f$}

Using \eqref{eq:non_micro:L2_est4} and \eqref{eqn: triple-macro} for $f$,
and then 
\eqref{eq:linf_Y} with $\eta_1 = \etau$,  we obtain 
\[
 I_1 + I_2 
 \les_k 
 \cs^{-3 + \f{\gamma + 3}{2}}  \| f \|_{L^2(V)} \|  g \|_{L^2(V) }  \triple{  \ang \vc^{ \f{k \ell}{2} } h }_{\cM}  
 \les_k  \cs^{ \f{\gamma - 3}{2}}  \ang X^{ - \f{\etau+3}{2} } \| f \|_{\cE_{\etau }^{3}} \|  g \|_{L^2(V) }  \triple{  \ang \vc^{ \f{k \ell}{2} } h }_{\cM}   .
\]
Using $\cs ^{-3+\f{\g + 3}2} \les \cs ^{-\f{3 - \g}2} \le \ang X ^\f{(3 - \g) (r - 1)}2$ by \eqref{eq:dec_S} and \eqref{eq:eta_constraint:b}, we obtain
\begin{align*}
    (3 - \g) (r - 1) = 6 (r - 1) - (3 + \g) (r - 1) = (\etab + 3) - (1 + \om) r \le (\etab + 3) - 2 (\etab - \etau) 
    = \etau + 3 + (\etau - \etab).
\end{align*}
For $\eta \in \{ \etau, \etab\}$, combining the above estimates and using Cauchy-Schwarz inequality, we prove
\begin{align*}
\int \ang X^{\eta} (I_1 + I_2) \dX
    \le_k   \| f \| _{\cEu ^{3}} \int \ang X^{\eta + \f{\etau-\etab}2} \triple{  h} _{\cM (V)}\norm{ g}_{L^2} \dX 
    \le_k \| f \| _{\cEu ^{3}} \| g \| _{\cEu ^0} \| h \| _{\cELe ^k}.
\end{align*}

We complete the proof.
\end{proof}

\begin{lemma}\label{lem:PM_trans_dM}
Suppose that $\tFm = \cPm \tFm$. For any $\ell \geq 0, \eta \in \R$,  
and any $\sigma_0>0$, we have the following estimates:
\begin{align*}
  & \iint \ang X ^\eta \ang{\vc}^\ell \cPM \bkt{(V \cdot \na _X - \dcm - \tdcm) \tFm} \cdot \tFm \dV \dX \nn
\\
 & \quad \quad \, \leq 
   \one_{\ell > 0}  C_\ell  \| D_X^1 \tFm \|_{ \cYLe} \| \tFm \|_{\cYe} 
   \leq \one_{\ell > 0} 
  \vpran{\frac{   C_{\ell, \eta} \es}{\sigma_0 \bCg} \|\tFm \|_{\cYe}^2 + \frac{\sigma_0 \bCg}{\es} \| \tFm \|^2_{\cYLe} + \frac{\sigma_0 \bCg}{\es} \| D^1_X\tFm \|^2_{\cYLe}}. 
\end{align*}
\end{lemma}

\begin{proof}
For $\ell =0$, the integral vanishes due to  orthogonality $\cPM \cPm = 0$. 
For $\ell > 0$, the estimate is similar to Lemma~\ref{lem:trans-pmFM}. More specifically,
\begin{align*}%
  \iint \ang X ^\eta  \ang{\vc}^\ell \cPM \bkt{V \cdot \na _X  \tFm}\cdot \tFm \dV \dX
&=  \iint \ang X ^\eta  \cPM (\ang{\vc}^\ell \tFm) \bkt{V \cdot \na _X  \tFm} \dV \dX  \nn 
\\
& \hspace{-3cm}
 = \int \ang X ^\eta \Big(\int{\underbrace{p_i(\vc)\cMM^{1/2}(V)V}_{\sim \cs^{-3/2+1}}} \cdot \na _X \tFm \dV\Big) 
 \Big(\int {\underbrace{\ang{\wc}^\ell \tFm(W) p_i(\wc)\cMM^{1/2}(W)}_{\sim \one_{\ell >0} \cs^{-3/2}}}  \dW\Big) \dX 
\nn \\
& \hspace{-3cm}
 \lesssim_\ell 
  \int \ang X ^\eta  \cs  \|\na_X \tFm\|_{L^2(V)}\| \tFm\|_{L^2(V)}\dX
\\
& \hspace{-3cm}
 \les_\ell \| D_X^1 \tFm \|_{ \cYLe} \| \tFm \|_{\cYe} 
  \les \frac{ C_{\ell, \eta} \es}{\sigma_0 \bCg} \|\tFm \|_{\cYe}^2 + \frac{\sigma_0 \bCg}{\es} \| D^1_X \tFm \|^2_{\cYLe},
\end{align*}
where the second last inequality has a similar form to the estimate for $I_2$ in the proof of Lemma~\ref{lem:trans-pmFM} with $\na_X \tFM$ there replaced by $\na_X \tFm$ here. Hence the details of the intermediate steps are omitted.  

The pointwise bound in \eqref{eqn: Dab-dcm-bound} in Lemma \ref{lem: commu-derivative-projection} 
and $ \ang X^{-r+1} \les \cs$ in \eqref{eq:dec_S} shows 
\begin{align} \label{bound:dM-tdM}
  |\dcm| + |\tdcm| \les \cs \ang X ^{-1} \ang \vc ^3.
\end{align} 
Therefore, %
\begin{align} 
 \iint \ang X ^\eta \ang{\vc}^\ell \cPM \bkt{( \dcm + \tdcm) \tFm} \cdot \tFm \dV \dX 
& =  \iint \ang X ^\eta \bkt{( \dcm + \tdcm) \tFm} \cdot \cPM (\ang{\vc}^\ell\tFm) \dV \dX  \nn
\\
& \hspace{-3cm}    
  = \iint \ang X ^{\eta-1}\cs \ang{\vc}^{3} \tFm {\underbrace{p_i(\vc)\cMM^{1/2}(V)}_{\sim \cs^{-3/2}}} \cdot \int {\underbrace{\ang{\wc}^\ell p_i(\wc)\cMM^{1/2}(W)}_{\sim \cs^{-3/2}}} \tFm \dW \dV \dX \nn
\\
& \hspace{-3cm}
  \leq  
    \iint \cs \ang X ^{\eta-1} \| \tFm\|^2_{L^2(V)}dX
  \leq
    \iint \cs^{\frac{\gamma+3}{2}} \|\tFm\|^2_{L^2(V)}dX
    \label{est:tFm-interm}
\\
 & \hspace{-3cm}
  \les_\ell \| \tFm \|_{\cYLe} \| \tFm \|_{\cYe}
  \les  \frac{ C_{\ell, \eta} \es}{\sigma_0 \bCg} \|\tFm \|_{\cYe}^2 + \frac{\sigma_0 \bCg}{\es} \| \tFm \|^2_{\cYLe},
  \label{est:F-m-m-weighted}
\end{align}
where~\eqref{est:tFm-interm} follows from~\eqref{eq:interp_X1}. 
\end{proof}

\begin{lemma}\label{lem: comm_PM-Pm} Let $\ell \ge 0$ and $\eta \leq \etab$. We have 
\begin{align}
 \iint \ang X ^\eta \cPm \bkt{\pth{2\dcm + \tdcm} \tFM} \cdot \tFm \dV \dX 
 &\les  \| \tFM \|_{\cYe} \| \tFm \|_{\cYLe} \leq \frac{ C_\eta \es}{\sigma_0 \bCg} \|\tFM\|_{\cYe}^2 + \frac{\sigma_0 \bCg}{\es}\|\tFm\|^2_{\cYLe}, 
 \label{est: F-M-m-unweight}
\\
  \iint \ang X ^\eta \ang{\vc}^\ell \cPm \bkt{\pth{2\dcm + \tdcm} \tFM} \cdot \tFm \dV \dX 
 &\les  \| \tFM \|_{\cYe} \| \tFm \|_{\cYLe}
 \le \frac{C_{\eta, \ell} \es}{\sigma_0 \bCg} \|\tFM\|_{\cYe}^2 + \frac{\sigma_0 \bCg}{\es}\|\tFm\|^2_{\cYLe}. \label{est: F-M-m-weight}
\end{align}
\end{lemma}

\begin{proof}
The proof is similar to Lemma~\ref{lem:PM_trans_dM}. 
Below, the implicit constants $C_\eta, C_{\eta,\ell}$ can change from line by line.  We  first prove (\ref{est: F-M-m-unweight}). As $\tFm$ is purely micro, we have 
\begin{align*}
 \text{LHS} = \iint \ang X ^\eta \pth{2\dcm + \tdcm} \tFM \cdot \tFm \dV \dX.
\end{align*}
Once again, by the pointwise bounds in~\eqref{bound:dM-tdM} and~\eqref{eq:interp_X1}, we have
\begin{align*}
    \text{LHS} & \leq C_{\eta} \iint \ang X ^\eta \cs \ang X ^{-1} \ang \vc ^3 |\tFM| \cdot | \tFm | \dV \dX 
\\
&\leq 
  \frac{ C_\eta \es}{\sigma_0 \bCg} \iint \ang{X}^{\eta} \ang \vc ^6  |\tFM| ^2 \dV \dX + \frac{\sigma_0 \bCg}{\es} \iint \ang{X}^{\eta}   \cs ^2 \ang X ^{-2} |\tFm|^2 \dV \dX 
\\  
&\leq  
  \frac{ C_\eta \es}{\sigma_0 \bCg} \iint  \ang{X}^{\eta} |\tFM| ^2 \dV \dX + \frac{\sigma_0 \bCg}{\es} \iint \ang{X}^{\eta} \cs ^{\g + 3}| \tFm |^2 \dV \dX 
\\
&\leq 
  \frac{ C_\eta \es}{\sigma_0 \bCg} \|\tFM \|_{\cYe}^2 + \frac{\sigma_0 \bCg}{\es} \| \tFm \|^2_{\cYLe}, 
\end{align*}
To prove (\ref{est: F-M-m-weight}). We write 
 \begin{align*}
     \iint \ang X ^\eta \ang{\vc}^\ell \cPm \bkt{\pth{2\dcm + \tdcm} \tFM} \cdot \tFm \dV \dX =  &\iint \ang X ^\eta \ang{\vc}^\ell \pth{2\dcm + \tdcm} \tFM \cdot \tFm \dV \dX \\
    & +  \iint \ang X ^\eta \ang{\vc}^\ell \cPM \bkt{\pth{2\dcm + \tdcm} \tFM} \cdot \tFm \dV \dX \\
   =:  &I_1 + I_2.
 \end{align*}
For $I_1$ we follow the steps of proving \eqref{est: F-M-m-unweight} with $\ang{\vc}^3$ replaced by $\ang{\vc}^{3+\ell}$ and obtain 
\begin{align*}
 |I_1| \les_\ell \| \tFM \|_{\cYe} \| \tFm \|_{\cYLe}
 \leq  \frac{ C_{\eta, \ell} \es}{\sigma_0 \bCg} \|\tFM \|_{\cYe}^2 + \frac{\sigma_0 \bCg}{\es} \| \tFm \|^2_{\cYLe} \, .
\end{align*}
For $I_2$ we follow the estimates in \eqref{est:F-m-m-weighted} and obtain 
\begin{equation*}
 |I_2| \les_\ell \| \tFM \|_{\cYe} \| \tFm \|_{\cYLe}
 \les  \frac{ C_{\eta, \ell} \es}{\sigma_0 \bCg} \|\tFM \|_{\cYe}^2 + \frac{\sigma_0 \bCg}{\es} \| \tFm \|^2_{\cYLe} \, . \qedhere
\end{equation*}
\end{proof}

With the above Lemmas, we generalize Proposition \ref{prop:EE_cross} to the $\vc$-weighted estimates.  

\begin{proposition}\label{prop:EE_cross}
Let $\kp = \f{5}{3}$, $\cbI _1, \cI _2$ be the moments defined in \eqref{def: cI1-cI2}, 
$\cXe^k$, $\cEe^k$ be the norms defined in 
\eqref{def: cXek} and \eqref{def: cEel}, respectively. 
Let $\tw = (\tu, \tp, \tb)$ and $\tFM = \cFM(\tw)$ be the macro-perturbation associated with $\tw$. For any $ \g \in [0,2]$, 
$\eta \leq \etab$, and even non-negative integer $k \geq 2$, we have 
\bseq\label{eq:est_cross}
\begin{align}
    \B| 
    \kp \B\la (\tu, \tp, \tb), (- \cI_1, -\cI_2,  \cI_2) (\tFm)  \B\ra_{\cX _\eta^k}   
    - \B\la \cPm [V \cdot \na _X \tFM], \tFm \B \ra_{ \cEel^k} 
    \B| &\les_{k, \eta} \|\tw \|_{\cX _\eta ^k} \| \tFm \|_{\cELe^k}, \label{eq:est_cross:a} \\
    \B| \B\la \cPm [(2 \dcm + \tdcm) \tFM], \tFm \B \ra_{ \cEel^k} 
    \B| &\les_{k, \eta} \|\tw \|_{\cX _\eta ^k} \| \tFm \|_{\cELe^k}. 
    \label{eq:est_cross:aa}
\end{align}
Moreover, we have 
\begin{align}
   \B|  \B\la  \tw, \, (  - \cI_1 , - \cI_2, \cI_2 )(\tFm)  \B\ra_{\cX _\eta^k} 
  \B|  &  \les_k   \| \tFm \|_{\cELe^{ k+1 } }   \| \tw \|_{\cX_\eta ^k },  \label{eq:est_cross:b}   \\
\B| 
 \B\la \cPm [(V \cdot \na _X + 2 \dcm + \tdcm) \tFM], \tFm \B\ra_{ \cEel^k} \B| 
    & \les_k
      \| \tFm \|_{\cELe^k}  \| \tw \|_{\cX _{\eta} ^{k+1}} . \label{eq:est_cross:c}
\end{align}
\eseq
\end{proposition}

\begin{proof}
By definition of $\cEel^k$ norm \eqref{def: cEel}, we have 
\[
\la f , g \ra_{\cEel^k} - \la f , g \ra_{\cEe^k} 
= \la   \varpi_{k, \ell} ( \ups_{k \ell} \ang \vc^{k \ell} + 1 )  f , g \ra_{\cYe}
- \la   \varpi_{k, 0} ( \ups_{ 0}  + 1 )  f , g \ra_{\cYe}
\]
Since $k \geq 2$,  using Lemma \ref{lem:trans-pmFM} and Lemma \ref{lem: comm_PM-Pm}, we bound the difference 
between the $\cEe^k$ inner product in \eqref{eq:est_cross} and 
$\cEel^k$ inner product in \eqref{eq:unwg_est_cross} by $\| \tFm \|_{\cELe^1} \| \tFM \|_{\cEe^1}$,
which is further bounded by $\| \tFm \|_{\cELe^1} \| \tw \|_{\cXe^1}$ by Lemma \ref{lem:macro_UPB}. 
Using triangle inequality and Proposition \ref{prop:unwg_EE_cross}, we prove 
Proposition \ref{prop:EE_cross}.
\end{proof}

\subsection{\texorpdfstring{$H^k$}{H k} estimates for \texorpdfstring{$\Fexp$}{F exp}}

In this section we provide weighted $L^2 $ estimates for $D^\alpha(\tFm)$, where $ \tFm$ solves \eqref{eqn: micro-part}.
Like in the previous section, each term will be estimated in a separate lemma: 

\begin{equation*}{\begin{aligned}
    {\underbrace{D^{k} \left(\pa_s + \cT -\f32 \bcv \right) \tFm}_{\textrm{Corollary}\; \ref{cor: scaling-field-coersive}}} & + {\underbrace{D^{k} \cPm \bkt{(V \cdot \na _X + 2\dcm + \tdcm) \tFM} }_{{
    \textrm{Proposition} \; \ref{prop:EE_cross} } } }
    - {\underbrace{D^{k} \cPM \bkt{(V \cdot \na _X - \dcm - \tdcm) \tFm}}_{{\textrm{Lemma}\; \ref{lem:Dk_PM_trans_dM}}}}
\\
  & \hspace{-2cm} = \f1\es {\underbrace{ D^{k} \cLM \tFm}_{\textrm{Lemma}\; \ref{lem:L_m_Dalphabeta}}} + \f1\es {\underbrace{D^{k} \cPm (\cM^{-1/2} \cK _1 (\Falg))}_{\textrm{Corollary}\; \ref{cor:DaA1}}}
  + {\underbrace{\f1\es D^{k} \cN(\tFexp,\tFexp)}_{{\textrm{Lemma}\; \ref{lem:commut-weight-derivII}}}}
- {\underbrace{D^k \cPm(\cMM^{-1/2}\RM)}_{\textrm{Lemma}\; \ref{lem:err-alpha}}}. 
\end{aligned}}
\end{equation*}

\begin{lemma}\label{lem:Dk_PM_trans_dM}
Let $g = \cPm g$.  For any $ k \geq 0, \eta \in \R$, 
and $|\al| +| \b| = k$,  we have the following estimates:
\begin{align}\label{eq:Dk_PM_tran}
  & %
  \B| \iint \ang X ^\eta D^{k} \cPM \bkt{(V \cdot \na _X - \dcm - \tdcm) g} \cdot D^{k} g \dV \dX \B|
\leq \es^{\sLam} ( C_{k } \| g \|_{\cEe^k}^2 + C \es^{-1} \| g \|_{\cELe^k}^2 ) \, .
\end{align}
In particular, we have 
\beq\label{eq:cEel_PM_tran}
 \B| \ang*{ \cPM \bkt{(V \cdot \na _X - \dcm - \tdcm) g} , g }_{\cEel^k} \B| 
 \leq \es^{\sLam} ( C_{k } \| g \|_{\cEe^k}^2 + C \es^{-1} \| g \|_{\cELe^k}^2 ) \, .
\eeq

\end{lemma}

\begin{proof}

Denote 
\[
 H = ( V \cdot \na_X - \dcm - \tdcm ) g. 
\]

Using Item (3) in Lemma \ref{lem: commu-derivative-projection}, we get 
\[
D^{\al, \b}\cPM  H = \cPM D^{\al, \b} H + \cR_{\al, \b}, \quad  \| \cR_{\al, \b}(s, X, \cdot ) \|_{L^2(V)} \les \| \ang \vc^{-3} D^{\leq k-1} H \|_{L^2(V)} .
\]

We decompose the integral as 
\[
\mw{LHS}_{\eqref{eq:Dk_PM_tran} }
\leq  \B| \int \ang X^{\eta} \cPM D^{\al, \b} H \cdot D^{\al, \b} g \dV \dX \B|
+ \B| \int \ang X^{\eta}  \cR_{\al, \b} \cdot D^{\al, \b} g \dV \dX \B| \teq I_1 + I_2.
\]

Using \eqref{eqn: Dab-dcm-bound} and $|V|  \les \cs \ang \vc, \ang X^{-r + 1} \les \cs$, we get 
\[
\bal
 \| \cR_{\al, \b}(s, X, \cdot ) \|_{L^2(V)} 
 & \les   \cs \| \ang \vc \cdot \ang \vc^{-3} \na_X D^{\leq k-1} g \|_{L^2(V)}
 +  \| (\ang X^{-1} \cs \ang \vc^3 + \ang X^{-r} \ang \vc^3 ) \ang \vc^{-3}  D^{\leq k-1} g \|_{L^2(V)} \\
& \les ( \cs \ang X^{-1}  + \ang X^{-r} ) \| D^{\leq k} g \|_{L^2(V)}
\les \cs \ang X^{-1} \| D^{\leq k} g \|_{L^2(V)}.
\eal
\]

Thus, using Cauchy-Schwarz, we bound 
\[
\bal
 I_2 & \leq | \int \ang X^{\eta} \|  \cR_{\al, b} \|_{L^2(V)}  \| D^{\al, \b} g \|_{L^2(V)}  \dX |  \les \int \ang X^{\eta} \cs \ang X^{-1}  \| D^{\leq k }g \|_{L^2(V)}^2  \dX \, .
\eal 
\]

For $I_1$, since $\cPM$ is a $V$-projection, we have $\cPM(a(X) f ) = a(X) \cPM f$. Applying integration by parts, we get 
\[
I_1 = \B| \int  | D^{\leq k-1 } H |  \cdot | D ( \ang X^{\eta} \cPM D^{\al, \b} g ) | \dX \dV    \B|
\]

Using \eqref{eqn: Dab-dcm-bound}, $|V| \les \cs \ang \vc$, 
and Lemma \ref{lem:basis},  we get 
\[
\bal
| D^{\leq k-1 } H | & \les  \cs \ang \vc^3 \ang X^{-1} | D^{\leq k} g |, \\
 | D ( \ang X^{\eta} \cPM D^{\al, \b} g ) |
 & \les  |\ang X^{\eta} \cPM D^{\al, \b} g|
 + |\ang X^{\eta} D (\cPM  D^{\al, \b} g )|
 \les \ang X^{\eta} | D^{\leq 1} (\cPM D^{\al, \b} g) |.
\eal
\]

Since $\cPM g = 0$, using Item (3) in Lemma \ref{lem: commu-derivative-projection}, we obtain 
\[
\bal
\| \ang \vc^{3} D^{\leq 1} \cPM D^{\al, \b} g \|_{L^2(V)}
& \les \| \ang \vc^3 \cPM D^{\leq 1} D^{\al, \b} g \|_{L^2(V)}
+ \| D^{\al, \b} g \|_{L^2(V)} \\
& \les \| \ang \vc^3 D^{\leq 1} D^{\al, \b}  \cPM  g \|_{L^2(V)}
+ \| D^{\leq |\al | + |\b|} g \|_{L^2(V)}
+ \| D^{\al, \b} g \|_{L^2(V)}
\les \| D^{\leq k} g \|_{L^2(V)}.
 \\
\eal
\]

Combining the above bounds , we prove 
\[
I_1 \les \int \ang X^{\eta} \cs \ang X^{-1} \| D^{\leq k} g \|_{L^2(V)}
\| \ang \vc^{3} D^{\leq 1} \cPM D^{\al, \b} g \|_{L^2(V)} \dX
\les  
\int \ang X^{\eta}  \cs \ang X^{-1} \| D^{\leq k} g \|_{L^2(V)}^2 \dX
\]

Using \eqref{eq:interp_V:a} with $\ups_k $ small,   we prove 
\[
\bal
I_1 + I_2%
& \les \int \ang X^{\eta} \cs \ang X^{-1} |D^{\leq k } g |^2 \dV \dX 
 \les \es^{\sLam} \int \ang X^{\eta} \B(  \es^{-1}\ups_k \cs^{\gamma + 3} \ang \vc^{\gamma+\nu} + C_k  \B) |D^{\leq k } g |^2 \dV \dX \\
& \les \es^{\sLam} ( C_{k} \| g \|_{\cEe^k}^2 +  \frac{\ups_k}{\es} \| g \|_{\cELe^k}^2 ).
\eal
\]
We prove \eqref{eq:Dk_PM_tran}.

Recall the $\cEel^k$ norm from \eqref{def: cEel}. Applying Lemma 
\ref{lem:PM_trans_dM} with $\sigma_0 = \es^{\sLam}$, (a) $\ell = 0 $ and (b) $\ell \rsa k \ell$, 
and summing \eqref{eq:Dk_PM_tran} over $\al, \b$ with $|\al| + |\b| = k$,  after choosing $\ups_k$ such that $\ups_k \cdot \sum \frac{k!}{\alpha!} \le 1$ we prove 
\[
 \B| \ang*{ \cPM \bkt{(V \cdot \na _X - \dcm - \tdcm) g} , g }_{\cEel^k} \B| 
 \leq %
  C_{k } ( \es^{\sLam} + \es^{1-\sLam} ) \| g \|_{\cEe^k}^2 + C \es^{\sLam-1} \| g \|_{\cELe^k}^2 ) \, .
\]
Since $\sLam \leq \f12$ by \eqref{def:sLam}, we prove \eqref{eq:cEel_PM_tran}. 
\end{proof}

Recall  the operator $\Lmic$ from \eqref{def: Lmic}
\[
    \Lmic \tFm := \f1\es \cLM \tFm - \pth{\cT - \f32 \bcv} \tFm + \cPM \bkt{(V \cdot \na _X - \dcm - \tdcm) \tFm}. 
\]

First, combining Corollary \ref{cor: scaling-field-coersive} with $g = \tFm$ 
and $\ups = 1$, Lemma \ref{lem:L_m_Dalphabeta}, 
and Lemma \ref{lem:Dk_PM_trans_dM}, we prove the following estimates.

\begin{theorem}\label{thm:Lmic_summary}
For every $k \ge 0$, $\eta \le 0$, and $\ell \geq 0 $, 
there exists constant $ C _{k, \ell, \eta}$ such that 
\[
\begin{aligned} 
  & \frac{1}{2} \dds \norm{\tFm}^2_{\cEel^k} 
  + \frac{1}{2} \bcx(\etab-\eta) \|\tFm\|^2_{\cEel^k}
  - C_{k, \ell, \eta} \es^{\sLam} \; \|\tFm \|^2_{\cEel^k}
+  \f{\bCg- C \es^{\sLam}}{8 \es} \| \tFm \|_{\cELel^k}^2   \\
& \qquad \leq \la (\pa_s - \Lmic) \tFm , \tFm \ra_{\cEel^k } \, .
\end{aligned} 
\]
\end{theorem}

Below, we estimate the nonlinear terms $\cN(\Fexp, \Fexp)$, the $\Falg$ coupling term,
and the error term. Recall 
$$
D^\alpha g := \varphi_1^{|\alpha|}(X)\partial_{X}^\alpha g, \qquad D^{\alpha,\beta} g := \varphi_1^{|\alpha|}(X) \cs^{|\beta|}\partial_{X}^\alpha\partial_{V}^\beta g . 
$$

\begin{lemma} \label{lem:commut-weight-derivII}
Recall $\kko = 20$ from \eqref{def:kk} and the constraint \eqref{eq:eta_constraint:b}
\beq\label{eq:eta_constraint_recall}
   \etab - \etau  \leq  \f{(1 + \om) r}{2} . %
\eeq 

Consider  $k \geq \kko$ and $\ell \geq 2(\gamma + \nu)$.  For $\eta, \eta _1, \eta _2 \in [\etau, \etab]$ satisfying $\eta _1 + \eta _2 = \etab + \eta$, %
we have
\begin{align}\label{eq:non_Q:micro}
| \la \cN(f, g) , h \ra_{\cEel^k} | 
& \leq
\bCN \left(\|  f \|_{\cE_{\eta_1, \ell}^\kko} \|g \|_{\cE _{\Lam, \eta_2, \ell }^k} + \|  g \|_{\cE_{\eta_1, \ell}^\kko} \|f \|_{\cE _{\Lam, \eta_2, \ell}^k}\right)\|h \|_{\cELel^k}  
\\
& \qquad +  C_k \vpran{\norm{f}_{\cE_{\eta_1, \ell}^{k-4}} \|g\|_{\cE_{\Lam, \eta_2, \ell }^{k-1}}
+ \norm{g}_{\cE_{\eta_1, \ell}^{k-4}} \|f\|_{\cE_{\Lam, \eta_2, \ell }^{k-1}}} \|h\|_{\cELel^k} \, , \notag 
\end{align}
for some absolute constant $\bCN =\bCN(\ell)$ independent of $k$. 

If $g = \cPM g$ then 
\begin{align} \label{eq:non_Q:macro:mM}
| \la \cN(f, g) , h \ra_{\cEel^k} | 
     \leq C_k   \norm{f}_{ \cE_{ \Lam,  \eta, \ell}^k}  \| g \|_{\cE_{ \etab}^{k}} \| h\|_{\cELel^k}.
\end{align}

If $ f = \cPM f$ then  
\begin{align}\label{eq:non_Q:macro:Mm}
| \la \cN(f, g) , h \ra_{\cEel^k} |
     \les_k   \norm{f}_{\cE_{\etab}^k}    \|g\|_{\cE_{\Lam, \eta, \ell}^{k}}   \|h\|_{\cELel^k}. 
\end{align}

If both $f = \cPM f$ and $g = \cPM g$, then for $k \ge \kko$ we have
\begin{align}\label{eq:non_Q:macro:MM2}
| \la \cN(f, g) , h \ra_{\cEel^k} |
    \les_k  \left( 
        \| f \| _{\cEu ^{k-4}} \| g \| _{\cEu ^k}
        + \| f \| _{\cEu ^k} \| g \| _{\cEu ^{k-4}} 
    \right)
    \| h \| _{\cELel ^k} 
\end{align}

Note that we assign the power $\eta_1$ to the 
$\cE_{\eta}$-norm and $\eta_2$ to $\cE_{\Lam, \eta}$-norm in \eqref{eq:non_Q:micro}.

\end{lemma}

\begin{proof}

Denote 
\beq\label{def:Nexp_Ik}
 \cI_{\cN, k}(f, g, h) \teq \sum_{|\al|+|\b|=k} \frac{k!}{\al!} \int \ang{X}^\eta    \ang{ D^{\al, \b}  \cN (f, g), D^{\al, \b} h}_{L^2(V)}\dX .
\eeq

Using the definition of $\cEel^k$ norm in \eqref{def: cEel}, the $\cI_{\cN,0 }$ in \eqref{def:Nexp_I0} and $\cI_{\cN, k}$ in \eqref{def:Nexp_Ik}, we obtain 
\beq\label{eq:Nexp_inner}
  \la \cN(f, g), h \ra_{ \cEel^k} = \cI_{\cN, k}(f, g, h) 
  +  \varpi_{k, \ell}  \ups_{ k \ell}  \cI_{\cN, 0, k \ell}( f, g, h)
  + \varpi_{k, \ell}  \cI_{ \cN,0, 0}(f, g, h) \, . 
\eeq 
We have estimated $\cI_{\cN, 0, \cdot}$ in Lemma \ref{lem:weigh-N_exp}. Below, we 
estimate $\cI_{\cN, k}$.

For any $|\al| + |\b| = k$, we use Lemma \ref{lem: dabN}  and inequality (\ref{ineq:fexp_toporder}) and write 
\begin{align}\label{first-est}
    & \int \ang{X}^\eta \la  D^{\al, \b} \cN (f, g), D^{\al, \b} h \ra_{\LL (V)}  \dX\nn
    \\
    & \qquad \leq \bCN \Big(\int \ang{X}^\eta\cs^{-3} \triple{D^{\al, \b} h} _{\cM (V)} \left( \| D^{\al,\b} f\|_{\LLgn (V)} \triple{g}_{\cM(V)} + \|f\|_{\LLgn (V)} \triple{D^{\al,\b} g}_{\cM(V)}\right) \dX 
\nn
\\
& \qquad \qquad \qquad + \int \ang{X}^\eta\cs^{-3} \triple{D^{\al, \b} h} _{\cM (V)} \left(  \triple{D^{\al,\b} f}_{\cM(V)}     \|  g\|_{\LLgn (V)}
   +   \triple{f}_{\cM(V)}     \| D^{\al, \b} g\|_{\LLgn (V)}\right) \dX \Big) \nn 
\\
    & \qquad \quad + C_k \int \ang{X}^\eta \cs^{-3} \triple{D^{\al, \b} h } _{\cM (V)}  
    \sum_{\stackrel{k_1 + k_2 \le |\al| + |\b|}{k_1, k_2 < |\al| + |\b|}}
    \Big(\| D^{k_1} f\|_{\LLgn (V)} \triple{D^{k_2} g}_{\cM(V)} \nn
\\
& \hspace{24em}
    + \triple{D^{k_1} f}_{\cM(V)} \| D^{k_2} g\|_{\LLgn (V)}  \Big)
\dX
   \nn
\\
  & \qquad = \bCN I_2+ C _k I_1. 
\end{align}

\begin{itemize}

\item {\bf Proof of \eqref{eq:non_Q:micro} $f$ and $g$ are general}. Let us handle the top order $I_2$ first. We split
\begin{align*}
    I_2 = & \int \ang{X}^\eta\cs^{-3} \triple{D^{\al, \b} h} _{\cM (V)}  \| D^{\al,\b} f\|_{\LLgn (V)} \triple{g}_{\cM(V)} \dX \\
    &+ \int \ang{X}^\eta\cs^{-3} \triple{D^{\al, \b} h} _{\cM (V)}    \|  f\|_{\LLgn (V)} \triple{D^{\al,\b} g}_{\cM(V)}dX \nn \\
    & + \int \ang{X}^\eta\cs^{-3} \triple{D^{\al, \b} h} _{\cM (V)}  \| D^{\al,\b} g\|_{\LLgn (V)} \triple{f}_{\cM(V)} \dX \\
    &+ \int \ang{X}^\eta\cs^{-3} \triple{D^{\al, \b} h} _{\cM (V)}    \|  g\|_{\LLgn (V)} \triple{D^{\al,\b} f}_{\cM(V)}dX \nn \\
    =: & I_{2,1}+ I_{2,2} + I_{2,3}+ I_{2,4} .
\end{align*}
Using \eqref{eq:linf_Y_point}  with $\eta = \eta_1$, we estimate $I_{2,2}$ as 
\beq\label{eq:non_exp:I22:a}
\bal 
    I_{2,2}  = & \int \ang{X}^{\eta-\frac{\eta_1+3}{2}} {{\ang{X}^{\frac{\eta_1+3}{2}} \cs^{-3}}}  \triple{D^{\al, \b} h} _{\cM (V)}    \|f\|_{\LLgn (V)} \triple{D^{\al,\b} g}_{\cM(V)}dX  
\\
 \le &\, 
  C \|f\|_{\cE_{\eta_1, \ell}^{\kko}}   \int \ang{X}^{\eta-\frac{\eta_1+3}{2}} \cs^{-3} \triple{D^{\al, \b} h} _{\cM (V)}    \triple{D^{\al,\b} g}_{\cM(V)}dX  
\\
  \le &\, C \|f\|_{\cE_{\eta_1, \ell}^{\kko}}   \int \ang{X}^{\f{\eta + \eta _2}2} \underbrace{\ang{X}^{-\frac{\etab+3}{2}} \cs^{-3}}_{\les 1} \triple{D^{\al, \b} h} _{\cM (V)}    \triple{D^{\al,\b} g}_{\cM(V)}dX,  
\eal 
\eeq 
with $\ell \geq \gamma+\nu$. Summing over $\al, \b$, we have 
\begin{align}\label{eq:non_exp:I22:b}
 \sum_{|\al|+|\b|=k} \frac{k!}{\al!}
 I_{2,2}
\leq
 C \|f\|_{\cE_{\eta_1, \ell}^{\kko}} \|h \|_{\cELe^k}\|g\|_{\cE ^k_{\Lam,\eta_2}},
\end{align}
where $C$ is independent of $k$.

Since $\ell \geq \gamma + 2\nu$, using \eqref{eq:linf_Y_cM} and  $\kko \ge 10> d + 3$, we have
\begin{align}
    \triple g _\cM \les \cs ^{\f{\g + 3}2} \ang X ^{-\f{\eta _1 + 3}2} \norm g _{\cE_{\eta _1, \ell} ^\kko}.
    \label{eqn: triple-vs-kl}
\end{align}
By this observation and $\eta_1 + \eta_2 = \eta +\etab$, we have
\begin{align*}
   I_{2,1} & \les 
  \norm{g}_{\cE^{\kko}_{\eta_1, \ell}} \int \ang{X}^{\eta -\frac{\eta_1+3}{2}} \cs^{-3} \cdot \cs^{\frac{\gamma+3}{2}} \triple{D^{\al, \b} h} _{\cM (V)}  \| D^{\al,\b} f\|_{\LLgn (V)} 
\\
& \les 
  \norm{g}_{\cE^{\kko}_{\eta_1, \ell}} \int \ang{X}^{\frac{\eta+\eta_2}{2}} \triple{D^{\al, \b} h} _{\cM (V)}  \triple{D^{\al,\b} f}_{\cM(V)} \dX
\end{align*}
Here we absorbed $\cs ^{-3}$ using $\ang X$ weight similar to the $I _{2, 2}$ case.
Similar as $I_{2,2}$, if we sum over $\al, \b$, then
\begin{align*}
 \sum_{|\al|+|\b|=k} \frac{k!}{\al!}
 I_{2,1}
\leq
 C \|g\|_{\cE_{\eta_1, \ell}^{\kko}} \|h \|_{\cELe^k}\|f\|_{\cE _{\Lam,\eta_2}^k},
\end{align*}
where $C$ is independent of $k$.

Combining the estimates for $I_{2,1}$ and $I_{2,2}$, and taking into account that $I_{2,3}$ and $I_{2,4}$ are like $I_{2,1}$ and $I_{2,2}$ respectively with $f$ and $g$ switched, we have
\begin{align*}
  \sum_{|\al|+|\b|=k} \frac{k!}{\al!}  \bCN I_2 
\leq
  \bCN \left(\|  f \|_{\cE_{\eta_1, \ell}^\kko} \|g \|_{\cE _{\Lam, \eta_2}^k} + \|  g \|_{\cE_{\eta_1, \ell}^\kko} \|f \|_{\cE _{\Lam, \eta_2}^k}\right)\|h \|_{\cELe^k}.
\end{align*}
where $\bCN$ is independent of $k$.

For $I_1$, we also split as 
\begin{align*}
    I _1 &=C_k \int \ang{X}^\eta \cs^{-3} \triple{D^{\al, \b} h } _{\cM (V)}  
    \sum_{\stackrel{k_1 + k_2 \le |\al| + |\b|}{k_1, k_2 < |\al| + |\b|}}
    \| D^{k_1} f\|_{\LLgn (V)} \triple{D^{k_2} g}_{\cM(V)} \dX \\
    & \qquad + C_k\int \ang{X}^\eta \cs^{-3} \triple{D^{\al, \b} h } _{\cM (V)}  
    \sum_{\stackrel{k_1 + k_2 \le |\al| + |\b|}{k_1, k_2 < |\al| + |\b|}}
    \triple{D^{k_1} f}_{\cM(V)} \| D^{k_2} g\|_{\LLgn (V)} \dX 
    \\
    & = I _{1, 1} + I _{1, 2}.
\end{align*}
If $k_1\le \frac{k}{2}$ then $I_{1,1}$ can be estimated as $I_{2,2}$, and $I_{1,2}$ can be estimated as $I_{2,1}$; using once more the embedding inequalities \eqref{eq:linf_Y_cM} and \eqref{eq:linf_Y_point} we get 
$$I_1\le  C \B(\|  f \|_{\cE_{\eta_1, \ell}^{\frac{k}{2}+2+d}} \|g \|_{\cE _{\Lam, \eta_2}^{ k-1 }} + \|  g \|_{\cE_{\eta_1, \ell}^{\frac{k}{2}+2+d} }\|f \|_{\cE _{\Lam, \eta_2}^{ k-1 }}\B)\|h \|_{\cELe^k}.
$$

Since $ \f{k}{2} + 2 + d \leq k - 4$ for $k \geq 20, d=3$, we prove 
$$I_1\le  C \left(\|  f \|_{\cE_{\eta_1, \ell}^{k-4}} \|g \|_{\cE _{\Lam, \eta_2}^{ k-1}} + \|  g \|_{\cE_{\eta_1, \ell}^{k-4} }\|f \|_{\cE _{\Lam, \eta_2}^{ k-1}}\right)\|h \|_{\cELe^k}.
$$
Combining the above estimates, we prove 
\begin{align*}
 \cI_{\cN, k}(f, g, h) 
& \leq
\bCN \left(\|  f \|_{\cE_{\eta_1, \ell}^\kko} \|g \|_{\cE _{\Lam, \eta_2}^k} + \|  g \|_{\cE_{\eta_1, \ell}^\kko} \|f \|_{\cE _{\Lam, \eta_2}^k}\right)\|h \|_{\cELe^k}  
\\
& \qquad +  C_k \vpran{\norm{f}_{\cE_{\eta_1, \ell}^{k-4}} \|g\|_{\cE_{\Lam, \eta_2}^{k-1}}
+ \norm{g}_{\cE_{\eta_1, \ell}^{k-4}} \|f\|_{\cE_{\Lam, \eta_2}^{k-1}}} \|h\|_{\cELe^k} \, , \notag 
\end{align*}

Since $k\geq \kko \geq 20$, using Lemma \ref{lem:weigh-N_exp} with (a) $(\ell, \ell_1)$ replaced by $(0, \ell)$
and (b) $(\ell, \ell_1)$ replaced by $(\ell, \ell)$, the weights in \eqref{eq:Nexp_inner}, 
and using the norm \eqref{def: cEel}, we obtain 
\beq\label{eq:Nexp_I0:est}
\bal 
& \varpi_{k, \ell}  \ups_{ k \ell}  \cI_{\cN, 0, k \ell}( f, g, h)
  + \varpi_{k, \ell}  \cI_{ \cN,0, 0}(f, g, h)  \\ 
& \quad \leq  \varpi_{k, \ell}  \ups_{ k \ell}  ( C  \| g \|_{\cY_{\Lam, \eta_2, k \ell }} 
+ C_k  \| g \|_{\cY_{\Lam, \eta_2, 0}} ) \| f \|_{ \cE_{\eta_1 ,\ell}^{ \kko}} 
\|h \|_{\cY_{\Lam, \eta, k \ell} }  \\
& \qquad +  \varpi_{k, \ell}   
\B( C  \| g \|_{\cY_{\Lam, \eta_2, 0 }} 
+ C_k  \| g \|_{\cY_{\Lam, \eta_2, 0}} \B) \| f \|_{ \cE_{\eta_1 ,\ell}^{ \kko}} 
\|h \|_{\cY_{\Lam, \eta, 0} }  \\
& \quad  \leq  
C  \| f \|_{ \cE_{\eta_1 ,\ell}^{ \kko}} 
\| g \|_{\cE_{\Lam, \eta_2, \ell}^k} 
\| h \|_{\cE_{\Lam, \eta, \ell}^k} 
+ C_{k, \ell}  \| f \|_{ \cE_{\eta_1 ,\ell}^{ \kko}} 
\| g \|_{\cE_{\Lam, \eta_2, \ell}^{k-4}} 
\| h \|_{\cE_{\Lam, \eta, \ell}^k} 
\eal 
\eeq 
Here, we have bounded $ \| g \|_{\cY_{\Lam, \eta_2, 0}}$ using the lower order energy norm.
Combining the above two estimates into \eqref{eq:Nexp_inner}, we prove \eqref{eq:non_Q:micro}.

\item {\bf Proof of \eqref{eq:non_Q:macro:mM}  $g = \cPM(g)$}.  In this case, we show that whenever we have $L ^2$-based norm on $f$ and triple norm on $g$, we can switch the norms.

Using \eqref{eqn: triple-macro},  in $I _2$ of \eqref{first-est}, we can bound
\begin{align*}
    \| D^{\al,\b} f\|_{\LLgn (V)} \triple{g}_{\cM(V)} \le \| D^{\al,\b} f\|_{\LLgn (V)} \cs ^{\f{\g + 3}2} \| g \| _{\LL  (V)} \le \triple{D^{\al,\b} f}_{\cM} \| g \| _{\LL  (V)}. 
\end{align*}

Now for the $D ^{\al, \b} g$ in $I _2$, for $g = \cPM g$, we use 
\begin{align*}
    D ^{\al, \b} g = D ^{\al, \b} \cPM g = \cPM D ^{\al, \b} g + \cR _{\al, \b}.
\end{align*}
Using \eqref{eqn: comm-P-Dab-sigma} in Lemma \ref{lem: commu-derivative-projection}, the commutator can be bounded as
\begin{align*}
    \triple{\cR _{\al, \b}} _\cM \les \triple{D ^{< k} g} _\cM
\end{align*}
By induction we have 
\begin{align*}
    \triple{D ^{< k} g} _{\cM} \le \triple{\cPM D ^{< k} g} _\cM + \triple{D ^{< k - 1} g} _\cM \le \dots \le  \triple{\cPM D ^{< k} g} _\cM.
\end{align*}
Use \eqref{eqn: triple-macro} we have 
\begin{align}
    \triple{D ^{\al, \b} g}_\cM &\le \cs ^{\f{\g + 3}2} \left( 
        \| D ^{\al, \b} g \|_{\LL (V)}
        + \| D ^{< k} g \|_{\LL (V)}
    \right). %
    \label{sec_est_new}
\end{align}
Similarly, we have 
\begin{align*}
    \| f \| _{\LLgn (V)} \triple{D ^{\al, \b} g} _{\cM} &\le \triple f _\cM \| D ^{\al, \b} g \| _{\LL} + \triple f _\cM \| D ^{< k} g \| _{L ^2 (V)}.
\end{align*}
Using the same method, we can also exchange $L ^2$ and triple norm in $I _1$:
\begin{align*}
    \| D ^{k _1} f \| _{\LLgn (V)} \triple{D ^{k _2} g} _{\cM} \les \triple{D ^{k _1} f} _{\cM} \| D ^{\le k _2} g \| _{L ^2 (V)} \le  \triple{D ^{k _1} f} _{\cM} (\| D ^{k _2} g \| _{L ^2 (V)} + \| g \| _{L ^2 (V)}).
\end{align*}

For $\eta_1 + \eta_2 = \eta+ \etab$, going back to (\ref{first-est}) we get 
\begin{align}\label{first-est_II}
\cI_{ \cN, k }   & = \, \sum_{|\al|+|\b|=k} \frac{k!}{\al!}
    \int \ang{X}^\eta  {\la  D^{\al, \b} \cN (f, g), D^{\al, \b} h \ra_{\LL(V)}}  \dX \nn
    \\
    &  \leq  C_k \sum_{|\al|+|\b|=k} \frac{k!}{\al!} \int \ang{X}^\eta \cs^{-3} \triple{D^{\al, \b} h } _{\cM (V)}  
    \sum_{\stackrel{k_1 + k_2 \le |\al| + |\b|}{k_1, k_2 <  |\al| + |\b|}}
    \triple {D^{k_1} f} _\cM 
    \norm{D^{k_2} g} _{L ^2(V)}
    \dX
    \nn
    \\
    & \quad 
    + \bCN \sum_{|\al|+|\b|=k} \frac{k!}{\al!}  \int \ang{X}^\eta\cs^{-3} \triple{D^{\al, \b} h} _{\cM (V)} \left( \triple{D^{\al,\b} f} _{\cM} \norm{g}_{L ^2 (V)} + \triple f _\cM \norm{D^{\al, \b} g}_{\LL (V)}  
    \right) \dX \nn 
  \\
 & \le  \bCN \left(\|  f \|_{\cE_{\Lam, \eta}^\kko} \|g \|_{\cE _{\etab}^k} + \|  g \|_{\cE_{\etab}^\kko} \|f \|_{\cE _{\Lam, \eta}^k}\right)\|h \|_{\cELe^k} \nn 
+ %
C_k \vpran{\norm{f}_{\cE_{\Lam,\eta}^{k-4}} \|g\|_{\cE_{\etab}^{k-1}}
+ \norm{g}_{\cE_{\etab}^{k-4}} \|f\|_{\cE_{\Lam, \eta}^{k-1}}} \|h\|_{\cELe^k} \nn \\
& \leq C_k  \norm{f}_{\cE_{\Lam,\eta}^{k}} \|g\|_{\cE_{\etab}^{k}}  \|h\|_{\cELe^k} \, ,
\end{align} 
following the same computation as before, where we can distribute the 
$X$-weight with parameter $\eta_1 + \eta_2 = \eta + \etab$ freely in each product 
between $f$-term and $g$-term following \eqref{eq:non_exp:I22:a}, \eqref{eq:non_exp:I22:b}.

Using \eqref{eq:non_Q:micro_L2:mM}  with 
$(\eta_1, \eta_2) = (\eta, \etab)$ and (a) $(\ell, \ell_1) \rsa (0, \ell)$ and (b) $(\ell, \ell_1) \rsa (\ell, \ell)$,
for $k\geq \kka$, we get
\[
I_{\cN,0, k\ell} + I_{\cN,0, 0}
\les_{k,\ell} 
\| f \|_{ \cE_{\Lam,  \eta ,\ell}^{ \kko}} 
\| g \|_{\cE_{\etab}^{\kko} }
\| h \|_{\cY_{\Lam, \eta, k \ell} }  \les_{k,\ell} 
\| f \|_{ \cE_{\Lam,  \eta ,\ell}^{ \kko}} 
\| g \|_{\cE_{\etab}^{\kko} }
\| h \|_{\cE_{\Lam, \eta, \ell}^k } 
\] 
Combining the above estimates, and \eqref{eq:Nexp_inner}, we prove \eqref{eq:non_Q:macro:mM}.

\item {\bf Proof of \eqref{eq:non_Q:macro:Mm}:  $f = \cPM(f)$.} We obtain the same estimate 
for $\cI_{\cN, k}$ as in \eqref{first-est_II} with $f$ and $g$ switched. 
Using \eqref{eq:non_Q:micro_L2} with $\ell_1 = \ell, (\eta_1, \eta_2) = (\etab, \eta)$, and Lemma \ref{lem:macro_UPB}, we get
 \[
 \cI_{\cN, 0, k\ell} +  \cI_{\cN, 0, 0}  
 \les_{k, \ell} \| g \|_{\cY_{\Lam,\eta,  k\ell }} \| f \|_{\cE^{\kko}_{\etab, \ell}} 
 \| h \|_{\cY_{\Lam,\eta,  k\ell }}
 \les_{k, \ell}  \| f \|_{\cE^{\kko}_{\etab, \ell}}  \| g \|_{\cE_{\Lam,\eta,  \ell }^k}
  \| h \|_{\cE_{\Lam,\eta,  \ell }^k} \, .
 \]
 Combining estimate for $\cI_{\cN, k}$ similar to \eqref{first-est_II}, the above estimate,
 and \eqref{eq:Nexp_inner}, we prove \eqref{eq:non_Q:macro:Mm}.

\item {\bf Proof of \eqref{eq:non_Q:macro:MM2}: $g = \cPM(g)$ and $f = \cPM(f)$.} We now use (\ref{sec_est_new}) for the terms with $f$ in (\ref{first-est_II}):
\begin{align*}%
  & \int \ang{X}^\eta  {\la  D^{\al, \b} \cN (f, g), D^{\al, \b} h \ra_{\LL(V)}}  \dX
\\
  & \leq  C_k \int \ang{X}^\eta \cs^{-3} \cs ^{\f{\g + 3}2}\triple{D^{\al, \b} h } _{\cM (V)}  
  \sum_{ k_1 + k_2 \le |\al| + |\b|  }
  \norm{D^{k_1} f} _{L ^2(V)} \norm{D^{k_2} g} _{L ^2(V)} 
  \teq   \sum_{ k_1 + k_2 \le k  } A_{k_1, k_2}
\dX . 
\end{align*} 
For $k_1 + k_2\leq k$, we have $k_1 \leq k/2$ or $k_2 \leq k/2$. If $k_1 \leq k/2$, we have 
$ k/2 + d \leq k-4$ and \eqref{eq:linf_Y} with $\ell =0$ implies
\begin{align*}
    A_{k_1, k_2}\le    \bCN \| f \| _{\cE _{ \etau} ^{k-4}} \int \ang{X}^{\eta-\frac{\etau+3}{2}} \cs^{-3} \cs ^{\f{\g + 3}2}\triple{D^{\al, \b} h} _{\cM (V)}\norm{D^{k_2} g}_{\LL (V)} \dX. 
\end{align*}
Since
$\cs ^{-3+\f{\g + 3}2} = \cs ^{-\f{3 - \g}2} \le \ang X ^\f{(3 - \g) (r - 1)}2$ by \eqref{eq:dec_S}, where 
we use \eqref{eq:eta_constraint_recall} to obtain 
\begin{align*}
    (3 - \g) (r - 1) = 6 (r - 1) - (3 + \g) (r - 1) = (\etab + 3) - (1 + \om) r \le (\etab + 3) - 2 (\etab - \etau).
\end{align*}
we have 
\begin{align*}
   A_{k_1, k_2}
    &\le_k   \| f \| _{\cEu ^{k-4}} \int \ang X^{\f{\eta+\etau}2} \triple{D^{\al, \b} h} _{\cM (V)}\norm{D^{\al, \b} g}_{\LL (V)} \dX 
    \le_k \| f \| _{\cEu ^{k-4}} \| g \| _{\cEu ^k} \| h \| _{\cELe ^k}.
\end{align*}
\end{itemize}
The case of $k_2 \leq k/2$ is treated analogously. Summing the above estimates over $\al, \b$, 
 combining \eqref{eq:non_Q:micro_L2:MM} and \eqref{eq:Nexp_inner}, 
 and using $\| h \|_{\cY_{\Lam, \eta, k \ell}} \les_{k, \ell} 
 \| h \|_{\cE_{\Lam, \eta,  \ell}^k}$, we prove  \eqref{eq:non_Q:macro:MM2}.

\end{proof}

\begin{lemma} \label{lem:Deriv-A-1-PM}
For each $|\alpha| + |\beta| = k$ and $ N \geq 0$, we have 
    \begin{align*}
    \int |\ang{\vc}^{ N} D^{\alpha, \beta} (\cPM (\cM^{-1/2} \cK _1 (\Falg)))|^2 \dV \le & %
     \cs^{2\gamma+6} \| \ang{\vc}^{-\tilde{N}} D^{\alpha,\beta}(\Falg)\|^2_{L^2(V)} \\
     &+ C_{\alpha,\beta} \cs^{2\gamma+6}\sum_{\alpha_2+ \beta_2 < \alpha + \beta}\| \ang{\vc}^{-\tilde{N}} D^{\alpha_2,\beta_2}(\Falg)\|_{L^2(V)}%
    \end{align*}
\end{lemma}

\begin{proof}
We first write 
\begin{align*}
    \cPM (\cM^{-1/2} \cK _1 (\Falg)) = p_i(\vc)\cMM^{1/2}(V)\int \cM^{-1/2}(W) \cK _1 (\Falg)(W)p_i(\wc)\cMM^{1/2}(W)\dW .
\end{align*}
Using Lemma \ref{lem:H_deri}, $\cMM^{1/2} = \cs^{-3/2} \mu(\vc)^{1/2}$, 
and \eqref{eq: Dab_cs} in Lemma \ref{lem:basis}, we get 
\begin{align*}
& \quad \,
    |D^{\alpha,\beta} ( \cPM (\cM^{-1/2} \cK _1 (\Falg)))|
\\[3mm]
& \simeq_{\alpha,\beta} 
 {\sum_{\stackrel{\alpha_1 + \alpha_2 + \alpha_3 = \al}{\beta_1 + \beta_2 + \beta_3 = \beta}}} \; \quad {\underbrace{|D^{\alpha_1,\beta_1} (p_i(\vc)\cMM^{1/2}(V))|}_{\le \cs^{-3/2}\ang{\vc}^{2+2|\alpha_1|+ |\beta_1|}\mu^{1/2}(\vc)}}  \times
\\
& \hspace{3.8cm} \times
\int |D^{\alpha_2,\beta_2}(\cM^{-1/2} \cK _1 (\Falg))|{\underbrace{|D^{\alpha_3,\beta_3}(p_i(\wc)\cMM^{1/2}(W))|}_{\le \cs^{-3/2}\ang{\wc}^{2+2|\alpha_3|+ |\beta_3|}\mu^{1/2}(\wc)}}\dW 
\\
& \le {\sum_{\stackrel{\alpha_2 \le \al}{\beta_2 \le  \beta}}} \; \quad \cs^{-3}\mu^{1/4}(\vc) \int |D^{\alpha_2,\beta_2}(\cM^{-1/2} \cK _1 (\Falg))|\mu^{1/4}(\wc)\dW 
\\
& \le {\sum_{\stackrel{ \alpha_2 \le  \al}{ \beta_2 \le\beta}}} \; \quad \cs^{-3}\mu^{1/4}(\vc) \; \cs^{\gamma + 3 + \frac{3}{2}}\| \ang{\vc}^{-N} D^{\alpha_2,\beta_2}(\Falg)\|_{L^2(V)}.
\end{align*}
In the last inequality we have used \eqref{bound:Dk-K-1} in the proof of Lemma \ref{lem:Deriv-A-1} and the fact that 
$$
\big(\int \mu^{1/2}(\wc) \dW \big)^{\frac{1}{2}} \le \cs^{3/2}. 
$$

We conclude that 
\begin{align*}
    |D^{\alpha,\beta} ( \cPM (\cM^{-1/2} \cK _1 (\Falg)))| \le &  \; \cs^{\gamma+\f32}\mu^{1/4}(\vc)\| \ang{\vc}^{-\tilde{N}} D^{\alpha,\beta}(\Falg)\|_{L^2(V)} \\
    &+ C_{\alpha,\beta}\cs^{\gamma+\f32}\mu^{1/4}(\vc) \sum_{\alpha_2+ \beta_2 < \alpha + \beta}\| \ang{\vc}^{-\tilde{N}} D^{\alpha_2,\beta_2}(\Falg)\|_{L^2(V)},
    \end{align*}
    and 
    \begin{align*}
     \int \ang{\vc}^{2N} | D^{\alpha,\beta} (\cPM (\cMM^{-1/2} \cK _1 (\Falg))|^2 \dV \le  & %
     \cs^{2\gamma+3} \| \ang{\vc}^{-\tilde{N}} D^{\le |\alpha|+ |\beta|}(\Falg)\|^2_{L^2(V)}  \int \ang{\vc}^{2N} \mu^{1/2} (\vc)\dV\\
     =& %
     \cs^{2\gamma+6} \| \ang{\vc}^{-\tilde{N}} D^{|\alpha|+ |\beta|}(\Falg)\|^2_{L^2(V)} \\
    &+ C_{\alpha,\beta} \cs^{2\gamma+6}\sum_{\alpha_2+ \beta_2 < \alpha + \beta}\| \ang{\vc}^{-\tilde{N}} D^{\alpha_2,\beta_2}(\Falg)\|_{L^2(V)} .
    \end{align*}

\end{proof}

Recall the $\cEel$-norm from \eqref{def: cEel}. An immediate consequence of the previous two lemmas is the following inequality: 
\begin{cor}\label{cor:DaA1}
For any $ k , \ell \geq 0$ and $\eta \in [\etau,  \etab]$, we have 
\beq\label{eq:K1_alg} 
 |\la  \tFm,  \, \cPm  ( \cM^{-1/2} \cK_1 (\Falg) ) \ra_{\cEel^k} | 
 \les_{k, \ell} \| \tFm \|_{\cELel^k} \| \Falg \|_{\cALel^k}.
\eeq
\end{cor}

\begin{proof}
For any $\al, \b$ with $|\al| + |\b| = n$ and $\td N\geq 0$, using Cauchy-Schwarz inequality, 
 the $\cELel, \cALel$-norm  from  \eqref{def: cEel}, \eqref{def: cALel}, 
 and \eqref{convert:Triple-L2}, we bound 
\begin{align*}
  & \B| \int \ang X^{\eta} \ang \vc^{\td N} D^{\alpha,\beta}(\tFm) D^{\alpha,\beta} (\cPm(\cM^{-1/2} \cK _1 (\Falg))) \dV \dX   \B| 
\\
&\les_{\ell,\td  N }
 \B( \int \cs^{\gamma + 3} \ang X^{\eta} \| \ang \vc^{- \td N} D^{\alpha,\beta}(\tFm)\|_{L^2(V)}^2 \dX \B)^{1/2}
 \B(  \int \cs^{-\gamma - 3} \ang X^{\eta} \ang{\vc}^{2 \td N}| D^{\alpha,\beta} (\cPm(\cM^{-1/2} \cK _1 (\Falg))) |^2 \dV  \dX \B)^{1/2}
\\
&\les_{\ell, \td N} \B( \int \cs^{\gamma + 3} \ang X^{\eta} \| \ang \vc^{-\td N} D^{\alpha,\beta}(\tFm) \|
_{L^2(V)}^2 \dX \B)^{1/2} 
  \cdot \B( \int \cs^{-\gamma - 3} \cs^{2 \gamma+ 6}  \ang X^{\eta}  \| \ang{\vc}^{-\tilde{N}} D^{\leq n}(\Falg)\|^2_{L^2(V)}  \dX 
  \B)^{1/2}
  \,  \\ 
  & \les_{\ell, \td N} \| \tFm \|_{\cE_{\Lam, \eta, 0}^n}  
   \| \Falg \|_{\cA_{\Lam, \eta, 0}^n}   \, ,
\end{align*}
where the second inequalities follows from Lemma \ref{lem:Deriv-A-1-PM} and \eqref{bound:Dk-K-1}. 

Now, fix $k$ and $\ell$. Applying the above inequality for (a) any $\al, \b$ with $|\al| + |\b| = k$
and $\td N =0$, and (b) $\al =  \b = 0, \td N = k \ell$, we prove 
\[
 |\la  \tFm,  \, \cPm  ( \cM^{-1/2} \cK_1 (\Falg) ) \ra_{\cEel^k} | 
 \les_{k, \ell}  \| \tFm \|_{\cE_{\Lam, \eta, 0}} \| \Falg \|_{\cA_{\Lam, \eta, 0} } 
 + \| \tFm \|_{\cE_{\Lam, \eta, 0}^k} \| \Falg \|_{\cA_{\Lam, \eta, 0}^k} 
 \les_{k, \ell}  \| \tFm \|_{\cELel^k} \| \Falg \|_{\cALel^k}.
\]

\end{proof}

We consider now the macro error term $\RM = (\partial_s + \cT)\cM$. 
We have the following estimate:

\begin{lemma}\label{lem:err-alpha}
For any $|\al|+|\b|=k$, $k \geq 0, \ell \geq 0$, and 
$\eta \leq \etab$, we have 
\bseq\label{eq:err_Hk}
\begin{align}
  \B| \iint  \ang{X} ^\eta \ang \vc ^\ell D^{\al, \b} (\cPm(\cMM^{-1/2}\RM))\; \cdot D^{\alpha,\beta}(\tFm) \dX \dV \B| 
& \le  C_k  \norm{\tFm}_{\cELel^k} , \label{eq:err_Hk:a} \\ 
|\la \cPm ( \cMM^{-1/2} \RM),  \, \tFm \ra_{ \cEel^k} | & \leq C_{k, \ell,  \eta}  \norm{\tFm}_{\cELel^k} .
 \label{eq:err_Hk:b}
\end{align}
\eseq 
and 
\[
 \|  \cMM^{-1/2} \RM  \|_{\cEbl^k}  \les_{k, \ell } 1.
\]
\end{lemma}

\begin{proof}

Recall $\RM = (\pa _s + \cT) \cM$ which was defined in \eqref{def: eM}. 
By Lemma \ref{lem:ds_t}, we can write $\RM = \cM p _3 (s, X, \vc)$, where $p _3 (s, X, \vc)$ is a class $\bF ^{-r}$ polynomial of $\vc$ with degree 3 (see Definition \ref{def: polynomial} and Definition \ref{def: bF}).
Since $\cM = \cs^3 \cMM$ by \eqref{def: Maxwellian-1}, we get
\begin{align*}
    \cPm [\cMM ^{-1/2} \RM] = \cs ^3 \cPm [\cMM ^{1/2} p _3 (s, X, \vc)] = \cs ^3 \cMM ^{1/2} \td p _3 (s, X, \vc)
    = \cs^{3/2} \mu(\vc)^{1/2} \td p _3 (s, X, \vc), 
\end{align*}
where $\td p _3$ is another polynomial of degree 3, because $\cPm$ is the projection orthogonal  to the space spanned by $\{1, \vc, |\vc| ^2\} \cMM ^{1/2}$.
Using the above expression and Lemma \ref{lem:H_deri} and \eqref{eq: Dab_cs} in Lemma \ref{lem:basis}, we bound 
\begin{align*}
 |D ^{\al, \b} \cPm [\cMM ^{-1/2} \RM]| & = 
 | D^{\al, \b} ( \cs^{3/2} \mu(\vc)^{1/2} \td p _3 (s, X, \vc) ) | \\
 & \les \cs^{3/2} \mu(\vc)^{1/2} \ang \vc^{  N }  
  \ang X ^{-r}  
  \les_k \cs^3 \cMM^{1/2} \ang \vc^{  N }  
  \ang X ^{-r} .
\end{align*}
    for some $N$ depending on $\al, \b$. This yields 
        \begin{align*}         
           \iint & \ang{X}^\eta \ang \vc ^{\ell} D^{\alpha,\beta} (\cPm(\cMM^{-1/2}\RM))\;  D^{\alpha,\beta}(\tFm) \dX \dV \\
           \les_k &  \iint \cs^3 \ang{X}^{\eta-r} \ang{\vc}^{N + \ell}\cMM^{1/2}(V) \abs{D^{\alpha,\beta}(\tFm)}  \dV \dX\\
           \les_k &\left(\int \cs^{3+\gamma}\ang{X}^{\eta} \|D^{\alpha,\beta}(\tFm)\|^2_{L^2(V)}\dX\right)^{1/2}
           \Big( {\underbrace{\iint   \ang{X}^{\eta-2r}\ang{\vc}^{2\ell + 2 N }\cs^{3-\gamma} \cMM \dX \dV}_{ \teq I}}\Big)^{1/2} .
        \end{align*}
Using $\cMM = \cs^{-3} \mu(\vc)$, $r< \f32$, and $\cs \les 1$, $\eta \leq \etab = -3 + 6(r-1)$ \eqref{wg:X_power_recall}, we bound 
\[
I \les ( \int \ang X^{ \eta - 2 r} \cs^{3 - \gamma} \cs^3 \dX)^{1/2} 
\les (\int \ang X^{ \etab  - 2 r} \dX )^{1/2} \les (\int \ang X^{ 4 r  - 9} \dX )^{1/2} \les 1. 
\]
Combining the above two estimates, we prove \eqref{eq:err_Hk:a}. 

Recall the definition 
of $\cEel^k$ norm from \eqref{def: cEel}. Summing \eqref{eq:err_Hk:a} 
over $(\al, \b,  \ell) = (0,0,  0)$ and $(\al, \b, \ell)$ with $|\al| + |\b| = k$, 
and using the Lemma \ref{lem:compare_YZ}, we prove \eqref{eq:err_Hk:b}.

Since  $ \cMM^{-1/2} \RM = \cs^{3/2} \mu(\vc)^{1/2} p _3 (s, X, \vc)$ has the same structure 
as the above $ \cPm [\cMM ^{-1/2} \RM]$ and since $\etab = -3 + 6(r-1), r < \f32 $, we also bound 
\[
 \|  \cMM^{-1/2} \RM  \|_{\cEbl^k}^2 \les_{k, \ell} \int \ang X^{\etab} \cs^6 \cMM \ang \vc^{\ell+ 2N} \ang X^{-2 r} \dV \dX
\les_{k,\ell} \int \ang X^{\etab - 2 r}  \dX \les_{k, \ell} 
\int \ang X^{-3 + (4 r-6)}  \dX \les_{k, \ell } 1.
\]

\end{proof}

\section{Estimate of the algebraic part}\label{sec:lin_micro:alg}

In this section, we estimate the evolution of the $\cAel^k$ norm for the algebraic part of the solution $\Falg$. Recall the equation for $\Falg$ \eqref{eqn: split-Falg}:

\begin{align*}
 {\underbrace{\left(\pa_s + \cT- \tfrac{3}{2}\bcv\right) \Falg}_{\textrm{Lemma}\; \ref{lem:Z-tau}}} +  {\underbrace{\dc \Falg}_{\textrm{Lemma}\; \ref{lem:commLogcs-alg}}} 
= & \underbrace{\f1\es
    \cs^{-\frac{3}{2}}  \B[\cQ (\Falg, \Falg) 
    + \cQ (\cM^{1/2} \Fexp,  \Falg) 
    +  \cQ (\Falg, \cM^{1/2} \Fexp ) \B]}_{    \textrm{Lemma}\; \ref{lem:D-Qalg}} 
\\
& \quad  
  + {\underbrace{\f1\es \cB _1 \Falg}_{\textrm{Lemma} \;\ref{lem:B_Oper_Dab}}}-{\underbrace{\cM^{1/2} \dcm  \tFm}_{\textrm{Lemma}\; \ref{lem:dabdM}}} .  
\end{align*} 
The transport part was estimated in Section \ref{sec:cT}, and the linearized collision operator was studied in Section \ref{sec:est_Q}. We will estimate the remaining three items. 

\subsection{Nonlinear estimates}

Before we perform the nonlinear estimates, we state a useful lemma to split the $X$-weight.
\begin{lemma}[Split $X$-weight]\label{lem:split_wg}
Denote $\mr{f}(\vc) = f( V), V = \cs \vc + \bu$. 
Let $Z_i(\vc) = H^{\nu/2}_{a}(\vc) $ or $Z_i= L^2_a, 1\leq i\leq 3$ with some 
weight parameter $a \geq 0$. Then for any $\eta_1 $, we have 
\begin{align*}
& \int \ang X^{\eta} \cs^{\gamma + 6 - \f32}  \| \mr{f_1} \|_{Z_1(\vc)}
\| \mr{f_2} \|_{Z_2(\vc)} \| \mr{f_3} \|_{Z_3(\vc)} \dX \\
& \qquad \les \sup_X \B( \cs^{\f32} \| \mr{f_1}(X,\cdot) \|_{Z_1} \ang X^{ \f{\eta_1 + 3}{2} } \B)
 \cdot \B\|  \cs^{ \f{\gamma + 6}{2}}
 \| \mr{f_2} \|_{Z_2(\vc)}  \B\|_{L^2_{\eta + \etab-\eta_1}(X)}
\B\|  \cs^{ \f{\gamma + 6}{2}}
 \| \mr{f_3} \|_{Z_3(\vc)}  \B\|_{L^2_{\eta }(X)} \, , 
\end{align*}
with absolute constant independent of $\eta, \ell$.

\begin{proof}
Since $\cs^{-3} \les\ang X^{ 3(r-1)} \les  \ang X^{ \f{\etab + 3}{2}}$ by 
\eqref{eq:dec_S} and \eqref{def: etab}, we get
\[
 \cs^{\gamma+3} \ang X^{\eta} \ang X^{- \f{\eta_1+3}{2}}
 \les  \cs^{\gamma+6} \ang X^{\eta - \f{\eta_1 +3}{2} + \f{\etab+3}{2} }
 = \cs^{\gamma + 6} \ang X^{ \f{\eta}{2} + \f{\eta+\etab-\eta_1}{2} }. 
\]
Using Cauchy-Schwarz, we complete the proof.
\end{proof}

\end{lemma}

Recall: 
\beq\label{eq:Qalg_recall}
    \Qalg:=
    \cs^{-\frac{3}{2}}  \B[\cQ (\Falg, \Falg) 
    + \cQ (\cM^{1/2} \Fexp,  \Falg) 
    +  \cQ (\Falg, \cM^{1/2} \Fexp ) \B] \, .
\eeq

\begin{lemma}[$\cAel^k$ nonlinear estimates] \label{lem:D-Qalg}
Recall that $\kko=20$ by \eqref{def:kk}, 
$\ell_0$ from \eqref{def:ell}, 
$\lla$ from \eqref{def:lla},  
and that $\varpi_{\cA,k,\ell}$ and
$\ups_{\cA,(k+1)\ell}$ are chosen in Lemmas \ref{lem:coercB}
and \ref{lem:B_Oper_Dab}, respectively. Let $\ell = 2 \lla > \ell_0, k \geq  \kko$ and  $\eta  \in \{ \etab, \etau \}$.  
For any $\eta_1, \eta_2 \in \{ \etab, \eta\}$, we have the following estimates  
\begin{align}\label{eq:trilinear_Hk}
\la \cs^{-3/2} \cQ(F, G), H \ra_{ \cAel^k}
& \leq 
 S(F, G, H)  +
 \B( C  ( \| F \|_{\cA_{\eta_1, \ell}^\kko} \| G \|_{\cA_{\Lam,\eta + \etab - \eta_1, \ell}^k} +
 \| G \|_{\cA_{\eta_2, \ell}^\kko} \| F \|_{\cA_{\Lam, \eta + \etab-\eta_2, \ell}^k} ) \nn \\
  & \qquad + C_k  
 ( \| F \|_{\cA_{\eta_1, \ell}^{k-1} } \| G \|_{\cA_{\Lam, \eta + \etab-\eta_1 ,\ell}^{k-1} } 
 + 
  \| G \|_{\cA_{\eta_2, \ell}^{k-1} } \| F \|_{\cA_{\Lam, \eta + \etab-\eta_2 ,\ell}^{k-1} } 
  )
      \B) \| H \|_{\cALel^k}  \, ,
\end{align}
 where the remaining term satisfies the following estimates and an improved estimate when $G=H$:
 \bseq\label{eq:trilinear_Hk:spec}
\begin{align}
S(F, G, H) & \leq_{k,\ell}   \norm{F}_{ \cA_{\eta_1, \ell}^{\kko} }         
         \norm{ \ang \vc^{\nu} G}_{ \cA^k_{\Lam, \eta + \etab - \eta_1, \ell }}  
          \norm{ H}_{\cALel^{k}}  + \norm{G}_{ \cA_{\eta_2, \ell}^{\kko} }   \norm{  F}_{ \cA^k_{\Lam, \eta+\etab-\eta_2, \ell }}   \norm{  H}_{\cA^k_{\Lam, \eta,  \ell }} \, , \label{eq:trilinear_Hk:spec:a}
         \\
 S(F, G, G) & \leq 
  C \norm{ F}_{{\cAbl^{\kko}}}  \la (-\cB_1) G, G \ra_{\cAel^k} 
+ C_{k, \ell} \norm{ F }_{{\cAbl^{\kko}}} \| G \|_{\cALel^{k-1}}^2 \, 
  ,  %
   \label{eq:trilinear_Hk:spec:b} \\
 S(F, \cM^{1/2}\Gexp, H ) & \leq 
C \norm{F}_{ \cA_{\eta_1, \ell}^{\kko} }         
         \norm{ D^k (\cM^{1/2} \Gexp )}_{ \cA_{\Lam, \eta+\etab-\eta_1, \ell + 2 \nu}} 
     \norm{ H }_{\cALel^{k}} \nn  \\
    & \qquad  +  %
    C     \| \Gexp\|_{\cE_{\etab, \ell}^\kko}
       ( \| F \|_{\cALel^k} \| H \|_{\cALel^k}  +  C_{k, \ell} \| F\|_{\cALel^{k-1} }
 \| H \|_{\cALel^k} ).
  \label{eq:trilinear_Hk:spec:c}
\end{align}
\eseq

If one of $F, G, H$  is  $ \cM^{1/2} \Fexp$, for any $\ell_1 \geq 0$, we have 
\beq\label{eq:Falg_Fexp_comp}
\bal
 \| \cM^{1/2} \Fexp \|_{\cAel^k} & \leq 
 C  \| \Fexp \|_{\cE_{\eta, \ell_1}^k} + C_k \| \Fexp \|_{\cE_{\eta, \ell_1}^{k-1}}, \\
 \| \cM^{1/2} \Fexp \|_{\cALel^k} & \leq 
 C  \| \Fexp \|_{\cE_{\Lam, \eta, \ell_1}^k} + C_k \| \Fexp \|_{\cE_{\Lam, \eta, \ell_1}^{k-1}} .
 \eal
\eeq
Here, $C= C(\ell, \ell_1, \eta)$ is some constant independent of $k$. 

Moreover, we have the following nonlinear estimates 
\begin{align}\label{eq:trilinear_Hk:Qnon}
| \la   \Qalg  ,  \Falg \ra_{\cAel^k} | & \les_{k, \eta, \ell}    (   \| \tFm \|_{\cEbl^k}  +  \| \tFM \|_{\cEbl^k} 
+ \| \Falg \|_{\cAbl^k} )   \la (- \cB_1 ) \Falg,  \Falg \ra_{\cAel^k} 
 \nn 
 \\
&  \qquad +   \| \Falg \|_{\cAbl^k} \| \tFm \|_{\cELbl^k}  \| \Falg \|_{\cALel^k} \, .
\end{align}

\end{lemma}

\begin{proof}

For $k\geq 1$, by definition of the $\cAel^k$-inner product, we have
\beq\label{eq:inner_non:decomp}
\la \cs^{-3/2} \cQ(F, G), H \ra_{ \cAel^k}
= I_k(F, G , H) + \varpi_{\cA, k, \ell} I_0( F, G, H) \, ,
\eeq
where $I_k, I_0$ is defined as 
\beq\label{eq:trilinear_Ik}
\bal
 I_{ k}(F, G, H) & \teq   \sum _{|\al| + |\b| = k}  \f{k!}{\al!}    \iint   \ang{X}^\eta \ang{\vc}^\ell
    D^{\al,\b} ( \cs^{-3/2}\cQ(F, G) ) \cdot D^{\al,\b} H \dX\dV ,  \\
I_0(F, G, H) & \teq      \iint   \ang{X}^\eta ( \ang \vc^{\ell_0} + \ups_{ \cA, (k+1)\ell} \ang{\vc}^{ (k+1) \ell } )
 ( \cs^{-3/2}\cQ(F, G) ) \cdot  H \dX\dV  .
\eal 
\eeq

\textbf{Step 1: Estimate of $I_k(F, G, H)$.}
We first estimate the the weighted $H^k$ part $I_k(F, G, H)$. Applying Leibniz rule yields 
\begin{align}\label{eq:non_decomp:J}
D^{\al,\b} \left[\cs^{-\frac{3}{2}}    \cQ (  F, G)\right] 
= &\,   \cs^{-\frac{3}{2}}    \cQ ( F, D^{\al,\b}(G))
+  \cs^{-\frac{3}{2}}    \cQ (D^{\al,\b} (F), G) \nn
\\
& 
+ \sum_{\stackrel{k_1+k_2+k_3=k} {k_2, k_3 < k}
} C_{k_1, k_2, k_3} D^{k_1}(\cs^{-\frac{3}{2}} )   \cQ ( D^{k_2} F, D^{k_3}G)  \nn
\\
=&: \mathcal{J}_1+\mathcal{J}_2 + \mathcal{J}_3.
\end{align}

Using interpolation estimate in \eqref{eq:linf_Y_point}, $\ell \geq 2(\gamma + \nu), k_0$, 
$  \ang X^{ -\f{\etab + 3}{2}} \les \cs^3$ by \eqref{eq:dec_S}, and the definition 
of norms, for $N \leq k -3- 2 d$ and $k\geq \kko$, we have
\beq\label{est:supc-3L2-1}
\bal
     \cs^{3/2} \norm{ ( D^{\leq N} F)^{\circ}}_{L^2_{ \ell+\gamma + 2 \nu }(\vc)} 
     = \norm{ D^{\leq N} F}_{L^2_{ \ell+\gamma + 2 \nu }(V)} 
    & \le %
    \ang X^{- \f{ \eta +3 }{2} }  ( \norm{ D^{2 d + N} F }_{{\cY_{\eta, \ell + \gamma + 2 \nu} } }
     + \norm{ F }_{{\cY_{\eta, \ell + \gamma + 2 \nu} } }    )  \\
      & \les_N   \ang X^{- \f{ \eta +3 }{2} } \norm{F}_{{\cAel^{N + 2 d + 2}}} 
    \les_k    \ang X^{- \f{ \eta +3 }{2} }  \norm{F}_{{\cAel^{k-1}}} , \\
  \cs^{3/2}           \norm{ ( D^{\leq 2} F)^{\circ} }_{L^2_{ \ell+\gamma + 2 \nu }(\vc)}  =      \norm{ D^{\leq 2} F}_{L^2_{ \ell+\gamma + 2 \nu }(V)} 
       & \les  \min( \ang X^{- \f{ \etab +3 }{2} }, \cs^3)  \norm{F}_{{\cAbl^{\kko}}} .
\eal
\eeq

To estimate $\mathcal{J}_3$ we first recall from \eqref{eq: Dab_cs} in Lemma \ref{lem:basis} that 
$|D^{\al,\b} \cs^{-\frac{3}{2}}| \lesssim \cs^{-\frac{3}{2}} $. 
Using \eqref{eqn: tonon-est3}, we get
\begin{align}\label{eq:non_est:IJ3}
\cI(\cJ_3) & \teq  \iint  \ang{X}^\eta \ang{\vc}^\ell
     \cdot \mathcal{J}_3 \cdot  D^{\al,\b} G \dX\dV 
\\
&=  \sum_{\stackrel{k_1+k_2+k_3=k}{k_2,k_3 < k
}} C_{k_1, k_2, k_3}
\iint \ang{X}^\eta 
\ang{\vc}^\ell D^{k_1}(\cs^{-\frac{3}{2}} )   \cQ ( D^{k_2} F, D^{k_3} G) \, D^{\al, \b} H \dX \dV \nn  \\
&\leq C_k  
\sum_{\stackrel{k_1+k_2+k_3=k}{k_2,k_3 < k
}}
   \int \ang{X}^\eta 
\cs^{\gamma + 6 -\frac{3}{2}} \Big|\int \ang{\vc}^\ell  \cQ ( (D^{k_2} F)^{\circ}, (D^{k_3} G)^{\circ} ) \,\, 
( D^{\al, \b} H )^{\circ} \upd \vc \Big|  \dX  \nn
\\
&\leq 
C_k \sum_{\stackrel{k_1+k_2+k_3=k}{k_2 , k_3 < k }}
  \int \ang{X}^\eta \cs^{\gamma + 3  } \udb{ \cs^{3/2} \norm{ ( D^{k_2} F)^{\circ} } _{L^2_{\ell + \gamma} (\vc)}
   \norm{ (D^{k_3} G )^\circ} _{H ^{\frac{\nu}{2}}_{\gamma+ 2 \nu + \ell}(\vc)} 
   }_{\teq S_{k_2, k_3 }}
  \cdot 
    \norm{(D^{\al, \b} H )^\circ} _{H ^{\frac{\nu}{2}}_{\gamma + \ell}(\vc)} \dX. \nn 
\end{align}

Since $\nu/2 \leq 1$, using Lemma \ref{lem:H-vc-V},  we get 
\begin{align*}
S_{k_2, k_3} \les \cs^{3/2} \norm{ ( D^{k_2} F)^{\circ} }_{L^2_{ \ell + \gamma } (V)}   \norm{(D^{k_3} G )^\circ} _{H ^{1 }_{\gamma+ 2 \nu + \ell}(\vc)} 
\les \cs^{3/2} \norm{ ( D^{k_2} F)^{\circ} }_{L^2_{ \ell + \gamma } (V)}   \norm{(D^{k_3+1} G )^\circ} _{L^2_{\gamma+ 2 \nu + \ell}(\vc)} .
\end{align*}

Thus,  using  \eqref{est:supc-3L2-1}  with $\eta = \eta_1, \eta_2$ and $\min(k_2 , k_3 + 1)
\leq \f{k}{2} + 1 \leq k-3 - 2 d$ for $k_2 + k_3 = k$ and $k \geq \kko$, we get 
\begin{align*}
     S_{k_2, k_3}   &\les_k \ang X^{ - \f{\eta_1 + 3}{2} }   \one_{k_2 \leq k/2} 
  \B( 
  \| F \|_{\cA_{\eta_1, \ell}^\kko}   \norm{(D^{k-1} G )^\circ} _{H ^{\frac{\nu}{2}}_{\gamma+\nu + \ell}(\vc)} 
  +  \| F \|_{\cA_{\eta_1, \ell}^{k-1}}   \norm{(D^{\leq k-2} G )^\circ} _{H ^{\frac{\nu}{2}}_{\gamma+\nu + \ell}(\vc)} 
  \B) \\
& \qquad + \ang X^{- \f{\eta_2 + 3}{2}} \one_{ k_3 \leq k/2}  \B( \| ( D^{k-1} F)^{\circ} \|_{H^{\nu/2}_{\ell +\nu+ \gamma}(\vc)} 
\| G \|_{\cA_{\eta_2, \ell}^\kko} 
+ 
\| (D^{\leq k-2} F)^{\circ} \|_{L^2_{ \ell + \nu+ \gamma}(\vc)} 
\| G \|_{\cA_{\eta_2, \ell}^{k-1}}  
\B) .
\end{align*}

Since $\ang X^{\eta - \eta' - 3}
= \ang X^{\eta + \etab - \eta' - (\etab + 3)}
\les \ang X^{\eta + \etab - \eta' } \cs^6$, using Corollary \ref{rmk:choice-wgt} with $a = \g + 6$ and $N = k-1$, 
and the $\cALel^k$-norm \eqref{def: cALelk}, for any $\ups > 0$, and $g = F, G$,  we bound 
\begin{align*}
\int \ang{X}^\eta \ang X^{- (\eta' + 3)}
\cs^{\gamma} \norm{(D^{\leq k-1} g)^\circ} _{H ^{\frac{\nu}{2}}_{\gamma+\nu + \ell}(\vc)}^2 \dX 
& \leq   \int \ang{X}^{\eta + \etab - \eta'}  \cs^{\gamma + 6} ( \ups   
 \norm{(D^k g)^\circ} _{H ^{\frac{\nu}{2}}_{\ell}(\vc)}^2
 + C_{k, \ups}  \norm{ (g)^\circ} _{H ^{\frac{\nu}{2}}_{k \ell}(\vc)}^2 \B)
\dX \\
&   \leq  \ups \| g \|_{\cA_{\Lam, \eta + \etab - \eta', \ell}^k}^2 + C_{\ups} \| g\|_{\cA_{\Lam, \eta+ \etab - \eta', \ell}^{k-1}}^2 .
\end{align*}
Similarly, applying Corollary \ref{rmk:choice-wgt} with $(N, k)  \rsa  (k-2, k-1)$ and  $k\geq 3$, for $g = F, G$, we bound 
 \begin{align*}
\int \ang{X}^\eta \ang X^{- (\eta' + 3)}
\cs^{\gamma} \norm{(D^{\leq k-2} g)^\circ} _{H ^{\frac{\nu}{2}}_{\gamma+\nu + \ell}(\vc)}^2 \dX 
  \les_k \| g \|_{\cA_{\Lam, \eta + \etab -\eta',\ell}^{k-1}}^2 + \| g\|_{\cA_{\Lam, \eta + \etab -\eta',\ell}^{k-2}}^2 \les_k\| g \|_{\cA_{\Lam, \eta + \etab -\eta',\ell}^{k-1}}^2.
\end{align*}

Combining the above two 
estimates with $g = F, G$, for any $\ups >0$, 
and $\eta_1 ,\eta_2  \in \{ \eta, \etab \}$, 
we bound 
\begin{align}\label{eq:non_est:J30}
& \int \ang X^{\eta} \cs^{\g} 
      S_{k_2, k_3}^2 \dX \\
& \leq C_k 
 \sum_{ (f, g, i) = (F, G ,1), (G, F,2)} 
 \int \ang X^{\eta} 
   \ang X^{- (\eta_i + 3)}
 \cs^{\g}  
  \B( 
  \| f \|_{\cA_{\eta_i, \ell}^\kko}^2   \norm{(D^{k-1} g )^\circ}^2 _{H ^{\frac{\nu}{2}}_{\gamma+2 \nu + \ell}(\vc)} 
  +  \| f \|_{\cAbl^{k-1}}^2   \norm{(D^{\leq k-2} g )^\circ}^2 _{H ^{\frac{\nu}{2}}_{\gamma+2 \nu + \ell}(\vc)} 
  \B)  \nn \\
& \leq C_k  \sum_{ (f, g, i) = (F, G, 1), (G, F, 2)} 
\B( \| f \|_{\cA_{\eta_i, \ell}^\kko}^2 ( \ups \| g \|_{\cA_{\Lam, \eta+ \etab-\eta_i, \ell}^k}^2 + C_{\ups} \| g\|_{\cA_{\Lam, \eta + \etab - \eta_i}^{k-1}}^2  )
  +   \| f \|_{\cA_{\eta_i, \ell}^{k-1} }^2 \| g \|_{\cA_{\Lam, \eta + \etab - \eta_i, \ell}^{k-1} }^2    \B) \nn \\
  & \leq C_k   \ups ( \| F \|_{\cA_{\eta_1, \ell}^\kko}^2  \| G \|_{\cA_{\Lam, \eta + \etab -\eta_1, \ell}^k}^2 
  +  \| G \|_{\cA_{\eta_2, \ell}^\kko}^2  \| F \|_{\cA_{\Lam,\eta + \etab - \eta_2, \ell}^k}^2  )
  +   C_{k, \ups} (  \| F \|_{\cA_{\eta_1, \ell}^{k-1} }^2 \| G \|_{\cA_{\Lam, \eta + \etab-\eta_1, \ell}^{k-1} }^2 +  \| G \|_{\cA_{\eta_2, \ell}^{k-1} }^2 \| F \|_{\cA_{\Lam, \eta + \etab -\eta_2, \ell}^{k-1} }^2 
  )
  . \nn 
\end{align}

Plugging the above estimates to $\cI(J_3)$, using Cauchy-Schwarz inequality, the definition of $\cALbl^k$-norm \eqref{def: cALelk}, and choosing a small $\ups$, we bound 
\begin{align}\label{eq:non_est:J3}
\sum \f{k!}{\al !} \cI(\cJ_3)
& \leq C_k \sum_{k_2, k_3 < k, k_2 + k_3 \leq k} \int \ang X^{\eta} \cs^{\g+3} S_{k_2, k_3} 
  \|  (D^{\leq k} H)^{\circ} \|_{ H^{\nu/2}_{\ell  + \gamma}(\vc)}  ) \dX  \nn \\
 & \leq C_k 
 \B( \int \ang X^{\eta} \cs^{\g+6}     \|  (D^{\leq k} H)^{\circ} \|_{ H^{\nu/2}_{\ell + \gamma }(\vc)}^2 \B)^{1/2}
 \B( \int \ang X^{\eta} \cs^{\g }  S_{k_2,k_3} ^2 \dX  \B)^{1/2} \nn \\
 & \leq C_k \| H \|_{\cALel^k}  \mw{RHS}_{ \eqref{eq:non_est:J30} }^{1/2} \nn \\
  & \leq \| H \|_{\cALel^k}  
 \B(  \| F \|_{\cA_{\eta_1, \ell}^\kko} \| G \|_{\cA_{\Lam,\eta+ \etab-\eta_1, \ell}^k} +
 \| G \|_{\cA_{\eta_2, \ell}^\kko} \| F \|_{\cA_{\Lam, \eta+\etab-\eta_2, \ell}^k}  \nn \\
 & \quad 
  + C_k  
  \| F \|_{\cA_{\eta_1, \ell}^{k-1} } \| G \|_{\cA_{\Lam, \eta + \etab-\eta_1  ,\ell}^{k-1} } 
  + C_k \| G \|_{\cA_{\eta_2, \ell}^{k-1} } \| F \|_{\cA_{\Lam, \eta + \etab-\eta_2  ,\ell}^{k-1} }  
      \B) \, .
\end{align}

Now consider $\mathcal{J}_2$ in \eqref{eq:non_decomp:J}.
For $\eta_1 + \eta_2 = \eta + \etab$, applying  \eqref{est:supc-3L2-1}, splitting the $X$-weight as in Lemma \ref{lem:split_wg}, and using estimate similar to the above yields
\begin{align}\label{eq:non_est:J2}
    \sum _{|\al| + |\b| = k}  \f{k!}{\al!}   \cI(\cJ_2) 
  =  & \sum _{|\al| + |\b| = k}  \f{k!}{\al!}  \iint \ang{X}^\eta \ang{\vc}^\ell
     \cdot \mathcal{J}_2 \cdot  D^{\al,\b} G \dX\dV  \nn  \\
    = &
    \sum _{|\al| + |\b| = k}  \f{k!}{\al!}
\int \ang{X}^\eta \cs^{\gamma+3}  \cs^{3/2} \norm{ ( D^{\al, \b} F)^{\circ} } _{L^2_{\ell + \gamma} (\vc)}
    \norm{  G^\circ} _{H ^{\frac{\nu}{2}}_{\gamma+2 \nu + \ell}(\vc)}
    \norm{(D^{\al, \b} H )^\circ} _{H ^{\frac{\nu}{2}}_{\ell + \gamma}(\vc)} \dX \nn \\
        \le & C  \norm{G}_{\cA_{\eta_2, \ell}^{\kko}}\norm{F}_{\cA_{\Lam,\eta+ \etab-\eta_2,\ell}^{k}} \norm{ H}_{\cALel^{k}}.
\end{align}

Next, we consider $\mathcal{J}_1$ in \eqref{eq:non_decomp:J} with general $G, H$. 
Recall the $\cALel, \cAel^k$-norm from \eqref{def: cALel}, \eqref{def: cALelk}, \eqref{def: cAel}.
For $\eta_1 + \eta_2 = \eta + \etab$, applying  \eqref{est:supc-3L2-1} and estimate similar to the above yields
\begin{align}\label{eq:non_est:J1}
   \sum _{|\al| + |\b| = k}  \f{k!}{\al!}  \cI(\cJ_1)  \teq &
   \sum _{|\al| + |\b| = k}  \f{k!}{\al!}  \iint \cs^{-3/2} \ang{X}^\eta \ang{\vc}^\ell
     \cdot \cQ ( F, \,\, D^{\al,\b}( G))\cdot  D^{\al,\b} H \dX\dV  \nn \\
    = &
    \sum _{|\al| + |\b| = k}  \f{k!}{\al!}
\int \ang{X}^\eta \cs^{\gamma+3 + \f32 }  \norm{ F^{\circ} } _{L^2_{ \ell + \gamma} (\vc)}
    \norm{( D^{\al, \b} G)^\circ} _{H ^{\frac{\nu}{2}}_{\gamma+ 2 \nu + \ell}(\vc)}
    \norm{(D^{\al, \b} H )^\circ} _{H ^{\frac{\nu}{2}}_{\ell + \gamma}(\vc)} \dX \nn \\
                \le & C \norm{F}_{ \cA_{\eta_1, \ell}^{\kko} }         
         \norm{ D^k G}_{ \cA_{\Lam, \eta+\etab-\eta_1, \ell + 2 \nu}} 
     \norm{ H}_{\cALel^{k}}.
\end{align}

Combining estimates \eqref{eq:non_est:J1},
 \eqref{eq:non_est:J2}, \eqref{eq:non_est:J3} 
 for $\cJ_i$, 
         we prove \eqref{eq:trilinear_Hk} with the bound \eqref{eq:trilinear_Hk:spec:a}.

In general, we cannot close the trilinear estimates using the $\cALel, \cAel$ norms, 
and lose a $\ang \vc^{\nu}$ weight in the estimates.  In the special case of $G= H$, 
for $\ell  \ge k_0$, using  
\eqref{Tonon-est3II:b} and \eqref{est:supc-3L2-1}, 
we get 
 \begin{align}\label{eq:non_est:J1:impr}
   \sum _{|\al| + |\b| = k}  \f{k!}{\al!}  \cI(\cJ_1) 
=& \sum _{|\al| + |\b| = k}  \f{k!}{\al!}  \iint \cs^{-\frac{3}{2}} \ang{X}^\eta  \cQ ( F, \,\, D^{\al,\b}( G)) \ang{\vc}^{\ell} D^{\al,\b}(G) \dX \dV     
\\
\le & \sum _{|\al| + |\b| = k}  \f{k!}{\al!}   \left(1+\frac{1}{c_0}\right)\int  \cs^{\gamma+3 + \frac{3}{2}}  \ang{X}^\eta  \| F^{\circ} \|_{L^2_{\ell+\gamma}(\vc)}    \ang{-\BB D^{\al,\b}(G^\circ), \,\,  D^{\al,\b}(G^\circ) \ang{\vc}^{\ell}}_{L^2(\vc)}\dX  \nn
\\
\leq & \, C  
\sum _{|\al| + |\b| = k}  \f{k!}{\al!} 
\| F\|_{\cAbl^\kko }
    \int \cs^{\gamma + 6} \ang{X}^\eta   \ang{-\BB D^{\al,\b}( G^\circ), \,\, D^{\al,\b}( G^\circ) \ang{\vc}^{\ell}}_{L^2(\vc)}\dX  \nn \\
\le & C \norm{ F }_{{\cAbl^{\kko}}}  \sum _{|\al| + |\b| = k}  \f{k!}{\al!}   \ang{ -\cB_1 D^{\al, \b} G ,D^{\al, \b} G }_{\cYel}, \nn
\end{align}
for some constant $C$ independent of $k$. 

\paragraph{Compare $\Fexp, \Falg$}

Recall $\cM(V) = \mu(\vc) $. Using the definition of $\cAel, \cEel, \cALel, \cELel$ norms 
in \eqref{def: cEel}, \eqref{def: cAel}, \eqref{def: cALel}, \eqref{def: cEel}, 
and Leibniz rule, 
for any $\ell_1 \geq 0$, we obtain
\[
\bal
 \| \cM^{1/2} \Fexp \|_{\cAel^k}^2
 & \leq \| D^k ( \cM^{1/2} \Fexp ) \|_{\cY_{\eta, \ell} }^2
 + \varpi_{k, \ell} \|  \cM^{1/2} \Fexp \|_{\cY_{\eta, (k+1)\ell} }^2 \\
 & \leq 2  \| \cM^{1/2} D^k   \Fexp \|_{\cY_{\eta, \ell} }^2
 + C_k \|\, | D^{\leq k-1}\cM^{1/2} | \cdot | D^{\leq k-1} \Fexp| \, \|_{\cY_{\eta, (k+1)\ell} }^2 \\
 & \leq C_\ell \| D^k \Fexp \|_{\cYe}^2 + C_k \| \Fexp \|_{\cYe^{k-1}}^2
 \leq C_{\ell, \ell_1} \| \Fexp \|_{\cY_{\eta, \ell_1}^k}^2 + C_{k, \ell, \ell_1} \| \Fexp \|_{\cY_{\eta, \ell_1}^{k-1}}^2 .
 \eal
\]
Similarly, we have 
\[
 \| \cM^{1/2} \Fexp \|_{\cALel^k}^2  \leq 
 C_{\ell,\ell_1} \| \Fexp \|_{\cY_{\Lam, \eta, \ell_1}^k}^2 + C_{k, \ell, \ell_1} \| \Fexp \|_{\cY_{\Lam, \eta, \ell_1}^{k-1}}^2 .
\]

Taking the square root and using $\e$-Young's inequality, we prove \eqref{eq:Falg_Fexp_comp}.

\paragraph{Step 2: Estimate of the $L^2$ part}

Below, we estimate  $I_0(F, G ,H)$ in \eqref{eq:trilinear_Hk}. Firstly, using 
\eqref{eqn:chang-v-Q}, we obtain 
\[
\bal
 I_0(F,  G, H) 
  & =  \iint   \ang{X}^\eta ( \ang \vc^{\ell_0 } + \ups_{\cA, (k+1) \ell} \ang \vc^{(k+1)\ell} )
  ( \cs^{-3/2}\cQ(F, G) ) \cdot  H \dX\dV   \\
& =  \iint   \ang{X}^\eta    \cs^{ \gamma + 6 -3/2} \udb{ \int (  \ang \vc^{\ell_0 } + \ups_{\cA, (k+1) \ell}   \ang \vc^{(k+1)\ell} )
 \cQ( \mr{F}, \mr{G} )  \cdot  \mr{H} \upd \vc }_{\teq I_{0, V}(F, G, H) } \dX .
 \eal 
\]

For general $G \neq H$, we give two different estimates. Applying 
\eqref{eqn: tonon-est2} 
with $k_1 = \gamma + 2\nu, k_2 = \gamma, 
\ze_1 = \ze_2 = \nu/2$, 
\eqref{est:supc-3L2-1}, splitting the $X$-weight as in Lemma \ref{lem:split_wg}, 
and using estimate similar to \eqref{eq:non_est:J1}, \eqref{eq:non_est:J2}, 
we bound 
\beq\label{eq:trilinear_I0:pf1}
\bal
 |I_0(F,  G, H) | & \les_{k, \ell} 
\int \ang{X}^\eta \cs^{\gamma+3 + \f32}  \B(  \norm{ F^{\circ} } _{L^2_{ \ell + \gamma} (\vc)}
    \norm{  G^\circ} _{H ^{\frac{\nu}{2}}_{\gamma+ 2 \nu +(k+1) \ell}(\vc)}
    \norm{  H^\circ} _{H ^{\frac{\nu}{2}}_{ (k+1)\ell + \gamma}(\vc)}  \\
& \quad +   \norm{ F^{\circ} } _{L^2_{ \ell + (k+1)\gamma} (V)}
    \norm{  G^\circ} _{H ^{\frac{\nu}{2}}_{ k_0}(\vc)}
    \norm{  H^\circ} _{H ^{\frac{\nu}{2}}_{ (k+1)\ell + \gamma}(\vc)} \B) \dX 
\\
       & \le_{k, \ell}   ( \norm{F}_{ \cA_{\eta_1, \ell}^{\kko} }         
         \norm{  G}_{ \cA_{\Lam, \eta+\etab-\eta_1, (k+1) \ell + 2 \nu}} 
         + \norm{G}_{ \cA_{\eta_2, \ell}^{\kko} }         
         \norm{  F}_{ \cA_{\Lam, \eta+\etab-\eta_2, (k+1) \ell }}  )
     \norm{  H}_{\cA_{\Lam, \eta, (k+1) \ell}}   \\
    & \le_{k, \ell}   ( \norm{ F}_{ \cA_{\eta_1, \ell}^{\kko} }         
         \norm{  G}_{ \cA_{\Lam, \eta+\etab-\eta_1, (k+1) \ell + 2 \nu}} 
         + \norm{G}_{ \cA_{\eta_2, \ell}^{\kko} }         
         \norm{  F}_{ \cA^k_{\Lam, \eta+\etab-\eta_2, \ell }}  )
     \norm{  H}_{\cA_{\Lam, \eta, (k+1) \ell}}.
     \eal
\eeq

We improve the estimates when (a) $G=H$ or $F= H$ and $G = \cM^{1/2} G_1$. 

\paragraph{Case I}

If $G = H$, using  Lemma \ref{lem:Tonon-strong} with $\ell$ replaced by $(k+1)\ell$, we obtain 
\begin{align*}
I_{0, V}(F, G, G) 
& \leq C \| \mr{F} \|_{L^2_{\ell_0}(\vc) } \B( 
  \ang*{  - \BB \mr{G}, \mr{G}  }_{L_{\ell_0}^2(\vc)}
  -  \ups_{\cA, (k+1)\ell} \ang*{ \ang \vc^{(k+1)\ell} \BB \mr{G}, \mr{G}  }_{L^2(\vc)}
  \B) \\
 & \quad  + C_{k, \ell} \| \mr{F} \|_{L^2_{\ell_0}(\vc) } 
\| \mr{G} \|_{H^{\nu/2}_{\ell_0}(\vc) }^2 
    \\
  &  \quad + 
  C 
   \| \mr{F} \|_{L^2_{\gamma + \ell_0 }(\vc)}
  \| \mr{G} \|_{L^2_{\ell_0}} 
   \| \mr{G} \|_{L^2_{\gamma + \ell_0}(\vc)}
+
   C \ups_{\cA, (k+1)\ell}   \| F \|_{L^2_{\gamma + (k+1)\ell}(\vc)}
  \| \mr{G} \|_{L^2_{\ell_0}} 
   \| \mr{G} \|_{L^2_{\gamma + (k+1)\ell}(\vc)}
   \\
   & \teq I_1 + I_2 + I_3 , 
\end{align*}
where $I_1, I_3$ are the main terms and $I_2$ is the lower order term, 
and $C >0$ is some absolute constant.

Using the definition of $ \cA_{\eta, \ell}$ norm \eqref{eq:coerB_1} 
and \eqref{def: Bx}, we get 
\[
\bal
 \la (-\cB_1 )G, G \ra_{\cA_{\eta, (k+1)\ell}}
 & =  \int \ang X^{\eta} \cs^{\gamma + 6} 
 \ang*{ (\ang \vc^{\ell_0} + \ups_{\cA, (k+1)\ell}  \ang \vc^{(k+1)\ell} )  (- \BB) \mr{G}, \mr{G}  }_{L^2(\vc)} \dX  , \\
\| g \|_{\cALel^k}^2 & \geq \varpi _{\cA, k, \ell} \int \ang X ^\eta
         \cs ^{\g +3} \B( \ups_{\cA, (k+1)\ell}  \norm{g}_{L ^2 _{\gamma + (k+1) \ell} (V)} ^2 
+   \norm{g}_{L ^2 _{\gamma } (V)} ^2 
 \B) \dX         ,\quad \forall g.
\eal
\]
Note that in the above inequality, we do not have other constants depending on $k$.

Using $\| \mr{f} \|_{L^2_{a}(\vc) }= \cs^{-3/2}\| f \|_{L^2_{a}(V) } $,  
and \eqref{est:supc-3L2-1}, we bound the integral of $I_1$-term as
\begin{align*}
 \int \ang X^{\eta} \cs^{\gamma + 6 - \f32} I_1 
 & \les \int \ang X^{\eta} \cs^{\gamma+ 6 - 3 } \cdot  \cs^3 
\| F \|_{\cAbl^\kko} 
\ang*{ (\ang \vc^{\ell_0} + \ups_{\cA, (k+1)\ell}  \ang \vc^{(k+1)\ell} )  (- \BB) \mr{G}, \mr{G}  }_{L^2(\vc)} \dX \\
& \les \| F \|_{\cAbl^\kko}   \la (-\cB_1) G, G \ra_{\cA_{\eta, (k+1)\ell}} \, .
\end{align*}

Using estimates \eqref{eq:coerB_V} with $\ell$ replaced by $(k+1)\ell$ and Cauchy-Schwarz 
inequality, we get
\[
\bal
I_3 & \leq C    \| \mr{G} \|_{L^2_{\ell_0}}  
(    \| F \|_{L^2_{\gamma + \ell_0 }(\vc)}^2 + 
\ups_{\cA, (k+1)\ell}    \| F \|_{L^2_{\gamma + (k+1)\ell }(\vc)}^2 )^{1/2}
(    \| G \|_{L^2_{\gamma + \ell_0 }(\vc)}^2 + 
\ups_{\cA, (k+1)\ell}    \| G \|_{L^2_{\gamma + (k+1)\ell }(\vc)}^2 )^{1/2} \, . \\ 
\eal
\]

By \eqref{eq:coerB_V}, the $(-\BB)$-inner product terms are non-negative. 
For $\eta_2 \in \{ \etau, \etab\}$, using  \eqref{est:supc-3L2-1} with $\eta = \eta_2$, 
the above relation of $\cALel^k$-norm with parameter $\varpi_{k, \ell}$, and splitting the $X$-weight as in \eqref{eq:non_est:J2}, 
$\cs^{-3} \les \ang X^{ \f{\etab+3}{2} }$,  we bound
\begin{align*}
 \int \ang X^{\eta} \cs^{\gamma + 6 - \f32} I_3
& \les  \| G \|_{\cA_{\eta_2, \ell}^\kko} 
 \int \ang X^{\eta} \cs^{\gamma + 6 - 3}
 \ang X^{- \f{\eta_2 +3}{2} }
 (    \| F \|_{L^2_{\gamma + \ell_0 }(\vc)}^2 + 
\ups_{\cA, (k+1)\ell}    \| F \|_{L^2_{\gamma + (k+1)\ell }(\vc)}^2 )^{1/2} \\
& \qquad \cdot 
(    \| G \|_{L^2_{\gamma + \ell_0 }(\vc)}^2 + 
\ups_{\cA, (k+1)\ell}    \| G \|_{L^2_{\gamma + (k+1)\ell }(\vc)}^2 )^{1/2}
 \dX \\ 
 & \les \varpi_{\cA, k,\ell}^{-1}  \| G \|_{\cA_{\eta_2, \ell}^\kko} 
 \| F \|_{\cA_{\Lam, \eta + \etab - \eta_2, \ell}^k} 
  \| G \|_{\cA_{\Lam, \eta, \ell}^k} .
\end{align*}
The constant only depends on $k$ via $\varpi_{\cA, k,\ell}$. 

Similarly, by applying  \eqref{eq:linf_Y_cM:a} and using Lemma \ref{lem:split_wg}, we 
obtain another estimate for $I_3$:
\beq\label{eq:tri_FGG:est2}
\bal
 \int \ang X^{\eta} \cs^{\gamma + 6 - \f32} I_3
 & \les_{k, \ell} 
 \| F \|_{ \cA_{\eta, \gamma+ (k+1) \ell }^6}
 \int \ang X^{\eta} \cs^{\gamma + 6  } 
 \| \mr{G} \|_{L^2_{\ell_0}}   \| G \|_{L^2_{\gamma + (k+1)\ell }(\vc)} \dX 
  \les_{k, \ell}  %
  \| F \|_{ \cA_{\eta, \gamma+ (k+1) \ell }^6}
 \| G \|_{ \cA_{\Lam, \eta, (k+1)\ell}}^2 \, ,
\eal
\eeq
with $k$-dependent constants.

Using Cauchy-Schwarz inequality, we simplify the bound of main terms by 
\[
 \varpi_{\cA, k, \ell} \int \ang X^{\eta} \cs^{\gamma + 6 - \f32} (I_1 + I_3)
\les \| F \|_{\cAbl^\kko} \cdot  \varpi_{\cA, k, \ell} \la (-\cB_1) G, G \ra_{\cA_{\eta, (k+1)\ell}}
+  \| G \|_{\cA_{\eta_2, \ell}^\kko}  \| F \|_{\cA_{\Lam, \eta + \etab - \eta_2, \ell }^k}  \| G \|_{\cALel^k} .
\]

The estimate of lower order terms with $\ell, k$-independent weight is simpler. Following the above argument, using 
Lemma \ref{lem:split_wg} and \eqref{est:supc-3L2-1}, and $\ell \geq \ell_0$, we bound 
\[
 \int \ang X^{\eta} \cs^{\gamma + 6 - \f32 } I_2 
 \les_{k, \ell} \| F \|_{\cE_{\eta_1, \ell}^{\kko} }
  \| G \|_{\cE_{\Lam, \eta+ \etab-\eta_1, \ell_0}} 
    \| G \|_{\cE_{\Lam, \eta, \ell_0}} 
  \les_{k,\ell} \| F \|_{\cE_{\eta_1, \ell}^\kko} 
  \| G \|_{\cE_{\Lam, \eta+ \etab-\eta_1, \ell}} 
    \| G \|_{\cE_{\Lam, \eta, \ell}}  \, .
\]

Combining the above estimates, for $\eta_1, \eta_2 \in \{ \etau, \etab\}$,  we bound
\beq\label{eq:trilinear_I0:pf2}
\bal
 \varpi_{\cA, k, \ell}    I_0(F,  G, G) &  \leq 
   C \| F \|_{\cAbl^\kko}  \la (-\cB_1) G, G \ra_{\cA_{\eta, (k+1)\ell}}
+ C  \| G \|_{\cA_{\eta_2, \ell}^\kko}  \| F \|_{\cA_{\Lam, \eta + \etab - \eta_2, \ell }^k}  \| G \|_{\cALel^k}   \\
& \qquad +  C_k 
\| F \|_{\cE_{\eta_1, \ell}^\kko} 
  \| G \|_{\cE_{\Lam, \eta+ \etab-\eta_1, \ell}} 
    \| G \|_{\cE_{\Lam, \eta, \ell}} \, .
\eal 
\eeq

Using the estimate for $I_3$ in \eqref{eq:tri_FGG:est2}  and Lemma \ref{lem:coercB},  
and choosing $\eta_1 = \etab$ in the above estimate for $I_2$, we obtain another estimate
\beq\label{eq:trilinear_I0:pf22}
\bal
     \varpi_{\cA, k, \ell} I_0(F,  G, G)
 &  \les_{k, \ell} 
   \| F \|_{\cA_{\etab, (k+1)\ell}^\kko} ( 
   \la (-\cB_1) G, G \ra_{\cA_{\eta, (k+1)\ell}} +  \| G \|_{ \cA_{\Lam, \eta, (k+1)\ell}}^2 ) 
   + 
   C_k 
\| F \|_{\cE_{\etab, \ell}^\kko} 
  \| G \|_{\cE_{\Lam, \eta , \ell}}^2 
   \\
  &  \les_{k, \ell} 
   \| F \|_{\cA_{\etab, (k+1)\ell}^\kko} 
   \la (-\cB_1) G, G \ra_{\cA_{\eta, (k+1)\ell}}  \, . 
  \eal 
\eeq

\paragraph{Case II: $ G = \cM^{1/2} \Gexp$}

Applying  \eqref{eqn: tonon-est1} with $\ell=0$, Lemma \ref{lem:trilinearQ_uniform} with $\ell = (k+1)\ell$, and with $k_1 = (\gamma+ 2 \nu), k_2= \gamma$ and $\ze_1= \nu/2, \ze_2=\nu/2$ 
in both cases, 
and using $\cM^{1/4} \ang \vc^N \les_N 1$, $\nu/2\leq 1$, we get
\[
\bal
  I_1& =  \B| \int    \ang \vc^{(k+1)\ell} 
 \cQ( \mr{F}, \mr{G} )  \cdot  \mr{H} \upd \vc  \B| \\
 & \leq C \| \mr{F} \|_{L^2_{ \ell_0}(\vc)} 
 \| \mr{G} \|_{ H^{\nu}_{ \gamma+2 \nu + (k+1)\ell}(\vc) }
  \| \mr{H} \|_{ H^{\nu/2}_{ \gamma + (k+1)\ell}(\vc) }
  + C \| \mr{F} \|_{L^2_{\gamma + (k+1) \ell}} 
  \|\mr{ G} \|_{L^2_{\ell_0}}   \|  \mr{H} \|_{L^2_{\gamma +(k+1) \ell }} \\
  & \quad + 
   C_{k, \ell} \| \mr{F} \|_{L^2_{\ell_0}} 
  \| \mr{G} \|_{L^2_{\gamma + (k+1) \ell}} \|  \mr{H} \|_{L^2_{\gamma + (k+1)\ell }}
  +  C_{k, \ell}  \| \mr{F} \|_{L^2_{\ell_0}}  \| \mr{G} \|_{L^2_{\ell_0}} 
 \|  \mr{H} \|_{L^2_{\gamma + (k+1)\ell}} \\
& \leq C_{k, \ell}\| \mr{F} \|_{L^2_{ \ell_0}(\vc)} 
\| \mu^{1/4} \mr{G}_1 \|_{H^1(\vc)}   \| \mr{H} \|_{ H^{\nu/2}_{ \gamma + (k+1)\ell}(\vc) }
+  C \| \mr{F} \|_{L^2_{\gamma + (k+1) \ell}} 
  \| \mr{G} \|_{L^2_{\ell_0}} \| \mr{H} \|_{L^2_{\gamma + (k+1) \ell}}  \\
&\quad  + C_{k, \ell}    
\| \mr{F} \|_{L^2_{\ell_0}} 
  \| \mu^{1/4} \mr{G}_1 \|_{L^2 } \|  \mr{H} \|_{L^2_{\gamma + (k+1)\ell } }
  +  C_{k, \ell}  \| \mr{F} \|_{L^2_{\ell_0}}  \| \mr{G} \|_{L^2_{\ell_0}} 
 \|  \mr{H} \|_{L^2_{\gamma + (k+1)\ell}} \\
\eal
\]
for some absolute constant $C>0$ independent of $k,\ell$,
where we have bounded $\msf{b}_{\ell} \les_{\ell } 1$ in Lemma \ref{lem:trilinearQ_uniform}.

Similarly, for the unweighted version, using \eqref{eqn: tonon-est1} with $\ell=0$, we get 
\[
  I_2=  \B| \int   
 \cQ( \mr{F}, \mr{G} )  \cdot  \mr{H} \upd \vc  \B|
 \leq 
 C \| \mr{F} \|_{L^2_{ \ell_0}(\vc)} 
 \| \mr{G} \|_{ H^{\nu}_{ \gamma+2 \nu  }(\vc) }
  \| \mr{H} \|_{ L^2_{ \gamma }(\vc) }
\]

Using Lemma \ref{lem:H-vc-V} and applying interpolation \eqref{est:supc-3L2-1} to $G$-term, we get 
\begin{align*}
 \| \mu^{1/4} \mr{G}_1 \|_{H^1(\vc)} 
+ \| \mu^{1/2} \mr{G}_1 \|_{L^2_{\ell_0}}
& \les \cs^{-3/2} \| \ang \vc^{\ell_0/2} D^{\leq 1} (\cM^{1/4} \Gexp ) \|_{L^2(V)} 
\les \cs^{-3/2} \|  D^{\leq 1} (\cM^{1/4} \Gexp ) \|_{L^2(V)}  \\
& \les \cs^{-3/2} %
\cs^3   \| \Gexp\|_{\cE_{\etab, \ell}^\kko}.
\end{align*}

Applying the above estimates 
and then using $\ang \vc^{\ell_0} \leq \ups \ang \vc^{ \gamma + (k+1)\ell} 
+ C_\ups$, we estimate $I_1$ as
\begin{align*}
I_1 & \leq 
\cs^{3/2}%
  \| \Gexp\|_{\cE_{\etab, \ell}^\kko}
\B(  
C_{k, \ell}\| \mr{F} \|_{L^2_{ \ell_0}(\vc)} 
  \| \mr{H} \|_{ H^{\nu/2}_{ \gamma + (k+1)\ell}(\vc) }
+  C \| \mr{F} \|_{L^2_{\gamma + (k+1) \ell}}  
\| \mr{H} \|_{L^2_{\gamma + (k+1) \ell}} 
  \B) . 
\end{align*}

By definition of $\cALel$-norm \eqref{def: cALel}, for any $g,  m\geq 0$, we have 
\[
 \int \ang X^{\eta} \cs^{\gamma  + 6} \| \mr{g} \|_{ H^{\nu/2}_{\gamma + m }}^2 
 \leq \| g \|_{\cA_{\Lam, \eta, m}}^2 \, .
\]
Since $\ell \geq \ell_0$, using the above estimates 
and the definition of $\cALel^k$-norm \eqref{def: cALelk} and Cauchy-Schwarz 
inequality, we bound 
\begin{align*}
& \varpi_{\cA, k, \ell} \ups_{\cA, (k+1)\ell}
\int \ang X^{\eta} \cs^{\gamma + 6 - \f32 } I_1(X) \dX  \\
& \qquad \leq C     \| \Gexp \|_{\cE_{\etab, \ell}^\kko} \B( \varpi_{\cA, k, \ell}  \ups_{(k+1)\ell}
 \| F \|_{ \cA_{\Lam, \eta, (k+1)\ell} }
  \| H \|_{ \cA_{\Lam, \eta, (k+1)\ell} }
+ C_{k, \ell} \| F \|_{\cA_{\Lam, \eta,\ell}} 
 \| H \|_{\cA_{\Lam, \eta,\ell}} 
\B) \\
& \qquad \leq C     \| \Gexp\|_{\cE_{\etab, \ell}^\kko}
 ( \| F \|_{\cALel^k} \| H \|_{\cALel^k}  +  C_{k, \ell} \| F\|_{\cALel^1 }
 \| H \|_{\cALel^k} ).
\end{align*}

Since $I_2$ only contains lower order $\vc$-weight, using similar argument, we bound 
\[
\varpi_{\cA, k, \ell}  \int \ang X^{\eta} \cs^{\gamma + 6 - \f32 } I_2(X) \dX 
 \leq C_{k, \ell}     \| \Gexp \|_{\cE_{\etab, \ell}^\kko}   \| F\|_{\cALel^{1}} 
  \| H\|_{\cALel^{k}} 
.
 \]

Thus, for $k\geq \kko$, combining the estimates of $I_1, I_2$, we prove 
\beq\label{eq:trilinear_I0:pf3}
\varpi_{\cA, k, \ell}  |I_0(F, \cM^{1/2} \Gexp, H) | \leq  
 C     \| \Gexp\|_{\cE_{\etab, \ell}^\kko}
 ( \| F \|_{\cALel^k} \| H \|_{\cALel^k}  +  C_{k, \ell} \| F\|_{\cALel^{k-1} }
 \| H \|_{\cALel^k} ).
\eeq

\paragraph{Step 3:
Summary of weighted $H^k$ and $L^2$ estimates }

Now, we combine the weighted $H^k$ and $L^2$ estimate to prove \eqref{eq:trilinear_Hk}. 
Using the notations $ \cI(\cJ_i), I_0, S$, we have 
\[
\bal
 \la \cs^{-3/2} \cQ(F, G), H \ra_{ \cAel^k}
& = I_k(F, G , H) + \varpi_{\cA, k, \ell} I_0( F, G, H)  \\
& = \sum_{|\al|\leq k} \f{k!}{\al !} ( \cI(\cJ_3)
+ \cI(\cJ_2) )+ \B( \sum_{|\al|\leq k} \f{k!}{\al !}  \cI(\cJ_1) +  \varpi_{\cA, k, \ell} I_0( F, G, H) \B) \teq m_0  + m_1. , \\
\eal
\]

We use estimates \eqref{eq:non_est:J2}, \eqref{eq:non_est:J3} 
for $\cJ_2, \cJ_3$, which contribute
to the upper bound in \eqref{eq:trilinear_Hk} other than $S(F, G, H)$. It remains to estimate $\cI(\cJ_1)$ and $I_0$ in $m_1$ and show that they can be bounded by \eqref{eq:trilinear_Hk}.

For general case $F, G, H$, combining 
estimates \eqref{eq:non_est:J1},  \eqref{eq:trilinear_I0:pf1}, 
and using 
\[
\| f \|_{\cA_{\Lam, \eta, (k+1)\ell}}
\les_{k, \ell} \| f \|_{\cA^k_{\Lam, \eta, \ell}},
\quad \| G \|_{\cA_{\Lam, \eta, (k+1)\ell + 2 \nu}}
+ \| D^k G \|_{\cA_{\Lam, \eta, \ell + 2 \nu}}
\les_{k, \ell}  \| \ang \vc^{ \nu}  G \|_{\cA_{\Lam, \eta, \ell}^k}, 
\]
by definition \eqref{def: cALelk}  and interpolation \eqref{ineq:interp-deriv}, we prove \eqref{eq:trilinear_Hk} with $k$-\emph{dependent} estimate  \eqref{eq:trilinear_Hk:spec:a}.

When $(F, G, H) = (F, G , G)$,  using the improved estimates \eqref{eq:non_est:J1:impr} for $\cI(\cJ_1)$, 
and \eqref{eq:trilinear_I0:pf2} for $I_0$, we prove 
\[
\bal
m_1 & \leq C \norm{ F }_{{\cAbl^{\kko}}}  \sum _{|\al| + |\b| = k}  \f{k!}{\al!}   \ang{ -\cB_1 D^{\al, \b} G ,D^{\al, \b} G }_{\cYel} \\
&  \quad +  C \| F \|_{\cAbl^\kko}  \la (-\cB_1) G, G \ra_{\cA_{\eta, (k+1)\ell}} 
+ C  \| G \|_{\cA_{\eta_2, \ell}^\kko}  \| F \|_{\cA_{\Lam, \eta + \etab - \eta_2, \ell }^k}  \| G \|_{\cALel^k} 
+ 
C_k 
\| F \|_{\cE_{\eta_1, \ell}^\kko} 
  \| G \|_{\cE_{\Lam, \eta+ \etab-\eta_1, \ell}} 
    \| G \|_{\cE_{\Lam, \eta, \ell}} .
\eal 
\]
for some $k$-independent constant $C$. 
Note that the $(-\cB_1)$ quadratic terms is non-negative by  \eqref{eq:coerB_2}. Using the commutator estimates \eqref{eq:B1_commutator} with $\ups = 1$, 
 $\| g \|_{\cA_{\Lam, \eta, k \ell}} \les_{k, \ell}\| g \|_{\cALel^{k-1}}$ 
for the lower order terms, and choosing $\eta_1 = \etab$, we 
prove estimate \eqref{eq:trilinear_Hk} with bound \eqref{eq:trilinear_Hk:spec:b}
\[
\bal
m_1 & \leq  
C \norm{ F }_{{\cAbl^{\kko}}}  \sum _{|\al| + |\b| = k}  \f{k!}{\al!}   \ang{ -D^{\al, \b} \cB_1  G ,D^{\al, \b} G }_{\cYel}
+ C \varpi_{\cA, k, \ell} \| F \|_{ \cA_{\etab, \ell}^\kko } \la (-\cB_1) G, G \ra_{\cA_{\eta, (k+1)\ell}}  \\
& \quad + C_{k, \ell} \norm{ F }_{{\cAbl^{\kko}}} \| G \|_{\cALel^{k-1}}^2 
+ C  \| G \|_{\cA_{\eta_2, \ell}^\kko}  \| F \|_{\cA_{\Lam, \eta + \etab - \eta_2, \ell }^k}  \| G \|_{\cALel^k}  
 \\
& = 
 C\norm{ F }_{{\cAbl^{\kko}}} \la (-\cB_1) G , G \ra_{\cAel^k} +  C  \| G \|_{\cA_{\eta_2, \ell}^\kko}  \| F \|_{\cA_{\Lam, \eta + \etab - \eta_2, \ell }^k}  \| G \|_{\cALel^k}   + C_{k, \ell} \norm{ F }_{{\cAbl^{\kko}}} \| G \|_{\cALel^{k-1}}^2 \, .
\eal
\]

Note that the above second term can be absorbed into the upper bound in \eqref{eq:trilinear_Hk}.

When $(F, G, H) = (F, \cM^{1/2} \Gexp, H)$, using \eqref{eq:non_est:J1} and \eqref{eq:Falg_Fexp_comp} for $\cI(\cJ_1)$ term 
and \eqref{eq:trilinear_I0:pf3} for $I_0$, we prove 
\eqref{eq:trilinear_Hk} with \eqref{eq:trilinear_Hk:spec:c} 
\[
\bal
m_1 & \leq C \norm{F}_{ \cA_{\eta_1, \ell}^{\kko} }         
         \norm{ D^k (\cM^{1/2} \Gexp )}_{ \cA_{\Lam, \eta+\etab-\eta_1, \ell + 2 \nu}} 
     \norm{ H }_{\cALel^{k}} +  \\
    & \qquad  C     \| \Gexp\|_{\cE_{\etab, \ell}^\kko}
       ( \| F \|_{\cALel^k} \| H \|_{\cALel^k}  +  C_{k, \ell} \| F\|_{\cALel^{k-1} }
 \| H \|_{\cALel^k} ).
\eal
\]

\paragraph{Step 4: Two special cases: $F$ or $G$ is macroscopic}

\paragraph{Special case I: $G$ is macroscopic and $F= H$}

We denote $G = \cM^{1/2} G_M$. Following \eqref{eq:non_est:IJ3}, we obtain 
\begin{align*}
|I_k(F, G, F)|
& \les_k \sum_{ k_2+k_3\leq k }
  \int \ang{X}^\eta \cs^{\gamma+3}   \norm{D^{k_2} F } _{L^2_{ \ell + \gamma} (V)}
   \norm{ (D^{k_3} G )^\circ} _{H ^{\frac{\nu}{2}}_{\gamma+2 \nu + \ell}(\vc)}    
    \norm{(D^{ k} F )^\circ} _{H ^{\frac{\nu}{2}}_{\ell + \gamma } (\vc)} \, . \nn 
\end{align*}
Here, we allow $k_2, k_3$ to be $k$. %
Since $\ell \geq \ell_0$, $G= \cM^{1/2} G_M$ and $G_M$ is macro-scopic,  using  Lemma \ref{lem:H-vc-V} and Lemma \ref{lem:macro_UPB}, we obtain
\[
\bal+ 
       \norm{ (D^{k_3} G )^\circ} _{H ^{\frac{\nu}{2}}_{\ell + \gamma+2 \nu }(\vc)}  
 & \les_k     \norm{(D^{k_3} G  )^\circ} _{H^1_{\ell + \gamma + 2\nu}(\vc)}  \\
 & \les_k \cs^{-3/2} ( \| D_V D^{k_3}  G \|_{L^2_{\ell + \gamma + 2\nu}} 
  + \| D^{k_3} G \|_{L^2_{\ell + \gamma + 2\nu}}  )
  \les_k \cs^{-3/2} \|  D^{k_3} G_M \|_{ L^2 }.
\eal 
\]
For $k_3 \leq k/2 \leq k-d$, using \eqref{est:supc-3L2-1}, we further bound 
\[
       \norm{ (D^{k_3} G )^\circ} _{H ^{\frac{\nu}{2}}_{\ell + \gamma+2 \nu }(\vc)}  
    \les  \cs^{-3/2} \|  D^{k_3} G_M \|_{ L^2 }
    \les \cs^{-3/2} \cdot \cs^3 \| G_M \|_{\cEbl^{k}} 
    = \cs^{3/2} \| G_M \|_{\cEbl^{k}}  \, .
\]

For $k_2 \leq k/2 \leq k-d-3$ and $\ell \geq \gamma + 2\nu$, using \eqref{lem:H-vc-V} and \eqref{eq:linf_Y_cM:b}, we obtain 
\beq\label{eq:non_est:Lam_interp}
 \cs^{ \f{\gamma + 3}{2} }  
 \norm{D^{k_2} F  } _{L ^2 _{\ell + \g +2 \nu}(V)}
 =  \cs^{ \f{\gamma + 6}{2} }  
 \norm{ ( D^{k_2} F)^{\circ}  } _{L ^2 _{\ell + \g +2 \nu}(\vc)}
\les \ang X^{- \f{\eta+3}{2}  }  \| F\|_{\cALel^{k}}.
\eeq

Combining the above estimates and using estimates similar to \eqref{eq:non_est:J30}, 
\eqref{eq:non_est:J3}, 
and the $\cA, \cE$-norms \eqref{def: cEel}-\eqref{def: cALelk}, 
$\cs^{-  \f{\etab+3}{2}} \les \cs^3$, we prove: 
\begin{align*}
|I_k(F, \cM^{1/2}G_M, F)|
& \les_k \sum_{k_2 + k_3 \leq k} \int \ang X^{\eta} \cs^{\g+3}
\B( \one_{k_2\leq k}   \| F\|_{\cALel^k}  \ang X^{- \f{ \eta+3}{2} }  \cs^{ -\f{\g+3}{2} } 
\cdot  \cs^{-3/2} \|  D^{k_3} G_M \|_{ L^2 }  \norm{(D^{ k} F )^\circ} _{H ^{\frac{\nu}{2}}_{\ell + \gamma}(\vc)}  \nn \\
& \quad + \one_{k_3 \leq k} \| F \|_{L^2_{\ell + \gamma}}
\cs^{3/2} \| G_M \|_{\cEbl^{k}}    \norm{(D^{  k} F )^\circ} _{L ^2 _{\ell + \g}(\vc)}
\B) \dX  \nn \\
& \les_k 
 \| F\|_{\cALel^k} \int 
\ang X^{ \f{\etab}{2} }\|  D^{\leq k} G_M \|_{ L^2 }
\cdot \ang X^{ \f{\eta}{2} - \f{\etab + 3}{2} } \cs^{ \f{\g}{2} }  \norm{(D^{ k} F )^\circ} _{H ^{\frac{\nu}{2}}_{\ell + \gamma}(\vc)} \dX \nn \\
& \quad  +  \| G_M \|_{\cEbl^{k}}    \int 
 \ang X^{ \f{\eta}{2}} \cs^{ \f{\g+3}{2} }  \| D^{\leq k} F \|_{L^2_{\ell + \gamma}}
 \cdot \ang X^{ \f{\eta}{2}}  \cs^{ \f{\g+6}{2} }   \norm{(D^{  k} F )^\circ} _{L ^2 _{\ell + \g}(\vc)} \dX \nn \\
 & \les_k \| G_M \|_{\cEbl^k} \| F \|_{\cALel^k}^2.
\end{align*}

For $I_0(F, \cM^{1/2} G_M, F)$, using \eqref{eq:trilinear_I0:pf3}, we bound 
\[
 |I_0(F, \cM^{1/2} G_M, F) | \les_{k, \ell}     \| G_M\|_{\cE_{\etab, \ell}^\kko}
 ( \| F \|_{\cALel^k}^2 +  C_{k, \ell} \| F\|_{\cALel^{k-1}}^2 )
 \les  \| G_M\|_{\cE_{\etab, \ell}^\kko}  \| F \|_{\cALel^k}^2 .
\]
Combining the above proof in \eqref{eq:trilinear_Hk:Qnon}, we prove 
\begin{align}\label{eq:trilinear:macro:mM}
 |\la \cs^{-3/2} \cQ(F, \cM^{1/2} G_M), F \ra_{ \cAel^k} | \les 
 \| G_M\|_{\cE_{\etab, \ell}^k}  \| F \|_{\cALel^k}^2 .
\end{align}

\paragraph{Special case II:  $F = \cM^{1/2} F_M$ is macroscopic and $G = H$}
In this case, we have $(F, G, H) = ( \cM^{1/2} F_M , G, G)$. The proof is completely similar. 
First, combining \eqref{eq:non_est:IJ3} and \eqref{eq:non_est:J2}, we get
\begin{align*}
 \sum \f{k!}{\al!} ( \cI(\cJ_3) + \cI(\cJ_2)) 
 \les_k \sum_{ k_2+k_3\leq k, k_3 < k }
  \int \ang{X}^\eta \cs^{\gamma+3}   \norm{D^{k_2} F } _{L^2_{ \ell + \gamma} (V)}
   \norm{ (D^{k_3} G )^\circ} _{H ^{\frac{\nu}{2}}_{\gamma+2 \nu + \ell}(\vc)}    
    \norm{(D^{ k} G )^\circ} _{H ^{\frac{\nu}{2}}_{\ell + \gamma } (\vc)} \, . \nn 
\end{align*}
Here, $k_3$ cannot be $k$. Then, we can control the most dangerous term 
$   \norm{ (D^{ k_3} G )^\circ} _{H ^{\frac{\nu}{2}}_{\gamma+2 \nu + \ell}(\vc)} $ 
with $k_3 \leq k-1$, using the dissipation norm $\cALel^k$ \eqref{def: cALelk}. The estimate of $II$ is similar to the above $I_k(F, G, G)$ term.
The main difference is that we bound $F$-term using the energy norm $\cEbl$-norm 
and $G$-term using the dissipation norm $\cALel$-norm. %
 Since $\ell \geq \gamma + 2 \nu$, using \eqref{eq:linf_Y_cM} for $k_3 + 1\leq k/2 + 1\leq k-d-3$ 
\begin{align*}
       \norm{ (D^{k_3} G )^\circ} _{H ^{\frac{\nu}{2}}_{\gamma+2 \nu + \ell}(\vc)}  
 & \les_k \cs^{-  \f{\g+6 }{2}} \ang X^{-\f{\eta+3}{2} } \|   G \|_{ \cALel^k },
\end{align*}
and 
\[
 \int \ang X^{\eta} \cs^{\g+6} 
       \norm{ (D^{k_3} G )^\circ} _{H ^{\frac{\nu}{2}}_{\gamma+2 \nu + \ell}(\vc)}^2  %
       \dX
    \les_k  \| G \|_{\cALel^k}^2.
\]
for any $k_3 \leq k-1$, and estimate similar to that of $I_k(F, G , H)$, we prove 
\beq\label{eq:trilinear:macro:Mm0}
 \sum \f{k!}{\al!} ( \cI(\cJ_3) + \cI(\cJ_2))  \les_k  \| G\|_{\cALel^k} \| F_M \|_{\cEbl^k} \| G \|_{\cALel^k}.
\eeq

For the $\cJ_1$-term, we use \eqref{eq:non_est:J1:impr}.

For $I_0( \cM^{1/2} F_M, G, G)$, using \eqref{eq:trilinear_I0:pf22}, 
and  \eqref{eq:Falg_Fexp_comp}, we bound 
\[
\bal
    I_0( \cM^{1/2} F_M,  G, G)  & \les_{k, \ell}
    \| \cM^{1/2} F_M \|_{\cA_{\etab, \gamma + (k+1)\ell}^\kko}  \la (-\cB_1) G, G \ra_{\cA_{\eta, (k+1)\ell}}  \\
& \les_{k, \ell}
   C \|  F_M \|_{\cA_{\etab}^\kko}  \la (-\cB_1) G, G \ra_{\cA_{\eta, (k+1)\ell}}  \, .
\eal 
\]

Combining the above estimate, \eqref{eq:trilinear:macro:Mm0}, 
and \eqref{eq:non_est:J1:impr} 
for $\cI(\cJ_1)$-term, and Lemma \ref{lem:B_Oper_Dab}, we prove 
\begin{align}\label{eq:trilinear:macro:Mm}
 |\la \cs^{-3/2} \cQ( \cM^{1/2} F_M), G),  G \ra_{ \cAel^k} | \les_{k,\ell}
 \| F_M\|_{\cE_{\etab, \ell}^k} 
  \la (-\cB_1) G, G \ra_{\cA^k_{\eta, \ell}} .
\end{align}

\paragraph{Step 5: Estimate of $\cQnon$}

Let 
\[
I(f, g , h) \teq \la \cs^{-3/2}  \cQ (f, g)  , h \ra_{\cAel^k}.
\]

Recall $\Qalg$ from \eqref{eq:Qalg_recall}. Using $\Fexp = \tFm + \tFM$, we decompose 
\begin{align*}
S &= \B\la \cs^{-3/2} \B[ \cQ (\Falg, \Falg) 
    + \cQ (\cM^{1/2} \Fexp,  \Falg) 
    +  \cQ (\Falg, \cM^{1/2} \Fexp ) ) \B] , \Falg \B\ra_{\cAel^k}  \\
& = I(\Falg, \Falg, \Falg) + I(\Falg, \cM^{1/2} \Fexp, \Falg) +  I( \cM^{1/2} \Fexp, \Falg, \Falg) \\
& =  I(\Falg, \Falg, \Falg) + I(\Falg, \cM^{1/2} \tFm, \Falg) 
+  I(\cM^{1/2} \tFm, \Falg,\Falg)  \\
& \quad +  I(  \Falg, \cM^{1/2} \tFM ,\Falg) +  I(   \cM^{1/2} \tFM , \Falg, \Falg),
\end{align*}
Below, we allow the absolute constants depend on $k$. We estimate five terms one by one.

Applying \eqref{eq:trilinear:macro:Mm} and \eqref{eq:trilinear:macro:mM}, we bound 
\[
\bal
  | I( \cM^{1/2} \tFM, \Falg, \Falg)  |
  & \les_k  \| \tFM \|_{\cEbl^k} 
\cdot  \la -\cB_1  \Falg, 
  \Falg \ra_{ \cAel^k } , \\
  | I( \Falg,  \cM^{1/2} \tFM,  \Falg)  |
 & \les_k  \| \tFM \|_{\cEbl^k} 
\cdot  \| \Falg \|_{\cALel^k}^2 .
  \eal
\]

For the nonlinear terms of $\Falg$, applying \eqref{eq:trilinear_Hk} 
with $\eta_1, \eta_2 = \etab $ and $\eta+ \etab - \eta_i = \eta$, 
and \eqref{eq:trilinear_Hk:spec:b} for the $S$-term, 
 bounding $\| F\|_{\eta_i, \ell}^{k-1} \les \| F\|_{\eta_i, \ell}^{k}$, 
 and then Lemma \ref{lem:B_Oper_Dab}, we obtain
\[
\bal
I(\Falg, \Falg, \Falg) 
 & \les_k \| \Falg \|_{\cAbl^k} \| \Falg \|_{\cALel^k}^2  + S(\Falg, \Falg, \Falg) \\
& \les_k  \| \Falg \|_{\cAbl^k} \B( \| \Falg \|_{\cALel^k}^2  + 
\la - \cB_1  \Falg,   \Falg \ra_{\cAel^k } \B)
\les  \| \Falg \|_{\cAbl^k} \la - \cB_1  \Falg,   \Falg \ra_{\cAel^k} .
\eal
\]

For the nonlinear terms among $\Falg, \tFm$, applying \eqref{eq:trilinear_Hk} 
with weight $\eta_1 = \eta$ for $\Falg$ and $\eta_2 = \etab$ for $\tFm$, 
\eqref{eq:trilinear_Hk:spec:b}  and \eqref{eq:trilinear_Hk:spec:a} for $S$-term,   
and bounding $\| F\|_{\cAel^i} \les \| F\|_{\cAel^k}$ for $i\leq k$, and using \eqref{eq:Falg_Fexp_comp},  we bound 
\[
\bal
& I(\Falg, \cM^{1/2} \tFm, \Falg) 
+ I( \cM^{1/2} \tFm, \Falg, \Falg) \\
& \les_k ( \| \Falg \|_{\cAel^k} \| \cM^{1/2}\tFm\|_{\cALbl^k}
+  \| \Falg \|_{\cALel^k}  \| \cM^{1/2}\tFm\|_{\cAbl^k} ) \| \Falg \|_{\cALel^k} \\
& \quad + S(\Falg, \cM^{1/2} \tFm, \Falg) +S( \cM^{1/2} \tFm, \Falg , \Falg ) \\ 
& \les_k 
( \| \Falg \|_{\cAel^k} \| \ang \vc^{\nu} \cM^{1/2}\tFm\|_{\cALbl^k}
+  \| \Falg \|_{\cALel^k}  \| \cM^{1/2}\tFm\|_{\cAbl^k} ) \| \Falg \|_{\cALel^k}  +  \| \tFm \|_{\cEbl^k}  \la  (- \cB_1 ) \Falg,  \Falg \ra_{ \cAel^k }  \\ 
& \les_k ( \| \Falg \|_{\cAel^k} \| \tFm\|_{\cELbl^k}
+  \| \Falg \|_{\cALel^k}  \| \tFm\|_{\cEbl^k} ) \| \Falg \|_{\cALel^k}
+  \| \tFm \|_{\cEbl^k}  \la  (- \cB_1 ) \Falg,  \Falg \ra_{ \cAel^k } .
\eal 
\]

Combining the estimates of above terms and using 
Lemma \ref{lem:B_Oper_Dab}, we prove \eqref{eq:trilinear_Hk:Qnon}
\[
\bal
S & \les_k (   \| \tFm \|_{\cEbl^k}  +  \| \tFM \|_{\cEbl^k} 
+ \| \Falg \|_{\cAbl^k} ) \B(  \la (- \cB_1 ) \Falg,  \Falg \ra_{\cAel^k } 
+ \| \Falg \|_{\cALel^k}^2 \B) 
 \\
&  \qquad +   \| \Falg \|_{\cAbl^k} \| \tFm \|_{\cELbl^k}  \| \Falg \|_{\cALel^k}  \\
& \les_k  (   \| \tFm \|_{\cEbl^k}  +  \| \tFM \|_{\cEbl^k} 
+ \| \Falg \|_{\cAbl^k} )   \la (- \cB_1 ) \Falg,  \Falg \ra_{\cAel^k } 
 +   \| \Falg \|_{\cAbl^k} \| \tFm \|_{\cELbl^k}  \| \Falg \|_{\cALel^k} 
\eal
\]
We complete the proof.
\end{proof}

\subsection{Linear terms}
Now we turn to the remaining linear terms. Starting with $\dc$, we first show the following $L ^2$ estimates.

\begin{lemma} \label{lem:dsdTalg}
Let $\gamma>1$. 
For any $\ell \geq 0, \eta \in \R$ and $\ups > 0$, we have 
\begin{align*}
    \left| \ang*{\dc \Falg, \Falg} _{\cYel} \right| 
    & \le
    C_{ \ell, \eta, \ups} \es^{\sLam} \|\Falg\|^2_{\cYel} + \frac{\ups \es^{\sLam}}{ \es} \|\Falg\|^2_{\cALel}.
\end{align*} 
\end{lemma}

\begin{proof}

Recall $\dc$ given in \eqref{def: dc}.
\begin{align}
    \label{eq:tran_log_cs}
    \dc = -\f32 \left(
        (\pa _s + \cT) \log \cs - \bcv
    \right) = -\f32 \left(
        \Rc - \f13 \nabla \cdot \bu + \vc \cdot \nabla \cs
    \right),
\end{align}
using $V = \bu + \cs \vc$ and the error term $\Rc$ defined in \eqref{def: Rc}.
By Lemma \ref{lem: cutoff_error}, for any $|\alpha|\ge 0$, we have 
$$
|D^\alpha \Rc| \les _{\al} \ang{X}^{-r}\one_{\{|X|\ge \rs \}} .
$$ 
Using Lemma \ref{lem:profile}, we bound 
$$
|D^\al \na \cdot \bu| \les _\al \ang{X}^{-r}, \qquad 
|D ^\al \na \cs| \les _\al \ang{X}^{-r}.
$$
Combining the above estimates, we prove 
\begin{align}
    \label{eqn: Dk-dc-bound}
    |D ^{k} \dc| \les _k O (\ang{\vc}\ang{X}^{-r} ).
\end{align}
Therefore, we have 
\begin{align*}
    \left| \ang*{\dc \Falg, \Falg} _{\cYel} \right|
  \les \iint \ang{X}^\eta  \ang{\vc}^{\ell}\Falg^2  \ang{\vc}\ang{X}^{-r} \dX\dV.
    \end{align*}
Now we use \eqref{eq:interp_V:a} in Lemma \ref{lem:V/X}, which yields for  $\gamma>1$ the following bound: 
\begin{align*}
\iint \ang{X}^\eta \ang{\vc}^{\ell}\Falg^2 \ang{\vc}\ang{X}^{-r} \dX\dV & \le \iint \ang{X}^\eta \ang{\vc}^{\ell}\Falg^2 \es^{\sLam} ( \ups \es^{-1} \Lam_0  + C_\ups) \dX\dV
\\
&= 
  \f{\ups \es^{\sLam}}{\es} \| \Lam _0 ^\ff12 \Falg \| _{\cYel} ^2 + C_\ups \es^{\sLam} \| \Falg \| _{\cYel} ^2.
\end{align*}
Note that $\| \Lam _0 ^\ff12 \Falg \| _{\cYel} \le \| \Falg \| _{\cALel}$ by the definition \eqref{eq:coer_coe} and \eqref{def: cALel}.
\end{proof}

\begin{lemma} \label{lem:commLogcs-alg} 
For $\gamma>1$  and any $k\geq 0, \eta \in \R, \ell \geq 0$,  $\ups > 0$, 
$|\al| + |\b| = k$,  we have the following estimate: 
\begin{align*}
 \int \ang{X} ^\eta \ang{\vc}^\ell D^{\alpha,\beta} (\Falg) D^{\alpha,\beta} (\dc \Falg) \dV \dX
& \leq 
 C_{k, \ell, \eta, \ups}   \es^{  \sLam } \| \Falg \|_{\cAel^k}^2  +  \ups  \es^{  \sLam - 1 } \| \Falg \|_{\cALel^k}^2  . 
\end{align*}
In particular, 
\begin{align*}
    \left| \ang*{\dc \Falg, \Falg} _{\cAel ^k} \right| \le C_{k, \ell, \eta, \ups}   \es^{  \sLam } \| \Falg \|_{\cAel^k}^2  +  \ups \es^{  \sLam - 1 } \| \Falg \|_{\cALel^k}^2  . 
\end{align*}
\end{lemma}

\begin{proof}
Fix $\al , \b$ with $|\al| + |\b| = k$. Leibniz's rule implies
\begin{align*}
    |D^{\al, \b} \left(\dc \Falg\right)| \les _k |D ^{\le k} \Falg| \cdot |D ^{\le k} \dc| \les _k \ang \vc \ang X ^{-r} |D ^{\le k} \Falg|,
\end{align*}
using \eqref{eqn: Dk-dc-bound}. Then for any $\ups > 0$, Cauchy-Schwarz inequality, 
the pointwise interpolation \eqref{eq:interp_V:a}, we have
\begin{align*}
    I &\teq \iint 
    \ang{X} ^\eta \ang{\vc}^\ell D^{\alpha,\beta} (\Falg) D^{\alpha,\beta} (\dc \Falg) \dV \dX
\\
& \les_k  \iint \ang{X}^\eta \ang{\vc}^\ell \frac{\ang{\vc}}{ \ang{X}^r} \;  |D^{\alpha,\beta} (\Falg)| |D^{\leq k} (\Falg)| \dV \dX
\\
& \les_k   \iint \ang{X}^\eta \ang{\vc}^\ell \frac{\ang{\vc}}{ \ang{X}^r} |D^{\leq k} \Falg |^2 \dV \dX
\\
& \les_k   \iint \ang{X}^\eta \ang{\vc}^\ell \es^{\sLam} ( \ups \es^{-1} \Lam_0  + C_\ups) |D^{\leq k} \Falg |^2 \dV \dX.
\end{align*}
Using the $\cAel, \cALel$-norms \eqref{def: cAel}, \eqref{def: cALelk}, the functional interpolation inequalities  \eqref{ineq:interp-deriv} 
and \eqref{eq:interp_cALel},  we further bound 
\[
I \leq C_{k, \ell,\eta}  \big(  C_{\ups}   \es^{  \sLam } \| \Falg \|_{\cAel^k}^2  +  \ups  \es^{  \sLam - 1 } \| \Falg \|_{\cALel^k}^2  \big)  .
\]
Since $\ups>0$ is arbitrary, changing  $  \ups \to C_{k, \ell, \eta}^{-1} \ups$ concludes the proof of the $D ^{\al, \b}$ estimate. We can conclude the proof by adding the $L ^2$ part of $\cAel ^k$ from Lemma \ref{lem:dsdTalg} as in the proof of Lemma \ref{lem:Z-tau}. We omit the details.

\end{proof}

Finally, we handle $\cM ^\ff12 \dcm \tFm$.

\begin{lemma}\label{lem:dabdM}
Recall $\om$ from \eqref{def: om} and $\cM = \mu(\vc)$.  For any $|\al| + |\b| = k$ and any $\ell \ge 0, \ups_k > 0$, we have  
\beq\label{eq:dabdM_est1}
\bal
\int \ang{X}^\eta & \left \langle \ang{\vc}^\ell D^{\alpha,\beta} \Falg , - D^{\alpha,\beta}[\mu(\vc)^{1/2} \dcm  \tFm]  \right\rangle_{L^2(V)} \dX 
\\
&\leq C_k
 \es^{ \f{1-\om}{2(1 + \om) } } \| \tFm \|_{\cELel^k} 
 \B(\ups_k 
 \es^{-1} \| \Falg \|_{\cALel^k}^2 + \| \Falg \|_{\cA_{\eta,\ell}^k}^2
\B)^{1/2}.
\eal
\eeq

In particular, we have 

\beq\label{eq:dabdM_est2}
  \B| \ang{\cM^{1/2} \dcm \tFm, \,\, \Falg}_{\cAel^k} \B|
\leq C_{k, \ell}
 \es^{ \f{1-\om}{2(1 + \om) } } \| \tFm \|_{\cE_{\Lam, \eta, \ell }^k} 
 \B( \ups_k
 \es^{-1} \| \Falg \|_{\cALel^k}^2 + \| \Falg \|_{\cA_{\eta,\ell}^k}^2
\B)^{1/2}.
\eeq

\end{lemma}

\begin{proof}
We recall useful estimates from Lemma \ref{lem:H_deri} for $\mu^{1/2}(\vc)$ 
and \eqref{eqn: Dab-dcm-bound} for $\dcm$ and \eqref{eq:dec_S} for $\cs$:
\begin{align*}
  |D^{\alpha,\beta} \mu^{1/2}(\vc)| \le \ang{\vc}^{2|\alpha| + | \beta|}\mu^{1/2}(\vc),
\qquad
  |D^{\alpha,\beta}\dcm | \le \ang \vc^{3} \ang X^{-r} \les  \cs  \ang{\vc}^{3} \ang{X}^{-1}.
\end{align*}
For any $N \geq 0$, these estimates imply that 
$$
\ang{\vc}^{\ell} D^{\alpha,\beta}[\mu^{1/2}(\vc) \dcm  \tFm]  \les_N \cs 
\ang X^{-1} \ang \vc^{-N} |  D^{\leq k} \tFm | .
$$
Using \eqref{eq:cs_iden1} and Young's inequality, we bound 
\[
 \cs \ang X^{-1} 
 \les \cs^{ (\g+3) \f{1}{1 + \om} },
 \quad  \cs^{(\g+3) \cdot \f{1-\om}{1 + \om}}
  \les  (\f{1}{\es} \cs^{\g+3} + 1 ) \es^{ \f{1-\om}{1 + \om} } .
\]
Let $k = |\al| + |\b|$. Consequently, using (\ref{eq:interp_X1}), (\ref{ineq:interp-deriv}),  
$\Lam \gtr \cs^{\g+3} \ang \vc^{-3}$  and Cauchy-Schwarz inequality yield 
\begin{align*}
 I \teq & \int \ang{X}^\eta  \left \langle \ang{\vc}^\ell D^{\alpha,\beta} (\Falg) , - D^{\alpha,\beta}[\mu(\vc) \dcm  \tFm]  \right\rangle_{L^2(V)} \dX 
\\
& \leq C_k   
 \iint \ang{X}^\eta \cs^{  (\g+3) \f{1}{1+ \om}} \ang \vc^{-N} |D^{\alpha, \beta} (\Falg)| |D^{\leq k}(\tFm)| \dX\dV  \\
 & \leq C_k  
 \B( \int \ang X^{\eta} \cs^{  (\g+3) \f{1-\om}{1 + \om}  } 
 | D^{ k } \Falg |^2 \dX \dV
\B)^{1/2} \| \tFm \|_{\cELe^k}  
\\
& \leq C_k \es^{ \f{1-\om}{2(1 + \om) } } \| \tFm \|_{\cELe^k} 
 \B( \int \ang X^{\eta} 
 (\f{\ups_k}{\es} \cs^{\g+3} + 1 )  
 | D^{ k } \Falg |^2 \dX \dV
\B)^{1/2}.
\end{align*}
Using the $\cA$-norm \eqref{def: cAel}, we prove \eqref{eq:dabdM_est1}
\[
\bal
I 
& \leq C_{k, \ell} \es^{ \f{1-\om}{2(1 + \om) } } \| \tFm \|_{\cELel^k} 
 \B(\ups_k   
 \es^{-1} \| \Falg \|_{\cALel^k}^2 + \| \Falg \|_{\cA_{\eta,\ell}^k}^2
\B)^{1/2} .
\eal
\]
Applying \eqref{eq:dabdM_est1} with $\al=\b = k=0$ and any $\ell_1$, we yield
\beq\label{eq:dabdM_est3}
\B| \int \ang{X}^\eta  \left \langle \ang{\vc}^\ell_1  \Falg , -  [\mu(\vc)^{1/2} \dcm  \tFm]  \right\rangle_{L^2(V)} \dX  \B| 
\leq C_k 
 \es^{ \f{1-\om}{2(1 + \om) } } \| \tFm \|_{\cE_{\Lam, \eta, \ell_1}} 
 \B(\ups_k 
 \es^{-1} \| \Falg \|_{\cA_{\Lam, \eta, \ell_1}}^2 + \| \Falg \|_{\cA_{\eta,\ell_1} }^2
\B)^{1/2}.
\eeq

Now, we fix $\ell, k$. Combining \eqref{eq:dabdM_est1} with (a) any $|\al| + |\b| = k$ and $\ell$,
(b) \eqref{eq:dabdM_est3} with  $\ell_1 = (k+1)\ell$ ,
and (c) \eqref{eq:dabdM_est3} with  $\ell_1 = \ell_0$, 
we prove \eqref{eq:dabdM_est2}.
\end{proof}

\section{Construction of blowup solutions}\label{sec:solu}

In this section, we prove Theorem \ref{thm:blowup} by constructing a global solution
to the self-similar Boltzmann equation \eqref{eqn: self-similar-boltzmann} in
the vicinity of the local Maxwellian \(\cM\) defined in
\eqref{def: Maxwellian-1}. We build on  the fixed-point construction of
 of \cite[Section~9]{BCGJVY26}, while retaining the exponential--algebraic
decomposition required by the non-cutoff Boltzmann operator.  Throughout this
section, \(\kk\) is the regularity index chosen in \eqref{def:kk}, and \(\cK_{\kk}\) is the compact operator constructed in 
\eqref{def:kk} or Proposition \ref{prop:compact} with $k= \kk$. Implicit constants 
in this section  may depend on \(\etau,\etab\), and $\kk$, and we omit their dependences 
for simplicity.

\subsection{Decomposition of the solution}

Let \(F\) denote the nonlinear solution of
\eqref{eqn: self-similar-boltzmann}.  We use the decomposition established in
\eqref{eq:full_system}:
\begin{equation}\label{eq:non_decomp}
  F
 = \cM + \hFalg + \hFexp
  =\cM+\cs^{-3/2}\Falg
   +\cs^{-3/2} \mu(\vc)^{1/2}\bigl(\tFm+\tFM\bigr),
  \qquad
  \tFM=\cFM(\tw),
  \qquad
  \tFexp=\tFm+\tFM .
\end{equation}
Here \(\tFm=\cPm\tFexp\), \(\tFM=\cPM\tFexp\), and
\(\tw=(\tu,\tp,\tb)= \cFE( \td F) \) is defined in \eqref{def: trho-tu-tp-tb}
and \eqref{def: cFE-cFM}. We further decompose the perturbation as
\bseq\label{eq:init}
\begin{equation}
  \tw=\tw_1+\tw_2,
  \qquad
  \tFM=\tFMa+\tFMb,
  \qquad
  \tFMa:=\cFM(\tw_1),
  \quad
  \tFMb:=\cFM(\tw_2).
\end{equation}
with \footnote{ We emphasize that the $\td \cdot_1$ or $\td \cdot_2$ sub-index denote different parts of the perturbation, they  {\em do not represent} Cartesian coordinates.}
\[
  \tu = \tu_1 + \tu_2, \quad  \tp = \tp_1 + \tp_2, \quad \tb = \tb_1 + \tb_2 ,
\]
so that 
\beq
\bga
F   = \cM + \hFalg +  \cs^{-3/2} \mu(\vc)^{1/2} ( \tFm + \tFMa + \tFMb ), 
\quad \Fexp = \tFm + \tFMa + \tFMb,  \\
   \tw_i = (\tu_i, \tp_i, \tb_i) , 
   \quad  F_{M, i} = \cFM( \tw_i ) , 
  \quad i = 1, 2 .
  \ega
\eeq
\eseq

We split the equation \eqref{eqn: macro-part} as the equation of $\tw_1$ and $\tw_2$:
\begin{subequations}\label{eq:non_W}
\begin{align}
  \partial_s\tw_1
  &=(\cLEs-\cK_{\kk})\tw_1
    +(\cLEs-\cLE)\tw_2
    -\bigl(\cbI_1(\tFm),\cI_2(\tFm),-\cI_2(\tFm)\bigr)
  \notag\\
  &\quad
   +\cFE \big[   \frac1{\es}\cM^{-1/2}\cK _1(\Falg)
      +\dcm\tFm-\cMM^{-1/2}\RM \big],
    \label{eq:non_W:a}\\
  \partial_s\tw_2
  &=\cLE\tw_2+\cK_{\kk}\tw_1, 
    \label{eq:non_W:b}
\end{align}
respectively. 
The microscopic and algebraic components satisfy the same equation as 
\eqref{eqn: micro-part}, \eqref{eqn: alg-part}
\begin{align}
  \partial_s\tFm
  &=\Lmic\tFm
    -\cPm\!\left[(V\!\cdot\!\nabla_X+2\dcm+\td d_{\cM})\tFM\right]
    +\frac1{\es}\cPm\!\left(\cM^{-1/2}\cK _1(\Falg)\right)
  \notag\\
  &\quad
    +\frac1{\es}\cN(\tFexp,\tFexp)
    -\cPm(\cMM^{-1/2}\RM),
    \label{eq:non_W:micro-exp}\\
  \partial_s\Falg
  &=\Lalg\Falg-\cM^{1/2}\dcm\tFm
    +\frac{\cs^{-3/2}}{\es} \cQnon ,     \label{eq:non_W:micro-alg} \\
    \cQnon  & = \cs^{-3/2}[ \cQ (  \Falg, \Falg) 
    + \cQ (\cM^{1/2}\Fexp ,  \Falg) 
    +  \cQ (\Falg, \cM^{1/2}\Fexp ) ] , \notag 
\end{align}
\end{subequations}
where $\Lmic$ and $\Lalg$ are defined in \eqref{def: Lmic} and \eqref{def: Lalg}, 
respectively.

Let us clarify the definitions of the operators and functions in \eqref{eq:non_W}. 
The operators $\cK_\kk, \cI_i, \cLE$, $\cLEs,  \Lmic$ are linear. 
We define $\cK_\kk$ \eqref{def:kk} in Proposition~\ref{prop:compact} with parameter $\xeta$, $\cI_1, \cI_2$ in \eqref{def: cI1-cI2}, $\cLEs$ in \eqref{def: cLEs}, $\cLE$ in \eqref{eq:lin_euler_limit} with 
\[
  \cLEs = (\cLUs, \cLPs, \cLBs),
  \quad \cLE = (\cLU, \cLP, \cLB), 
\]
and $\cT$ in \eqref{def: cT}. The error terms $\Ru, \Rrho, \RM$ in \eqref{eq:non_W} are defined in \eqref{def: Ru-Rp} and \eqref{def: eM}. By definition and the system \ref{eq:full_system},  a global solution $\tw_1, \tw_2, \tFm, \Falg$ of \eqref{eq:non_W} provides via \eqref{eq:init} a global solution $F$ of \eqref{eqn: self-similar-boltzmann}. 

 There are a few important advantages to the decomposition
\footnote{
Similar decompositions have been used for blowup analysis in incompressible Euler equations
\cite{ChenHou2023a,ChenHou2023b}, compressible Euler equations \cite{chen2024Euler,chen2024vorticity}, 
and Landau equation \cite{BCGJVY26}.
}
 \eqref{eq:init} and \eqref{eq:non_W}. First, the part $\tw_2$, which is used to capture unstable parts, is almost decoupled from the equations of $\tw_1$ \eqref{eq:non_W:a} 
 with a small error $(\cLEs - \cLE) \tw_2$ (see Proposition \ref{prop:error_diff}) and $\tFm, \Falg$ \eqref{eq:non_W}  at the linear level, and so we can obtain decay estimates for $\tw_1$, $\tFm, \Falg$ directly using energy estimates and the dissipative estimate of $\cLEs -\cK_{\kk}$ (see ~\eqref{eq:dissip}) and of the linearized operators in \eqref{eq:non_W}, 
 without appealing to semigroups. Second, by applying energy estimates on $\tw_1$ and $\tFm, \Falg$, we can estimate the time-dependent linear operators in \eqref{eq:non_W:a},  \eqref{eq:non_W:micro-exp}, and \eqref{eq:non_W:micro-alg}.
Third, we can obtain a representation formula (and an estimate) for $\tw_2$ by using Duhamel's formula 
\cite{ChenHou2023a,chen2024Euler,chen2024vorticity,BCGJVY26}
\footnote{
In general, the projections $\pis, \piu$ can lead to a complex-valued solution. 
We restrict to the real part of the semigroup  so that $\tw_2$ is real. 
}
: 
\bseq\label{eq:W2_form}
\begin{align}
\tw_2(s) 
& := \tw_{2,{\mathsf s}}(s) -\tw_{2, {\mathsf u}}(s) + \operatorname e^{s \cLE}\Bigl(\tw_{2, {\mathsf u}}( 0 ) \bigl(1 - \chi\bigl(\tfrac{y}{8 R_{\xeta}}\bigr) \bigr) \Bigr), 
\label{eq:W2_form:a}\\
\tw_{2, {\mathsf s}} (s) 
& :=  \Re \int_{0}^s \operatorname e^{(s - s^\prime) \cLE} \pis \cK_\kk( \tw_1 )(s^\prime) \ds^\prime,  
\label{eq:W2_form:b} \\
\tw_{2, {\mathsf u}} (s) 
& :=  \Re  \int_s^{\infty} \operatorname e^{-(s^\prime-s)\cLE} \piu \cK_\kk( \tw_1 )(s^\prime) \ds^\prime ,
\label{eq:W2_form:c}
\end{align}
where $\chi$ is a smooth radial cutoff function with $\chi(y) = 1$ for $|y| \leq 2/3 $, and $\chi(y) = 0$ for $|y| \geq 1$, and $R_{\xeta}$ is the parameter determined in Theorem \ref{thm:coer_est}, $\piu$ is the spectral projection from $\cXC^{2\kk}$ to $\cX_{\mw{un}}^{2 \kk}$ (see~\eqref{eq:dec_X}-\eqref{eq:dec_Xu}) and $\pis := {\rm Id} - \piu$.

It is not difficult to see that \eqref{eq:W2_form} solves \eqref{eq:non_W:b} with initial data taken as 
\begin{equation}
\tw_{2, \init} 
= - \tw_{2,{\mathsf u}}( 0 ) \chi\bigl(\frac{y}{8 R_4}\bigr)
=-\chi\bigl(\frac{y}{8 R_4}\bigr)
\Re
\int_{ 0}^{\infty} \operatorname e^{- s^\prime \cLE} \piu \cK_\kk( \tw_1) (s^\prime) \ds^\prime.
\label{eq:W2_form:d}
\end{equation}

\eseq

The detailed representation \eqref{eq:W2_form} shows that $\tw_2$ is computed as a function of 
$\tw_1$; for later purposes it is useful to codify this relation as a map, $\cA_2$, and to denote
\begin{equation}  
\cA_2(\tw_1)  :=
\mbox{Right Hand Side of }\eqref{eq:W2_form:a}
.
\label{def:A2} 
\end{equation}

\subsubsection{Functional setting and parameters}

In the rest of this section, we consider power $\eta = \etab$ defined in \eqref{def: etab} or $\eta = \etau$ satisfying \eqref{eq:eta_constraint}:
\beq\bal\label{wg:X_power_recall}
    \etab &= - 3 + 6 (r-1), & 4 \om \cdot r < \etab - \etau < \f{(1 + \om) r}2.
\eal\eeq

We introduce the spaces $\cV^{2 \kk + 4}$, which are used for closing nonlinear estimates. Our goal is to perform both weighted $H^{2 \kk}$ and weighted $H^{2 \kk + 4}$ estimates on \eqref{eq:non_W}, using the {\em same compact operator} $\cK_\kk$ and the {\em same projections} $\Pi_{\mathsf s}, \Pi_{\mathsf u}$ appearing in~\eqref{eq:non_W} and~\eqref{eq:W2_form}; that is, we do not wish to change $\cK_\kk$ into $\cK_{\kk+2}$ for the weighted $H^{2 \kk + 4}$ bound.

Recall the parameter $\lam_1 < \lame$ chosen in \eqref{eq:eta_constraint}. For some $\vpi^{\prime}_{\kk+1,\etau} > 0$ to be chosen sufficiently large,  using Theorem~\ref{thm:coer_est}, Proposition~\ref{prop:compact} (which in particular gives that $\cK_\kk : \cXu^{0} \to \cXu^{2 \kk+ 6}$), and the fact that by definition we have $\|\cdot\|_{\cXu^0} \les_{n, \etau} \|\cdot\|_{\cXu^n}$, we obtain 
\begin{align*}   
& \vpi_{\kk+1, \etau}^{\prime} \la  (\cL_{E,s} - \cK_\kk) f , f \ra_{\cXu^{2\kk}}   +  \la  (\cL_{E, s} - \cK_\kk) f , f \ra_{\cXu^{ 2\kk+4  }}  \\
 &\quad \leq - \lame  \vpi_{\kk+1, \etau}^{\prime} \| f \|_{\cXu^{2\kk}}^2 
 +  \bigl( \la \cL_{E, s} f , f \ra_{\cXu^{2\kk + 4}}   
 + \| \cK_\kk f \|_{\cXu^{2\kk+ 4 }} \| f \|_{\cXu^{2\kk+ 4}}\bigr )  \\
 &\quad \leq 
 -\lame \vpi_{\kk + 1, \etau}^{\prime} \| f \|_{\cXu^{2 \kk}}^2 
 +  \bigl( - \lame \| f \|_{\cXu^{2\kk+ 4} }^2 +  C_{\kk, \etau} \|f\|_{\cXu^0}^2 + C_{\kk, \etau} \|f\|_{\cXu^0} \|f\|_{\cXu^{2\kk +4}} \bigr)
  \\
 &\quad \leq 
 - \lam_1 \bigl(  \vpi_{\kk+1, \etau}^{\prime}  \| f \|_{\cXu^{2\kk} }^2  +  \| f \|_{\cXu^{2\kk+ 4}}^2 \bigr)
 +
 \bigl(- (\lame - \lam_1) \vpi_{\kk+1, \etau}^{\prime} + 
C_{\kk, \etau, \lam_1}
 \bigr)
 \| f \|_{\cXu^{2\kk} }^2,
\end{align*}
for all $f \in \{ \WW \in \cXu^{2\kk+4} \colon \cL_{E, s} \WW \in \cXu^{2\kk+ 4}\}$.
Choosing $ \vpi^{\prime}_{\kk+1, \etau} >0 $ large enough in terms of $\kk, \etau$ and $\lame$, so that 
$ - (\lame - \lam_1) \vpi_{\kk+1, \etau}^{\prime} + 
C_{\kk, \etau, \lam_1} < 0 $, 
we obtain the coercivity estimate
\begin{align*}
\vpi_{\kk+1 ,\etau}^{\prime} \la  (\cL_{E, s} - \cK_\kk) f , f \ra_{\cXu^{2\kk}}   + \la  (\cL_{E, s} - \cK_\kk) f , f \ra_{\cXu^{2\kk+ 4}} 
\leq  
-\lam_1 \bigl(   \vpi_{\kk+1, \etau}^{\prime}   \| f \|_{\cXu^{2\kk}}^2  + \| f \|_{\cXu^{2\kk + 4}}^2 \bigr)
.
\end{align*}

In light of the above coercive bounds, with $\vpi_{\kk+1, \etau}^{\prime} >0$ chosen as above, we  define the Hilbert spaces $\cV^{2 \kk+ 4}\subset \cXu^{2\kk + 4}$ according to the inner products
\begin{subequations}
\label{norm:V}
\begin{align}
&\la f, g \ra_{\cVu^{2\kk+4}} 
:= \la f, g \ra_{\cXu^{2\kk+4}}   
+ \vpi_{\kk+1, \etau}^{\prime} \la f , g \ra_{\cXu^{2\kk}}, \;\;\; \| f \|_{\cVu^{2 \kk + 4}}^2 = \la f , f \ra_{\cVu^{ 2\kk + 4}} ,  
\end{align}
To simplify later derivation, %
for $\etab$, we use the same norm by choosing $\vpi_{\kk+1, \etab}' = 0$:
\beq
\la f, g \ra_{\cVb^{2\kk+4}} 
:= \la f, g \ra_{\cXb^{2\kk+4}}   
+ %
0 \cdot \la f , g \ra_{\cXb^{2\kk}}, 
\quad  \cVb^{2\kk+4} = \cXb^{2\kk+4 } \, .
\eeq
\end{subequations}

We obtain with $\lam_1$ determined in \eqref{eq:eta_constraint} that 
\beq\label{eq:coer_Vk}
  \la (\cL_{E, s} - \cK_\kk ) f , f \ra_{\cVu^{2 \kk+ 4}} \leq - \lam_1 \| f\|^2_{ \cVu^{ 2\kk + 4 }}, \;\;\; 
\eeq
for all $f \in \{ (\UU, P, B) \in \cXu^{2\kk +4} \colon \cL_{E, s}(\UU, P, B) \in \cXu^{ 2 \kk +4}\}$.
Estimate~\eqref{eq:coer_Vk} shows that we can use the same compact operator $\cK_\kk$ to simultaneously obtain coercivity estimates in weighted $H^{2\kk+4}$ and weighted $H^{2\kk}$ spaces. Moreover, we have the following equivalence.

\begin{lemma}\label{lem:norm_equiv_XZ}
For $f \in \cXe^{2\kk+ 4}$ and $\eta \in \{ \etau, \etab\} $, we have 
\[
  \| f \|_{\cXe^{2\kk+4}} \les  \| f \|_{\cVe^{2\kk+4}} \les   \| f \|_{\cXe^{2\kk+4}} .
\]
\end{lemma}

\paragraph{Parameters}

Note that we have fixed $\etau, \etab$ and the regularity parameter $\kk \geq \kkl$. We recall from 
\eqref{eq:eta_constraint}, \eqref{eq:eta_constraint}, \eqref{eq:W2_form} 
and~\eqref{eq:coer_Vk}, that the decay rates $
 \lame,  \lam_{\st}, \lam_{\un}$, and $\lam_1$  are given by
\beq\label{eq:decay_para}
\qquad 
(\f{2}{3} - \ssa ) \om
<
 \lam_{\st} < \lam_{\un} < \f{2}{3} \om , \quad \om <  \lam_1 < \lame .
\eeq

Since $\kk$ is fixed, we treat constants depending on $\etau, \etab, \kk$ as absolute constants. We will only use parameters $\lam_{\st}, \lam_{\un}$ in Lemmas \ref{lem:decay_Km} and \ref{lem:A2} for the semigroup estimates. 
We use $\lame$ for the energy estimates.

\subsection{Nonlinear stability and the proof of Theorem~\ref{thm:blowup}}\label{sec:non_stab}

We have the following nonlinear finite co-dimension stability results.

\begin{theorem}[Nonlinear stability] \label{thm:non}
Let $\kk$ be the regularity index chosen in \eqref{thm:coer_est} 
and $\ssa$ be as in \eqref{eq:idea_size}. There exists a sufficiently small $\d > 0$ such that
for any initial perturbation $\tw_{1,\init} = (\tu_{1 }(0), \tp_{1}(0), \tb_{1}(0) )$ 
and $ F_{ \mf{m} , \init } = \tFm( 0 ), F_{\mf{alg}, \init}
= F_{\mf{alg}}(0) $  which are {\em smooth} enough
\footnote{
We require the $\cX^{2\kk+ 6}$-regularity of $\tw_{1,\init}$, a space stronger than $\cXb^{2\kk + 4}$, in order to obtain the local-in-time existence of a $\cX^{2\kk + 6}$-solution (see 
Theorem \ref{thm:LWP}); in turn, this allows us to justify a few estimates, e.g.~
\eqref{eq:coer_est} for $\tw_1$ which requires $\cLEs(\tw_1) \in \cX^{2\kk+ 4}$. Note that this regularity requirement is only \textit{qualitative}, and we only use Theorem~\ref{thm:non} with an $C^{\infty}$ initial perturbation (see~\eqref{eq:non_init}) in order to prove Theorem~\ref{thm:blowup}. The {\em quantitative} assumption on the initial data is given by~\eqref{eq:IC:small}.
} 
to ensure $\tw_{1, \init} \in  \cXb^{2 \kk + 6}, F_{\mf{m}, \init} \in  \cEbl^{2 \kk + 6}, F_{\mf{alg}, \init} \in \cAbl^{2 \kk + 6}  $ 
\footnote{
Since $\etau < \etab$, using Lemma \ref{lem:interp_XV} and the definition of $\cEe^k$ in \eqref{def: cYe}, we also obtain $\tw_{1, \init} \in \cX^{2\kk+ 6}_{\etau}, \td F_{m ,\init} \in \cEu^{2\kk+ 6}$.
}
and {\em small} enough to ensure
\begin{equation}\label{eq:IC:small}
\bal 
\| \tw_{1, \init} \|_{ \cXu^{2\kk+4} } 
+ \|   F_{\mf{m} ,\init} \|_{\cEul^{2\kk+4}} 
+ \d^{-1}\| F_{\mf{alg}, \init} \|_{\cAul^{2\kk+4}}
& < \d^{1/2 }, \quad 
\| \tw_{1, \init} \|_{ \cXu^{2\kk} }  < \d^{2/3 + 2 \ssa},   \\
\| \tw_{1, \init} \|_{ \cXb^{2\kk+4} } 
 + \|   F_{\mf{m} ,\init} \|_{\cEb^{2\kk+4}}
 + \| F_{\mf{alg}, \init} \|_{\cA_{\etab,\ell }^{2\kk+4}}
 & < \d^{2 \ssa}  , 
\eal 
\end{equation} 
there exists a global solution $\tw_1$ to \eqref{eq:non_W:a} with initial data $\tw_{1, \init}$, a global solution $\tw_2$ to \eqref{eq:non_W:b}, and global solutions $(\tFm,\Falg)$ to \eqref{eq:non_W:micro-exp},\eqref{eq:non_W:micro-alg} satisfying
\begin{subequations}
\label{eq:solu_small}
\begin{align}
\| \tw_1(s) \|_{\cXu^{2\kk+4} }
+ \| \td F_{m}(s) \|_{\cEu^{2\kk+4} }
+\es^{-3/4}\|\Falg(s)\|_{\cAul^{2\kk+4}}
&\les  \es^{1/2 - \ssa},  \label{eq:solu_small:a}\\
  \| \tw_1(s) \|_{\cXu^{2\kk}}  & <  \es^{2/3} ,  
 \label{eq:solu_small:b}   \\
  \|  \tw_2(s)  \|_{\cXu^{2\kk+6}} & \les \es^{2/3-\ssa} ,
\end{align}
\end{subequations}
and the smallness bound 
\begin{align}
 \| \tw_2( 0) \|_{ \cEb^{ n}  } &  \les_n \d^{2/3 }  , \label{eq:solu_small:W2} \\
 \| \tw_1(s) + \tw_2(s) \|_{ \cXb^{2\kk+4} }
 +\| \tFm(s)  \|_{\cEbl^{2\kk+4}}
 +   \|\Falg(s)\|_{\cAbl^{2\kk+4}}
 & \les \d^{\ssa}, 
 \label{eq:small_Yeta}
\end{align}
for all $s\geq 0$ and $n \geq 0$. We emphasize that we cannot {\em prescribe} the initial data $
\tw_{2, \init} = \tw_2(0)=  (\tu_{2}(0),\tp_{2}(0), \tb_{2}(0))$; rather, this data is constructed via \eqref{eq:W2_form} (simultaneously with $\tw_1$) to lie in a finite-dimensional subspace of $\cXu^{2\kk + 4}$.
\end{theorem}

It is important to obtain extra smallness for the lower order norm  $\| \tw_1 \|_{ \cXu^{2\kk} }$ 
 compared to estimate of the top order norm \eqref{eq:solu_small:a}. See the motivation in \hyperref[sec: step6]{\itshape \underline{Step 6}} in Section \ref{sec:idea}.

\begin{remark}[Exponential decay estimates]\label{rem:critical_no_decay}
We establish temporal exponential decay estimates of perturbation only in norms with faster-decaying weights, 
e.g. norms $\cXu^{2\kk}, \cEu^{2\kk}, \cAul^{2 \kk}$ with parameter $\etau$, rather than $\etab$. Note that $\etau < \etab$. 
In the norm $\cXb^{2\kk}, \cEb^{2\kk}, \cAbl^{2\kk}$ with parameter $\etab$, we prove smallness instead of
temporal decay estimates. See the motivation in \hyperref[sec: step1]{\itshape \underline{Step 1}} in Section \ref{sec:idea}.
\end{remark}

\begin{remark}[Initial data]\label{rem:data}

The initial data
$F_{\iin}=\cM+\cs^{-3/2}\Falg(0)
+\cs^{-3/2} \mu(\vc)^{1/2}(\tFm(0)+\cFM(\tw_1(0)+\tw_2(0)))$ is obtained from Theorem~\ref{thm:non} and the decomposition~\eqref{eq:init} at time $s= 0$. In light of Theorem~\ref{thm:non}, we identify the space $X_2, X_3$ mentioned in Remark~\ref{rem:initial:data:set} with an open ball in the weighted Sobolev space $\cEbl^{2\kk+4}, \cAbl^{2\kk+4}$ defined in \eqref{def: cEel}, \eqref{def: cAel}, respectively. On the other hand, the space $X_1$ mentioned in Remark~\ref{rem:initial:data:set} consists of functions which are given as the sum of an element $\tw_1$ which lies in open ball in the weighted Sobolev space $\cXb^{2\kk+4}$ (see definition \eqref{def: cXek}) and the element 
$\tw_2$ constructed in \eqref{eq:W2_form:d}, which lies in a finite-dimensional subspace of $\cXb^{ 2\kk+ 6}$. 
From \eqref{eq:init_sm} in the proof of Theorem \ref{thm:blowup}, one can construct a finite co-dimension set of positive initial data $F_{\iin}$.
\end{remark}

We defer the proof of Theorem \ref{thm:non} to Sections \ref{sec:fix_pt_setup}\,-\,Section 
\ref{sec:compact_closed}. Based on Theorem \ref{thm:non}, 
we use an argument similar to those in \cite{BCGJVY26} to prove Theorem \ref{thm:blowup}. 
While the argument is similar, for completeness, we present the complete proof.

\begin{proof}[Proof of Theorem \ref{thm:blowup}]

The proof of Theorem \ref{thm:blowup} consists of a few steps. First, we construct initial perturbation $\tw_1, \tFm, \Falg$ satisfying the assumptions in Theorem \ref{thm:non} and the initial data $F_{\iin}$ satisfying assumptions in Theorem \ref{thm:blowup}. Then we use the estimates of the perturbation from Theorem \ref{thm:non} to prove the regularity and limiting behaviors of the blowup solution in Theorem \ref{thm:blowup}.

\paragraph{Step 1: Initial data}

Recall from \eqref{eq:non_decomp} that the initial data are given by 
\[
    F_{\msf{in}} 
  =\cM+\cs^{-3/2}  \Falgin
   +\cs^{-3/2} \mu(\vc)^{1/2} ( F_{\mw{m}, \init} + F_{\mf{M}, \init } ),
    \quad 
    F_{ \mf{M}, \init } = \cFM( \tw_{\init} ) = \cFM( \tw_{1,\init} + \tw_{2, \init} ) ,
\]
with $\tw_2$ determined by \eqref{eq:W2_form} implicitly. 
From Theorem \ref{thm:non}, we can prescribe  arbitrary micro-perturbation  $ \tFmin$, $\tw_{1,\init}$, and $\Falgin$ sufficiently small 
in the energy norm. Due to finite codimension stability of $\tw_{\init}$, we cannot prescribe 
$\tw_{\init}$ freely.

Consider a family of initial perturbations:  
\bseq\label{eq:init_choice}
\beq\label{eq:init_choice:a}
 F_{\mf{m}, \init} = \d_a   \cdot   \cPm H, \quad \tw_{1, \init} = \d_1  \cdot g ,
 \quad F_{\mf{alg},\init}  
 = \d_a \la X \ra^{- \ell_2 } \cs^{-3/2}  \mu(\vc)^{1/2} , %
 \quad \d_1 =  b_{\kk}  \d^{2/3 + 2 \ssa  } \ , 
 \d_a =b_{\kk}   \d^{3/2} , 
\eeq
with a small constant $b_{\kk}$ to be chosen and any $H(X, V), g(X)$ satisfying 
\beq\label{eq:init_sm:a}
\bal 
H &\in \cap_{ n \geq 0} \cEbl^{n} \subset C^{\infty},  \quad \| H \|_{\cEbl^{2\kk+4}} \leq 1, 
\quad  |H(X, V) | \leq \cs^{-3/2} \ang X^{- \ell_2 } \ang \vc^{-\ell_1} , \\ 
g &\in  \cap_{n \geq 0}\cXb^{ n} \subset  C^{\infty}, \quad \|g\|_{ \cXb^{ 2\kk+4} } \leq 1, \quad \supp( g  ) \in  B(0, 8 R_{\etau} ) ,
\eal 
 \eeq
where $\ell_1, \ell_2$ are chosen as follows 
\beq\label{eq:init_choice:c}
 \ell_1 =  (2 \kk + 6) ( \ell+1) + 3,
 \quad \ell_2 >  3(r-1) > 0 \, .
\eeq
\eseq

\bseq\label{eq:init_sm}
Clearly, $H=0, g = 0$ or small $H$ with compact support in $X, V$ satisfies the above assumptions. 
From the definitions of $\tFm, \Falg$ and $\cE$-norm \eqref{def: cYe}, 
using Lemma \ref{lem:proj_bound}, we have
\beq
\bal
  \| F_{\mf{alg},\init}   \|_{ \cAbl^{2 \kk + 4}} & \les \d_a \, ,
 & \quad 
  \| F_{\mf{alg},\init}   \|_{ \cA_{\etab, \ell }^{ n}} & \les_{n, \ell} \d_a \, ,  \\
     \|\tFmin \|_{\cEbl^{2\kk+4}}  & \leq \d_a     \| \cPm H\|_{\cEbl^{2\kk+4}} 
   \les \d_a , 
   \quad &  \|\tFmin \|_{\cE_{\etab, \ell}^{n}} & \les_{n, \ell}  \d_a  , 
   \quad  \forall \, n \geq 0.
  \eal 
\eeq

For the macro-perturbation, we have 
\beq\label{eq:init_sm:b}
\| \tw_{1,\init}(0) \|_{\cXb^n} 
= \d_1  \| g \|_{\cXb^n} \les_n \d_1 ,  \quad \forall \   n \geq 0 . 
\eeq

We take $\d_1 = b_{\kk}  \d^{2/3 + 2\ssa}, \d_a = b_{\kk} \d^{3/2} $ with small constant $b_{\kk} = b( H, \kk   )>0$ depending on $\kk$ so that the smallness assumptions \eqref{eq:IC:small} in Theorem \ref{thm:non} are satisfied for $\tw_{1, \init}( 0 ), \tFmin( 0), \Falgin(0)$. 

We construct $\tw_2(0)=\tw_{2,\init}$ via Theorem \ref{thm:non} and use the support of $\tw_2(0)$ \eqref{eq:W2_form} and $\tw_1$ \eqref{eq:init_sm:a} to obtain
\beq\label{eq:init_sm:c}
\bga
 \| \tw_2( 0 ) \|_{\cXb^{n}} \les_n \d^{2/3}, \quad  \| \tw_2( 0 ) \|_{\cXb^{2 \kk + 6}} \les  \d^{2/3}  ,  \\
  \quad \supp(\tw( 0)) , \quad \supp( \tw_1( 0)), \quad \supp(\tw_2( 0)) \subset B( 8 R_{\etau} ) ,
 \ega 
\eeq
\eseq
for any $n \geq 0$. In particular, we have $\tw_2(0) \in C_c^{\infty}$. 
Using the above construction, we obtain a finite co-dimension set of positive initial data.

\paragraph{Gaussian upper and lower bound of $F_{\iin}$ }
Next, we show that for $\d_1 = b_{\kk} \d^{2/3}$ \eqref{eq:init_choice:a} with $\d$ small enough, the initial data satisfies 
\beq\label{eq:non_init}
    F_{\iin} = %
\cM+\cs^{-3/2} F_{\mf{alg},\init}   +\cs^{-3/2} \mu(\vc)^{1/2}\bigl(\tFmin +\tFMin \bigr)
     \geq \tf{1}{2} \cM  , 
    \quad \tFMin = \cFM(\tw_{1,\init} + \tw_{2,\init} ) \, , 
\eeq
for any $X, V$. In particular, $F_{\iin}$ is positive.

Since $R_{\etau}$ is absolute constant and $\ell_2 > 3(r-1)$, using the estimates of size and support in \eqref{eq:init_sm} and the embedding in Lemma \ref{lem:prod},  we obtain
\beq\label{eq:FM_init_sm3}
  |\tw(0, X) | \les    \one_{|X| \leq 8 R_{\etau} }  \ang X^{- \f{\etab + d}{2} } \| \tw( 0) \|_{\cXb^{2\kk} }
    \les (\d_1 + \d^{2/3})  \ang X^{-3(r-1)}  \one_{|X| \leq 8 R_{\etau} }  
     \les \d^{2/3}  \ang X^{- \ell_2 }.
\eeq

Since each basis in \eqref{def: Phi} satisfies $|\Phi_i| \les \ang \vc^2 \cMM^{1/2}
\les \ang \vc^2 \mu(\vc)^{1/2} \cs^{-3/2}$, using 
\eqref{def: cFE-cFM} and \eqref{eq:FM_init_sm3}, we obtain 
\[
\bal 
  |\tFMin| \les |\tw( 0, X)| \ang \vc^2 \cMM^{1/2}
\les 
    \d^{2/3} \ang X^{-\ell_2} \cs^{-3/2} \ang \vc^{2} \mu(\vc)^{1/2}  .
\eal 
\]

Since $\cPm$ is a projection in $V$, using \eqref{eq:init_sm:a}, \eqref{def: cFE-cFM}, and \eqref{prop:EE_cross}, we obtain 
\[
\bal 
|\cPm H| 
& \leq |H| + |\cPM H| 
\les |H| +  \|\cPM H \|_{L ^2 (V)}  \ang \vc^2 \cMM^{1/2}  \\
&\les \cs^{-3/2} ( \ang X^{-\ell_2} \ang \vc^{-\ell_1}+ \ang X^{-\ell_2}  \ang \vc^2 \mu(\vc)^{1/2} ) 
 \les \cs^{-3/2} \ang X^{-\ell_2} \ang \vc^{-\ell_1}.
\eal 
\]

Since $\ell_2 > 3(r-1)$ \eqref{eq:init_choice:c}, %
using \eqref{eq:dec_S}, we obtain 
\[
  \cM = \mu(\vc) = \cs^3 \cs^{-3} \mu(\vc) \gtr \ang X^{-3(r-1)} \cs^{-3} \mu(\vc) 
\gtr \ang X^{-\ell_2} \cs^{-3} \mu(\vc).
\]

Using the above three estimates and \eqref{eq:init_choice}, we obtain 
\beq\label{eq:Gauss_low_initial}
\bal
    F_{\iin} - \tf{1}{2} \cM & = 
    \tf12 \cM+\cs^{-3/2} F_{\mf{alg},\init}    +\cs^{-3/2} \mu(\vc)^{1/2}\bigl(\tFmin +\tFMin \bigr) \\ 
   &  =   \tf12   \cM+\cs^{-3/2} F_{\mf{alg},\init}   +\cs^{-3/2} \mu(\vc)^{1/2}\bigl( \d_a \cPM H +\tFMin \bigr)
    \\
   &  \geq C_1 \ang X^{-\ell_2} \cs^{-3} \mu(\vc)
   + \cs^{-3/2} \mu(\vc)^{1/2} \ang X^{-\ell_2}
   (  \d_a   \cs^{-3/2}  
 - C \d_a  \cs^{-3/2} \ang \vc^{-\ell_1}  - C \d^{2/3}  \cs^{-3/2} 
\ang \vc^2  \mu(\vc)^{1/2}  ) \\
  & \geq 
\ang X^{-\ell_2} \cs^{-3} \mu(\vc)^{1/2}
(C_1 \mu(\vc)^{1/2} + \d_a 
- C \d_a \ang \vc^{-\ell_1}
- C \d^{2/3} \ang \vc^2 \mu(\vc)^{1/2} ) , \\
\eal
\eeq
for some absolute constants $C_1, C >0$.  
Since $\ell_1 > 0$ \eqref{eq:init_choice}, the above term is positive for $\d_a = b_{\kk} \d^{3/2}$ with $\d$ small enough. Thus, we prove \eqref{eq:non_init}: $F_{\iin} |_{t=0} > \f{1}{2} \mu(\vc) =\f{1}{2} \cM$.

Next, we prove the uniform Gaussian decay bound for $F_{\iin}$. Using $\cs|_{s=0} \gtr_{R_0} 1$ \eqref{eq:dec_S} and $\vc = \f{V- \bu}{\cs}$ and $V = v$ \eqref{eqn: self-similar} at $t=0$, we obtain  $|\vc| \gtr c_1 \ang v - c_2$. 
From the above estimate, for some $c_0, c_1 > 0$, we obtain
\beq\label{eq:gauss_IC:pf}
   F_{\iin}(x, v) \geq \tf{1}{2} \cM  = \tf12 \mu(\vc) \geq c_0 \exp( -c_1 |v|^2) , \quad \forall v .
\eeq 

Using \eqref{eq:fxv_est1} to be shown with $\al=\b=0$ and the bound on $|\vc|$, we obtain 
 Gaussian decay in $v$ that is uniformly in $x$
\beq\label{eq:Gauss_upper} 
\bal 
   |F_{\iin}( X, V) - \mu(\vc)| \les \mu(\vc)^{1/4} ,
  \quad  |F_{\iin}(X, V) | \les \mu(\vc) + \mu(\vc)^{1/4} 
\les \exp( - C \ang v^2).
\eal 
\eeq 

Recall  $c_v \equiv \bcv,   c_x \equiv \bcx, c_f \equiv 0 $ and the self-similar relation from \eqref{eqn: self-similar} 
\beq\label{eq:ss_recall}
s = - \log( 1-t), \  X = \f{x}{(1-t)^{\bcx}}, \  V = \f{v}{(1-t)^{\bcv}}, 
 \quad  f(t, x, v) = F(s, X, V)
 = \cM +  \cs^{-3/2} \Falg + \cs^{-3/2} \mu(\vc)^{1/2} \Fexp . 
\eeq 
Since $f(0, x, v) = F(0, x, v)$, we prove that the initial data $f$ satisfies the Gaussian decay estimate in $v$ \eqref{eq:Gauss_upper}. 

\paragraph{Initial hydrodynamic fields}

Recall the mass, momentum, and energy density  $ (\mass, \mome, \eee)$ from \eqref{eqn: Boltzmann}. Using the self-similar relation \eqref{eqn: self-similar} and \eqref{def: cFE-cFM} and $\td \rho =\tb + \tp$, we obtain \bseq\label{eq:SS_macro}
\beq
\bal
 (\mass, \mome, \eee )(t,x) & = \int f(t, x ,v)(1, v , |v|^2) d v   =  \int F(s, X, V) ((1-t)^{3 \bcv} , (1-t)^{4\bcv} V, (1-t)^{5 \bcv} |V|^2 ) \dV \, .\\ 
\eal
\eeq

Next, we compute the moments for $\cM$ and the perturbation. Using 
the definition of $\cM$ \eqref{def: Maxwellian}, we get
\beq
\bal
\int \cM(s, X, V) (1 , V , |V|^2) \dV  & = \B(   \rhos ,    \
   \rhos \bu  , \   3 \rhos \bar \Th_s + \rhos |\bu|^2  \B).
\eal 
\eeq

Next, for $\hF = \cs^{-3/2} \Falg + \cs^{-3/2} \mu(\vc)^{1/2} (\tFm + \tFM)$, using estimates in 
\eqref{eq:solu_small_point:a} to be established, 
estimate \eqref{eq:solu_small}, and $V = \bu + \cs \vc$, we estimate 
\begin{align}\label{eq:SS_macro:c}
 | \int \hF (1, V, |V|^2) \dV |
&  =\cs^{3/2} \B| \int  (\Falg + \mu(\vc)^{1/2} \Fexp ) (1, \bu + \cs \vc,  
 |\bu + \cs \vc|^2 ) \upd \vc \B| \\
& =  \cs^{3/2} \cdot \cs^{-3/2}  \ang X^{-\f{\etau+3}{2}}  \es^{1/2- \ssa}
\int (\mu(\vc)^{1/2} + \ang \vc^{-\ell}) \ang \vc^2 \upd \vc 
\les  \ang X^{-\f{\etau+3}{2}}  \es^{1/2- \ssa} \,. \nn 
\end{align}
\eseq
By definition of $\etau$ in \eqref{eq:eta_constraint} and \eqref{def: etab}, 
and \eqref{eq:para_bd}, we get 
$\etau + 3 = \etab + 3 - (\etab - \etau) \geq 6(r-1) - \f{(1+\om)r}{2} > 0 $.

Using $f_{\iin} = F_{\iin},x = X, v= V$ \eqref{eq:ss_recall} at $t =0$,  \eqref{eq:Gauss_low_initial} and \eqref{eq:dec_S}, we estimate the initial density 
\[
 \mass( 0, x) = \int F_{\iin} \dV  \geq \f{1}{2} \int \cM dV = \f{1}{2} \brho|_{s=0}(  x) = \f{1}{2} \cs^3|_{s=0} 
 \gtr R_0^{-3 (r-1)} ,
\]
for any $x$. 
We prove  $\mass_{\iin} \geq \rm{constant}>0$ in Theorem \ref{thm:blowup}.
Using \eqref{eq:SS_macro} and \eqref{eq:solu_small_point} to be shown below, 
we obtain that the initial data have uniformly bounded hydrodynamic fields. 
For the momentum, 
since $|\bu(X) | \les \ang X^{-r+1}$ by Lemma \ref{lem:profile}, 
using the decay estimates \eqref{eq:SS_macro:c} for the initial perturbation, 
we obtain that $\mome(x)$
 vanishes to $0$ as $|x|\to \infty$. We have proved all the properties of initial data in Theorem \ref{thm:blowup}.

By changing the initial perturbation for $F_{\mf{alg},\init}  $ to 
\bseq\label{eq:Falg_poly}
\beq
F_{\mf{alg},\init}   = b_\kk \d^{3/2} \la X \ra^{- \ell_2 }   \cs^{-3/2} \ang \vc^{- m},
\quad m > (2\kk+6)(\ell+1)+3 \, ,
\eeq
with $\d$ small enough, we also obtain 
$\cALbl^{2\kk+6} \cap C^{\infty}$ initial perturbation satisfying the smallness assumptions 
in Theorem \ref{thm:non}. \footnote{
Due to the integrability in $\vc$, $F_{\mf{alg},\init}$ in 
\eqref{eq:Falg_poly} is not in $\cALbl^k$ for $k$ large enough.
}
Moreover, using an argument similar to \eqref{eq:Gauss_low_initial} 
and \eqref{eq:fxv_est1}, $\cs|_{s=0} \asymp_{\d} 1$ by \eqref{eq:dec_S},
and $ \ang \vc  \asymp  \ang v$, we obtain
\beq
\bal 
 F_{\init}(X, V)  & \gtr_{\d}  \ang X^{-\ell_2} \cs^{-3}  \ang \vc^{- m}
 \gtr_{\d}  \ang X^{-\ell_2}  \ang \vc^{- m}, 
 \quad  F_{\init}(X, V) \les \ang \vc^{-m}, \\ 
 f(0, x, v) & =  F_{\init}(X, V) \geq \f12 \cM \geq c_0 \exp(-c_1 |v|^2), 
 \eal 
\eeq
\eseq
uniformly in $X, V, v$ for some absolute constant $c_0, c_1 > 0$. %

\vspace{0.1in}

\paragraph{Step 2: Asymptotically self-similar blowup}

Since the initial perturbation $(\tw_1, \tFm, \Falg)$ satisfies \eqref{eq:init_sm} 
and \eqref{eq:init_choice}, which implies \eqref{eq:IC:small} 
and \eqref{eq:LWP_ass_IC}, using Theorem \ref{thm:non}, we construct a global solution 
$(\tw_1,  \tw_2, \tFm, \Falg)$ to \eqref{eq:non_W} with estimates \eqref{eq:solu_small} and \eqref{eq:small_Yeta}.  
By choosing $\delta$ small, the stability estimates \eqref{eq:small_Yeta} 
imply the continuation criterion \eqref{eq:LWP_blowup}  for all time 
\beq\label{eq:main_pf:contin}
  \| \Fexp(s) \|_{\cEbl^\kkl} + \| \Falg(s) \|_{\cAbl^\kkl} < \ze_3/ 4 , \quad \forall s \geq 0 . 
\eeq 

Since system \eqref{eq:non_W} is equivalent to the linearized Boltzmann equation \eqref{eq:full_system},  
we obtain that 
\beq\label{eq:F_decomp_recall}
F =  \cM+ \td F, \quad \td F = \cs^{-3/2}\Falg
   +\cs^{-3/2} \mu(\vc)^{1/2} \Fexp, \quad \Fexp = \tFm+\tFM   \, , 
\eeq
is a global solution to the Boltzmann equation \eqref{eqn: self-similar-boltzmann}. 
By  uniqueness  in Proposition \ref{prop:LWP_Boltzmann} and 
\eqref{eq:main_pf:contin}, the global solution $( \tw_1, \tFm, \Falg)$ constructed in Theorem \ref{thm:non}, 
via application of Theorem \ref{thm:LWP} with $\ggg = 1$, and the \emph{local} solution constructed in 
Proposition \ref{prop:LWP_Boltzmann} from the same initial perturbation  $( \tw_1, \tFm, \Falg)|_{s=0}$ are the same.

Note that conditions \eqref{eq:init_sm}  and \eqref{eq:main_pf:contin} implies that 
$( \tw_1, \tFm, \Falg)|_{s=0}$ also satisfies 
\eqref{eq:LWP_ass_IC} for any $ k \geq 0$ :
\[
\Fexp(0) \in \cap_{n \geq 0 } \cE_{\etab , \ell}^n, \ \| \Fexp(0) \|_{\cEbl^\kkl} < \ze_3 / 4, 
\quad \Falg(0) \in  \cap_{n \geq 0 } \cAbl^n,
\quad \| \Falg(0) \|_{\cAbl^\kkl}  < \ze_3/4 \, .
\]  
Using Proposition \ref{prop:LWP_Boltzmann} and the continuation criterion 
by \eqref{eq:main_pf:contin} and \eqref{eq:LWP_blowup}, we further obtain that $ \Fexp \in \cap_{n \geq 0} \cEbl^n \subset C^{\infty},
\Falg \in \cap_{n\geq 0}  \cAbl^n \subset C^{\infty}$. %
Since the initial data satisfies the Gaussian lower bound by \eqref{eq:gauss_IC:pf} 
and since \eqref{eq:main_pf:contin} holds,  using Item (iii) in Proposition \ref{prop:LWP_Boltzmann}, we prove that 
 $f(t, x, v) = F(s, X, V)$ satisfies a Gaussian lower bound.

Similarly, for initial perturbation of $\Falg \in \cALbl^{2\kk+6}$ chosen in \eqref{eq:Falg_poly} and $F_{\mf{m},\init}$ 
chosen in \eqref{eq:init_choice}, we construct solution $\Fexp \in \cELbl^{2\kk+6}, \Falg \in \cALbl^{2\kk+6}$ 
to the system \eqref{eqn: split-system}, and the solution to \eqref{eqn: Boltzmann}  $F= \cM + \td F \in C^{2 \kk-1}$ by  \eqref{eq:linf_Y_point}. 
Moreover, using  Proposition \ref{prop:LWP_Boltzmann}, $ F > 0$ satisfies a Gaussian lower bound.

Using estimates \eqref{eq:X_linf} and \eqref{eq:linf_Y_point} in Lemma \ref{lem:prod} with $d =3$ and \eqref{eq:solu_small}, we obtain 
\bseq\label{eq:solu_small_point}
\beq\label{eq:solu_small_point:a}
\bal
  |D^{\leq 2\kk-2d}\tw(s, X)| & \les \ang X^{ - \f{ \etau + 3 }{2} } \| \tw\|_{\cXu^{2\kk}}
  \les \es^{1/2- \ssa} \ang X^{ - \f{ \etau + 3 }{2} }, \\
  |D^{\leq 2\kk - 2d}(\tFm + \tFM)(s, X, V)| & \les \cs^{- \f{3}{2}} \ang X^{- \f{\etau+ 3 }{2}} \|  \tFm + \tFM \|_{\cEu^{2\kk}}
  \les \cs^{- \f{3}{2}} \ang X^{- \f{\etau+ 3 }{2}} ( \| \tw\|_{\cXu^{2\kk}} + \| \tFm \|_{\cEu^{2\kk}}
  ) \\
 &  \les  \es^{1/2- \ssa}
  \cs^{- \f{3}{2}} \ang X^{- \f{\etau+ 3 }{2}} , \\ 
| D^{\leq 2\kk-2d} \Falg(s, X, V)| & \les \cs^{- \f{3}{2}} \ang X^{- \f{\etau+ 3 }{2}} 
\ang \vc^{- \ell } 
\| D^{  \leq 2\kk} \Falg \|_{\cY_{\etau, 2 \ell}}
 \\
& 
 \les   \cs^{- \f{3}{2}} \ang X^{- \f{\etau+ 3 }{2}}  
\ang \vc^{-  \ell} \| \Falg \|_{\cAul^{2\kk+4}}
\les 
 \es^{ \f54 -\ssa} \cs^{- \f{3}{2}} \ang X^{- \f{\etau+ 3 }{2}}  
\ang \vc^{-  \ell} .
\eal
\eeq

Similarly, using estimates in \eqref{eq:solu_small} with $\eta = \etab$, 
\eqref{eq:linf_Y_point},  we bound 
\beq\label{eq:solu_small_point:b}
\bal
  |D^{\leq 2\kk-2d}\tw(s, X)| & \les \ang X^{ - \f{ \etab + 3 }{2} } \| \tw\|_{\cXb^{2\kk}}
  \les  \ang X^{ - \f{ \etab + 3 }{2} }, \\
  |D^{\leq 2\kk - 2d}(\tFm + \tFM)(s, X, V)| & 
  \les \cs^{- \f{3}{2}} \ang X^{- \f{\etab+ 3 }{2}} ( \| \tw\|_{\cXb^{2\kk}} + \| \tFm \|_{\cEb^{2\kk}}
  )   \les  \d^{\ssa}
  \cs^{- \f{3}{2}} \ang X^{- \f{\etab+ 3 }{2}} , \\ 
| D^{\leq 2\kk-2d} \Falg(s, X, V)| & \les \cs^{- \f{3}{2}} \ang X^{- \f{\etab+ 3 }{2}} 
\ang \vc^{- \ell }  \| D^{  \leq 2\kk} \Falg \|_{ \cY_{ \etab, 2 \ell}}
 \\
& 
 \les   \cs^{- \f{3}{2}} \ang X^{- \f{\etab+ 3 }{2}}  
\ang \vc^{-  \ell} \| \Falg \|_{\cAbl^{2\kk+4}}
\les \d^{\ssa}  \cs^{- \f{3}{2}} \ang X^{- \f{\etab + 3 }{2}}  
\ang \vc^{-  \ell} .
\eal
\eeq

In the last step, we used $\cs \gtrsim \ang X ^{-(r - 1)}$ from Lemma \ref{lem:profile}. 

From the definition \eqref{def: cs}, we obtain 
\beq
\lim_{s \to \infty} \rs = \infty, \quad 
 \lim_{s \to \infty} \cs = \bar \sc, 
 \quad \lim_{s \to \infty} (\brho, \ths, \ps) = (\bar \rho, \bth, \bar P),
 \quad \lim_{s \to \infty} \cM = \cM_{\bar \rho, \bar \UU, \bar \Th} ,
\eeq
\eseq
where $\cM$ is the time-dependent local Maxwellian defined in \eqref{def: Maxwellian-1},
and $\cM_{\bar \rho, \bar \UU, \bar \Th}$ is defined in \eqref{def: Maxwellian-1}.

Since $t\to 1^-$ is equivalent to $s = -\log(1-t) \to \infty$, for fixed $X,V$, using the decay estimates in \eqref{eq:solu_small_point}, $\es \to 0$ as $s \to \infty$, and the relation and estimates in \eqref{eq:SS_macro}, we establish the blowup asymptotics 
\[
\bal 
 \lim_{t \to 1^-}  ( (1-t)^{-3 \bcv} \mass,
 (1-t)^{-4 \bcv} \mome, (1-t)^{-5 \bcv } \eee) ( t, (1-t)^{\bcx} X, (1-t)^{\bcv} V)  & = ( \bar \rho, \bar \rho \bu,  \bar \rho (  3 \bar \Th + |\bu|^2 ) ), \\
  \lim_{t \to 1^-}  f(t, (1-t)^{\bcx} X, (1-t)^{\bcv} V)
  & = \cM_{\bar \rho, \bar \UU, \bar \Th}.
\eal 
\]
Using $\bcx = \f{1}{r}, \bcv = \f{1}{r}-1 < 0$ from \eqref{eqn: Euler-profile}, we prove 
\eqref{eq:blow_asym:micro} in Theorem \ref{thm:blowup}. 
From the profile equations \eqref{eqn: ucb} for $\msf{C}$,
taking $X=0$ and using $\bc(0) \neq 0$ by \eqref{eq:dec_S}, we get
\beq\label{eq:exist_U_X0}
\div \bu = 3 \bcv \, , \  \Rightarrow \bu(X_0) \neq 0 , 
\mw{ \ for \ some \ } |X_0| \leq 1 .
 \eeq
Since $\bcv = \f{1}{r} - 1 <0$ \eqref{eqn: Euler-profile}, $\brho(0) >0, \bar \Th(0) > 0, \bu(0)=0$, 
using the above limit at $X=0$, we obtain that the mass $\mass$ and the energy $\eee$ blow up at $t=1$.
For the moment $\mome$, from the above relation, 
we get $\liminf_{ |X| \leq 1} (1-t)^{-4 \bcv} | \mome( t, (1-t)^{1/r} X ) | \gtr 1$. We prove results  (b), (c) in Theorem \ref{thm:blowup}.

\vspace{0.1in}
\paragraph{Step 3. Estimates of blowup solution  $f$}

In this step, we study the limiting behavior of the blowup solution and its regularity away from $x = 0$. Recall $ F = \cM +  \td F$ from \eqref{eq:F_decomp_recall} 
and $\cM = \mu(\vc)$.
Using  triangle inequality, 
and $|D ^{\al, \b} \mu(\vc)| \les _{\al, \b} \ang \vc ^{|\b| + 2 |\al|} \mu(\vc)$ from \eqref{def: Dab}, we obtain
\beq\label{eq:fxv_est1}
\bal
  | D^{\leq {2\kk- 2 d}  } \td F(s, X, V)| & \les 
\cs^{-3/2} | D^{\leq 2 \kk - 2d} \Falg|
+ \cs^{-3/2} | D^{\leq 2\kk-2d} ( \mu(\vc)^{1/2} (\tFm + \tFM ) ) |  \\
& \les \d^{\ssa} \cs^{-3}  \ang X^{- \f{\etab + 3 }{2}} 
( \ang \vc^{-\ell} +  \ang \vc^{2(2\kk-2d) } \mu(\vc)^{1/2} ) \\
& \les  \d^{\ssa} \cs^{-3}  \ang X^{- \f{\etab + 3 }{2}} 
 \ang \vc^{-\ell}  
\les \d^{\ssa} \ang \vc^{-\ell} , \\
|D^{\al, \b} F| &\les _{\al, \b}  |D^{\al, \b} \cM| + |D^{\al, \b} (F - \cM)| \\
& \les \ang \vc ^{|\b| + 2 |\al|} \mu  + \d ^{\ssa}  \ang \vc^{-\ell} 
\les \ang \vc^{-\ell} .
\eal 
\eeq

For fixed $x$ and fixed $v$, using the self-similar relation \eqref{eq:ss_recall}, we obtain 
\beq\label{eq:vring_limit}
 \vc(t, x, v) = \f{ V- \bu(X)}{\cs(X)}
 =  \f{ v -  (1-t)^{ 1/r - 1 } \bu( \f{x}{(1- t )^{1/r } } )}{  (1-t)^{ 1/r - 1 }  \cs( \f{x}{(1-t)^{ 1/r }  } ) },
 \quad  \vc(t,0,v) =  \f{ v }{ \bc(0) \cdot (1-t)^{1/r - 1 } }  \, . 
\eeq

\paragraph{Smoothness away from $x=0$}
We first derive that the limit of $\vc$ is $\mr v$ as $t \to 1 ^-$.
For fixed  $x \neq 0$, using the asymptotics of $(\bu, \bc)$ \eqref{eq:UC_refine_asym} , we obtain
\[
\bal 
 \lim_{ t \to 1^-}  (1-t)^{ \f{1}{r} - 1 } \bu \big( \f{x}{(1- t )^{ 1/r } } \big)
 & = \lim_{ t \to 1^-}   (1-t)^{ \f{1}{r} - 1 } \big( C_{\bu} \ee _R  \B| \f{x}{(1- t )^{1/r } }\B|^{-(r-1)}  
 + O \big(   \B| \f{x}{(1- t )^{ 1/r } }\B|^{-2 r + 1}  \big)
 \big) \\ 
 & = C_{\bu} \ee _R |x|^{-r+1}.
 \eal 
\]
Next, we compute a similar limit for  $\cs$ \eqref{def: cs}.  Since $(1 -t)^{\bcx} = \operatorname e^{-\bcx s}$ \eqref{eq:ss_recall}, using the definition of $\rs = R_0 \operatorname e^{\bcx s}$ in \eqref{def: cs}, \eqref{eqn: knudsen-number}, we obtain
\[
 \f{X}{\rs} = \f{ x \operatorname e^{\bcx s}}{R_0 \operatorname e^{\bcx s}} = \f{x}{R_0},
 \quad \oldchi_{\rs}(X) = \oldchi \B( \f{X}{\rs} \B) = \oldchi \B( \f{x}{R_0}\B) = \oldchi _{R _0} (x).
\]
Thus, for $x \neq 0$, using \eqref{eq:UC_refine_asym} and $\rs = R_0 \operatorname e^{\bcx s} = R_0 (1-t)^{-\f{1}{r}}$, we obtain
\beq\label{def:cRx}
\bal 
& \lim_{t \to 1^-}  (1-t)^{ \bcv } \cs \B( \f{x}{(1- t )^{1/r} } \B) \\
&\qquad = \lim_{t \to 1^-}  (1-t)^{ \f{1}{r} - 1 } \B( \bc \B( \f{x}{(1- t )^{1/r} } \B)
\oldchi _{R _0} (x) + \B(1 - \oldchi _{R _0} (x) \B) (R_0 (1-t)^{- \f{1}{r} } )^{-(r-1)} \B) \\ 
&\qquad  = C_{\bc} |x|^{-r+1} \oldchi _{R _0} (x)
+ \B(1 - \oldchi _{R _0} (x) \B)  R_0^{-(r-1)} := \msf{c}_{R_0}(x).
\eal 
\eeq
By definition $x = \f{X}{(1-t)^{\bcx}} $ and using \eqref{eq:dec_S}, for any fixed $x \neq 0$ and $t \in [0,1)$,  we obtain 
\beq\label{eq:est_cRx}
\bga 
\msf{c}_{R_0}(x) \asymp \min \{|x|, R_0\}^{-(r-1)} , \\ 
 (1-t)^{\bcv} \cs(X) \gtr 
(1-t)^{\bcv} \rs^{-(r-1)} 
\gtr R_0^{-(r-1)},  \\ 
  (1-t)^{\bcv} \cs(X)  \les (1-t)^{\bcv}  ( X^{-(r-1)} + \rs^{-(r-1)})
= |x|^{-(r-1)} + R_0^{-(r-1)} \les  \msf{c}_{R_0}(x).
\ega 
\eeq
Combining the above estimates, for fixed $x \neq 0$ and $v$,  using \eqref{eq:vring_limit}, we derive 
\beq\label{def:small_vring}
 \lim_{t \to 1^-} \vc(t,x, v) = \f{v - C_{\bu} \ee _R |x|^{-r+1}}{ \msf{c}_{R_0}(x) } := \mr{v}(x, v).
\eeq
Using \eqref{eq:fxv_est1} with $\al = \b = 0$, we have 
\beq\label{eq:solu_lim:t1:pf}
\limsup_{t \to 1^-} |f (t, x, v) - \mu(\mr{v})| = \limsup_{t \to 1^-} |F (s, X, V) - \mu(\vc)|
\les \d^{\ssa} \limsup_{t \to 1^-} \ang \vc^{-\ell} =
\d^{\ssa} \ang {\mr{v}}^{-\ell} \, .
\eeq 
With $\e _0 = \d$ \eqref{eqn: knudsen-number} we establish estimate 
\eqref{eq:solu_lim:0} in Remark \ref{rem:tail}.

Now we derive pointwise estimates for higher derivatives.
Let functions $g, G$ be related by $g(x, v) =G( \f{x}{ (1-t)^{\bcx}} , \f{v}{ (1-t)^{\bcv}}) =  G(X, V)$. Using the definition of $D^{\al, \b}$ \eqref{def: Dab}, $\vp_1 \asymp \ang X$ from Lemma \ref{lem:wg}, 
and the self-similar relation \eqref{eq:ss_recall}, we obtain
\beq\label{eq:fxv_est2}
 |D^{\al, \b} G(X, V) | \asymp_{\al}  \ang X^{|\al|} \cs^{|\b|} |\pa_X^{\al} \pa_V^{\b} G(X, V)|
 = (1-t)^{\bcx |\al| + \bcv |\b|} \ang X^{|\al|} \cs^{|\b|} | \pa_x^{\al} \pa_v^{\b} g(x, v) |.
\eeq
For fixed $x \neq 0$ and $v$, using the above asymptotics, and the property that $\mu(\cdot) \in C^{\infty}$, we obtain 
\beq\label{eq:fxv_est3}
\bal  
  \lim_{t \to 1^-} (1-t)^{\bcx |\al| + \bcv |\b|} \ang X^{|\al|}  \cs^{|\b|}(X)
  &= |x|^{ |\al| }   (\msf{c}_{R_0}(x))^{|\b|} , \\ 
 \lim_{  t\to 1^-} \pa_x^{\al} \pa_v^{\b}  \mu(\vc(t, x, v)) 
 &= \pa_x^{\al} \pa_v^{\b}  \mu( \mr{v}). 
 \eal 
\eeq

Recall $R_0 = \e_0^{-\ell_r}$ from \eqref{eqn: knudsen-number}.  Using \eqref{eq:fxv_est1}, \eqref{eq:fxv_est2}, and then \eqref{eq:est_cRx}
$ (1-t)^{\bcx} |X|= |x|$, for any $|x| \neq 0$, we obtain 
\[
\bal 
  \ang \vc^{-\ell} & \gtr_{\al, \b} | D^{\al, \b} F| 
  \gtr_{\al, \b}   (1-t)^{\bcx |\al| + \bcv |\b|}  |X|^{|\al|} \cs^{|\b|} | \pa_x^{\al} \pa_v^{\b} f(t,x, v) |\\ 
&  \gtr_{\al, \b} |x|^{ |\al|} R_0^{-(r-1) |\b|} | \pa_x^{\al} \pa_v^{\b} f(t,x, v) |
\gtr_{\al, \b,\e_0}  |x|^{ |\al|}  | \pa_x^{\al} \pa_v^{\b} f(t,x, v) | .
\eal 
\]
Since $ |\f{\bu(X) }{\cs(X)}| \les 1$, using \eqref{eq:vring_limit}, the upper bound on $\cs$ in \eqref{eq:est_cRx}, 
and \eqref{def:small_vring},  we obtain 
\[
 |\vc| \geq C_0 | \f{v}{ (1-t)^{1/r-1} \cs(X) } | - C_2
 \geq  C_1 |\f{v}{ \msf{c}_{R_0}(x) } | -  C_2
 \geq C_3 | \mr{v}| - C_4, \quad \ang \vc^{-\ell} \les \ang {\mr{v}}^{-\ell} ,
\]
for some absolute constants $C_i > 0$. Combining the above estimates, we prove 
\beq\label{eq:smooth_away_0:pf}
 | \pa_x^{\al} \pa_v^{\b} f(t,x, v) | \les_{\al, \b, \e_0} |x|^{-|\al| } 
  \ang {\mr{v}}^{-\ell} ,
\eeq
and obtain the estimate \eqref{eq:smooth_away_0:1}  in  result (a)  in Theorem \ref{thm:blowup}.

\vspace{0.1in}

\paragraph{Step 4: Regularity of the blowup solution}

Using the self-similar transform \eqref{eqn: self-similar}, we obtain 
\[
  \| f(t, \cdot , v = 0) \|_{ \dot C_x^{\al} } = (1 - t)^{- \al \bcx} \|  F(s, \cdot , V =0 ) \|_{ \dot C_X^{\al} } .
\]

Using \eqref{eq:solu_small_point}, \eqref{eq:fxv_est1}, estimate \eqref{eq:exist_U_X0}
for $\bu(X_0)$, and $F = \cM +  \td F = \mu(\vc) + \td F$,  by choosing 
$\d$ small enough, we obtain
\beq\label{eq:fxv_est4}
\bal 
\|  F(s,\cdot, V=0) \|_{ \dot C^{\al}}
& \geq  | F(s, X_0,  0) -  F(s, 0, 0 ) | 
\geq  | \cM(s, X_0,  0) -  \cM(s, 0 , 0 ) | -  C \d ^\ssa \\
& \geq \f{1}{2} \B| \mu \B( \f{ \bu(X_0) }{ \bc(X_0)} \B) - \mu(0) \B| \geq \bar c  ,
\eal 
\eeq
uniformly in $s$ for some $\bar c>0$.  Combining the above estimates, we prove that $ \| f(t, \cdot , v=0) \|_{C_x^{\al} }$ blows up for any $\al >0$. 

Using \eqref{eq:ss_recall} and \eqref{eq:fxv_est1}, 
we obtain $  \| f(t) \|_{L^{\infty}} = \| F(s) \|_{L^{\infty}} \les 1 $. Thus, $ \| f(t) \|_{L^{\infty}}$ is uniformly bounded for $t \in [0, 1)$. 
Estimate \eqref{eq:smooth_away_0:1} in result (a) in Theorem \ref{thm:blowup} has been proved in \eqref{eq:smooth_away_0:pf}.

Next, we fix $v$. Using the self-similar relation 
\eqref{eq:ss_recall}, \eqref{eq:fxv_est1}, \eqref{eq:fxv_est4}, and then taking $1-t$ small enough, we obtain 
\[
\bal 
& \B| F \B( s, X_0, \f{v}{ (1-t)^{1/r-1}} \B) -
  F\B( s, 0, \f{v}{ (1-t)^{1/r-1}} \B) \B| \\ 
 & \qquad \geq  | F( s, X_0, 0 ) -
  F( s, 0, 0)| - C \B|\f{v}{ (1-t)^{1/r-1}} \B| 
\geq \bar c -  C \B| \f{v}{ (1-t)^{1/r-1}} \B| \gtr \f{1}{2} \bar c.
\eal 
\]
For $1-t>0$ small enough, using the mean-value theorem, and  \eqref{eq:ss_recall}, we prove 
\[
 \sup_{|x| \leq (1-t)^{\bcx}} |\na_x f(t,x ,v) |
 \geq \sup_{ |X| \leq 1} (1-t)^{-\bcx} \B|
 \na_X F \B(s,X, \f{v}{ (1-t)^{1/r-1}}\B)
 \B|
\gtr  (1-t)^{ - \bcx }c. 
\]
For any fixed $v$, using $\bcx = \f{1}{r}$ and taking $t \to 1^-$, we prove the gradient blowup result in result (a) in Theorem \ref{thm:blowup}. 
We complete the proof of Theorem \ref{thm:blowup}.
\end{proof}

\subsection{Setup of the fixed point problem }\label{sec:fix_pt_setup}

In subsections \ref{sec:fix_pt_setup}-\ref{sec:compact_closed},  our goal is to prove Theorem~\ref{thm:non}.  

Since the formula for $\tw_2$ (see~\eqref{eq:W2_form}) involves the future of the solution $\tw_1$, and since $\tw_2$ enters the evolution \eqref{eq:non_W:a} for $\tw_1$,  
\eqref{eq:non_W:micro-exp} for $\tFm$,
and  \eqref{eq:non_W:micro-alg} for $\Falg$ through the nonlinear term, we cannot solve for the perturbation  $ \tw_1$ directly. Instead, we reformulate \eqref{eq:non_W:a} as a fixed point problem. We fix the initial data 
\[
 \tw_{1,\init} \in \cXb^{2\kk+6}, \quad  F_{\mf{m}, \init} \in \cEbl^{ 2 \kk+6}, \quad F_{\mf{alg}, \init} \in \cAbl^{2\kk + 6}
\]
sufficiently smooth, and sufficiently small such that \eqref{eq:IC:small} holds. 
To obtain the initial data for $\tw_2$ leading to a global solution, we solve a fixed point problem.

We define the space $Y$
\begin{align}\label{norm:fix}
    \| \tw_1 \|_{Y}
  := \sup_{ s \geq 0} \es^{- 2/3}   \| \tw_1 \|_{\cXu^{2\kk}}  ,
\end{align}
and energy 
 \footnote{
 We recall from \eqref{norm:V} that $\cVb^{2\kk+4} = \cXb^{2\kk+4}$ 
 for \emph{upper bar} $\etab$.
The coupling parameter $\es^{-3/2}$ for $\|\Falg\|_{\cAul^{2\kk+4}}^2$ in $ E_{\kk+2, \etau}$ 
can be changed to other power. See discussions in Remark \ref{rem:size_choice}.
}
\bseq\label{eq:non_E}
\begin{align}
  E_{\kk+2, \etau}(\tw_1, \tFm,\Falg)
  &:=\kp\|\tw_1\|_{\cVu^{2\kk+4}}^2
    +\|\tFm\|_{\cEul^{2\kk+4}}^2
    +\es^{-3/2}\|\Falg\|_{\cAul^{2\kk+4}}^2,
    \label{EE:onto_sub}\\
  E_{\kk+2, \etab}(\tw, \tFm,\Falg)
  &:=\kp\|\tw\|_{\cXb^{2\kk+4}}^2
    +\|\tFm\|_{\cEbl^{2\kk+4}}^2
    + M  \|\Falg\|_{\cAbl^{2\kk+4}}^2, \quad M > 1,
    \label{EE:ontp_cric}
\end{align}
\eseq
for some large $\d$-independent constant $M> 1$ to be chosen. Note that $E_{\kk + 2, \etau}$ controls $\tw_1$, while $E_{\kk + 2, \etab}$ controls $\tw$ rather than $\tw_1$. The parameter $\kp = \f{5}{3}$ in \eqref{norm:fix} and \eqref{eq:non_E} relates to the coupled estimates in Proposition \ref{prop:EE_cross}. Showing $\tw_1 \in Y$  implies that 
the norm $\cXu^{2\kk} $ of the perturbation $\tw_1$ 
decay with a rate $\es^{2/3}$ as $s\to \infty$.

Next, we define an operator $\cA$ (see~\eqref{eq:map_A}), whose fixed point is the desired solution of~\eqref{eq:non_W}.  The input macroscopic variable is marked with a hat, while the output is marked with a tilde.  The two-step process is:

\begingroup
\setlength{\leftmargini}{2em}
\begin{itemize}
\item first, for  $\hw_1 \in Y$, we define 
\begin{equation}
\tw_2 = \cA_2 (\hw_1),
\label{eq:non_fix:W2}
\end{equation} 
where the linear map $\cA_2$ is defined by \eqref{def:A2}, via~ \eqref{eq:W2_form};
\item second, with this $\tw_2$ fixed, solve simultaneously for
$(\tw_1,\tFm,\Falg)$ using \eqref{eq:non_W}:
\begin{subequations}
\label{eq:non_fix}
\begin{align}
\partial_s\tw_1
&=(\cLEs-\cK_\kk)\tw_1+(\cLEs-\cLE)\tw_2
  -(\cbI_1(\tFm),\cI_2(\tFm),-\cI_2(\tFm))
\notag\\
&\quad+ \cFE\!\left[
  \frac1\es\cM^{-1/2}\cK _1(\Falg)+\dcm\tFm-\cMM^{-1/2}\RM
\right],\label{eq:non_fix:a}\\
\partial_s\tFm
&=\Lmic \tFm
  -\cPm\!\left[(V\cdot\nabla_X+2\dcm+\td d_\cM)\tFM\right]
  +\frac1\es\cPm\!\left(\cM^{-1/2}\cK _1(\Falg)\right)
\notag\\
&\quad+\frac1\es\cN(\tFexp,\tFexp)
  -\cPm(\cMM^{-1/2}\RM), \label{eq:non_fix:b}\\
  \partial_s\Falg
  &= \Lalg\Falg-\cM^{1/2}\dcm\tFm
    +\frac{\cs^{-3/2}}{\es} 
    ( \cQ (  \Falg, \Falg) 
    + \cQ (\cM^{1/2}\Fexp ,  \Falg) 
    +  \cQ (\Falg, \cM^{1/2}\Fexp ) ),
      \label{eq:non_fix:c}  %
\end{align} 
where $\tFexp=\tFm+\tFM$, and we construct the macro perturbation associated with $\tw_1+\tw_2$ using $\cFM$:
\beq
\tFM  = \cFM( \tw_1 + \tw_2 )
= \cFM( \tw_1 + \cA_2( \hw_1 ) ) .
\eeq
We choose the initial data as in Theorem~\ref{thm:non}
\beq\label{eq:non_fix:init}
\tw_1 |_{s = 0} = (\td \UU_1(0), \tp_1(0), \tb_1(0) ) ,
\quad \tFm |_{s = 0}=F_{\mf{m}, \init}(0),
\quad \Falg |_{s=0}= F_{\mf{alg}, \init}(0).
\eeq
\end{subequations}

\end{itemize} 
\endgroup

For initial data $(\tw_1(0),\tFm(0),\Falg(0))$ satisfying
\eqref{eq:LWP_ass_IC}, the local well-posedness in Theorem \ref{thm:LWP} for the coupled Boltzmann system
\eqref{eq:non_fix} gives a local-in-time solution 
with $( \tw_1, \tFm, \Falg)  \in \cXb^{2\kk+6} \times \cEbl^{2 \kk+6} 
\times \cAbl^{2\kk+6} $. 
We will prove estimate \eqref{eq:EE_onto:a} in Proposition \ref{prop:onto}, which ensures that $\| \Fexp(s)\|_{\cEbl^{\kkl}}, \| \Fexp(s)\|_{\cAbl^{\kkl}} $  remains small. 
 Therefore, using the continuation criterion in Theorem \ref{thm:LWP}, we justify the global existence  of a solution 
 $( \tw_1, \tFm, \Falg)  \in \cXb^{2\kk+6} \times \cEbl^{2 \kk+6} 
\times \cAbl^{2\kk+6} $  to \eqref{eq:non_fix}.

Concatenating the two steps defines a map with input $\hw_1$ and output the solution of \eqref{eq:non_fix}:
\beq
 (\tw_1, \tFm,\Falg ) 
\stackrel{\eqref{eq:non_fix}}{=} \cA( \hw_1)
=\bigl(\cA_W(\hw_1),\cA_{\rm{mic}}(\hw_1),\cA_{\rm{alg}}(\hw_1)\bigr) .
\label{eq:map_A}
\eeq
Denoting by  $\cA_{W}$ the restriction of $\cA$ to the $\WW$-components, we have thus reformulated the system \eqref{eq:non_W}
as a {\em fixed point problem}: find $\tw_1$ such that 
\begin{equation}
 \tw_1 = \cA_W( \tw_1) ,
 \label{eq:the:fixed:point}
\end{equation}
with $\tw_2$, $\tFm$, and $\Falg$ computed as
$\cA_2(\tw_1)$, $\cA_{\rm{mic}}(\tw_1)$, and
$\cA_{\rm{alg}}(\tw_1)$, respectively.

By definition of $\tw_2$ \eqref{eq:non_fix:W2} and \eqref{eq:W2_form}, $\tw_2$ satisfies \eqref{eq:non_W:b} with the forcing $\cK_\kk \hw_1$:
\bseq\label{eq:non_fix:W}
\beq\label{eq:non_fix:Wa}
   \pa_s \tw_2 = \cLE \tw_2 + \cK_\kk \hw_1.
\eeq
Combining the above equation and \eqref{eq:non_fix}, we derive the equation of $\tw$
\beq\bal
    \partial_s\tw
    &= \cLEs\tw+\cK_\kk(\hw_1-\tw_1)
    -(\cbI_1(\tFm),\cI_2(\tFm),-\cI_2(\tFm))
    \\
    & \qquad +\cFE\!\left[
    \frac1\es\cM^{-1/2}\cK _1(\Falg)
    +\dcm\tFm-\cMM^{-1/2}\RM
    \right].
\eal\eeq
\eseq

To prove Theorem~\ref{thm:non}, we use the Schauder fixed-point theorem. 
Below, we establish that $\cA_W$ maps the ball  $B_Y(1)$ of radius $1$ in $Y$ into itself 
in Proposition~\ref{prop:onto}, $\cA_W( B_Y(1))$ is compact 
 in Proposition~\ref{prop:fix_compact}, 
 and the map $\cA_W: B_Y(1) \to B_Y(1)$ is closed in 
  Proposition~\ref{prop:closed}. 
Based on the result in Proposition~\ref{prop:onto}, one can further prove that 
$\cA_W$ is a contraction mapping, see, e.g. \cite{BCGJVY26}. 
Here, inspired by \cite{chen2026eulerII}, we further prove that 
$\cA_W$ is compact and closed. This approach only involves \emph{qualitative} estimates 
and simplifies the presentation.

\begin{proposition}\label{prop:onto}
Recall $\es = \d \operatorname e^{ -\om s }$ from \eqref{eqn: knudsen-number}, the energy 
$E_{\kk, \etau}, E_{\kk, \etab}$ from \eqref{eq:non_E}, and the space $Y$ from \eqref{norm:fix}. Let $(\tw_1, \tFm,\Falg) =\cA( \hw_1 )$ and $\ssa$ be the parameter to be chosen in \eqref{eq:EE_para_k}.
There exists a positive $\d_0 \ll_m 1$ such that for any $\d < \d_0$ and any $ \hw_1 \in Y$ with $\| 
\hw_1\|_{Y} < 1$, we have 
\bseq\label{eq:EE_onto}
\beq\label{eq:EE_W2_est}
  \| \tw_2(0) \|_{ \cXb^n} \les_n \d^{2/3} ,
  \quad   \|\tw_2(s) \|_{\cXu^{2\kk+6}}   \les  \es^{2/3 -\ssa},
\eeq 
and
\begin{gather}
 \| \tw_1 \|_{ Y } \leq C \d^{ \ssa } < 1,  \quad  \| \tw_1(s) \|_{\cXu^{2\kk}} < \es^{2/3 + \ssa}
 \label{eq:EE_onto:W1} , \\
  E_{\kk+2, \etau}(s) < \es^{ 1 -  \ssa },
 \quad E_{\kk+2, \etab}(s) < \d^{ 2 \ssa }, \label{eq:EE_onto:a} \\
  \int_{0}^s   \f{1}{\e _\tau} 
(  \| \tFm(\tau) \|^2_{\cELbl^{ 2\kk+4}} 
+  \| \Falg(\tau) \|_{\cALbl^{2\kk+4}}^2  ) \upd \tau \les \d^{ 2 \ssa },   \label{eq:EE_onto:b} 
 \end{gather}
 \eseq
for all $s\geq 0$, $n\geq0$,  with implicit constants independent of $s$ and $\d$. 
\end{proposition}

Note that the norms $\| \tw_1 \|_{\cXb^{2\kk+4}}, \| \tFm \|_{\cEb^{2\kk+4}} $. may not decay in time. See Remark \ref{rem:critical_no_decay}.

\begin{proposition}[Compactness of $\cA_W$]\label{prop:fix_compact}

The map $\cA_W:  B_Y(1) \to B_Y(1)$ is relatively compact: for any $\| \hw_{1, n} \|_{Y} \leq 1$, 
$n \geq 1$, there exists $\tw_{1,\infty}\in Y$ with  $\| \tw_{1, \infty} \|_Y\leq 1$ 
and a subsequence $\hw_{1, n_k}$  such that $ \|\cA_W \hw_{1, n_k} 
- \tw_{1, \infty}  \|_{Y} \to 0$ 
as $k \to \infty$.
\end{proposition}

\begin{proposition}[Closedness of $\cA_W$]\label{prop:closed}

Assume that  $\| \tw_{1, n} \|_{Y} \leq 1$, $\tw_{1, n} \to \tw_{1,\infty}$ in $Y$ 
and $\cA_W( \tw_{1, n} ) \to g$. 
We have $\cA_W(\tw_{1, \infty}) = g$. 

\end{proposition}

From Proposition~\ref{prop:onto}, \ref{prop:fix_compact}, \ref{prop:closed}, we directly obtain:

\begin{proof}[Proof of Theorem~\ref{thm:non}]

Recall the $Y$-norm from \eqref{norm:fix} 
and the map $\cA_W$ from \eqref{eq:the:fixed:point}. We consider the ball $B_Y(1) \teq \{ \tw_1 : \| \tw_1 \|_Y \leq 1:  \tw_1(0) = \tw_{1,\init} \}$, which is a closed, non-empty, convex set.
For example, $ \es^{2/3} \tw_{1,\init} \in Y$.  Proposition \ref{prop:onto} establishes that $\cA_W$ maps $B_Y(1)$ into $B_Y(1)$;
Proposition \ref{prop:fix_compact} establishes that $\cA_W( B_Y(1))$ is compact.
We further show that $\cA_W: B_Y(1) \to B_Y(1)$ is continuous in $Y$-norm. 

Suppose that $ \hw_{1, n} \in B_Y(1)$ and  $\hw_{1, n} \to \hw_{1, \infty}$ as $n\to \infty$. Since $\cA_W$ is compact, any subsequence of the image $\{\cA_W(\hw_{1,n_k})\}_k$ admits a further convergent subsequence. Since $\cA_W$ is a closed operator, we know the limit must be $\cA_W(\hw_{1,\infty})$, independent of the choice of subsequence $\cA_W(\hw_{1,n_k})$. Hence, the entire image sequence $\cA_W(\hw_{1,n})$ converges to $\cA_W(\hw_{1, \infty})$, and thus $\cA_W$ is continuous.%

Using Schauder fixed-point theorem, we construct 
a fixed point $\tw_{1}$ in this ball $B_Y(1)$: $\cA_W(\tw_1) = \tw_1$.
Upon defining 
$(\tw_2,\tFm, \Falg ) \teq (\cA_2(\tw_1), \cA_{\rm{mic}}( \tw_1 ), \cA_{\mf{alg}}(\tw_1))$
by construction, 
$\tw_1, \tw_2, \tFm, \Falg$ solves \eqref{eq:non_W}. 
Using the definitions of the $Y$ norm in~\eqref{norm:fix}, the energies \eqref{eq:non_E} and Proposition~\ref{prop:onto}), 
we deduce that~\eqref{eq:solu_small}, \eqref{eq:solu_small:W2}, and \eqref{eq:small_Yeta} hold, thereby conclude the proof of Theorem~\ref{thm:non}. 
\end{proof}

\

The following subsections are dedicated to the proof of Propositions~\ref{prop:onto},
\ref{prop:fix_compact}, and \ref{prop:closed}. In subsection~\ref{sec:S2}, we recall suitable estimates for the linear map $\cA_2$ 
and the semigroup $e^{\cLE s}$ from \cite{BCGJVY26}.
In subsection~\ref{sec:fix_pt} we prove Proposition~\ref{prop:onto}, while in subsection~
\ref{sec:compact_closed}, we prove Proposition \ref{prop:fix_compact}, and \ref{prop:closed}.

\subsubsection{Estimates on $\cA_2$}\label{sec:S2}
Recall the decomposition~\eqref{thm:coer_est} of $\cX_{\mathbb C,\etau}^{2 \kk}$ into stable and unstable modes. %
We recall the following  decay and smoothing estimates for the stable and unstable parts of $\cK_\kk$ from  \cite[Lemma 9.7]{BCGJVY26}, which uses the semigroup estimates in  \eqref{eq:decay_stab},  \eqref{eq:decay_unstab} :
\begin{lemma}\label{lem:decay_Km}
For any real-valued $f \in \cXu^{2\kk}$, we have 
\[
\bal
 \| \Re \, ( \operatorname e^{s \cLE} \pis \cK_\kk f ) \|_{\cXu^{2\kk+6}} 
 & \les \operatorname  e^{-\lam_{\st} s  }  \| f \|_{\cXu^{2\kk}}, \\
 \| \Re \, ( \operatorname e^{ - s \cLE} \piu \cK_\kk f ) \|_{\cXu^{2\kk+6}} 
& \les \operatorname e^{\lam_{\un} s }  \| f \|_{\cXu^{2\kk}},
\eal
\]
for all $s\geq 0$, where $\lam_{\un}$ and $\lam_{\st}$ are as in~\eqref{eq:decay_para}.
\end{lemma}

Note that  the operator $\cA_2$ defined in \eqref{def:A2} is the same as that in \cite{BCGJVY26}. 
We recall the following estimates 
for $\cA_2$ from \cite[Lemma 9.8]{BCGJVY26}, which uses 
the above Lemma \ref{lem:decay_Km} and Proposition \ref{prop:far_decay}. 
Note that these estimates are \emph{exactly} the same as those in \cite{BCGJVY26}.

\begin{lemma}\label{lem:A2}

Recall $\lam_{\st} < \f{2}{3}\om$ from \eqref{eq:decay_para}. For $\hw_1 \in Y$ and for all $s\geq 0$ we have
\[
 \|\cA_2( \hw_1 )(s) \|_{\cXu^{2\kk+6}} \les 
\operatorname  e^{-\lam_{\st} s} 
 \sup_{s \geq 0} \operatorname e^{ \f{2}{3} \om s  } \| \hw_1(s) \|_{\cXu^{2\kk}}.
 \]

\end{lemma}

\subsection{Proof of Proposition \ref{prop:onto} }\label{sec:fix_pt}

In this section, we prove Proposition \ref{prop:onto} 
via a bootstrap argument. Recall the  notations from the beginning of Section \ref{sec:solu}. Per the assumption of Proposition~\ref{prop:onto}, let $  \|  \hw_1 \|_{\cXu^{2\kk}}  < \es^{2/3} $. 
Define $\tw_2$ using \eqref{eq:non_fix:W2}, and then define $\tw_1$ as the solution of~\eqref{eq:non_fix}. Denote 
\[
  \tw_2  = \cA_2( \hw_1 ),
  \quad \tw = \tw_1 + \tw_2 .
\]

\paragraph{Bootstrap assumptions}

We assume the following bootstrap bounds  
 \bseq\label{eq:EE_boot}
 \begin{align}
  E_{\kk+2, \etau}(s)   & <  \es^{ 1 - 2 \ssa } =   \d^{ 1 - 2\ssa } \operatorname e^{- (1 - 2 \ssa) \om  s  }, \label{eq:EE_boot:a} \\
   \| \tw_1 \|_{ \cXu^{2\kk} } & < \es^{ \f23 } =  \d^{ \f{2}{3} } \operatorname e^{- \f{2}{3} \om  s  } , \label{eq:EE_boot:b} \\
  \quad E_{\kk+2, \etab}(s) & < \d^{ 2 \ssa } , \label{eq:EE_boot:c} \\
  \int_0^{s} \f{1}{\e_{\tau}} \| \tFm \|^2_{\cELbl^{2\kk+4}} & < 1 \label{eq:EE_boot:d} ,
  \end{align}
  \eseq
for $s \in [0, \bar s], \bar s > 0$, where $\ssa = 10^{-4}$ is chosen in \eqref{eq:idea_size} and is a small parameter satisfying
\beq\label{eq:EE_para_k}
 0 < \ssa = 10^{-4} < \min( \f{2}{3} - \f{1}{2}, \ \f{1}{10} ).
\eeq

In the following sections, our goal is to show that there exists  $\d_0 = \d_0(\kk, \etau, \etab)$ such that these bounds can be improved  for any $\d < \d_0$ and $s \in [0, \bar s]$. 
We improve \eqref{eq:EE_boot:a} by estimating $E_{\kk+2, \etau}$ in Section \ref{sec:EE_sub_norm_onto}, improve \eqref{eq:EE_boot:b} in Section \ref{sec:sub_norm_Xk}, 
improve \ref{eq:EE_boot:c} and \eqref{eq:EE_boot:d}  in Section \ref{sec:EE_crit_norm_onto}.

Since we have fixed $\kk, \etau, \etab, \ell_i$, the following implicit constants $C$ 
or those in the notation ``$\les$" can depend on $\kk, \etau,\etab $ but independent of $s, \d, \es$.

\paragraph{Estimate of $\tw_2$}
Using Lemma \ref{lem:A2}, $\es = \d \operatorname e^{-\om s }$ \eqref{eqn: knudsen-number}, 
$ \| \hw_1\|_{\cXu^{2\kk}} < \es^{2/3}$, and $\lam_{\st} > ( \f23 - \ssa ) \om$ by \eqref{eq:decay_para}, we obtain 
\bseq\label{eq:est_W12}
\beq\label{eq:est_W12:a}
  \|\tw_2 \|_{\cXu^{2\kk+6}}   \les  
  \operatorname e^{-\lam_{\st} s  } \sup_{s \geq 0} \operatorname e^{\f23 \om s } \| \hw_1 \|_{\cXu^{2\kk}}
\les \d^{ \f23 }   \operatorname e^{-\lam_{\st} s  }  \les      \es^{2/3-\ssa} .  \\
\eeq
Under the bootstrap assumption \eqref{eq:EE_boot}, using \eqref{eq:non_E} and Lemmas \ref{def: cFE-cFM},  we estimate 
\beq
\bal
  \| \tFM\|_{\cEu^{2\kk+4} }
   & \les \| \tw\|_{\cXu^{2\kk+4}}
\les   E_{\kk+2, \etau}^{1/2} +\|\tw_2 \|_{\cXu^{2\kk+4}}  \les \es^{ 1/2 - \ssa }, \\
  \| \tFM\|_{\cEu^{2\kk } } 
   & \les   \| \tw_1 \|_{\cXu^{2\kk}} +  \| \tw_2 \|_{\cXu^{2\kk}}
  \les \es^{ 2/3 -\ssa } .
  \eal
\eeq
\eseq

Recall the initial data $\tw_2(0) , \tw_{2,{\mathsf u}}( 0 )$ from 
\eqref{eq:W2_form} and \eqref{eq:non_fix:W2}, which 
 depend on $\hw_1$. Using  Lemma  \ref{lem:decay_Km}, 
$ \| \hw_1 \|_{ \cXu^{2\kk}} \leq \es^{2/3}$, 
$\lam_{\un} <  \f{2}{3}  \om$ by \eqref{eq:decay_para}, and $\es = \d \operatorname e^{-\om s}$ \eqref{eqn: knudsen-number}, we obtain 
\[
\bal 
\| \tw_{2,{\mathsf u}}( 0 ) \|_{\cXu^{2 \kk+6}}
 &= \left\| \int_{ 0}^{\infty} \operatorname e^{- \cLE s } \piu \cK_\kk( \hw_1) (s) \ds \right\|_{\cXu^{2 \kk+6}}
 \les \int_0^{\infty} \operatorname e^{ \lam_{\un} s} \es^{ \f23} \ds
\les \d^{\f23 } \int_0^{\infty} \operatorname e^{ (\lam_{\un} - \f23 \om ) s} \ds 
\les \d^{ \f23 }.
\eal 
\]

From the definition of $\tw_{2,{\mathsf u}}( 0 )$ and the projection $ \piu$ in \eqref{eq:W2_form}, 
$\tw_{2,{\mathsf u}}( 0 ) $ can be written as $\Re \, g$ for some $ g \in \cX_{\mathrm{un}}^{2\kk}$. Using \eqref{eq:W2_form} and the above estimate, for any $n\geq 0$, we obtain
\[
\| \tw_{2,{\mathsf u}}( 0 ) \|_{\cXu^{n}}
= \| \Re \, g \|_{\cXu^{n}}
\les_n \| \Re \, g \|_{\cXu^{2\kk }}  = \| \tw_{2,{\mathsf u}}( 0 ) \|_{\cXu^{2\kk}} \les_n
\| \tw_{2,{\mathsf u}}( 0 ) \|_{\cXu^{2\kk+6}} \les_n \d^{2/3}.
\]
From \eqref{eq:W2_form}, since $\tw_2(0) = - \tw_{2,{\mathsf u}}( 0 ) \oldchi\bigl(\tfrac{y}{8 R_4}\bigr)$ has compact support $\supp( \tw_2(0)) \subset B(0, 8 R_{\etau})$ and $\oldchi$ is a smooth cutoff function, using the definition of the $\cX^k_{\eta}$ norms \eqref{def: cXek} and the above estimate, for any $n\geq0$, we obtain 
\bseq\label{eq:est_init}
\beq
\| \tw_2(0) \|_{ \cXb^n}
\les_n \| \tw_2(0) \|_{ \cXu^n} \les_n \d^{2/3}. 
\eeq
where the implicit constants can depend on $R_4, \kk$ (these parameters are fixed throughout this section) and $n$. 
Using \eqref{eq:est_init} and the assumption \eqref{eq:IC:small} on $\tw_1, \tFm$, we yield 
\beq
   \| \tw( 0 ) \|_{\cXb^{2\kk+4} } 
    + \| \tFm (0) \|_{\cEbl^{2\kk+4}}
    +\| \Falg \|_{\cAbl^{2\kk+4}}
   \les    \| \tw_1( 0 ) \|_{\cXb^{2\kk+4} } 
   +  \| \tw_2( 0 ) \|_{\cXb^{2\kk+4} } 
   + \d^{2 \ssa}
   \les \d^{2\ssa}.
\eeq
\eseq
Combining \eqref{eq:est_W12} and \eqref{eq:est_init}, we prove estimates \eqref{eq:EE_W2_est} on $\tw_2$.

\begin{remark}[Size of perturbations]\label{rem:size}
The typical size of perturbations $\|\tw_1 \|_{\cXu^{2\kk+4}}, \| \tFm\|_{\cEul^{2\kk+4}}$ is $\es^{ \f12 -\ssa}$, and $ \| \Falg \|_{\cAul^{2\kk+4}}$ is $\es^{3/2- \ssa}$. The terms $\|\tw_2\|_{\cXu^{2\kk+6} }, \| \tw_1 \|_{\cXu^{2\kk}}$ (not $\| \tw_1 \|_{\cXu^{2\kk+4}}$) satisfy much smaller bounds $\es^{ \f23-\ssa}$.

\end{remark}

\subsubsection{Energy estimates in $E_{\kk+2, \eta}$}\label{sec:EE_sub_norm_onto}

In light of Lemma \ref{lem:A2}, we already bound $\| \tw_2 \|_{\cXu^{2\kk+6}}$. 
In order to estimate $E_{\kk+2, \eta} $, we perform
$\cXe^{2\kk+4}$ energy estimates on $\tw_1$ and 
$ \cEel^{2\kk+4}$ energy estimates on $\tFm$  using equations \eqref{eq:non_fix}: 
\bseq \label{eq:non_Y1}
\beq
\bal 
 \underbrace{ \kp \B\la  ( \pa_s - (\cLEs - \cK_k)  ) \tw_1, \tw_1    \B\ra_{ \cVe^{2\kk+4} } }_{ := I_{\cL, M, \eta, 1} }
 & +  \underbrace{ \B\la (\pa_s - \Lmic) \tFm, \tFm \B\ra_{\cEel^{2\kk+4} } }_{ := I_{\cL, m, \eta, 1}} \\ 
  & = I_{\cL, M, \eta,  2} + I_{\cL, M, 3} + I_{\cL, m, \eta,  2} + 
  I_{\cL, m , \eta,  3 } +  I_{\cN, \eta} + I_{\cE, \eta} , 
  \label{eq:non_Y1:a} 
  \eal 
  \eeq
and perform $\cAel^{2\kk+4}$ energy estimates on $\Falg$ using  \eqref{eq:non_fix} 
and the definition of $\Lalg$ \eqref{def: Lalg}
\begin{align}\label{eq:non_Y1:alg}
    \underbrace{ \la ( \pa_s + (\cT + \dc - \f32 \bcv ) )  \Falg , \Falg \ra_{\cAel^{2\kk+4}} 
    }_{ \teq I_{ \cL, \mf{alg}, \eta, 1}}
   &  \teq 
  \udb{ \f1\es \la \cB _1 \Falg, \Falg \ra_{\cAel^{2\kk+4}} }_{\teq I_{\cL, \mf{alg},\eta, 2}}
   \udb{-\la  \cMM^{1/2} \dcm \tFm , \Falg \ra_{\cAel^{2\kk+4}} }_{\teq I_{\cL, \mf{alg},\eta, 3}} \nn \\
  & \quad + \udb{\es^{-1} \la \cs^{-3/2} \cQnon , \Falg \ra_{\cAel^{2\kk+4}} }_{ \teq I_{\cQnon, \eta } } \, ,  
\end{align}
where $I_{\cL, M, \cdot}, I_{\cL,m, \cdot }$ denote macro and micro linear terms 
given by  
\beq \label{eq:non_Y1:b}
\bal
   I_{\cL, M, \eta, 2} +  I_{\cL, M, \eta, 3} &:= \kp \la  (- \cI_1, - \cI_2,  \cI_2 )(\tFm) , \  \tw_1 \ra_{\cVe^{2\kk+4}}  +  \kp \la  (\cLEs - \cLE ) \tw_2, \tw_1 \ra_{\cVe^{2\kk+4}}  
, \\
I_{\cL, m, \eta, 2} &:= %
 - \la  \cPm [(V \cdot \na _X + 2 \dcm + \tdcm) \tFM] , \ \tFm  \ra_{\cEel^{2\kk+4}} , \\ 
 I_{\cL, m ,\eta ,3} & \teq \es^{-1} \la \cPm\! \big(\cM^{-1/2}\cK _1(\Falg) \big), \tFm  \ra_{\cEel^{2\kk+4}} .
 \eal 
\eeq
$I_{\cN, \eta}$ is the nonlinear term 
\beq \label{eq:non_Y1:c}
 I_{\cN, \eta}  := \tf{1}{\e_s} \la \cN( \Fexp, \Fexp), \tFm \ra_{\cEe^{2\kk+4}} ,
\quad \eta = \etau  \rm{\ or \ } \etab, 
\eeq
and $I_{\cR, \eta}$ is the remaining coupled terms and error terms
\beq \label{eq:non_Y1:d}
\bal
I_{\cR, \eta} & :=  \kp \B\la   \tw_1,  
\cFE\! \big[
  \frac1\es\cM^{-1/2}\cK _1(\Falg)+\dcm\tFm-\cMM^{-1/2}\RM
 \big]  \B\ra_{\cVe^{2\kk+4}} 
- \la    \cPm [\cMM ^{-1/2} \RM] , \tFm \ra_{\cEel^{2\kk+4}}  \\
& \teq  I_{\cR, M, \eta} + I_{\cR, m, \eta} .
\eal 
\eeq
\eseq

\paragraph{Estimates of linear terms for $\tw, \tFm$
with $\eta = \etau$ }
Note that the weights in the $\cX$-norm \eqref{def: cXek} %
is $s$-independent.
Using the coercivity estimates \eqref{eq:coer_Vk} for $\cLEs$ and 
Theorem \ref{thm:Lmic_summary} with $(k, \eta) \rsa (2\kk+4, \etau)$, we estimate
$I_{\cL,M,1}$ and $I_{\cL,m,1}$ as
\begin{align}\label{eq:lin_M1}
& \f{1}{2} \dds  (\kp \| \tw_1 \|_{\cVu^{2\kk+4}}^2 + \| \tFm \|_{\cEul^{2\kk+4}}^2)
+ \lam_1 \kp \| \tw_1 \|_{\cXu^{ 2\kk+4}}^2
+  (2\lame - C \es^{ \sLam } ) \| \tFm \|_{\cEul^{2\kk+4}}^2
+  \f{ (\bCg - C \es^{ \sLam }  ) } { 8 \es} \| \tFm \|_{\cELul^{2\kk+4}}^2  \nn \\ 
  & \quad  \leq \kp \la  (\pa_s -  (\cLEs - \cK_\kk) ) \tw_1 , \tw_1 \ra_{\cVu^{2\kk+4}} 
  +  \la (\pa_s - \cL_\msf{mic} ) \tFm, \tFm \ra_{\cEul^{2\kk+4} } \nn\\& \quad  = I_{\cL, M, \etau, 1} + I_{\cL, m, \etau, 1} \, ,
\end{align}
where $\lame$ is defined in \eqref{eq:eta_constraint} or \eqref{eq:lam_eta}
\[
 2 \lame = \f12 \bcx (\etab - \etau).
\]

Next, we estimate the interaction between the macro and micro parts in $I_{\cL, M, \etau, 2}$. 
Using the definition of $\cV$ norm in \eqref{norm:V} and estimate \eqref{eq:est_cross:b} with 
$ \eta = \etau$, we estimate $I_{\cL, M, \etau, 2}$ 
\beq\label{eq:lin_M2}
\bal
  I_{\cL, M, \etau, 2} & =  \kp \big\la \tw_1, \ (- \cI_1, - \cI_2,  \cI_2 )(\tFm) \ra_{ \cX_{\etau}^{2\kk+4}}
  +  \kp \varpi_{\kk + 1,\etau}^{\prime} \la \tw_1, \  (- \cI_1, - \cI_2, \cI_2)(\tFm) \ra_{ \cXu^{2\kk}}   \\
    & = \kp \la \tw_1,  \ (- \cI_1, - \cI_2,  \cI_2 )(\tFm)   \ra_{ \cX_{\etau}^{2\kk+ 4}}
  + O(  \| \tFm\|_{\cYLul^{2\kk+2} }  \| \tw_1 \|_{\cXu^{2\kk}} ). 
  \eal
\eeq

Recall the map \eqref{def: cFE-cFM} and $\tw = \tw_1 + \tw_2$. Using 
$\tFM = \cFM(\tw_1) + \cFM(\tw_2)$, Lemma \ref{def: cFE-cFM}, and estimate \eqref{eq:est_cross:b} with $\eta  = \etau$ , we estimate $I_{\cL, m, \etau, 2}$ 
\[
\bal
  I_{ \cL, m, \etau, 2 }  & = 
  - \big\la  \cPm [(V \cdot \na _X + 2 \dcm + \tdcm) \tFM(\tw_1)] , \  \tFm \big\ra_{\cEul^{2\kk+4}} \\ 
   & \qquad - \big\la  \cPm [(V \cdot \na _X + 2 \dcm + \tdcm) \tFM(\tw_2)] , \ \tFm \big\ra_{\cEul^{2\kk+4}}  \\
& =    - \big\la  \cPm [(V \cdot \na _X + 2 \dcm + \tdcm) \tFM(\tw_1)] , \  \tFm \big\ra_{\cEul^{2\kk+4}}
+ O(    \| \tFm\|_{\cELul^{2\kk+4 } } 
  \| \tw_2 \|_{\cXu^{2\kk+4}} ). 
\eal 
\]
We estimate the main terms in $I_{\cL, M, \etau, 2}$ and $I_{\cL, m, \etau, 2}$ together using \eqref{eq:est_cross:a} in Proposition \ref{prop:EE_cross} and combine the error terms using 
$ \|\tw_1 \|_{\cXu^{2\kk }} \les \|\tw_1 \|_{\cXu^{2\kk+4} }$:
\bseq\label{eq:lin_mM2}
\beq
  |I_{\cL, m, \etau, 2} + I_{\cL, M, \etau,  2}|
  \les   \| \tFm\|_{\cELul^{2\kk+4}  }  ( \| \tw_1 \|_{\cXu^{2\kk+4}} + \| \tw_2\|_{ \cXu^{2\kk+4}}  ) .
\eeq

Using Cauchy--Schwarz inequality and the energy $E_{\kk+2, \etau}$ \eqref{eq:non_E}, 
we obtain 
\beq
    |I_{\cL, m, \etau, 2} + I_{\cL, M, \etau, 2}| 
    \les \es^{1/2} \left(  E_{\kk+2, \etau} +  \| \tw_2 \|^2_{\cXu^{2\kk+4}}
+ \f{1}{\es} \| \tFm\|_{\cELul^{2\kk+4} }^2  \right) .
\eeq
\eseq

For $I_{\cL, M, \etau, 3}$, we first recall the definition of $\cVe$ norm in 
\eqref{norm:V} and the equivalence between the $\cXe^{2\kk+4}$ and $\cVe^{2\kk+4}$ norm in Lemma \ref{lem:norm_equiv_XZ}.  Applying Proposition \ref{prop:error_diff},  Cauchy--Schwarz inequality, and using the energy $E_{\kk+2, \etau}$ in \eqref{eq:non_E} we estimate
\beq\label{eq:lin_M3}
\bal
  |I_{\cL, M, \etau, 3}| & \les \| \tw_1 \|_{\cXu^{2\kk+4}}
  \| ( \cLEs - \cLE ) \tw_2 \|_{\cXu^{2\kk+4}}  \les \es^2 E_{\kk+2, \etau}^{1/2} \| \tw_2 \|_{\cXu^{2\kk+ 6}}   .
\eal
\eeq

For $I_{\cL,m,\eta, 3}$ in \eqref{eq:non_Y1:b} 
with $\eta = \etau, \etab$, using Corollary \ref{cor:DaA1}, for any $\ups > 0$,  we bound 
\beq\label{eq:lin_m3}
\bal
 |I_{\cL, m , \eta, 3}|  & \les \es^{-1}  \| \tFm \|_{\cELel^{2\kk+4}} 
 \| \Falg \|_{\cALel^{2\kk+4}}
 \les \es^{-1} \ups \| \tFm \|_{\cELel^{2\kk+4}}^2 
 + \es^{-1} \ups^{-1} 
 \| \Falg \|_{\cALel^{2\kk+4}}^2 .
 \eal 
\eeq

\paragraph{Estimate of linear terms for $\Falg$}

Next, we estimate the linear terms for $\Falg$ in \eqref{eq:non_Y1:alg}. 
We perform $\cAel^{2\kk+4}$ estimates with $\eta \in \{ \etau, \etab\}$.
Using Lemmas \ref{lem:Z-tau} for $ I_{\cL, \mf{alg}, \eta, 1}$ with $\ups = 1$ , we bound 
\begin{align*}
 & \f12 \dds \| \Falg \|_{\cAel^{2\kk+4}}^2
+ 2 (\lam_{\eta} - C \es^{\sLam }) \| \Falg \|_{\cAel^{2\kk+4}}^2  
 - C \es^{ \sLam - 1 }  \| \Falg \|_{\cALel^{2\kk+4}}^2
 \leq I_{\cL, \mf{alg}, \eta,  1}  ,
 \end{align*}
where $\lam_{\eta}$ is given by 
\beq\label{eq:lam_eta_racall}
\lam_{\eta} = \f{\bcx}{4} ( \etab - \eta).
\eeq

Using the coercivity estimates for $\cB_1$ in Lemma \ref{lem:B_Oper_Dab}, 
we control the above negative terms and yield 
\begin{align}\label{eq:lin_alg_12}
 \f12 \dds \| \Falg \|_{\cAel^{2\kk+4}}^2
& + 2 (\lam_{\eta} - C \es^{\sLam }) \| \Falg \|_{\cAel^{2\kk+4}}^2 
+ \f12   \es^{-1} \la - \cB_1 \Falg, \Falg \ra_{\cAel^{2\kk+4}}
+ ( \f12 \clam \es^{-1} - C \es^{\sLam-1} )
 \| \Falg \|_{\cALel^{2\kk+4}}^2  \nn \\
 &\leq I_{\cL, \mf{alg}, \eta, 1}  + I_{\cL, \mf{alg}, \eta, 2} .
 \end{align}

For $I_{\cL, \mf{alg}, 3}$ in \eqref{eq:non_Y1:alg}, using Lemma 
\ref{lem:dabdM} with $k = 2\kk+4$  and the Young's inequality, we bound 
\beq\label{eq:lin_alg_3}
\bal
  |I_{\cL, \mf{alg}, 3} | 
& \les  \es^{ \f{1-\om}{2(1 + \om) } } \| F_m \|_{\cELel^{2\kk+4}} 
 \B( 
 \es^{-1}  \| \Falg \|_{\cALel^{2\kk+4}}^2
 + \| \Falg \|_{\cAel^{2\kk+4} }^2
\B)^{1/2} \\
& \les  \es^{  \ssa }  \B( 
 \es^{-1} \| \Falg \|_{\cALel^{2\kk+4}}^2 
 + \| \Falg \|_{\cAel^{2\kk+4} }^2
\B)
+ \es^{ \f{1-\om}{1 + \om } - \ssa}  \| F_m \|_{\cELel^{2\kk+4} }^2 . 
\eal 
\eeq

\paragraph{Estimates of nonlinear terms $I_{\cN}$ for $\tFm$}

Consider $\eta = \etau$ or $\etab$. For the nonlinear terms $I_{\cN}$,  we use $\Fexp = \tFm + \tFM$ by \eqref{eq:non_decomp} to decompose
\[
\bal
  &  \la \cN( \Fexp, \Fexp ), \tFm \ra_{\cEel^{2\kk+4}} \\
   & =   \la  \cN(\tFm, \tFm) , \tFm \ra_{\cEel^{2\kk+4}}
   +    \la  \cN(\tFM, \tFm) , \tFm \ra_{\cEel^{2\kk+4}}   
   + \la  \cN(\tFm, \tFM) , \tFm \ra_{\cEel^{2\kk+4}}
   + \la  \cN(\tFM, \tFM) , \tFm \ra_{\cEel^{2\kk+4}} \\
   & := I_\Nmm + I_\NMm
   +I_\NmM + I_\NMM.
   \eal
\]

Applying \eqref{eq:non_Q:micro}  in Lemma \ref{lem:commut-weight-derivII} to $I_\Nmm$, \eqref{eq:non_Q:macro:mM} 
with $(f, g, \eta_1, \eta_2)  = (\tFm, \tFM, \eta, \etab)$ to $I_\NmM$,
 \eqref{eq:non_Q:macro:Mm} 
with $(f, g, \eta_1, \eta_2)  = (\tFM, \tFm, \etab, \eta)$ to $I_\NMm$,
and \eqref{eq:non_Q:macro:MM2} with $\eta \in \{ \xeta, \etab \}$ to $I_\NMM$, and then using \eqref{eq:macro_Y} in Lemma  \ref{lem:macro_UPB} to bound $\tFM = \cFM(\tw)$, we obtain
\bseq\label{eq:est_non}
\beq
\bal
   |I_\Nmm | & \les \| \tFm \|_{\cEbl^{2\kk+4}} \| \tFm \|_{\cELel^{2\kk+4 }} 
   \|   \tFm  \|_{\cELel^{2\kk+4} } 
  \les  \| \tFm \|_{\cEbl^{2\kk+4}} 
   \|   \tFm  \|_{\cELel^{2\kk+4 } }^2,  \\
  |I_\NmM| & \les 
\| \tFm \|_{\cELel^{2\kk+4 }}    \| \tFM \|_{\cEbl^{2\kk+4}} 
   \|   \tFm  \|_{\cELel^{2\kk+4} } 
  \les \| \tw \|_{\cXb^{2\kk+4}}  \|   \tFm  \|_{\cELel^{2\kk+4  } }^2 ,  \\
  |I_\NMm| & \les 
  \| \tFM \|_{\cEbl^{2\kk+4}} \| \tFm \|_{\cELel^{2\kk+4 }} 
   \|   \tFm  \|_{\cELel^{2\kk+4} } 
  \les \| \tw \|_{\cXb^{2\kk+4}}  \|   \tFm  \|_{\cELel^{2\kk+4  } }^2 ,  \\
    |I_\NMM| & 
  \les \| \tFM \|_{\cEu^{2\kk+4}  }
    \| \tFM \|_{\cEu^{2\kk } } 
        \|   \tFm  \|_{\cELel^{2\kk+4  } } ,
   \eal
\eeq
where we have used $ \| f \|_{\cE_{\Lam, \eta}^i } \les   \| f \|_{\cELel^i } $
 and $ \| f \|_{\cEe^i } \les   \| f \|_{\cEel^i } $ for any $l \geq 0$. 

For $\eta = \etab$ or $\etau$,
combining the above estimates and using the energy $E_{\kk+2, \etab }$ \eqref{eq:non_E}, 
we get 
\begin{align}\label{eq:est_non:b}
     |I_{\cN, \eta}|=   \f{1}{\es}   |\la \cN( \Fexp, \Fexp ), \tFm \ra_{\cEe^{ 2\kk+4  }}|
    & \les  \f{1}{\es} \B( E_{\kk+2, \etab }^{1/2} \| \tFm \|_{\cELel^{2\kk+4  }}^2 
+ \| \tFM \|_{\cEu^{2\kk+4}  }
    \| \tFM \|_{\cEu^{ 2\kk } } 
        \|   \tFm  \|_{\cELel^{2\kk+4  } } \B). 
\end{align}
\eseq

\paragraph{Estimates of nonlinear terms $I_{ \cQnon, \eta}$ for $\Falg$}

Recall  $I_{\cQnon, \eta}$ from \eqref{eq:non_Y1:alg} 
and  $\cQnon$ from \eqref{eq:non_fix:c}. 
\[
I_{\cQnon, \eta} =  \es^{-1} \la \cs^{-3/2} \cQnon , \Falg \ra_{\cAel^{2\kk+4}} , 
\quad  \cQnon   =  \cQ (  \Falg + \mu(\vc)^{1/2}\Fexp , \Falg) 
    +  \cQ (\Falg, \mu(\vc)^{1/2}\Fexp )  .
\]

Applying \eqref{eq:trilinear_Hk:Qnon} in Lemma \ref{lem:D-Qalg} with $k \rsa 2 \kk + 4$ 
and then \eqref{lem:B_Oper_Dab}, the energy $E_{\kk+2, \etab}$ \eqref{eq:non_E} with $M > 1$, 
and Lemma \ref{lem:macro_UPB}, for $\eta =\etau, \etab$, we obtain 
\begin{align}\label{eq:est_non_alg}
I_{\cQnon, \eta} 
& \les  \es^{-1}  \B( ( \norm{\Falg}_{\cAbl^{2\kk+4}} +  \norm{\tFm}_{\cEbl^{2\kk+4} } 
+  \norm{\tFM}_{\cEbl^{2\kk+4} }  ) 
\la  (- \cB_1 ) \Falg,  \Falg \ra_{\cAel^{2\kk+4} }  \nn  \\ 
& \quad +  \norm{\Falg}_{{\cAel^{2\kk+4} }}\norm{\tFm}_{ \cALbl^{2\kk+4} }  \norm{\Falg}_{ \cALel^{2\kk+4} }  \B)  \nn  \\ 
& \les 
 \es^{-1}  \B( E_{\kk+2, \etab}^{1/2}   
 \cdot \la (-\cB_1 )  \Falg,   \Falg \ra_{\cY_{\eta, \ell}^{2\kk+4} }    +  \norm{\Falg}_{{\cAel^{2\kk+4} }}\norm{\tFm}_{ \cALbl^{2\kk+4} }  \norm{\Falg}_{ \cALel^{2\kk+4} }  \B) \, . 
\end{align}

\paragraph{Estimate of remaining terms $I_{\cR, \eta}$ }

Recall $I_{\cR, \eta}$ from \eqref{eq:non_Y1:d}. 
Using   Lemma \ref{lem:macro_couple_lower} 
with $\eta= \etau, \etab$, we bound 
 \bseq\label{eq:error_etau_onto}
\beq\label{eq:error_etau_onto:a}
\bal
 I_{\cR,M, \eta} 
 & \les  
 \| \tw_1 \|_{\cXe^{2\kk+4}}
   \B\| \cFE \bkt{
    \f1\es  \cM^{-1/2} \cK _1 (\Falg)
    + \dcm \tFm
    - \cMM^{-1/2}\RM
    } \B|_{\cXe^{2\kk+4 } }  \\
   &  \les 
   E_{\kk+2, \eta}^{1/2}
( 
     \es^{-1}  \| \Falg \|_{\cALel^{2\kk+4}}
     + \one_{\eta = \etab} \cdot \es  \| \Falg \|_{\cALbl^{2\kk+4}}
    +  \| \tFm \|_{ \cELe^{2\kk+4} } 
    + \es^3 ) \\
  & \les \es^3    E_{\kk+2, \eta}^{1/2}  
  + \es^{\ssa} E_{\kk+2, \eta}  
  + \es^{ -\ssa}  \| \tFm \|_{\cELe^{2\kk+4} }^2
+ \es^{-\ssa - 2} 
\| \Falg \|_{\cALul^{2\kk+4}}^2 
+ \one_{\eta = \etab} \es^{2 -\ssa}  \| \Falg \|_{\cALbl^{2\kk+4}}^2.
  \eal  
\eeq

For the error term $I_{\cR,m ,\eta}$ \eqref{eq:non_Y1:d}, 
since $\ell \geq 0$,  for any $\ups \in (0, 1)$, using 
Lemma \ref{lem:err-alpha}  with $\eta = \etau$ or $\etab$ yields
\beq\label{eq:error_etau_onto:b}
   | \la    \cPm [\cMM ^{-1/2} \RM] , \tFm \ra_{\cEel^{ 2\kk+4  }}| 
    \les   \| \tFm \|_{\cELe^{2\kk+4} }  
    \les  \f{\ups}{\es}  
   \| \tFm \|_{\cELel^{2\kk+4  }}^2  + \ups^{-1} \es .
  \eeq
  \eseq

\paragraph{Consequences of the bootstrap assumptions}

We treat all the terms except the coercive terms in \eqref{eq:lin_M1} perturbatively. Under the bootstrap assumptions \eqref{eq:EE_boot}, using the bounds \eqref{eq:est_W12}, 
\eqref{eq:EE_para_k},  we simplify the estimates \eqref{eq:lin_mM2}, \eqref{eq:lin_M3}  with $\eta = \etau$
\beq\label{eq:non_Y1_boot}
\bal
    |I_{\cL, m, \etau, 2} + I_{\cL, M, \etau, 2}| 
   & \les \es^{1/2} (  E_{\kk+2, \etau} +  \| \tw_2 \|_{\cXu^{2\kk+4}}^2
+ \f{1}{\es} \| \tFm\|_{\cELul^{2\kk+4} }^2  )  \\
& \les \es^{1/2} ( \es^{ 1 - 2 \ssa } + \f{1}{\es} \| \tFm\|_{\cELul^{2\kk+4} }^2 ) 
\les \es + \es^{1/2} \cdot \f{1}{\es}\| \tFm\|_{\cELul^{2\kk+4} }^2  , \\
|I_{\cL,M, \etau, 3}| & \les
\es^2 E_{\kk+2, \etau}^{1/2} \| \tw_2 \|_{\cXu^{ 2\kk+6 }}  \les  \es^{2} \cdot \es^{ 1/2 - \ssa} \es^{2/3-\ssa} \les \es^2 ,  \\
\eal
\eeq

For $\eta = \etab$ or $\etau$,  using \eqref{eq:EE_boot},  we simplify \eqref{eq:error_etau_onto} 
\beq\label{eq:error_boot}
\bal
| I_{\cR, \eta}| & \leq | I_{ \cR, M, \eta}|  + |I_{\cR, m , \eta}|
\leq 
C \es^{\ssa} E_{\kk+2, \eta} +
\es^{-\ssa - 2} 
\| \Falg \|_{\cALul^{2\kk+4}}^2  
+ \one_{\eta = \etab} \es^{2 -\ssa}  \| \Falg \|_{\cALbl^{2\kk+4}}^2 
 \\
 & \qquad \qquad \qquad  \qquad \qquad \quad 
 + ( \es^{-\ssa} + \f{\ups}{\es} ) \| \tFm\|^2_{\cELel^{2\kk+4} } +
  C \es^2  +  \ups^{-1} \es.
\eal
\eeq

For $\eta = \etab$ or $\etau$, since $\f{1}{6} - 2\ssa > \ssa$ \eqref{eq:EE_para_k} and $\es \les \d$ from \eqref{eqn: knudsen-number}, 
using \eqref{eq:EE_boot},  we simplify the estimate \eqref{eq:est_non:b} 
\bseq\label{eq:non_boot}
\beq\label{eq:non_boot:exp}
\bal
|I_{\cN, \eta} | & \les  \d^{ \ssa} \cdot  \f{1}{\es}  \| \tFm \|_{\cELe^{2\kk+4}}^2 
+ \es^{ \f{1}{2}-\ssa + \f{2}{3} - \ssa - 1}
        \|   \tFm  \|_{\cELe^{2\kk+4 } }  \\
    & \les \es +  ( \d^{\ssa} + \es^{2 ( \f{1}{6} -2 \ssa )   } ) \cdot  \f{1}{\es}  \| \tFm \|_{\cELe^{2\kk+4}}^2
    \les \es +   \d^{\ssa}  \cdot  \f{1}{\es}  \| \tFm \|_{\cELe^{2\kk+4}}^2.
\eal
\eeq
Using \eqref{eq:EE_boot} and Cauchy-Schwarz inequality, for any $\ups \in (0, 1)$ 
and $\eta \in \{ \etau, \etab\}$, we simplify \eqref{eq:est_non_alg} as 
\beq\label{eq:non_boot:alg}
\bal
 |I_{\cQnon, \eta}|
 \leq  \f{C \d^{\ssa} + \ups}{\es}  \la (-\cB_1 )  \Falg,   \Falg \ra_{\cAel^{2\kk+4} }
 +  
 \f{C }{\es \ups}   \| \Falg \|_{\cAel^{2\kk+4}}^2 \|  \tFm \|_{\cELbl^{2\kk+4}}^2.
\eal
\eeq
\eseq

\paragraph{Summary of the estimates}

Recall $\ssa < 10^{-3}$ from \eqref{eq:idea_size}.  Applying  estimates \eqref{eq:lin_M1}, \eqref{eq:non_Y1_boot}, \eqref{eq:error_boot},  \eqref{eq:non_boot} with $\eta = \etau$, and 
\eqref{eq:lin_M3} to \eqref{eq:non_Y1}, $\es \leq \d$ by \eqref{eqn: knudsen-number}, and choosing $\d$ small enough, we derive
\[
\bal
 \f{1}{2} \dds ( \kp \| \tw_1 \|_{\cVu^{2\kk+4}}^2 + \| \tFm \|_{\cEul^{2\kk+4}}^2)  \leq &  -\lam_1 ( \kp \| \tw_1 \|_{\cVu^{2\kk+4}}^2 + \| \tFm \|_{\cEul^{2\kk+4}}^2)
 \\
 & + \f{1}{\es} ( 
 - \f{\bCg}{ 8 } + C \es^{1/ 2} + \ups + C\d^{ \ssa} + \es^{1-\ssa} ) \| \tFm \|_{\cELul^{2\kk+4} }^2   \\
 & +C \es^{\ssa} E_{\kk+2, \etau} + 
  C (\es^{-1}  \ups^{-1}  + \es^{-\ssa - 2} ) \| \Falg \|_{\cALul^{2\kk+4}}^2 
 +   C (1 + \ups^{-1})\es . 
\eal 
\]

Note that for $\eta = \etau$, we do not have the term $ \es^{2 -\ssa}  \| \Falg \|_{\cALbl^{2\kk+4}}^2 $ from \eqref{eq:error_boot}.  Choosing $\ups = \f{1}{500} \bCg$ and $\d >0$ small enough (depending on $\kk, \etau$)  so that $\es \leq \d$ is very small (by \eqref{eqn: knudsen-number}), we establish 
\beq\label{eq:EE_Y1:exp}
\bal
 \f{1}{2} \dds ( \kp \| \tw_1 \|_{\cVu^{2\kk+4}}^2 + \| \tFm \|_{\cEul^{2\kk+4}}^2 ) &  \leq - \lam_1  (\kp \| \tw_1 \|_{\cVu^{2\kk+4}}^2 + \| \tFm \|_{\cEul^{2\kk+4}}^2 )
 -  \f{ \bCg  }{ 12 \es} \| \tFm \|_{\cELul^{2\kk+4} }^2 \\
 & \quad +C \es^{\ssa} E_{\kk+2, \etau} 
 +C \es^{-2 -\ssa}   \| \Falg \|_{\cALul^{2\kk+4}}^2  +  C \es . 
 \eal 
\eeq

For $\Falg$ and $\eta \in \{ \etau, \etab\}$, applying the estimates \eqref{eq:lin_alg_12}, \eqref{eq:lin_alg_3}, 
and \eqref{eq:non_boot:alg} to \eqref{eq:non_Y1:alg}, we obtain 
\bseq\label{eq:EE_alg:sum1}
\beq
\bal
 \f12 \dds \| \Falg \|_{\cAel^{2\kk+4}}^2
 & \leq 
-  2 (\lam_{\eta} - C \es^{\sLam }) \| \Falg \|_{\cAel^{2\kk+4}}^2 
-  (\f12 \clam \es^{-1} - C \es^{\sLam} ) \| \Falg \|_{\cALel^{2\kk+4}}^2  
-  \f12   \es^{-1} \la - \cB_1 \Falg, \Falg \ra_{\cAel^{2\kk+4}}
\\
 & \quad + C 
 \es^{  \ssa }  \B( 
 \es^{-1}
 \| \Falg \|_{\cALel^{2\kk+4}}^2
 + \| \Falg \|_{\cAel^{2\kk+4} }^2
\B)
+ C \es^{ \f{1-\om}{1 + \om } - \ssa}  \| F_m \|_{\cELel^{2\kk+4} }^2 \\
& \quad +  \f{C \d^{\ssa} + \ups}{\es}   \la - \cB_1 \Falg, \Falg \ra_{\cAel^{2\kk+4}}
 +  
 \f{C }{\es \ups}   \| \Falg \|_{\cAel^{2\kk+4}}^2 \|  \tFm \|_{\cELbl^{2\kk+4}}^2.
\eal 
\eeq

For $\eta \in \{ \etau, \etab\}$, choosing $\ups = \f{1}{100} \clam$,   using  $\es \leq \d$ \eqref{eqn: knudsen-number}, and choosing $\d$ small enough, from the above estimates, we derive 
 \begin{align}
 \label{eq:EE_alg:sum1:b}
  \f12 \dds \| \Falg \|_{\cAel^{2\kk+4}}^2
   \leq &  
 - ( 2  \lam_{\eta} - C \es^{\sLam} - C \es^{\ssa} - \f{C }{\es } \|  \tFm \|_{\cELbl^{2\kk+4}}^2 )   \| \Falg \|_{\cAel^{2\kk+4}}^2 \\
 &
 -  \f{1}{4 \es}  \clam   \| \Falg \|_{\cALel^{2\kk+4}}^2
  + C \es^{ \f{1-\om}{1 + \om } - \ssa}  \| F_m \|_{\cELel^{2\kk+4} }^2 .
 \end{align}
\eseq

In particular, for $\eta = \etau$, we have $\lam_{\eta} = \lame = \f{\bcx}{4} (\etab - \etau)>0$. Choosing $\d$ small enough, from \eqref{eq:EE_alg:sum1}, we derive 
\[
\bal
 \f12 \dds \| \Falg \|_{\cAul^{2\kk+4}}^2
 & \leq 
- ( \f{7}{4} \lame -  \f{C }{\es } \|  \tFm \|_{\cELbl^{2\kk+4}}^2 )   \| \Falg \|_{\cAul^{2\kk+4}}^2 
-  \f{1}{4 \es}  \clam   \| \Falg \|_{\cALul^{2\kk+4}}^2
 + C \es^{ \f{1-\om}{1 + \om } - \ssa}  \| F_m \|_{\cELel^{2\kk+4} }^2 .
\eal 
\]

Recall $\es = \e_0 e^{- \om s}$. Multiplying both sides by $\es^{-3/2}$ 
and using $\dds \es^{-3/2} = \f32 \om \es^{-3/2}$, we derive 
\beq\label{eq:EE_Y1:alg}
\bal
 \f12 \dds ( \es^{-3/2} \| \Falg \|_{\cAul^{2\kk+4}}^2 )
 & \leq 
- (  \f{7}{4} \lame - \f34 \om
-  \f{C }{\es } \|  \tFm \|_{\cELbl^{2\kk+4}}^2 )  \es^{-3/2}  \| \Falg \|_{\cAul^{2\kk+4}}^2 
-  \f{1}{4 }  \clam  \cdot \es^{-5/2}  \| \Falg \|_{\cALul^{2\kk+4}}^2 \\ 
&  \quad  
 + C \es^{ \f{1-\om}{1 + \om } - \ssa - 3/2}  \| F_m \|_{\cELel^{2\kk+4} }^2 .
\eal 
\eeq

Recall from \eqref{eq:non_E}, \eqref{eq:eta_constraint}, \eqref{def: om}, \eqref{eq:idea_size}
\[
E_{\kk+2, \etau} = \kp \| \tw_1 \|_{\cVu^{2\kk+4}}^2 + \| \tFm \|_{\cEul^{2\kk+4}}^2
+ \es^{-3/2} \| \Falg \|_{\cAul^{2\kk+4}}^2,
\quad  \lame > \lam_1 > \om, \quad \om < 0.1,
\quad \ssa \leq 10^{-4}. 
\] 

We have 
\[
 \f{7}{4} \lame - \f34 \om> \lame> \lam_1, \quad  \f{1-\om}{1+ \om} -\ssa - \f32 > - \f34,
 \quad \es^{ \f{1-\om}{1 + \om } - \ssa - 3/2} \les \es^{3/4}.
 \]

Adding estimates \eqref{eq:EE_Y1:exp} and \eqref{eq:EE_Y1:alg} 
and requiring $\d$ small,  we obtain the estimates 
for $E_{\kk+2, \etau}$:
\beq\label{eq:EE_Y1:2}
\bal
 \f12 \dds E_{\kk+2, \etau}
& \leq - \big( \lam_1 - C \es^{\ssa} - \f{C}{\es} 
 \|  \tFm \|_{\cELbl^{2\kk+4}}^2 \big) E_{\kk+2, \etau}
-  ( \f{ \bCg  }{ 16 } - C \es^{ \f14})
\cdot \f{1}{\es} \| \tFm \|_{\cELul^{2\kk+4} }^2 \\
& \quad -   ( \f14 \clam \es^{-5/2} - C \es^{-2-\ssa}) \cdot  \| \Falg \|_{\cALul^{2\kk+4}}^2 
+ C \es \\
& \leq 
- \big( \lam_1 - C \es^{\ssa} -\f{C}{\es} 
 \|  \tFm \|_{\cELbl^{2\kk+4}}^2 \big) E_{\kk+2, \etau}
-   \f{ \bCg  }{ 18 }   \cdot \f{1}{\es} \| \tFm \|_{\cELul^{2\kk+4} }^2
-  \f{  \clam }{6 \es}   \cdot \es^{-3/2}  \| \Falg \|_{\cALul^{2\kk+4}}^2 
+ \bar C \es.
\eal
\eeq

Denote 
\[
g(s) =  \int_0^s ( \f{1}{\e_{\tau}}  \|  \tFm \|_{\cELbl^{2\kk+4}}^2 
+ C \e_{\tau}^{\ssa} ) \upd \tau. 
\]

For any $\th \in [0, \lam_1]$, multiplying \eqref{eq:EE_Y1:2} by the integrating factor  $e^{2 \th s - 2 C g(s)}$ and integrating the resulting inequality from $0$ to $s$, we obtain
\beq\label{eq:EE_Y1:4}
\bal
  \f12 e^{2 \th s - 2 C g(s)} E_{\kk+2, \etau}(s) 
&+ \int_0^s 
 e^{2 \th \tau - 2 C g(\tau )} 
 \B(
 (\lam_1 - \th) E_{\kk+2, \etau}(\tau) 
+ 
  \f{ \bCg  }{ 18 }   \cdot \f{1}{\e_{\tau} } \| \tFm(\tau) \|_{\cELul^{2\kk+4} }^2
+  \f{ \clam }{ 6 \e_{\tau}^{5/2} }    \| \Falg(\tau) \|_{\cALul^{2\kk+4}}^2 
\B)
\upd \tau  \\
 & \leq  \f12  E_{\kk+2, \etau}(0) 
 + \bar C \int_0^s   e^{2 \th \tau - 2 C g(\tau)} \e_{\tau} \upd \tau
 \teq \mw{RHS}(\th).
 \eal 
\eeq

Recall $\es = \d \operatorname e^{-\om s  }$ from \eqref{eqn: knudsen-number}. Since $\lam_1 > \f{1}{2}\om$ from \eqref{eq:decay_para}, $\ssa > 0$ by \eqref{eq:EE_para_k},  $E_{\kk+2, \etau}(0) < \d$ by \eqref{eq:IC:small},  and $g(s) \les 1 $  by the bootstrap assumption \eqref{eq:EE_boot},  
taking $\th = \lam_1$ and choosing $\d $ small enough, we prove 
\beq\label{eq:EE_Y1}
e^{2 \lam_1 s} E_{\kk+2, \etau}(s) 
\leq C \cdot \mw{RHS}(\lam_1 ) \leq C( \d + \d \int_0^s e^{ (2 \lam_1 - \om) \tau } \upd \tau  )
\leq  C e^{ (2 \lam_1 - \om) s} \d \leq C e^{2 \lam_1 s} \es
\ll \f12 e^{2 \lam_1 s} \es^{1-2\ssa}.
\eeq

Dividing $e^{2 \lam_1 s}$ on both sides, we improve the bound \eqref{eq:EE_boot:a} and proved the second estimate in \eqref{eq:EE_onto:a} for $s \in [0, \bar s]$, where the bootstrap assumptions in \eqref{eq:EE_boot} hold.

Taking $ \th = \f{9}{20} \om < \om < \lam_1$ in \eqref{eq:EE_Y1:4} and using 
$g(s) \in [0, 1)$ by \eqref{eq:EE_boot:d}, 
$E_{\kk+2, \etau}(0) < \d$, 
$\es = \d e^{-\om s}$, we bound 
\[
\int_0^s  e^{ \f{9}{10} \om \tau } \B( \f{1}{\e_{\tau}} \| \tFm(\tau) \|_{\cELul^{2\kk+4} }^2
+   \e_{\tau}^{-5/2}  \| \Falg(\tau) \|_{\cALul^{2\kk+4}}^2  \B) \les
\mw{RHS}( \f{9}{20}\om) 
\les \d + \int_0^s e^{ \f{9}{10} \om \tau  } \cdot  \d e^{-\om \tau} \upd \tau  \les \d \, .
\]
Dividing both sides by $\d^{9/10}$ and using $\es = \d e^{-\om s}$, we obtain 
\beq\label{eq:EE_Y1:diss}
\int_0^s  \e_{\tau}^{-\f{9}{10} } \B( \f{1}{\e_{\tau}} \| \tFm(\tau) \|_{\cELul^{2\kk+4} }^2
+   \e_{\tau}^{-5/2}  \| \Falg(\tau) \|_{\cALul^{2\kk+4}}^2  \B) 
  \les \d^{ \f{1}{10}}.
\eeq

\subsubsection{Energy estimates in  $\cXu^{2\kk}$}\label{sec:sub_norm_Xk}

The energy estimates on $ \| \tw_1 \|_{\cXu^{2\kk}}$ is similar and is easier. 
We perform $\cXu^{2\kk}$ estimates on $\tw_1$ in \eqref{eq:non_fix} and use similar decompositions as in \eqref{eq:non_Y1} %
\beq 
\bal 
  \la  ( \pa_s - (\cLEs - \cK_k)  ) \tw_1, \tw_1    \ra_{\cXu^{2\kk} } %
  & =  \la  (- \cI_1, - \cI_2,  \cI_2 )(\tFm) , \  \tw_1 \ra_{\cXu^{2\kk} }   +   \la  (\cLEs - \cLE ) \tw_2, \tw_1 \ra_{\cXu^{2\kk} } \\
& \quad +  \B\la   \tw_1,  
\cFE\! \big[
  \frac1\es\cM^{-1/2}\cK _1(\Falg)+\dcm\tFm-\cMM^{-1/2}\RM
 \big]  \B\ra_{\cXu^{2\kk}}  \\
  &  := I_{\cL, M, \etau, 2} + I_{\cL, M, \etau, 3} + 
  I_{\cR, M, \etau} . 
   \eal 
  \eeq
The estimates of the left hand side, $I_{\cL, M, 3}, I_{\cE_M}$ are
 similar to 
\eqref{eq:lin_M1},  \eqref{eq:lin_M3}, \eqref{eq:error_etau_onto:a} (replacing the norm $\cVu^{2\kk+4}$ by $\cXu^{2\kk}$, $\kp$ by $1$, and $2\kk +4 $ by $2\kk$). Thus, we only state the estimates and use the bootstrap assumption \eqref{eq:EE_boot} to further simplify them
\bseq\label{eq:EE_Wk0}
\beq
\bal
\f{1}{2} \dds \| \tw_1 \|_{\cXu^{2\kk}}^2 
+ \lame \| \tw_1 \|_{\cXu^{2\kk}}^2  
& \leq \la  (\pa_s - (\cLEs - \cK_\kk)  ) \tw_1 , \tw_1 \ra_{\cXu^{2\kk}}  , \\ 
|I_{\cL, M, \etau, 3} | & =  | \la  (\cLEs - \cLE ) \tw_2, \tw_1 \ra_{\cXu^{2\kk}} |
\les  \rs^{-r}  \| \tw_1 \|_{\cXu^{2\kk}} \| \tw_2 \|_{\cXu^{2\kk+4}}
\les \es^2 ,  \\
|I_{\cR, M, \etau}| & = 
\B| 
\B\la   \tw_1,  
\cFE\! \big[
  \frac1\es\cM^{-1/2}\cK _1(\Falg)+\dcm\tFm-\cMM^{-1/2}\RM
 \big]  \B\ra_{\cXu^{2\kk}} \B| \\
 &
 \les  \| \tw_1 \|_{\cXu^{2\kk}  }
 (     \es^{-1}  \| \Falg \|_{\cALul^{2\kk}}   +  \| \tFm \|_{ \cELu^{2\kk } } + \es^3 ) .
  \eal
\eeq
For the cross term $I_{\cL, M, \etau, 2}$, we simply bound it using \eqref{eq:est_cross:b} with $\eta = \etau$
\beq
  |I_{\cL, M, \etau, 2}| = 
   |  \la \tw_1, (- \cI_1, - \cI_2,  \cI_2 )(\tFm) \ra_{\cXu^{2\kk}} |
  \les     \| \tFm\|_{\cELul^{ 2\kk+4}}  
  \| \tw_1 \|_{\cXu^{2\kk}} .
\eeq
\eseq

Combining estimates \eqref{eq:EE_Wk0}, using Cauchy-Schwarz inequality, 
and Lemma \ref{lem:compare_YZ} for $\cE, \cA$-norms,  we prove
\[
 \f{1}{2}  \dds  \| \tw_1 \|_{\cXu^{2\kk}}^2
 \leq - \lame   \| \tw_1 \|_{\cXu^{2\kk}}^2+ 
 \es^{\ssa}  \| \tw_1 \|_{\cXu^{2\kk}}^2
 + C \es^{-\ssa} \| \tFm\|_{\cELul^{2\kk+4}}^2 
+ \es^{-2 -\ssa}  \| \Falg \|_{\cALul^{2\kk + 4}}
+ C ( \es^{6-\ssa} + \es^2)  .
\]

Multiplying both sides by $\es^{-4/3-2\ssa}$ and using $\es = \d e^{-\om s} < 1$ and $\f12 \dds \es^{-4/3-2 \ssa} = (\f23+\ssa) \om \es^{-4/3}$, we obtain 
\beq\label{eq:non_W1_etau:1}
\bal
 \f{1}{2}  \dds  ( \es^{-4/3-2\ssa} \| \tw_1 \|_{\cXu^{2\kk}}^2)
 & \leq -  ( \lame - (\f23 +\ssa)\om - C \es^{\ssa} )   \es^{-4/3- 2\ssa}  \| \tw_1 \|_{\cXu^{2\kk}}^2 \\
 & \quad + C \es^{-\ssa-4/3 - 2 \ssa} \| \tFm\|_{\cELul^{2\kk+4}}^2 
+ \es^{-2 -\ssa-4/3 - 2 \ssa}  \| \Falg \|_{\cALul^{2\kk + 4}} + C \es^{2/3-2\ssa}.
\eal
\eeq

Since $\ssa \leq 10^{-4}$ and $\es < 1$,   we obtain 
\[
\es^{-3 \ssa - 4/3} < \es^{- \f{9}{10}-1},
\quad \es^{-3 \ssa - 2 - \f43} < \es^{- \f{9}{10} - \f52 }
\]
Since  $\lame  >\om$ \eqref{eq:eta_constraint}, by choosing $\d$ small enough, we obtain $\lame - (\f23+ \ssa) \om- C \es^{\ssa} > \f{1}{6} \om >0$.  Since $\| \tw_1(0) \|_{\cXu^{2\kk}}< \d^{2/3 + 2 \ssa}$ \eqref{eq:IC:small}, using the above estimates, integrating \eqref{eq:non_W1_etau:1} and using 
the dissipative estimates \eqref{eq:EE_Y1:diss}, we bound 
\[
\bal
 \es^{-4/3-2\ssa} \| \tw_1 \|_{\cXu^{2\kk}}^2
&  \leq \d^{-4/3-2\ssa} \| \tw_1(0) \|_{\cXu^{2\kk}}^2
 + C \int_0^s 
  \B( \e_{\tau}^{- \f{9}{10}-1 } \| \tFm\|_{\cELul^{2\kk+4}}^2 
+ \e_{\tau}^{ - \f{9}{10} - \f52 }  \| \Falg \|_{\cALul^{2\kk+4}} + C \e_{\tau}^{2/3-2\ssa} \B) \upd \tau \\
& \leq  \d^{ 2 \ssa} + C \d^{ \f{1}{10}}.
\eal
\]

Taking $\d$ small enough, we prove 
\beq\label{eq:EE_W1k}
 \| \tw_1 \|_{\cXu^{2\kk}} \leq  C \d^{ \ssa} \es^{2/3 + \ssa} \ll \f12 \es^{2/3 + \ssa}.
\eeq
We improve estimate \eqref{eq:EE_boot:b} %
and prove  \eqref{eq:EE_onto:W1}
for $s \in [0, \bar s]$, where the bootstrap assumptions \eqref{eq:EE_boot} hold.

\subsubsection{Energy estimates in $E_{\kk+2, \etab}$}\label{sec:EE_crit_norm_onto}
 To control $E_{\kk+2, \etab}$, we estimate $\tw$ and $\tFm$. 
We recall the equation of $\tw$ from  \eqref{eq:non_fix:W}
\[
  \partial_s\tw
  =\cLEs\tw+\cK_\kk(\hw_1-\tw_1)
   -(\cbI_1(\tFm),\cI_2(\tFm),-\cI_2(\tFm))
   +\cFE\!\left[
      \frac1\es\cM^{-1/2}\cK _1(\Falg)
      +\dcm\tFm-\cMM^{-1/2}\RM
    \right].
\]

The energy estimates on $E_{\kk+2, \etab}$ is similar to those of $E_{\kk+2, \etau}$ in Section \ref{sec:EE_sub_norm_onto}. 
Note that we have performed $\cAbl^{2\kk+4}$ estimates on 
$\Falg$ in \eqref{eq:EE_alg:sum1}. 
For $\tw, \tFm$,  we have 
\bseq \label{eq:non_Y2}
\beq
\bal 
 \underbrace{ \kp \B\la  ( \pa_s -  \cLEs   ) \tw , \tw     \B\ra_{\cXb^{2\kk+4} } }_{ := I_{\cL, M, \etab,  1} }
 & +  \underbrace{ \B\la (\pa_s - \Lmic \tFm, \tFm \B\ra_{\cEbl^{2\kk+4} } }_{ := I_{\cL, m, \etab, 1}} \\ 
  & = I_{\cL, M, \etab, 2} + I_{\cL, M, \etab, 4} + I_{\cL, m, \etab, 2} + 
  I_{\cL, m , \etab,  3 } +  I_{\cN, \etab} + I_{\cR, \etab} , 
  \label{eq:non_Y2:a} 
  \eal 
  \eeq
where $I_{\cL, M, \etab, \cdot}$ denote the macro linear terms given by
\beq
\bal
 I_{\cL, M, \etab,  2} +  I_{\cL, M, \etab, 4}  & :=      \kp \big\la  (- \cI_1 , - \cI_2 ,\cI_2 )(\tFm) , \ \tw \big\ra_{\cXb^{2\kk+4}}  
 + \kp \la \cK_\kk (\hw_1 - \tw_1) , \tw \ra_{\cXb^{2\kk+4}} , 
\eal
\eeq
and we decompose $I_{\cL, m, \etab, \cdot}, I_{\cN, \etab}$ and $I_{\cR}$ in the same way as those in \eqref{eq:non_Y1} 
\beq \label{eq:non_Y2:b}
\bal
I_{\cL, m, \etab, 2} &:= %
 - \la  \cPm [(V \cdot \na _X + 2 \dcm + \tdcm) \tFM] , \ \tFm  \ra_{\cEbl^{2\kk+4}} , \\ 
 I_{\cL, m , \etab, 3} & \teq \es^{-1} \la \cPm\! \big(\cM^{-1/2}\cK _1(\Falg) \big), \tFm  \ra_{\cEbl^{2\kk+4}} .
 \eal 
\eeq
\eseq
Moreover, $I_{\cN, \etab}$ is the nonlinear term in \eqref{eq:non_Y1:c} 
and $I_{\cR, \etab}$ is the remaining coupled terms and error terms in \eqref{eq:non_Y1:d} 
with $\eta = \etab$. Since we have estimates them in \eqref{eq:non_boot} 
and \eqref{eq:error_boot}, we do not repeat their formulas.

Using Theorem \ref{thm:coer_est}  and 
Theorem \ref{thm:Lmic_summary} with 
$(k ,  \eta) \rsa (2\kk+4, \etab)$, we estimate $I_{\cL, M, 1}, I_{\cL, m, 1}$ as 
 \[
 \bal
& \f{1}{2} \dds ( \kp \| \tw \|_{\cXb^{2\kk+4}}^2 + \| \tFm \|_{\cEbl^{2\kk+4}}^2 ) 
   - C \| \tw \|_{\cX_{\etab - r}^{2\kk+4}}^2
   - C \es^{\sLam}  \| \tFm \|_{\cEbl^{2\kk+4}}^2
 + \f{ (\bCg - C \es^{\sLam} ) } { 8 \es} \| \tFm \|_{\cELbl^{2\kk+4}}^2 \\ 
 &\qquad   \leq  \kp \la ( \pa_s -  \cLEs  \tw  )  , \tw  \ra_{\cXb^{2\kk+4}} 
  +  \la  (\pa_s - \cL_\msf{mic} ) \tFm , \tFm \ra_{ \cEbl^{2\kk+4} } 
  =  I_{\cL, M , \etab, 1}  + I_{\cL, m, \etab, 1} .
 \eal 
 \]

 Note that on the left hand side, we have the $\cYb$-norm term $ - C \es^{\sLam} \| \tFm \|_{\cEb^{2\kk+4}}^2$ rather than 
 $ - C \es^{\sLam} \| \tFm \|_{\cEul^{2\kk+4}}^2 $. 
 Since $\etab - r < \etau$ by \eqref{eq:eta_constraint}, using 
 \[
 \| \tw \|_{\cX_{\etab - r}^{2\kk+4}}^2  \les \| \tw \|_{\cXu^{2\kk+4}}^2 .
 \]
and the energy $E_{\kk+2, \etau}, E_{\kk+2, \etab}$ \eqref{eq:non_E}, 
and choosing $\d$ small enough, we obtain 
\beq\label{eq:lin_Y2:exp}
 \f{1}{2} \dds 
 ( \kp \| \tw \|_{\cXb^{2\kk+4}}^2 + \| \tFm \|_{\cEb^{2\kk+4}}^2  )
  - C E_{\kk+2, \etau} - C \es^{\sLam} E_{\kk+2, \etab} + \f{  \bCg} { 12 \es} \| \tFm \|_{\cELbl^{2\kk+4}}^2 
   \leq 
    I_{\cL, M ,\etab, 1}  + I_{\cL, m, \etab, 1} .
\eeq

For $I_{\cL, M, \etab, 4}$, using $\cK_{\kk} = \cK_{\kk}$ by \eqref{thm:coer_est} and 
$\supp( \cK_{\kk} f  ) \subset B(0, 4 R_{\etau})$ by item (a) in Proposition \ref{prop:compact}, we obtain 
\[
  |I_{\cL, M,\etab, 4} | \les \| \cK_\kk ( \tw_1 - \hw_1) \|_{\cXb^{2\kk+4}}
  \| \tw \|_{\cXb^{2\kk+4}} 
\les \| \cK_\kk ( \tw_1 - \hw_1) \|_{\cXu^{2\kk+4}}
  \| \tw \|_{\cXb^{2\kk+4}} .
\]
Using energy \eqref{eq:non_E}, item (c) in Proposition \ref{prop:compact}, 
and bounds \eqref{eq:EE_boot:b}, \eqref{eq:est_W12}, implied by the bootstrap assumptions, we obtain 
\beq\label{eq:lin_Y2:M4}
    |I_{\cL, M, \etab, 4} | \les  \|  \tw_1 - \hw_1 \|_{\cXu^{2\kk}}    \| \tw \|_{\cXb^{2\kk+4}} 
\les E_{\kk+2, \etab}^{1/2}  
 \|  \tw_1 - \hw_1 \|_{\cXu^{2\kk}} .
\eeq

For $I_{\cL, M,\etab,  2 } + I_{\cL, m, \etab, 2}$, applying Proposition \ref{prop:EE_cross} with $\eta = \etab$, the energy \eqref{eq:non_E}, we obtain 
\beq\label{eq:lin_Y2:2}
  | I_{\cL, M, \etab, 2 } + I_{\cL, m, \etab, 2}|
  \les \es^{1/2} \| \tw \|_{\cXb^{2\kk+4}} 
  \cdot \f{1}{\es^{1/2}} \| \tFm\|_{\cEb^{ 2\kk+4} }  
\les \es^{1/2} ( E_{\kk+2, \etab} +  \f{1}{\es} \| \tFm\|_{\cEb^{ 2\kk+4} }^2 ) .
\eeq

We have estimated $I_{\cL,m, \etab, 3}$ in \eqref{eq:non_Y2:b} in \eqref{eq:lin_m3}, $I_{\cN, \etab}$ in \eqref{eq:est_non}, \eqref{eq:non_boot},
$I_{\cR, \etab}$ in \eqref{eq:error_boot},  
and perform $\cAel^{2\kk+4}$ estimates on $\Falg$ in \eqref{eq:EE_alg:sum1}.

\paragraph{Consequences of the bootstrap assumptions}

Under the bootstrap assumptions \eqref{eq:EE_boot}, using the bounds \eqref{eq:est_W12}, 
\eqref{eq:EE_para_k}, we simplify the 
estimates in   \eqref{eq:lin_Y2:2} and  %
\eqref{eq:lin_Y2:M4}, 
as
\bseq\label{eq:non_Y2_boot}
\beq
\bal
    |I_{\cL, M, \etab ,4} | & \les  \es^{2/3 } \d^{ \ssa }, \\
      | I_{\cL, M, \etab, 2 } + I_{\cL, m, \etab, 2}| & \les \es^{1/2} \d^{ 2 \ssa }
      + \es^{1/2} \cdot  \f{1}{\es} \| \tFm\|_{\cEb^{2\kk+4} }^2 , \\
\eal
\eeq

Applying estimate \eqref{eq:lin_m3} with $\eta=\etab$, we obtain
\beq
 |I_{\cL, m , \eta, 3}| \les \es^{-1} \ups \| \tFm \|_{\cELbl^{2\kk+4}}^2 
 + \es^{-1} \ups^{-1} 
 \| \Falg \|_{\cALbl^{2\kk+4}}^2 .
 \eeq

Applying estimate of $I_{\cN, \eta}$ in \eqref{eq:non_boot} with 
$\eta = \etab$, we obtain
\beq
\bal
|I_{\cN, \etab}| &  \les  \es +   \d^{\ssa}  \cdot  \f{1}{\es}  \| \tFm \|_{\cELbl^{2\kk+4}}^2 .
 \eal
\eeq

Applying estimate of $I_{ \cR, \eta}$ in \eqref{eq:non_boot} with 
$\eta = \etab$, we obtain
\beq
   |I_{\cR, \etab} | 
\les
C \es^{\ssa} E_{\kk+2, \etab} +
\es^{-\ssa - 2} 
\| \Falg \|_{\cALul^{2\kk+4}}^2  
+  \es^{2 -\ssa}  \| \Falg \|_{\cALbl^{2\kk+4}}^2 
 + ( \es^{-\ssa} + \f{\ups}{\es} ) \| \tFm\|^2_{\cELbl^{2\kk+4} } +
  C \es^2  +  \ups^{-1} \es.
\eeq

 \eseq

\paragraph{Summary of the estimates}

Recall the energy $E_{\kk+2, \etab}$ from \eqref{eq:non_E} with $M > 1$ to be chosen 
\[
E_{\kk+2, \etab} =  \kp\|\tw\|_{\cXb^{2\kk+4}}^2 +\|\tFm\|_{\cEbl^{2\kk+4}}^2
    + M  \|\Falg\|_{\cAbl^{2\kk+4}}^2 .
\]

Applying estimates in \eqref{eq:lin_Y2:exp}, 
and \eqref{eq:non_Y2_boot} to \eqref{eq:non_Y2}, we establish 
\[
\bal
 \f{1}{2} \dds 
( \kp \| \tw \|_{\cXb^{2\kk+4}}^2 + \| \tFm \|_{\cEb^{2\kk+4}}^2  )
   & \leq  C E_{\kk+2, \etau} 
   + C \es^{\sLam} E_{\kk+2, \etab} 
   +   \f{1}{\es} \B(- \f{\bCg}{ 12 } + C \es^{1/ 2} + C \d^{ \ssa } 
 + \ups + C \es^{1-\ssa}
 \B) \| \tFm \|_{\cELbl^{2\kk+4} }^2 \\
 & \quad +   C (1 + \ups^{-1}) \es + C ( \es^{ 1 -  \ssa } +  \es^{2/3} \d^{ \ssa }
+ \es^{1/2} \d^{2\ssa} ) \\
 & \quad  + C ( \ups^{-1} \es^{-1} + \es^{2 -\ssa} ) \| \Falg \|_{\cALbl^{2\kk+4}}^2
  + \es^{-2-\ssa} \| \Falg \|_{\cALul^{2\kk+4}}^2
\eal 
\]

Recall the bounds of $\ssa$ from \eqref{eq:EE_para_k} and $\es = \d \operatorname e^{-\om s  }$ from \eqref{eqn: knudsen-number}. 
Using \eqref{eq:EE_boot},  we have 
\beq\label{eq:non_Y2_es}
E_{\kk+2, \etau} +  \max \{ \es,  \   \es^{ 1 - \ssa } +  \es^{2/3} \d^{ \ssa }
+ \es^{1/2} \d^{ 2 \ssa }
  \} \les \es^{1/2} + \es^{1-2\ssa} \les \es^{1/2}.
\eeq
By choosing $\ups = \f{\bCg}{500 }$, then choosing $\d$ small enough (depending on $\kk, \etau, \etab$),
and using \eqref{eq:non_Y2_es}, we obtain 
\beq\label{eq:non_Y2:sum1}
\bal 
   \f{1}{2} \dds 
( \kp \| \tw \|_{\cXb^{2\kk+4}}^2 + \| \tFm \|_{\cEb^{2\kk+4}}^2  )
  &  \leq 
   C \es^{\ssa} E_{\kk+2, \etab}
   - \f{ \bCg  }{16 \es}  \| \tFm \|_{\cELbl^{2\kk+4} }^2
   + C \es^{1/2}  \\ 
   & \quad  + 
   \bar C_{\etab}  \es^{-1} \| \Falg \|_{\cALbl^{2\kk+4}}^2 + C \es^{-2-\ssa} \| \Falg \|_{\cALul^{2\kk+4}}^2 \, , 
\eal 
\eeq
for some absolute constant $\bar C_{\etab}$.

For $\Falg$, applying \eqref{eq:EE_alg:sum1:b} with $\eta=\etab$,  we bound 
\beq\label{eq:non_Y2:sum2}
\bal
 \f12 \dds \| \Falg \|_{\cAbl^{2\kk+4}}^2
 & \leq 
- ( 2  \lam_{\etab} - C \es^{\sLam} - C \es^{\ssa} - \f{C }{\es } \|  \tFm \|_{\cELbl^{2\kk+4}}^2 )   \| \Falg \|_{\cAbl^{2\kk+4}}^2  \\
& \quad -  \f{1}{4 \es}  \clam   \| \Falg \|_{\cALbl^{2\kk+4}}^2
 + C \es^{ \f{1-\om}{1 + \om } - \ssa}  \| F_m \|_{\cELbl^{2\kk+4} }^2 .
\eal
\eeq

Using $\lam_{\etab} = 0$ by \eqref{eq:lam_eta_racall}, 
and estimating \eqref{eq:non_Y2:sum1}  + \eqref{eq:non_Y2:sum2} $\times M$, we 
estimate $E_{\kk+2, \etab}$: 
\[
\bal
 \f12 \dds E_{\kk+2, \etab}
 & \leq C( \es^{\ssa} + \es^{\sLam} + 
 \f{C }{\es } \|  \tFm \|_{\cELbl^{2\kk+4}}^2 ) E_{\kk+2, \etab}
 + C \es^{1/2} + (    \f{\bar C_{\etab}}{\es} - \f{1}{4 \es} M \clam )  
  \| \Falg \|_{\cALbl^{2\kk+4}}^2 \\
  & \quad + ( C M \es^{ \f{1-\om}{1 + \om } - \ssa} 
   - \f{ \bCg  }{16 \es} ) \| \tFm \|_{\cELbl^{2\kk+4} }^2
    + C \es^{-2-\ssa} \| \Falg \|_{\cALul^{2\kk+4}}^2.
\eal
\]

Now, we choose 
\[
M = \f{ 8 (\bar C_{\etab} + 1)}{\clam} , \quad  \f18 M \clam > \bar C_{\etab}. 
\]

Since $\f{1-\om}{1+\om} -\ssa >0$,choosing $\d$ small enough, we obtain 
\[
\bal
 \f12 \dds E_{\kk+2, \etab}
 & \leq C( \es^{\ssa} + \es^{\sLam} + 
 \f{C }{\es } \|  \tFm \|_{\cELbl^{2\kk+4}}^2 ) E_{\kk+2, \etab}
 + C \es^{1/2} \\
 & \quad - \f{1}{8 \es} M \clam 
  \| \Falg \|_{\cALbl^{2\kk+4}}^2 
   - \f{ \bCg  }{32 \es}  \| \tFm \|_{\cELbl^{2\kk+4} }^2
   + C  \es^{-2-\ssa} \| \Falg \|_{\cALul^{2\kk+4}}^2.
\eal
\]

Under the bootstrap assumption \eqref{eq:EE_boot:d}, we obtain 
\[
 G(s) \teq \int_0^{\tau} \e_{\tau}^{\ssa} + \e_{\tau}^{\sLam} + 
 \f{C }{\e_{\tau} } \|  \tFm(\tau) \|_{\cELbl^{2\kk+4}}^2 \upd \tau, 
 \quad G(s) \les 1.
\]

Recall $E_{\kk+2,\etab}(0) \les \d^{4\ssa}$ from \eqref{eq:IC:small} 
and $\es = \d e^{-\om s}$ from \eqref{eqn: knudsen-number}. Multiplying the integrating factor $e^{-C G(s)}$ and solving the above inequality 
as in \eqref{eq:EE_Y1:4}, 
and using \eqref{eq:EE_Y1:diss} with $\es^{-2-\ssa} < \es^{-5/2-1/10}$, we bound 
\beq\label{eq:EE_Wk_etab}
\bal
E_{\kk+2, \etab}&(s)  + \int_0^{s}  \f{1}{ \e_{\tau}} 
  \| \Falg(\tau) \|_{\cALbl^{2\kk+4}}^2 
   + \f{ 1  }{ \e_{\tau}}  \| \tFm(\tau) \|_{\cELbl^{2\kk+4} }^2 \upd \tau \\
  & \leq C( E_{\kk+2, \etab}(0) + \int_0^{s} ( \e_{\tau}^{1/2}
  + C \e_{\tau}^{-2-\ssa}  
  \| \Falg(\tau) \|_{\cALul^{2\kk+4}}^2 ) \upd \tau 
   \leq C(\d^{4 \ssa} + \d^{1/2} + \d^{ \f{1}{10}} ) \leq C \d^{4 \ssa} \ll \f12 \d^{2\ssa}.
  \eal
\eeq

Thus, we have improved the estimate \eqref{eq:EE_boot:c} 
and \eqref{eq:EE_boot:d} and proved the third estimate in \eqref{eq:EE_onto:a} for any $s \leq \bar s$. The above estimate also implies \eqref{eq:EE_onto:b} for $s \leq \bar s$.

Combining \eqref{eq:EE_Y1}, \eqref{eq:EE_W1k}, \eqref{eq:EE_Wk_etab}, we improve all bootstrap assumptions in \eqref{eq:EE_boot} for $s \in [0, \bar s]$.  Therefore, the bootstrap assumptions hold for $s \in [0, \bar s)$ with $\bar s = \infty$. Combining estimates \eqref{eq:est_W12:a}, \eqref{eq:est_init}, \eqref{eq:EE_Y1}, \eqref{eq:EE_W1k}, and \eqref{eq:EE_Wk_etab}, we prove Proposition \ref{prop:onto}.

\subsection{Proof of compactness and closedness of \texorpdfstring{$\cA_W$}{A W}}\label{sec:compact_closed}

In this section, we prove Proposition \ref{prop:fix_compact} for the compactness of $\cA_W$
and Proposition \ref{prop:closed} for the closedness of $\cA_W$.

\subsubsection{Qualitative bounds}

We first establish several qualitative bounds for  the right hand side 
of \eqref{eq:non_fix}. 
These estimates are \emph{qualitative} since we do not track the growth 
or decay rate in  $X, V$, $s$, and $\e_0$.

Let $\chi : \R \to \R_+$ be a smooth cutoff function with $\chi(x) = 1,  |x|\leq 1, \chi(x) = 0, |x| \geq 2$. We introduce a sequence of cutoff function 
\bseq\label{def:chiN}
\beq
 \chi_N(t, X) \teq \one_{[0, N]}(t) \cdot \chi( \f{ |X|}{N}  ), \quad N \geq 1,
 \quad \chi_{2, N}(t, X, V) \teq \one_{[0, N]}(t) \cdot \chi( \f{ |(X, V )| }{N}  ).
\eeq

By definition, we have 
\beq
 | D_X^{\leq k} \chi_N | \les_k \one_{|X| \leq 2 N},
 \quad   | D^{\leq k} \chi_{2, N} | \les_{k, N, \e_0} \one_{|(X, V )| \leq 2 N} .
\eeq
\eseq
where the constants are independent of $N$.  

Recall $\cLM, \cK _1, \cB_1, \cN$ 
\[
\bal
 \cLM g &= \cMM^{-1/2} ( \cQ( \cM, \cMM^{1/2} g)  + \cQ(\cMM^{1/2} g, \cM) ),
\quad  (\cK _1 + \cB_1) g = \cQ(\cMM, g) + \cQ(g, \cMM) , \\
\cN(f, g) & = \cMM^{-1/2} \cQ(\cMM^{1/2} f , \cMM^{1/2} g) .
\eal
\]

For $s \leq N$ and $(X, V)$ in the support of $\chi_{2, N}$, we have $\cs \asymp_N 1$ 
and $\ang X,  \ang \vc \asymp_N \ang V \asymp_N 1$.  Using the estimate on $\cQ$ \eqref{eq:Q_op_norm2} and Lemma \ref{lem:compare_YZ}, we obtain 
\bseq\label{eq:qual_lin_dis}
\beq
 \| \chi_{2, N} \cLM  f \|_{ \cEu^{ m}}
 \les_{N, \d} ( \| \cM \|_{\cEul^{ m + 3 }} \| f \|_{\cEul^{ m +3}} 
 + \| f \|_{\cEul^{ m + 3 }} \| \cM \|_{\cEul^{ m +3}} )
 \les_{N, \d}  \| f \|_{\cEul^{ m +3} }  .
\eeq

Using Lemma \ref{lem:Deriv-A-1} on $\cK _1$ and  \eqref{eq:Q_op_norm2} on $\cQ$, we bound 
\beq
  \| \chi_{2, N} \cK _1 f \|_{ \cEu^{ m}}
+    \| \chi_{2, N} \cB_1 f \|_{ \cEu^{ m}}
\les   \| \chi_{2, N} \cK _1 f \|_{ \cEu^{ m}}
+  \| \chi_{2, N} (\cK _1 + \cB_1) f \|_{ \cEu^{ m}}
\les_{N, \d} \| f \|_{\cEul^m} + \| f \|_{\cEul^{m+3}}
\les \| f \|_{\cEul^{m+3}}.
\eeq
\eseq

For the projection term in \eqref{eq:non_fix:b} 
and in $\Lmic$, using Lemma \ref{lem:proj_bound}, 
 we bound 
\bseq\label{eq:qual_lin_P}
\beq
\bal
 &  \| \cPM \big( ( V \cdot \na_X + \dcm + \td d_\cM ) f \big)  \|_{ \cEu^m}
  +   \| \cPm \big( ( V \cdot \na_X + 2 \dcm + \td d_\cM ) f \big)  \|_{ \cEu^m} \\
  & \les \| V \cdot \na_X f \|_{ \cEu^m}
  + \| \dcm f \|_{ \cEu^m}
  +  \| \td d_\cM f\|_{ \cEu^m} \les  \| f \|_{\cE_{\etau, 3}^{m}}.
\eal
\eeq

Using Lemmas \ref{lem:Deriv-A-1}, \ref{lem:Deriv-A-1-PM} 
and triangle inequality, we bound 
\beq
\|  \cM^{-1/2} \cK _1( f ) \|_{\cEe^m} +  \| \cPm ( \cM^{-1/2} \cK _1( f ) ) \|_{\cEe^m} \les_{N, \e} \| f \|_{\cEe^m}.
\eeq

For the error term, following Lemma \ref{lem:err-alpha}, for $\eta \leq \etab$, we bound 
\beq
 \| \cPm ( \cMM^{-1/2} \RM )  \|_{\cEe^m} 
 + \| \cMM^{-1/2} \RM  \|_{\cEe^m}  \les_m 1.
\eeq

\eseq

For the derivative parts $\cT$ and multiplier, we obtain
\beq\label{eq:qual_lin_mul}
  \| \chi_{2, N} \dc f  \|_{\cEu^m} 
  +   \| \chi_{2, N} \bcv f  \|_{\cEu^m} 
  + \| \chi_{2, N} \cT f  \|_{\cEu^m}
  + \| \cM^{1/2} \dcm f \|_{\cEu^m}
  + \| \dcm f \|_{\cEu^m}
   \les_{N, \e} \| f \|_{\cEul^{m+1}}.
\eeq

Therefore, combining the above estimates and using \eqref{def:chiN}, 
for any $s\leq N$, we obtain qualitative estimate of the linear operator 
$\Lmic$ \eqref{def: Lmic}
\beq\label{eq:qual_lin_sum}
 \| \chi_{2, N} \Lmic  f \|_{\cEu^m } \les_{N ,\d}  \| f \|_{\cEul^{m+3}},
 \quad  \| \chi_{2, N} \Lalg f \|_{\cEu^m } \les_{N, \d}  \| f \|_{\cEul^{m+3}}.
\eeq

For the nonlinear operators, using \eqref{eq:Q_op_norm2}, we obtain bilinear estimate:
 \bseq
\label{eq:qual_non}
\beq \label{eq:qual_non:a}
   \| \chi_{2, N} \cN(f, g) \|_{ \cEu^{ m}} \les_{N, \d}
   \| f \|_{ \cEul^{ m+3}} 
   \| g \|_{ \cEul^{ m+3}}  .
\eeq
For the nonlinear term $\cQnon$ in \eqref{eq:non_fix:init}, we bound 
\beq\label{eq:qual_non:b}
  \| \chi_{2, N} \cs^{-3/2} \cQ(f, g) \|_{\cEu^m} 
  \les_{N, \e} 
 \| f \|_{ \cEul^{ m+3}} 
   \| g \|_{ \cEul^{ m+3}} .
\eeq

\eseq

\subsubsection{Proof of Proposition \ref{prop:fix_compact} on compactness}\label{sec:compact_pf}
In this section, we prove Proposition \ref{prop:fix_compact}  using the improved spatial regularity 
and improved spatial and temporal decays of the map $\cA_W$.

Suppose that $ \hw_{1, n} \in Y$ with $ \| \hw_{1, n}  \|_Y \leq 1$, $n\geq 1$. We denote 
the solutions to \eqref{eq:non_fix} associated with $\hw_{1, n}$ 
from the same initial data \eqref{eq:non_fix:init}: 
\[
   \tw_{2, n} = \cA_2 \hw_{1, n}, 
   \quad  ( \tw_{1, n}, F_{\mf{m}, n}, F_{\mf{alg}, n} ) = \cA(\hw_{1, n}).
\]
These solutions satisfy the estimates in Proposition \ref{prop:onto}. We need to prove that there exists  $H \in Y$ and a subsequence $n_k$ such that 
$   \tw_{1, n_k} \to H $ in $Y$ as $k\to \infty$.

Below, we fix a cutoff parameter $N$. %
Let $H^n$ be the standard unweighted Sobolev space. Using equation \eqref{eq:non_fix:a}, the definition of the operator \eqref{def: cLEs}, we obtain 
\bseq\label{eq:qual_lin_macro}
\beq
 \| \chi_N ( \cLEs - \cK_k) \tw_{2} \|_{ H^{ m} }
 \les_N \| \tw_{2} \|_{\cXu^{m+1}} .
\eeq

Using estimate \eqref{prop:error_diff} for $\cLEs -\cLE$, 
estimate \eqref{eq:est_cross:b} with duality for $( -\cI_1 \tFm, -\cL_2 \tFm, \cL_2 \tFm)$, we obtain
\beq
\bal
\|\chi_N (\cLEs -\cLE ) \tw_{2} \|_{H^{ m }}  & \les_N \| \tw_{2}  \|_{\cXu^{ m + 1}} , \\ %
\| \chi_N ( -\cI_1 , -\cL_2 , \cL_2 ) \tFm  \|_{ H^{ m } }  
& \les_N \|  -\cI_1 , -\cL_2 , \cL_2 ) \tFm  \|_{ \cXu^{ m}}
\les \| \tFm \|_{\cELu^{m+1}}
\les \| \tFm \|_{\cEul^{m+2}}.
\eal
\eeq

Using Lemma \ref{lem:macro_UPB}, \eqref{eq:qual_lin_P}, \eqref{eq:qual_lin_mul}, 
and $\es , \es^{-1} \les_{ N, \d} 1$ for $s \in [0, N]$, we bound 
\beq
\bal
  \B\|  \cFE \bkt{
    \f1\es  \cM^{-1/2} \cK _1 (\Falg)
    + \dcm \tFm
    - \cMM^{-1/2}\RM
    } \B\|_{ \cXu^{ m }} 
& \les   \B\|   
    \f1\es  \cM^{-1/2} \cK _1 (\Falg)
    + \dcm \tFm
    - \cMM^{-1/2}\RM
     \B\|_{ \cEu^{ m}} 
     \\
  & \les_{N, \d} \| \Falg \|_{\cEul^{ m}}
  + \| \tFm \|_{\cEul^{m} } + 1.
\eal
\eeq
\eseq

Thus, for any $s_1 <s_2 \leq N$, integrating \eqref{eq:non_fix:a} over $s$, using 
estimates \eqref{eq:qual_lin_macro} 
with $(\tw_1,\tw_2, \tFm, \Falg ) 
= (\tw_{1, n}, \tw_{2, n}, F_{\mf{m}, n}, F_{\mf{alg}, n})$, $m = 2 \kk + 1$, and \eqref{eq:EE_onto} in Proposition \ref{prop:onto}, we obtain 
\beq\label{eq:Lip_W1}
\bal
 \| \chi_N (\tw_{1, n}(s_2) - \tw_{1, n}(s_1) ) \|_{H^{2\kk + 1}} 
 & \les_{\d, N} \int_{s_1}^{s_2} ( 1 + \| \Falg(\tau) \|_{\cAul^{2\kk+4}}
  + \| \tFm(\tau) \|_{\cEul^{2\kk+4} } ) \upd \tau 
  \les_{N, \d} s_2 - s_1.
\eal
\eeq

Moreover, from \eqref{eq:EE_onto}, we have 
\[
 \| \tw_{1, n} (s)\|_{\cXu^{2\kk+4}} \les \es^{1/2-\ssa}, 
 \quad 
 \| \chi_N \tw_{1, n} (s) \|_{H^{2\kk+2}}  \les  \| \tw_{1, n} (s)\|_{\cXu^{2\kk+4}} \les 1,
 \quad  \forall s \geq 0 .
\]

Note that $\supp(\chi_N) \subset B_{2N} \subset B_{4N}$. Using the compact embedding from $H^{2\kk+2}(B_{4N})$ to $H^{2\kk + 1}(B_{4N})$ for a fix time $s \leq N$, the Lipschitz continuity of $\chi_N \tw_{1, n}(s)$ in $s$ in the norm $H^{2\kk+1}$, we obtain a subsequence $n_k$ such that  $\sup_{s \leq N }\| \chi_N(s, \cdot) \tw_{1, n_k}(s) - H_N(s, X)  \|_{H^{2\kk+1}(B_{4 N})} \to 0$ 
with $H_N \in H^{2\kk+1}(B_{4 N})$ 
and $H_N(t, X)=0$ for $|X| \in (2N, 4 N)$. 
Thus, we extend $H_N(t, X) =0$ for $|X| \geq 4 N$ with $H_N \in  H^{2\kk+1}$. Since the weight $\vp_1 \asymp_N 1$ for $|X| \les N$ by Lemma \ref{lem:wg}, we further obtain 
\[
\sup_{s \leq N }\| \chi_N(s, \cdot) \tw_{1, n_k}(s) - H_N(s, X)  \|_{\cXu^{2\kk+1}} \to 0,
\quad  n_k \to \infty , \quad \supp(H_N) \in B_{2N}. 
\]

Using a diagonal argument and by abusing the notation of the subsequence, 
we obtain
\beq\label{eq:pf_convg}
\sup_{s \leq N }\| \chi_N(s, \cdot) ( \tw_{1, n}(s) - H_N(s, X) )  \|_{\cXu^{2\kk+1}} \to 0,
\quad  n \to \infty.
\eeq
for any $N \geq 1$. 
For $N < M$ and for $t \leq N, |X| \leq N$, since $\chi_N(t, X) = 1$
 we get $H_N(t, X) = H_M(t, X)$. Thus, for any $t, |X|$, by choosing $N$ large enough, we define $ H(t, X)= H_N(t, X)$. Moreover, for any $R>0, s >0$,  using the definition of $\cX$-norm 
 \eqref{def: cXek}, taking $N > 2R + 10$, 
 and using \eqref{eq:EE_onto:W1}, we obtain
 \[
 \bal
  ( \int_{|X| < R} \ang X^{\etau} ( |H|^2 + |D^{2\kk+1} H|^2 ) \dX )^{1/2}
& \les \limsup_{n} ( \| \chi_N(s, \cdot) ( \tw_{1, n}(s) - H_N(s, X) )  \|_{\cXu^{2\kk+1}}^2 
 +  \|  \chi_N(s, \cdot)  \tw_{1, n}(s) \|_{\cXu^{2\kk+1}}^2  ) \\
 & \les \limsup_{n} \|    \tw_{1, n}(s) \|_{\cXu^{2\kk+1}}^2  
 \les \es^{4/3 + 2 \ssa}.
 \eal 
 \]

Since $R$ is arbitrary, it follows $ \| H \|_{\cXu^{2\kk+1}} \les \es^{2/3 + \ssa}$. 
Similarly, from the uniformly $\cXb^{2\kk+4}$ estimates 
\eqref{eq:EE_onto:a}, we get $ \| g \|_{\cXb^{2\kk+4}} \les \d^{\ssa}$ for any $s > 0$.

Next, we show that $H\in Y , \| H\|_Y \leq 1$ and $\tw_{1, n} \to H $ in $Y$. 
Fix $M \leq N$.
For $ |s| \leq M \leq N$,  using  $\tw_{1, } - H(t, X) = \chi_N \tw_{1, n}- H_N $ for $|X|< N$,   we bound 
\[
\bal
  \| \tw_{1, n} - H \|_{\cXu^{2\kk}}^2 
 &  \les ( \int_{|X| < N} + \int_{|X|\geq N} ) \ang X^{\etau} ((  \tw_{1, n} - H)^2 
  + | D_X^{2 \kk} (  \tw_{1, n} - H) |^2 )  \\
  & \les \| \chi_N \tw_{1, n} - H_N \|_{\cXu^{2\kk}}^2
  +  N^{\etau - \etab}  \|  \tw_{1, n} - H \|_{\cXb^{2\kk}}^2
  \les \| \chi_N \tw_{1, n} -H_N \|_{\cXu^{2\kk}}^2 + N^{\etau - \etab}.
\eal
\]

For $|s| > M$, using \eqref{eq:EE_onto:a} and $ \| H \|_{\cXu^{2\kk}} \les \es^{2/3 + \ssa}$, we bound 
\[
  \es^{-2/3} \| \tw_{1, n} - H \|_{\cXu^{2\kk}} \les \es^{\ssa}
  \les_{\d} e^{- \ssa \om M }.
\]

Using the above estimates and 
the convergence \eqref{eq:pf_convg}, we bound 
\beq \label{eq:W1_convg2}
\bal
  \limsup_{n \to \infty} \sup_{s \geq 0 } \es^{-2/3}\| \tw_{1, n} - H \|_{\cXu^{2\kk}}
  & \les 
     \limsup_{n \to \infty} \big(  \sup_{s \leq M} \es^{-2/3} ( \| \chi_N \tw_{1, n} - H_N \|_{\cXu^{2\kk}} + N^{ (\etau - \etab) /2} ) 
    + \sup_{s> M}  e^{- \ssa \om  M} \big) \\
& \les  \e_{M}^{-2/3} N^{ (\etau - \etab) /2} + e^{- \ssa \om  M}.
\eal
\eeq
Taking $N \to \infty$ and then $M \to \infty$, we prove the convergence. 
As a result, $ \| H \|_Y \leq 1$ and $\cA_W$ is compact. We prove 
Proposition \ref{prop:fix_compact}.

\subsubsection{Proof of Proposition \ref{prop:closed} on closedness}\label{sec:closed}

Suppose that $\hw_{1, n}\in Y, \|\hw_{1, n} \|_Y \leq 1$  and 
$\hw_{1, n} \to \hw_{1, \infty} , \cA_W \hw_{1, n} \to H$. 
We need to prove $ H= \cA_W \hw_{1, \infty}$. First, we denote the solutions to \eqref{eq:non_fix} associated with $\hw_{1, n}$ 
from the same initial data \eqref{eq:non_fix:init}: 
\[
   \tw_{2, n} = \cA_2 \hw_{1, n}, \quad \tw_{2,\infty} = \cA_2 \hw_{1, \infty}, 
   \quad  ( \tw_{1, n}, F_{\mf{m}, n}, F_{\mf{alg}, n} ) = \cA(\hw_{1, n}) ,   
\]

Since $\cA_2$ is linear, using Lemma \ref{lem:A2} 
and following \eqref{eq:est_W12:a}, we obtain
\beq\label{eq:convg_W2}
 \| \tw_{2, i} - \tw_{2, \infty} \|_{\cXu^{2\kk+6}} 
 = \| \cA_2( \hw_{1, i} - \hw_{1, \infty}) \|_{\cXu^{2\kk+6}} 
 \les e^{-\lams s} \sup_{s \geq 0} e^{ \f23 \om s} \| \hw_{1, i} - \hw_{1, \infty} \|_{\cXu^{2\kk}}
 \les \es^{2/3 - \ssa}
\eeq

Since we have not proved $\cA$ is continuous, we do not know 
if  $( \tw_{1, n}, F_{\mf{m}, n}, F_{\mf{alg}, n} )$ converges.

\paragraph{Convergence of $F_{\mf{m}, n}, F_{\mf{alg}, n}$ }

Next,  we prove that there exists of subsequence of 
$F_{\mf{m}, n}, F_{\mf{alg}, n}$ which converges in  $L^{\infty}( [0, N_T], \cEbl^{2\kk})$ 
and  $L^{\infty}( [0, N_T], \cAbl^{2\kk})$  for any $N_T>0$. We follow the argument in Section 
\ref{sec:compact_pf}. %

For each $n$, since $\tw_{1, n}, F_{\mf{m}, n}, F_{\mf{alg}, n}$ solves \eqref{eq:non_fix}, 
applying \eqref{eq:qual_lin_sum}, \eqref{eq:qual_lin_P}, 
\eqref{eq:qual_lin_mul}, and \eqref{eq:qual_non:a} 
to \eqref{eq:non_fix:b} 
with $\tFm = F_{\mf{m}, n}, \tFM = \cFM(\tw_{ 1, n}),
F_{\mf{alg}, n}$, 
and then using estimates in Proposition \ref{prop:onto},  
for $s \leq N$, we obtain
\[
\bal
 \| & \chi_{2, N}  \mbox{RHS}_{ \eqref{eq:non_fix:b} }   \|_{\cEul^{2 \kk}} \\
& = 
\B\| \chi_{2, N} \big(  \Lmic \tFm
  -\cPm\!\left[(V\cdot\nabla_X+2\dcm+\td d_\cM)\tFM\right]
  +\frac1\es\cPm\!\left(\cM^{-1/2}\cK _1(\Falg)\right) \\
& \qquad +\frac1\es\cN(\tFexp,\tFexp)
  -\cPm(\cMM^{-1/2}\RM) \big) \B\|_{\cEul^{2\kk }} \\ 
& \les_{N, \d} \| \tFm \|_{ \cEul^{2\kk+4}} 
+ 1 + \| \Falg \|_{ \cEul^{2\kk+4}} 
+%
\| \tFm \|_{ \cEul^{2\kk+4}}^2 \les_{N, \d} 1.
\eal
\]

Applying \eqref{eq:qual_lin_sum}, \eqref{eq:qual_lin_mul},  \eqref{eq:qual_non:b} 
to \eqref{eq:non_fix:c} with $\tFm = F_{\mf{m}, n}, \tFM = \cFM(\tw_{ 1, n}),
F_{\mf{alg}, n}$, we bound 
\[
\bal
  \| &  \chi_{2, N}  \mbox{RHS}_{ \eqref{eq:non_fix:c} }   \|_{\cAul^{2 \kk}} \\
 &\les 
 \|  \chi_{2, N}  \B( \Lalg\Falg-\cM^{1/2}\dcm\tFm
    +\frac{\cs^{-3/2}}{\es} \big( \cQ (  \Falg, \Falg) 
    + \cQ (\cM^{1/2}\Fexp ,  \Falg) 
    +  \cQ (\Falg, \cM^{1/2}\Fexp ) \big) \B) \|_{\cAul^{2\kk}} \\
    & 
    \les_{N, \d} \| \Falg \|_{ \cEul^{2\kk+4}} 
+  \| \tFm \|_{ \cEul^{2\kk+4}} 
+ ( \| \tFm \|_{ \cEul^{2\kk+4}}  + \Falg  \|_{ \cEul^{2\kk+4}} )
\| \Falg \|_{ \cEul^{2\kk+4}}  \les_{N, \d} 1.
  \eal 
\]

Thus, for any $s_1 < s_2 \leq N$, integrating \eqref{eq:non_fix:b}, \eqref{eq:non_fix:c} over $s$, we bound 
\beq\label{eq:compact2_Lip}
\bal
 \| \chi_{2, N} ( F_{\mf{m},i}(s_2) - F_{\mf{m},i}(s_1) ) \|_{\cEul^{2\kk }}
 +  \| \chi_{2, N} ( F_{\mf{alg},i}(s_2) - F_{\mf{alg},i}(s_1) ) \|_{\cAul^{2\kk }}
 \les_{N, \d} |s_1 - s_2| .
 \eal 
\eeq
uniformly in $i$. Thus, $\chi_{2,N} F_{\mf{m},i} , \chi_{2,N} F_{\mf{alg},i}$ 
is Lipschitz in $s$.  

Since for $(X, \vc) \geq N$, we obtain $ \ang X^{\etau - \etab}  \ang \vc^{-2\ell}
\les N^{\etau-\etab}$. Thus, for $s \leq N$, 
\bseq\label{eq:compact2_decay}
\beq\label{eq:compact2_decay:a}
\bal
   \| (1 - \chi_{2, N}) F_{\mf{m}, i}  \|_{\cEul^{2\kk }} 
   +      \| (1 - \chi_{2, N}) F_{\mf{alg}, i}  \|_{\cAul^{2\kk  }} 
  \les N^{ (\etau-\etab)/2} ( \| F_{\mf{m}, i} \|_{\cEbl^{2\kk+4}} + \| F_{\mf{alg}, i} \|_{\cAbl^{2\kk+4}}  ) \les  N^{ (\etau-\etab)/2} .
  \eal 
\eeq

Using the decay in Proposition \ref{prop:onto}, we get 
\beq\label{eq:compact2_decay:b}
  \|  F_{\mf{m}, i}  \|_{\cEul^{2\kk+4}}  + 
    \|  F_{\mf{alg}, i}  \|_{\cAul^{2\kk + 4}}  \les \es^{1/2-\ssa}.
\eeq
\eseq

Fix $N_T > 0$. Following Section \ref{sec:compact_pf}, using the 
uniform Lipschitz regularity in the bounded region \eqref{eq:compact2_Lip}, 
the improved spatial regularity in the bounded region \eqref{eq:compact2_decay:a}, 
and the spatial decay in $|(X, \vc)| \geq N$ \eqref{eq:compact2_decay:b} 
and temporal decay for $s \geq M$ \eqref{eq:compact2_decay:b}, 
up to extracting a subsequence, we establish that 
there exists $F_{\mf{m}, \infty}, F_{\mf{alg}, \infty}$ such that 
\beq\label{eq:convg_Fm_alg}
 \| F_{\mf{m}, i} - F_{\mf{m}, \infty} \|_{ L^{\infty}( [0, N_T], \cEul^{2\kk } ) }  \to 0,
 \quad \| F_{\mf{alg}, i} - F_{\mf{alg}, \infty} \|_{ L^{\infty}( [0, N_T], \cAul^{2\kk } ) } \to 0.
\eeq
Here, we have abused notation and use the index $i=1,2,..,$ to denote the subsequence.

\paragraph{Convergence to a solution}

Denote 
\[
\bal
V_n =(\tw_{1, n}, \tFmn, \Falgn),  \quad 
V_{\init} = ( \tw_{1, \init}, F_{\mf{m}, \init}, F_{\mf{alg},\init}),  
\quad 
S_n =  (\tw_{1, n}, \tw_{2, n}, \tFmn, \Falgn),   \\
S_{\infty}= (H, \tw_{2,\infty}, F_{\mf{m}, \infty}, F_{\mf{alg}, \infty}), 
\quad F_{\exp, \infty} = F_{\mf{m}, \infty} + \cFM(H + \tw_{2,\infty} ).
\eal
\]

Fix any $N_T >0$.  By assumption, \eqref{eq:W1_convg2}, \eqref{eq:convg_W2}, and \eqref{eq:convg_Fm_alg}61
we have 
\beq\label{eq:convg_sum}
S_n \to S_{\infty}
\quad \mbox{in} \   L^{\infty}( [0, N_T]; \cXu^{2\kk} \times \cXu^{2\kk+2} \times \cEul^{2\kk}
\times \cAul^{2\kk} )
\eeq

Since $S_n \in 
 L^{\infty}( [0, \infty); \cXb^{2\kk} \times \cXu^{2\kk+2} \times \cEbl^{2\kk+2}
\times \cAbl^{2\kk+2} ) 
\hookrightarrow   L^{\infty}( [0, \infty); \cXb^{2\kk} \times \cXu^{2\kk} \times \cE_{\etab, \f{\kk+1}{\kk} \ell }^{2\kk}
\times \cA_{\etab, \f{\kk+1}{\kk} \ell }^{2\kk} )$ 
by Lemma \ref{lem:compare_YZ} with norm uniformly in $n$, we  improve the integrability : $S_{\infty} \in 
 L^{\infty}( [0, \infty); \cXb^{2\kk} \times \cXu^{2\kk} \times \cE_{\etab, \f{\kk+1}{\kk} \ell }^{2\kk}
\times \cA_{\etab, \f{\kk+1}{\kk} \ell }^{2\kk} )$. 
Using the above convergence and the Lipschitz estimates \eqref{eq:Lip_W1}, 
 \eqref{eq:compact2_Lip} 
 in the bounded region of $X, \vc$, 
 \footnote{
For fixed $N$, using \eqref{eq:Lip_W1}, 
\eqref{eq:convg_sum}, and $\vp_1 \asymp_N 1$ for $|X| \leq 2 N$, 
we obtain $\| \chi_N (H(s_1) - H(s_1)) \|_{\cXu^{2\kk}} 
\les_{ N, \d} |s_1 -s_2| $. 
Similar estimates apply to $F_{\mf{m},\infty},  F_{\mf{alg}, \infty}$.
 } 
and the smallness of the integral for large $X$, $\vc$ 
using the improved decay,  we obtain 
\beq\label{eq:convg_C0}
 S_{\infty} \in C^{0}( [0, \infty); \cXu^{2\kk}, \cXu^{2\kk+2}, \cEul^{2\kk}, \cAul^{2\kk} ) .
 \eeq

The continuity of $\tw_2$ in time follows from the formula for $\tw_2$ \eqref{eq:W2_form}, Lemma \ref{lem:decay_Km},  and Proposition \ref{prop:semi} 
\footnote{
The strongly continuity of the semigroup $e^{\cLE s}$ from Proposition \ref{prop:semi}
and Proposition \ref{prop:far_decay} implies $e^{s \cLE} ( \tw_{2, {\mathsf u}}( 0 ) \bigl(1 - \chi\bigl(\tfrac{y}{8 R_{\xeta}}\bigr) ) \in C^{0}([0, \infty); \cXu^{2\kk+6} )$.
}

Moreover, since $( \tw_{1, n} + \tw_{2, n}, \tFmn, \Falgn )$ satisfies the $s-$uniform estimates 
\eqref{eq:EE_onto:a},\eqref{eq:EE_onto:b}, upon localizing the integral for $( H + \tw_{2, \infty}, 
F_{\mf{m}, \infty}, F_{\mf{alg}, \infty} )$ and using the strong convergence \eqref{eq:convg_sum}, we prove 
\beq\label{eq:convg_norm}
   \|  ( H + \tw_{2, \infty} )(s) \|_{\cXb^{2 \kk}}^2 
   +    \| F_{\mf{m}, \infty}(s) \|_{\cEbl^{2\kk}}^2 
   + \| F_{\mf{alg}, \infty}(s)  \|_{\cAbl^{2\kk}}^2 
   \les \d^{2 \s_1}, \quad \forall s \geq 0.
\eeq

Fix $N \geq 1$.  Since $( \tw_{1, n},   F_{\mf{m}, n}, F_{\mf{alg}, n} )$ solves \eqref{eq:non_fix} 
from the same initial data \eqref{eq:non_fix:init}, 
multiplying \eqref{eq:non_fix} by $\chi_N$ and $\chi_{2, N}$ and integrating \eqref{eq:non_fix} in $s$, we obtain 
\bseq\label{eq:non_convg}
\begin{align}
\chi_{ N} (\tw_{1, n}(s) - \tw_{1, \init})
&= \int_0^s \chi_N \B( (\cLEs-\cK_\kk)\tw_{1, n}+(\cLEs-\cLE)\tw_{2, n}
  -(\cbI_1,\cI_2,-\cI_2)( \tFmn )
\notag\\
&\quad+ \cFE\!\left[
  \frac1\es\cM^{-1/2}\cK _1( \Falgn)+\dcm\tFmn-\cMM^{-1/2}\RM
\right] \B) \ds,\label{eq:non_convg:a}\\
\chi_{2, N} (\tFmn(s) - F_{\mf{m}, \init} )
&= \int_0^s \chi_{2, N} \B( \Lmic\tFmn
  -\cPm\!\left[(V\cdot\nabla_X+2\dcm+\td d_\cM)\tFM\right]
  +\frac1\es\cPm\!\left(\cM^{-1/2}\cK _1(\Falgn)\right)
\notag\\
&\quad+\frac1\es\cN(\Fexpn,\Fexpn)
  -\cPm(\cMM^{-1/2}\RM) \B)  \ds, \label{eq:non_convg:b}\\
 \chi_{2, N} (\Falgn(s) - F_{\mf{alg}, \init})
  &= \int_0^s \chi_{2, N} \B( \Lalg\Falgn-\cM^{1/2}\dcm\tFmn \notag  \\
    +\frac{\cs^{-3/2}}{\es} & \big(  \cQ (  \Falgn, \Falgn) 
    + \cQ (\cM^{1/2}\Fexpn ,  \Falgn) 
    +  \cQ (\Falgn, \cM^{1/2}\Fexpn )   \big) \B) \ds ,      \label{eq:non_convg:c} 
\end{align}
\eseq

Schemetically, we write 
\[
 (\chi_N, \chi_{2, N} , \chi_{2, N} ) \odot ( V_n(s) -  V_{\init})
 = \int_0^s ( \chi_{N} \cL_1 S_n, \chi_{2, N} (\cL_{2} S_n + \cN_2 (S_n, S_n) ,
 \chi_{2, N} \cL_{3} S_n + \cN_3 S_n )(\tau) \upd \tau.
\]
for some linear operators $\cL_i$ and bilinear operator $\cN_i$, where we denote $a \odot b= (a_1 b_1,.., a_m b_m)$ for $a, b \in \R^m$.

We aim to take $n \to \infty$. For the linear part, 
applying the linear estimates in \eqref{eq:qual_lin_macro}, 
\eqref{eq:qual_lin_mul}, \eqref{eq:qual_lin_dis} with $m = 2\kk-4$, and using convergence \eqref{eq:convg_sum},  we obtain convergence 
\[
 \| \chi_N  (\cL_1 S_n - \cL_1 S_{\infty} ) \|_{ H^{2\kk-4}} \to 0,\quad 
  \| \chi_{2, N}  (\cL_i S_n - \cL_i S_{\infty} ) \|_{ \cEu^{2\kk-4}} \to 0, \quad i=2,3.
\]

For the bilinear term, using \eqref{eq:qual_non:a} with $m=2\kk-4$ 
and bilinearity, we obtain
\[
   \| \chi_{2, N} (\cN( \Fexpn, \Fexpn) -  
    \cN( F_{\mf{exp}, \infty}, F_{\mf{exp}, \infty})
   \|_{ \cEu^{ m}} \les_{N, \d} \| \Fexpn- F_{\mf{exp}, \infty} \|_{ \cEul^{ 2\kk}} 
( \| \Fexpn \|_{ \cEul^{ 2\kk}}  + \| F_{\mf{exp}, \infty} \|_{ \cEul^{ 2\kk}}  ).
\]

Similarly, using \eqref{eq:qual_non:b} with $m=2\kk-4$ and the convergence \eqref{eq:convg_sum}, we obtain 
\[
\bal
   \| & \chi_{2, N} ( \cN_3 (S_n, S_n) - \cN_3(S_{\infty}, S_{\infty}) )
   \|_{ \cEu^{ m}}  \\
  & \les_{N, \d} ( \| \Fexpn- F_{\mf{exp}, \infty} \|_{ \cEul^{ 2\kk}} 
   + \| \Falgn - F_{\mf{alg}, \infty} \|_{ \cEul^{ 2\kk}} 
   ) \\
   & \qquad \times ( \| \Fexpn \|_{ \cEul^{ 2\kk}}  + \| F_{\mf{exp}, \infty} \|_{ \cEul^{ 2\kk}} 
   + \| F_{\mf{exp}, n} \|_{ \cEul^{ 2\kk}} 
   +  \| F_{\mf{exp}, \infty} \|_{ \cEul^{ 2\kk}} 
    ) 
  \eal 
\]

By \eqref{eq:convg_sum}, the above terms vanish as $n \to \infty$ and is uniform in $s \leq N$.

Thus for a fixed $N$ and any $s \leq N$, taking $n \to \infty$, we obtain 
\[
 (\chi_N, \chi_{2, N} , \chi_{2, N} ) \odot ( V_\infty(s) -  V_{\init})
 = \int_0^s \big( \chi_{N} \cL_1 S_\infty, \chi_{2, N} (\cL_{2} S_\infty + \cN_2 (S_\infty, S_\infty) 
 ) ,
 \chi_{2, N} (\cL_{3} S_\infty + \cN_3 (S_\infty, S_\infty) ) \big)(\tau) \upd \tau.
\]
where the equation holds in $H^{2\kk- 4} \times \cEu^{2 \kk- 4} \times \cEu^{2 \kk - 4}$. 
Since $S_{\infty}(s)$ is continuous in $s$ \eqref{eq:convg_C0}, 
repeating the above argument, we obtain that the integrand is 
continuous:  $C^0( [0, \infty) ; H^{2\kk-4} \times \cEu^{2 \kk- 4} \times \cEu^{2 \kk-4} )$.

Since the above relation holds for any $N$ and $s\leq N$,  taking $N \to \infty$ and then differentiate $s$, 
we obtain that $(H, F_{\mf{m}, \infty}, F_{\mf{alg},\infty}) 
\in C^{0}([0, \infty); \cXu^{2\kk} \times  \cEul^{2\kk} \times \cAul^{2\kk})$  solves equation \eqref{eq:non_fix} from initial data \eqref{eq:non_fix:init}. 
Moreover, it associates with $ \tw_{2,\infty}= \cA_2(\hw_{1,\infty})$ and 
the solution $(H + \tw_{2,\infty}, F_{\mf{m}, \infty}, F_{\mf{alg},\infty})$ satisfies \eqref{eq:convg_norm}.  By requiring small $\d$,  \eqref{eq:convg_norm}, and smallness estimates \eqref{eq:EE_onto:b} further implies
\[
   ( \cFM( H + \tw_{2,\infty} ) +  F_{\mf{m}, \infty}, \, F_{\mf{alg},\infty})  \in B( \bbJ_{\ell, \infty}^\kkl , \ze_3) \, ,
\] 
and the solution satisfies the smallness condition \eqref{eq:LWP_blowup} with $T_* = \infty$, where the $\bbJ$-norm is defined in \eqref{eq:fix_norm}. 
 By uniqueness of the solution 
in the class $ \bbJ_{\ell, \infty}^\kkl$ to \eqref{eq:non_fix} with a given input $\hw_{1,\infty}$ in Item (iii) in Theorem \ref{thm:LWP},   we obtain 
\[
(H, F_{\mf{m}, \infty}, F_{\mf{alg},\infty} )= \cA \hw_{1,\infty},
\]
which implies $H = \cA_W \hw_{1,\infty}$. We prove that the map $\cA_W$ is closed 
and Proposition \ref{prop:closed}.

\section{Local well-posedness}\label{sec:LWP}

In this section, we prove the local well-posedness of the $(\tw, \tFm, \Falg)$ system in \eqref{eqn: split-system}, 
the Boltzmann equation \eqref{eqn: self-similar-boltzmann}, as well as the system in the fixed point iteration step in \eqref{eq:non_fix}. 
Let us assume that some data $\hw_1 : [0, \infty) \times \R ^3 \to \R ^5$ is given,
and we construct $\tw_2$ via  $\tw_2 = \cA_2 (\hw_1)$ given by \eqref{def:A2}.

For $\ggg \in \{0, 1\}$,  we consider the nonlinear system 
\bseq\label{eq:non_fix_recall}
\begin{align}
\partial_s\tw
    &= \cLEs\tw+ \ggg \cK_\kk(\hw_1 + \tw_2 -\tw)
    -(\cbI_1(\tFm),\cI_2(\tFm),-\cI_2(\tFm)) \nn
    \\
    & \qquad +\cFE\!\left[
    \frac1\es\cM^{-1/2}\cK _1(\Falg)
    +\dcm\tFm-\cMM^{-1/2}\RM
    \right], 
    \label{eq:non_fix_rec:a} \\
    \pa _s \tFm
    &=\Lmic \tFm
    -\cPm\!\left[(V\cdot\nabla_X+2\dcm+\td d_\cM)\tFM\right]
    +\frac1\es\cPm\!\left(\cM^{-1/2}\cK _1(\Falg)\right)
    \notag\\
    &\quad+\frac1\es\cN(\tFexp,\tFexp)
    -\cPm(\cMM^{-1/2}\RM), \label{eq:non_fix_rec:b}\\
    \partial_s\Falg
    &= \Lalg\Falg-\cM^{1/2}\dcm\tFm
    +\es^{-1} \cs^{-3/2} \cQnon , \label{eq:non_fix_rec:c}
\end{align}
We define 
\[
\Fexp = \tFm + \cFM \tw,
\]
where $\cFM$ is the map lifting hydrodynamic variables in $X$
to its corresponding micro-perturbation in $X, V$ \eqref{def: cFE-cFM}. 
Using the projection maps $\cPM, \cPm$ \eqref{def: proj} 
and undoing the decomposition in \eqref{eqn: tFm}, \eqref{eqn: tFM} 
from equation of $\Fexp$ to that of $\tFm, \tFM$, we derive the equation for $\Fexp$ 
\begin{align}
    \label{eq:non_fix:d}
    \left(\pa_s + \cT - \f32 \bcv \right) \tFexp + \dcm \tFM & = \f1\es \cLM \tFm +  \f1\es \cM^{-1/2} \cK _1 (\Falg) - \cMM ^{-1/2} \RM + \f1\es \cN( \tFexp, \tFexp) \notag \\
    & \qquad + \ggg \cFM  \circ \cK_\kk (\hw_1 + \tw_2) - \ggg \cFM  \circ \cK_\kk \circ \cFE (\Fexp),
\end{align}
\eseq
Our goal is to establish the local well-posedness and continuation criteria of the coupled system \eqref{eq:non_fix_rec:c}-\eqref{eq:non_fix:d} with $\ggg=0$ and $\ggg=1$ for $(\Falg, \Fexp)$. 

\begin{remark}[Relation among different systems]
 Compared to \eqref{eqn: tFexp}, we have the last additional term  $\ggg \cFM \circ \cK_\kk(\hw_1 + \tw_2 -\tw)$ coming from the $\ggg$-term in  \eqref{eq:non_fix_rec:a}.  When $\ggg= 1$, \eqref{eq:non_fix_recall} is the same as the split system in the fixed point problem \eqref{eq:non_fix} 
with a given input $\hw_1$. 
When $\ggg = 0$, \eqref{eq:non_fix_recall} reduces to the Boltzmann split-system \eqref{eqn: split-system}. 
The goal of Section \ref{sec:solu}, particularly Theorem \ref{thm:non},
is to construct a global solution to  \eqref{eq:non_fix} 
with $\hw_1 = \tw_1$. In this case, the $\ggg$-term in \eqref{eq:non_fix_rec:a} vanishes, 
and the system \eqref{eq:non_fix_recall} with $\ggg=0$ or $\ggg=1$ reduces to
 the Boltzmann split-system \eqref{eqn: split-system}.

\end{remark}

We introduce the weighted $H^k$ energy as \eqref{eq:non_E} 
and dissipation norm $\cD_k$:
\bseq\label{eq:fix_norm}
\begin{align}
    E_{k} (\Fexp, \Falg) 
    &\teq \| \Fexp \|_{\cEbl^k}^2 + \| \Falg \|_{\cAbl^k}^2,  \\ 
    \cD _k (\Fexp, \Falg) 
    & \teq \f\bCg8 \| \Fexp \|_{\cELbl^k}^2 + \f\clam2 \| \Falg \|_{\cALbl^k}^2 
    + \f12 \la (-\cB_1) \Falg, \Falg \ra_{\cAbl^k} \, . 
\end{align}
Note we will only use $\etab$-weight in this section. Since we only perform short time estimates, 
we do not choose a large factor $M$ as in  \eqref{eq:non_E}, which is used for coercivity estimates. We introduce the notation for a time $T$-dependent norm: denote $\vec F = (\Fexp, \Falg)$, we define
\beq
\bal
    \| \vec F \|^2 _{\bbJ_{\ell, [T_1, T_2]} ^k} & := \sup _{t \in [T_1, T_2]}  
    \left\{ 
        E_k (\vec F (t)) + \int _{T_1} ^t \f1\es \cD_k(\vec F(s)) \ds 
    \right\},  
    \quad \bbJ_{\ell, T}^k \teq \bbJ_{\ell, [0, T]}^{k} \, \\
        \| \Falg \| _{\bbJ_{\cA, \ell, [T_1, T_2]} ^k}
    & \teq         \| (0, \Falg) \| _{\bbJ_{ \ell, [T_1, T_2]} ^k},
    \quad        \| \Fexp \| _{\bbJ_{\cE, \ell, [T_1, T_2]} ^k}
    \teq         \| (\Fexp, 0 ) \| _{\bbJ_{ \ell, [T_1, T_2]} ^k} \, .
\eal 
\eeq
We also introduce the notation for the ball associated with some $\cZ$-norm
\begin{align}
    B( \cZ, R) &\teq \{ f \in \cZ: \| f \|_{\cZ} \leq R \}.
\end{align}
\eseq

We introduce the following absolute constant 
\beq
  \|  \cM^{1/2} \Fexp \|_{\cAbl^\kkl} \leq C_{\eqref{eq:amplify} } \| \Fexp \|_{\cEbl^\kkl} \, ,
  \quad \forall \,  \Fexp \in \cEbl^\kkl \, .
  \label{eq:amplify}
\eeq

The main result in this section is the following local existence theorem.

\begin{theorem}[Local well-posedness and continuation]\label{thm:LWP}
There exists absolute constants $ 0< \ze_3 < \ze_2< 1$  such that the following statement holds. Consider equation \eqref{eq:non_fix_rec:c}-\eqref{eq:non_fix:d} with $\ggg \in \{0, 1 \}$, $k\geq \kkl$, and initial data
\beq\label{eq:LWP_ass_IC}
\vec F _\iin = (\Fexp[,\iin], \Falg[,\iin]) , \quad E_\kkl(\vec F _\iin) < \tf12 \ze_3^2, 
  \quad E_k(\vec F _\iin) < \infty .
\eeq
When $\ggg=1$, we further assume that $\hw_1$ satisfies 
$\| \hw_1 (s) \|_{\cXu^{2\kk}} <\es^{2/3} $  for all $s \geq 0$. The following holds:

\begingroup
\setlength{\leftmargini}{1em}

\begin{enumerate}[\upshape(i)]
\item Local existence: there exists $T \gtr \min\{\e_0, 1\}$ and a unique local solution $\vec F$ in the class $ \bbJ_{ \ell, T}^k \cap B(\bbJ_{\ell, T}^\kkl, \ze_3)$ to \eqref{eq:non_fix_rec:c}-\eqref{eq:non_fix:d}, satisfying
\beq\label{eq:LWP_thm_EE}
  \| \vec F \|_{\bbJ_{\ell, s}^\kkl} ^2 \leq 3 \expo{1/324} \left(\f12 E_\kkl(\vec F _\iin) + s \e_0\right) \le \ze _3 ^2, \qquad s \in [0, T].
\eeq

\item Continuation criterion:  if 
  \beq\label{eq:LWP_blowup}
   \sup_{s \in [ 0,  T_*)} E_\kkl(\vec F(s)) < \ze_3^2.
\eeq
there exists some $T_k > T_*$ such that the solution can be continued uniquely up to $T_k$ in the regularity class $ \bbJ_{ \ell, T_k}^k \cap B(\bbJ_{\ell, T_k}^\kkl ,\ze_2)$.

\item Uniqueness in weaker class: under the smallness assumption \eqref{eq:LWP_blowup}, 
the solution  in $\bbJ_{\ell, T_*}^\kkl$ is unique.

\end{enumerate}
\endgroup

\end{theorem}

\begin{remark}
Compared to the uniqueness results in (i) and (ii), the result  
(iii) does not require the 
smallness of $\int_0^{T_*} \f{1}{\es} \cD_\kkl(\vec F(s)) \ds$ in the $\bbJ$-norm \eqref{eq:fix_norm}. 
In the continuation criterion, the norm $\| \vec F \|_{\bbJ_{\ell, T_1}^\kkl}, E_\kkl( \vec F(s) )$ can be larger than $\ze_3$. The solution satisfies the energy estimates \eqref{eq:cont_EE_kl} and \eqref{eq:cont_EE_k}. Since we develop much sharper estimates on $(\Fexp, \Falg)$ when $\ggg=1$ in Section \ref{sec:solu}, we do not derive the explicit bounds 
in \eqref{eq:cont_EE_k} when $j > \kkl$.
Note that we only require smallness in the energy $E_\kkl$ in \eqref{eq:LWP_blowup}, but \emph{not} the higher order $E_k$ norm. This allows us to propagate $C^{\infty}$-smoothness.
\end{remark}

From the above assumption on $\hw_1$ and \eqref{eq:est_W12},  $\hw_1, \tw_2$ 
satisfy the following estimate  for any $s$
\beq\label{eq:LWP_W1W2}
  \| \hw_1(s) \|_{\cXu^{ k }} < \es^{2/3} \les 1, \quad  \| \tw_2 \|_{\cXu^{ 2\kk +6} } \les  \es^{2/3- \ssa} \les \es^{1/3} \les 1.
\eeq

Based on Theorem \ref{thm:LWP}, we establish the following local existence results for the Boltzmann equation with  a solution satisfying a Gaussian lower bound.  

\begin{proposition}[Local well-posedness for Boltzmann]
\label{prop:LWP_Boltzmann}
Consider $\gamma \leq 2, \nu \in [0, 2)$. Define 
\beq\label{eq:LWP_decomp}
F_{B} = \cM + \cs^{-3/2} \Falg + \cMM^{1/2} \tFexp = \cM + \cs^{-3/2} G, \quad G = \Falg + \cM^{1/2} \tFexp \, .
\eeq
Suppose that  the initial data $ (\Fexp[,\iin], \Falg[,\iin])$ satisfies \eqref{eq:LWP_ass_IC} with some $k \geq \kkl$ and $F_B(0, X, V) \geq 0$. 

\begin{enumerate}[\upshape(i)]

\item Existence, uniqueness, and continuation of the split-system: The Boltzmann split system \eqref{eqn: tFexp}-\eqref{eqn: split-Falg} admits a unique local solution in 
the class $(\Fexp, \Falg) \in \bbJ_{\ell, T}^k \cap B( \bbJ_{\ell,T}^\kkl, \ze_3)$ with $T \gtr \min \{ \e_0, 1 \}$ 
and satisfying $F_B(s, X, V) \geq 0$ and \eqref{eq:LWP_thm_EE}.  
The solution satisfies the continuation criterion in Theorem \ref{thm:LWP} (ii) as long as condition \eqref{eq:LWP_blowup} is satisfied by $F _B$. 
Moreover, under \eqref{eq:LWP_blowup}, $F_B $ solves the Boltzmann equation \eqref{eqn: self-similar-boltzmann} 
and satisfies $G\in \bbJ_{\cA, \ell, T_*}^k, \| G \|_{\cAbl^\kkl}  \leq (1 + C_{\eqref{eq:amplify}} ) \ze_3 $. 

\item Uniqueness of Boltzmann solution: Suppose that $ F_{B_i} = \cM + \cs^{-3/2} G_i$, $i = 1, 2$, are two solutions 
to the Boltzmann equation \eqref{eqn: self-similar-boltzmann} 
in the class $G_i \in  \bbJ_{\cA, \ell, T}^\kkl$ and $\| G_i \|_{L^{\infty}(0,T;\cAbl^\kkl ) }   \leq (1 + C_{\eqref{eq:amplify} } ) \ze_3$, from the same initial data $F_B(0)$. Then we have $F_{B, 1}(t) \equiv F_{B,2}(t)$ on $[0, T]$.

\item Gaussian lower bound : Let $f_B(t, x , v) = F_B(s, X, V) \geq 0$ \eqref{eqn: self-similar-boltzmann} be the solution 
to the physical equation \eqref{eqn: Boltzmann}. 
If in addition, the initial data satisfies 
\beq\label{eq:Gauss_lower_IC}
f_B(0, x, v)  \geq c_0 \exp( -c_1 |v|^2 ) , \quad \forall x, v \in \R^3 \, , 
\eeq
for some $c_0\geq 0, c_1>0$. 
Then, for any $ T_1 < 1- \expo{- T_*}$, there exists a constant $m_{T_1}, R_{T_1}> 0$ depending on $T_1$ such that
\footnote{
For perturbation $\Falg, \Fexp$ small in the 
energy norm $\cAbl^k, \cEbl^k$, 
since  $\Falg, \Fexp$ 
can decay slower than  $\mu(\vc)$ in $\vc$, 
these estimates do not directly imply that $F_B$ has a Gaussian lower bound.
}
\beq\label{eq:Gauss_lower}
f(t, x, v) \geq   c_0  e^{- m_{T_1} t} \exp( - R_{T_1} |v|^2 ) .
\eeq
for any $(t, x, v) \in [0, T _1] \times \R^6$, where $[ 0,  T_*)$ is the maximal interval on which \eqref{eq:LWP_blowup} holds for $(\Falg, \Fexp)$.

\end{enumerate}

\end{proposition}

\begin{remark}[Uniqueness of Boltzmann solution]
Given initial data $F_B(0)$ to \eqref{eqn: self-similar-boltzmann}, there are many decompositions of $F_B(0)$ 
into the algebraic/exponential part  $(F_{\mf{exp}, \init}, F_{\mf{alg}, \init})$ as in \eqref{eq:LWP_decomp},
from which we can solve the split system 
\eqref{eq:non_fix_recall} with $\ggg =0$ and then construct a solution 
$F_B(t)$ to \eqref{eqn: self-similar-boltzmann}.  Result (ii) implies that although the decomposition is not unique, 
different decompositions generate the same solution to the Boltzmann equation \eqref{eqn: self-similar-boltzmann}.  In Theorem \ref{thm:non}, we construct a global solution to the full split system \eqref{eq:non_fix_recall} with $\ggg =0$ and $(\tw, \tFm, \Falg)$ small 
in the norm $(\cXb^{2\kk+4} \times \cEbl^{2\kk+4} \times \cAbl^{2\kk+4})$ (see \eqref{eq:small_Yeta}), which implies 
conditions \eqref{eq:LWP_blowup}. By the uniqueness result in Item (ii), such a solution is the unique global solution 
from the same initial data to the self-similar Boltzmann equation \eqref{eqn: self-similar-boltzmann}. 
\end{remark}

We will reformulate the nonlinear equations \eqref{eq:non_fix_rec:c}, \eqref{eq:non_fix:d}, for both case $\ggg = 0$ and case $\ggg=1$, as a fixed point problem in Section \ref{sec:LWP_fix}. 
We outline the organization of this section at the end of Section \ref{sec:LWP_fix}.

\subsection{Setup of the fixed point problem}\label{sec:LWP_fix}

Denote
\beq\label{def:Fae_Gae}
  \Fea \teq \Falg + \cM^{1/2} \Fexp, \quad \Gea \teq \Galg + \cM^{1/2} \Gexp \, .
\eeq

Let us rewrite the equations of $\Fexp$ and $\Falg$ 
\eqref{eq:non_fix_recall} as the fixed point of $(\Gexp, \Galg) \mapsto (\Fexp, \Falg)$ 
given by solving the following linear equations:
\bseq\label{eq:fix_system}
\begin{align}
    \left(\pa_s + \cT - \f32 \bcv \right) \Fexp + \dcm \tFM &= \f1\es \cLM \tFm +  \f1\es \cM^{-1/2} \cK _1 (  \Falg) - \ggg \cFM \circ \cK_\kk \circ \cFE (\Fexp)      \label{eq:fix_system:exp} \\
    & \qquad + \f1\es \cN( \Gexp, \Fexp) + 
     \ggg \cFM \circ \cK_\kk(\hw_1 + \tw_2) - \cMM ^{-1/2} \RM  %
\nn 
    \\
    \left(
        \pa_s + \cT - \f32 \bcv
    \right) \Falg + \dc \Falg 
    &= \f1\es \cB _1 \Falg -\cM^{1/2} \dcm \tFm  
     - \f{1}{\es}  \cQ(\Fea, \cM) + \f{1}{\es} \cQ( \Gea , \cM)    \label{eq:fix_system:alg} \\
    & \hspace{-0.4in} + \f1\es
    \cs^{-3/2} \underbrace{\B[\cQ (  \Galg,  \Falg ) 
    + \cQ (\cM^{1/2} \Gexp ,  \Falg ) 
    +  \cQ (  \Galg , \cM^{1/2} \Fexp )  \B]}_{\teq \cLnon (  \vec F )}  \nn  .   
\end{align}
\eseq 

\begin{remark}[Difference between \eqref{eq:fix_system} and \eqref{eq:non_fix_rec:c}, 
 \eqref{eq:non_fix:d}]
For the fixed point: $(\Gexp, \Galg) = (\Fexp, \Falg)$, 
system \eqref{eq:fix_system} reduces to \eqref{eq:non_fix_rec:c},  \eqref{eq:non_fix:d}. 
In \eqref{eq:fix_system}, we introduce the extra linear difference  term
$- \f{1}{\es}  \cQ(\Fea, \cM) + \f{1}{\es} \cQ( \Gea , \cM)$ to 
derive the linear Boltzmann equation introduced below \eqref{eq:full_solu}. 
\end{remark}

\newcommand{\Lea}[1][]{\cL _{(\substack{\text{\upshape \normalfont e}\\\text{\upshape \normalfont a}})#1}}
\newcommand{\Tea}{\cT _{(\substack{\text{\upshape \normalfont e}\\\text{\upshape \normalfont a}})}}

The linear operator $\cLnon$ depend on $(\Gexp, \Galg)$.
Denote
\begin{align*}
   & \Lea[,1] := \begin{pmatrix}
        \f1\es \cLM - \cT + \f32 \bcv & \\
        & \f1\es \cB _1 - \cT + \f32 \bcv
    \end{pmatrix}, &
    \Lea[,2] &:= \begin{pmatrix}
         - \dcm \cPM - \ggg \cFM \circ \cK_\kk \circ \cFE & \f1\es \cM ^{-1/2} \cK _1 \\
        -\cM ^{1/2} \dcm \cPm 
        - \f{1}{\es} \cQ( \cM^{1/2} \cdot, \cM) 
         & - \dc  - \f{1}{\es} \cQ(  \cdot, \cM) 
    \end{pmatrix}, \\
   & \Lea[,G](\vec F) := \f1\es \begin{pmatrix}
        \cN (  \Gexp, \Fexp)  \\
         \cs ^{-3/2} \cLnon \vec F
    \end{pmatrix} , &
    \vec f &:= \begin{pmatrix}
        \ggg \cFM \circ \cK_\kk(\hw_1 + \tw_2) - \cMM ^{-1/2} \RM \\ 
        \f1\es \cQ(\Gea, \cM)  
    \end{pmatrix}, 
\end{align*}
then we can formulate \eqref{eq:fix_system} in a vector form:
\begin{align}
    \pa _s \begin{pmatrix}
        \Fexp \\ \Falg 
    \end{pmatrix} 
    & = \udb{\left(\Lea[,1] + \Lea[,2] + \Lea[,G]\right)} _{=: \displaystyle \Lea} \begin{pmatrix}
        \Fexp \\ \Falg 
    \end{pmatrix} + \vec f.
    \label{eq:fix_system_vec}
\end{align}

\paragraph{Equation for the full solution}
When $\ggg = 0$, the above system is similar to \eqref{eqn: tFexp-0} 
and \eqref{eqn: Falg}. Here, we replace the first input $(\Fexp, \Falg)$  in the nonlinear term 
$\cN(\cdot, \cdot), \cQ(\cdot , \cdot)$ 
in \eqref{eqn: tFexp-0}  and \eqref{eqn: Falg} by $(\Gexp, \Galg)$. In particular, following the derivations in Section \ref{sec: exp-alg} 
and using $(\cB_1 + \cK_1 ) \Falg = \cQ(\Falg, \cM) + \cQ(\cM, \Falg)$ by \eqref{eqn: cK+cB},  we can first derive equations for $\cs^{-3/2} \Falg, \cMM^{1/2} \Fexp$ similar to 
\eqref{eqn: split-alg-exp}, and further obtain the equations 
for $\cs^{-3/2} \Fea$ similar to \eqref{eqn: hF}
\[
\bal 
 (\pa_s + \cT) \hF &= \f{1}{\es} \big( \cQ( \cM , \hF) + \cQ(\hF, \cM) + \cQ(\wh G, \hF) 
 + \cQ( \wh G - \wh F, \cM) \big)
 - \RM , \\ 
  \hF & \teq \cs^{-3/2} \Fea = \cs^{-3/2} \Falg + \cMM^{1/2} \Fexp,
 \quad \wh G \teq \cs^{-3/2} \Gea =  \cs^{-3/2} \Galg + \cMM^{1/2} \Gexp \, .
 \eal 
\]
The extra linear difference term 
$ \es^{-1} \cQ( \wh G - \wh F, \cM) $ comes from $ \es^{-1} \cQ( \Gea - \Fea, \cM) $ in \eqref{eq:fix_system}. 
Undoing the linearization in Section \ref{sec:Euler_Max}, we derive the equation for the full solution %
\bseq\label{eq:full_solu}
\beq\label{eq:full_solu:SS}
 (\pa_s  + \cT) F_B =\es^{-1} \cQ( G_B, F_B),
 \quad G_B = \cM + \wh G, \quad F_B = \cM + \wh F. 
\eeq
Using the self-similar transform  \eqref{eqn: self-similar}, we get the solution in the physical equation
\beq
 (\pa_t + v \cdot \na_x) f_B = \cQ( g_B, f_B), \quad  g_B(t, x, v) = (\cM+ \wh G)(s, X, V),
 \quad f_B(t, x, v) = (\cM + \hF)(s, X, V).
\eeq
\eseq
We will use equation \eqref{eq:full_solu} to prove the non-negativity of the solution 
in Section \ref{sec:gauss}.

\paragraph{Functional spaces}

We find the solution to \eqref{eq:non_fix_recall} as the fixed point of the map 
\beq\label{eq:LWP_map}
    \TTs: \vec G \in \bigcap _{i = \kkl} ^k B( \bbJ_{\ell,  T_i} ^i, R _i)
    \mapsto \vec F \in \bigcap _{i = \kkl} ^k B( \bbJ_{\ell,  T_i} ^i, R _i),
\eeq
for any $k \ge \kkl$, and some $R _i > 0$, $T _i > 0$ to be chosen, with a universal small $R _\kkl$ and large $\{R _i\} _{i = \kkl + 1} ^k$ depending additionally on the size of the initial data $E _i(F _\iin)$.  We will also choose small lifespan $T$, $T _k$ depending on the size of $\e _0$, as in Theorem \ref{thm:LWP}. Throughout this section, we only use the weight with exponent $\etab$, so we do not indicate dependence on it in the new norms and functional spaces, e.g. $\bbJ_{\ell, T _i}^i$. For $\TTs$ to have a fix point, we need to show
\begin{enumerate}[(i)]
    \item\label{item:unique-solvability} \eqref{eq:fix_system_vec} can be uniquely solved.
    \item $\TTs$ maps $\bigcap _{i = \kkl} ^k B( \bbJ_{\ell,  T_i} ^i, R _i)$ into itself.
    \item $\TTs$ is contractive in $\bbJ_{\ell, T}^{\kkl-1}$. 
\end{enumerate}

The proof of statements (ii) and (iii) will be presented \textit{a priori} in Section \ref{sec: fix-energy-estimate}, based on energy estimates in Section \ref{sec: general-energy-estimate}; and then we use Hahn--Banach to prove \eqref{item:unique-solvability} in Section \ref{sec: solving-lin-eq}. In addition, to show that the Boltzmann equation, corresponding to \eqref{eq:fix_system} with $\ggg =0$, admits non-negative solution, 
we prove that $\TTs$ maps non-negative solution to non-negative solution and establish Gaussian lower bound in Section \ref{sec:gauss}.

\subsection{Non-negativity and Gaussian lower bound}\label{sec:gauss}

In this section, we establish a priori estimate that 
the linearized Boltzmann equation \eqref{eq:full_solu} propagates positivity and Gaussian lower bound.

We have the following non-negativity result for \eqref{eq:full_solu}.
\begin{lemma}\label{lem:non-negative}
There exists a small $\ze_0 > 0$ such that the following holds. Suppose that  $\wh G = \cs^{-3/2} \Galg + \cs^{-3/2} \cM^{1/2} \Gexp$ satisfies $ \| \vec G \|_{ \cEAbl^\kkl} \leq \ze_0,
G_B = \cM + \wh G \geq 0$,  and $F_B \in \bbJ_{\ell, T}^\kkl $ solves the linear equation \eqref{eq:full_solu:SS}.
If the initial data is non-negative $F_B(0) \geq 0$,
then we have $F_B(t) \geq 0$.
\end{lemma}

\begin{proof}

\textbf{Coercivity estimates}
First, we establish a coercivity estimates in $\vc$. Recall $\vc = \f{V-\bu}{\cs}$. 
Consider $\|\vec G \|_{\cEAbl^\kkl} \leq \ups_0$ for some $\ups_0 \in (0, 1]$ to be chosen. Using interpolation \eqref{eq:linf_Y_point} 
with $\eta =\etab$, we get 
\[
\bal
  |\wh G| & \les \cs^{-3/2} \ang \vc^{-  2 \ell}
   \| \cs^{-3/2} ( \Galg + \cM^{1/2} \Gexp ) \|_{L^2_\ell(V)}
  \les \cs^{-3} \ang \vc^{- 2\ell} \ang X^{ -\f{\etab+3}{2}} ( \| \Galg \|_{\cA_{\etab, 2\ell }^7} + 
  \| \Gexp \|_{\cE_{\etab, 2 \ell }^7}  ) \\
  & \les \cs^{-3} \cdot \cs^3 \ang \vc^{- 2\ell} \ups_0 \les \ang \vc^{- 2 \ell } \ups_0 \, , 
  \eal 
\]
where we have used $\ang X^{- \f{\etab+3}{2}} \les \ang X^{-3(r-1)} \les \cs^3$ by \eqref{eq:dec_S}. 

Below,  we fix $X$. Recall $\lla$ from \eqref{def:ell}. Since $\cM = \mu(\vc)$ and $\ell > 6$ by \eqref{def:ell}, integrating $\vc$ and using the above estimates, we get 
\begin{align*}
  & \int (\wh G + \mu(\vc) ) \upd \vc \geq 1 - C_1 \ups_0 , 
  \quad \int  |\wh G | \ang \vc^{ \lla + 6}  \upd \vc 
  + \| \ang \vc^{\lla} \wh G \|_{L^2(\vc)}  %
   \les \ups_0, \\
 & \int   | \wh G + \mu(\vc) |  \ang \vc^2 + 
   | \wh G + \mu(\vc) | \cdot  \log ( 1 + | \wh G + \mu(\vc) | )
  \les  \int \ang \vc^{- 2\ell  + 2} \les 1.
\end{align*}

We first require $\ups_0 < \f{1}{2 C_1}$. Then assumption \eqref{eq:non_coer_ass} 
holds for $G(\vc) = \wh G+ \mu(\vc)$. Now, since $\lla > 9 + \gamma + 2 \nu$ by 
\eqref{def:ell}, applying Lemma \ref{lem:non_coer}
to $F = G_B^{\circ} =  (\wh G )^{\circ} + \mu(\vc) $ and $v = \vc$, 
with $ k = \lla$, we obtain
\begin{align*}
 \int_{\R^3}  Q( \mr{G_B} , \mr{f} )   \mr{ f}  \ang \vc^{2 \lla} \upd \vc
 & \leq - \f{\gamma_0}{2} \| \ang \vc^{\lla} \mr{f} \|_{L^2_{\gamma}}^2
 -  ( \f{c_0}{4} \d_2 - C \| (\wh G)^{\circ} \|_{L^1_{3 + \gamma + \nu} \cap L^2 } )
 \B\| \ang \vc^{\lla}  \mr{f} \B\|_{H^{\nu/2}_{\gamma}}^2  
  + C \| \ang \vc^{\lla} \mr{f} \|_{L^2}^2  \\
 & \qquad +
C \| \ang \vc^{\lla} (\wh G)^{\circ} \|_{L^2} \| \ang \vc^{\lla} \mr{f} \|_{L^2} \| \mr{f} \|_{L^1_{1 + \gamma }} 
 + %
 C
 \| \mr{f} \|_{L^1_{\gamma}} \| \ang \vc^{\lla} (\wh G)^{\circ} \|_{L^2_\gamma} \| \ang \vc^{\lla} \mr{f} \|_{L^2_\gamma}   \, , 
\end{align*}
where the norms integrate over $\vc$.
Since $l \geq 2 \lla, \lla  > 6 + \gamma  + \nu$,  using the above estimates for $\wh G$, 
we obtain 
\begin{align*}
 \int_{\R^3}  Q( \mr{G_B} , \mr{f} )   \mr{ f}  \ang \vc^{2 \lla} \upd \vc
 & \leq    - \f{\gamma_0}{2} \| \ang \vc^{\lla} \mr{f} \|_{L^2_{\gamma}}^2
 -  ( \f{c_0}{4} \d_2 - C \ups_0 )
 \B\| \ang \vc^{\lla}  \mr{f} \B\|_{H^{\nu/2}_{\gamma}}^2  
  + C \| \ang \vc^{\lla} \mr{f} \|_{L^2}^2  \\
 & \qquad + C \| \ang \vc^{\lla} \mr{f} \|_{L^2} \| \mr{f} \|_{L^1_{1 + \gamma }} 
 + 
 C \| \mr{f} \|_{L^1_{\gamma}} \| \ang \vc^{\lla} \mr{f} \|_{L^2_\gamma}  \, .
 \end{align*} 
 By further requiring $\ups_0$ small such that $\f{c_0}{4} \d_2 - C \ups_0 > 0$ 
 and using interpolation, $L^2_{\lla}   \hookrightarrow L^1_{\g + 1}, L^1_{\gamma}$, we prove
 \beq\label{eq:pos_coer}
 \int_{\R^3}  Q( \mr{G_B} , \mr{f} )   \mr{ f}  \ang \vc^{2 \lla} \upd \vc
 \leq  - \f{\gamma_0}{4} \| \ang \vc^{\lla} \mr{f} \|_{L^2_{\gamma}}^2
 + C  \| \ang \vc^{\lla} \mr{f} \|_{L^2}^2. 
 \eeq

\paragraph{\bf Energy estimates}
Denote $a_+ = \max(a, 0), a_-= \min(a,0)$, and $F_+ = \max(F_B,0), F_- = \min(F_B,0)$. 
Take the convex function $\b(s) = \f12 s_-^2 = \f12 s s_-$. By definition, we have 
\[
F_+ \geq 0, \quad F_- \leq 0, \quad  F_B = F_+ + F_-,
\quad   ( \b^{\prime})(F_B ) = F_- . 
\]

Inspired by \cite{AMSY}, we use an energy argument to prove $F_- = 0$. 
Below, we consider $s \in [0, T]$.   Recall $\cT = V \cdot \na_X + \bcx X \cdot \na_X + \bcv V \cdot \na_V$ from \eqref{def: cT}. We test \eqref{eq:full_solu} against 
$\b^{\prime} (F_B) \vp$ with $\vp = \ang \vc^{2 \lla}  \ang X^{- 4}$: %
\[
 \int (\pa_s  + \cT) F_B \cdot  \b^{\prime}(F_B) \vp  =\int  \es^{-1} \cQ( G_B, F_B) 
 \cdot \b^{\prime} (F_B) \vp, 
 \quad G_B = \cM + \wh G, \quad F_B = \cM + \wh F. 
\]

Using integration by parts, we get 
\[
\bal
 I_1 & \teq \B| \int \cT F_B \cdot \b^{\prime}(F_B) \vp \dX \dV  \B|
  = \B| \int \cT \b(F_B) \vp \dX \dV \B|
  = \B| \int \b(F_B) (  \na_X \cdot (V \vp + \bcx X \vp ) + \na_V \cdot ( \bcv V \vp) ) \dX \dV \B| \\
  & \les_{T, \e_0} \int \b(F_B) \cdot \ang V \ang X^{-1} \vp \dX \dV \, \, , \\ 
I_2  & \teq \int \pa_s F_B \cdot \b^{\prime}(F_B) \vp
= \dds \int \b(F_B) \vp - \int \b(F_B) \pa_s \vp 
\geq \dds \int \b(F_B) \vp -  C \int \b(F_B) \vp  \, , 
\eal 
\]
where we have used Lemma \ref{lem:profile} for $\bu,\cs$ 
and \eqref{def: cs} to obtain
\[
 |\na_X \vp | \les \ang X^{-1} \vp,
 \quad | \pa_s \vp | \les | \f{\pa_s \cs}{\cs} | \cdot \vp \les \vp, 
 \quad  
| \na_V \vp | \les \cs^{-1} \ang \vc^{-1} \vp, \quad  \cs \asymp_s 1, \quad  \ang V \asymp \ang \vc  \, .
\]

For the collision term $\cQ$ \eqref{eqn: collision}, using the sign $G_B \geq 0, F_+ \geq 0, F_- \leq 0$, we get 
\[
\bal
 (G_B(w') F_B(v') - G_B(w) F_B(v))  F_-(v) 
 & =  (G_B(w') F_B(v') - G_B(w) F_-(v))  F_-(v) \\
 & \leq   (G_B(w') F_-(v') - G_B(w) F_-(v))  F_-(v) \, .
 \eal
\]
Using the scaling \eqref{eqn:chang-v-Q} and estimates \eqref{eq:pos_coer}, we obtain
\[
\bal
 \int \cQ( G_B, F_B) F_B \vp \dX \dV 
 & = \int \ang X^{-4}  \cs^{\gamma + 6} \la \ang \vc^{2 \lla} \cQ( \mr{G}_B, \mr{F}_B ), \mr{F}_B \ra_{L^2(\vc)}  \dX  \\
 & \leq \int \ang X^{-4}  \cs^{\gamma + 6} \la \ang \vc^{2 \lla} \cQ( \mr{G}_B, \mr{F}_- ), \mr{F}_- \ra_{L^2(\vc)}  \dX  \\
 & \leq  
 \int \ang X^{-4} \cs^{\gamma + 6} \B(
  - \f{\gamma_0}{4} \| \ang \vc^{\lla} \mr{F_-} \|_{L^2_{\gamma}}^2
 + C  \| \ang \vc^{\lla} \mr{F_-} \|_{L^2}^2 \B)  \, .
 \eal   
\] 

For any $s\in [0, T]$, since $\cs, \es \asymp_T 1$, using $\gamma > 1$ and interpolation 
$\ang \vc \leq \ups \ang \vc^{\gamma } + C_\ups$ for any $\ups > 0$, we prove
\[
 \dds \int \b(F_B(s)) \vp \leq  \int ( C_1(T)+ C_2(T) \ang \vc - C(T)  \ang \vc^{\gamma}  ) \cdot  \b(F_B) \vp
 \leq C(T) \int  \b(F_B(s)) \vp .
\]
Since $F_B(0) \geq 0, \b(F_B(s)) = \f12 F_-(s)^2$, we get $\b(F_B(0))=0$. Using Gronwall's inequality, we prove 
$\b(F_B(s)) \equiv 0, s \in [0, T]$, which implies $F_-(s) \equiv 0$ and $F_B(s) \geq 0$. We conclude the proof.
\end{proof}

\subsubsection{Gaussian lower bound}

In this subsection, we establish the Gaussian lower bound for solution to the linearized  Boltzmann equation 
\beq\label{eq:Boltz_recall}
\pa_t f + v \cdot \na_x f = \cQ(g, f). 
\eeq

Following derivation in  \cite[Section 2]{imbert2020gaussian}, 
we can decompose the collision operator as  
\bseq\label{eq:decomp_Q}
\beq
\cQ(g, f)  = \cQ _s( g, f) + \cQ _{ns}( g, f) \, ,
\eeq
with $\cQ_{ns}$ being nonnegative and $\cQ_s$ being an elliptic non-local integral operator of order $\nu$
\beq
\bal
\cQ _{ns} (g, f) (v) & = f(v) (S \ast g)(v), \qquad 
S (u) := C _S \Phi (u) = C _S |u| ^\g, \\
\cQ _s ( g, f) (v) & = \mw{p.v.} \int_{\R^d} K_{g}(v, v') 
(f(v') - f(v)) \dv' \, ,
\eal 
\eeq
where $C_S > 0$ is some constant depending on the kernel $\Phi$ and $b$, and 
\beq 
K_{g}(v, v') \teq \f{ A_{g}(v, v')}{|v' - v|^{d+\nu}},
\quad A_{g}(v, v') =  \int_{v_*' \in v + (v'-v)^{\perp}} g(v_*' ) |v - v_*'|^{\g + \nu+ 1} \td b(\cos \th) \dv_*' \, .
\eeq
\eseq
where $\td b(\cos \th) \asymp 1$ on $\th \in [0, \pi/2)$, $\td b(\cos \th ) = 0$  on $\th > \pi/2$, 
and $\mw{p.v.}$ denotes the Cauchy principle value around $v$. For notation simplicity, here we suppress the $(t, x)$-dependence of $g$ and focus on $v$-dependence.

Our goal is to prove the following barrier estimates.

\begin{lemma}[Propagation of Gaussian lower bound]\label{lem:Gaussian}

Let $\gamma \in (-3,2]$. Assume that $ g$   satisfies
\bseq\label{eq:barrier_ass}
\begin{align}
0  &\leq g(t, x, v) ,  \qquad \qquad  g \in L^{\infty}([0, T] \times \R^6) \, , \label{eq:barrier_ass:a} \\
C_1(T) \one_{ |v \cdot n_{w}| \leq C_2(T), |w| \leq w_T }
\ang v^{\g + \nu + 1} & \leq  A_{g}(v, v + w)  \leq C_3(T) \ang v^{\g+ \nu + 1} \ang{ v \cdot n_w}^{-2}  \, ,  
\quad n_w = \f{w}{|w|} \, ,  \label{eq:barrier_ass:b}  \,  
\end{align}
uniformly in $x, v, t\in [0, T]$ for some $T>0$ and $ C_i(T), w_T > 0$.

Suppose that $f(t,x,v)$ 
is a solution to \eqref{eq:Boltz_recall} satisfying qualitative conditions 
on $[0, T]$:
\beq\label{eq:barrier_ass:c}
\bal 
 \lim_{ |v| \to \infty} \sup_{t \in [0, T], x \in \R^3 } |f(t, x, v) | = 0, 
 \quad f(t, x, v) \geq 0 , \  \forall  \, t \in [0, T], x, v \in \R^3,  \\ 
 \quad f \in C([0, T] \times \R^3 \times \R^3) , \quad 
 f(t) \in C^1(\R^3\times \R^3) \, , \quad \| f \|_{L^{\infty}([0, T] \times \R^6)} \leq C_0(T) \, ,
 \eal 
\eeq
\eseq
with some constant $C_0(T)$. Moreover the initial data satisfies 
\beq\label{eq:barrier_ass:init}
f(0,x, v) \geq c_0  \expo{- c_1 |v|^2} \, ,
\eeq
for some $c_0 \geq 0$  and $c_1 > 0$. 
Then we have the following Gaussian lower bounds 
\[
    f(t,x,v) \ge  c_0  e^{- m_T t}  \expo{- R_T |v|^2} \, ,
\]
where $R_T, m_T > 0$ only depends on $C_i(T), \nu, \g , c_1, w_T$. 
\end{lemma}

\begin{proof}
We define 
\[
\vp(v) =  c_0 \expo{- R_T |v|^2}, \quad R_T \geq c_1  \, . 
\]
Our goal is to compare $f$ with $  \vp$ with some large $R_T$. Below, 
for some $M_T>0$, we first prove 
\[
\cQ_s(g, \vp)(v)  \geq -M_T \vp(v) \, .
\]

\paragraph{Lower bound of $\cQ_s(g, \vp)$ }

  Using the symmetry of $K_g(x, v, v+w)$ in $w$ and the definition \eqref{eq:decomp_Q}, we have 
\[
K_{g}(x, v, v+ w) = K_g(x, v , v - w),
\quad 
  \cQ_s(g, \vp)(v)
=  \f12 \int K_g(x, v, v+ w)   ( \vp(v+w) + \vp(v-w) -  2\vp(v) ) \dw  .
\]

To simplify the notation, below, we neglect the $x$-depenence. Using the definition of $\vp$  we compute the symmetrized difference 
\[
\bal
J(v, w) & \teq  \vp(v)^{-1} \B( \vp(v+w) + \vp(v-w) -  2\vp(v) \B)
=    e^{- R_T (|v+w|^2 - |v|^2) } + e^{- R_T (|v-w|^2 - |v|^2) } - 2  \\
& =   e^{ R_T ( - 2 v \cdot w - |w|^2) } + e^{ R_T (  2 v \cdot w - |w|^2 ) } - 2   \\
 & =   ( e^{-2 R_T v \cdot w} + e^{2 R_T v \cdot w } -2) e^{- R_T |w|^2}   -  2( 1- e^{- R_T |w|^2}  )  
 \teq J_+(v, w) - J_-(v, w). 
\eal 
\]

Since $g \geq 0$ by \eqref{eq:barrier_ass} and definition of $A_g$ in \eqref{eq:decomp_Q}, we have
$A_g(x, v, v') \geq 0$. Next, we estimate the lower bound of the integral for $K_g J_+$ 
and upper bound for $ K_g J_-$, and exploit the crucial property 
that $J_\pm$ scales differently for $R_T \gg 1$. Recall $K_g(x, v, v+w) = \f{A_g}{ |w |^{d + \nu}} $.
Using \eqref{eq:barrier_ass:b}, we get 
\[
I_2 \teq \int \f{A_g(v, v+ w)}{|w|^{d+\nu}} J_-(v, w) \dw 
\les C_3(T) \ang v^{\gamma + \nu + 1} \int \ang{ v \cdot \f{w}{|w|} }^{-2} \f{ 1 - e^{-R_T |w|^2} }{|w|^{d + \nu }} \dw
\]

Without lose of generality, we assume $ v = (|v| , 0, 0)$. 
We parametrize $w \in \R^3$ using spherical coordinates $w = (r \cos \th, r \sin \th \cos \vp, r \sin \th \sin \vp), r \geq 0, \th \in [0, \pi], \vp \in [0, 2\pi]$. 
Integrating $\vp$ and then $\th$, we get %
\[
\bal
I_2 & \les C_3(T) \ang v^{\gamma + \nu + 1} \int_0^{\infty}  \int_0^\pi \ang{ |v| \cos \th }^{-2} 
( 1 - e^{-R_T r^2} ) r^{-3- \nu + 2} \sin \th \upd r \upd \th  \\
& \les   C_3(T) \ang v^{\gamma + \nu + 1} \int_0^{\infty}  \int_{-1}^1 \ang{ |v| z  }^{-2} 
( 1 - e^{-R_T r^2} ) r^{-3- \nu + 2} \upd z \upd r  \\
& 
\les C_3(T) \ang v^{\gamma + \nu } \int_0^{\infty}  
( 1 - e^{-R_T r^2} ) r^{-3- \nu + 2}  \upd r
\eal 
\]
Using a change of variable $ s = R_T^{1/2} r$, we get 
\beq\label{eq:barrier_est_I2}
I_2 \les C_3(T) \ang v^{\gamma + \nu } R_T^{ \nu / 2 } \int_0^{\infty}  
( 1 - e^{- s^2} ) s^{-1- \nu } \ds 
\leq C_{I_2} C_3(T) \ang v^{\gamma + \nu } R_T^{ \nu / 2 } \, . 
\eeq

For the positive part, using \eqref{eq:barrier_ass:b} 
and the spherical coordinates for $w$, 
$ v \cdot w = |v| r \cos \th$, we bound 
\[
\bal
I_1 & \teq \int \f{A_g(v, v + w)}{|w|^{d+\nu}} J_+(v, w) \dw  \\
& \gtr C_1(T) \ang v^{\gamma + \nu + 1} \int_{ |v \cdot n_{w} | \leq C_2(T), |w| \leq w_T } 
( e^{-2 R_T v \cdot w} + e^{2 R_T v \cdot w } -2) e^{- R_T |w|^2} 
|w|^{- d -\nu} \dw \\
& \gtr  C_1(T) \ang v^{\gamma + \nu + 1} \int_{ 0}^{w_T} \int_0^{\pi}
\one_{|v \cos \th| \leq C_2(T) }
( e^{- 2 R_T |v| r \cos \th } + e^{2 R_T |v| r \cos \th }  - 2) e^{- R_T r^2} r^{-3 - \nu + 2} 
\sin \th \upd r  \upd \th . 
\eal
\]
For $|v|\leq 1$, we bound  $I_1 \geq 0$. 
For $|v| \geq 1$, using $e^x + e^{-x} -2 \gtr x^2$ for any $|x|$, integrating $\cos \th$, 
and  changing $ s = R_T^{1/2} r$, 
and requiring $R_T$ large enough such that $R_T^{1/2} w_T \geq 1$, we get 
\beq\label{eq:barrier_est_I1}
\bal
I_1  &\gtr C_1(T) \ang v^{\gamma + \nu + 1} \B| \int_0^{ w_T} \int_0^{\pi/2} 
\one_{|v \cos \th| \leq C_2(T)} R_T^2 |v|^2 r^2 \cos^2 \th \cdot e^{- R_T r^2} r^{-3 - \nu + 2} 
\upd r \upd \cos \th \B| \\
& \gtr C_1(T) \ang v^{\gamma + \nu + 1} |v|^2 ( C_2(T) |v|^{-1})^3
R_T^2 \int_0^{w_T}
e^{- R_T r^2} r^{1 - \nu } 
\upd r    \\
& \gtr C_1(T) \ang v^{\gamma + \nu + 1} |v|^{-1} C_2^3(T) 
R_T^2 
\cdot R_T^{-1/2 \cdot (2-\nu) }
\int_0^{ R_T^{1/2} w_T}
e^{- s^2} s^{1 - \nu } 
\ds \\
& \geq C_{I_1} C_1(T) \ang v^{\gamma + \nu }  C_2^3(T) 
\cdot R_T^{ 1 + \nu /2 } .
\eal
\eeq

Compared to $I_2$ in \eqref{eq:barrier_est_I2}, we have an extra factor $R_T$. 
Now, we choose $R_T$ large enough such that
\beq\label{def:R_T}
 C_{I_1} C_1(T) C_2^3(T)  R_T 
  \geq  C_{I_2} C_3(T)   + 1, \quad R_T \geq c_1, \quad R_T^{1/2} w_T \geq 1 \, .
\eeq
Since $I_1 \geq 0$ for $|v|\leq 1$, combining the estimate of $I_1, I_2$ in \eqref{eq:barrier_est_I1}, \eqref{eq:barrier_est_I2}. 
 we prove 
\beq\label{eq:barrier_Qs_low}
\bal
\cQ_s(g, \vp)(v) & = \f12 \vp(v) \int \f{A_g(v, v+ w) (J_+ - J_-)}{|w|^{d + \nu}}  \dw 
 = \f12 (I_1 - I_2)  \cdot \vp(v)  \\
 & \geq \f12 \vp(v)
\B(  C_{I_1} C_1(T) C_2^3(T) R_T   \one_{|v|\geq 1} - C_{I_2} C_3(T) \B)   \ang v^{\gamma + \nu }   \cdot R_T^{ \nu/2}  
  \geq - M_T \vp \, ,
\eal
\eeq
for some constant $M_T$ depending on $C_i(T)$.

\paragraph{Barrier argument}

We use a weighted Barrier argument. First, we recall
\beq\label{eq:barrier}
 m(t) =  e^{ -( M_T + 2) t},  \quad 
\vp(v) \teq  c_0  \expo {-R_T |v|^2}  . 
\eeq

To confine the touching point, we choose two parameters $\d_1, \d_2> 0 $, which will be sent to $0$. 
For each $\d_1>0$, we choose a large $R_v$ such that 
\bseq\label{eq:barrier_qual}
\beq
  \vp(R_v) + \sup_{t\in[0,T], x \in \R^3, |v| \geq R_v} |f(t, x, v)| \leq \f{1}{2} \d_1.
\eeq

Next, we choose $\d_2 < \d_1$ small depending on $\d_1$ such that 
\beq
 \d_2 | v \cdot \na_x \ang x^{\d_2}| 
 \leq C \d_2^2 |v| \ang x^{\d_2-1}  \leq C \d_2^2 R_v \leq  
  \min_{t\in[0,T], |v| \leq R_v } m(t) \vp(t, v) = m(T)  \vp(R_v),
  \quad \forall  \, |v| \leq R_v. 
\eeq
\eseq

For $\gamma \geq 0$, we define the $\d$-modified barrier function 
\beq\label{def:barrier_vp1}
  \vp_1(t, x, v) \teq m(t) \vp(v) - ( \d_1 + \d_2 \ang x^{\d_2} ) \, .
\eeq

Using \eqref{eq:Boltz_recall} and the definition of 
$\vp, \vp_1$ \eqref{eq:barrier}, \eqref{def:barrier_vp1}, 
and $\f{\upd}{\upd t} m(t) \vp = -(M_T+2) m(t) \vp$,  we get 
\beq\label{eq:barrier_eqn}
\bal 
  \pa_t ( f -  \vp_1 ) & + v \cdot \na_x ( f - \vp_1 ) 
   =    \cQ_{ns}(g, f) + \cQ_s(g, f)  
  - v \cdot \na \d_2 \ang x^{\d_2} +(M_T+2)  m(t) \vp \\
  & =   \cQ_{ns}(g, f) +   \cQ_s(g, f- m(t) \vp ) 
  +  m(t) \cQ_s( g, \vp)  - v \cdot \na \d_2 \ang x^{\d_2} 
   + (M_T+2)  m(t) \vp  \, .
  \eal 
\eeq

Our goal is to prove the following using a barrier argument 
\beq\label{eq:barrier_ineq}
 f - \vp_1 > 0, \quad \forall \, (t, x, v) \in [0, T] \times \R^3 \times \R^3.
\eeq

Since $m(t) \in [0, 1]$, by the above choice of $R_v$, if $|v| \geq R_v$, we get 
$f - \vp_1 \geq \d_1 - \f{1}{2} \d_1 > 0$. Also, since $\d_2>0$, 
by \eqref{eq:barrier_ass}, there exists $R_x = R_x(\d_2)>R_v$, such that if $|x|\geq R_x$, we get  
\[
 f - \vp_1 \geq -  C_0(T)  + \d_1 + \d_2 \ang x^{\d_2} - c_0  > \d_1 /2 > 0.
\]

Thus, we only need to consider $f - \vp_1$ on $D_T \teq [0, T] \times B_{R_v} \times B_{R_x}$. 
By \eqref{eq:barrier_ass} , $R_T \geq c_1$, and \eqref{eq:barrier}, 
we have $f - \vp_1 \geq \vp(v) - \vp(v) + \delta_1> 0$ at $t=0$ by \eqref{eq:barrier_ass}.  
If the inequality  \eqref{eq:barrier_ineq} does not hold for all $(t, x, v) \in D_T$, from the above estimates on the boundary of $B_{R_v}$ and $B_{R_x}$, there would be a first crossing point $(t_0, x_0, v_0) $ with $t_0 \in (0, T]$ 
and $ x_0$ in the interior of $B_{R_x}$ and $v_0$ in the interior of $B_{R_v}$:
\beq\label{eq:barrier_cross}
 (f-\vp_1)(t_0, x_0, v_0) = 0, \quad  (f-\vp_1)(t, x, v) > 0, \quad t \in [0, t_0).
\eeq

Since $g \geq 0, f \geq 0$ by 
\eqref{eq:barrier_ass:a}, \eqref{eq:barrier_ass:c},  $f- \vp_1$ achieves minimum at $(x_0, v_0)$, and $\vp_1 - m(t) \vp$ 
 is independent of $v$ by \eqref{def:barrier_vp1}, using \eqref{eq:decomp_Q} 
\[
\cQ_{ns}(g, f) \geq 0, \quad 
\cQ_s(g, f-  m(t) \vp )  = \cQ_s(g, f-  \vp_1 ) \geq 0, 
\quad v \cdot \na_x ( f - \vp_1 ) = 0 .
\]

Using \eqref{eq:barrier_Qs_low}  and the smallness \eqref{eq:barrier_qual}, at $(t_0, v_0) \in [0, T] \times B_{R_v}$, we obtain 
\[
\bal
 m(t) \cQ_s( g,   \vp)(v) - \d_2 v \cdot \na \ang x^{\d_2}
 +(M_T+2)  m(t) \vp 
 & \geq 2 m(t) \vp(v) -  m(T) \vp(R_v) \geq  m(T)\vp(R_v) > 0.
 \eal 
\]

Thus, combining the above estimates, we prove 
\[
 \pa_t( f - \vp_1 )|_{ (t_0, x_0, v_0)} \geq m(T) \vp(R_v) > 0,
\]
contradicting \eqref{eq:barrier_cross}. Thus, we prove \eqref{eq:barrier_ineq}
\[
 f(t,x,v) >  \vp_1 = m(t) \vp(v) -  (\d_1 +\d_2 \ang x^{\d_2}), \quad \forall (t, x, v) \in [0, T] \in \R^3 \times \R^3.
\]

Since  $\d_1,  \d_2(\d_1) > 0$ are arbitrary, $m(t) = \exp( - (M_T + 2) t)$ only depends on $t$, and $T$ is finite, taking $\d_1 , \d_2(\d_1) \to 0$ proves 
$f(t, x, v) - m(t)  \vp(v) \geq 0$. We conclude the proof.
\end{proof}

Next, we give a sufficient condition for which 
\eqref{eq:barrier_ass:a}-\eqref{eq:barrier_ass:b} holds.

\begin{lemma}\label{lem:barrier_cond_verify}

Let $G(s, X, V)=  g(t, x, v)$ be the self-similar variable of $g$ defined via 
\eqref{eqn: self-similar}.  There exists  a small absolute constant  $\ze_B > 0$, such that if 
\beq\label{eq:barrier_cond_verify}
 |G(s, X, V) - \mu(\vc)| \leq \ze_B \ang \vc^{-10}, 
 \quad g \geq 0, \quad \forall s \in [0, T_* ], \, X, V \in \R^3,  
\eeq
for some $T_* > 0$, where $\vc = \f{V - \bu}{\cs}$ as in \eqref{def: vc}. 
Then conditions  \eqref{eq:barrier_ass:a}, \eqref{eq:barrier_ass:b} 
hold on $[0, T_*]$. 

In particular, there exists $\ze_{B, 2} \les \ze_B$, such that if $G = \cM + \cs^{-3/2} \Galg +  \cMM^{1/2} \Gexp$ 
and $(\Galg, \Gexp) \in  \bbJ_{\ell, T_*}^\kkl$ 
with $ \| (\Galg, \Gexp) \|_{L^{\infty}(0, T_*; \cEbl^\kkl)} < \ze_{B, 2}$, 
then conditions \eqref{eq:barrier_ass:a}, \eqref{eq:barrier_ass:b} hold on $[0, T_*]$.
\end{lemma}

\begin{proof}

Clearly, we have $g \geq 0$. 
We need to prove the pointwise bound in \eqref{eq:barrier_ass:b}.  The following estimates apply uniformly to $t, x, s, X$, and thus we drop the $t, x,s ,X$-dependence. 
Denote 
\bseq\label{eq:barrier_scale}
\beq
\bal
(V, V') & = \f{(v, v')}{(1-t)^{\bcv}}, \quad
\vc = \f{V-\bu}{\cs}, \quad   \vc' = \f{ V' - \bu}{\cs}, 
\quad  \vc_*' =  \f{ \vc_*' - \bu}{\cs},  \\
 \mr{G}(\vc) & = G( V), 
\quad Z= \vc_*' - \vc, 
\quad  W= \vc - \vc' = \f{v-v'}{ \cs (1-t)^{\bcv}} , \quad n_W = \f{W}{|W|} = \f{v-v'}{|v-v'|} \,  . 
\eal
\eeq

Firstly, using the translation and scaling symmetry of $A_g(v, v')$ in $v$, we get 
\begin{align}
A_g(v, v') & = (1 -t)^{(\gamma + \nu + 3) \bcv} A_G(V, V') =  ( (1 -t) \cs)^{(\gamma + \nu + 3) \bcv} 
A_{\mr{G}}( \vc , \vc') \\
& = ( (1 -t) \cs)^{(\gamma + \nu + 3) \bcv}  
A_{\mr{G}}( \vc , \vc + W)  \, , \nn \\ 
A_{\mr{G}}( \vc , \vc + W) & =  \int_{ \vc_*' \in \vc + W^{\perp} }
\mr{G}( \vc_*') | \vc_*' - \vc|^{\gamma + \nu + 1}  \td b( \cos \th ) \upd vc_*' 
= \int_{ Z \in  W^{\perp} }
\mr{G}( Z + \vc) | Z|^{\gamma + \nu + 1}  \td b( \cos \th ) \upd Z  \, , \nn
\end{align}
\eseq
where $\td b(\cos \th) \gtr 1$ is smooth on $\th \in [0, \pi/2]$ and $\td b(\cos \th ) = 0$  on $\th > \pi/2$. 
See \eqref{eq:decomp_Q}.

Let $\ee_1, \ee_2, n_W$ be orthonormal basis in $\R^3$. We parametrize 
\[
Z =y_1 \ee_1 + y_2 \ee_2, \quad \vc = v_1 \ee_1 + v_2 \ee_2 + v_3 n_W, \quad v_3 = \vc \cdot n_W,
\quad v_h = (v_1, v_2) .
\]

 By definition of \eqref{eq:decomp_Q}, since $\td b(\cos \th) \les 1$ in the domain of integral,  
using the pointwise bound  \eqref{eq:barrier_cond_verify}  and $\mu(\vc) \les \ang \vc^{-10}$, 
and $\gamma + \nu + 1 \in[0, 5]$ for $\gamma \leq 2, \nu \leq 2$, we get
\[
\bal
A_{\mr{G}}(\vc, \vc+ W) & \les 
 \int_{ Z \in  W^{\perp} }
\ang {Z+\vc}^{-10} | Z|^{\gamma + \nu + 1}  \upd Z
\les \ang {v_3}^{-2} \int_{\R^2} \ang { \yy + v_h }^{-8} |\yy|^{\gamma + \nu + 1} \upd \yy 
\les  \ang {v_3}^{-2} \ang \vc^{\gamma + \nu + 1} 
 .
\eal 
\]

By \eqref{eq:dec_S}, we have $|\bu| \les \cs$ uniformly in $X, s \geq 0$.  Denote 
\[
  m = \| \f{\bu }{\cs} \|_{L^{\infty}( \R_+ \times \R^3)}, \quad R_m = 2 m + 2.
\]

For $\d_B$ to be chosen, in the region $|v_3| \leq R_m$, we estimate the lower bound for $\mr{G}$. Using \eqref{eq:barrier_cond_verify}, we get
\[
\bal
 \mr{G}( y_1, y_2, v_3) & \geq C_1 \exp( - C_2 (| \yy|^2 +v_3^2) ) 
 - \f{ C_3 \d_B  }{ \ang{ \yy ,v_3 }^{10} } 
  \geq C_1 \exp( - C_2 | \yy|^2 ) 
 -  \f{C_3 \d_B }{  \ang{ \yy }^{10} } \,  ,
 \eal 
\]
for some absolute constants $C_i$ that can change from line to line.
We restrict to bounded $v_3$ since  the above lower bound is negative 
 for large $v_3$. 
 We further restrict to $|W| \leq 1$.  
 For $|v_3| \leq R_m$ and $|W| \leq 1$, since $G\geq 0$ and $\td b(\cos \th) 
\gtr \one_{ \cos \th  \geq 0} 
\geq \one_{ |Z| \geq |W|}
\geq \one_{|Z| \geq 1}$, 
  plugging the above lower bound into 
$A_{\mr{G}}$,  we get 
\[
\bal 
A_{\mr{G}} & \geq C \int_{Z \in W^{\perp}, |Z| > 1 } \mr{G}(Z+\vc)|Z|^{\gamma + \nu + 1} \upd Z
= C \int_{ \yy  \in \R^2, |\yy - v_h| > 1} \mr{G}( \yy, v_3)| \yy - v_h|^{\gamma + \nu + 1} \upd \yy \\
& \geq  \int_{ |\yy - v_h| > 1} \B( C_1 \exp( - C_2 | \yy|^2 ) 
 - C_3 \d_B  \f{1}{ ( | \yy |^2 + 1)^5 } \B) |\yy - v_h|^{\gamma + \nu + 1} \upd \yy 
 = I_+ - I_-.
 \eal 
\]

There exists $|x_0| < 3$ such that 
$|x_0 - v_h| > 2$. We get $B(x_0, 1) \subset \{ \yy : |\yy -v_h| > 1 \}$ and 
\[
I_+ \gtr \int_{B(x_0, 1)} |\yy - v_h|^{\gamma + \nu + 1 } \upd \yy \gtr \ang {v_h}^{\gamma + \nu + 1}. 
\]
For $I_-$, clearly, we have $ |I_-| \les \d_B \ang {v_h}^{\gamma + \nu + 1}$.  Combining $I_+, I_-$:
\[
A_{\mr{G}} \geq ( C_4 - C_5 \d_B ) \ang {v_h}^{\gamma + \nu + 1} \, .
\]

Take  $\d_B = \f{C_4}{2 C_5}$, which is independent of $T_*$.  Using $\ang {v_h} \asymp \ang \vc$ 
for $|v_3| \leq R_m$, and $A_{\mr{G}} \geq 0$, we prove 
\[
A_{\mr{G}}  \geq \one_{|v_3|\leq R_m, |W|\leq 1 }  \frac{C_4}{2} \ang {v_h}^{\gamma + \nu + 1} \gtr \one_{|v_3|\leq R_m, |W| \leq 1 }  \ang \vc^{\gamma + \nu + 1} 
= \one_{ |\vc \cdot n_W | \leq R_m , |W| \leq 1  }   \ang \vc^{\gamma + \nu + 1} 
\, .
\]

Using triangle inequality, 
$\cs \asymp_{T_*} 1$, and $ |\f{\bu}{\cs} | \leq m \leq \f12 R_m$, we get 
\[
 \one_{ |\vc \cdot n_W | \leq R_m } \geq  \one_{ |V\cdot n_W| \leq \f12 \min(\cs) R_m }
  ,
 \quad  \ang {v_3 } = \ang{ \vc \cdot n_W} \asymp  \ang{ \cs^{-1} V  \cdot n_W}
 \asymp_{T_*} \ang{V \cdot n_W } . 
 \]

Since for $s \in [0, T_*)$, we have $\cs \asymp_{T_*} 1, \ang \vc \asymp_{T_*} \ang v$,
 $ |W| \asymp_{T_*} |v-v'|$,  and $v = (1-t)^{ \bcv} V$, using the relation \eqref{eq:barrier_scale}, we prove 
\[
\bal 
 A_{g(t)}(v, v')  & \asymp_{T_*} A_{\mr{G}}(\vc, \vc + W), \\  
 A_{g(t)}(v, v')  & \gtr_{T_*} \one_{ | v \cdot n_W| \leq R_m C_2(T_*),
 |v-v'| \leq w_{T_*} }  \ang v^{\gamma + \nu + 1},
 \quad A_{g(t)}(v, v') 
 \les_{T_*} \la v \cdot n_W \ra^{-2}  \ang v^{\gamma + \nu + 1}.
 \eal 
\]
for some constant $C_2(T_*), w_{T_*} > 0$ depending on $T_*$. Since $n_W  = \f{ v-v'}{|v-v'|}$ by \eqref{eq:barrier_scale}, we verify condition 
\eqref{eq:barrier_ass:b} for $g$.

If $G = \cM + \cs^{-3/2} \Galg +  \cMM^{1/2} \Gexp$, using estimate  
\eqref{eq:linf_Y_point:b} and $\kkl \geq 20, \ell \geq 10 $ by \eqref{def:kk}, 
\eqref{def:ell}, we get
\[
\bal 
| \cs^{-3/2} \Galg +  \cMM^{1/2} \Gexp |
& \les \cs^{-3/2} \ang X^{- \f{\etab+3}{2} } 
\ang \vc^{-3 \ell} ( 
  \| \Galg \|_{\cY_{\etab, 3 \ell}^4}
+ \| \Gexp \|_{\cY_{\etab, 3 \ell}^4} )  \\ 
& \les \vc^{-10} \| (\Gexp, \Galg) \|_{\cEAbl^\kkl} .
\eal 
\]

By choosing small $ 0 < \ze_{B,2}  \ll \ze_B$, $\| (\Gexp, \Galg)(s) \|_{\cEAbl^\kkl} < \ze_{B, 2}$ 
for $s \in [0, T_*]$ implies 
\eqref{eq:barrier_cond_verify}. 
\end{proof}

\subsection{A priori energy estimates}
\label{sec: general-energy-estimate}

In this subsection, we prove a priori energy estimates for the solution of \eqref{eq:fix_system_vec}. The starting point is the following weighted $H^k$ energy estimates for $\vec F = (\Fexp, \Falg)$. 
In the rest of this section, we fix $\ell$ and suppress the dependence of some implicit constants $C$ on $\ell$.

\begin{lemma}\label{lem:LWP_EE_Hk}
Recall $\kko = 20$ and $\kkl$ from \eqref{def:kk}.
Assume $\kko \leq k \leq \kk$ for $\ggg = 1$ and $k \geq \kko$ for $\ggg = 0$. Given $\vec G = (\Gexp, \Galg) \in \bbJ _{\ell, T} ^k$, we define the operator $\Lea$ as in \eqref{eq:fix_system_vec}. Then for any $\vec F \in \bbJ_{\ell, T}^k$ and $\qqq \in \{0,1\}$, we have
\begin{align}
\nn
& \f12 \dds E _k (\vec F) + \f{13}{18 \es} \cD_k (\vec F) %
- \cR_{k, \qqq}(\vec F) - \qqq \cdot \left( 
    \es + \f{C_k}{\es} E_k(\vec G) + \f1{6\es} \cD _k (\vec F) + \f1{6\es} \cD _k (\vec G)
\right) 
\\
& \qquad \leq \f{C_{\eqref{eq:LWP_EE_Hk2}}}{\es} \B( 
    E _\kko (\vec G) \cD _k (\vec F) + 
    E _\kko (\vec F) \cD _k (\vec G) %
\B) 
\label{eq:LWP_EE_Hk2} 
\\ & \qquad \qquad \nn
+ \f{C _k}{\es} \left(
    E _{k-1} (\vec G) \cD _{k-1} (\vec F) + 
    E _{k-1} (\vec F) \cD _{k-1} (\vec G) 
\right) + \f{C_k}{\es} E_k(\vec F) . 
\end{align}
for some absolute constant $C_{\eqref{eq:LWP_EE_Hk2}}$ independent of $k$, and $k$-dependent constant $C _k$, where $\cR_{k, \qqq}$ is defined as 
\beq\label{eq:LWP_inner:cR}
 \cR_{ k, \qqq}(\vec F) \teq
\la (\pa_s -\Lea) \vec F -\qqq \cdot \vec f, \vec F\ra_{\cEAbl^k}. 
\eeq
In particular, if $\vec F$ satisfies 
\begin{align}
    \label{eqn: Lea-(in)homogeneous}
    \pa _s \vec F = \Lea \vec F + \qqq  \cdot \vec f,    
\end{align}
with $\qqq = 1$ being \eqref{eq:fix_system_vec} and $\qqq = 0$ for the homogeneous equation, then 
\begin{align}
\f12 \dds E_k (\vec F) + \f5{9 \es} \cD_k(\vec F) \le \mathrm{RHS} _{\eqref{eq:LWP_EE_Hk2}} + \qqq \left( 
    \es + \f{C_k}{\es} E_k(\vec G) + \f1{6\es} \cD _k (\vec G)
\right).
\label{eq:LWP_EE_Hk3}
\end{align}

\end{lemma}
 
We track the absolute constants of the top-order terms $\cD_k(\vec F), \cD_k(\vec G), E_k (\vec G)$, 
and will absorb them using the dissipation term $\cD_k$ on LHS 
from the coercivity estimates. We will use $\f16 < \f59$ in \eqref{eq:LWP_EE_Hk3} 
to prove the contraction estimates. 

\begin{proof}

Let us start with the case $\qqq = 0$, which corresponds to the $\cEAbl^k$-estimates on $\pa _s - \Lea$ based on the splitting \eqref{eq:fix_system_vec}. In the following estimates, constants associated with the energy $E_k$ can depend on $k$ and $\es$.

\paragraph{Leading operator $\Lea[,1]$}

Starting with the diagonal operator $\Lea[,1]$, we have 
\begin{align*}
    \ang*{(\pa _s - \Lea[,1]) \vec F, \vec F} _{\cEAbl ^k} &= -\ang*{\f1\es \cLM \Fexp, \Fexp} _{\cEbl ^k} + \ang*{\left(\pa _s + \cT - \f32 \bcv\right) \Fexp, \Fexp} _{\cEbl ^k} \\
    & \qquad - \ang*{\f1\es \cB _1 \Falg, \Falg} _{\cAbl ^k} + \ang*{\left(\pa _s + \cT - \f32 \bcv\right) \Falg, \Falg} _{\cAbl ^k}.
\end{align*}

\subparagraph{Transport terms}

For the transport terms $\pa_s + \cT- \f32 \bar c_v$, using Lemma \ref{cor: scaling-field-coersive} and Lemma \ref{lem:Z-tau} with $\eta = \etab$, and bounding the absolute constant by $C_k$, for any $\ups>0$, we obtain 
\begin{align*}
    \f12 \dds
    \norm{ \Fexp }^2_{\cEbl^k} 
    - C_{k, \ell,  \ups}  \| \Fexp \|^2_{\cEbl^k}  - \ups \frac{ \es^{\sLam}}{ \es}\|\Fexp\|^2_{\cELbl^k} 
    & \leq \ang*{\left(\pa _s + \cT - \f32 \bcv\right) \Fexp, \Fexp} _{\cEbl ^k}, \\
    \frac 12 \dds \norm{\Falg}^2_{\cAbl^k}
    - C_{k, \ell,  \ups} 
    \norm{\Falg}^2_{\cAbl^k} 
    - \ups \; \frac{ \es^{  \sLam }}{\es}
    \norm{\Falg}^2_{\cALbl^k}
    & \leq \ang*{\left(\pa _s + \cT - \f32 \bcv\right) \Falg, \Falg} _{\cAbl ^k}.
\end{align*}
Respectively choose $\ups \le \f{\bCg}{144}$ and $\ups \le \f{\clam}{36}$ sufficiently small, we have 
\begin{align*}
    \f12 \dds
    \norm{\Fexp}^2_{\cEbl^k} 
    - C_{k, \ell}  \| \Fexp \|^2_{\cEbl^k} - \f{\bCg}{144 \es}\|\Fexp\|^2_{\cELbl^k} 
    & \leq \ang*{\left(\pa _s + \cT - \f32 \bcv\right) \Fexp, \Fexp} _{\cEbl ^k}, \\
    \frac 12 \dds \norm{\Falg}^2_{\cAbl^k}
    - C_{k, \ell} 
    \norm{\Falg}^2_{\cAbl^k} 
    - \f{\clam}{36 \es}
    \norm{\Falg}^2_{\cALbl^k}
    & \leq \ang*{\left(\pa _s + \cT - \f32 \bcv\right) \Falg, \Falg} _{\cAbl ^k}.
\end{align*}

\subparagraph{Linear dissipative terms}

By \eqref{def: cEel}, the top-order $\cEbl^k$-norm does not involve the $\ell$-weight. 
Using Lemma \ref{lem:L_m_Dalphabeta} and Lemma \ref{lem:proj_bound},
we get 
\bseq\label{eq:LWP_diss}
\begin{align*}
    \la \cLM \Fexp, \Fexp \ra_{\cEbl^k}
    &\leq - \f{\bCg}{8} \| \Fexp \|_{\cELbl^k}^2 
    + \bCg \| \cPM \Fexp \|_{\cELbl^k}^2
    \\
    &\leq - \f{\bCg}{8} \| \Fexp \|_{\cELbl ^k}^2  + C_{k,\ell} \| \Fexp \|_{\cEbl^k}^2.
\end{align*}
Using Lemma \ref{lem:B_Oper_Dab}, we bound 
\begin{align*}
    \la \cB_1 \Falg, \Falg \ra_{\cAbl^k} \leq - \f12 \clam \| \Falg\|_{\cALbl^k}^2 
    -  \f12 \la (-\cB_1) \Falg, \Falg \ra_{\cAbl^k} .
\end{align*}
\eseq
Now we combine the above estimates.
Using the definition of $\cE _k$ and $\cD _k$ in \eqref{eq:fix_norm}, we conclude
\begin{align}
    \label{eqn: Lea1}
    \f12 \dds E _k (\vec F) - C _{k, \ell} E _k (\vec F) 
    + \f{17}{18} \f1\es \cD _k (\vec F)  \le \ang*{(\pa _s - \Lea[,1]) \vec F, \vec F} _{\cEAbl ^k}.
\end{align}

\paragraph{Lower order operator $\Lea[,2]$}

Expanding the definition of $\Lea[,2]$ gives 
\begin{align*}
    \ang*{\Lea[,2] \vec F, \vec F} _{\cEbl ^k} &= - \ang*{\dcm \cPM \Fexp, \Fexp} _{\cEbl ^k}
    - \ggg \ang*{\cFM \circ \cK_\kk \circ \cFE (\Fexp), \Fexp} _{\cEbl ^k} 
    \\
    & \qquad + \f1\es \ang*{\cM ^{-1/2} \cK _1 \Falg, \Fexp} _{\cEbl ^k} 
    -\ang*{\cM ^{1/2} \dcm \cPm \Fexp, \Falg} _{\cAbl ^k} \\
    & \qquad - \ang*{\dc \Falg, \Falg} _{\cAbl ^k}  - \f{1}{\es} \ang*{ \cQ( \Falg + \cM^{1/2} \Fexp, \cM) , \Falg}_{\cAbl ^k} \, .     
\end{align*}

\setlength{\leftmargini}{1em}
\begin{itemize}
    \item For $\dcm \tFM$ in \eqref{eq:fix_system:exp}, since $\tFM = \cPM \Fexp$, using \eqref{eqn: Dab-dcm-bound} and Lemma \ref{lem:proj_bound}, we bound 
    \begin{align*}
        \| \dcm \tFM \| _{\cEbl^k}
        \les_k \left(
            \iint \ang \vc^3 |D^{\leq k} \tFM|^2 \ang X^\etab \ang \vc^{\ell} \dX \dV 
        \right) ^{1/2}
        \les_{k, \ell } \| \Fexp \|_{\cEbl^k}.%
    \end{align*}

    \item When $\ggg=1$ and $k \leq 2\kk+4$, using Lemma \ref{lem:macro_UPB} for $\cFM$, 
    \eqref{eq:macro_Y} in Lemma \ref{lem:macro_UPB}, 
     we bound
    \[
    \|\cFM \circ \cK_\kk \circ \cFE (\Fexp) \|_{\cEbl^k}
    \les \|\cFM \circ \cK_\kk \circ \cFE (\Fexp) \|_{\cEb^k}
    \les \|\cK_\kk \circ \cFE (\Fexp) \|_{\cXb^k}.
    \]
    Using boundedness of  $\cK_\kk: \cXu^0 \to \cXu^{2 \kk+6}$ and $\supp(\cK_\kk f) \subset B(0, 4 R_{\etau})$ in Proposition \ref{prop:compact} Item (a), and Lemma \ref{lem:macro_UPB} for $\WW = (\UU, P, B) = \cFE \Fexp$, we get 
    \begin{align*}
        \| \cFM \circ \cK_\kk \circ \cFE (\Fexp) \|_{\cEbl^k}
        \les_{k,\ell} \|   \cK_\kk \circ \cFE (\Fexp) \|_{\cXu^k}
        \les_{k,\ell} \| \cFE (\Fexp) \|_{\cXu^k}
        \les_{k,\ell} \| \Fexp \|_{\cEu^k} \les_{k,\ell} \| \Fexp \|_{\cEb^k}.
    \end{align*}

    \item 
    Using \eqref{bound:Dk-K-1}, we get 
    \begin{align*}
        \| \cM ^{-1/2} \cK _1 \Falg \| _{\cEbl ^k} \les_{k, \ell} \| \Falg \| _{\cAb ^k} \les_{k, \ell} \| \Falg \| _{\cAbl ^k}.
    \end{align*}
    
    \item For $\cM^{1/2} \dcm \tFm$, using \eqref{eq:DabM}, \eqref{eqn: Dab-dcm-bound}, 
    the norm \eqref{def: cEel}, and Lemma \ref{lem:proj_bound}, we bound 
    \begin{align*}
        \| \cM^{1/2} \dcm \tFm \|_{\cAbl^k}
        \les_\ell \B( \int \ang X^{\etab} \ang \vc^{(k+1)\ell + 3 } \mu(\vc) |D^{\leq k} \tFm|^2 \dX \dV\B)^{1/2}
        \les_{k, \ell} \| \tFm \|_{\cEb^k} \les \| \Fexp \|_{\cEbl^k}.%
    \end{align*}

    \item For $\dc$ term, using Lemma \ref{lem:Z-tau} and choose $\ze$ small, we get 
    \begin{align*}
        \abs*{\ang*{\dc \Falg, \Falg} _{\cAbl ^k}} \le C_{k, \ell, \ups} \es^{  \sLam } \| \Falg \|_{\cAbl^k}^2  +  \ups  \es^{  \sLam - 1 } \| \Falg \|_{\cALbl^k}^2 
        \le C_{k, \ell} \| \Falg \|_{\cAbl^k}^2  +  \f\clam{12 \es} \| \Falg \|_{\cALbl^k}^2.
    \end{align*}

    \item For $\cQ$-term, using Lemma \ref{lem:sharp_Bbound}, 
    and then Lemma \ref{lem:B_Oper_Dab} and Cauchy--Schwarz inequality, we bound 
    \begin{align*}
   \B|   \f{1}{\es} \ang*{ \cQ( \Falg + \cM^{1/2} \Fexp, \cM) , \Falg}_{\cAbl ^k} 
    \B| %
    &  %
     \leq \f{1}{14 \es} \la (-\cB_1) \Falg, \Falg \ra_{\cAbl^k}
    + \f{C_k}{\es} \| \Fexp \|_{\cEbl^k}   \| \Falg \|_{\cALbl^k}  
    +  \f{C_k}{\es}\|  \Falg \|_{\cAbl^k}^2
    \,  \\ 
    & %
    \leq \f{1}{ 12\es} \la (-\cB_1) \Falg, \Falg \ra_{\cAbl^k}
    + \f{C_k}{\es} \| (\Fexp, \Falg) \|_{\cEAbl^k}^2 .
    \end{align*}

\end{itemize}

Combined we conclude that 
\begin{align}
    \nn 
    \abs*{\ang*{\Lea[,2] \vec F, \vec F}} _{\cEAbl ^k} &\le C _k \| \Fexp \|_{\cEbl^k} ^2 + C _k \| \Fexp \|_{\cEbl^k} ^2 + \f{C _k}\es \| \Fexp \|_{\cEbl^k} \| \Falg \|_{\cAbl^k} 
    + \| \Fexp \|_{\cEbl^k} \| \Falg \|_{\cAbl^k}  \nn \\
    & \qquad  + C_{k, \ell} \| \Falg \|_{\cAbl^k}^2  +  \f\clam{12 \es} \| \Falg \|_{\cALbl^k}^2 + \f{1}{ 12 \es} \la (-\cB_1) \Falg, \Falg \ra_{\cAbl^k}
    + \f{C_k}{\es} \| \Falg \|_{\cAbl^k}^2   \nn 
     \\
    & \le \f{C _k}\es \| \vec F \| _{\cEAbl ^k} ^2 + \f{\clam}{ 12 \es} \| \Falg \|_{\cALbl^k}^2  + \f{1}{ 12 \es} \la (-\cB_1) \Falg, \Falg \ra_{\cAbl^k} \nn\\
        & \le \f{C _k}\es E_k (\vec F) + \f1{6\es} \cD_k (\vec F).
    \label{eq:Lea2}
\end{align}

\paragraph{$\vec G$-related terms}
Next, we estimate the $\vec G$-related terms $\cN( \Gexp, \Fexp)$ and $\cLnon (\Falg)$. Using 
\eqref{eq:non_Q:micro} in Lemma \ref{lem:commut-weight-derivII}, we bound 
\begin{align*}
| \la \cN( \Gexp , \Fexp), \Fexp \ra_{\cEbl^k}  |
& \leq \bCN \B( 
    \|\Gexp\|_{ \cEbl^\kko} 
    \|\Fexp\|_{\cELbl^k} 
    + \|\Fexp\|_{\cEbl^\kko}  
    \|\Gexp\|_{\cELbl^k}  
\B) \|\Fexp\|_{\cELbl^k}  \notag  \\
  & \qquad  +  
 C_k  \B( \| \Gexp \|_{ \cEbl^{k-1}} \| \Fexp \|_{\cELbl^{k-1}} 
  + \| \Fexp \|_{\cEbl^{k-1} }   \| \Gexp \|_{ \cELbl^{k-1}}  
  \B)\| \Fexp \|_{\cELbl^k} .
\end{align*}

For the nonlinear term $\cs^{-3/2} \cLnon$, 
we use Lemma \ref{lem:D-Qalg} with $\eta =\etab$ and three cases: 
\[
(F, G, H) = 
(\Galg, \Falg, \Falg), 
\quad 
(\cM^{1/2} \Gexp, \Falg, \Falg), 
\quad 
(\Galg, \cM^{1/2} \Fexp, \Falg). 
\]

Using \eqref{eq:trilinear_Hk} with 
estimates \eqref{eq:trilinear_Hk:spec:b}, \eqref{eq:trilinear_Hk:spec:c}, for the special term, we bound 
\begin{align*}
    \B| \la \cs^{-3/2} \cLnon \Falg, \Falg \ra_{ \cAbl^k} \B|
    &= \B| \B\la  \cs^{-3/2} \B( 
    \cQ (\Galg, \Falg) 
    + \cQ (\cM^{1/2} \Gexp, \Falg ) 
    +  \cQ (\Galg , \cM^{1/2} \Fexp) 
    \B) , \, \Falg 
    \B\ra_{ \cAbl^k} \B| \notag \\
    & \leq 
    \bCN \B( 
    \| \Galg \|_{ \cAbl^\kko} 
    \| \Falg \|_{\cALbl^k} 
    + \| \Falg \|_{\cAbl^\kko}   
    \| \Galg \|_{\cALbl^k} 
    \B) \| \Falg \|_{\cALbl^k}   \notag \\
    & \qquad +   C_k \B( \| \Galg \|_{ \cAbl^{k-1} } \| \Falg \|_{\cALbl^{k-1}} 
    +  \| \Falg \|_{ \cAbl^{k-1} }   \| \Galg \|_{\cALbl^{k-1}} 
    \B) \| \Falg \|_{\cALbl^k}   \notag \\
    & \qquad + \bCN \left( \| \Gexp \|_{\cEbl^\kko} \| \Falg \|_{\cALbl^k}
    + \| \Falg \|_{\cAbl^\kko} \| \Gexp \|_{\cELbl^k} \right)  \| \Falg \|_{\cALbl^k}  \notag  \\
    & \qquad + C_k \left( \| \Gexp \|_{\cEbl^{k-1} } \| \Falg \|_{\cALbl^{k-1}}
    + \| \Falg \|_{\cAbl^{k-1} } \| \Gexp \|_{\cELbl^{k-1}} \right)  \| \Falg \|_{\cALbl^k}   \\ 
    & \qquad + \bCN \left( 
        \| \Galg \|_{\cAbl^\kko} 
        \| \Fexp \|_{\cELbl^k}
        + \| \Fexp \|_{\cEbl^\kko} 
        \| \Galg \|_{\cALbl^k} 
    \right) \| \Falg \|_{\cALbl^k}
    \notag  \\
    & \qquad + C_k \left( 
        \| \Galg \|_{\cAbl^{k-1}} 
        \| \Fexp \|_{\cELbl^{k-1}} 
        + \| \Fexp \|_{\cEbl^{k-1}} 
        \| \Galg \|_{\cALbl^{k-1}}
    \right)  
    \| \Falg \|_{\cALbl^k}  \\ 
    & \qquad + \bCN \left( 
        \| \Galg \|_{\cAbl^\kko} 
        + \| \Gexp \|_{\cEbl^\kko}
    \right)  
    \ang*{(-\cB_1 )  \Falg, \Falg}_{\cAbl^k}.
\end{align*}

Recall the definition of $\cD_k, \cE_k$ from \eqref{eq:fix_norm}. Combined we conclude
\begin{align*}
    \abs*{\ang*{
    \Lea[,G] \vec F, \vec F
    } _{\cEAbl ^k}} 
    & \le \f{\bCN}\es \B( 
        \| \vec G \|_{ \cEAbl^\kko} 
        \| \vec F \|_{\cEALbl^k} 
        + \| \vec F \|_{\cEAbl^\kko}  
        \| \vec G \|_{ \cEALbl^k}  
      \B) \| \vec F \|_{\cEALbl^k} \\
    & \qquad  +  
    \f{C_k}\es  \B( \| \vec G \|_{ \cEAbl^{k-1}} \| \vec F \|_{\cEALbl^{k-1}} 
    + \| \vec F \|_{\cEAbl^{k-1} }   \| \vec G \|_{ \cEALbl^{k-1}}  
    \B)\| \vec F \|_{\cEALbl^k} \\
    & \qquad +  \f{1}{\es}  \bCN ( \| \Galg \|_{\cEbl^\kko} + \| \Gexp \|_{\cEbl^\kko})   \la (-\cB_1 )  \Falg, \Falg \ra_{\cAbl^k}   \\ 
    & \le 
    \f C\es \B(
       E_\kko(\vec G) \cD_k(\vec F) + 
       E_\kko(\vec F) \cD_k(\vec G) 
    \B)^{1/2} \cD_k(\vec F) ^{1/2} \nn  \\ 
    & \qquad  + 
    \f{C_k}\es \B(
        E_{k - 1}(\vec G) \cD_{k - 1}(\vec F) 
        + E_{k - 1}(\vec F) \cD_{k - 1}(\vec G)
    \B)^{1/2} \cD_k(\vec F) ^{1/2}.
\end{align*}

using norms \eqref{eq:fix_norm} for some absolute constant $C$. By Cauchy--Schwarz inequality, we bound these terms 
\beq\label{eq:LeaG}
\bal
\B| \ang*{\Lea[,G] (\vec F), \vec F} _{\cEAbl ^k} \B| &
\leq  
\f{C}{\es}
    \B( 
        E_\kko(\vec G) \cD_k(\vec F) + 
        E_\kko(\vec F) \cD_k(\vec G)  
    \B)  \\
    & \qquad + \f{ C_k}{\es} \left(  
        E_{k-1}(\vec G) \cD_{k-1}(\vec F)  +     E_{k-1}(\vec F) \cD_{k-1}(\vec G) 
    \right) + \f1{18 \es} \cD_k(\vec F).
    \eal
\eeq
for some absolute constant $C$.

Assemble \eqref{eqn: Lea1}-\eqref{eq:LeaG} into the system \eqref{eq:fix_system_vec}, and now we conclude 
\begin{multline*}
    \udb{\f12 \dds E _k (\vec F) - C _{k} E _k (\vec F) + \f{17}{18\es} \cD _k (\vec F)}_{\eqref{eqn: Lea1}} - 
    \udb{\f{C _k}\es E _k (\vec F) -\f1{6\es} \cD _k (\vec F)}_{\eqref{eq:Lea2}} \\
    \qquad - \udb{\f{C}{\es}
    \B( 
        E_\kko(\vec G) \cD_k(\vec F) + 
        E_\kko(\vec F) \cD_k(\vec G)  
    \B) - \f{ C_k}{\es} \left(  
        E_{k-1}(\vec G) \cD_{k-1}(\vec F)  +     E_{k-1}(\vec F) \cD_{k-1}(\vec G) 
    \right) - \f1{18 \es} \cD_k(\vec F)}_{\eqref{eq:LeaG}} \\
    \qquad \qquad \le \ang*{(\pa _s - \Lea) \vec F, \vec F} _{\cEAbl ^k} \, , 
\end{multline*}
for some constant $C_k$ depending on $k, \ell$.  After absorbing the linear dissipation terms and reorganize the terms, we complete the proof of \eqref{eq:LWP_EE_Hk2} for $\qqq = 0$.

\paragraph{Forcing terms} 
For the homogeneous equation $\pa _s \vec F = \Lea \vec F$ and $\cR _{k, \qqq} = 0$, so \eqref{eq:LWP_EE_Hk3} is proven for $\qqq = 0$. 
To prove \eqref{eq:LWP_EE_Hk3} for $\qqq = 1$, we need to estimate the forcing term $\vec f = (\pa _s - \Lea) \vec F$ in  \eqref{eq:fix_system_vec}. 
Using \eqref{eq:LWP_W1W2}, we bound $\cFM \circ \cK_\kk(\hw_1 + \tw_2)$ in $\vec f$ as 
\[
    \| \cFM \circ \cK_\kk(\hw_1 + \tw_2)  \|_{ \cEbl^k}
    \les_k \| \cK_\kk(\hw_1 + \tw_2) \|_{\cXb^k}
    \les_k \| \cK_\kk(\hw_1 + \tw_2) \|_{\cXu^k}
    \les_k \| (\hw_1 + \tw_2) \|_{\cXu^0}
    \les_k 1.
\]
Using Lemma \ref{lem:err-alpha}, we bound $\cMM ^{-1/2} \RM$ in $\vec f$ as 
\[
\| \cMM^{-1/2}\RM \|_{\cEbl^k} \les_{k, \ell } 1.
\]

Using Lemmas \ref{lem:sharp_Bbound} and 
\ref{lem:B_Oper_Dab}, we bound 
\begin{align}
\label{eq:LWP_error_ea}
 \B|   \f{1}{\es} \ang*{ \cQ(\Gea, \cM ) , \Falg}_{\cAbl ^k} 
\B| & = \B|   \f{1}{\es} \ang*{ \cQ( \Galg + \cM^{1/2} \Gexp, \cM) , \Falg}_{\cAbl ^k} 
 \B|  \nn \\
& \leq \f{1}{ 12\es}  \left( 
    \la (-\cB_1) \Falg, \Falg \ra_{\cAbl^k} + 
    \la (-\cB_1) \Galg, \Galg \ra_{\cAbl^k} 
\right) \nn \\
 & \qquad  + \f{C_k}{\es} ( \| (\Gexp, \Galg) \|_{\cEAbl^k}^2  +  \| (\Fexp, \Falg) \|_{\cEAbl^k}^2 )  \nn 
\\
&  \le \f{C _k}\es ( E _k (\vec G) + E_k(\vec F))  + \f{1}{6 \es}  \left( 
\cD _k (\vec F) + \cD _k (\vec G) 
\right).
\end{align}

Combining the above two estimates and using Cauchy-Schwarz inequality, we bound 
\beq\label{eq:LWP_error}
\bal 
|\ang{\vec f, \vec F} _{\cEAbl^k}|
& \leq | \la \ggg \cFM \circ \cK_\kk(\hw_1 + \tw_2)- \cMM^{-1/2}\RM  , \,  \Fexp \ra_{\cEbl^k}| 
+ \B|   \es^{-1} \ang*{ \cQ(\Gea, \cM ) , \Falg}_{\cAbl ^k}  \B|
\\
& %
\leq \f{C _{k}}\es E _k (\vec F) + \es 
+ \f{C_k}{\es} E_k(\vec G) +  \f{1}{6\es}  \left( 
\cD _k (\vec F) + \cD _k (\vec G) 
\right).
 \eal 
\eeq
Combining with \eqref{eq:LWP_EE_Hk2} and absorbing the $E _k (\vec F)$, $\cD _k (\vec F)$ terms yields the desired energy estimate. Moreover, combining the above estimates for $\vec f$, and using Cauchy--Schwarz inequality, we bound 
\begin{align}\label{eq:LWP_f_bound}
   & \left| \int_0^T \ang{\vec f, \vec F} _{\cEAbl^k} \upd t \right|  \les_k 
 \int_0^T \B( \f{1}{\es} \cD_k(\vec G)^{1/2} \cD_k(\vec F)^{1/2}
 + \f{1}{\es} E_k(\vec G)^{1/2}  \cD_k(\vec F)^{1/2} + E_k(\vec F)^{1/2}  \B)  \ds  \nn \\ 
 & \quad  \leq C(\e_0, T, k)  
 \B( 1+   \sup_{s \leq T} E_k(\vec G)(s)  + \int_0^s \f{1}{\e_{\tau} } \cD_k(\vec G)(\tau) \upd \tau \B)^{1/2}  \cdot 
    \B( \sup_{s \leq T} E_k(\vec F)(s) +  \int_0^s \f{1}{\e_{\tau}} \cD_k(\vec F)(\tau) d \tau \B)^{1/2} \nn \\ 
    & \quad \leq  C(\e_0, T, k) \| F \|_{ \bbJ_{\ell, T}^k} ( 1 + \| G \|_{ \bbJ_{\ell, T}^k}  ).
\end{align}

 Taking $k = 0, \ell =0$, using Corollary \ref{cor:deriv-Q-L2}, and combining the above estimates, we bound 
\begin{align}\label{eq:LWP_f_bound_L2}
 |\ang{\vec f, \vec F} _{\cY_{\etab}}|
& \les_{\e_0, T} \| \Fexp \|_{\cY_{\etab}}  + \|  \ang X^{ \f{\etab }{2} } \cQ( \Galg + \cM^{1/2} \Gexp, \cM ) \|_{L^2} \| \Falg \|_{\cYb}  \nn  \\ 
& \les_{\e_0, T}
\| \Fexp \|_{\cY_{\etab}} + \| \Galg + \cM^{1/2} \Gexp \|_{ \cY_{\etab, 12}} \| \Falg \|_{\cYb} 
 \les_{\e_0, T} ( 1+  \| \vec G \|_{ \cY_{\etab, 12}} ) 
\| \vec F \|_{\cYb}  \, .
\end{align}

\end{proof}

\subsection{A priori boundedness and contraction}\label{sec: fix-energy-estimate}

In this section, we will choose a sequence of radii and time span at each regularity level between $\kkl$ and $k$, so that whenever the data $\vec G$ of the linear system \eqref{eq:fix_system_vec} is bounded within some time and radius, then a solution $\vec F$ with the same regularity must also be bounded by the same size.

\begin{prop}\label{prop:LWP_EE}
Fix $k \geq \kkl > \kko$ with $\kkl, \kko$ chosen in \eqref{def:kk}. There exist small absolute constants $\ze_2, \ze_3, T > 0$, such that the following holds.

\begingroup
\setlength{\leftmargini}{1em}

\begin{enumerate}[\upshape (i)]

\item \emph{Smallness at $\kkl$ order:} 
If $\vec F \in \bbJ_{\ell, T}^{\kkl}$ solves \eqref{eq:fix_system_vec} with given data $\vec G \in B(\bbJ_{\ell, T}^{\kkl}, \ze _2)$ and initial data $\vec F_\iin \in B (\cEAbl ^\kkl, \ze _3)$, then $\vec F \in B(\bbJ_{\ell, T}^{\kkl}, \ze _2)$.

\item \emph{Contraction at $\kkl - 1$ order:} If $\vec F _1, \vec F _2 \in B(\bbJ_{\ell, T}^{\kkl}, \ze _2)$ solve \eqref{eq:fix_system_vec} with given data $\vec G _1, \vec G _2 \in B(\bbJ_{\ell, T}^{\kkl}, \ze _2)$ and the same initial data $\vec F _\iin \in B (\cEAbl ^\kkl, \ze _3)$, then 
\beq\label{eq:LWP_contr}
   \| \vec F_2 - \vec F_1 \|_{\bbJ_{\ell, \tau}^{\kkl-1} } \leq \f12 \| \vec G_2 - \vec G_1
    \|_{\bbJ_{ \ell, \tau }^{\kkl-1} }, \quad \forall \, \tau \leq T.    
\eeq

\item \emph{Boundedness at $k$ order}: In addition, suppose $\vec F _\iin \in \cEAbl ^k$ with $E _\kkl (\vec F _\iin) < \ze _3$, $E _k (\vec F_\iin) < \infty$. There exists a decreasing sequence $\{T _i\} _{i = \kkl} ^k$ starting at $T _\kkl = T$, and an increasing sequence $\{R _i\} _{i = \kkl} ^k$ depending on $E _i(\vec F _\iin)$ starting at $R _\kkl = \ze _2$, such that if $\vec F \in \bigcap _{i = \kkl} ^k \bbJ_{\ell,  T_i} ^i$ solves \eqref{eq:fix_system_vec} with $\vec G \in \bigcap _{i = \kkl} ^k B( \bbJ_{\ell,  T_i} ^i, R _i)$ and initial data $\vec F_\iin$, then $\vec F \in \bigcap _{i = \kkl} ^k B( \bbJ_{\ell,  T_i} ^i, R _i)$ as well.
\end{enumerate}
\endgroup
\end{prop}

\begin{remark}[Local existence time $T_k$]
Due to the linear growing term $\f{C_k}{\es} E_k(\vec F)$, 
the top order terms $ E_\kko(\vec F) \cD_k(\vec G)$ can be amplified during the fixed-point iteration. To ensure that such a growing factor is $k$-independent, we choose small local existence time $T_k > 0$ 
for the $k$-order solution depending on $k$.  
We will prove a continuation criterion in Section \ref{sec:LWP_proof}, which only depends on $ E_\kkl(\vec F)$. 
It further allows us to obtain existence time uniformly in $k$. 
\end{remark}

The proof of Proposition \ref{prop:LWP_EE} will be the content of the rest of this subsection.

\subsubsection{Smallness in $H ^\kkl$}\label{sec:LWP_Hkl}

By \eqref{eq:LWP_EE_Hk2}, for any $i$ with $\kko \le i \le \kkl$, we have 
\begin{align}
& \f12 \dds E _i (\vec F) + \f{13}{18 \es} \cD_i (\vec F) - \ang*{(\pa _s - \Lea) \vec F - \qqq \vec f, \vec F} _{\cEAbl ^i} 
\label{eq:LWP_EE_H_kl}
\\
& \qquad \leq \f{C_{\eqref{eq:LWP_EE_H_kl}}}{\es} \B( 
    E _{\kkl} (\vec G) \cD _i (\vec F) + 
    E _i (\vec F) \cD _{\kkl} (\vec G) + 
    E _i (\vec F) + \qqq E _\kkl (\vec G)
\B) + \qqq \left(
    \es + \f{1}{6 \es} \cD _\kkl (\vec F) + \f{1}{6 \es} \cD _\kkl (\vec G) 
\right), \nn
\end{align}
Here $C_{\eqref{eq:LWP_EE_H_kl}} \ge C_{\eqref{eq:LWP_EE_Hk2}}$ because we also included the $i - 1$ order terms.

We fix a small $\ze_1 \in (0, 1)$ such that 
\beq
    C _{\eqref{eq:LWP_EE_H_kl}} \ze _1 ^2 \le \f1{36},
    \quad \ze_1 \leq \ze_0 
    \label{def:ze1}
\eeq
where $\ze_0$ is chosen in Lemma \ref{lem:non-negative}. 
Now, for some $T > 0, \ze_2 \in (0, \ze_1)$ to be chosen, we impose the smallness condition 
\beq\label{eq:LWP_EE_ass1}
\| \vec G \|_{\bbJ_{\ell, T} ^\kkl}^2 =  \sup_{s \in [0, T] } \left\{ 
E_\kkl(\vec G(s))  +  \int_0^{s} \f{1}{\e_{\tau}}  \cD_\kkl(\vec G (\tau)) \upd \tau \right\} 
\leq \ze_2^2 < \ze_1^2  < 1.
\eeq
Thus, from \eqref{eq:LWP_EE_H_kl}, for $\kko \leq i \leq \kkl$,  we get 
\beq
\bal
\label{eq:L_inner_kl}
& \f{1}{2} \dds E_i(\vec F)  + \f{25}{36 \es} \cD_i (\vec F)
- \ang*{(\pa _s - \Lea) \vec F - \qqq \vec f, \vec F} _{\cEAbl ^i} \\
& \qquad \leq 
\f{ C_{ \eqref{eq:LWP_EE_H_kl}} }{\es} \B(1 +  \cD _\kkl (\vec G) \B) E_i(\vec F) + \qqq \left( 
    \f1{18 \es} + \es + \f1{6 \es} \cD _\kkl (\vec F) + \f1{6 \es} \cD _\kkl (\vec G)
\right). 
\eal
\eeq

In the rest of Sections \ref{sec:LWP_Hkl}\,-\,\ref{sec:LWP_T_ze2}, we consider $\qqq = 1$ and that $\vec F$ solves \eqref{eqn: Lea-(in)homogeneous} so that the $\vec F$ inner product vanishes. In particular, from the above estimates, we get
\begin{align*}
    \f12 \dds E _i (\vec F) + \f1{2 \es} \cD_i (\vec F) \leq \f{C_{\eqref{eq:LWP_EE_H_kl}}}{\es} 
         (1+ \cD _{\kkl} (\vec G)) E _i (\vec F) 
    + \f1{18 \es} + \es + \f1{6 \es} \cD _\kkl (\vec G).
\end{align*}
Using Gr\"onwall, we obtain at $i = \kkl$ that
\begin{align*}
    & \f12 E _\kkl (\vec F (s)) + \f12 \int_0^s \f{1}{\e_{\tau}} 
    \cD _\kkl (\vec F(\tau)) \upd \tau \\
    & \qquad \leq 
    \left(
        \f{1}{2} E_\kkl(\vec F (0)) + \int _0 ^s \B(  \f1{18 \e _\tau} + \e _\tau + \f1{6 \e _\tau} \cD _\kkl (\vec G (\tau)) \B) \upd \tau
    \right) \exp \left(
        \int _0 ^s \f{2 C_{ \eqref{eq:LWP_EE_H_kl}}}{\e_\tau} ( 1 + \cD_{\kkl}(\vec G(\tau)) ) \upd \tau
    \right) \\
    & \qquad \leq 
    \left(
        \f{1}{2} E_\kkl(\vec F (0)) + \f1{18} s \es ^{-1} + s \e _0 + \f16 \ze _2 ^2
    \right) 
    \exp \left(
        2 C_{ \eqref{eq:LWP_EE_H_kl}} s \es ^{-1} + \f1{18}
    \right),
\end{align*}
where we applied the assumption \eqref{eq:LWP_EE_ass1}. 
After taking supremum in $s \in [0, T]$, we further obtain
\beq\bal
    \| \vec F \|_{\bbJ_{\ell, T}^\kkl}^2
    & = \sup_{s \in [0, T]} \left\{ 
        E _\kkl(F(s)) + \int _0 ^s \f1{\e _\tau} \cD _\kkl(\vec F (\tau)) \upd \tau 
    \right\} \\
    & \le \left(
        E_\kkl(\vec F(0)) + 3 T \e _T ^{-1} + \f13 \ze _2 ^2
    \right) \exp \left(2 C_{\eqref{eq:LWP_EE_H_kl}} T \e_T ^{-1} +\f1{18}\right).
    \label{eq:LWP_EE_H_kl2}
\eal\eeq

\subsubsection{Contraction at $H ^{\kkl - 1}$}
\label{sec:fix_contr}

In this section, we establish the contraction estimates from $\vec G _1, \vec G _2$ to $\vec F _1, \vec F _2$ satisfying  
\begin{align}\label{eq:LWP_EE_ass2}
    \| \vec G _1 \|_{\bbJ^{\kkl}_{\ell, T}}, \, 
    \| \vec G _2 \|_{\bbJ^{\kkl}_{\ell, T}} &< \ze _1, &
    \| \vec F _1 \|_{\bbJ^{\kkl}_{\ell, T}}, \, \| \vec F _2 \|_{\bbJ^{\kkl}_{\ell, T}} &< \ze _2,
\end{align}
for $\ze _1$ in \eqref{def:ze1} and $\ze _2$ to be chosen. Assume $\vec F _i \in \bbJ _{\ell, T} ^{\kkl}$ are the solutions to the system \eqref{eq:fix_system_vec} associated with $\vec G _i$: 
\begin{align*}
    \pa _s \vec F _i = \left(\Lea[,1]+\Lea[,2]\right) \vec F _i + \Lea[,G _i] \vec F _i + \vec f _i.
\end{align*}
Here $\vec f _i$ use $\vec G _i$ instead of $\vec G$ in its definition.
We introduce the difference of the solution:
\begin{align*}
    \vec F _{\D} &= (\FexpD, \FalgD) = \vec F_1 - \vec F_2, &
    \vec G _{\D} &= (\GexpD, \GalgD) = \vec G_1 - \vec G_2, &
    \vec f _\D &= \vec f_1 - \vec f_2.
\end{align*}
Since $\Lea[, 1], \Lea[, 2]$ are linear and the force $\vec f$ does not depend on $i$, $\vec F _\D$ solves %
\begin{align}
    \nn
    \pa _s \vec F _\D &= \left(\Lea[,1]+\Lea[,2]\right) \vec F _\D + \Lea[,G _1] \vec F _\D + \Lea[,G _\Delta] \vec F _2 + \vec f _\D \\
    \label{eq:contr_diff}
    &= \udb{\left(\Lea[,1]+\Lea[,2]+\Lea[,G _1]\right)}_{\displaystyle \Lea} \vec F _\D + \Lea[,G _\Delta] \vec F _2 + \vec f _\D.
\end{align}
Note that inside the definition of $\Lea$ we use $\vec G _1$. Here $\Lea[,G_\D]$ means we use $\Gexp[,\Delta]$ and $\Galg[,\Delta]$ in the definition of $\Lea[,G_\D]$.

First, we apply energy estimates on $\vec F _\D$ at regularity level 
\beq\label{def:kki}
 \kki := \kkl - 1 .
\eeq 
From \eqref{eq:L_inner_kl} with $\qqq=0$ and $\vec F = \vec F_\D$, we get 
\begin{align}
& \f12 \dds E _\kki (\vec F _\D) + \f{25}{36 \es} \cD _\kki (\vec F _\D) - \ang*{(\pa _s - \Lea) \vec F _\D, \vec F _\D} _{\cEAbl ^\kki} %
\leq \f{C_{\eqref{eq:LWP_EE_H_kl}}}{\es} (1 + \cD _\kkl (\vec G _1) ) E _\kki (\vec F _\D) \, ,
    \label{eq:contract:est1}
\end{align}
where $\Lea$ is defined using $G_1$ and
\begin{align*}
    &\ang*{(\pa _s - \Lea) \vec F _\D, \vec F _\D} _{\cEAbl ^\kki} \\
    &= \ang*{\Lea[,G _\D] \vec F _2, \vec F _\D} _{\cEAbl ^\kki} + \ang*{\vec f _\D, \vec F _\D} _{\cEAbl ^\kki} \\
    &= \f1\es \ang*{\cN (\Gexp[,\D], \Fexp[,2]), \Fexp[,\D]} _{\cEbl ^\kki} + \f1\es \ang*{\cs ^{-\f32} \cLnon[_\D] \vec F_2 , \Falg[,\D]} _{\cAbl ^\kki} + \ang*{\vec f _\D, \vec F _\D} _{\cEAbl ^\kki} \\
    &= \f1\es \ang*{\cN (\Gexp[,\D], \Fexp[,2]), \Fexp[,\D]} _{\cEbl ^\kki} + \f1\es \ang*{\cs ^{-\f32} \cQ (\Galg[,\D], \Falg[,2]), \Falg[,\D]} _{\cAbl ^\kki} \\
    & \qquad + \f1\es \ang*{\cs ^{-\f32} \cQ (\cM^{1/2} \Gexp[,\D], \Falg[,2]), \Falg[,\D]} _{\cAbl ^\kki} + \f1\es \ang*{\cs ^{-\f32} \cQ (\Galg[,\D], \cM^{1/2} \Fexp[,2]), \Falg[,\D]} _{\cAbl ^\kki}  \\
    & \qquad + \ang*{\vec f _\D, \vec F _\D} _{\cEAbl ^\kki} \\
    &= \f1\es \left( I _1 + I _2 + I _3 + I _4 \right) + I _5.
\end{align*}
Using Theorem \ref{lem:commut-weight-derivII} with $k= \kki$ we obtain
\begin{align*}
    I _1 \le C 
    \B( 
        \| \GexpD \|_{\cEbl^\kki}
        \| \Fexp[,2] \|_{\cELbl^\kki} 
        + \| \GexpD \|_{\cELbl^\kki}
        \| \Fexp[,2] \|_{\cEbl^\kki} 
    \B) \| \FexpD \| _{\cELbl ^\kki}.
\end{align*}
For $I _2$, $I _3$ and $I _4$ we apply \eqref{eq:trilinear_Hk} with \eqref{eq:trilinear_Hk:spec:a} remainder, with $\eta_1 = \eta_2 = \etab$, and $\ell \geq  2 (\gamma + 2 \nu)$. Using interpolation 
and \eqref{eq:Falg_Fexp_comp},  we get
\begin{align*}
    \| D ^\kki G \|_{\cA_{\Lam, \etab, \ell + 2 \nu}} \les \| G \|_{\cALbl ^{\kki + 1}}, 
    \quad \| D ^\kki ( \cM^{1/2} g) \|_{\cA_{\Lam, \etab, \ell + 2 \nu}} \les \|  g  \|_{\cELbl ^\kki}, 
\end{align*}
so the remainder \eqref{eq:trilinear_Hk:spec:a} with $k = \kki> \kko$ can be controlled by 
\begin{align*}
    S(F, G, H) & \le C 
    \norm{F} _{\cAbl ^\kko}
    \norm{D ^\kki G}_{\cA _{\Lam, \etab, \ell + 2 \nu}} 
    \norm{H}_{\cALel ^\kki} 
    \lesssim C 
    \norm{F} _{\cAbl ^\kki}    
    \norm{G} _{\cALbl ^\kkl} 
    \norm{H} _{\cALbl ^\kki}, \\
    S(F, \cM ^{1/2} G, H) & \le C 
    \norm{F} _{\cAbl ^\kko}
    \norm{D ^\kki (\cM ^{1/2} G)}_{\cA _{\Lam, \etab, \ell + 2 \nu}} 
    \norm{H}_{\cALel ^\kki} 
    \lesssim C 
    \norm{F} _{\cAbl ^\kki}    
    \norm{G} _{\cELbl ^\kki} 
    \norm{H} _{\cALbl ^\kki}.
\end{align*}
Applying \eqref{eq:trilinear_Hk} with $\eta_1=\eta_2 = \etab$ and $k = \kki$ to $I _2$, $I _3$ and $I _4$ we get 
\begin{align*}
    I _2 & \les
    \norm{\Galg[,\D]} _{\cAbl ^\kki}    
    \norm{\Falg[,2]} _{\cALbl ^\kkl} 
    \norm{\Falg[,\D]} _{\cALbl ^\kki} +
    \norm{\Galg[,\D]} _{\cALbl ^\kki}    
    \norm{\Falg[,2]} _{\cAbl ^\kkl} 
    \norm{\Falg[,\D]} _{\cALbl ^\kki}, \\
    I _3 
    & \les
    \norm{\Gexp[,\D]} _{\cEbl ^\kki}    
    \norm{\Falg[,2]} _{\cALbl ^\kkl} 
    \norm{\Falg[,\D]} _{\cALbl ^\kki} +
    \norm{\Gexp[,\D]} _{\cELbl ^\kki}    
    \norm{\Falg[,2]} _{\cAbl ^\kkl} 
    \norm{\Falg[,\D]} _{\cALbl ^\kki}, \\
    I _4 & \les
    \norm{\Galg[,\D]} _{\cAbl ^\kki}    
    \norm{\Fexp[,2]} _{\cELbl ^\kkl} 
    \norm{\Falg[,\D]} _{\cALbl ^\kki} +
    \norm{\Galg[,\D]} _{\cALbl ^\kki}    
    \norm{\Fexp[,2]} _{\cEbl ^\kkl} 
    \norm{\Falg[,\D]} _{\cALbl ^\kki}.    
\end{align*}
Summarizing $I _1$ to $I _4$, and using $E _\kki$ and $\cD _\kki$ notations, we get 
\begin{align}
    I _1 + I _2 + I _3 + I _4 &\les \left(E _\kkl (\vec F _2) \cD _\kki (\vec G _\D) + \cD _\kkl (\vec F _2) E _\kki (\vec G _\D) \right) ^{1/2} \cD _\kki (\vec F _\D) ^{1/2} 
    \label{eq:LWP_EE_H_kl4}
    \\
    \nn 
    &\le \f1{36} \cD _\kki (\vec F _\D) + C_{\eqref{eq:LWP_EE_H_kl4}} \left(E _\kkl (\vec F _2) \cD _\kki (\vec G _\D) + \cD _\kkl (\vec F _2) E _\kki (\vec G _\D)\right).
\end{align}
As for $I _5$, note that 
\begin{align*}
    \vec f _\D = \vec f _1 - \vec f _2 = \begin{pmatrix}
        0 \\ \f1\e \cQ (G _{\mw{ea},1} - G _{\mw{ea},2}, \cM)
    \end{pmatrix}.
\end{align*}
We apply \eqref{eq:LWP_error_ea} to $\vec f _\D, \Falg[,\D]$, and we have 
\begin{align*}
    I _5 \le \f{C_{\eqref{eq:LWP_EE_H_kl}}}\es E_\kki (\vec G _\D) 
    + \f{1}{6\es}  \left( 
    \cD _\kki (\vec F _\D) + \cD _\kki (\vec G _\D) 
    \right).
\end{align*}

Combined with \eqref{eq:LWP_EE_H_kl4} and \eqref{eq:contract:est1}, we conclude
\begin{align*}
    \f12 \dds E _\kki (\vec F _\D) + \f1{2 \es} \cD _\kki (\vec F _\D) 
    & \leq \f{C_{\eqref{eq:LWP_EE_H_kl}}}{\es}      (1 + \cD _\kkl (\vec G _1) )
    E _\kki (\vec F _\D) + \f{C_{\eqref{eq:LWP_EE_H_kl4}}}\es \left(E _\kkl (\vec F _2) \cD _\kki (\vec G _\D) + \cD _\kkl (\vec F _2) E _\kki (\vec G _\D)\right) \\
    & \qquad + \f{C_{\eqref{eq:LWP_EE_H_kl}}}{\es} E _\kki (\vec G _\D) + 
    \f{1}{6\es} \cD _\kki (\vec G _\D).
\end{align*}
Apply Gr\"onwall inequality, we conclude
\begin{align*}
    & \f12 E _\kki (\vec F _\D (s)) + \f12 \int _0 ^s \f1\es \cD _\kki (\vec F _\D (\tau)) \upd \tau \\
    & \qquad \le \left(
        \int _0 ^s \f{C_{\eqref{eq:LWP_EE_H_kl4}}}\es \left(
            E _\kkl (\vec F _2) \cD _\kki (\vec G _\D) 
            + \cD _\kkl (\vec F _2) E _\kki (\vec G _\D)
        \right) 
        + \f{C_{\eqref{eq:LWP_EE_H_kl}}}{\es} E _\kki (\vec G _\D) + 
        \f{1}{6\es} \cD _\kki (\vec G _\D)\upd \tau
    \right) \\
    & \hspace{24em} \times \exp \left(
        \int _0 ^s \f{2 C_{\eqref{eq:LWP_EE_H_kl}}}{\es} (1 + \cD _\kkl (\vec G _1 (\tau))) \upd \tau
    \right) \\
    & \qquad \le \left(
        2 C_{\eqref{eq:LWP_EE_H_kl4}} \| \vec F _2 \| _{\bbJ _{\ell, T} ^\kkl} ^2 \| \vec G _\D \| _{\bbJ _{\ell, T} ^\kki} ^2 
        + \left(C_{\eqref{eq:LWP_EE_H_kl}} T \e _T ^{-1} + \f16\right) \| \vec G _\D \| _{\bbJ _{\ell, T} ^\kki} ^2 
    \right)
    \exp \left(2 C_{\eqref{eq:LWP_EE_H_kl}} (T \e _T ^{-1} + \| \vec G _1 \| _{\bbJ _{\ell, T} ^\kkl})\right) \\
    & \qquad = \left(
        2 C_{\eqref{eq:LWP_EE_H_kl4}} \| \vec F _2 \| _{\bbJ _{\ell, T} ^\kkl} ^2 
        + C_{\eqref{eq:LWP_EE_H_kl}} T \e _T ^{-1} + \f16
    \right)
    \exp \left(2 C_{\eqref{eq:LWP_EE_H_kl}} (T \e _T ^{-1} + \| \vec G _1 \| _{\bbJ _{\ell, T} ^\kkl})\right) \| \vec G _\D \| _{\bbJ _{\ell, T} ^\kki} ^2.
\end{align*}
Here we used $\vec F _1 (0) = \vec F _2 (0) = \vec F _\iin$, so $E _\kki (\vec F _\D(0)) = 0$. By $\| \vec G _1 \| _{\bbJ _{\ell, T} ^\kkl} \le \ze _1 ^2$ and $\| \vec F _2 \| _{\bbJ _{\ell, T} ^\kkl} \le \ze _2 ^2$, we get
\begin{align*}
    & \f12 E _\kki (\vec F _\D (s)) + \f12 \int _0 ^s \f1\es \cD _\kki (\vec F _\D (\tau)) \upd \tau \le \left(
        2 C_{\eqref{eq:LWP_EE_H_kl4}} \ze _2 ^2 
        + C_{\eqref{eq:LWP_EE_H_kl}} T \e _T ^{-1} 
        + \f16
    \right) \exp \left(
        2 C_{\eqref{eq:LWP_EE_H_kl}} T \e _T ^{-1} + \f1{18}
    \right) \| \vec G _\D \| _{\bbJ _{\ell, T} ^\kki} ^2
\end{align*}
Taking supremum in $s \in [0, T]$, we have
\begin{align}
    \| \vec F _\D \|_{\bbJ_{\ell, T} ^\kki}^2
    \le \left(
        4 C_{\eqref{eq:LWP_EE_H_kl4}} \ze _2 ^2 
        + 2 C_{\eqref{eq:LWP_EE_H_kl}} T \e _T ^{-1} 
        + \f13
    \right) \exp \left(
        2 C_{\eqref{eq:LWP_EE_H_kl}} T \e _T ^{-1} + \f1{18}
    \right) \| \vec G _\D \| _{\bbJ _{\ell, T} ^\kki} ^2
    \label{eq:LWP_EE_contraction}
\end{align}

\subsubsection{Choice of $T, \ze _2, \ze _3$}
\label{sec:LWP_T_ze2}

To make $\vec F _i \in B (\bbJ _{\ell, T} ^\kkl, \ze _2)$ whenever $\vec G _i \in B (\bbJ _{\ell, T} ^\kkl, \ze _2)$, by \eqref{eq:LWP_EE_H_kl2} we need 
\begin{align*}
    \left(
        \ze _3 ^2 + 3 T \e _T ^{-1} + \f13 \ze _2 ^2
    \right) \exp \left(2 C_{\eqref{eq:LWP_EE_H_kl}} T \e_T ^{-1} +\f1{18}\right) \le \ze _2 ^2.
\end{align*}
To make $\| \vec F _\D \|_{\bbJ_{\ell, T}^\kki} ^2 \le \f12 \| \vec G _\D \|_{\bbJ_{\ell, T}^\kki} ^2$, by \eqref{eq:LWP_EE_contraction} we need 
\begin{align*}
    \left(
        4 C_{\eqref{eq:LWP_EE_H_kl4}} \ze _2 ^2 
        + 2 C_{\eqref{eq:LWP_EE_H_kl}} T \e _T ^{-1} 
        + \f13
    \right) \exp \left(
        2 C_{\eqref{eq:LWP_EE_H_kl}} T \e _T ^{-1} + \f1{18}
    \right)
    \le \f12.
\end{align*}
Therefore, we can choose $\ze _2$, $\ze _3$, $T$ small such that
\begin{align}
    \ze _2 ^2 &= \min \left\{\f14 \ze _1 ^2, \f1{48 C_{\eqref{eq:LWP_EE_H_kl4}}}\right\}, \qquad
    \ze _3 ^2 = \min \left\{ \f18 \ze _2 ^2, \f1{4 ( C_{\eqref{eq:LWP_EE_H_kl2}} + 1) (1 + C_{\eqref{eq:amplify} } )^2 \expo2} \ze _2 ^2, \ze_{B,2}^2 \right\}, \nn \\
    T \e _T ^{-1} &= \f19 \ze _2 ^2 \qquad \implies 2 C_{\eqref{eq:LWP_EE_H_kl}} T \e _T ^{-1} \le  \f1{18}  C_{\eqref{eq:LWP_EE_H_kl}} \ze _1 ^2
    \label{def:ze2} \le \f1{648}.
\end{align}
where $\ze_{B,2}$ is determined in Lemma \ref{lem:barrier_cond_verify}. Then the above two conditions can be satisfied.

\subsubsection{Boundedness at $H^k$}
\label{sec:LWP_Hk}

In this section, we extend the weighted $H^{\kkl}$ energy estimates to $H^{k}$ for any $k\geq \kkl$. We first switch the constant $C _{\eqref{eq:LWP_EE_Hk2}}$ in \eqref{eq:LWP_EE_Hk2} to a bigger constant $C _{\eqref{eq:LWP_EE_H_kl}}$, and we have 
\beq 
\bal 
    & \f12 \dds E _k (\vec F) + \f{13}{18 \es} \cD_k (\vec F) 
    - \cR_{k, \qqq}(\vec F) - \qqq \cdot \left( 
    \es + \f{C_k}{\es} E_k(\vec G) + \f1{6\es} \cD _k (\vec F) + \f1{6\es} \cD _k (\vec G)
\right) 
    \\
    & \qquad \leq \f{C_{\eqref{eq:LWP_EE_H_kl}}}{\es} \B( 
        E _\kkl (\vec G) \cD _k (\vec F) + 
        E _\kkl (\vec F) \cD _k (\vec G)
    \B) 
    \\ & \qquad \qquad
    + \f{C _k}{\es} (
        E _{k-1} (\vec G) \cD _{k-1} (\vec F) + 
        E _{k-1} (\vec F) \cD _{k-1} (\vec G) 
    ) + \f{C_k}{\es} E_k(\vec F).
    \eal 
    \label{eq:LWP_EE_H_high}
\eeq

With assumed smallness $\| \vec G \| _{\bbJ _{\ell, T} ^\kkl} ^2 \le \ze _1 ^2$ in \eqref{def:ze1}, again  we can absorb $E _\kkl (\vec G) \cD _k (\vec F)$ to the left and have
\begin{align}
    \nn
    \f12 \dds E _k (\vec F) + \f{25}{36 \es} \cD_k (\vec F) & \leq \f{C_{\eqref{eq:LWP_EE_H_kl}}}{\es} E _\kkl (\vec F) \cD _k (\vec G)
    + \f{C _k}{\es} (
        E _{k-1} (\vec G) \cD _{k-1} (\vec F) + 
        E _{k-1} (\vec F) \cD _{k-1} (\vec G) 
    ) + \f{C_k}{\es} E_k(\vec F) \\
    \nn
    & \qquad + \cR_{k, \qqq}(\vec F) + \qqq \cdot \left( 
        \es + \f{C_k}{\es} E_k(\vec G) + \f1{6\es} \cD _k (\vec F) + \f1{6\es} \cD _k (\vec G)
    \right)  \\
    \label{eq:Hk_EDR_diffeq}
    \implies \f12 \dds E _k (\vec F) + \f{19}{36 \es} \cD_k &(\vec F) \leq \f{C _k}\es E _k (\vec F) + \cR _k, 
\end{align}
where the remainder contains 
\beq
\bal 
    \cR _k &= \f{C_{\eqref{eq:LWP_EE_H_kl}}}{\es} 
        E _\kkl (\vec F) \cD _k (\vec G) 
    + \f{C _k}{\es} (
        E _{k-1} (\vec G) \cD _{k-1} (\vec F) + 
        E _{k-1} (\vec F) \cD _{k-1} (\vec G) 
    ) \\
    & \qquad + \cR_{k, \qqq}(\vec F) + \qqq \cdot \left( 
        \e _0 + \f{C_k}{\es} E_k(\vec G) + \f1{6\es} \cD _k (\vec G)
    \right).
\eal 
\label{eq:Hk_remainder}
\eeq 
By Gr\"onwall's inequality, we get for every $s \le T$ that
\begin{align*}
    \f12 E _k (\vec F (s)) + \f12 \int _0 ^s \f1\es \cD_k (\vec F (\tau)) \upd \tau &\le \left(\f12 E _k (\vec F (0)) + \int _0 ^s \cR _k (\tau) \upd \tau\right) \exp \left(
        \int _0 ^s \f{2 C _k}{\e _\tau} \upd \tau
    \right) \\
    &\le \left(\f12 E _k (\vec F (0)) + \int _0 ^s \cR _k (\tau) \upd \tau\right) \expo{2 C _k s \e _s ^{-1}}.
\end{align*}
Taking supremum in $s$, we get for every $s < T$ that 
\begin{align*}
    \| \vec F \| _{\bbJ _{\ell, s} ^k} ^2 \le \left(E _k (\vec F (0)) + 2 \int _0 ^s \cR _k (\tau) \upd \tau\right) \expo{2 C _k s \e_s ^{-1}} .
\end{align*}

\subsubsection{Choice of $T _k, R _k$}

Now we consider $\qqq=1$ and assume that $\vec F$ solves \eqref{eq:fix_system_vec} with data $\vec G$ satisfying \eqref{eq:LWP_EE_ass1}, so that $\cR _{k, \qqq} (\vec F) \equiv 0$.  Moreover, we require $E _k(\vec F _\iin) < \infty$. Choosing
\begin{align}
    \label{def:fix_Tk}
    T _\kkl = T, \qquad T _k \e _{T _k} ^{-1} = \f{1}{18 C _k} \qquad \text{ for } k > \kkl.
\end{align}
Then for $s \le T _k$ we have 
\begin{align*}
    \| \vec F \| _{\bbJ _{\ell, s} ^k} ^2 \le \left(E _k (\vec F (0)) + 2 \int _0 ^s \cR _k (\tau) \upd \tau\right) \expo{1/9} .
\end{align*}

Let us now estimate the remainder. Integrating $\cR _k$ from $0$ to $s$, we get 
\beq
\bal
    \int _0 ^s \cR _k (\tau) \upd \tau & \le 
    C_{\eqref{eq:LWP_EE_H_kl}} 
    \| \vec F \| _{\bbJ _{\ell, s} ^\kkl} ^2 
    \| \vec G \| _{\bbJ _{\ell, s} ^k} ^2 
    + 2 C _k 
    \| \vec F \| _{\bbJ _{\ell, s} ^{k - 1}} ^2 
    \| \vec G \| _{\bbJ _{\ell, s} ^{k - 1}} ^2
    + s \e _0 + \left( C _k s \es ^{-1} + \f16 \right) \| \vec G \| _{\bbJ _{\ell, s} ^k} ^2 \\
    & \le 
    \left( C_{\eqref{eq:LWP_EE_H_kl}} 
    \ze _2 ^2 + C _k s \es ^{-1} + \f16 \right) 
    \| \vec G \| _{\bbJ _{\ell, s} ^k} ^2 
    + 2 C _k 
    \| \vec F \| _{\bbJ _{\ell, s} ^{k - 1}} ^2 
    \| \vec G \| _{\bbJ _{\ell, s} ^{k - 1}} ^2
    + T _k \e _0 \\
    & \le 
    \left( \f1{144} + \f1{18} + \f16 \right) 
    \| \vec G \| _{\bbJ _{\ell, s} ^k} ^2 
    + 2 C _k 
    \| \vec F \| _{\bbJ _{\ell, s} ^{k - 1}} ^2 
    \| \vec G \| _{\bbJ _{\ell, s} ^{k - 1}} ^2
    + T _k \e _0
\eal 
\label{eq:LWP_EE_R1}
\eeq 
Here we used $s \e _0 \le T \e _0 \le \f19 \ze _2 ^2$ by \eqref{def:ze2}.  Define radii $R _k$ 
depending on the size of initial data and $k$  inductively by 
\begin{align}
    \label{def:fix_Rk}
    R _{\kkl} ^2 = \ze _2 ^2, \qquad R _k ^2 = 3 \left(E _k (\vec F _\iin) + 4 C _k R _{k - 1} ^4 + 2 T _k \e _0 \right) \expo{1/9} \qquad \text{ for } k > \kkl.
\end{align}
Then, as long as $\| \vec G \| _{\bbJ _{\ell, T _k} ^k} \le R _k$, we would have 
\begin{align*}
    \| \vec F \| _{\bbJ _{\ell, T _k} ^k} ^2 &\le \left(
        E _k (\vec F _\iin) + \f12 \| \vec G \| _{\bbJ _{\ell, T _k} ^k} ^2 
        + 4 C _k 
        \| \vec F \| _{\bbJ _{\ell, T _k} ^{k - 1}} ^2 
        \| \vec G \| _{\bbJ _{\ell, T _k} ^{k - 1}} ^2
        + 2 T _k \e _0
    \right) \expo{1/9} \\
    & \le \f13 R _k ^2 + \f12 \expo{1/9} R _k ^2 \le R _k ^2,
\end{align*}
inductively assuming $\| \vec F \| _{\bbJ _{\ell, T _{k - 1}} ^{k - 1}} \le R _{k - 1}$.

\subsection{Well-posedness of the linear system}
\label{sec: solving-lin-eq}

In this section, we will show $\TTs$ is well-defined by solving \eqref{eq:fix_system_vec}. Fix $\vec G \in 
\bbJ _{\ell, T} ^k$ and denote $\Lea = \Lea[,1] + \Lea[,2] + \Lea[,G]$. For a given $\vec F _0 \in \cEbl ^k \times \cAbl ^k$ and $\vec f \in \bbJ_{\ell, T} ^k$, we want to find $\vec F = (\Fexp, \Falg) \in \bbJ ^k$ that solves the linear Cauchy problem
\begin{align*}
    \pa _s \vec F = \Lea \vec F + \vec f, \qquad \vec F (0) = \vec F _0.
\end{align*}

\subsubsection{Weighted estimate}

We fix $a_\kkl = 1$. 
Given some weight $a_i > 0, i> \kkl$, we define the $\aaa$-weighted norms and weighted inner product 
\beq\label{def:fix_norm:a}
\bal
E_{k, \aaa}(\vec F) & \teq \sum\nolimits_{\kkl \leq i\leq k} a_i E_i(\vec  F) , 
\quad  \cD_{k, \aaa}(\vec F) \teq \sum\nolimits_{\kkl \leq i\leq k}  a_i \cD_i(\vec F) , 
\quad 
\cR_{k, \aaa,  \qqq}(\vec F)  \teq  \sum_{ \kkl \leq i \leq k} a_i  \cR_{ i, \qqq}(\vec F)  \, 
\\
\la f, g \ra_{ \cEAbla^k } & \teq \sum_{ \kkl \leq i \leq k} a_i \la f, g \ra_{\cEAbl^i}, 
\quad \| F \|_{\bbJ _{\ell, T, \aaa} ^k}^2
\teq \sup_{s \in [0, T]} \left\{
    E_{k,\aaa}( \vec F(s)) 
    + \int _0 ^s \cD_{k, \aaa} (\tau) \upd \tau 
\right\}, \\ 
\eal 
\eeq

Take $\qqq = 0$. Assuming bound $E _k (\vec G) \le R _k$, the remainder 
defined in \eqref{eq:Hk_remainder} is controlled by 
\begin{align*}
    \cR _k &= \f{C_{\eqref{eq:LWP_EE_H_kl}}}{\es} 
    E _\kkl (\vec F) \cD _k (\vec G)
    + \f{C _k}{\es} (
        E _{k-1} (\vec G) \cD _{k-1} (\vec F) + 
        E _{k-1} (\vec F) \cD _{k-1} (\vec G) 
    ) + \cR_{k,  0}(\vec F) \\
    &\le \f{C_{\eqref{eq:LWP_EE_H_kl}}}{\es} 
    E _\kkl (\vec F) \cD _k (\vec G) 
    + \f{C _k}{\es} (
        R _{k-1} \cD _{k-1} (\vec F) + 
        E _{k-1} (\vec F) \cD _{k-1} (\vec G) 
    ) + \cR_{k,  0} (\vec F).
\end{align*}
Choose $\aaa = (a _\kkl, a _{\kkl + 1}, \dots, a _k)$ with the relation
\begin{align*}
    a _\kkl = 1, \qquad 
    C _i R _{i - 1} a _i \le \f1{36} a _{i - 1}, \quad \kkl + 1 \le i \le k.
\end{align*}
Aggregate with weight $\aaa$ and using $a_{\kkl}  = 1$, we get
\begin{align*}
    \cR _{k, \aaa} & \teq \sum_{ \kkl \leq i \leq k } a_i \cR_i  \\ 
    &\le \f{C_{\eqref{eq:LWP_EE_H_kl}}}{\es}  
        E _\kkl (\vec F) \cD _{k, \aaa} (\vec G) 
    + \f1{36 \es} \cD _{k, \aaa} (\vec F) + \f{C _k}\es E _{k, \aaa} (\vec F) \sum _{\kkl  \le i \le k} \cD _k (\vec G) + \cR_{k, \aaa, 0 } (\vec F) \\
    & \le \f{C_{\eqref{eq:LWP_EE_H_kl}} \cD _{k, \aaa} (\vec G) + C _k \cD _{k, \mathbf 1} (\vec G)}{\es} E _{k, \aaa} (\vec F) + \f1{36 \es} \cD _{k, \aaa} (\vec F) + \cR_{k, \aaa, 0 } (\vec F).
\end{align*}
Here $\cD _{k, \mathbf 1} (\vec G) = \sum _{i = \kkl} ^k \cD _i (\vec G)$. Thus aggregating \eqref{eq:Hk_EDR_diffeq} we have 
\begin{align}
    \f12 \dds E _{k, \aaa} (\vec F) + \f{19}{36\es} \cD _{k, \aaa} (\vec F) 
    & \le \f{C _k}\es E _{k, \aaa} (\vec F) + \cR _{k, \aaa} \\
    \implies \f12 \dds E _{k, \aaa} (\vec F) + \f1{2\es} \cD _{k, \aaa} (\vec F) 
    & \le \beta _k' \cdot \f12 E _{k, \aaa} (\vec F) + \cR _{k, \aaa,  0 } (\vec F),
    \label{eqn: EkaF}
\end{align}
with 
\begin{align}
    \beta _k' (s) = \f2\es \left( 
        C _k + C_{\eqref{eq:LWP_EE_H_kl}} \cD _{k, \aaa} (\vec G) + C _k \cD _{k, \mathbf 1} (\vec G) 
    \right), \qquad \b _k (T _k) = 0.
        \label{def:beta-k}
\end{align}
It is bounded by
\begin{align*}
    |\b _k (t)| = \int _t ^{T _k} \f2\es \left( 
        C _k + C_{\eqref{eq:LWP_EE_H_kl}} \cD _{k, \aaa} (\vec G) + C _k \cD _{k, \mathbf 1} (\vec G) 
    \right) \ds \les _k (C _k + C_{\eqref{eq:LWP_EE_H_kl}}) (R _k + 2 T _k \e _{T _k} ^{-1}).
\end{align*}

\begin{proposition}\label{prop:Hahn}
Let $k \ge \kkl $ and $\ze_3$, $T _i$, $R _i$ be the constant chosen in Proposition \ref{prop:LWP_EE}. Assume that the initial data $F_\iin \in  \cEAbl^k$ satisfies $E_\kkl(F_\iin) < \ze_3^2$, and $\vec G \in \bigcap _{i = \kkl} ^k B( \bbJ_{\ell,  T_i} ^i, R_i)$. Then there exists a unique solution $\vec F = (\Fexp, \Falg) \in \bbJ _{\ell, T_k} ^k$ to \eqref{eq:fix_system_vec}. 
\end{proposition}

\begin{proof}
We will prove existence first by duality argument, and then show uniqueness using energy estimate. We fix $k \geq 0$, the initial data $\vec F_0 $ with $E_k(\vec F_0) < \infty$.
We choose the weight $\aaa, R_k, T_k$ as in Proposition \ref{prop:LWP_EE}, 
and the associated $\aaa$-weighted norms $\bbJ_{ \ell, T_k,\aaa}^k$
and inner product \eqref{def:fix_norm:a} $\cEAbla^k$.

\paragraph{Step 1: Test space and adjoint operators}

Consider the Cauchy problem 
\begin{align*}
    \mathscr L \vec F := (\pa _s - \Lea) \vec F = \vec f, \qquad \vec F (0) = \vec F _0.
\end{align*}
where $ \vec f$ is defined in \eqref{eq:fix_system_vec}. First, we define the anisotropic smooth function class in $\R^6$
\beq\label{eq:HB_test_cJ}
    \cJ (\R^6) \teq \bigcap\nolimits_{m, n \in \mb{Z}_+ } \cEAbn^m. 
\eeq
Although the norm $\cEAbn ^m$ depend on time because the weight involves $\cs$ which depends on $s$, 
since $\cs \asymp_s 1$, the set of $\cEAbn ^m$ functions are the same for any finite $s$.
In particular, $ f(X, V) \in \cJ$ must decay arbitrary fast in $V$, but it is allowed to only have 
\emph{limited decay} in $X$. Here, we choose the above class of smooth function 
instead of Schwarz class to obtain an isomorphism of an elliptic operator $D_{L^2}$ to be constructed later. Define
\begin{align}
\label{eq:HB_test_set}
    \mathbb H = \left\{
        \vec H \in [C ^\infty ([0, T_k]; \cJ (\R ^6))] ^2
    \right\}, \quad 
\mathbb H_0 =    \mathbb H \cap \{ \vec H: \vec H (T_k) \equiv 0 \},
    \quad 
    \mathbbm h = \left\{\vec h = \mathscr L ^* \vec H: \vec H \in \mathbb H_0
\right\}.
\end{align}

We first define the adjoint operator $\Lea^*$ of $\Lea$ with respect to the inner product 
$\cEAbla ^k$. In particular, we have 
\footnote{
Using integration by parts and estimates 
similar to those in \eqref{eq:HB_dual_L2_Lea_bd}, one can show that 
$ \vec H \in  \mb H $ is in the domain of $\Lea^*$.
}
\bseq\label{eq:HB_dual}
\beq\label{eq:HB_dual_Lea}
    \ang{  \Lea \vec F,  \vec H}_{\cEAbla^k} = \ang{ \vec F, \Lea^* \vec H}_{\cEAbla^k}
    ,\qquad \forall \, \vec F   \ \mw{  with } \ \Lea \vec F, \vec F \in  \cEAbla^k, 
    \quad  \vec H \in \mathbb H. 
\eeq 

Next, we define $\pa_s^*$ such that for $\vec F, \vec H \in \mathbb H$, it holds
\beq\label{eq:HB_dual_s}
    \dds \ang{\vec F, \vec H} _{\cEAbla ^k} = \ang{\pa _s \vec F, \vec H} _{\cEAbla ^k} + \ang{\vec F, \pa _s ^* \vec H} _{\cEAbla ^k}.
\eeq 
Here $\pa _s$ and $\pa _s ^*$ are different, because the space $\cEAbla ^k$ contains weights that are $s$-dependent. Indeed, $\pa _s$ and $\pa _s ^*$ differ by a bounded operator, which is related to the temporal derivative of the weights $\ang \vc ^\ell$ and $\cs ^{|\b|}$. In particular, 
\begin{align*}
    \dds \ang{\Fexp, \Gexp} _{\cYel} &= \dds \iint \ang X ^\eta \ang \vc ^\ell \Fexp \Gexp \dX \dV \\
    &= \ang{\pa _s \Fexp, \Gexp} _{\cYel} + \ang{\Fexp, \pa _s \Gexp} _{\cYel} + \ang{\Fexp, \Gexp \pa _s \log (\ang \vc ^\ell) }_{ \cYel} \, , \\
    \dds \ang{D ^{\al, \b} \Fexp, D ^{\al, \b} \Gexp} _{\cYel} &= \dds \iint \ang X ^\eta \ang \vc ^\ell \vp _1 ^{2 |\al|} \cs ^{2 |\b|} \pa _{X, V} ^{\al, \b} \Fexp \cdot \pa _{X, V} ^{\al, \b} \Gexp \dX \dV \\
    &= \ang{D ^{\al, \b} \pa _s \Fexp, D ^{\al, \b} \Gexp} _{\cYel} + \ang{D ^{\al, \b} \Fexp, D ^{\al, \b} \pa _s \Gexp} _{\cYel} \\
    & \qquad + \ang{D ^{\al, \b} \Fexp, D ^{\al, \b} \Gexp \pa _s \log (\ang \vc ^\ell \cs ^{2 |\b|})} _{\cYel}.
\end{align*}
Note that $\pa _s \log \ang \vc$ and $\pa _s \log \cs$ are bounded for any finite time 
by definition of $\cs$ \eqref{def: cs}. By a similar computation for the algebraic part, it becomes clear that the difference between $\pa _s ^* - \pa _s$ is a bounded operator on $\cEAbla$.

We further define the operator 
\beq\label{eq:HB_dual_L} 
\msr{L}^* \teq - \pa_s^* - \Lea^*.
\eeq 
\eseq 
Then integrating \eqref{eq:HB_dual} in time $s \in [0, T _k]$, we obtain
\beq\label{eq:HB_dual_iden}
\la \vec F, \msr{L}^* \vec H \ra_{L^2(0, T_k;\cEAbla^k)} 
 = 
  \la \msr{L}  \vec F, \vec H \ra_{L^2(0, T_k;\cEAbla^k)} 
+
  \ang{\vec F(0), \vec H(0)} _{\cEAbla ^k} . 
\eeq

\paragraph{Step 2: Existence of candidate solution via Hahn--Banach}

In order to adapt to our energy estimate \eqref{eqn: EkaF}, we need to include a temporal weight. For any $\b(s)$ Lipschitz in $s$ and any $\vec F \in \mb H , \vec H \in \mathbb H_0$ with $\vec H (T) = 0$, using \eqref{eq:HB_dual_s}, we obtain 
\begin{align*}
    \dds ( \expo{\b(s)}\ang{\vec F, \vec H} _{\cEAbla ^k} ) = \b^{\prime}(s) \expo{\b(s)} \ang{\vec F, \vec H} _{\cEAbla ^k} 
    + \expo{\b(s)} \ang{\pa _s \vec F, \vec H} _{\cEAbla ^k} + \expo{\b(s)} \ang{\vec F,  \pa _s ^* \vec H} _{\cEAbla ^k}
\end{align*}
for $s\in[0,T_k]$ almost everywhere. Integrating for $s$ over $[t, T_k]$, using the duality between $\Lea$ and $\Lea^*$  
and $\vec H(T _k) = 0$, we obtain
\begin{align}
    & \int_t^{T_k} \expo{\b(s)} \B( \ang{\vec F,  \msr{L}^* \vec H} _{\cEAbla ^k} - \ang{ (\msr{L} + \b^{\prime}(s)) \vec F,   \vec H} _{\cEAbla ^k} \B) \ds  \nn \\
    & \qquad = \int_t^{T_k} \expo{\b(s)} \B( \ang{\vec F, - \pa_s^* \vec H} _{\cEAbla ^k} - \ang{ (\pa_s + \b'(s)) \vec F,   \vec H} _{\cEAbla ^k} \B) \ds \nn \\
    & \qquad = - \int_t^{T_k}   \dds ( \expo{\b(s)}\ang{\vec F, \vec H} _{\cEAbla ^k} )
    = \expo{\b(t)} \ang{\vec F(t), \vec H(t)} _{\cEAbla ^k} .
\label{eq:HB_dual:L2_T}
\end{align}
Note that the boundary term $\la \vec F (t), \vec H (t) \ra_{\cEAbla ^k}$ is well-defined since $\vec F(0), \vec H(0)\in \cJ$ are smooth function \eqref{eq:HB_test_cJ}. Indeed, \eqref{eq:HB_dual_iden} is a special case of $\b \equiv 1$ and $t = 0$.

The key step is to derive lower bound for the adjoint operator $\msr L ^*$. We choose $\vec F = \vec H \in \mathbb{H} _0$,  $\b(s) = \b _k (s)$ defined in  \eqref{def:beta-k}, and $T = T_k$ chosen in Proposition \ref{prop:LWP_EE}. By \eqref{eqn: EkaF} and the definition of $\cR_{k, \aaa,0}$ in \eqref{def:fix_norm:a}, we have 
\begin{align*}
    \f12 \dds E _{k, \aaa} (\vec H) \le \beta _k' \cdot \f12 E _{k, \aaa} (\vec H) + \cR _{k, \aaa, 0} (\vec H) &= \beta _k' \cdot \f12 E _{k, \aaa} (\vec H) + \ang{\mathscr L \vec H, \vec H} _{\cEAbla ^k} \\
    &= \ang{(\mathscr L + \b' (s) \vec H, \vec H} _{\cEAbla ^k} - \f12 \b' (s) E _{k, \aaa} (\vec H),
\end{align*}
Since $\vec H(T_k) = 0$, we obtain 
\begin{align*}
    \int _t ^{T _k} \expo{\b (s)} \ang{(\mathscr L + \b' (s) \vec H, \vec H} _{\cEAbla ^k} \ds &\ge \int _t ^{T _k} \f12 \expo{\b (s)} \dds E _{k, \aaa} (\vec H) + \f12 \expo{\b (s)}  \b' (s) E _{k, \aaa} (\vec H) \ds \\
    &= -\f12 \expo{\b (t)} E _{k, \aaa} (\vec H (t)).
\end{align*}
Plug into \eqref{eq:HB_dual:L2_T}, we conclude
\begin{align*}
    \int_t^{T_k} \expo{\b(s)} \ang{\vec H,  \msr{L}^* \vec H} _{\cEAbla ^k} \ds \ge \f12 \expo{\b (t)} E _{k, \aaa} (\vec H (t)).
\end{align*}
As $\b$ is bounded, we can take supremum of $t \in [0, T _k]$ and conclude
\begin{align*}
    \| \vec H \| _{\bbJ _{\ell, T_k, \aaa}^k }^2 \les _k \int _0 ^{T _k} |\ang{\vec H,  \msr{L}^* \vec H} _{\cEAbla ^k}| \ds \les _k \| \vec H \| _{L ^2 (0, T _k; \cEAbla ^k)} \| \mathscr L ^* \vec H \| _{L ^2 (0, T _k; \cEAbla ^k)}
\end{align*}
using Cauchy--Schwarz inequality. Removing one norm of $\vec H$, we establish a lower bound for $\msr L ^*$
\begin{align}\label{eqn: dual-coercive}
    \| \vec H \| _{\bbJ _{\ell, T_k} ^k} \les_{k, T_k} \| \mathscr L ^* \vec H \| _{L ^2 (0, T_k; \cEAbla ^k)}, \qquad \forall \vec H \in \mathbb H_0.
\end{align}
Thus, we can construct a bounded inverse of $\mathscr L ^*$ from the set $\mathbbm h = \{\vec h = \mathscr L ^* \vec H: \vec H \in \mathbb H\}$ \eqref{eq:HB_test_set} to $\mathbb H$.

We define a linear functional $\Lam: \mathbbm h \to \R$ by
\begin{align}\label{eq:HB_lin_op1}
    \Lam (\vec h) = \Lam (\mathscr L ^* \vec H) := \ang{\vec f, \vec H }_{L ^2 (0, T; \cEAbla ^k)} + \ang{\vec F _0, \vec H (0)} _{\cEAbla ^k}.
\end{align}
 Summing  the $\cEAbl^i$ estimates \eqref{eq:LWP_f_bound} for the $\vec f$-term 
 over $\kkl \leq i\leq k $ with weight $\aaa$,  and using \eqref{eqn: dual-coercive} and $ \vec h = \mathscr L ^* \vec H $, we have
\begin{align*}
    | \Lam (\vec h) | & \les_k 
    C(\e_0, T) (1 + \| \vec G \|_{\bbJ_{\ell, T}^k} ) \| \vec H  \|_{\bbJ_{\ell, T}^k}
            +         \| \vec F _0 \|_{ \cEAbla ^k} 
            \| \vec H(0) \|_{  \cEAbla ^k}   \\
          & \les_k 
    C (\e_0, T , \| \vec G \|_{\bbJ_{\ell, T}^k} , \vec F _0) \| \vec H \| _{\bbJ _{\ell, T} ^k} \les_k  C (\e_0, T , \| \vec G \|_{\bbJ_{\ell, T}^k}, \vec F _0)  \| \vec h \| _{L ^2 (0, T; \cEAbla ^k)}.
\end{align*}
Hence $\Lam: \mathbbm h \to \R$ is a bounded linear functional in $L ^2(0, T; \cEAbla^k )$ norm. By Hahn--Banach theorem, it extends to a bounded linear functional $\tilde \Lam: L ^2 (0, T; \cEAbla ^k) \to \R$. Moreover, thanks to the Riesz theorem, there exists $\vec F_* \in L ^2 (0, T; \cEAbla ^k)$ such that 
  \beq\label{eq:HB_lin_op2}
        \tilde \Lam (\vec h) = \left(\vec F_*, \vec h \right) _{L ^2 (0, T; \cEAbla ^k)}, \qquad \forall \, \vec h \in L ^2 (0, T; \cEAbla ^k).
  \eeq
Since $\td \Lam  |_{\mathbbm h} = \Lam$,
taking $\vec h = \msr{L}^* \vec H , \vec H \in \mathbb{H}$  and using $\td \Lam(\vec h) = \Lam(\vec h)$, \eqref{eq:HB_lin_op1}, \eqref{eq:HB_lin_op2}, we obtain  
\beq\label{eq:HB_lin_op3}
    \ang{\vec F_* , \msr{L}^* \vec H} _{L ^2 (0, T; \cEAbla ^k)}
    = \ang{\vec f, \vec H} _{L ^2 (0, T; \cEAbla ^k)} + \ang{\vec F _0, \vec H (0)} _{\cEAbla ^k}, \quad \forall \vec H \, \in \mathbb H_0.
\eeq

Since $\vec F _*$ may be outside the domain of $\msr{L}$, we cannot use \eqref{eq:HB_dual_iden} to show $\msr{L} \vec F_* = \vec f$ and $\vec F_*(0) = \vec F_0$ directly. Instead, we prove them by testing it in weaker space. 

\paragraph{Step 3: From $H ^k$ to $L ^2$}

The reason we cannot compare \eqref{eq:HB_dual_iden} and \eqref{eq:HB_lin_op3} is due to lack of regularity. Therefore, in this step we will recast them as $L ^2$ inner products, where integration by part can be justified.

Recall the weighted $L ^2 (X, V)$ space $\cYb$ \eqref{def: cYe} defined by
\begin{align*}
    \| f \| _{\cYb} = \| \ang X ^\f\etab2 f \| _{L ^2 (\R ^6)}.
\end{align*}
Let us relate the $\cEAbl ^k$ space and this $L ^2$ space. Recall the weighted operator $D^{\al, \b}$ \eqref{def: Dab}. We define its adjoint operator in $\cYb$ as 
\[
    (D^{\al, \b}) ^\dagger f \teq (-1)^{|\al| + |\b|} \ang X ^{-\etab} \pa_X^{\al} \pa_V^{\b} (\ang X ^\etab \vp_1^{|\al|} \cs^{|\b|} f).
\]
By definition of the $\cEbl^k,\cAbl^k$ norms in \eqref{def: cAel}, 
\eqref{def: cAel}, and the $\aaa$-weighted norms and inner product in \eqref{def:fix_norm:a}, 
for any  $\vec F \in \cEAbla^k, \vec H \in \cJ(\R^6)$, 
using integration by parts, we have 
\begin{align}\label{eq:HB_dual_inner}
    & \la \vec F, \vec H \ra _{\cEAbla ^k} = \la \vec F, D_{L^2} \vec H \ra _{\cYb}, \qquad \text{ where }  && \\
    & (D_{L^2} \vec H) _{\mw{exp}} = \sum_{0< |\al| + |\b| \leq k}
    c_{\al, \b} (D^{\al, \b})^\dagger (D^{\al, \b} \Hexp )
    + m_1(\vc)   \Hexp , & 
    m_1(\vc) &= \sum_{i\leq k} c _i \ang \vc ^{i \ell}, \nn  \\
    & (D_{L^2} \vec H) _{\mw{alg}} = \sum_{0< |\al| + |\b| \leq k}
    d_{\al, \b} (D^{\al, \b})^\dagger (\la \vc \ra^{\ell} D^{\al, \b} \Halg )
    + m_2(\vc) \Halg , &
    m_2(\vc) &= \sum_{i\leq k} d_i \ang \vc ^{(i+1) \ell}  \nn , 
\end{align}
for some constants $c_{\al, \b}, d_{\al, \b}, c_i, d_i \geq 0$ depending on the choice of weight $\aaa$, with nonzero top-order coefficient $c_{\al, \b} > 0, d_{\al, \b} > 0$ for $|\al| + |\b| = k$ and $c_k, d_k >0$. In particular, $D_{L^2}$ is a $2k$-order linear elliptic operator. We claim that  the operator $D_{L^2}$ is a bijection from $(\cJ(\R^6))^2 \to (\cJ(\R^6))^2$, 
and defer its proof to  \hyperref[para:HB_step3]{Step~5}. 

Now we show the $L ^2$ version of \eqref{eq:HB_dual_iden}. Similar to \eqref{eq:HB_dual_Lea} and \eqref{eq:HB_dual_s}, we introduce the adjoint operator 
in the $X$-weighted space $\cYb$:
\begin{align}\label{eq:HB_dual_L2_Lea}
\la  \vec G, \Lea^\dagger \vec H \ra_{\cYb}
&= \la \Lea \vec G,   \vec H \ra_{\cYb}, \quad \forall \, \vec G, \, \Lea \vec G \in  \cYb , 
\quad \vec H \in \mathbb{H}, 
&
\msr{L}^\dagger &\teq -\pa_s - \Lea^\dagger.
\end{align}
By definition, if $\vec F, \pa _s \vec F, \Lea \vec F \in L ^2 (0, T _k; \cY_{\etab, -4})$ and $\vec H \in \mathbb H _0$, then using $\vec H(T) = 0$, we have 
\begin{align*}
    \ang{\vec F, \msr{L}^\dag \vec H} _{ L^2(0, T_k; \cYb)}
    - \la \msr{L} \vec F,   \vec H \ra_{ L^2(0, T_k; \cYb) }
    & =  \la \vec F, - \pa_s \vec H  \ra_{ L^2(0, T_k; \cYb) }
    - \la \pa_s \vec F,   \vec H \ra_{ L^2(0, T_k; \cYb) } \\
    & = - \int_0^{T_k} \dds \la \vec F(s), \vec H(s) \ra_{\cYb(\R^6)} \ds = \la \vec F(0), \vec H(0) 
    \ra_{\cYb}
\end{align*}
\begin{align}
    \implies \ang{\vec F, \msr{L}^\dag \vec H} _{ L^2(0, T_k; \cYb)} &= \la \msr{L} \vec F,   \vec H \ra_{ L^2(0, T_k; \cYb) }
    + \la \vec F(0), \vec H(0) 
    \ra_{\cYb}.
    \label{eq:HB_dual_L2}
\end{align}

Now let us derive the $L ^2$ version of \eqref{eq:HB_lin_op3} using approximation. Recall from \eqref{eq:HB_lin_op2}: $\vec F_* \in L^2(0, T_k; \cEAbla^k) $. We approximate $\vec F_*$ by $\vec F_n \in \mathbb{H}$ with $\vec F_n \to \vec F_*$ in $L^2(0, T_k; \cEAbla^k)$. For any $\vec H \in \mathbb{H}_0$, we get $D_{L^2} \vec H \in \mathbb{H} _0$, since the weights are smooth and bounded. Using the identities \eqref{eq:HB_dual_iden}, and then \eqref{eq:HB_dual_inner}, 
\eqref{eq:HB_dual_L2} with $\vec H \rsa D_{L^2} \vec H$, we have 
\beq\label{eq:HB_dual_Hk_L2}
\bal
    \la \vec F _n, \msr{L}^* \vec H \ra_{ L^2(0, T_k; \cEAbla^k) }
    & =  \la   \msr{L}  \vec F _n, \vec H \ra_{ L^2(0, T_k; \cEAbla^k) }
    + \la \vec F _n (0), \vec H(0) \ra_{\cEAbla^k} \\
    & = \la   \msr{L}  \vec F _n,  D_{L^2} \vec H \ra_{ L^2(0, T_k;\cYb) }
    + \la \vec F _n (0), D_{L^2} \vec H(0) \ra _{\cYb} \\
    & = \la \vec F _n,  \msr{L}^\dag D_{L^2} \vec H \ra_{ L^2(0, T_k; \cYb) }.
\eal
\eeq
Since $\vec H \in \mb H_0$, using the definition of $\Lea^*$ in  \eqref{eq:HB_dual_Lea} and duality, it is not difficult to show that $\msr{L} ^* \vec H \in  L^2(0, T_k; \cEAbla^k)$ and $\msr L ^\dag D_{L^2} \vec H \in C^{\infty}([0, T_k]; \cJ(\R^6))$. Taking $n \to \infty$, we get 
\[
    \la  \vec F_*, \msr{L}^* \vec H \ra_{ L^2(0, T_k; \cEAbla^k) }
    = \la \vec F_*,  \msr{L}^\dag D_{L^2} \vec H \ra_{ L^2(0, T_k; \cYb) }, 
    \quad \forall \, \vec H \in \mb H_0.
\]
Combined with \eqref{eq:HB_lin_op3}, 
we further derived
\[
\bal
\la \vec F_*,  \msr{L}^\dag D_{L^2} \vec H \ra_{ L^2(0, T_k; \cYb) } 
& =  \la  \vec F_*, \msr{L}^* \vec H \ra_{ L^2(0, T_k; \cEAbla^k) } \\
&=  \ang{ \vec f, \vec H }_{L ^2 (0, T; \cEAbla ^k)} + \ang{\vec F _0, \vec H (0) } _{\cEAbla ^k} \\
& = \ang{\vec f, D_{L^2} \vec H }_{L ^2 (0, T; \cYb)} + \ang{\vec F _0,  D_{L^2}\vec H (0)} _{  \cYb }.
\eal 
\]
This is true for any $\vec H \in \mb H _0$. Since $D_{L^2}$ is a bijection $\mb H _0 \to \mb H _0$ by \hyperref[para:HB_step3]{Step~5}, replacing $D_{L^2} \vec H$ by $\vec H \in \mb H$ in the above identity, we finally proved 
\beq\label{eq:HB_dual_L2_iden2}
\bal
\la \vec F_*,  \msr{L}^\dag \vec H \ra_{ L^2(0, T_k; \cYb) } 
& = \la  \vec f, \vec H \ra_{L^2 (0, T;  \cYb)} + \la \vec F_0,  \vec H (0) \ra_{\cYb} 
,\quad \forall \vec H \, \in \mathbb H_0 , \\
\eal 
\eeq

Our next step is to compare \eqref{eq:HB_dual_L2} and \eqref{eq:HB_dual_L2_iden2}.

\paragraph{Step 4: Verification of the solution}

To apply \eqref{eq:HB_dual_L2} to $\vec F _*$ we need enough regularity. Instead of $L ^2 (0, T _k; \cYb)$, in the following we will show $\vec F _*, \pa _s \vec F _*, \Lea \vec F _* \in L ^2 (0, T _k; \cY _{\etab, -4})$, which will suffice, since $\vec H, \pa _s \vec H, \Lea ^\dag \vec H \in L ^2 (0, T _k; \cY _{\etab, 4})$ for $H \in \mb H _0$.

Firstly, $\vec F_* \in L^2( 0, T_k ; \cEAbl^k) \subset L^2(0, T_k; \cY_{\etab, -4})$, as $k \ge 0$ and $\ell > 0 > -4$.

Next, to show $\Lea \vec F _* \in L ^2 (0, T _k; \cY _{\etab, -4})$, we need to prove 
\beq\label{eq:HB_dual_L2_Lea_bd}
    \|\la - \Lea \vec F, \vec H \ra_{ L^2(0, T_k; \cYb)  } \|
    \les \| \vec F \|_{L^2( 0 , T_k; \cEAbl^k)}  \|  \vec H  \|_{L^2( 0 , T_k; \cY _{\etab,4})}.
\eeq
for general $\vec F, \vec H$. We only focus on two typical terms in $\Lea$: $\cN( \Gexp, \cdot)$ and the transport terms 
$V \cdot \na_x$ in $\cT$. For the transport term, using $|V \cdot \na _X \vec F| \les \cs \ang \vc \ang X ^{-1} |D ^1 \vec F| \les \ang \vc ^\ell |D ^1 \vec F|$, we bound 
\[
    |\la V \cdot  \na_X \vec F, \vec H \ra_{ L^2(0, T_k; \cYb)} |
    \les  \|  \vec F \|_{L^2(0, T_k; \cEAbl ^k)}  
    \|  \vec H  \|_{ L^2(0, T_k; \cYb)}.
\]
For the nonlinear term, using Lemma \ref{lem: dabN}, $\cs, \es \asymp_{k, T_k} 1$, $\ang \vc \asymp_{k, T_k} \ang V$, 
\eqref{convert:Triple-L2}, 
and $\g + \nu \leq 4$, we bound 
\[
\bal
&|\la \cN( \Gexp, \Fexp ), \Hexp \ra_{ V }| 
= | \la  (1-\D_V) \cN( \Gexp, \Fexp ) , (1-\D_V)^{-1}  \Hexp \ra_{  V } | \\
& \qquad \les \sum_{|\b| \leq 2}  \cs^{-|\b|}
| \la \cs^{|\b|} \pa_V^{\b} \cN( \Gexp,  \Fexp ) ,  (1-\D_V)^{-1}  \Hexp \ra_{  V } | \\
& \qquad  \les_{k, \e_0} 
\|   (1-\D_V)^{-1}  \Hexp \|_{\cM}
( \| D^{\leq 2} \Fexp  \|_{L^2_{\g + \nu}} + 
\| D^{\leq 2} \Fexp \|_{\cM} ) 
( \| D^{\leq 2} \Gexp \|_{L^2_{\g + \nu}} + 
\| D^{\leq 2} \Gexp \|_{\cM} ) \\
& \qquad  \les_{k, T_k} \| \Hexp \|_{L^2_4(V)}  
\| \Fexp \|_{H^3_4(V)} 
\| \Gexp \|_{H^3_4(V)} .
\eal
\]
Using the embedding \eqref{eq:linf_Y_point:b} in Lemma \ref{lem:prod} with  
$\eta = \etab$, $\etab + d = 6(r-1) > 0$,  $3+ d < k$, and integrating over $X \in \R^3$ and $s \in [0, T_k]$, we bound 
\[
\bal
 |\la \cN( \Gexp, \Fexp ), \Hexp \ra_{ L^2( 0, T_k; \cYb) }|
 & \les \int_0^{T_k} \ang X^{\etab} \| \ang \vc^2 \Hexp \|_{L^2(V)}  
\| \Fexp \|_{H^3_4(V)} 
\| \Gexp \|_{H^3_4(V)} \ds \dX  \\
& \les \| \ang \vc^2  \vec H \|_{L^2(0, T_k; \cYb)}  
\| \vec F \|_{ L^2( 0, T_k ; \cEAbl^k)}
\| \vec G \|_{L^{\infty}(0, T_k; \cEAbl^k )} .
\eal 
\] 
Other terms are bounded similarly following the proof of Lemma \ref{lem:LWP_EE_Hk} 
and using the higher regularity of $\vec F$. We prove \eqref{eq:HB_dual_L2_Lea_bd}. 

Lastly, we show that $\pa_s F _* \in L^2(0, T_k; \cY _{\etab, -4})$ using duality. We choose $\vec H \in C^{\infty}([0, T]; \cJ(\R^6) )$ with $\vec H(0) , \vec H(T) \equiv 0$, which is dense in $L^2((0, T_k); \cY_{\etab, 4})$. Using \eqref{eq:HB_dual_L2_iden2}, we get
\begin{align*}
    \ang{\vec F _*, -\pa _s \vec H} _{L ^2 (0, T _k; \cYb)} &= \ang{\vec F _*, \msr L ^\dag \vec H} _{L ^2 (0, T _k; \cYb)} + \ang{\vec F _*, \Lea ^\dag \vec H} _{L ^2 (0, T _k; \cYb)} \\
    &= \ang{\vec f, \vec H} _{L^2 (0, T _k; \cYb)} + \ang{\Lea \vec F _*, \vec H} _{L ^2 (0, T _k; \cYb)}
\end{align*}
The second inner product is bounded using \eqref{eq:HB_dual_L2_Lea_bd}. For the forcing term, 
using \eqref{eq:LWP_f_bound_L2}, we have 
\begin{align*}
    | \la  \vec f, \vec H \ra_{L^2 (0, T _k; \cYb)} | 
    \les_{T_k,\e_0} 
    ( 1 + \| \vec G  \|_{ L^2 (0, T_k; \cY_{\etab, 12} )} ) 
    \| \vec H  \|_{ L^2 (0, T_k; \cYb)}
    \les_{ T_k, \e_0} 
    (1 + \| \vec G \|_{ L^2 (0, T_k; \cEAbl^k)} )
    \| \vec H  \|_{ L^2 (0, T_k; \cY _{\etab, 4})}.
\end{align*}

Combined we prove 
\[
    |\la  \vec F_*, \pa_s \vec H \ra_{L^2(0, T_k; \cYb)}|
    \les_{T_k, \e_0}  (\| \vec F_* \|_{L^2( 0 , T_k; \cEAbl^k)}
    +    1 + \| \vec G \|_{ L^2 (0, T_k; \cEAbl^k)} ) \| \vec H  \|_{L^2( 0 , T_k; \cY_{\etab, 4})} .
\]
By duality, we have $\pa_s \vec F_* \in L^2( 0 , T_k; \cY_{\etab, -4})$. 

Now with sufficient regularity, \eqref{eq:HB_dual_L2} holds for $\vec F _*$. 
Combining with \eqref{eq:HB_dual_L2_iden2}, we obtain
\[
\bal
& \la \msr L \vec F_*, \vec H \ra_{ L^2(0, T_k; \cYb) }  
+ \la \vec F_*(0), \vec H(0) 
\ra_{\cYb}  = \la  \vec f, \vec H \ra_{L^2 (0, T_k; \cYb)} + \la \vec F_0,  \vec H (0) \ra_{\cYb} 
,\quad \forall \vec H \, \in \mb H_0 . \\
\eal
\]
By taking $\vec H \in \mb H_0$ with $\vec H_0(0) = 0$, we prove $\msr L \vec F_* = \vec f$. 
Then by choosing $\vec H \in \mb H_0$, we further obtain $\vec F _* (0) = \vec F_0$. 

Regularizing this solution $\vec F_*$ and using energy estimate similar to that in Proposition \ref{prop:LWP_EE}, we further prove $\vec F \in \bbJ_{ \ell, T_k}^k$. We have now prove the existence of linear solution in Proposition \ref{prop:Hahn}.

\paragraph{Step 5: Isomorphism of $D_{L^2}$ on $(\cJ(\R^6))^2$ }
\label{para:HB_step3}

Clearly, $D_{L^2}$ defined in \eqref{eq:HB_dual_inner} maps $\cJ(\R^6) \to \cJ(\R^6)$. Below, we prove that for any $ \vec G= (\Gexp, \Galg) \in (\cJ(\R^6))^2$, there exists a unique $\vec H \in (\cJ(\R^6))^2$ such that $D_{L^2} \vec H = \vec G$. Consider the linear functional on $\cEAbla^k$
\[
m(f) \teq  \la \vec G, \vec f \ra_{\cYb} \implies  |m(\vec f)| \leq \| \vec G \|_{\cYb} \| \vec f \|_{\cYb}
\les \| \vec G \|_{\cYb} \| \vec f \|_{\cEAbla^k}  .
\]
By Riesz representation, we obtain a unique $\vec H \in \cEAbla^k$ such that 
\[
\la \vec H, \vec f \ra_{\cEAbla^k}  = m(\vec f) = \la \vec G, \vec f \ra_{\cYb(\R^6)}, \quad \forall \vec f \in \cEAbla^k \, .
\]

Using \eqref{eq:HB_dual_inner}, we obtain $D_{L^2} \vec H = \vec G$ and $\vec H \in \cEAbla^k$. Since $\vec G \in (\cJ(\R^6))^2$ is $C^{\infty}$, $\vec H \in \cEAbla^k \subset\cYb$,  and $D_{L^2}$ is an $2k$-th order elliptic operator with $C^{\infty}$ coefficients $\vp_1(X) \asymp \ang X, \cs \asymp 1$,  using \cite[Theorem 6.5]{agmon2010lectures}, we obtain $\vec H \in C^{\infty}$. Next, we further prove $\vec H \in \cEAbn^m, \forall n, m \geq 0$.

We focus on proving $\Hexp \in \cE_{ \etab, n}^m$. The case of $\Halg$ is similar. Below, we simplify $H_1 = \Hexp, G_1 = \Gexp$. We first prove $H_1 \in \cE_{\etab, N}$ for any $N \geq 0$. Note that we have $H_1 \in \cEbl^k\subset \cE_{\etab, k \ell}$.  Using \eqref{eq:HB_dual_inner}, $D_{L^2} H_1 = G_1$, performing $L^2$-estimates with $V$-weight $\ang \vc ^{N}$,  and using integration by parts, we obtain
\begin{align}\label{eq:HB_biject_I}
    I & \teq\int \ang X^{\etab} \ang \vc ^{N}   G_1 \cdot  H_1 \dX \dV = \int  \ang X^{\etab} \ang \vc ^{ N}    D_{L^2} H_1  \cdot  H_1   \dX \dV \\
    & \geq \udb{C_k %
    \int  \ang X^{\etab} \ang \vc ^{ N}    (  |D^{k} H_1|^2 
    + m_1(\vc)  | H_1|^2
    )  \dX \dV} _{I _1}
    - \udb{C_{2,k} \int \ang X^{\etab}  \ang \vc ^{ N}    |D^{\leq k -1} H_1| \cdot  |D^{\leq k } H_1|  \dX \dV} _{I _2}. \nn
\end{align}
Here, the lower order terms come from the derivatives acting on the coefficients, and we use 
\beq\label{eq:LWP_iso}
| D_X \vp_1| \les \vp_1 , \quad |D_X \ang X| \les \ang X,  
\quad  D_X \cs \les \cs,  \quad D_V \ang \vc \les 1. 
\eeq
by Lemmas \ref{lem:wg}, \ref{lem:profile}. Note that in the above $L^2$ estimates, the lowest order $m_1(\vc)$-term in \eqref{eq:HB_dual_inner} has the good sign and do not contribute to $I_2$
Since $m_1(\vc) \gtr \ang \vc^{k\ell}$ by \eqref{eq:HB_dual_inner},  we have 
\[ 
I_1 \geq  C_{I_1, k} ( \|  H_1 \|_{ \cY_{\etab, N + k \ell} }^2 + \| D^k H_1 \|_{ \cY_{\etab, N }}^2 )  , \quad C_{I_1, k} > 0.
\]
Using the interpolation Lemma \ref{lem:interpolate-Dk-g} with $N$ and $\ell =0$, 
for any $\ups >0$, we prove
\[
I_2 \leq C_{k, N} \| D^{\leq k-1} H_1 \|_{\cY_{\etab, N}} \|  D^{\leq k}H_1 \|_{ \cY_{\etab, N}} 
\leq  ( \ups \|  D^{ k}H_1 \|_{ \cY_{\etab, N}} + C_{k,  \ups}
\|  H_1 \|_{ \cY_{\etab, N}} ) 
(  \|  D^{ k}H_1 \|_{ \cY_{\etab, N}} + \|  H_1 \|_{ \cY_{\etab, N}} ) .
\]
By choosing $\ups$ small enough and using $\ang \vc ^N \leq C_{\upsilon} \ang \vc ^{k \ell} + \upsilon 
\ang \vc ^{k \ell + N} $ for any $\upsilon >0$, we prove 
\[
I_2 \leq \tf12 C_{I_1, k}  \|  D^{ k}H_1 \|^2_{ \cY_{\etab, N}} + C_k \| H_1 \|_{\cY_{\etab, N}}^2
\leq \tf12 I_1 + C_{k, N} \| H_1 \|_{\cY_{\etab, k \ell}}^2.
\]
Combining the above estimates, we prove 
\[
\| H_1 \|_{\cYb} \| G_1 \|_{\cY_{\etab, N} } \geq I
\geq I_1 - I_2 \geq \f12 I_1 -  C_k \| H_1 \|_{\cY_{\etab, k \ell}}^2
\geq C \|  H_1 \|_{ \cY_{\etab, N + k \ell }}^2 - C_N \| H_1 \|_{\cY_{\etab, k \ell}}^2.
\]
Since $H_1 \in \cY_{\etab, k \ell}$ and $G_1 \in \cY_{\etab, N}$ for any $N \geq 0$, we prove $H_1 \in \cY_{\etab, N + k \ell }$ for any $N > 0$. 

Next, we prove $H_1 \in \cE_{\etab, n}^m$ for any $m, n \geq 0$. It suffices to consider $m\geq k+1$. Similar to estimate \eqref{eq:HB_biject_I}, using \eqref{eq:HB_dual_inner}, $D_{L^2} H_1 = G_1$, performing weighted $H^{m-k}$ estimates, and using integration by parts, we obtain
\begin{align*}
& II \teq \sum_{|\al| + |\b| = m-k} \int  \ang X^{\etab} D ^{\al, \b} G_1 \cdot D ^{\al, \b} H_1  \dX \dV  
= \sum_{|\al| + |\b| = m-k} \int  \ang X^{\etab}  (D ^{\al, \b} D_{L^2} H_1 ) \cdot D ^{\al, \b} H_1 \dX \dV \\
& \geq \udb{C_k \sum_{\substack{|\al| + |\b| = m-k \\ |\al'| + |\b'| = k}}  
\int  \ang X^{\etab}   |D^{(\al + \al', \b + \b')} H_1|^2 \dX \dV} _{II _1}
- \udb{C_2 \int \ang X^{\etab} (1 + m_1(\vc)) |D^{\leq m-1} H_1| \cdot  |D^{\leq m} H_1|  \dX \dV} _{II _2}.
\end{align*}
The lower order terms $II_2$ come from the derivatives acting on the coefficients, and we 
 use  \eqref{eq:LWP_iso}. We have 
 \[
II_1 \geq C_{II_1, k} \| D^m H_1 \|_{\cYb}^2 
 \]
For $II_2$, using Cauchy-Schwarz and interpolation Lemma \ref{lem:interpolate-Dk-g} and $H_1 \in \cY_{\etab, N}$ for any $N >0$, we prove
\begin{align*}
II_2 \les \| D^{\leq m-1} H_1  \|_{\cY_{\etab, 2 k \ell} } \| D^{\leq m} \|_{\cYb} 
&\les  ( \ups  \| D^{m} H_1 \|_{\cYb} 
+ C_\ups \|  H_1 \|_{ \cY_{\etab, 2 m k \ell} }  ) 
(   \| D^{m} H_1 \|_{\cYb} 
+  \|  H_1 \|_{\cYb}  ) \\
&\leq \tf12 II_1 + C \| H_1 \|^2_{\cY _{\etab, 2m k \ell}}.
\end{align*}

Combining the above estimates, we prove 
\[
\| G_1 \|_{\cYb^{m-n}} \| H_1 \|_{\cYb^{m-n}} \geq \tf12 II_1 - C_2 \| H_1 \|^2_{\cY _{\etab, 2m k \ell}} 
\geq C_k  \| D^m H_1 \|_{\cYb}^2  - C_2 \| H_1 \|^2_{\cY_{\etab, 2m k \ell} }.
\]
Since $H_1 \in \cY_{\etab, N}$ for any $N \geq 0$, applying interpolation Lemma \ref{lem:interpolate-Dk-g}: $\| H_1 \|_{\cEb^{m-n}} \leq \ups \| H_1 \|_{\cEb^{m}} + C_\ups \| H_1 \|_{\cYb}$ with a small $\ups >0$, we prove $H_1 \in \cEb^m$ for any $m \geq 0$. Intepolating $H_1 \in \cEb^m, \cY_{\etab, N}$ for any $m\geq 0, N \geq 0$, we obtain $H_1 \in \cE_{\etab, n}^m, \forall m, n\geq 0$. Thus 
$H_1 \in \cJ(\R^6)$ \eqref{eq:HB_test_cJ}. The same estimates  yield $ \Halg
\in \cJ(\R^6)$. 

Taking $\pa_s$, we obtain 
\[
\pa_s G_1 =  \pa_s (D_{L^2} H_1 )= D_{L^2} \pa_s H_1 + \cR,
\]
where $\pa_s$ falls on the coefficients in $D_{L^2}$ in the $\cR$-term. Since $|\pa_s \cs | \les 1 \les \cs$, by definition of $D_{L^2}$ in \eqref{eq:HB_dual_inner} and $H_1 \in \cJ(\R^6) $, we prove $\cR \in \cJ(\R^6)$. Thus, applying the above estimates again, we obtain $\pa_s H_1 \in \cJ(\R^6)$. Repeating the estimates, we prove $H_1 = \Hexp \in C^{\infty}([0, T_k]; \cJ(\R^6))$. After a similar argument for $\Halg$, we prove that 
$D_{L^2}$ is a bijection.

    \paragraph{Proof of uniqueness}

    To show the solution to \eqref{eq:fix_system_vec} is unique, we need to show the homogeneous equation 
    \begin{align*}
        \pa _s \vec H = \Lea \vec H, \qquad \vec H (s = 0) = 0 \, ,
    \end{align*}
    has only zero solution. Let us prove uniqueness in $\cEAbl ^\kkl$, which also implies uniqueness of solution in the regularity class 
    $ \cEAbla^k = \cEAbl^k \supset  \cEAbl^\kkl $. 
Since $\pa_s \vec H = \Lea \vec H$, by definition  \eqref{eq:LWP_inner:cR}, we have $\cR_{\kkl, 0}(\vec H) =0$. 
    Using \eqref{eq:L_inner_kl} with $\qqq=0$ and $\vec F = \vec H$, we have 
    \begin{align*}
        \f12 \dds E _\kkl (\vec H) - \f{C}\es (1 + \cD _\kkl (\vec G)) E _\kkl (\vec H) 
        +\f{25}{36} \f1\es \cD _\kkl (\vec H) \le 0.
    \end{align*}
  Since $\vec G \in \bbJ_{\ell, T_k}^{\kkl}$, for any $s \leq T_k$,  Gr\"onwall inequality implies 
    \begin{align*}
        \f12 E _\kkl (\vec H (s)) +\f{25}{36} \int _0 ^s \f1{\e _\tau} \cD _\kkl (\vec H (\tau)) \upd \tau \le \f12 E _\kkl (\vec H (0)) \exp \left(
            \int _0 ^s \f{2 C}{\e _\tau} (1 + \cD _\kkl (\vec G (\tau)) \upd \tau
        \right) = 0,
    \end{align*}
    because $\vec H (0) = 0$. Therefore $\vec H (s) \equiv 0$ and the solution to \eqref{eq:fix_system_vec} must be unique. 
\end{proof}

\subsection{Local existence, continuation criterion, 
and Gaussian lower bound}\label{sec:LWP_proof}

In this section, we construct solution to the nonlinear equation 
and prove Theorem \ref{thm:LWP} and Proposition \ref{prop:LWP_Boltzmann}

\subsubsection{Local existence}\label{sec:main_LWP}
 We fix $k\geq \kkl$ and initial data with 
\[
    E _\kkl(\vec F _\iin) < \tf12 \ze_3^2, \quad E _k (\vec F _\iin) < \infty.
\]
as in \eqref{eq:LWP_ass_IC}. We define  
\[
    \Om_k \teq \bigcap _{i = \kkl} ^k B (\bbJ _{\ell, T _k}^i, R_i),
\]
where $T _k$ in \eqref{def:fix_Tk}, and  $R_k$ in \eqref{def:fix_Rk}.  Here, we use the \emph{same} time interval $T_k$ for both 
energy ball.

We choose $\vec F_0 \equiv 0$ and then construct $\vec F_n = \TTs \vec F_{n-1}, n \geq 1$. By Proposition \ref{prop:Hahn}, we obtain $\vec F_n \in \Om_k$. Using the contraction \eqref{eq:LWP_contr}, for $n\geq 1$, we obtain
\[
\| \vec F_{n+1} - \vec F_n \|_{ \bbJ_{ \ell, T}^{\kkl-1} }
=  \| \TTs \vec F_{n} -\TTs \vec F_{n-1} \|_{ \bbJ_{ \ell, T}^{\kkl-1} }
\leq \tf12 \| \vec F_{n} - \vec F_{n-1} \|_{ \bbJ_{ \ell, T}^{\kkl-1} }.
\]
Thus $\{\vec F_n \}_{n \geq 1}$ is a Cauchy sequence in $\bbJ_{\ell, T}^{\kkl-1}$. 
Since $\bbJ_{\ell, T}^{\kkl-1}$ is complete, we obtain $\vec F_n \to \vec F_{\infty} \in \bbJ_{\ell, T}^{\kkl-1}$. Using the uniform boundedness: $\vec F_n \in \Om_k, \forall n \geq 1$, and then standard weak compactness, we obtain 
\[
\bal
\vec F_n & \to \vec F_{\infty} \in L^{\infty} ([0, T _k], \cEbl ^k) && \mw{weakly}^*, \\
\vec F_n & \to \vec F_{\infty} \in L^2 ([0, T], \cELbl ^k) && \mw{weakly} .
\eal 
\]
Using lower semi-continuity, we further prove $\vec F_{\infty} \in \Om_k$. 
Using the contraction estimates in \eqref{eq:LWP_contr} again,
$\vec F_{n+1} = \TTs \vec F_n$ for any $n \geq 1$ and taking $n\to \infty$, we prove 
$\vec F_{\infty} = \TTs \vec F_{\infty}$. Thus, $\vec F_{\infty} \in \Om_k$ solves the equation.

Using the contraction estimates in \eqref{eq:LWP_contr} again and choose $k = \kkl$ in the above argument, we prove the  uniqueness of solution in the class 
$\Om_{\kkl} =  B(\bbJ_{ \ell,   T_k}^\kkl , \ze_2) \supset \Om_k$.

\subsubsection{Gaussian lower bound for Boltzmann equation}\label{sec:Gauss_lower1}
When $\ggg =0$, we derive system \eqref{eq:full_solu}  from \eqref{eq:fix_system}. 
In the fixed point iteration, we have $ \vec F_n = 
 \TTs \vec F_{n-1}$, and $\vec F_i$ solves \eqref{eq:full_solu} with $\vec G = \vec F_{i-1}$. Consider 
\[
f_{B, n}(t, x, v) \teq F_{B,n}(s, X, V) 
 \teq \cM + \cs^{-3/2} F_{\mf{alg}, n} + \cMM^{1/2} F_{\mf{exp}, n} ,
\]
with the same initial data $f_B(0, x, v) = F_B(0, X, V)$ satisfying the Gaussian lower bound 
\eqref{eq:Gauss_lower_IC} for some $c_0 > 0, c_1 >0$:
\beq 
 f_B(0, x, v) \geq c_0 \exp( -c_1 |v|^2).
\eeq 

We use induction to prove $F_{B,n}(s) \geq 0$ and that it satisfies a Gaussian lower bound. 
Since $\vec F_0 \equiv 0$, we have $F_{B,0}(s) = \cM \geq 0$. 
Suppose that $ F_{B, n-1}(s) \geq 0$ for $n \geq 1$. 
 Since the sequence satisfies $\vec F_n \in B( \bbJ_{ \ell, T_\kkl}^\kkl, \ze_2)$ 
 for any $i \geq 0$,  
 and since $ \ze_2 \leq \ze_0$, the assumption in Lemma \ref{lem:non-negative}
 holds for $\vec G = \vec F_{n -1}$. 
 Since the initial data satisfies $F_B(0) = f_B(0) \geq 0$, using Lemma \ref{lem:non-negative}, 
 we obtain $ F_{B, n}(s)  \geq 0$ for $s \in [0, T_\kkl]$. 
  Since $\ze_2 < \ze_{B, 2}$ with $\ze_{B,2}$ chosen in Lemma \ref{lem:barrier_cond_verify}, 
 using  Lemma \ref{lem:barrier_cond_verify}, 
 we obtain conditions \eqref{eq:barrier_ass:a}, \eqref{eq:barrier_ass:b} for 
 $ g=  f_{B, n-1}$ on $[0, T_\kkl ]$. Moreover, 
 since  $\vec F_n \in  B( \bbJ_{\ell, T_\kkl}^\kkl, \ze_2 ), F_{B, n}(s) \geq 0$, 
 and  \eqref{eq:linf_Y_point} implies  the condition \eqref{eq:barrier_ass:c} for $f_{B,n}$, 
 applying Lemma \ref{lem:Gaussian}, we obtain
 \[
 f_{B, n}(t, x, v) \geq  c_0  e^{- m_{T_\kkl} t} \exp( - R_{T_\kkl} |v|^2) ,\quad 
 t \in [0, 1-e^{-T_\kkl}] , \ x,  v \in \R^3 \, , 
 \]
for some constant $m_{T_\kkl}, R_{T_\kkl} > 0$.  Taking $n \to \infty$ and using the  pointwise convergence 
 $f_{B, n}(s) \to f_B(s)$ as $n\to \infty$, we prove the above Gaussian lower 
bound for the physical solution $f_B = g_B$ to \eqref{eq:full_solu} on $[0, 1- e^{-T_\kkl}]$.

\subsubsection{Continuation criterion}

In this section, we prove the continuation criterion \eqref{eq:LWP_blowup}. Fix $k\geq \kkl$. If 
\beq\label{eq:LWP_blowup2}
 \sup_{ s \in [0, T_*) } E_\kkl(\vec F(s))^{1/2} < \ze _3 \, ,
\eeq
we show that the solution to \eqref{eq:non_fix_recall} can be extended in $\bbJ _{\ell, T_2} ^k$ for some $T_2 > T_*$.

Suppose \eqref{eq:LWP_blowup2} holds true. Firstly, we show that $\vec F \in \bbJ_{\ell, T_*}^{k}$. Condition \eqref{eq:LWP_blowup2} implies that $\vec G = \vec F$ satisfies assumption \eqref{eq:LWP_EE_ass1}. Since the solution $\vec F$ satisfies the energy estimates \eqref{eq:LWP_EE_H_kl} with $\vec G = \vec F$, we obtain
\begin{align*}
\f12 \dds E _\kkl (\vec F) + \f{13}{18 \es} \cD_\kkl (\vec F) &\leq \f{C_{\eqref{eq:LWP_EE_H_kl}}}{\es} \B( 
    E _{\kkl} (\vec F) \cD _\kkl (\vec F) + 
    E _\kkl (\vec F) \cD _{\kkl} (\vec F) + 
    E _\kkl (\vec F) + 
    E _\kkl (\vec F)
\B) \\
& \qquad + \es + \f1{6\es} \cD _\kkl (\vec F) + \f1{6\es} \cD _\kkl (\vec F),
\end{align*}
Using $E _\kkl(\vec F) < \ze_3 ^2 < \ze_2 ^2 < \f14 \ze_1 ^2$, the smallness assumption on $\ze_1$ \eqref{def:ze1}, we can absorb the $\cD_\kkl (\vec F)$-term on the RHS by that on the LHS and obtain
\[
\f{1}{2} \dds E_\kkl(\vec F)  + \f1{3 \es}  \cD_\kkl(\vec F) \leq \f{2 C_{ \eqref{eq:LWP_EE_H_kl}} }{\es}  E_\kkl(\vec F) + \es.
\]
Using Gr\"onwall's inequality, we get
\begin{align*}
    \f12 E_\kkl(\vec F (s)) + \f13 \int _0 ^s \f1{\e _\tau} \cD_\kkl(\vec F (\tau)) \upd \tau \le \left(\f12 E_\kkl(\vec F(0)) + s \e _0 \right) \expo{4 C_{ \eqref{eq:LWP_EE_H_kl}} s \es ^{-1}}.
\end{align*}
Thus we can bound
$\| \vec F\|_{\bbJ_{\ell, s}^\kkl}$ in terms of the initial data 
\beq\bal
\|\vec F\|_{\bbJ_{\ell, s}^\kkl} ^2 
& \le 3 \sup _{0 \le \tau \le s} \left\{ 
    \f12 E_\kkl(\vec F (\tau)) + \int_0^\tau \f1{3 \e_{\tau'}} \cD_\kkl(\vec F(\tau')) \upd \tau' 
\right\} \\
& \le 3 \expo{4 C_{ \eqref{eq:LWP_EE_H_kl}} s \es ^{-1}} \left(\f12 E_\kkl(\vec F(0)) + s \e _0 \right). 
\label{eq:cont_EE_kl}
\eal\eeq

Next, we bound the norm $\|\vec F\|_{\bbJ_{\ell, s} ^k} ^2$ inductively. Recall from \eqref{eq:LWP_EE_H_high} with $\vec G = \vec F$ and $\qqq = 1$, we have
\begin{align*}
    \f12 \dds E _k (\vec F) + \f{13}{18 \es} \cD_k (\vec F) & \leq \f{C_{\eqref{eq:LWP_EE_H_kl}}}{\es} \B( 
        E _\kkl (\vec F) \cD _k (\vec F) + 
        E _\kkl (\vec F) \cD _k (\vec F)
    \B) + \f{2 C _k}{\es} E _{k-1} (\vec F) \cD _{k-1} (\vec F)  + \f{C_k}{\es} E_k(\vec F)
    \\
    & \qquad + \es + \f{C_k}{\es} E_k(\vec F) + \f1{6 \es} \cD_k (\vec F) + \f1{6 \es} \cD_k (\vec F).
\end{align*}
Similar as before, we use $E _\kkl(\vec F) < \ze_1 ^2$ and the smallness assumption on $\ze_1$ \eqref{def:ze1} to absorb the $\cD _k (\vec F)$-term:
\begin{align*}
    \f12 \dds E _k (\vec F) + \f1{3 \es} \cD_k (\vec F) & \leq \f{2 C _k}{\es} E _{k-1} (\vec F) \cD _{k-1} (\vec F)
    + \f{2 C_k}{\es} E_k(\vec F) + \es.
\end{align*}
Gr\"onwall's inequality gives 
\begin{align*}
    & \f12 \dds E _k (\vec F (s)) + \int _0 ^s \f1{3 \es} \cD_k (\vec F (\tau)) \upd \tau \\
    & \qquad \le \left(
        \f12 E _k (\vec F (0)) + \int _0 ^s \f{2 C _k}{\e _\tau} E _{k-1} (\vec F (\tau)) \cD _{k-1} (\vec F (\tau)) + \e _\tau \upd \tau
    \right) \expo{4 C _k s \es ^{-1}} 
    \\
    & \qquad \le \left(
        \f12 E _k (\vec F (0)) + 2 C _k \| \vec F \| _{\bbJ _{\ell, s} ^{k - 1}} ^4 + s \e _0
    \right) 
    \expo{4 C _k s \es ^{-1}}.
\end{align*}
Taking supremum over $s$ on the LHS, and applying the above estimates inductively on $i = \kkl + 1, \kkl + 2 \dots$ instead of $k$ above, we establish uniform boundedness 
\beq\label{eq:cont_EE_k}
    \| \vec F \|_{\bbJ_{\ell, T_*}^{i}} ^2 \leq 3 \left(
        \f12 E_i (\vec F(0)) 
        + 2 C_i \| \vec F\|_{\bbJ_{\ell, s}^{i - 1}}^4 
        + T _*
    \right) \expo{4 C _k s \es ^{-1}} ,
\quad 
\forall \, \kkl+ 1\leq i \leq k .
\eeq
Since $\sup_{s_1 < T_*} E_k(\vec F (s _1) ) < \infty$ and $E_\kkl(\vec F(s_1)) < \ze_3$ for any $s_1 <  T_*$, we  apply the fixed-point construction in Section \ref{sec:main_LWP} with initial data $\vec F (s_1)$ and extend the solution in $ B (\bbJ _{\ell, I_T } ^\kkl, \ze_2) \cap B (\bbJ _{\ell, I_T } ^\kk, R)$ 
for some $R>0$ and life span $s \in I_T = [s_1, s_1 + T_k(\e_{s_1} ))$ with $T_k(\e_{s_1})
\gtrsim \e_{s_1}$  chosen in \eqref{def:fix_Tk} inductively. 
Moreover, the extension is unique in the class $B(\bbJ_{\ell, I_T }^\kkl, \ze_2)$. 
Note that we need to change $\e_0$ in \eqref{def:ze2}, \eqref{def:fix_Tk} to $\e_{s_1}$ due to the change of initial time.
Since 
\begin{align*}
    \lim_{s_1 \to (T _*)^- } s_1 + T _k (\e_{s_1}) >  T_*, 
\end{align*}
choosing $s_1$ close to $T_*$ enable us to extend the solution uniquely in the class $ B(\bbJ_{\ell, I_T }^\kkl, \ze_2) \cap  B(\bbJ_{\ell, I_T }^k, R)$ beyond $T_*$. We prove the continuation criterion (ii) in Theorem \ref{thm:LWP}.

\paragraph{Uniform local existence time }
The solution constructed in Section \ref{sec:main_LWP} exists in 
$\bbJ_{\ell, T}^{\kkl} \cap \bbJ_{\ell, T_k}^{k}$ with some $ 0< T_k \leq T$. 
From estimate \eqref{eq:cont_EE_kl}, for $E_\kkl(\vec F(0)) < \f12 \ze_3^2$, taking 
$T_C = \min \{\f{\ze _3 ^2}{16 \e _0}, T\}$ with $T$ from \eqref{def:ze2}, we get 
\beq
E_\kkl(\vec F(s)) 
\le \expo{4 C_{ \eqref{eq:LWP_EE_H_kl}} s \es ^{-1}} \left(E_\kkl(\vec F(0)) + 2 s \e _0 \right)
\leq \expo{1/324} \cdot \f58 \ze_3^2 < \ze_3^2, \quad \forall \, s \leq T_C.
 \label{eq:LWP_E_small}
\eeq
Indeed by \eqref{eq:cont_EE_kl}, we have
\begin{align*}
    \| \vec F \| _{\bbJ _{\ell, s} ^\kkl} ^2 \le \f32 \cdot \expo{1/324} \cdot \f58 \ze_3^2 < \ze_3^2.
\end{align*}
Thus, assumption \eqref{eq:LWP_blowup2} holds on $[0, T_C]$. Using the above continuation criterion and \eqref{eq:LWP_E_small}, we construct a solution uniquely in $B(\bbJ_{\ell, T_C}^{\kkl}, \ze_3) \cap \bbJ_{\ell, T_C}^{k}$ with time $T_C$ uniformly in $k$. By \eqref{def:ze2}, $\e_0 \le 1$,  and the choice of $T_C$, we get either $T_C = \f{\ze_3^2}{8\e_0} \gtrsim \e _0$, or $T_C = T < \f{\ze_3^2}{8\e_0}$ and
\[
T_C = T = \f19 \ze_2^2 \e_T \ge \f19 \ze_2^2 \e_0 \expn{- \f{\om \ze_3^2}{8\e_0}} \gtrsim \e _0.
\]

Combining the local existence in Section \ref{sec:main_LWP} and continuation criterion in this section, we prove result (i), (ii) in Theorem \ref{thm:LWP}.

\subsubsection{Uniqueness in a weaker class}\label{sec:unique_weaker}

We further show that the solution is unique in the class 
\begin{align*}
    \Om_T \teq \B\{ \vec F \in \bbJ_{\ell, T} ^\kkl: \sup_{s\in [0, T]} E_\kkl(\vec F(s)) \leq \ze ^2 _3 \B\} \, ,
\end{align*}
which is weaker than $B(\bbJ_{ \ell,   T}^\kkl , \ze_3)$. Here, we do not require smallness of the dissipation part $\cD_\kkl$ \eqref{eq:fix_norm} in $\Om_T$.

Suppose that $\vec F_1 , \vec F_2 \in \Om_T$ solves \eqref{eq:non_fix_recall}. Then we have $\vec F_i = \TTs \vec F_i$, $i = 1, 2$. Since $\int_0^T \f{1}{\es} \cD_\kkl(\vec F_i(s)) \ds < \infty$, we can partition $[0, T]$: $0=T_0 < T_1 <.. < T_n = T$ such that $\int_{T_{j-1}}^{T_j} \f{1}{\es} \cD_\kkl( F_i(s) ) \ds < \ze_3^2$. Since $2 \ze_3^2 < \ze_2^2/4$ by \eqref{def:ze2}, we get 
\[
\vec F_1, \vec F_2 \in B( \bbJ_{\ell, [T_{i-1} , T_i]  }^{\kkl}, \ze_2/2), \quad \vec F_1(0) = \vec F_2(0), 
\quad i \leq n.
\]
Applying the contraction estimate in \eqref{eq:LWP_contr}, we prove the uniqueness result in (iii). We complete the proof of Theorem \ref{thm:LWP}.

\subsubsection{Proof of Proposition \ref{prop:LWP_Boltzmann}}

In this section, we prove Proposition \ref{prop:LWP_Boltzmann} on the Local existence of Boltzmann equation and propagation of Gaussian lower bound.

    Consider 
    \[
    F_{B} = \cM + \cs^{-3/2} \Falg + \cMM^{1/2} \tFexp = \cM + \cs^{-3/2} G , \quad G = \Falg + \cM^{1/2} \Fexp \, , 
    \]
    with initial data  $F _\iin$ satisfying \eqref{eq:LWP_ass_IC} and $F_B(0, X, V) \geq 0$. Using Theorem \ref{thm:LWP} with $\ggg = 0$, we construct a local solution  $(\Fexp, \Falg) \in \bbJ_{\ell, T}^k$ to \eqref{eq:non_fix_recall} with $\ggg = 0$.  Moreover, the solution  
    satisfies \eqref{eq:LWP_thm_EE} and the continuation criterion \eqref{eq:LWP_blowup}.  The solution $(\Fexp, \Falg)$ to equation \eqref{eq:non_fix_recall} with $\ggg=0$ for $(\Fexp, \Falg)$ 
    gives rise to a solution to \eqref{eqn: self-similar-boltzmann} 
    with $F_B$. We obtain a local solution $F_B$ to \eqref{eqn: self-similar-boltzmann} with 
    $(\Fexp, \Falg) \in \bbJ_{\ell, T}^k$. 
    Using \eqref{eq:amplify} and under condition \eqref{eq:LWP_blowup}, we obtain  $\| G \|_{\cAbl^\kkl}
    \leq (1 + C_{\eqref{eq:amplify}} ) \ze_3$.   

Using the argument in Section \ref{sec:Gauss_lower1} with $c_0 = 0$,
we prove that the solution $F_B(t, X, V) \geq 0$. 

For initial data satisfying the Gaussian lower bound \eqref{eq:Gauss_lower_IC}, 
using the argument in Section \ref{sec:Gauss_lower1} with $c_0 > 0$,
we prove that the Gaussian lower bound \eqref{eq:Gauss_lower}. 

Under the continuation criterion \eqref{eq:LWP_blowup} on $[0, T_*)$, using Lemma \ref{lem:barrier_cond_verify} and the iterative construction in 
Section \ref{sec:main_LWP}, we extend these bounds on $[0, T_*)$. 
We prove results (i), (iii) of Proposition \ref{prop:LWP_Boltzmann}.

\paragraph{Uniqueness} 
\footnote{
The uniqueness of non-negative solution would follow by generalizing the argument 
in \cite{li2026local} from $x\in \mathbb{T}^3$ to $x \in \mathbb{R}^3$. 
For small $\ze_3$ and $E_\kkl(\vec F ) < \ze_3$, a direct calculation of
$F_B - \cM(\vc) = \cs^{-3/2} G_i$ implies the hydrodynamic bounds. 
For completeness, we sketch the uniqueness argument. 
}
Suppose that $F_{B, i}, i =1,2 $ are two solutions to \eqref{eqn: Boltzmann} 
from initial data $F_{\init}$ with
\[
F_{B, i} = \cM + \cs^{-3/2} G_i, \quad  G_i  \in \bbJ_{\cA, \ell, T}^\kkl , %
 \quad \| G_i \|_{\cAbl^\kkl} \leq (1 + C_{\eqref{eq:amplify}} ) \ze_3 < \f{1}{2 e} \ze_2 \,.
\]
where the $\bbJ_{\cA,\ell, T}$-norm is defined in \eqref{eq:fix_norm} without the $\Fexp$-component,
and use the definition of $\ze_3$ in \eqref{def:ze2} to obtain the last inequality. 
The uniqueness follows from estimates similar to the contraction estimates in 
Section \ref{sec:fix_contr} for $\Falg$ component.
Following Section \ref{sec:unique_weaker}, by decomposing
$[0, T]$ into finite many small time interval, we may assume 
$  G_i \in B_R(\bbJ_{\cA, \ell, T}^\kkl, \ze_2/2)$. %

The solution $\cs^{-3/2} G_i$ satisfies equation \eqref{eqn: hF}. Dividing the factor $\cs^{-3/2}$ and following the derivation in Section \ref{sec: exp-alg}, we obtain
\[
 (\pa_s + \cT+ \dc - \f32 \bcv) G_i = \f{1}{\es} ( \cB_1 + \cK_1) G_i 
 + \f{1}{\es} \cs^{-3/2} \cQ(G_i, G_i) - \cs^{-3/2} \RM,
\] 
Note that we have $\cB_1  g+ \cK_1 g = \cQ(\cM, g) + \cQ(g, \cM)$. 
The above equation is similar to the $\Falg$-equation 
in \eqref{eq:fix_system} with $\Galg = \Falg$ 
and $\Gexp \equiv 0, \tFm \equiv 0$. Here, we have the additional error term $\RM$ 
and a bounded operator $\cK_1$. The equation for $G_\D= G_2 - G_1$ reads 
\[
 (\pa_s + \cT+ \dc - \f32 \bcv) G_\D= \f{1}{\es} ( \cB_1 + \cK_1) G_\D 
 + \f{1}{\es} \cs^{-3/2} ( \cQ(G_1, G_\D) +  \cQ( G_\D, G_2)  ).
\]
In Section \ref{sec:fix_contr}, we have estimated the nonlinear terms 
in $\Falg$-equation separately. Since $ \| \cK_1 G_\D \|_{\cAbl^\kki} 
\leq C_{\cK_1}  \| G_\D \|_{\cAbl^\kki}$ by 
\eqref{eqn: Dk-cK} and $\cs \les 1$, following the contraction estimates in \eqref{eq:LWP_EE_contraction} and using $\ze_2$ chosen in \eqref{def:ze2}, we prove
\[
   \| \vec G_\D  \|_{\bbJ_{\cA, \ell, T} ^\kki}^2
    \le C_{\eqref{eq:LWP_EE_H_kl4}} \ze _2 ^2 \cdot C_{\eqref{eq:LWP_EE_H_kl2}} \expo{2 C_{\eqref{eq:LWP_EE_H_kl}} T \e_0 ^{-1} + C_{\cK_1} T \e_T^{-1} } \| \vec G _\D \| _{\bbJ _{\cA, \ell, T} ^\kki} ^2
    \leq \f14 e^{C_{\cK_1} T \e_T^{-1}}  \|  \vec G _\D  \| _{\bbJ _{\cA, \ell, T} ^\kki} ^2 \,.
\]
The additional linear growing factor $e^{C_{\cK_1} T \e_T^{-1}}$ comes from the estimate 
of $\cK_1$. By taking $T$ small enough and repeating the argument, we prove 
$G_\D \equiv 0$. 

We prove Item (ii) in Proposition \ref{prop:LWP_Boltzmann} 
and conclude the proof of Proposition \ref{prop:LWP_Boltzmann}.

\appendix

\section{Functional inequalities}\label{app:ineq}

In this appendix, we recall several interpolation inequalities 
from \cite{BCGJVY26} and develop new interpolation inequalities.

\begin{lemma}[Interpolation of sequence]\label{lem:basic_interp}
	Suppose that $ \{I_n\}_{n \geq 0} $ satisfies $I_n > 0$ for $n \geq 0$ and
	\beq\label{eq:basic_interp_ass}
	I_n \leq p_n (I_{n-1} I_{n+1})^{1/2} + q_n (I_{n-1} I_n)^{1/2}
	\eeq
	for any $ n \geq 1$, with some constants $p_n, q_n > 0$. Then for $n<m$, we have    
   \beq\label{eq:basis_interp}
 I_n \les_{n, m} I_m^{n/m} I_0^{1 - n/m} + I_0.
   \eeq
\end{lemma}

The above Lemma is proved in \cite[Lemma C.2]{chen2024Euler}. For completeness, we present the proof below. The result is trivial if $C(\e, n, m)$ depends on $I_0$. We will apply Lemma
\ref{lem:basic_interp} for $I_n$ being the norms of some functions. Then the constants $C(\e, n, m)$ will be independent of these functions.

\begin{proof}
    First, we show that for any $ n \geq 0$ and $\e>0$, there exists $C_{\e,n}>0$ depending
	on $\e, n, p_i, q_i$ with $ i\leq n$ but independent of $I_0$ such that
	\beq\label{eq:basic_interp_pf1}
	I_n \leq \e I_{n+1} + C_{\e,n} I_0.
	\eeq

	We prove~\eqref{eq:basic_interp_pf1} by induction on $n$. The base case $n=0$ is trivial, with $C_{\e,0}=1$.
	For the induction step, let $n\geq 1$. We use~\eqref{eq:basic_interp_ass}, the inductive hypothesis for $n-1$, and the Cauchy-Schwarz inequality, to conclude
	\[
		I_n \leq \e I_{n+1} + \tfrac{1}{2} I_n + C_{\e,n} I_{n-1}
		\leq \e I_{n+1} + \tfrac{3}{4} I_n + C_{\e,n} I_0,
	\]
	where $C_{\e, n]}$ depends on $p_i, q_i, i\leq n$. The above estimate concludes the proof of the induction step for~\eqref{eq:basic_interp_pf1}; thus, we have proven~\eqref{eq:basic_interp_pf1}.

Combining \eqref{eq:basic_interp_ass} and \eqref{eq:basic_interp_pf1} with $\e = 1$, we obtain
\[ 
I_n +I_0 \les_n (I_{n-1} +I_0)^{1/2}  ( I_{n+1} + I_0)^{1/2} .
\]
By estimating the sequence $\log( I_n + I_0)$, which is log-convex up to constant $C_n$, we prove 
\eqref{eq:basis_interp}.
\end{proof}

We have the following weighted interpolation estimates. 
\begin{lemma}\label{lem:interp_XV}
	Suppose that the weights $b(X) > 0, W( X, V) >0$ satisfy 
	\bseq\label{eq:assum_interp}
    \beq 
	|\pa_X b(X) | \les \la X \ra^{-1} b(X),
	\quad
	|\pa_V W(X, V) | \les_n b(X)^{-1} W(X, V), \quad | \pa_X W | \les \la X \ra^{-1} W,
	\eeq
	where as usual we let $\la y \ra = (1+ |y|^2)^{1/2}$.

	Let $\d_1 \in (0, 1], \d_2 \in \R$, and $\ell_0 ,\ell_1 \in \R, \ell_3 \geq 0$. For integers $n\geq 0$ and sufficiently smooth functions $f$ of $(X, V) \in \R^d \times \R^d$, we denote
    \beq
	\b_n \teq 2 n \d_1 + \d_2, \quad \tau_n \teq \ell_0 - \ell_3 n , \quad \forall n \geq 0. 
    \eeq 
    \eseq 
    and 
	\beq\label{eq:interp_I}
	I_{n, m} \teq \int |\na_X^n \na_V^m f(X, V) |^2 \la X \ra^{\b_n} b(X)^{2m + \ell_1} W( X,V)^{\tau_{m+n}}  \dV \dX,
	\quad
	\eeq

    	Then for any $m_1 < m_2, n \geq 0$, $n_1 < n_2, m \geq 0$, and $\nu > 0$, we have 
	\bseq\label{eq:interp_XV}
	\begin{align}
		I_{n, m_1} & \les_{n, m_1, m_2}  I_{n, m_2}^{m_1/m_2} I_{n,0}^{1- m_1/m_2} +  I_{n, 0}, \label{eq:interp_V_lem}
		\\
		I_{n_1, m} & \les_{n_1, n_2, m}  I_{n_2, m}^{n_1/n_2} I_{0,m}^{1- n_1/ n_2} +  I_{0, m}. \label{eq:interp_X}
	\end{align}

In particular, for any $ N_1 < N_2$, we have 
\begin{equation}\label{eq:interp_XV_c}
   J_{N_1} \les_{N_1, N_2}  J_{N_2}^{N_1/ N_2} I_0^{1 - N_1 / N_2} + I_0,  
   \quad  J_{N} := \sum_{n+m =N} I_{m, n}.
\end{equation}

\eseq
\end{lemma}

	We will apply the above Lemma with $b(X) = \cs(X)$, $W(X, V) = 1$ or $W(X, V) = \ang \vc$ defined in \eqref{eq:coer_coe}.

\begin{proof}
	Throughout the proof, all implicit constants depend on the index $(n, m)$ of $I_{n, m}$
	and on parameters $\d_1, \d_2$ and $d, \ell_0, \ell_1, \ell$.

	\paragraph{I: Proof of \eqref{eq:interp_V_lem}}

	Using integration by parts in $V$, we have
	\[
		\bal
		I_{n, m} &= \sum_j \int \na_X^n \pa_{V_j} \na_V^{m-1} f \cdot
		\na_X^n \pa_{V_j} \na_V^{m-1} f \cdot
		W(X, V)^{\tau_{m+n} } \la X \ra^{\b_n} b(X)^{2m + \ell_1}  \dV \dX \notag\\
		&= -\sum_j \int
		\bigl(\na_X^n \Delta_V \na_V^{m-1} f \cdot W(X, V)^{ \tau_{m+n} }
		+ \na_X^n \pa_{V_j} \na_V^{m-1} f \cdot
		 \pa_{V_j} W(X, V)^{ \tau_{m+n} } \bigr) \\
		& \qquad \qquad \
		\cdot \na_X^n \na_V^{m-1} f \cdot \la X \ra^{\b_n} b(X)^{2m + \ell_1}  \dV \dX
		\eal
	\]

	Recall $|\pa_{V_j} W| \les b(X)^{-1} W$ from the assumption \eqref{eq:assum_interp}. The above integrand is bounded by
	\[
		\bal
		& C_{m,n} (| \na_X^n \na_V^{m+1} f | \cdot W^{ \tau_{m+n} }
		+ | \na_X^n \na_V^{m} f | \cdot b^{-1} W^{ \tau_{m+n} })
		\cdot | \na_X^n \na_V^{m-1} f | \cdot \la X \ra^{\b_n} b^{2m + \ell_1} \\
		= & C (b^{m+1 + \ell_1/2} | \na_X^n \na_V^{m+1} f |
		+ b^{m + \ell_1/2} | \na_X^n \na_V^{m} f |)
		\cdot b^{m-1 + \ell_1/2} | \na_X^n \na_V^{m-1 + \ell_1/2} f | \cdot W( V)^{ \tau_{m+n} } \la X \ra^{\b_n} .
		\eal
	\]
By definition of $\tau_{n}$ in \eqref{eq:assum_interp} and $\ell \geq 0$, we get 
\beq\label{eq:interp_V_pf1} 
\tau_{m+n} \leq  \tf12(\tau_{m+n-1} + \tau_{m+n+1}), \quad \tau_{m+n} \leq  \tf12(\tau_{m+n-1} + \tau_{m+n}).
\eeq 

	Using the above estimates, Cauchy-Schwarz inequality,
	and the definition of $I_{n, m}$ \eqref{eq:interp_I}, we obtain
	\[
		|I_{n, m}| \leq C_{m, n} (I_{n, m-1}^{1/2} I_{n, m+1}^{1/2}
		+ I_{n, m-1}^{1/2} I_{n, m}^{1/2}).
	\]

	For fixed $n $, applying Lemma \ref{lem:basic_interp} to the sequence $\{I_{n, m}\}_{m \geq 0}$, we prove \eqref{eq:interp_V_lem}.

	\paragraph{II: Proof of \eqref{eq:interp_X}}

	We fix $m$. Using integration by parts in $X$, we have
	\beq\label{eq:interp_X_pf1}
	\bal
	I_{n, m} &= \sum_j \int \na_X^{n-1} \pa_{X_j} \na_V^{m} f \cdot
	\na_X^{n-1}\pa_{X_j} \na_V^{m} f \cdot
	W( X,V)^{\tau_{ m+n}} \la X \ra^{\b_n} b(X)^{2m + \ell_1}  \dV \dX \\
	&= -\sum_j \int
	\B(\D_X \na_X^{n-1} \na_V^{m} f \cdot W(X, V)^{ \tau_{m+n}} b(X)^{2m + \ell_1} \la X \ra^{\b_n} \\
	& \qquad \qquad \ + \na_X^{n-1} \pa_{X_j} \na_V^{m} f \cdot \pa_{X_j} (W(X, V)^{\tau_{m+n}} b(X)^{2m + \ell_1} \la X \ra^{\b_n}) \B) \cdot \na_X^{n-1} \na_V^{m} f  \dV \dX
	\eal
	\eeq

	Using the assumptions of $b, W$ \eqref{eq:assum_interp} and $\b_n - 1 \leq \f{1}{2}(\b_n + \b_{n- 1})$ from $\d_1 \leq 1$ and \eqref{eq:interp_I}, we estimate
	\[
    \bal 
		| \pa_{X_j} (W(X, V)^{\tau_{m+n}} b(X)^{2m+ \ell_1} \la X \ra^{\b_n}) |
	& 	\les_{n, m} \la X \ra^{-1} W(X, V)^{\tau_{m+n}} b(X)^{2m + \ell_1} \la X \ra^{\b_n} \\
	&	\les_{n, m} W(X, V)^{\tau_{m+n}} b(X)^{2m + \ell_1} \la X \ra^{\f{1}{2} (\b_n + \b_{n-1})}.
    \eal 
	\]

	Using this estimate,
	$\b_n = \f{1}{2} (\b_{n-1} + \b_{n+1})$ from \eqref{eq:interp_I},  we bound the integrand in \eqref{eq:interp_X_pf1} by
	\[
		\bal
		& C_{n, m}
		\B(| \na_X^{n+1} \na_V^{m} f | \cdot  W^{\tau_{m+n}} b^{2m+ \ell_1} \la X \ra^{\b_{n}}
		+ | \na_X^{n} \na_V^{m} f| \cdot  W^{\tau_{m+n}} b^{2m + \ell_1} \la X \ra^{\f{1}{2} (\b_n + \b_{n-1})} \B) \cdot | \na_X^{n-1} \na_V^{m} f| \\
		\leq & C_{n, m} \B(| \na_X^{n+1} \na_V^{m} f | \la X \ra^{\b_{n+1} / 2}
		+ | \na_X^{n} \na_V^{m} f| \la X \ra^{\b_{n} / 2}
		\B) \cdot | \na_X^{n-1} \na_V^{m} f| \la X \ra^{\b_{n-1} / 2}
		\cdot  W^{\tau_{m+n}} b^{2 m +\ell_1} .
		\eal
	\]

	Therefore, applying Cauchy-Schwarz inequality, 
        estimate \eqref{eq:interp_V_pf1} for $W^{\tau_{m+n}}$, and the definition of $I_{n, m}$ \eqref{eq:interp_I}, we obtain
	\[
		|I_{n, m}| \leq C_{n, m} (I_{n+1, m}^{1/2} I_{n-1, m}^{1/2}
		+ I_{n-1, m}^{1/2} I_{n, m}^{1/2}).
	\]

	For fixed $ m$, applying Lemma \ref{lem:basic_interp} to the sequence $\{I_{n, m}\}_{n \geq 0}$, we prove
	\eqref{eq:interp_V_lem}.

	\paragraph{III: Proof of \eqref{eq:interp_XV_c}}

Fix $n_1 + m_1 = N_1$. Using \eqref{eq:interp_V_lem} and \eqref{eq:interp_X}, we prove 
\[
\bal 
 I_{n_1, m_1} 
 & \les_{N_2} I_{n_1, N_2 - n_1}^{ \f{m_1}{ N_2 -n_1} } I_{n_1,0}^{ 1- \f{ m_1}{ N_2 -n_1} }
 + I_{n_1, 0} \les_{N_2} J_{N_2}^{   \f{m_1}{ N_2 -n_1}  } I_{n_1,0}^{ 1- \f{m_1}{ N_2 -n_1} }
 + I_{n_1, 0} ,   \\
 I_{n_1, 0} &\les_{N_2} I_{N_2, 0}^{n_1/  N_2} I_0^{1- n_1 / N_2} + I_0
 \les  J_{N_2, 0}^{n_1/  N_2} I_0^{1- n_1 / N_2} + I_0 .
\eal 
\]
Combining the above estimates and using $m_1 + n_1 = N_1$, we prove  \eqref{eq:interp_XV_c}.     
\end{proof}

\begin{lemma}\label{lem:interpolate-Dk-g}
    Given a function $g = g ( V, X)$. For any $\ell, N \geq 0, \ups > 0$, and integer $k > 0, 0 < k' < k$, and $a \in \R$, we have 
\bseq    \label{eqn: interpolate-Dk-g}
\begin{align} 
        \| D ^{k'} g \| _{\cY_{\eta, (k-k')\ell}} & \les _{k, \ell} \| g \| _{\cY_{\eta, k \ell}} + \| g \| _{\cY_{\eta, k \ell}} ^\f{k - k'}k \| D ^k g \| _{\cYe} ^\f{k'}k \nn \\
       &  \leq \min(  \ups  \| D^k g \|_{\cYe}  
 + C_{k, \ell, \ups} \| g \| _{\cY_{\eta, k \ell}}  , \,  C_{k, \ell} \| g \|_{\cEel^k}  )   \, ,
        \label{ineq:interp-deriv-unwgt}\\  
        \| \cs^a \, D ^{k'} g \| _{\cY_{\eta, N + (k-k')\ell}} & \les _{k, \ell} \| \cs^a \, g \| _{\cY_{\eta, N + k \ell}} + \| \cs^a \, g \| _{\cY_{\eta, N +  k \ell}} ^\f{k - k'}k \| \cs^a\, D ^k g \| _{\cYe,  N } ^\f{k'}k  \nn \\
             & \leq   \ups  \|  \cs^a \, D^k g \|_{\cYe, N }  
 + C_{k, \ell, \ups} \| \cs^a \, g \| _{\cY_{\eta, N + k \ell}}   \, .
        \label{ineq:interp-deriv} 
\end{align}

For $\Lam_{\nu} = \cs^{ \g+3} \ang \vc^{\g+ \nu}$ \eqref{eq:coer_coe} 
and $\Lam_0 = \cs^{ \g+3} \ang \vc^{\g}$, we have 
\begin{align}
        \| \Lam_{\nu}^{1/2} D ^{k'} g \| _{\cY_{\eta, (k-k')\ell}}  &\les _{k, \ell} \| \Lam_{\nu}^{1/2} g \| _{\cY_{\eta, k \ell}} + \|  \Lam_{\nu}^{1/2} g \| _{\cY_{\eta, k \ell}} ^\f{k - k'}k \|  \Lam_{\nu}^{1/2}  D ^k g \| _{\cYe} ^\f{k'}k 
       \les   C_{k, \ell} \| g \|_{\cELel^k}  
       \label{eq:interp_cELel}
       \\ 
    \|  \Lam_0^{1/2} D ^{k'} g \| _{\cY_{\eta, \ell+ (k-k')\ell}}  &\les _{k, \ell} \| \Lam_0^{1/2} g \| _{\cY_{\eta, k \ell}} + \|  \Lam_0^{1/2} g \| _{\cY_{\eta, \ell+ k \ell}} ^\f{k - k'}k \|  \Lam_0^{1/2} D ^k g \| _{\cYe, \ell} ^\f{k'}k 
        \les   C_{k, \ell} \| g \|_{\cALel^k}          \label{eq:interp_cALel} . 
 \end{align}
 
\eseq
\end{lemma}

\begin{proof}

We apply Lemma \ref{lem:interp_XV} with 
\beq\label{eq:interp_para_choice1}
\b_n = 2n + \eta, \  b(X) = \cs, \ \ell_1 = 0, \ %
 \tau_n \teq  k \ell -  n \ell ,   \ W(X,V)= \ang \vc, (N_1, N_2)= ( k^{\prime}, k) .
\eeq 
It is easy to verify that these parameters satisfy \eqref{eq:assum_interp}. Let $J_k$ be the associated term  defined in Lemma \ref{lem:interp_XV}.  By definitions in \eqref{eq:interp_XV_c}, we have 
\[
W(X, V)^{ \tau_{ m}} = \ang \vc^{ (k- m) \ell}, \quad  J_{k'} \asymp_{ k, \eta} \| D^{k'} g \|_{\cYe, (k -k') \ell},
\quad J_k \asymp_{ k, \eta} \| D^k g \|_{\cYe, 0}, \quad I_0 = \|  g \|_{\cYe, k \ell}. 
\]
Thus, using \eqref{eq:interp_XV_c} in Lemma \ref{lem:interp_XV}, we prove 
the first inequality in \eqref{ineq:interp-deriv-unwgt}. Using Young's inequality, for any $\ups >0$, 
we further prove
\[
 C_{k, \ell} ( \| g \| _{\cY_{\eta, k \ell}} + \| g \| _{\cY_{\eta, k \ell}} ^\f{k - k'}k \| D ^k g \| _{\cYe} ^\f{k'}k  ) 
 \leq \ups  \| D^k g \|_{\cYe}  
 + C_{k, \ell, \ups} \| g \| _{\cY_{\eta, k \ell}}  ,
 \quad  \| D^k g \|_{\cYe}  
 + C_{k, \ell} \| g \| _{\cY_{\eta, k \ell}} \leq C_{k, \ell} \| g \|_{\cEel^k} .
\]
Taking the minimal of the above bounds, we prove the second inequality in \eqref{ineq:interp-deriv-unwgt}:

 The proof of \eqref{ineq:interp-deriv} is similar by using Lemma \ref{lem:interp_XV} with 
 the parameters such that
 \[
\la X \ra^{\b_n}  = \ang X^{2n + \eta}, \quad  b(X ) = \cs,\
 b(X)^{2m + \ell_1} =  \cs^{ 2m + 2 a} , 
 \quad W(X, V) = \ang \vc,  \  W( X,V)^{\tau_{m+n}} = \ang \vc^{ N + (k- (m+n)) \ell }.
 \]

 The proof of \eqref{eq:interp_cELel} follows by using Lemma \ref{lem:interp_XV} with parameters
 \[
\b_n = 2 n + \eta, \  b(X) = \cs, \ \ell_1 = \g + 3, \ %
 \tau_n \teq  k \ell + \g + \ups-  n \ell ,  
\ W(X,V)= \ang \vc, (N_1, N_2)= ( k^{\prime}, k)  \, , 
\]
so that the integrand in \eqref{eq:interp_I} becomes 
\[
|\na_X^n \na_V^m f(X, V) |^2 \la X \ra^{\b_n} b(X)^{2m + \ell_1} W( X,V)^{\tau_{m+n}} 
\asymp_{m,n} | D^{m, n} f|^2 \ang X^{\eta} \cs^{\g+3} \ang \vc^{\g+ \nu + k \ell - (m+n) \ell} .
\]

Similarly, the proof of \eqref{eq:interp_cALel} follows by using 
the $\cALel$-norm \eqref{def: cALelk} and Lemma \ref{lem:interp_XV} with parameters
 \[
 \ang X^{\b_n} = \ang X^{2 n + \eta}, \quad b(X ) = \cs,
 \  b(X)^{2m + \ell_1} =  \cs^{ 2m + \g+3} ,
 \quad W(X, V) = \ang \vc, 
 \ W(X, V)^{\tau_{m+n}} = \ang \vc^{\g+  k \ell   + \ell-  n \ell } \, .
\]
We complete the proof of Lemma \ref{lem:interpolate-Dk-g}.
\end{proof}

We have the following weighted estimates from \cite{HMUY2009}.
\begin{lemma}[Lemma 2.4, \cite{HMUY2009} ]\label{lem:HMUY}
Let $p, r \in \R$ and let $a(v), b(\xi) \in C^{\infty}$ satisfy for any $\al \in \mathbb{Z}_+^3$,
\[
|\pa_v^{\al} a(v)| \leq C(1, \al) \ang  v^{r - |\al|}, 
\quad  |\pa_\xi^{\al} b(\xi) | \leq C(2, \al)  \ang \xi^{ p- |\al|}. 
\]

Then there exists constant $C>0$ depending only on $p,r$ and finite numbers
of $C_{1,\al}, C_{2,\al}>0$ such that for any $f$ in Schwarz class, we have 
\[
 \| a(v) b(D) f \|_{L^2} \leq C \| \ang {\na_v}^p \ang{ v}^r f \|_{L^2}.
\]
\end{lemma}

\begin{cor}\label{rmk:choice-wgt}
For any $\ups > 0 , \eta, a \in \R$, 
and
\beq\label{eq:interp_index}
  p_1 \leq \f{ N_1}{k} p_k + \left( 1- \f{N_1}{k}\right) p_0 
  = p_k + (k-N_1) \f{p_0 -p_k}{k},   \quad p_k \leq p_0  , \quad 
  p_0, \, p_1, \, p_k \geq 0 \, ,
  \eeq
and integer $0 \leq N_1 < k $ and $k\geq 2$, we have 
\begin{align}\label{interp-der-ring:general}
  \int \ang{X}^{\eta} \cs^a \norm{ ( D^{N_1}g)^{\circ} }^2 _{H ^{\frac{\nu}{2}}_{
    p_1 }(\vc)}  
\le 
  \int \ang{X}^{\eta} \cs^a \left(  \ups \norm{ (D^k g )^{\circ}}^2_{H^{\nu/2}_{ p_k}(\vc)} 
 + 
 C_{k, \ell, \eta, \ups,p_0, p_1,p_k, a}  \norm{\gc}^2_{H^{\nu/2}_{ p_0 }(\vc)}\right)\; \dX.
\end{align}

For any $\ups > 0 , \eta, a \in \R, \ell \geq 2 \max( \gamma + 2 \nu, k_0)$, and integer $0 \leq N_1 < k $ and $k\geq 2$, we have 
\begin{align}\label{interp-der-ring}
  \int \ang{X}^{\eta} \cs^a \norm{ ( D^{N_1}g)^{\circ} }^2 _{H ^{\frac{\nu}{2}}_{
   \max( \gamma+ 2 \nu + \ell , k_0) }(\vc)}  
\le 
  \int \ang{X}^{\eta} \cs^a \left(  \ups \norm{ (D^k g )^{\circ}}^2_{H^{\nu/2}_{ \ell}(\vc)} 
 + 
 C_{k, \ell, \eta, \ups, a}  \norm{\gc}^2_{H^{\nu/2}_{ k \ell }(\vc)}\right)\; \dX.
\end{align}

Furthermore, for any $\ell \geq \gamma + \nu, k\geq 1$, we have the following estimates 
\begin{align} \label{ineq:interp-deriv-triple}
\| D^{\leq k-1} g \|_{\cY_{\Lam, \eta,0}}^2
= \int \ang{X}^{\eta}\triple{D^{\leq k-1}g}^2_{\cM}\dX \leq \ups \| D^k g \|_{\cY_{\Lam, \eta,0}}^2
+ C_{\ups , k, \eta} \| g \|_{\cY_{\Lam, \eta , k \ell}}^2
\end{align}

\end{cor}

Note that in \eqref{interp-der-ring}, the index of $\vc$-weight in $\mr{g}$-term 
is $ k \ell$ instead of $\g + (k+1) \ell$ or $(k+1)\ell$.

\begin{proof}

\textbf{Commutator estimates:}
First, we establish commutator estimates between derivatives 
$D^{\al, \b}$ and  
$ \ang{\na_{\vc}}^{s}$.  
For any $s \in (0, 1)$ and fixed $x$, using \cite[Theorem 4.5.2]{ambrosio2021nonlinear} with $m=1$
 , we have 
 \bseq\label{eq:frac_Delta}
 \beq
 \ang{\na_z}^s f(z) = f(z) + \int_{\R^3} J_s(y) (f(z) -f(z-y) ) \upd y,
 \eeq
for some kernel $J_{s}(y)$ with $J_s(y) \asymp |y|^{-d-s}$ for $|y|\les 1$. Taking Fourier transform in $z$, we get
\beq
  \int_{\R^3} ( 1 - e^{- i y \cdot \xi} ) J_s(y) \upd y  =   (1 + |\xi|^2)^{s/2}- 1 \, .
\eeq

Taking a derivative with respect to $\xi$, and then multiply $\xi$, we get 
\beq
   \xi \cdot \int_{\R^3} i y e^{- i y \cdot \xi}  J_s(y) \upd y  = 
   \xi \na_{\xi} (  (1 + |\xi|^2)^{s/2}- 1 ) = s |\xi|^2 (1 + |\xi|^2)^{s/2-1} \,.
\eeq
\eseq

Since $s < 1$ and $( 1 - e^{- i y \cdot \xi} ) |y|^{-d-s}$ is locally integrable, using integration by parts and the above two formulas, we also get 
\[
\bal
\int ( 1 - e^{- i y \cdot \xi} )  y \cdot \na_y J_s(y) \upd y 
& = - \int \na_y \cdot ( y ( 1 - e^{- i y \cdot \xi} ) ) J_s(y) \upd y
= \int \B(  - 3  ( 1 - e^{- i y \cdot \xi} )  
- i \xi  \cdot y e^{- i y \cdot \xi} \B) J_s(y) \upd y \\
& = - 3  ( ( 1 + |\xi|^2)^{s/2} -1 ) - s |\xi|^2 ( 1 + |\xi|^2)^{s/2-1}  \\
& = -(3 + s) ( ( 1 + |\xi|^2)^{s/2} -1 ) + s ( 1 + |\xi|^2)^{s/2-1} - s.
\eal
\]
We multiply the above identity by $e^{i\xi z}\hat{f}(\xi)$ and integrate in $d\xi$ to get: 
\beq\label{eq:frac_Delta2}
\bal
 \int y \cdot \na_y J_s(y) (f(z) - f(z-y)) \upd y
 & = -(3 + s) \int J_s(y)(f(z) - f(z-y)) \upd y 
 + s \ang {\na_z}^{s-2} f - s  f \, \\
 & = - (3 + s) \ang {\na_z}^{s} f  + s \ang {\na_z}^{s -2} f + 3  f.
 \eal 
\eeq

We now go back to (\ref{eq:frac_Delta}a). We have %
\[
 \ang{ \na_{\vc}}^{s} f(X, \cs \vc + \bu) = f(X, \cs \vc + \bu) + \int J_{s}(\vc - \wc) \big( f(X, \cs \vc + \bu) - f(  X, \cs \wc + \bu ) \big) \upd \wc .
\]

Note that $\pa_X, \pa_V$ commutes and $D_X V =0$. We have 
\begin{align*}
 \ang{ \na_{\vc}}^{s} f(X, \cs \vc + \bu)  
 & =  f(X, \cs \vc + \bu)   +  \int J_{s}(\vc- \wc) \big( f(X, \cs \vc + \bu) - f( 
 X, \cs \wc + \bu ) \big) \upd \wc   \\
 & =  f(X, V)   +   \int J_{s}( \f{V-W}{\cs}) \big( f(X, V) - f( 
 X, W ) \big) \upd \f{W}{\cs}.
\end{align*}

Since $\upd \f{W}{\cs} = \cs^{-3} \dW$, we get
\begin{align*}
D_X  \ang{ \na_{\vc}}^{s} f(X, \cs \vc + \bu) 
& =  ( D_X f)(X, \cs \vc + \bu)   + \int D_X J_{s}( \f{V-W}{\cs}) \cdot \big( f(X, V) - f( 
 X, W ) \big) \upd \f{W}{\cs} \\
 & \qquad + \int  J_{s}( \f{V-W}{\cs}) \cdot \big( (D_X f)(X, V) - (D_X f)( 
 X, W ) \big) \upd \f{W}{\cs} \\
 & \qquad - 3 \int  J_{s}( \f{V-W}{\cs}) \cdot \big(  f(X, V) - f( 
 X, W ) \big) \f{D_X \cs}{\cs} \upd  \f{W}{\cs} \teq I_0 + I_1 + I_2 + I_3.
\end{align*}
For $I_2, I_3$, we get 
\[
I_0 + I_2 = \ang{\na_{\vc}}^{s} (D_X f)^{\circ}, \quad I_3 = - 3 \f{D_X \cs}{\cs} ( \ang{ \na_{\vc}}^{s}  - 1)
f(X, \cs \vc + \bu) .
\]

Since 
\[
\bal 
D_X J_{s}( \f{V-W}{\cs}) 
&  =  \sum_i  D_X \f{ (V-W)_i}{\cs} (\pa_i J_{s})( \f{V-W}{\cs}) 
= - \f{D_X \cs}{\cs} \cdot  \f{V-W}{\cs} \cdot (\na J_{s}) (\f{V-W}{\cs})  \\
& = - \f{D_X \cs}{\cs} (\vc - \wc) \cdot  (\na J_{s}) ( \vc - \wc) \, ,
\eal 
\]
using \eqref{eq:frac_Delta2} with $y =\vc - \wc $,  for some absolute constant $c_1, c_2, c_3$, we obtain
\[
I_1 =  - \f{D_X \cs}{\cs}  ( c_1  \ang {\na_z}^{s} + c_2  \ang {\na_z}^{s-2} + c_3 ) f \,.
\]

 Combining the above estimates, we get the following commutator estimate  
 \begin{align*}
& D_X  \ang{ \na_{\vc}}^{s} f(X, \cs \vc + \bu) 
- \ang{ \na_{\vc}}^{s} {\underbrace{( D_X f)(X, \cs \vc + \bu)}_{( D_X f)^{\circ}}}  \\
& = - 3 \f{D_X \cs}{\cs} ( \ang{ \na_{\vc}}^{s} - 1) f(X, \cs \vc + \bu) - \f{D_X \cs}{\cs} \big( 
c_1 \ang {\na_\vc}^{s} +c_2  \ang {\na_\vc}^{s-2} + c_3 \big)  f(X, \cs \vc + \bu)  \\
& = \f{D_X \cs}{\cs} ( C_1 \ang {\na_\vc}^{s} + C_2  \ang {\na_\vc}^{s-2} + C_3 )  f(X, \cs \vc + \bu),
\end{align*}
which implies 
\begin{align}\label{comm_X}
 D_X  \ang{ \na_{\vc}}^{s} f(X, \cs \vc + \bu) = &   \ang{ \na_{\vc}}^{s} ( D_X f)^{\circ}   \\
 & + \f{D_X \cs}{\cs} ( C_1 \ang {\na_\vc}^{s} + C_2  \ang {\na_\vc}^{s-2} + C_3 )  f(X, \cs \vc + \bu). \nn
\end{align}
Clearly, $D_V = \cs \na_V = \na_{\vc}$ commutes with $ \ang {\na_\vc}^{s}$, yielding 
\begin{align}\label{comm_V}
 D_V  \ang{ \na_{\vc}}^{s} f(X, \cs \vc + \bu) = &   \ang{ \na_{\vc}}^{s} D_V f(X, \cs \vc + \bu) .  
 \end{align}
and moreover $$  \ang{\na_\vc}^s ( m(X ) f(X, \cs \vc + \bu)) = m(X) \ang{\na_\vc}^s f(X, \cs \vc + \bu). $$ 

When $s < 0$, we have instead
\[
 \ang{ \na_{\vc}}^{s} f(X, \cs \vc + \bu) = \int J_{s}(\vc - \wc)  f(  X, \cs \wc + \bu )  \upd \wc 
\]
for some kernel $J_s$ with $\wh{J_s}(\xi) = (1 + |\xi|^2)^{s/2}$. Using a similar derivation, we yield 
\[
D_X  \ang{ \na_{\vc}}^{s} f(X, \cs \vc + \bu) 
- \ang{ \na_{\vc}}^{s} ( D_X f)(X, \cs \vc + \bu) 
=  ( C_1(X) \ang {\na_\vc}^{s} + C_2(X)  \ang {\na_\vc}^{s-2}  ) f(X, \cs \vc + \bu) \, , 
\]
where $C_i(X)$ is in the class $\bF$ in Definition \ref{def: bF}: $| D_X^j C_i(X) |\les_{i , j}  1$.

When $s \neq 2 n$ for some integer $n$,  using the above estimates (\ref{comm_V}) and (\ref{comm_X}) and induction on $k$, 
for any $\al, \b$ with $|\al| + |\b| = k$ and $k\geq 1$, we establish 
\beq\label{eq:Dab_vc_commute}
 \ang{ \na_{\vc}}^{s} ( D^{\al, \b} f)^{\circ}%
= \B(  \sum_{ |\th| \leq k,  m \in \{ 0,  s - 2i , i \leq  k\} } C_{\th, i}(X)   D^{ \th} \ang{\na_{\vc}}^{ m } \B) f(X, \cs \vc + \bu) 
\, .
\eeq
where $C_{\th, i}(X)$ is in the class $\bF$ in Definition \ref{def: bF}. Similarly, 
by induction, for $|\al| + |\b| = k$,
we obtain
\[
D^{\al, \b}  \ang{ \na_{\vc}}^{s} f(X, \cs \vc + \bu) = 
\B(   \sum_{ |\th| \leq k,  m \in \{ 0,  s - 2i , i \leq  k\} } C_{\th, i}(X)     \ang{\na_{\vc}}^{ m } D^{ \th} \B) f(X, \cs \vc + \bu).
\]

\paragraph{\bf Proof of \eqref{interp-der-ring:general}}

Next, we prove \eqref{interp-der-ring:general}.  The estimate for $N_1=0$ holds trivially. We consider $N_1\geq 1$. Using Lemma \ref{lem:V_weight_norm} 
and then \eqref{eq:Dab_vc_commute} and $ |f| \les 1$ for any $f$ in the class $\bF$, 
we obtain 
\begin{align*}
 \norm{ ( D^{N_1} g)^{\circ} }_{H ^{\frac{\nu}{2}}_{ p_1 }(\vc)} 
 & \les_{N_1, p_1}  \| \ang {\vc}^{p_1/ 2 } \ang{ \na_{\vc}}^{ \nu/2}  ( D^{N_1} g)^{\circ} 
 \|_{L^2(\vc)} 
  \les_{N_1, p_1} 
 \sum_{ m = \{  0, \nu/2 - 2 i, i \leq N_1 \} } \| \ang {\vc}^{p_1/ 2} (D^{\leq N_1} 
 \ang{ \na_{\vc}}^{ m }  g)^{\circ} \|_{L^2(\vc)} \, .
\end{align*}

Integrating the above estimates over $X$ and using change of variable $\vc =\f{V- \bu}{\cs} \to V$, we obtain
 \begin{align*}
 & \int \cs^a \ang{X}^{\eta}  \norm{ ( D^{N_1} g)^{\circ} }^2_{H ^{\frac{\nu}{2}}_{ p_1 }(\vc)}  \dX  %
    \les_{N_1, p_1}     \int \ang{X}^{\eta}  \cs^{-3 + a }
  \sum_{ m = \{  0, \nu/2 - 2 i, i \leq N_1 \}   } \| \ang {\vc}^{p_1/ 2} D^{\leq N_1} 
 \ang{ \na_{\vc}}^{ m }  g \|_{L^2(V)}^2  
    \teq   S  \, .
\end{align*}

Replacing the parameter $(N,  \ell, k', k)$ in \eqref{ineq:interp-deriv} 
by $(p_k,  \f{p_0 - p_k}{k} , j, k )$ with $j\leq N_1$,  using 
\eqref{eq:interp_index} and \eqref{ineq:interp-deriv} in Lemma \ref{lem:interpolate-Dk-g} 
with index $ N + (k-k')\ell$ in \eqref{ineq:interp-deriv} replaced 
by $ p_k + (k- j) \cdot \f{p_0-p_k}{k}$, we obtain
\begin{align*}
S    \les & \,  \sum_{ m = \{  0, \nu/2 - 2 i, i \leq N_1 \}   } \int \ang{X}^{\eta}\cs^{-3 + a} \left(\ups \norm{D^k \ang{ \nabla_\vc}^{ m } g}^2_{L^2_{p_k}(V)} +  C_{k, \ell, \eta, \ups} \norm{  \ang{ \nabla_\vc}^{ m } g}^2_{L^2_{ p_0 }(V)}\right)\dX  \\
\les &  \sum_{  m = \{  0, \nu/2 - 2 i, i \leq N_1 \}   } \int \ang{X}^{\eta}\cs^{ a} \left(\ups \norm{ (D^k \ang{ \nabla_\vc}^{ m } g )^{\circ}}^2_{L^2_{p_k}(\vc)} +  C_{k, \ell, \eta, \ups} \norm{  \ang{ \nabla_\vc}^{ m } \mr{g} }^2_{L^2_{ p_0 }(\vc)}\right)\dX  , 
    \end{align*}
where we have change of variable $V \to \vc$  in the last equality. 
Using \eqref{eq:Dab_vc_commute}, for any $ n \geq 0, i \geq 0$, we bound 
\begin{align*}
 \| (D^{n} \ang{ \nabla_\vc}^{\nu/2- 2 i} g)^{\circ} \|_{L^2_p(\vc) }
 & \les \sum_{ j \leq  n, |\th|\leq n } \| \ang{ \nabla_\vc}^{\nu/2 -2i - 2 j} ( D^{\th } 
 g)^{\circ} \|_{L^2_p(\vc)} 
 + \|  ( D^{\leq n }  g )^{\circ} \|_{L^2_p(\vc)} .
\end{align*}

If $i,j = 0, |\th| = n $, using Lemma \ref{lem:V_weight_norm}, we get 
\[
\| \ang{ \nabla_\vc}^{\nu/2 } (D^{n} 
 g)^{\circ} \|_{L^2_p(\vc)}
\les \| \ang{ \nabla_\vc}^{\nu/2 } (\ang{\vc}^{p/2}  ( D^n g) )^{\circ} \|_{L^2}
\les \| (D^n g)^{\circ} \|_{ H^{\nu/2}_p}.
\]

If $i,j = 0, |\th| \leq n-1 $, using Lemma \ref{lem:V_weight_norm} and $\nu/2\leq 1$, we get 
\[
\| \ang{ \nabla_\vc}^{\nu/2 } (D^{\th} g)^{\circ}  \|_{L^2_p(\vc)}
\les \| \ang{ \nabla_\vc}^{\nu/2 } ( \ang{\vc}^{p/2}  ( D^\th g))^{\circ} \|_{L^2}
\les  \|  \ang{\vc}^{p/2}  ( D^\th g)^{\circ} \|_{H^1(\vc)}
\les \| \ang{\vc}^{p/2} ( D^{\leq n} g)^{\circ}  \|_{L^2(\vc)}.
\]

If $i+j \geq 1$, %
using Lemma \ref{lem:HMUY}  with symbol: $b(\xi) = \ang \xi^{\nu/2-2i-2j}$ and 
$\nu / 2 - i - j \leq 0$, we get 
\[
\| \ang \vc^{p/2} \ang{ \nabla_\vc}^{\nu/2 -2 i - 2 j } (D^{\th}   g)^{\circ} \|_{L^2(\vc)}
\les \| \ang \vc^{p/2}  (D^{\th}   g)^{\circ} \|_{L^2(\vc)} 
\les \| (D^{\th}   g)^{\circ} \|_{L^2_p(\vc)}.
\]

Thus, combining the above estimates, for any $\ups > 0$, we prove 
\[
S = \int \cs^a \ang{X}^{\eta}  \norm{ ( D^{N_1} g)^{\circ} }^2_{H ^{\frac{\nu}{2}}_{ p_1 }(\vc)}  \dX
\les 
\int \cs^a \ang X^{\eta} 
( \ups \| (D^k g)^{\circ} \|_{ H^{\nu/2}_{p_k}}^2 
+ C \ups \| (D^{\leq k-1} g)^{\circ} \|_{ L^2_{p_k}}^2 
+ C_{k, p, \eta, \ups}  \| \mr{g} \|_{ H^{\nu/2}_{p_0}}^2  ) \dX.
\]

Note that $p_k \leq p_k \f{j}{k} + p_0 ( 1 - \f{j}{k} )$ for any $0\leq j\leq k$ since $p_k 
\leq p_0$. Since $\ups > 0$ is arbitrary, using the standard weighted $L^2$-interpolation 
in \eqref{ineq:interp-deriv} to bound $\| (D^{\leq k-1} g)^{\circ} \|_{ L^2_{p_k}}^2$ 
and using $ \| f \|_{H^{\nu/2}_p} \geq \| f \|_{L^2_p}$, we prove \eqref{interp-der-ring:general}.

\paragraph{Proof of \eqref{interp-der-ring}} 

For $\ell \geq k_0$, we have $\ell + 2 \nu + \gamma > k_0$. Now, we take 
\[
p_1 = \gamma + 2 \nu + \ell > k_0, \quad p_0 = k \ell, \quad p_k = \ell. 
\]
For $1\leq N_1 < k$ and $\ell \geq 2 (\gamma +2 \nu)$, we have 
\[
\ell + (k-N_1) \cdot \f{k-1}{k} \ell =  \f{N_1}{k} \ell + ( 1- \f{N_1}{k}) \ell k = (k-N_1 + \f{N_1}{k} ) \ell \geq \f{3}{2} \ell 
  \geq \ell + \gamma +2  \nu .
\]
Thus, condition \eqref{eq:interp_index} holds for the above choice of $(p_0, p_1, p_k, N_1, k)$. 
Applying \eqref{interp-der-ring:general} proves \eqref{interp-der-ring}.

\paragraph{Proof of \eqref{ineq:interp-deriv-triple}}

We consider  $N_1 \leq k-1$. 
The estimate is trivial for $N_1=0$. When $N_1 \geq 1$, we have $k\geq 2$. For any $\ell \geq \gamma + \nu$, we take
\[
p_1 = \gamma + \nu,  \quad p_0 = k \ell, \quad p_k = 0, \quad  \f{N_1}{k} p_k + p_0  ( 1 - \f{N_1}{k} ) \geq \f{p_0}{k} \geq \ell \geq p_1.
\]

Using  estimates for $\cM$-norm \eqref{equiv:M-mu-norms},  \eqref{convert:Triple-L2}, 
and then  \eqref{interp-der-ring:general} with $a = \gamma + 6$, we prove 
\[
S \teq \int \ang{X}^{\eta}\triple{D^{N_1}g}^2_{\cM}\dX
\leq C \int \ang X^{\eta} \cs^{\g + 6} \| ( D^{N_1} g)^{\circ} \|^2_{ H^{\nu/2}_{\gamma + \nu}}
\leq \int \ang X^{\eta} \cs^{\g + 6} ( 
\ups 
\| ( D^k g)^{\circ} \|^2_{ H^{\nu/2}_0} 
+ C_{\ups, k, \ell, \eta} \| (  g)^{\circ} \|^2_{ H^{\nu/2}_{ k\ell} } ).
\]
Using Lemma \eqref{equiv:M-mu-norms} again and bound  \eqref{convert:Triple-L2}, 
we prove \eqref{ineq:interp-deriv-triple}
\[
S \leq \int \ang X^{\eta}  ( 
\ups  \|  D^k g \|^2_{ \cM(V)}   + C_{\ups, k, \ell, \eta} \| \ang \vc^{ k \ell / 2 } g\|^2_{ \cM(V)} ) \dX \leq \ups \| D^k g \|_{\cY_{\Lam, \eta, 0}}^2 
+ C_{\ups, k, \ell, \eta} \| g\|_{\cY_{\Lam, \eta, k \ell}}^2 .  \qedhere 
\]

\end{proof}

We record the following estimates for the functional spaces $\cXe ^m$ defined in~\eqref{def: cXek} and $\cEe ^m$ defined in \eqref{def: cEel}. It is convenient to state estimates for a general dimension $d$, not just for $d=3$. We recall from Lemma~\ref{lem:wg} that the weights $\vp_m$ satisfy $\vp_m(y) \asymp_m \la y \ra^{m}$, and $|\na \vp_m(y)|\les_m \vp_{m-1}(y)$.

\begin{lemma}\label{lem:prod}
Suppose that $\eta \in [-100, 100]$.  

\begin{enumerate}[\upshape(1)]
    \item For any $f \in \cX^k_{\eta}$, $0\leq i\leq k-d$, and $X \in \R^d$, we have the pointwise estimate 
    \beq\label{eq:X_linf}
      \la X \ra^i | \na_X^i f(X)| \les_k \la X \ra^{- \f{\eta+d}{2} } \| f \|_{\cX_\eta^k}.
    \eeq

    \item Recall $D^{\al, \b} = \vp_1^{|\al|} \cs^{|\b|} \pa_X^{\al} \pa_V^{\b}$ from \eqref{def: Dab}. 
    Suppose that the weight $\psi(X, V) > 0$ satisfies 
    \beq\label{eq:L2V_linf_assum}
      | \pa_X^{\al} \psi | \les_{\al}  \la X \ra^{-|\al|} \psi ,
      \quad   | \pa_V \psi| \les \cs^{-1} \psi .
    \eeq
    for any multi-indices $\al$ with $|\al| \leq d$. For $f : \R^d \times \R^d \to R$  and multi-indices $\al, \b$ with 
    $|\al| + |\b| \leq k - d $, we have
    \beq\label{eq:L2V_linfW}
          \| \psi(X, \cdot)^{1/2} D^{\al, \b} f(X, \cdot) \|_{L ^2 (V)}
    \les_{\al, \b} \la X \ra^{- \f{ \eta +d}{2} } 
    \| \psi(X, V)^{1/2} \la X \ra^{\eta/2} D^{\le k} f \|_{L^2(X, V)}
    \eeq
    pointwise for $X \in \R^d$. In particular, for $\al, \b$ with $|\al| + |\b| \leq k - d$, we have
    \begin{align}
       \|  D^{\al, \b}  f(X, \cdot) \|_{L ^2 (V)}
       &\les_k \la X \ra^{- \f{\eta +d}{2} }  \| f \|_{\cEe^k},  \label{eq:linf_Y}  .
\end{align}
For any $k\geq 0$ and $\ell \geq \gamma + 2 \nu$, we have
\bseq\label{eq:linf_Y_cM}
\begin{align}
\triple{ D^k g}_\cM +     \cs^{\f{\g+6}2} \norm{ (D^k g)^{\circ}}_{H^{\nu/2}_{\gamma + 2 \nu + \ell} (\vc)}          
        &  \les_k \cs ^{\f{\g + 3}2} \ang X^{- \f{\eta+d}{2}} \min( \| g \|_{\cEel^{d+ 3 + k}}, \| g \|_{\cAel^{d+ 3 + k}} ),  
        \label{eq:linf_Y_cM:a} \\
        \triple{ D^k g}_\cM +     \cs^{\f{\g+6}2} \norm{ (D^k g)^{\circ}}_{H^{\nu/2}_{\gamma + 2 \nu + \ell} (\vc)}     
        & 
         \les_k \ang X^{- \f{\eta+ d}{2}}  \min(  \| g \|_{\cE^{k+3+d}_{\Lam, \eta, \ell  } },   \| g \|_{\cA^{k+3+d}_{\Lam, \eta, \ell  } } ).            
        \label{eq:linf_Y_cM:b}
    \end{align}
    \eseq
    Recall the $L^2_{\ell}$-norm from \eqref{eqn:norm:L2l_V}. 
    Moreover, for any $\ell \geq 0$, we have the pointwise estimate 
        \bseq\label{eq:linf_Y_point}
        \begin{align}
      |f(X, V)| & \les \cs^{- \ff{d}{2}} \ang \vc^{-\ell/2} \| D_V^{\leq d} f(X, \cdot) \|_{L ^2_{\ell} (V)} ,  
      \label{eq:linf_Y_point:a}
      \\
             \|  f(X, \cdot) \|_{L ^2_{\ell} (V)} 
       & \les_{\ell}  \ang X^{- \f{\eta +d}{2}}
      ( \| D^{d} f \|_{\cY_{\eta, \ell}} + \| f \|_{\cY_{\eta, \ell}} ) 
      \les_{\ell} \ang X^{- \f{\eta + d}{2} } \min( \| f \|_{\cE_{\eta, \ell}^{d+1} } ,
      \| f \|_{\cAel^{d }} ) \label{eq:linf_Y_point:b} \, .
      \end{align}
    \eseq

\end{enumerate}
\end{lemma}

\begin{proof}
Estimates \eqref{eq:X_linf}, \eqref{eq:L2V_linfW}, \eqref{eq:linf_Y}  have been established in \cite[Lemma B.4]{BCGJVY26}. Below, we first prove \eqref{eq:linf_Y_point} and then \eqref{eq:linf_Y_cM}.

\paragraph{Proof of \eqref{eq:linf_Y_point}}

To prove the first inequality, we fix $X, V$ and introduce $\Om(V) := \{ W \in \R^d \colon W_j \sgn(V_j) \geq |V_j|, \forall 1\leq j\leq d \}$. %
For any fixed $X, V$, by integrating on rays extending to infinity, and using Cauchy--Schwarz inequality, 
and $|\cs \pa_{V_i} \vc| \les 1, \pa_{V_i} \pa_{V_j} \vc = 0$, we estimate 
\[
\bal
  \cs^{d} \ang \vc^{\ell} f^2(X, V)
  & \les \cs^{d} \int_{\Om(V)} \B| \pa_{W_1} \pa_{W_2} .. \pa_{W_d} (  
  \ang \wc^{\ell} f^2(X, W) )  \B| \dW \\ 
& \les \sum_{|\th_1| + |\th_2| + |\th_3|= d}  \int  | \cs^{|\th_1|} \pa_W^{\th_1} f|
\cdot |\cs^{|\th_2|} \pa_W^{\th_2} f | 
\cdot | \cs^{|\th_3|} \pa_W^{\th_3} \ang \wc^{\ell} | \dW \\
& \les \sum_{k _1 + k _2 \leq d}  \int  |D ^{k _1} f| \cdot |D ^{k _2} f| \cdot \ang \wc^\ell \dW
\les 
       \| D^{\le d} f(X, \cdot) \|_{\LLl}^2,
\eal 
\]
and prove \eqref{eq:linf_Y_point:a}.  Using \eqref{eq:L2V_linfW} with $\psi = \ang \vc^{\ell}$ and 
the interpolation Lemma \ref{lem:interp_XV} with $\tau_n \equiv \ell, 
\ell_1  =0, b(X) = \cs, W(X, V) = \ang \vc$, so that the integrand $I_{n,m}$ in \eqref{eq:interp_I} is 
\[
|\na_X^n \na_V^m f(X, V) |^2 \la X \ra^{\b_n} b(X)^{2m + \ell_1} W( X,V)^{\tau_{m+n}}
= \ang X^{2n} \cs^{2m} |\na_X^n \na_V^m f(X, V) |^2  \ang \vc^{\ell} \, , 
\]
we prove the first inequality in \eqref{eq:linf_Y_point:b}. The second inequality in 
 \eqref{eq:linf_Y_point:b} follows from \eqref{ineq:interp-deriv-unwgt}.

\paragraph{Proof of \eqref{eq:linf_Y_cM}}

For $\ell \geq \g + 2 \nu$,  using \eqref{convert:Triple-L2}, we have 
\begin{align}
    \label{eqn: triple-vs-Hs}
  S &\teq  \triple{ D^k g}_\cM +     \cs^{\f{\g+6}2} \norm{ (D^k g)^{\circ}}_{H^{\nu/2}_{\gamma + 2 \nu + \ell} (\vc)}
    \le 
    \cs^{\f{\g+6}2} \norm{(D^k g)^{\circ} }_{H^{\nu/2}_{ \gamma + 2 \nu + \ell} (\vc)} \\ 
    & \le \cs^{\f{\g+6}2} \norm{ (D^k g)^{\circ} }_{H ^1 _{2\ell} (\vc)} 
    = \cs^{\f{\g+6}2} \left(
    \norm{  (D^k g)^{\circ} }_{\LL _{ 2 \ell} (\vc)} + \norm{\partial _{\vc}  (D^k g)^{\circ} } _{L^{2}_{2\ell} (\vc)} 
    \right)  \les \cs ^{\f{\g + 3}2} \norm{ D^{\leq k+1} g }_{\LL _{ 2 \ell} (V)} . \nn 
\end{align}
Using \eqref{eq:linf_Y_point:b}, then \eqref{ineq:interp-deriv-unwgt}, and the definition of $\cA, \cE$-norm \eqref{def: cEel} and \eqref{def: cAel}, we prove 
\[
S \les  \cs ^{\f{\g + 3}2} \ang X^{- \f{\eta+d}{2}}  \| D^{\leq d + 1 + k} g \|_{\cY_{\eta, 2 \ell}} 
\les  \cs ^{\f{\g + 3}2} \ang X^{- \f{\eta+d}{2}} \min( \| g \|_{\cYel^{d+ 3 + k}}, \| g \|_{\cAel^{d+ 3 + k}} ). 
\]
Using \eqref{eq:L2V_linfW} with $\psi(X, V) = 
\cs^{\g+3} \ang \vc^{ 2 \ell }$, the $\cELel, \cALel$-norm \eqref{def: cALel},  we also obtain 
\[
S  \les \| \psi^{1/2} D^{\leq k+1} g \|_{L^2(V)}
\les   \ang X^{- \f{\eta+ d}{2}} 
 \| \psi^{1/2} \ang X^{\eta/2} D^{\leq k+ 1 + d} g \|_{L^2}
 \les  \ang X^{- \f{\eta+ d}{2}}  \min(  \| g \|_{\cE^{k+3+d}_{\Lam, \eta, \ell  } },   \| g \|_{\cA^{k+3+d}_{\Lam, \eta, \ell  } } ).
\]
We prove \eqref{eq:linf_Y_cM}. 
\end{proof}

\begin{lemma} \label{lem:H-vc-V}
Suppose $\al, \b, \ell_0, \nu \geq 0$. Then
\begin{align*}
  \norm{(D^{\al, \b} f)^\circ}_{H^{\nu/2}_{\ell_0}(\vc)}^2 
&= \cs^{-3}
  \norm{D^{\al, \b} f}_{L^2_{\ell_0}(V)}^2
  + \cs^{-3  } \cs^{\nu }
  \norm{D^{\al, \b} f}_{\dot H^{\nu/2}_{\ell_0}(V)}^2 .
\end{align*}
\end{lemma}

\begin{proof}
The case $\nu =0$ follows from the change of variable $\vc \to V$. For $\nu > 0$, we have
\begin{align*}
  \norm{(D^{\al, \b} f)^\circ}_{H^{\nu/2}_{\ell_0}(\vc)}^2
&= \norm{(D^{\al, \b} f)^\circ}_{L^2_{\ell_0}(\vc)}^2
 + \norm{(D^{\al, \b} f)^\circ}_{\dot H^{\nu/2}_{\ell_0}(\vc)}^2
\\
& = \cs^{-3}
  \norm{D^{\al, \b} f}_{L^2_{\ell_0}(V)}^2
  + \norm{\nabla_{\vc}^{\f \nu 2} \big( \ang \vc^{\ell_0/2 } (D^{\al, \b} f)^\circ \big) }_{L^2(\vc)}^2
\\
& = \cs^{-3}
  \norm{D^{\al, \b} f}_{L^2_{\ell_0}(V)}^2
  + \cs^{-3} \cs^{\nu} \norm{\nabla_{V}^{\f \nu 2} \big( \ang \vc^{\ell_0/2 } D^{\al, \b} f \big)  }_{L^2(V)}^2
\\
& = \cs^{-3 }
  \norm{D^{\al, \b} f}_{L^2_{\ell_0}(V)}^2
  + \cs^{-3 } \cs^{\nu }
  \norm{D^{\al, \b} f}_{\dot H^{\nu/2}_{\ell_0}(V)}^2 . \qedhere
\end{align*}
\end{proof}

Recall the following estimates on the macro part from \cite{BCGJVY26}. 

\begin{lemma}\label{lem:macro_UPB}
Given $\tw = (\tu, \tp, \tb)$, we have
\begin{align}
\int \ang \vc^{2N}  | D^{\al, \b}  \cFM(\tu, \tp, \tb) |^2 \dV
  \les_{\al, \b, N}   | D_X^{ \leq |\al| } (\tu, \tp, \tb) |^2 
  \les_{\al }  \int  | D_X^{ \leq |\al|} \cFM (\tu, \tp, \tb) |^2  \dV. 
  \label{eq:macro_UPB_est:b}
 \end{align}
 In particular, for any $\eta \in \R, k \in \mathbb{R}_+$, we have the following estimates between the $\cX$-norm and $\cY$-norm for the macro-perturbation 
\bseq\label{eq:macro_Y}
\begin{align} 
\| \cFM (\tu, \tp, \tb) \|_{\cEel ^k} & \les  \| (\tu, \tp, \tb) \|_{\cX_{\eta}^k}, 
\label{eq:macro_Y:a} \\
\| \cFM (\tu, \tp, \tb) \|_{\cELel ^k} 
  & \les  \| (\tu, \tp, \tb) \|_{\cX_{\eta}^k } .
\label{eq:macro_Y:b}
\end{align}
\eseq
 
\end{lemma}

We have the following simple projections estimates. 

\begin{lemma}\label{lem:proj_bound}
For any $\ell \geq 0, \eta, k $ and $\cP = \cPm ,\cPM$, we have 
\[
\bal
  \| \cPM f \|_{\cEel^k} & \les_{\eta, \ell, k}   \|  f \|_{\cEe^k} , \quad &  \| \cPM f \|_{\cAel^k} & \les_{\eta, \ell, k}   \|  f \|_{\cAe^k} , \\
    \| \cPm f \|_{\cEel^k} & \les_{\eta, \ell, k}   \|  f \|_{\cEel^k} , \quad &  \| \cPm f \|_{\cAel^k} & \les_{\eta, \ell, k}   \|  f \|_{\cAel^k} , \\
  \eal 
\]
and 
\[
 \| \cPM f \|_{\cELel^k}  \les_{\eta, \ell, k} \|  f \|_{\cEe^k},
 \quad  \| \cPM f \|_{\cALel^k}  \les_{\eta, \ell, k} \|  f \|_{\cEe^k} . 
\]

\end{lemma}

\begin{proof}

Denote $f_{\msf M} = \cPM f$. Using the definition of $\cELel, \cALel,\cEel, \cAel$ norms, \eqref{convert:Triple-L2}, and 
$\cs\les 1$ by \eqref{eq:dec_S}, and Lemma \ref{lem:macro_UPB}, we bound 
\begin{align*}
 &  \|  f_{\msf M} \|_{\cEel^k}^2 +   \|  f_{\msf M} \|_{\cAel^k}^2
  +   \|  f_{\msf M} \|_{\cELel^k}^2 +  \|  f_{\msf M} \|_{\cALel^k}^2 \\
 & \les_{ k, \ell }  \iint \ang X^{\eta}    \ang \vc^{(k+1) \ell + 3} ( 1 + \cs^{ (\g + 3) } ) ( |D^{\leq k} f_{\msf M}|^2
+ |D^{(0, 1)} D^{\leq k} f_{\msf M}|^2 ) \dX \dV \\ 
& \les_{k, \ell}  \iint \ang X^{\eta}   |D^{\leq k}f_{\msf M} |^2 \dV \dX
 \les_{k, \ell}  \iint  \ang X^{\eta} | D^{\leq k} f |^2 \dV \dX
 \les \| f \|_{\cEe^k}^2.
\end{align*}
Using the definition of $\cE, \cA$-norms in \eqref{def: cEel}, \eqref{def: cAel}, 
 $\cPm f = f - \cPM f$, 
 and triangle inequality, we prove the desired result.
\end{proof}

\section{Estimates of coefficients and basis}\label{app:basis}

In this appendix, we recall some estimates of coefficients and basis established in  \cite{BCGJVY26}. To facilitate our proof, we recall the following class of functions with algebraic bound.

\begin{definition}
    \label{def: bF}
    We say a function $f \in C ^\infty ((s _0, \infty) \times \R ^3$) has good decay property if for any multi-index $\al$ it satisfies
    \begin{align*}
        |\pa _X ^\al f (s, X)| \les _\al \ang X ^{-|\al|}.
    \end{align*}
    Denote $\bF$ the class of functions with good decay property. It is straightforward to verify that $\bF$ forms an algebra. For $\eta \in \R$ we define $\bF ^\eta = \ang X ^\eta \bF$, then $f \in \bF ^\eta$ iff $\pa _X ^\al f (X) \les \ang X ^{\eta - |\al|}$ for all multi-index $\al$ using simple induction. Note that $\bF ^{\eta _1} \cdot \bF ^{\eta _2} \subset \bF ^{\eta _1 + \eta _2}$. Vector-valued function is said to be of class $\bF ^\eta$ if each component is in $\bF ^\eta$. By definition, we have 
    $\bF^0 = \bF$. 
\end{definition}

\begin{definition}
    \label{def: polynomial}
    We say $p \in C ^\infty ((s _0, \infty) \times \R ^3 \times \R ^3)$ is a class $\bF$ polynomial of $\vc$  if 
    \begin{align*}
        p (s, X, V) = \sum _{|\alpha| \le N} c _\alpha (t, X) \vc ^\alpha 
    \end{align*}
    with $c _\alpha \in \bF$ and $N \ge 0$. The smallest $N$ is called the degree of $p$. We define class $\bF ^\eta$ polynomial of $\vc$ similarly when the coefficients are of class $\bF ^\eta$.
\end{definition}

We recall the following estimates of functions involving $\mu(\vc)$ from \cite[Lemma C.8]{BCGJVY26}.

\begin{lemma}\label{lem:H_deri}
Let $H (s, X, V) = \mu(\vc)^{1/2} p (s, X, V)$, where $\mu$ is the Maxwellian defined in \eqref{def: Gaussian}, and $p (s, X, V)$ is a class $\bF$ polynomial of $\vc$ with degree $d _p$. Then 
\begin{align*}
    D ^{\al, \b} H (s, X, V) = \mu (\vc) ^{1/2} \td p (s, X, \vc)
\end{align*}
where $\td p (s, X, \vc)$ is another class $\bF$ polynomial of $\vc$, with degree $d _p + |\b| + 2 |\al|$. 
\end{lemma}

Recall the transport operator defined in  \eqref{def: cT}: $\partial _s + \cT = \partial _s + \bcx X \cdot \nabla _X + \bcv V \cdot \nabla _V + V \cdot \nabla _X$. 
We recall the following estimates of the transport operator applied to $\vc$ from \cite[Lemma C.9]{BCGJVY26}.

\begin{lemma}\label{lem:ds_t}
    $(\pa _s + \cT) \vc$ is a class $\bF ^{-r}$ polynomial of $\vc$ with degree 2 and satisfies
    \begin{align}
        (\pa _s + \cT) \vc %
        = \cO (\ang X ^{-r} \ang {\vc} ^2) .
        \label{eq:ds_t_vc}
    \end{align}
    The error term $\RM$ defined in \eqref{def: eM} equals to 
    \begin{align*}
        \RM
        &= -\kappa \cM \vc \cdot \left(-\Ru + 3 \nabla \cs -\vc\cdot \nabla \bu - \left(\Rc - \f13 \na \cdot \bu + \vc \cdot \na \cs\right) \vc \right) = \cM p _3 (s, X, V),
    \end{align*}
    where $p _3 (s, X, V)$ is a class $\bF ^{-r}$ polynomial of $\vc$ with degree 3. 
\end{lemma}

We recall the following estimates from \cite[Lemma C.12]{BCGJVY26}. 

\begin{lemma}[Estimates of the basis and weight]
    \label{lem:basis}
Recall $\cMM = \cs^{-3} \mu(\vc)$ from \eqref{def: Maxwellian-1}.  For any multi-indices $\al$, $\b$ and $l \in \R$, we have the following pointwise estimates 
\bseq\label{eq:basis_est}
    \begin{align}
        \label{eq: Dab_cs}
        |D ^{\al, \b} \cs ^l| &\les _{\al, \b} \cs ^l, \\
        \label{eq: Dab_vcl}
        |D ^{\al, \b} \ang \vc ^l| &\les _{\al, \b} \ang \vc ^l, \\
        \label{eq:Lams_est}
        |D ^{\al, \b} \Lam| &\les _{\al, \b} \Lam, \\
        \label{eq:cross_pf1}
        |D ^{\al, \b} \Phi _i| &\les _{\al, \b} \cs ^{-3/2} \ang \vc ^{2 + |\b| + 2 |\al|} \mu (\vc) ^{1/2}, \\
        \label{eq:M11/2}
        |D ^{\al, \b} \cMM ^{\pm 1/2}| &\les_{\al, \b} \ang \vc ^{|\b| + 2 |\al|} \cMM ^{\pm 1/2}, \\
        \label{eq:DabM}
        |D ^{\al, \b} \cM| &\les_{\al, \b} \ang \vc ^{|\b| + 2 |\al|} \cM, \\
        \label{eq:DablogM1}
        |D ^{\al, \b} \log \cMM| &\les_{\al, \b} \ang \vc ^2 \text{ if } |\al| + |\b| > 0.
    \end{align}
    \eseq 
    For any function $f$, integer $N \ge 0$, and multi-indices 
    $\al, \b$, we have
    \bseq\label{eq:cross_pf2}
    \begin{align}
        & \| \ang \vc ^N \mu (\vc) ^{1/2} \| _{L ^2 (V)} \les _N \cs ^{3/2}, 
        \label{eq:cross_pf2:a} \\
        & |\la f , D ^{\al, \b} \Phi_i \ra _V| \les _{N, \al, \b} \| \ang \vc ^{-N} f \| _{L ^2 (V)}.
        \label{eq:cross_pf2:b}
    \end{align}
    \eseq
\end{lemma}

With this, we have the following estimates. 
\begin{lemma}
    \label{lem: m-generic}
    Let $m = D ^{\al, \b} \cMM ^{1/2}$, then we have
    \begin{align*}
        \norm{m} _{\LLl (V)} \les _{\al, \b, \ell} 1, \quad \triple{\ang{\vc} ^\f\ell2 m}_{\cM(V)} \les _{\al, \b, \ell} \cs^{\frac{\g+3}{2}}.
    \end{align*}
\end{lemma}
\begin{proof}

Using \eqref{eq:M11/2}, $\cMM^{1/2} = \cs^{-3/2} \mu(\vc)^{1/2}$, and \eqref{eq:cross_pf2:a}, we obtain 
\[
      \norm{m} _{\LLl (V)} \les \int \ang \vc^{2 (|\al| + |\b| + \ell )}  \mu(\vc) \cs^{-3} \dV \les_{\al, \b , \ell } 1.
\]

Denote $\mr{m}(\vc) = m(V) = D^{\al, \b} \cMM^{1/2}$. Using \eqref{equiv:M-mu-norms}, 
$\nu / 2 \leq 1, \g + \nu \leq 4$, 
and $\na_{\vc} f = \cs \na_V$,  we bound 
\[
\triple{\ang{\vc} ^\f\ell2 m}_{\cM(V)} 
=  \cs^{ \f{ \g+6}{2}} \triple{ \ang{\vc} ^\f\ell2  \mr{m} }_{\mu} 
\les \cs^{ \f{ \g+6}{2}}  \| \ang{\vc} ^\f\ell2  \mr{m} \|_{H^1( \vc)} 
\les \cs^{ \f{ \g+6}{2}}  ( \| \cs \na_V( \ang{\vc} ^\f\ell2  \mr{m} ) \|_{L^2(\vc)} 
+  \|  \ang{\vc} ^\f\ell2  \mr{m}  \|_{L^2(\vc)}  ).
\]
Using \eqref{eq:M11/2}, and \eqref{eq:cross_pf2:a}, 
$ \cMM = \cs^{-3/2} \mu(\vc)^{1/2}$, and $D_V^{\beta} = |\cs|^{\b} \pa_V^{\beta}$, we bound 
\[
\triple{\ang{\vc} ^\f\ell2 m}_{\cM(V)} \les_{\al,\b, \ell} \cs^{ \f{\g+6}{2}}
\| \ang \vc^{2 |\al| + 2 |\b| + 2 + \ell /2}  \cs^{-3/2} \mu(\vc)^{1/2} \|_{L^2(\vc)}
\les_{\al,\b, \ell} \cs^{ \f{\g+3}{2}}.
\]
\end{proof}

We recall the following commutator estimates from \cite[Lemma C.10]{BCGJVY26}. 

\begin{lemma}[Commutator estimate]\label{lem: commu-derivative-projection}
Let $f \in C ^\infty ((s _0, \infty) \times \R ^3 \times \R ^3)$.
\begin{enumerate}[\upshape (1)]

    \item {Commuting $\pa _s + \cT$ and $\cPm$:} 
    \begin{align*}
        \cPm[(\pa _s + \cT) f] - (\pa _s + \cT) \cPm f = & \cPm [(V \cdot \na _X + \dcm + \tdcm) \cPM f] \\
        & - \cPM [(V \cdot \na _X - \dcm - \tdcm) \cPm f].
    \end{align*}

    \item {Commuting $\pa _s + \cT$ and $D ^{\al, \b}$:} using $[\cdot, \cdot]$ as the commutator notation, we have
    \begin{align}
        \label{eqn: comm-free-transp-Dab}        
                [V \cdot \na _X, D ^{\al, \b}] f &= \cO_{\al, \b} (\cs \ang X ^{-1} \ang \vc) \sum _{|\al'| + |\b'| = |\al| + |\b|} |D ^{\al', \b'} f|, \\
        \label{eqn: comm-transp-Dab}
        [\pa _s + \cT - V \cdot \na _X, D ^{\al, \b}] f 
        &= \cO _{\al, \b} (\cs \ang X ^{-1} \ang \vc + \ang X^{-1})  |D ^{\al, \b} f|.
    \end{align}

    \item {Commuting $D ^{\al, \b}$ and $\cPM$:}
    recall that $\Phi _i$ is defined in \eqref{def: Phi}.
    We define $\cR_{\al, \b}$ and $\cR_{\al, i}$ by 
    \bseq \label{eq:proj_commu}
    \begin{align}
         D ^{\al,0} \ang{f, \Phi _i} _V &= \ang{D ^{\al,0} f, \Phi _i} _V + \cR _{\al, i} (s, X) , 
     \label{eq:proj_commu:a} \\
        D ^{\al, \b} \cPM f (s, X, V) &= \cPM D ^{\al, \b} f (s, X, V) + \cR_{\al, \b} (s, X, V) .
         \label{eq:proj_commu:b} 
    \end{align}
    We have the following pointwise estimate on $\cR_{\al, i}$
    for any $N \geq 0$ 
    \begin{align}
        |D^{\al', 0} \cR _{\al, i} (s, X)| &\les _{\al,\al', N} \| 
        \la \vc \ra^{-N} D ^{< |\al| + |\al'|} f (s, X, \cdot) \| _{L ^2 (V)}. \label{eq:proj_commu:c} 
    \end{align}
\eseq 
Moreover, for each $N \ge 0$ and any $\al, \b$, we have 
    \begin{align}
        \label{eqn:commutator-projection}
        \|\ang \vc ^N \cR_{\al, \b} (s, X, \cdot) \| _{L ^2 (V)} &\les _{N, \al, \b} \| \ang \vc ^{-N} D ^{< |\al| + |\b|} f (s, X, \cdot) \| _{L ^2 (V)}, 
    \\
        \label{eqn:commutator-projection-sigma}
        \triple{\ang \vc ^N \cR_{\al, \b} (s, X, \cdot)}_{\cM} &\les _{N, \al, \b} \triple{ \ang \vc ^{-N} D ^{< |\al| + |\b|} f (s, X, \cdot) } _{\cM}.
    \end{align}

    We have the following estimates in $\vc$-weighted norm for $\cR_{\al, \b} = D^{\al, \b} \cPM f - \cPM D^{\al, \b} f$:
    \bseq \label{eqn: comm-P-Dab-sigma}         
    \begin{align}    
       \|\ang \vc^N \cR_{\al,\b} \| _{\cM} & \les _{\al, \b, \ell, N} \| \ang \vc^{-N} D ^{< |\al| + |\b|} f \| _{\cM} \, 
        \label{eqn: comm-P-Dab-sigma:a} \\ 
       \| |\ang \vc^N  \cR_{\al,\b} \| _{\cYLel} &\les _{\al, \b, \ell, N} \| |\ang \vc^{-N}  D ^{< |\al| + |\b|} f \| _{\cYLe}. 
               \label{eqn: comm-P-Dab-sigma:b}  
    \end{align}
    \eseq

\item \emph{Commuting $D ^{\al, \b}$ and $\dcm$, $\tdcm$:} 
    recall that $\dcm$ and $\tdcm$ are defined in 
    \eqref{def: dcm}. The derivative of $\dcm$ and $\tdcm$ can be bounded by 
    \begin{align}
        \left|D ^{\al, \b} \dcm \right| &\les \ang X ^{-r} \ang \vc ^{3}, & 
        \left|D ^{\al, \b} \tdcm \right| &\les \ang X ^{-1} \cs \ang \vc ^3.
        \label{eqn: Dab-dcm-bound}
    \end{align}
\end{enumerate}
\end{lemma}

\label{sec:commute_M}
\begin{proof}[Proof of Lemma \ref{lem: commu-derivative-projection}]
    Pointwise and $L ^2$ based commutator estimates have been established in \cite[Lemma C.10]{BCGJVY26}. We need to justify the estimates of triple norms in \eqref{eqn: comm-P-Dab-sigma}, and idea is similar.

    We first consider $\beta = 0$. Then 
    \begin{align*}
        D ^{\al, 0} \cPM f = D ^{\al, 0} \B(\sum _i \ang*{f, \Phi _i} _V \Phi _i \B) 
        &\qquad \implies \qquad
        [D ^{\al, 0}, \cPM] f = \sum _{\substack{\al _1 + \al _2 + \al _3 = \al \\ \al _1 \ne \al}} \sum _i \ang*{D ^{\al _1} f, D ^{\al _2} \Phi _i} _V D ^{\al _3} \Phi _i.
    \end{align*}
    Therefore, 
    \begin{align*}
        \triple{\ang \vc ^N [D ^{\al, 0}, \cPM] f} _\cM \le \sum _{\substack{\al _1 + \al _2 + \al _3 = \al \\ \al _1 \ne \al}} \| \ang \vc ^{-N} D ^{\al _1} f \| _{L ^2 (V)} \| \ang \vc ^{N} D ^{\al _2} \Phi _i \| _{L ^2 (V)} \triple{\ang \vc ^N D ^{\al _3} \Phi _i} _\cM .
    \end{align*}
    By Lemma \ref{lem: m-generic}, we know the $L ^2$ norm and triple norm of any number of derivatives of $\Phi _i$ is controlled, by \eqref{convert:Triple-L2}  
    \begin{align*}
        \triple{\ang \vc ^N [D ^{\al, 0}, \cPM] f} _\cM \les _{\al, \b, N} \| \ang \vc ^{-N} D ^{< |\al|} f \| _{L ^2 (V)} \cs ^\f{\g + 3}2 \le \triple{\ang \vc ^{-N} D ^{< |\al|} f} _\cM.
    \end{align*}

    For the case of $\b \ne 0$, we apply integration by part to move the $V$-derivatives away from $f$:
    \begin{align*}
        & \ang{D ^{\al, \b} f, \Phi _i} _V = \ang{D ^{0, \b} D ^{\al, 0} f, \Phi _i} _V = (-1) ^{|\b|} \ang{D ^{\al, 0} f, D ^{0, \b} \Phi _i}, 
    \end{align*}
    Thus 
    \begin{align*}
        \triple{\ang \vc ^N \cPM (D ^{\al, \b} f)} _\cM \le \| \ang \vc ^{-N} D ^{|\al|} f \| _{L ^2 (V)} \| \ang \vc ^N D ^{|\b|} \Phi _i \| _{L ^2 (V)} \triple{\ang \vc ^N \Phi _i} _\cM \les _{\al, \b, N} \triple{\ang \vc ^{-N} D ^{<|\al| + |\b|} f} _\cM.
    \end{align*}
    Similarly, as $D ^{\al, \b} \ang{f, \Phi _i} _V = 0$ whenever $\b \ne 0$, we have
    \begin{align*}
        \triple{\ang \vc ^N D ^{\al, \b} \cPM f} _\cM \les _{\al, \b, N} \| \ang \vc ^{-N} D ^{\le |\al|} f \| _{L ^2 (V)} \cs ^\f{\g + 3}2 \les \triple {\ang \vc ^{-N} D ^{\le |\al|} f} _\cM.
    \end{align*}
    Combined, the proof for the commutator \eqref{eqn: comm-P-Dab-sigma:a} is proven for any $\b$. 
         \eqref{eqn: comm-P-Dab-sigma:b} follows integration in $X$ with $\ang X ^{\eta}$ weight.
\end{proof}

\section{Weighted commutator estimates}\label{app:commutator}

In this appendix, we develop weighted commutator estimates based on \cite{AMSY} 
with uniform constant for top order terms.  First, we recall \cite[Proposition 3.1]{AMSY}. 

\begin{proposition}\label{prop:AMSY}
Suppose $0 < \nu < 2$ and $m> \f92 + \f{\gamma}{2} + \nu$. Then 
\[
\bal
 \iiint_{\Ss^2_+} b(\cos \th) |v- w|^{\gamma} ( \ang{v'}^m - \ang v^m ) 
  f(w) g(v) h(v') \dsigma \dw \dv  
 = \Gamma_{6, m}(f, g, h) + \cE_m(f, g, h)
\eal
\]
where $\Gamma_{6,m}$ is given by 
\[
    \Gamma_{6,m} = \iiint_{\Ss^2_+} b(\cos \th) |v- w|^{\gamma} 
    \left(\cos^m \f{\theta}{2} - 1\right) f(w) \ang v^m g(v) h(v') \dsigma \dw \dv,
\]
and  $\cE _m$ is bounded by 
\begin{align}\label{est:Ell0}
\bal
\cE_m(f, g, h) 
& \leq \left( 
    \int_{\Ss^2}  
    b(\cos \th) \sin^{m - \f32 - \f{\gamma}{2}} \f{\theta}{2} \dsigma 
\right)
\| g \|_{L^1_\gamma} 
\| \ang v^m f \|_{L^2_{\gamma}}
\| h \|_{L^2_{\gamma}} 
+ C_m 
\| g \|_{L^1_{1 + \gamma}} 
\| \ang v^m f \|_{L^2} 
\| h \|_{L^2} \\
& \qquad 
+ C_m \| f\|_{L^1_{4 + \gamma}}
\| \ang v^m g \|_{L^2} 
\| h \|_{L^2}
+ C_m \| f \|_{L^1_{3 + \gamma + \nu} \cap L^2}
\| \ang v^m g \|_{ H^{\nu'/2}_{\gamma'}}
\| h \|_{L^2_{\gamma }} .
\eal
\end{align}
The parameters $s', \gamma'$ satisfy the following conditions: 
\begin{align*}
& \nu' = \g' = 0 && \qquad \nu < 1 \\
&\nu' \in (0, \nu), \g' \in (0, \g) && \qquad \nu \in [1, 2).
\end{align*}
\end{proposition}

\begin{proof}
The term $ \cE_m(f, g, h)$ are denoted as $\Gamma_{1} + ... + \Gamma_5  $ in \cite{AMSY}. Note that we replace the notations $s$ and $v_*$  in \cite[Proposition 3.1]{AMSY} 
by $\nu$ with $\nu =2s$ and $w$. 
We also define $\| f \|_{L^2_{\ell}} = \| \ang v^{\ell/2} f \|_{L^2}$ 
in this work instead of $\| f \|_{L^2_{\ell}} = \| \ang v^{\ell} f \|_{L^2}$ in \cite{AMSY}.  We also remark that there is a sign typo in the $\Gamma_6$ term  in \cite[Proposition 3.1]{AMSY},
which should have a negative sign. More precisely $\Gamma_{6.m} = - \Gamma_6$ in \cite{AMSY}. While this sign was not important in \cite{AMSY}, it is here, as we will see in the next lemma.

The term $\Gamma_2 + ...  + \Gamma_5$ are exactly the same as in \cite{AMSY}, resulting in 
\begin{align*}
|\Gamma_{2}| + ... + |\Gamma_5| & \leq \left( 
    \int_{\Ss^2}  
    b(\cos \th) \sin^{m - \f32 - \f{\gamma}{2}} \f{\theta}{2} \dsigma 
\right)
\| g \|_{L^1_\gamma} 
\| \ang v^m f \|_{L^2_{\gamma}}
\| h \|_{L^2_{\gamma}} 
+ C_m 
\| g \|_{L^1_{1 + \gamma}} 
\| \ang v^m f \|_{L^2} 
\| h \|_{L^2} \\
& \qquad 
+ C_m \| f\|_{L^1_{4 + \gamma}}
\| \ang v^m g \|_{L^2} 
\| h \|_{L^2}.
\end{align*}
    For $\Gamma_1$ we use a more precise estimate, as in (3.9) in \cite{AMSY}, which yields for $\nu\in (0,1)$
    $$
    |\Gamma_1| 
    \le C_m \| f \|_{L^1_{2 + \gamma}}
\| \ang v^m g \|_{ L^2}
\| h \|_{L^2}
    $$
    and $\nu\in [1,2)$ 
    $$
  | \Gamma_1|  
    \le  C_m \| f \|_{L^1_{3 + \gamma + \nu} \cap L^2}
\| \ang v^m g \|_{ H^{\nu'/2}_{\gamma'}}
\| h \|_{L^2_{\gamma }} 
    $$
    with \begin{align*}
\nu' & = 2\nu - 2 + {\e} \in (0, \nu),
\quad  \e \in (0, 2 - \nu) , \quad \f{\gamma'}{2} \in (0, \f{\gamma}{2} ) ,& & \nu \in [1, 2) \, .  
\qedhere
\end{align*}
\end{proof}

\begin{lemma}\label{lem:AMSY_uniform}
Fix $ \ell_0 $ from \eqref{def:ell}.
Let $m \geq \ell_0 >  \f92 + \f{\gamma}{2} + \nu, \gamma \leq 2$ and $\cE(f, g, h)$ be defined in 
Proposition \ref{prop:AMSY}. 
There exists absolute constant $C$ independent of $m$ such that
for any $m \geq \ell_0$, we have 
\begin{align}\label{est:Ell}
    | \cE_{m}(f, g,  h) | \leq  C(\msf{b}) \left( 
        \| f \|_{L^2_{\ell_0}} 
        \| g \|_{H^{\nu/2}_{\gamma + 2 m}} 
        + \| f \|_{L^2_{\gamma + 2 m}} 
        \| g \|_{L^2_{\ell_0}} 
    \right) 
    \| h \|_{L^2_{\gamma }}
    +  C_m  \| f \|_{L^2_{\ell_0}}  \| g \|_{L^2_{\ell_0}} 
    \| h \|_{L_{\gamma}^2} . 
\end{align}
and
\begin{align}\label{est:Gamma6}
| \Gamma_{6,m}(f, g, h) | \leq C  \cdot \msf{b}_{m}  \| f \|_{L^2_{\ell_0}}
\| g \|_{L^2_{\gamma + 2m}} \| h \|_{L^2_{\gamma}},
\end{align}
where $C(\msf{b})$ and $\msf{b}_{m}$ are defined as 
\beq\label{def:Cb}
C (\msf{b}) \teq  4 + \pi \int_{\Ss^2}  
b(\cos \th) \sin^{3 + \nu} \pthf\th2 \dsigma ,
 \quad  \msf{b}_{m} \teq \int_0^{\pi/2} b(\cos \th) \left( 1 - \cos^m \f{\theta}{2} \right) \sin \th \upd \theta . 
\eeq
\end{lemma}

\begin{proof}
We look at (\ref{est:Ell0}). Note that for $\ell _0 = 12 + 2 \g + 2 \nu$ from \eqref{def:ell}, we have
\begin{align*}
    \| f \| _{L ^1 _{\g + \nu + 4}} \le \| f \| _{L ^2 _{\ell _0}} \left( \int \ang v ^{2 (\g + \nu + 4) - \ell _0} \dv \right) ^\f12 = \pi \| f \| _{L ^2 _{\ell _0}}.
\end{align*}
Thus all the weighted $L ^1$ norms in \eqref{est:Ell0} can be controlled by $L _{\ell _0} ^2$ norm up to a constant.

For the first term in \eqref{est:Ell0}, we have for $m > \f92 + \f\g2 + \nu$
\begin{align*}
    & \left( 
    \int_{\Ss^2}  
    b(\cos \th) \sin^{m - \f32 - \f\g2} \pthf{\theta}{2} \dsigma
    \right) \| g \| _{L _\g ^1} \| \ang v ^m f \| _{\LLg} \| h \| _{\LLg} 
    \\
    & \qquad \le \pi
    \left( \int_{\Ss^2}  
    b(\cos \th)\sin^{3 + \nu} \pthf{\theta}{2} \dsigma \right) \| g \| _{L _{\ell _0} ^2} \| f \| _{\LL _{\g + 2 m}} \| h \| _{\LLg}. %
\end{align*}
For the last term in \eqref{est:Ell0}, since $\nu' < \nu, \gamma'< \gamma$, for some $\th_1, \th_2 \in [0, 1)$ and any $\ups > 0$, using Young's inequality,  we get 
\begin{align*}
\| \ang v^m g \|_{ H^{\nu'/2}_{\gamma'}}
& \leq C_m  \| \ang v^m g \|^{\theta_1}_{ H^{\nu/2}_{\gamma'}} \| \ang v^m g \|^{1-\theta_1}_{ L^2_{\gamma'}} 
\leq C_m \| \ang v^m g \|^{\theta_1}_{ H^{\nu/2}_{\gamma'}} \| \ang v^m g \|^{(1-\theta_1)\th_2}_{ L^2_{\gamma}}  \| g \|_{ L^2 }^{(1-\th_1) (1-\th_2)} \,  \\ 
& \leq \ups \| \ang v^m g \|_{ H^{\nu/2}_{\gamma}}
+ C_{m, \ups}  \| g \|_{ L^2 }.
\end{align*}
Thus by choosing $\ze$ small we have
\begin{align*}
C_m \| f \|_{L^1_{3 + \gamma + \nu} \cap L^2}
\| \ang v^m g \|_{ H^{\nu'/2}_{\gamma'}}
\| h \|_{L^2_{\gamma }}  
& \le 2\| f \|_{ L^2_{\ell_0}}   \| \ang v^m g \|_{ H^{\nu/2}_{\gamma}}  \| h \|_{L^2_{\gamma }} + C_m \| f \|_{ L^2_{\ell_0}}\|  g \|_{ L^2} \| h \|_{L^2_{\gamma }}.
\end{align*}
The remaining terms to interpolate are 
\begin{align*}
    C_m \| g \|_{L^1_{1 + \gamma}} \| \ang v^m f \|_{L^2} \| h \|_{L^2}   & \le \| g \|_{L^2_{\ell_0}} \| f \|_{L^2_{\gamma+2m}} \| h \|_{L^2} + C_m \| g \|_{L^2_{\ell_0}} \| f \|_{L^2_{\ell_0}} \| h \|_{L^2} ,\\
    C_m \| f\|_{L^1_{4 + \gamma}}
    \| \ang v^m g \|_{L^2} \| h \|_{L^2} & \le \| f \|_{L^2_{\ell_0}} \| g \|_{L^2_{\gamma+2m}} \| h \|_{L^2} + C_m \| f \|_{L^2_{\ell_0}} \| g \|_{L^2_{\ell_0}} \| h \|_{L^2} .
\end{align*}
Substituting all the previous estimates in (\ref{est:Ell0}) we obtain (\ref{est:Ell}).  

The estimate of $\Gamma_{6, m}$ follows directly from Cauchy--Schwartz and a regular change of variables $v' \to v$ (in the same way as in the estimate of $\Gamma_2$ in \cite{AMSY}):
\begin{align*}
 \abs{\Gamma_{6, m}}
&\leq
  \iiint_{\Ss^2_+} b(\cos \th) |v- w|^{\gamma} 
 (1 - \cos^m \tfrac{\theta}{2}) |f(w)| |\ang v^m g(v)| |h(v')| \dsigma \dw \dv
\\
&\leq
\vpran{\iiint_{\Ss^2_+} b(\cos \th) |v- w|^{\gamma} 
 (1 - \cos^m \tfrac{\theta}{2}) |f(w)| |\ang v^m g(v)|^2 \dsigma \dw \dv}^{1/2}
\\
& \quad \, 
\times
\vpran{\iiint_{\Ss^2_+} b(\cos \theta) |v- w|^{\gamma} 
 (1 - \cos^m \tfrac{\theta}{2}) |f(w)| |h(v')|^2 \dsigma \dw \dv}^{1/2}
\\
& \leq 
C \vpran{\int_0^{\pi/2} 
b(\cos \theta) 
 (1 - \cos^m \tfrac{\theta}{2}) \upd \theta}
\norm{f}_{L^1_\gamma}
\norm{g}_{L^2_{\gamma+2m}}
\norm{h}_{L^2_{\gamma}}
\leq
  C\, \msf{b}_m
  \norm{f}_{L^2_{\ell_0}}
 \norm{g}_{L^2_{\gamma+2m}}
 \norm{h}_{L^2_{\gamma}}.
\end{align*}
This concludes the proof of (\ref{est:Gamma6}). 
\end{proof}

Below, we prove a weighted estimate with top order constants explicitly depending on $\ell$.

\begin{lemma}\label{lem:trilinearQ_uniform}
Fix $\ell_0$ as in \eqref{def:ell} and consider $\ell \geq 2\ell_0 $.  For $k _1, k _2 \ge 0$ satisfying $\f{k _1}2 + \f{k _2}2 = \g + \nu$, $\zeta _1$, $\zeta _2 \ge 0$ satisfying $\zeta _1 + \zeta _2 = \nu$,  $k_0 > 2( \gamma + 2) + 3$, 
and $k_1 ,k_2 \geq \gamma, \ze_1 \geq \nu/2 $, we have 
\[
\bal
 | \la \cQ(\mr{f}, \mr{g}), \mr{h} \ra_{L_{\ell}^2(\vc)} |
& \leq   C  \norm{\fc} _{L^2_{\ell_0} (\vc)} \norm{ \ang \vc^{\ell/2} \gc} _{H ^{\zeta _1} _{k _1} (\vc)} \norm{ \ang \vc^{\ell/2}\hc} _{H ^{\zeta _2} _{k _2} (\vc)}  
   + C(\msf{b}) \| f \|_{L^2_{\gamma +  \ell}} 
  \| g \|_{L^2_{\ell_0}}   \|  h \|_{L^2_{\gamma + \ell }} \\
 &\quad  + C \msf{b}_{\ell}  \| f \|_{L^2_{\ell_0}} 
  \| g \|_{ L^2_{\gamma +  \ell}} \|  h \|_{L^2_{\gamma + \ell}}
     +  C_\ell  \| f \|_{L^2_{\ell_0}}  \| g \|_{L^2_{\ell_0}} 
 \|  h \|_{L^2_{\gamma + \ell }}   \, ,
  \eal
\]
for some universal constant $C>0$, where $C(\msf{b})$ is defined in \eqref{def:Cb}.
\end{lemma}

\begin{proof}
We fix $k_1, k_2, \ze_1, \ze_2, k_0$, which satisfies the assumptions.  We decompose 
\[
 \la \ang \vc^{\ell} \cQ(\mr{f}, \mr{g}), \mr{h} \ra_{L^2(\vc)}
 =  \la \cQ(\mr{f}, \ang \vc^{\ell/2} \mr{g}), \ang \vc^{\ell/2} \mr{h} \ra_{L^2(\vc)}
 +  \la \ang \vc^{\ell/2}  \cQ(\mr{f}, \mr{g}) - \cQ(\mr{f}, \ang \vc^{\ell/2} \mr{g}), \, \ang \vc^{\ell/2} \mr{h} \ra_{L^2(\vc)} \teq I_1 + I_2.
\]

For $I_1$, applying \eqref{eqn: tonon-est1} 
 and  using $\ell_0 > 2(\gamma + \nu ) + 3$ by \eqref{def:ell}, 
 we have
    \begin{align}
 I_1 \les 
  \norm{\fc} _{L ^1 _{\g + \nu} (\vc)} \norm{ \ang \vc^{\ell/2} \gc} _{H ^{\zeta _1} _{k _1} (\vc)} \norm{ \ang \vc^{\ell/2}\hc} _{H ^{\zeta _2} _{k _2} (\vc)}
  \les   \norm{\fc} _{L^2_{\ell_0} (\vc)} \norm{ \ang \vc^{\ell/2} \gc} _{H ^{\zeta _1} _{k _1} (\vc)} \norm{ \ang \vc^{\ell/2}\hc} _{H ^{\zeta _2} _{k _2} (\vc)} \, ,
    \end{align}
with $C$ independent of $\ell$. 

For $I_2$, using the commutator estimates in Proposition \ref{prop:AMSY} 
with $m = \ell/2$ and Lemma \ref{lem:AMSY_uniform} 
with $m = \ell/2$ and $h$ replaced by $\ang \vc^{\ell/2} h$, we bound 
\[
\bal
|I_2| & \leq \cE_{\ell/2}( f, g, \ang \vc^{\ell/2} h) 
+ | \Gamma_{6, \ell}( f, g, \ang \vc^{\ell/2} h) | \\
& \leq 
C(\msf{b})  \cdot ( \| f \|_{L^2_{\ell_0}} 
  \| g \|_{H^{\nu/2}_{\gamma +  \ell}} 
   + \| f \|_{L^2_{\gamma +  \ell}} 
  \| g \|_{L^2_{\ell_0}} )  \| \ang \vc^{\ell/2} h \|_{L^2_{\gamma }}
  + C_\ell  \| f \|_{L^2_{\ell_0}}  \| g \|_{L^2_{\ell_0}} 
 \| \ang \vc^{\ell/2} h \|_{L^2_\gamma}  \\
& \quad  + C \msf{b}_{\ell} \cdot  \| f \|_{L^2_{\ell_0}} 
  \| g \|_{L^2_{\gamma +  \ell}} \| \ang \vc^{\ell/2} h \|_{L^2_{\gamma }}.
 \eal 
\]

Since $k_1, k_2 \geq \gamma$ and $\ze_1 \geq \nu/2$, 
combining the above estimates and combining the terms with $\ell$-independent constant, we prove the results.
\end{proof}

We have the following lemma, which follows directly from \cite[Proposition 3.2]{AMSY}. 
\begin{lemma}\label{lem:non_coer}
Suppose that $G(v) = \mu(v) + g(v)$ satisfies 
\beq\label{eq:non_coer_ass}
G \geq 0,  \quad \| G \|_{L^1} \geq D_0 ,  \quad \| G \|_{L^1_2} + \| G \|_{L \log L} \leq E_0 .
\eeq
for some constant $D_0, E_0 > 0$. For 
$ k > \f{9}{2} + \f{\gamma}{2} + \nu$, we have 
\begin{align*}
 \int_{\R^3} Q(F, f) f \ang v^{2 k} \upd v 
 & \leq - \f{\gamma_0}{2} \| \ang v^k f \|_{L^2_{\gamma}}
 -  ( \f{c_0}{4} \d_2 - C_k \| g \|_{L^1_{3 + \gamma + \nu} \cap L^2 } )
 \B\| \ang v^k f \B\|_{H^{\nu/2}_{\gamma} }^2  
  + C_k \| \ang v^k f \|_{L^2}^2  \\
 & \quad +
 \| \ang v^k g \|_{L^2} \| \ang v^k f \|_{L^2} \| f \|_{L^1_{1 + \gamma }} 
 + \gamma_2
 \| f \|_{L^1_{\gamma}} \| \ang v^k g \|_{L^2_\gamma} \| \ang v^k f \|_{L^2_\gamma}. 
\end{align*}
where $\gamma_0,\gamma_2$ are defined as
\[
  \gamma_0 = - \f{\gamma_1}{2} \int_{S^2} b( \cos \th) ( \cos^{2k-3 - \gamma} \f{\theta}{2} - 1 ) 
  \upd \sigma \, , \quad 
  \gamma_2  =  \int_{S^2} b(\cos \th) \sin^{k - \f32 - \f{\gamma}{2} } \f{\theta}{2} \upd \sigma 
  \les_k 1, 
\]
$c_0 = c_0(D_0, E_0) >0 $, $\d_2$ is some small constant that may depend on $k$, and
$\gamma_1 >0$ is some absolute constant. 
\end{lemma}

Here, we have changed the notations $2s, F $ in \cite[Proposition 3.2]{AMSY} by $\nu$ 
with $\mu = 2 s$ and $G$.

\begin{proof}
In \cite[Proposition 3.2]{AMSY}, the spatial domain for the function $f(x, v), g(x,v )$ are 
$\mathbb{T}^3$. Applying \cite[Proposition 3.2]{AMSY}, 
with function $f(v), g(v)$ constant in $x \in \mathbb{T}^3$, we prove the result.
\end{proof}
\newpage

\renewcommand{\listtablename}{Tables of frequent notations}
\listoftables

\begin{table}[htpb]
\centering
\caption{Constants}
\renewcommand{\arraystretch}{1.2}
\begin{tabular}{lp{6cm}c}
\toprule
Notation & Meaning & Definition \\
\midrule
$\g, \nu$ & Collision operator constants & \eqref{def: B} \\
$\kp = \frac{5}{3}$ & Adiabatic constant & \eqref{def: Gaussian} \\
$\kp_2 = \frac{5}{6}$ & Fixed constant & \eqref{def: Gaussian} \\ 
$\e_0$ & Physical Knudsen number & \eqref{eqn: Boltzmann} \\
$r$ & Self-similar rate of the profiles & \eqref{def: r} \\
$\bcf, \bcx, \bcv$ & Self-similar constants & \eqref{eqn: self-similar-constants} \\
$\om$ & Exponential decay rate of the self-similar Knudsen number & \eqref{eqn: knudsen-number} \\
$\etau, \etab = -3 + 6(r-1)$ & Subcritical/critical exponents of the spatial weight & \eqref{def: etab} \\
$\kkl, \kk, \kka, \kki$ & Regularity index of the solution & \eqref{def:kk}, Thm \ref{thm:coer_est},  \\
$\varpi $ & Coefficient related to weights of different derivatives in $\cX$-norm & \eqref{def: cXek} \\
$R_0$ & Initial cutoff radius of the profile & \\
$\bCg$ & Spectral gap constant & \eqref{est:Ll2} \\
$\clam$ & Spectral gap constant & \eqref{eq:coerB_1} \\
$\bCN$ & Constant bound of nonlinear terms & \eqref{ineq: nonlinear} \\
$\sLam$ & The gain power in interpolation & \eqref{def:sLam} \\ 
\bottomrule
\end{tabular}
\end{table}

\begin{table}[htpb]
\centering
\caption{Variables}
\renewcommand{\arraystretch}{1.2}
\begin{tabular}{lp{6cm}c}
\toprule
Notation & Meaning & Definition \\
\midrule
$t, x, v$ & Variables in the physical equations & \eqref{eqn: Boltzmann} \\
$s, X, V$ & Variables in the self-similar equations & \eqref{eqn: self-similar} \\
$\vc$ & Normalized self-similar velocity & \eqref{def: vc} \\
$\ee_R$ & Unit radial vector $X/|X|$ & \\
$\es$ & Self-similar Knudsen number & \eqref{eqn: knudsen-number} \\
$\rs$ & Cutoff radius in self-similar variables & \eqref{def: cs} \\
$\al, \b$ & Multi-indices for derivatives in $X$, $V$ & \\
\bottomrule
\end{tabular}
\end{table}

\newpage

\begin{table}[htpb]
\centering
\caption{Functions}
\renewcommand{\arraystretch}{1.2}
\begin{tabular}{lp{6cm}c}
\toprule
Notation & Meaning & Definition \\
\midrule
$f(t, x, v)$ & Solution to Boltzmann equation & \eqref{eqn: Boltzmann} \\
$F(s, X, V)$ & Solution in self-similar variables & \eqref{eqn: self-similar} \\
$\mu (\cdot)$ & Gaussian function & \eqref{def: Gaussian} \\
$\cM_{\rho, \UU, \Th}$ & Local Maxwellian & \eqref{def: Maxwellian} \\
$\cM$ & Maxwellian from the profile & \eqref{def: Maxwellian} \\
$\cMM$ & $\cM$ with unit density & \eqref{def: Maxwellian-1} \\
$\hF,\hFalg,\hFexp$ & Perturbation of the solution & \eqref{def: F} \\
$\Falg, \Fexp$ & normalized algebraic/exponential split & \eqref{def: F} \\
$\tFm, \tFM$ & Micro and macro components & \eqref{def: tFm-tFM} \\
$\dcm, \tdcm, \dc$ & damping term in the linearized equation & \eqref{def: dcm}, \eqref{def: dc} \\
$\Phi_i$ & Basis of the macroscopic space, $i = 0, 1, 2, 3, 4$ & \eqref{def: Phi} \\
$\brho$ & Density of the profile & \eqref{eqn: Euler-profile} \\
$\bu$ & Velocity field of the profile & \eqref{eqn: Euler-profile} \\
$\bth$ & Temperature of the profile & \eqref{eqn: Euler-profile} \\
$\bc$ & Sound speed of the profile & \eqref{eqn: Euler-profile} \\
$\bB$ & Entropy of the profile & \eqref{eqn: ucb} \\
$\bP$ & Pressure of the profile & \eqref{eqn: Euler-profile} \\
$\trho, \tu, \tp, \tb$ & Perturbation quantities & \eqref{def: trho-tu-tp-tb} \\
$\chi$ & Cutoff function for $1 \le |X| \le 2$ & \\
$\chi_R$ & Cutoff function, $R \le |X| \le 2 R$ & \eqref{def: chiR} \\
$\tw$ & Perturbation quantity $(\tu, \tp, \tb)$ & \eqref{eqn: macro-part} \\
$\cs, \rhos, \ths, \ps$ & Cutoff modification & \eqref{def: cs}, \eqref{def: rhos-ths-ps} \\
$\RM, \Rrho, \Ru, \Rp, \Rc$ & Residual error functions & \eqref{def: eM}, \eqref{def: Ru-Rp} \\
$\Lam$ & Weights in equivalent triple norm & \eqref{eq:coer_coe} \\
\bottomrule
\end{tabular}
\end{table}

\begin{table}[htpb]
\centering
\caption{Special Notations}
\renewcommand{\arraystretch}{1.2}
\begin{tabular}{lp{6cm}c}
\toprule
Notation & Meaning & Definition \\
\midrule
$\one$ & Indicator function & \\
$\les$ & Less than up to a constant & \\
$\gtrsim$ & Greater than up to a constant & \\
$\asymp$ & Equivalent up to a constant & \\ 
$\R$ & Real numbers & \\
$\expo{\cdot}$ & Exponential function & \\
$\Id$ & Identity operator/matrix & \\
\bottomrule
\end{tabular}
\end{table}

\newpage

\begin{table}[htpb]
\centering
\caption{Linear Operators}
\renewcommand{\arraystretch}{1.2}
\begin{tabular}{lp{6cm}c}
\toprule
Notation & Meaning & Definition \\
\midrule
$\cLM$ & Linearized collision operator & \eqref{def: cLM} \\
$\cLEs$ & Linearized Euler operator & \eqref{eqn: macro-part} \\
$\cLUs, \cLPs, \cLBs$ & Components of $\cLEs$ & \eqref{def: cLEs} \\
$\cLE, \cLU, \cLP, \cLB$ & Operators $\cL _{\cdot, s}$ at $s = \infty$ & \eqref{eq:lin_euler_limit} \\
$\Lmic$ & Microscopic linearized operator & \eqref{eqn: micro-part} \\
$\cT$ & Self-similar transport operator & \eqref{eqn: self-similar-boltzmann} \\
$\cbI _1, \cI_2$ & First and second moments in $\vc$ & \eqref{def: cI1-cI2} \\
$\cFE, \cFM$ & Maps between macro perturbation $\tFM$ and Euler functions $\tw$ & \eqref{def: cFE-cFM} \\
$\cK_{k, \eta}, \cK_\kk$ & Compact operators & Prop \ref{prop:compact} \\
$\cPm, \cPM$ & Projections to micro and macro & \eqref{def: proj} \\
$\pis, \piu$ & Projections to stable/unstable part & \eqref{eq:W2_form:b}, \eqref{eq:W2_form:c} \\
$\BK, \BB, \BL$ & Unweighted linearized collision op & \eqref{def: A-B} \\
$\mathcal K _1, \cB _1$ & Unweighted operators in $V$ variable & \eqref{def: cK1}, \eqref{def: cB1} \\
\bottomrule
\end{tabular}
\end{table}

\begin{table}[htpb]
\centering
\caption{Bilinear Operators}
\renewcommand{\arraystretch}{1.2}
\begin{tabular}{lp{6cm}c}
\toprule
Notation & Meaning & Definition \\
\midrule
$\cQ$ & Boltzmann collision operator & \eqref{eqn: collision} \\
$\cN$ & Collision operator with $\cMM ^{1/2}$ weight & \eqref{def: cN} \\
$\Gamma$ & Collision operator with $\mu ^{1/2}$ weight & \eqref{def: Gamma} \\
\bottomrule
\end{tabular}
\end{table}

\begin{table}[htpb]
\centering
\caption{Norms and Spaces}
\renewcommand{\arraystretch}{1.2}
\begin{tabular}{lp{6cm}c}
\toprule
Notation & Meaning & Definition \\
\midrule
$\cXe$ & $\ang X ^\eta$ weighted $L ^2$ norm in $X$ & \eqref{def: cXe}, \eqref{def: cXe2}\\
$\cXb, \cXu$ & $\cXe$ with $\eta = \etab$ and $\etau$ & \\
$\cXb^k$ & Weighted $H ^k$ norm in $X$ & \eqref{def: cXek} \\
$\cYe$ & $\ang X ^\eta$ weighted $L ^2$ norm in $X$ and $V$ & \eqref{def: cYe} \\
$\cYb, \cYu$ & $\cYe$ with $\eta = \etab$ and $\etau$ & \\
$\cYel$ & Weighted $L ^2$ norm in $X$ and $V$ & \eqref{def: cYel} \\
$\cYLe$ & $\ang X ^\eta$ weighted triple norm in $X$ and $V$ & \eqref{def: cYe} \\
$\cYLb$, $\cYLu$ & $\cYLe$ with $\eta = \etab$ and $\etau$ & \\
$\cEel^k$ & Weighted $H ^k$ norm in $X$ and $V$ (Exp) & \eqref{def: cEel} \\
$\cAel^k$ & Weighted $H ^k$ norm in $X$ and $V$ (Alg) & \eqref{def: cAel} \\
$\cELel^k$, $\cALel^k$ & $H ^k$ analog of $\cYLe$ & \eqref{def: cEel}, \eqref{def: cALel}, \eqref{def: cALelk} \\
\bottomrule
\end{tabular}
\end{table}

\newpage

\bibliographystyle{plain}
\bibliography{selfsimilar}

\end{document}